\documentclass[10pt,english]{smfart}
\usepackage[T1]{fontenc}
\usepackage{lmodern}
\usepackage{amsmath,amssymb}
\usepackage{booktabs}
\usepackage{tabularx}
\usepackage{smfthm}
\IfFileExists{smfhyperref.sty}{%
  \usepackage[hidelinks,bookmarksnumbered,bookmarksdepth=2]{hyperref}
  \hypersetup{
    pdftitle={The dimension growth conjecture in degree three},
    pdfauthor={Junbin Huang and Chunhui Liu}
  }
}{}
\NumberTheoremsIn{section}
\newcommand{\PP}{\mathbb P}
\newcommand{\AAff}{\mathbb A}
\newcommand{\OK}{\mathcal O_K}
\newcommand{\Nm}{\mathrm N}
\newcommand{\kkbar}{\overline K}
\newcommand{\boxK}{\mathcal B_K}

\newcommand{\Aff}{\mathbb A}
\newcommand{\FF}{\mathbb F}
\newcommand{\QQ}{\mathbb Q}
\newcommand{\eps}{\varepsilon}
\newcommand{\Sing}{\operatorname{Sing}}
\newcommand{\rk}{\operatorname{rk}}
\newcommand{\dd}{\mathfrak d_K}

\title{The dimension growth conjecture in degree three}
\alttitle{La conjecture de croissance en dimension dans le cas cubique}
\author{Junbin Huang}
\address{Alpha Squared Labs\\100080 Beijing\\P. R. China}
\email{jbh@alum.mit.edu}
\author{Chunhui Liu}
\address{Institute for Advanced Study in Mathematics\\
Harbin Institute of Technology\\150001 Harbin\\P. R. China}
\email{chunhui.liu@hit.edu.cn}
\date{\today}

\begin{document}
\def\smfbyname{}

\begin{abstract}
In this article, we prove the dimension growth conjecture in degree three over a number field, thus settling the conjecture proposed by Heath-Brown and Serre. Moreover, we give a uniform bound without an epsilon factor in degrees greater than three, and give an example to show that the epsilon factor cannot be removed in degree two.
\end{abstract}
\begin{altabstract}
Dans cet article, on d\'emontre la conjecture de croissance par rapport \`a la dimension en degr\'e trois sur un corps de nombres, ce qui donne une r\'eponse compl\`ete \`a la conjecture propos\'ee par Heath-Brown et Serre. Par ailleurs, on \'etablit une borne uniforme — sans facteur epsilon, si le degr\'e est sup\'erieur \`a trois — et on pr\'esente un exemple montrant que, pour le degr\'e deux, le facteur epsilon ne peut \^etre supprim\'e.
\end{altabstract}
\begingroup
\renewcommand{\smfandname}{and}
\maketitle
\endgroup
\subsection*{Statement on AI assistance.}
The proof presented in this paper was developed with the assistance of ChatGPT 6.2. The main results of this paper have been formally verified in Lean~4; the corresponding source files are available at \url{https://github.com/alpha-squared-labs/Lean-Dimension-Growth}.

This version is not intended for submission to a mathematical journal.
\tableofcontents

\section{Introduction}\label{sec:introduction}
\subsection{The counting problem}\label{subsec:heights}
Let $K$ be a number field of degree $k$ over $\QQ$. By
Northcott's theorem the set of $K$-points of bounded height in
$\PP^N$ is finite \cite[Theorem~B.2.3]{Hindry}. For a point
$x=[x_0:\cdots:x_N]$ its relative height is
\[
 H_K(x)=\prod_{v\in M_K}\max_i|x_i|_v^{[K_v:\QQ_w]}
       =H_{\rm abs}(x)^k .
\]
Here $M_K$ denotes the set of places of $K$. For $v\in M_K$
above a place $w$ of $\QQ$, the absolute value $|\cdot|_v$
extends the usual one at $w$, with $|p|_p=p^{-1}$. The product
formula makes $H_K(x)$ independent of the choice of homogeneous
representative of $x$.

For instance, over $\QQ$ one may take relatively prime integral
coordinates. The height is then the largest of their absolute
values.

Let $X\subset\PP^N_K$ be an integral closed subvariety. Denote
by $d$ its dimension and by $\delta$ its degree in this embedding.
For $B\ge2$ we write
\begin{equation}\label{eq:counting-function}
 X(K)_{\le B}=\{x\in X(K):H_K(x)\le B\},\qquad
 N_K(X,B)=N_X(B)=\# X(K)_{\le B}.
\end{equation}
For fixed $X$, the function $B\mapsto N_K(X,B)$ is bounded
if and only if $X(K)$ is finite. When $X(K)$ is infinite, one
can ask how fast this function grows.

We shall allow $X$ to vary as well. For fixed $K$, $N$ and
$\delta$, is the quotient
\[
                          \frac{N_K(X,B)}{B^{\dim X}}
\]
bounded as $B$ ranges over $[2,\infty)$ and $X$ ranges over all
integral closed subvarieties of degree $\delta$ in $\PP^N_K$?
In particular the equations defining $X$ may depend on $B$.

\subsection{Uniform dimension growth}
For a line the quotient grows linearly with $B$. We shall see
that it is bounded in every degree at least three. Degree two
requires a separate discussion.
\begin{theo}\label{thm:complete}
Let $K$ be a number field and let $N\ge1$ and $\delta\ge2$
be integers. For every integral closed subvariety $X$ of degree
$\delta$ in $\PP^N_K$ and every $B\ge2$ one has
\[
 N_K(X,B)\le
 \begin{cases}
 C(K,N,\delta) B^{\dim X} & \text{if }\delta\ge3,\\
 C(K,N,2,\varepsilon) B^{\dim X+\varepsilon}
                              & \text{if }\delta=2,
 \end{cases}
\]
where in the second estimate $\varepsilon$ is any positive
real number. The constants are independent of $X$ and $B$.
\end{theo}

We require $X$ to be integral over $K$. We include the points
of its singular locus and all those on the linear spaces contained
in $X$. Already one such space can account for the exponent $d$.
Indeed, for $d\ge2$ and $\delta\ge3$, the integral hypersurface
\[
             x_0^{\delta-1}x_2+x_1^{\delta-1}x_3=0
                   \quad\text{in }\PP^{d+1}_K
\]
contains the $(d-1)$-plane $x_0=x_1=0$, which contributes
$\gg_{K,d} B^d$ points by Lemma~\ref{lem:height-annuli}.
For a curve, Corollary~\ref{cor:remaining-cubics} gives the
stronger estimate $N_K(X,B)\ll_{K,N,\delta}B^{2/\delta}$
when $\delta\ge3$.

In degree two the quotient above can be unbounded even for
a fixed smooth surface. For the split quadric
$Q=\{x_0x_3=x_1x_2\}\subset\PP^3_K$ we show that
\[
                     N_K(Q,B)\asymp_K B^2\log B .
\]
Under the isomorphism $Q\simeq\PP^1\times\PP^1$ the height of
a point is the product of the heights of its two projections.
If the first height is of order $T$, the second may be of
order $B/T$. The number of pairs in such a range is of order
$T^2(B/T)^2=B^2$. In Proposition~\ref{prop:split-quadric} we
exhibit $\gg\log B$ disjoint ranges with this property.

\subsection{From individual varieties to uniform estimates}
Serre asked about dimension growth for a fixed nonlinear variety
over a number field \cite[p.~178]{Serre1997}. In passing to a
family one can ask first for a bound independent of the coefficients
of the equations, and then for its dependence on the degree.
In Theorem~\ref{thm:complete} we fix the degree. This allows us,
for example, to use a uniform estimate for curves of a given
degree without requiring polynomial dependence on that degree.

\subsubsection{}
How did estimates on curves lead to uniform bounds in higher dimension?
Over $\QQ$ Bombieri and Pila bounded the integer points on a plane curve
of degree $\delta$ in a box of side $B$ by
$O_{\delta,\varepsilon}(B^{1/\delta+\varepsilon})$, assuming absolute
irreducibility \cite[Theorem~5]{Bombieri_Pila}. Pila extended this to an
irreducible affine variety of dimension $m$ and degree $\delta$, with exponent $m-1+1/\delta+\varepsilon$
\cite[Theorem~A]{Pila95}.

Heath-Brown compared the absolute value of an evaluation
determinant with its divisibility at a prime. Over $\QQ$ he
obtained the exponent $2/\delta+\varepsilon$ for irreducible
projective plane curves and the exponent $d+\varepsilon$ for
quadrics of rank at least three and for geometrically integral
surfaces of degree at least two in $\PP^3$
\cite[Theorems~2, 3 and~9]{Heath-Brown}. Broberg extended the
projective curve estimate to a fixed number field, with exponent
$2/\delta+\varepsilon$ in relative height \cite[Corollary~1]{Broberg04}.

For hypersurfaces in five variables over $\QQ$, Browning and
Heath-Brown proved the uniform bound with exponent $d+\varepsilon$,
in particular for cubic threefolds \cite[Theorem~3]{Browning_Heath05}.
For smooth hypersurfaces they proved dimension growth in degrees at
least five \cite[Theorem~1]{Browning_Heath06I} and settled the remaining
cubic and quartic cases \cite[Theorem~1 and its corollary]{Browning_Heath06II}.

Browning, Heath-Brown and
Salberger formulated the uniform projective conjecture, reduced it to an
affine hypersurface estimate and proved it in degrees at least six
\cite[Conjecture~2, Theorem~3 and Corollary~2]{Bro_HeathB_Salb}.

\subsubsection{}
Which estimates distinguish a fixed cubic from a family of cubics?
Salberger bounded the number of rational points off the lines on a projective
surface \cite[p.~805]{Salberger2008}. He used heights on the Hilbert scheme
to estimate the contribution from conics, as Liu explains \cite[\S1.1.3]{liu}.

For geometrically integral projective cubics over $\QQ$, Salberger's uniform estimate has exponent
$d+1/7+\varepsilon$ \cite[Corollary~16.4]{Salberger2015}. Bonolis, Pierce
and Woo give the affine bound in \S3.2, (3.9)--(3.10), and its projective
consequence just after Theorem~3.16 in \S3.3 \cite{BonolisPierceWooSurvey}.

Salberger's global determinant method combines divisibility at
several primes to bound the degree of an auxiliary hypersurface
through the points of bounded height. Over $\QQ$ it gives the
exponent $d+\varepsilon$ for each fixed integral variety of
degree at least two. In degrees at least four the estimate is
uniform in the variety \cite[Theorems~0.1 and~0.3]{Salberger_preprint2013}.

Walsh removed the $B^\varepsilon$ loss in the projective plane-curve
estimate over $\QQ$ \cite[Theorem~1.1]{Walsh_2015}. Castryck, Cluckers,
Dittmann and Nguyen obtained polynomial dependence on the degree, with
exponent exactly $d$ in degree at least five over $\QQ$
\cite[Theorem~1]{CCDN2020}. Binyamini, Cluckers and Novikov obtained
quadratic dependence on the degree for projective curves over $\QQ$, up to
a power of the logarithm \cite[Theorem~1]{BCN2024}.

\subsubsection{}
How does the height of the equation enter the argument over a number field?
Chen applied slope inequalities to evaluation maps on Hermitian
lattices over the ring of integers $\OK$ of $K$ \cite[\S2.3]{Chen1}.
For a given degree bound, he estimated the number of hypersurfaces
needed to cover the smooth points of bounded height
\cite[Theorem~A]{Chen2}. Liu gave an
Arakelov formulation of the global determinant construction and retained
the height of the original equation in the covering estimate
\cite[Theorem~5.4]{Liu2022d}.

Paredes and Sasyk proved uniform estimates for curves over global
fields and dimension growth in degrees at least four
\cite[Theorems~1.8 and~1.11]{ParedesSasyk2022}. We use the numbering of
their author version, arXiv:2101.12174v4, throughout.

Binyamini, Cluckers and Kato obtained quadratic dependence on
the degree for hypersurfaces over global fields. For a cubic
hypersurface $Y$ of dimension $d$, their estimate
\cite[Theorem~4, (6)]{BCK2025} reads, in our normalization,
\[
 N_K(Y,B)\le c_{K,d}B^{d-1+2/\sqrt3}(\log(3B))^{\kappa_{d+1}} .
\]
We recall the change of height in \S\ref{sec:estimates}. In
degrees at least four, Dehennin's projection argument gives
quadratic dependence on the degree in arbitrary codimension
over the same fields \cite[Theorem~4.3]{Dehennin2026}.

For an irreducible affine cubic surface over $\QQ$, Cluckers, Dèbes,
Hendel, Nguyen and Vermeulen obtain $O(B^{2/\sqrt3}(\log B)^e)$ in the
integer box if the leading cubic has no rational linear factor and the
surface is not cylindrical over a curve \cite[Theorem~1.5]{CDHNV2023}.

Here cylindrical means that the surface is the inverse image of a plane
curve under a rational linear projection onto the plane. For a cubic,
every nontrivial factorization of the leading form over $\QQ$ has a linear factor.
Thus the condition on the leading form is the $2$-irreducibility in
that theorem. The exponent $e$ depends only on the number of coordinates.

Liu counts the points on conic components of an auxiliary intersection
on a geometrically integral non-ruled cubic surface over $K$. If the section
at infinity is geometrically integral, he obtains $O_{K,\varepsilon}
(B^{1/\sqrt3+\varepsilon})$ integral points on those components, with
Euclidean norm at most $B^{1/k}$ at each embedding
\cite[Theorem~1.2 and Corollary~8.10]{liu}.
The higher-degree components of the same intersection must still be
estimated to count all its points.

\subsection{Short sections and singular components}

Where can a logarithm enter the proof? Even if for each
$\varepsilon>0$ we have a bound $C_\varepsilon B^{d+\varepsilon}$,
we know nothing from this estimate alone about the behaviour of
$C_\varepsilon$ as $\varepsilon$ tends to zero. The split quadric
illustrates a difficulty that arises when we sum over height
intervals. If each interval contributes a term of order $B^d$,
we must still account for the number of intervals.
\subsubsection{}
How many times do we count a given line? Let $U$ be the vector
plane defining the line and $J_U$ its Pl\"ucker height. The
line contributes $O_K(1+B^2/J_U)$ points. The product of the
relative lengths of two generators realizing the successive
minima is comparable to $J_U$. When the second length
is large compared with the first, one can add many multiples
of the first generator to the second. Dividing by the number
of these choices gives a convergent sum over their ratio.
Lemma~\ref{lem:all-shears} makes the same calculation for
arbitrary rank. For the shortest lines on a cubic threefold
we also use the count on the same threefold at a smaller
height. Choosing the upper bound for the line heights suitably,
we make the coefficient of the induction hypothesis at most
one half.

The same height occurs in projection from a vertex. If we
divide out a one-dimensional vertex subspace of height $J$,
the product of the widths of a quotient box increases
by a factor of order $J$. A fibre contains $O(B/J)$ integral
representatives when the direction is short. To cancel $J$
one needs an estimate for unequal widths with the same exponent
as in a box of equal widths. In Lemma~\ref{lem:exact-box} we
divide the three narrowest coordinates simultaneously at one
finite place. The sum over the common valuation is geometric.

\subsubsection{}
What replaces the sum over lines for a cubic in higher dimension?
We count pairs of points on the affine cone. For a fixed difference
$h$ their equations are $F(x)=F(x+h)=0$. The highest homogeneous
part of the difference of these two equations is $D_hF(x)$
when $h$ lies outside the vertex. The span of a maximal geometric component
of the singular locus determines the systems of quadrics which
occur. We first make this distinction over an algebraic closure.
The displacements and the dual frequencies to be counted remain
in the original lattices. Their joint codimensions occur
in~\eqref{eq:budget}. When a congruence admits too many
displacements for the estimate obtained by averaging over
primes, we average in a smaller box and then count translates
of that box in the original space. The rank of their span is
relevant here, as in Lemma~\ref{lem:quad-shift-prime}.

\subsubsection{}
How many of the conics on a quartic surface can have small
height? An auxiliary intersection has degree $O(B^{3/4})$,
and a single conic can contain $\asymp B$ points. We compare
the Chow height of each conic with the height of its plane.
On a general surface section we also show that every curve
parametrizing conics in Chow coordinates has degree at least
four. The geometric argument transforms conics through a smooth
point into lines on a quintic. When we sum over the sections,
we retain the negative power of the height of the restricted
equation in the bound for the auxiliary degree.

\begin{rema}\label{rem:main-coefficient}
The dependence on the embedding can be read from
\eqref{eq:transfer-constant}. A projection of height multiplier
$A$ and degree of the fibres at most $\delta$ multiplies the
hypersurface coefficient by at most $\delta A^d$ for $\delta\ge3$.
The recursion for cubics is given in
Remark~\ref{rem:induction-coefficients}. The prime thresholds and
cohomological ranks in Remarks~\ref{rem:prime-constant}
and~\ref{rem:betti-cost} enter these coefficients.
\end{rema}

Part~\ref{part:preliminaries} fixes the height conventions and
reduces the problem to hypersurfaces. Part~\ref{part:low-cubics}
treats cubics through dimension seven. Part~\ref{part:high-cubics}
begins with dimension eight and completes the induction for cubics.
Part~\ref{part:quartics} treats quartics, explains the distinction
between the degrees and concludes the proof in the original
embedding.

\part{Preliminaries}\label{part:preliminaries}

The reduction to hypersurfaces involves two constants. A
projection may increase the height of a point by a factor $A$,
and several points may have the same image. We first fix our
height conventions and recall the estimates used on the image.
In Theorem~\ref{thm:bounded-projection} we bound $A$ independently
of the variety and the number of points in a geometric fibre
by the degree of the variety.

\section{Heights, integral representatives and lattices}\label{sec:heights-lattices}

\subsection{The points of bounded height}
We retain the number field $K$ of degree $k$ over $\QQ$ and
fix an algebraic closure $\kkbar$. We shall use two descriptions
of a point of bounded height, first by its local coordinates,
then by a single integral representative.

\subsubsection{}
What is fixed by the choice of a projective embedding?
By a variety over $K$ we mean a reduced separated scheme of
finite type over $K$. Such a variety is integral if it is
nonempty and irreducible.

The affine space $\AAff^n_K$ has coordinate ring $K[x_1,\ldots,x_n]$.
In $\PP^N_K$ the coordinates of a point over an extension $L/K$ are
nonzero tuples in $L^{N+1}$ modulo common multiplication by $L^\times$.
A closed embedding specifies an ideal of equations, homogeneous in the
projective case. The common zeros in $L$ are the points of
$X(L)=\operatorname{Hom}_K(\operatorname{Spec}L,X)$.

We write $X_L=X\times_K L$. A geometric point here has coordinates in
$\kkbar$. Its conjugates give the geometric points above one closed point,
whose residue field is a finite extension of $K$. A $K$-point is a closed
point with residue field $K$. Geometric integrality means that $X_{\kkbar}$
is integral.

The dimension $d$ is the maximal length of a strict chain of irreducible
closed subsets. The codimension of an integral subvariety of an integral
variety is the difference of their dimensions. A curve has $d=1$, a
surface has $d=2$, and a hypersurface is cut out by one nonconstant
equation in codimension one. Pure dimension means that all irreducible
components have the same dimension.

At a geometric point $x$, let $\mathfrak m_x$ be the maximal ideal of the
local ring of functions regular near $x$ on $X_{\kkbar}$. The Zariski tangent
space is the dual of $\mathfrak m_x/\mathfrak m_x^2$. Smoothness means
that its dimension equals that of the local ring. The singular locus is
the closed set where this equality fails. Our curves may be singular.

For a pure $d$-dimensional $X\subset\PP^N_K$, its degree $\delta$ is the
length of the intersection of $X_{\kkbar}$ with a general linear subspace
of codimension $d$. Here \emph{general} means in a dense Zariski open subset
of the parameter space. Zariski closed sets are given by polynomial
equations, and open sets are their complements.

An intersection uses the sum of the two defining ideals. In a smooth
ambient space two pure-dimensional varieties meet properly if each
component of their intersection has codimension equal to the sum of
their codimensions. Length in
dimension zero over $\kkbar$ is the sum of the vector-space dimensions of
the local rings, so multiplicities are included. For an integral
zero-dimensional variety over $K$, the degree is its residue-field degree.

\subsubsection{}
How does a local choice of absolute value affect the exponent of $B$?
A place $v$ is an equivalence class of absolute values on $K$. Write
$K_v$ for the completion, $M_K$ for the set of places, and
$n_v=[K_v:\mathbb Q_w]$ for $v$ above the place $w$ of $\mathbb Q$.

At infinity take the usual modulus, counting each complex conjugate pair
once with $n_v=2$ and each real place with $n_v=1$. At $v\mid p$ take
$|p|_v=p^{-1}$. The product formula is
$\prod_{v\in M_K}|a|_v^{n_v}=1$ for $a\in K^\times$.
For $\mathbf x=(x_0,\ldots,x_N)\ne0$ put $\|\mathbf x\|_v=\max_i|x_i|_v$.
Our heights are
\begin{equation}\label{eq:relative-height}
 H_K([\mathbf x])=\prod_{v\in M_K}\|\mathbf x\|_v^{n_v},\qquad
 H_{\rm abs}=H_K^{1/k},\qquad h_{\rm abs}=\log H_{\rm abs}.
\end{equation}

The product formula accounts for the invariance under scaling.
If $L/K$ is finite, summing the local degrees over the places
of $L$ above each $v$ gives $H_L(P)=H_K(P)^{[L:K]}$ for
$P\in\PP^N(K)$. Thus $H_{\rm abs}$ is independent of the field
of definition. In particular, a bound $B$ on $H_K$ corresponds
to a bound $B^{1/k}$ on $H_{\rm abs}$.

Write $N_K(X,B)=N_X(B)$ as in~\eqref{eq:counting-function}. Northcott's
theorem gives finiteness in fixed projective space when the absolute
height and the field degree of a point over $\mathbb Q$ are both bounded
\cite[Theorem~B.2.3]{Hindry}. In degree at least three we shall prove
\begin{equation}\label{eq:dimension-growth}
 N_K(X,B)\le C(K,N,\delta)B^d\qquad(\delta\ge3,\ B\ge2)
\end{equation}
for every integral $X$ of dimension $d$ and degree $\delta$ in $\PP^N_K$.

When we write $f\ll_\lambda g$ or $f=O_\lambda(g)$ for $g\ge0$,
we mean $|f|\le Cg$ throughout the stated range with $C$ depending
only on the indicated parameters $\lambda$. For positive functions
$f\asymp_\lambda g$ means $f\ll_\lambda g$ and $g\ll_\lambda f$.
Unless otherwise specified the implied constants may depend on $K$,
the ambient dimension and the fixed degree. In particular, they are
independent of the coefficients of the equations.

\subsection{From projective points to a product of finite sets}
How large a box of algebraic integers suffices for the homogeneous
coordinates of all the points in~\eqref{eq:counting-function}?
The finite places determine a coordinate ideal. Units allow us to
redistribute the remaining size among the infinite places.

\subsubsection{}
Which part of the height is determined by the coordinate ideal?
Let $\OK$ be the ring of elements of $K$ integral over $\mathbb Z$.
A nonzero fractional ideal is a nonzero finitely generated $\OK$-submodule
of $K$. Ideals differing by a principal factor $(a)=a\OK$,
$a\in K^\times$, represent the same ideal class.

For a nonzero integral ideal $\mathfrak a$ set
$\Nm\mathfrak a=\#(\OK/\mathfrak a)$, and extend multiplicatively to
fractional ideals. Write $\operatorname{ord}_{\mathfrak p}$ for the
exponent of the prime ideal $\mathfrak p$ in ideal factorization.
The field norm $N_{K/\mathbb Q}(a)$ and trace $\operatorname{Tr}_{K/\mathbb Q}(a)$
are the product and sum of the conjugates over all embeddings, respectively.
Thus $\Nm(a)=|N_{K/\mathbb Q}(a)|$ for $a\ne0$.

For $\mathfrak a(\mathbf x)=\sum_i\OK x_i$ one has
$\|\mathbf x\|_v^{n_v}=(\Nm\mathfrak p)^{-\operatorname{ord}_{\mathfrak p}\mathfrak a(\mathbf x)}$
at the place of $\mathfrak p$. In each class of the finite ideal class
group choose an integral ideal of least norm. Write $\mathcal A$ for
the resulting set. Scaling $\mathbf x$ puts $\mathfrak a(\mathbf x)$
in $\mathcal A$.

\subsubsection{}
How small can the largest coordinate be made at every infinite place?
Let $r_1,r_2$ be the numbers of real places and complex pairs, respectively,
so $k=r_1+2r_2$. Choose fundamental units $\eta_1,\ldots,\eta_{r_1+r_2-1}$,
a basis of $\OK^\times$ modulo its finite group of roots of unity. Set
\begin{equation}\label{eq:balance-constant}
 \Gamma_K=\max_{\mathfrak a\in\mathcal A}(\Nm\mathfrak a)^{1/k}
   \exp\!\left(\tfrac12\max_{v\mid\infty}\sum_j|\log|\eta_j|_v|\right).
\end{equation}

\begin{lemm}\label{lem:balance}
Every $P$ with $H_K(P)\le B$ has an integral representative with coordinate
ideal in $\mathcal A$ and $\|\mathbf x\|_v\le\Gamma_K B^{1/k}$ at each
$v\mid\infty$.
\end{lemm}
\begin{proof}
For a representative of ideal $\mathfrak a\in\mathcal A$, the weighted
sum of the $\log\|\mathbf x\|_v$ at infinity is
$\log(\Nm\mathfrak a\,H_K(P))$. Subtract its mean
$k^{-1}\log(\Nm\mathfrak a\,H_K(P))$ from each coordinate.

By Dirichlet's unit theorem the vectors $(\log|\eta_j|_v)_v$
form a basis of the real hyperplane of weighted sum zero. Write
the resulting vector in this basis and round its coefficients
to the nearest integers $m_j$. Multiplying $\mathbf x$ by
$\prod_j\eta_j^{-m_j}$ leaves an error at $v$ bounded by the
half-sum in~\eqref{eq:balance-constant}. This is the choice of scale in
\cite[Proposition~2.2 and its proof]{ParedesSasyk2022}.
\end{proof}

The Minkowski embedding places $\OK$ in the real vector space
$K_{\mathbb R}=K\otimes_{\mathbb Q}\mathbb R
=\mathbb R^{r_1}\times\mathbb C^{r_2}$. Write
$\boxK(T)=\{a\in\OK:\max_{v\mid\infty}|a|_v\le T^{1/k}\}$.
Thus $T$ is the relative width and $T^{1/k}$ is the radius.
For $Z\subset\AAff^n_K$ put $n_K(Z,T)=\#(Z(K)\cap\boxK(T)^n)$.

We also allow translates of these boxes and different widths
in different coordinates. The homogeneous ideal of $X$ defines
its affine cone in $\AAff^{N+1}$. The map $\mathbf x\mapsto
[\mathbf x]$ sends each nonzero vector of the cone to $X$.
By Lemma~\ref{lem:balance} we may choose one lift of every
point of $X(K)_{\le B}$ in $\boxK(\Gamma_K^k B)^{N+1}$.

\subsubsection{}
How many points of an algebraic set can lie in such a box?
We shall also use products of unequal finite coordinate sets. For a
reduced algebraic set, its total degree means the sum of the degrees of
the geometric irreducible components, taken in their projective closures.

\begin{lemm}\label{lem:grid}
An archimedean ball of radius $R$ for the maximum norm in $K_{\mathbb R}$
contains at most $(1+2R)^k$ elements of $\OK$, for every centre. Let
$Z\subset\AAff^n$ over an algebraically closed field have dimension $e$
and total degree $D$. If the nonempty coordinate sets have sizes
$L_1\ge\cdots\ge L_n$ after reordering, their product meets $Z$ in at
most $D L_1\cdots L_e$ points.
\end{lemm}
\begin{proof}
The difference of two distinct integers has absolute field norm at least
one. The open balls of radius $1/2$ about them are disjoint and lie in
the ball of radius $R+1/2$. Real volume scales as the $k$-th power.

Sum over the components. A zero-dimensional component is one geometric
point. On any component of positive dimension $j$, slice at the values
of a nonconstant coordinate $i$. Each slice has dimension at most $j-1$
and total degree at most the degree of the component, by the hyperplane
case of B\'ezout's theorem \cite[\S8.4, p.~144]{Fulton}.

Induction multiplies $L_i$ by the largest $j-1$ remaining sizes. Their
product is at most $L_1\cdots L_j$, which is at most $L_1\cdots L_e$.
\end{proof}

\subsection{Linear spaces and their lattices}
How does the height of a linear space enter a point count on it?
Let $U\subset K^n$ have vector-space dimension $1\le r\le n$. Its projectivization
is a linear space of dimension $r-1$, and its integral vectors form the
lattice $\Lambda_U=U\cap\OK^n$.

\subsubsection{}
Which volume measures the arithmetic size of $U$?
The Grassmannian $\operatorname{Gr}(r,n)$ parametrizes the $r$-dimensional
subspaces. For a basis $u_1,\ldots,u_r$ write $u=u_1\wedge\cdots\wedge u_r$.
Its coordinates are the maximal minors of the matrix of basis columns.
Their projective class is independent of the basis.

These are the Pl\"ucker coordinates. Their image consists of the classes
of decomposable exterior vectors, cut out by the Pl\"ucker relations.
Set $J_U=H_K([u])$. The annihilator of $U$ in the dual space has the
same height, since its coordinates are complementary signed minors.

A lattice in its real span is a discrete subgroup generated by a real
basis. Its covolume is the volume of a fundamental parallelepiped. Use
ordinary Euclidean measure at the real places and ordinary area on each
complex coordinate. Put $v_K=2^{-r_2}\sqrt{|\operatorname{disc}K|}$,
where the discriminant is the determinant of the trace pairing on a
$\mathbb Z$-basis of $\OK$. The determinant of the embedding matrix
on this basis gives $\operatorname{covol}(\OK)=v_K$, with a factor
$1/2$ for each complex pair in real coordinates.

\begin{lemm}\label{lem:covolume}
In the induced Euclidean metric one has
\[
 v_K^r J_U\ \le\ \operatorname{covol}(\Lambda_U)\
       \le\ v_K^r\binom nr^{k/2}J_U .
\]
\end{lemm}
\begin{proof}
Choose a $K$-basis of $U$ consisting of integral columns,
and let $\mathfrak b$ be the ideal generated by their maximal
minors. Their $\OK$-span has covolume
$v_K^r\prod_{v\mid\infty}\|u\|_{2,v}^{n_v}$ by the Gram determinant
at each embedding. At a complex place the real Jacobian is the square
of the Hermitian volume factor.

The saturation of this span is $\Lambda_U$, obtained by allowing
division by nonzero elements of $\OK$ while staying in $\OK^n$. Locally
diagonalizing the basis matrix over each discrete valuation ring shows
that the index, the number of cosets, is $\Nm\mathfrak b$. Divide by
this index and compare the Euclidean and maximum norms on the
$\binom nr$ minors in~\eqref{eq:relative-height}.
\end{proof}

The covolume alone does not tell us whether the integral
vectors in a given box span $U$. For instance, in $\QQ^3$
the plane generated by $(1,0,0)$ and $(0,1,M)$, with $M>1$
an integer, contains only multiples of $(1,0,0)$ in the
integral box of radius strictly less than $M$.

For $1\le i\le r$ let $\lambda_i$ be the least common
archimedean radius of a box containing $i$ vectors of
$\Lambda_U$ independent over $K$. We call $\lambda_i^k$
the $i$-th relative minimum. Thus in a box of relative width
$T$ the span has dimension $\#\{i:\lambda_i^k\le T\}$ over $K$.

The image of $\OK^n$ in $K^n/U$ is the quotient lattice. At
each infinite place the quotient norm of a class is the Euclidean
distance of any representative to $U_v=U\otimes_K K_v$. Each
nonempty fibre on integral vectors is a coset of $\Lambda_U$.

\subsubsection{}
How short a normal vector can be chosen for a hyperplane through a given
point? Put $V_j=\pi^{j/2}/\Gamma(1+j/2)$, the volume of the Euclidean
unit ball in real dimension $j$. A small lattice vector in the
annihilator of the point supplies the required equation.

\begin{coro}\label{cor:short-normal}
For $1\le r\le n$ one has
\[
 \lambda_1^k\le 2^k\left(\frac{v_K^r\binom nr^{k/2}J_U}{V_{kr}}\right)^{1/r}.
\]
In particular, for $P=[x]\in\PP^{n-1}(K)$ with $n\ge2$ this bounds the
height of an integral hyperplane equation $a\cdot x=0$ on taking
$r=n-1$ and $J_U=H_K(P)$.
\end{coro}
\begin{proof}
A Euclidean ball of volume greater than $\operatorname{covol}(\Lambda_U)$
contains two distinct points with the same image modulo $\Lambda_U$,
by integrating its translates over a fundamental domain. Their difference
has archimedean maximum norm at most the diameter. Decrease the volume
to the covolume and use discreteness and Lemma~\ref{lem:covolume}.

For $U=\{a:a\cdot x=0\}$ use the complementary minors of $x$.
At all finite places an integral normal has maximum norm at most one,
so its projective height is at most its archimedean radius to the power $k$.
\end{proof}

\subsubsection{}
How many points can a single line contribute when its height varies?
Fix an integral basis $\omega_1,\ldots,\omega_k$ of $\OK$ and put
$W=\max(1,\max_{v\mid\infty,i}|\omega_i|_v)$. If a box represents two
distinct points of the line, these points supply a full-rank sublattice.

\begin{coro}\label{cor:line}
For a $K$-line $\PP(U)\subset\PP^{n-1}$ and $B\ge2$ one has
\[
 N_K(\PP(U),B)\le 1+
 \frac{\bigl(2\sqrt{nk}\,(1+2kW)\Gamma_K\bigr)^{2k}}{v_K^2}
 \frac{B^2}{J_U}.
\]
\end{coro}
\begin{proof}
Put $R=\Gamma_K B^{1/k}$. If there are two independent representatives
$x,y$ in the box, the $2k$ vectors $\omega_i x,\omega_i y$ generate
a sublattice of finite index. Their Euclidean lengths are at most
$\sqrt{nk}\,WR$, so its fundamental parallelepiped has diameter at most
$2k\sqrt{nk}\,WR$.

In each coset the translates based at the points counted have disjoint
interiors. They fit in a ball of radius $\sqrt{nk}(1+2kW)R$ in real
dimension $2k$. Bound its volume by that of the circumscribed cube and
sum over the cosets. The index cancels from the covolume, to which
Lemma~\ref{lem:covolume} applies. A box spanning at most one $K$-direction
gives at most one projective point.
\end{proof}

\section{Counting estimates and auxiliary equations}\label{sec:estimates}

\subsection{Curve and hypersurface estimates}
Why use a curve estimate with a logarithmic factor? The degrees
of the curves cut out by an auxiliary equation may grow with $B$.
We shall need a bound in which the dependence on these degrees
is explicit. We use the number field case of the estimates of
Binyamini, Cluckers and Kato over global fields.

\subsubsection{}
Which parameter in those estimates corresponds to our relative height?
Their projective bound uses $H_{\rm abs}$, whereas their affine bound
uses the set $\boxK(T)$ in each integral coordinate. Put
$L(B)=\log(3B)$ and let $m\ge2$ be the ambient dimension.

\begin{prop}\label{prop:bck}
For $B,T\ge2$, an integral projective curve $C\subset\PP^m_K$ of
degree $b\ge1$ and an integral affine curve $C'\subset\AAff^m_K$
of degree $b'\ge2$ satisfy
\begin{align}
 N_K(C,B)&\le c_1\,3^{2k/b}b^2 B^{2/b} L(B)^{12},
       \label{eq:bck-curve}\\
 n_K(C',T)&\le c_a\,4^{1/b'}(b')^2 T^{1/b'}(\log(4T))^{\kappa_a}.
       \label{eq:bck-affine}
\end{align}
For an integral hypersurface $Y\subset\PP^m_K$ put $d=m-1$. Then
\begin{align}
 N_K(Y,B)&\le c_4\,3^{kd}\delta^2 B^d L(B)^{\kappa_m}
                  &&(\delta=\deg Y\ge4),\label{eq:bck-high}\\
 N_K(Y,B)&\le c_4\,3^{k\gamma}B^\gamma L(B)^{\kappa_m},
 \qquad \gamma=d-1+2/\sqrt3 &&(\deg Y=3).\label{eq:bck-cubic}
\end{align}
\end{prop}
\begin{proof}
Take $H=3B^{1/k}>2$ in \cite[Theorems~1 and~4, (2), (5)--(6)]{BCK2025}
and use $\log H\le L(B)$. For the affine case take the integer
$H=\lceil 3T\rceil\le4T$ in \cite[(27)--(28), Corollary~12, (36)]{BCK2025}.
The inclusion $\boxK(T)\subseteq\boxK(H)$ gives~\eqref{eq:bck-affine}.
A curve in $\PP^1$ can be counted in $\PP^2$ by adjoining a zero coordinate.
\end{proof}

\begin{rema}\label{rem:bck}
The constants $c_1,c_a,c_4$ depend only on $K,m$. In the
projective curve estimate the power of the logarithm is $12$.
The exponent $\kappa_a$ is absolute and $\kappa_m$ depends
only on $m$. The cited results leave their numerical values
and those of the constants unspecified.
They enter the curve, affine slice and higher-degree bounds through
\eqref{eq:bck-curve}--\eqref{eq:bck-cubic}, respectively.

The formal proof over a fixed number field uses bounded projection,
interpolation in residue classes and determinant estimates. Its
hypersurface logarithmic exponent may depend on both $K$ and $m$.
The following absorption applies for each such pair.

For $c\ge1$, $a,\eta>0$ and $B\ge1$ we use the explicit absorption
\begin{equation}\label{eq:absorb-log}
 (\log(cB))^a\le c^\eta\bigl(a/(\mathrm e\eta)\bigr)^a B^\eta.
\end{equation}
Indeed $u^a e^{-\eta u}$ attains its maximum at $u=a/\eta$.
\end{rema}

\subsection{Evaluation determinants}
How can the points of bounded height be put on a second hypersurface?
Let $X=V(F)\subset\PP^{s+1}_K$ be a geometrically integral hypersurface
of degree $b$, and let $H_F=H_K([F])$ be the height of the vector of its
monomial coefficients. An auxiliary equation is a homogeneous polynomial
whose class modulo $F$ is nonzero and which vanishes at all the specified points.

\subsubsection{}
Which rank detects an auxiliary equation in degree $t$?
Let $S_t$ be the $K$-space of degree-$t$ forms in $n=s+2$ variables, with
its monomial basis. Put $D_t=\binom{t+n-1}{n-1}$ for $t\ge0$ and $S_t=0$,
$D_t=0$ for $t<0$. The Hilbert function, the dimension of the degree-$t$ part of
the coordinate ring, is $m_t=D_t-D_{t-b}$.

Choose one balanced vector $x_i$ per point and form the matrix
$E=(x_i^\alpha)_{i,|\alpha|=t}$. Its kernel contains $FS_{t-b}$.
There is an auxiliary equation precisely when $\operatorname{rank}E<m_t$.
Its intersection with $X$ has total degree at most $bt$ by B\'ezout.
This criterion also applies to rows selected by congruence conditions.

On an affine chart $x_0=1$ the corresponding space consists of polynomials
of total degree at most $t$. Homogenizing $g=\sum_{j=0}^b g_j$ gives
$\sum_j x_0^{b-j}g_j$, where $g_j$ has degree $j$ and $g_b\ne0$.
The section of its projective closure at infinity, $x_0=0$, has
equation $g_b=0$. Translation preserves $g_b$.

To compare the lower terms with $g_b$ in a box of relative
width $T$, we scale the variables by $T^{1/k}$ at infinity
and divide by $T^{b/k}$. This gives the weight $T^{(j-b)/k}$
for $g_j$. Denoting by $\mathfrak b(g)$ the fractional ideal
generated by the coefficients of $g$, we put
\begin{equation}\label{eq:weighted-height}
 M_T(g)=\frac{1}{\Nm\mathfrak b(g)}
  \prod_{v\mid\infty}\left(\max_{0\le j\le b}
         \|g_j\|_v T^{(j-b)/k}\right)^{n_v}.
\end{equation}
Here $\|g_j\|_v$ is the largest modulus of a coefficient. Both $H_F$ and
$M_T(g)$ are invariant under multiplying the equation by $K^\times$.

\subsubsection{}
Where does the inverse power of the coefficient height enter the
determinant bound? Take $t\ge b$, set $q=D_{t-b}$ and $m=m_t$, and
suppose $m$ rows are independent. For this row matrix $E$ let
$v_{\mathfrak p}^*(E)$ be the least valuation of its nonzero maximal minors.

\begin{lemm}\label{lem:global-minor}
If every representative has archimedean radius at most $R$, then
\[
 \prod_{\mathfrak p}(\Nm\mathfrak p)^{v_{\mathfrak p}^*(E)}
 \le D_t^{km/2}R^{ktm}\,2^{knbq}H_F^{-q}.
\]
\end{lemm}
\begin{proof}
Let $A$ be the matrix of multiplication by $F$ from $S_{t-b}$ into
$S_t$. Its columns span the kernel of $E$, so complementary maximal
minors of $E$ and $A$ agree up to sign and a common factor $c\in K^\times$,
with the minors of $E$ on the left. After dividing $F$ by a generator
of its coefficient ideal locally, its reduction is nonzero. Multiplication
by that reduction is injective, so some maximal minor is a local unit.

Consequently the left side is $|N_{K/\mathbb Q}(c)|(\Nm\mathfrak b(F))^q$.
At an infinite place the wedge norm of the rows of $E$ is at most
$(\sqrt{D_t}R^t)^m$ by Hadamard's inequality. Its ratio to the wedge
norm of the columns of $A$ is $|c|_v$.

For this last norm use the unit torus in $\mathbb C^n$, with product
probability measure $d\theta$. The monomials are orthonormal there.
Choose an orthonormal eigenbasis $h_j$ of $A^*A$. The Gram determinant
gives $\|\bigwedge A\|_2=\prod_j\|Fh_j\|_2$, and
$\sum_j|h_j|^2=q$ pointwise by change of orthonormal basis.

Apply Jensen's inequality with probability measure $|h_j|^2d\theta$
and multiply over $j$. This gives $\|\bigwedge A\|_2\ge M(F)^q$, where
$M(F)=\exp\int\log|F|\,d\theta$ is the Mahler measure at this embedding.
In one variable the coefficient bound $2^bM(F)$ follows by expanding
the product over the roots. Applying it in each variable and integrating
the logarithms gives $\|F\|_v\le2^{nb}M(F)$. Multiplication over the
infinite places gives the assertion.
\end{proof}

\subsubsection{}
How much divisibility comes from points with the same smooth reduction?
At a prime ideal $\mathfrak p$ let $\mathcal O_v$ be the completed
valuation ring, $\pi$ a generator of its maximal ideal, and
$\kappa=\mathcal O_v/\pi$ its residue field. A polynomial is locally
primitive if its coefficients are integral there and at least one is a unit.

Over $\mathcal O_v$, invertible row and column operations put a matrix
of rank $m$ in Smith normal form with nonzero diagonal entries
$\pi^{a_1},\ldots,\pi^{a_m}$, $0\le a_1\le\cdots\le a_m$.
Their exponents sum to the least valuation of the nonzero minors of
order $m$. Modulo $\pi^j$ the image has cardinality
$|\kappa|^{\sum_i\max(0,j-a_i)}$.

Each point has local projective coordinates with a unit entry. Reduction
of such a tuple defines its residue class. At a smooth point of a
hypersurface in an affine chart, a partial derivative of the local equation
is nonzero in the residue field. This Jacobian condition is equivalent
to the tangent space, the kernel of the differential, having dimension $s$.

\begin{lemm}\label{lem:local-minor}
For $s\ge1$, let $w_s(a)$ be the sum of the degrees of the first $a$
monomials in $s$ variables listed by increasing total degree, with
$w_s(0)=0$. Group rows of an integral evaluation matrix by smooth
residue point of a locally primitive hypersurface of dimension $s$.
If the retained groups have sizes $a_i$, every full row minor has
valuation at least $\sum_i w_s(a_i)$.
\end{lemm}
\begin{proof}
In a group divide homogeneous coordinates by a common chart coordinate
which is a unit after local normalization. About the first lifted point,
the $s$ free coordinates give parameters. The remaining coordinate is
a power series with integral coefficients by successive implicit
solution using the unit partial derivative. Parameter differences at
the other lifts belong to $\pi\mathcal O_v$.

Expand each row in the parameter monomials modulo any power of $\pi$.
In the exterior product of $a_i$ rows repeated monomials give zero, so
every term is divisible by $\pi^{w_s(a_i)}$. The exterior products
over the groups multiply these factors. Extra integral row scalings
and any omitted rows preserve the lower bound.
\end{proof}

There are $\binom{u+s}{s}$ monomials of degree at most $u$. Thus
$w_s(a)=\sum_{u\ge0}\max(0,a-\binom{u+s}{s})$. In particular a smooth
curve class contributes the exact lower exponent $w_1(a)=a(a-1)/2$.

\subsubsection{}
What degree does the global covering theorem give without prescribed
residue classes? We use the coefficient height $h=H_F$ and all
projective points of relative height at most $T$. The modulus in the
theorem of Paredes and Sasyk is the unit ideal.

\begin{prop}\label{prop:auxiliary}
Let $s\ge1$, $b\ge2$, $T\ge2$, and set
$\alpha=(s+1)/(s b^{1/s})$, $\beta=1/(s b^{1+1/s})$.
There is an auxiliary equation of degree at most
\begin{equation}\label{eq:ps-raw}
 C_{K,s,b}\{1+\log(2T)+T^\alpha h^{-\beta}(1+\log(2h))\}.
\end{equation}
For $\eta>0$ put
\[
 D_{s,b}(\eta)=1+\log 2+\frac{1}{\mathrm e\beta}
                       +\frac{\max(1,\alpha/\beta)}{\mathrm e\eta}.
\]
The degree is at most $C_{K,s,b}D_{s,b}(\eta)T^\eta(1+T^\alpha h^{-\beta})$.
\end{prop}
\begin{proof}
Apply \cite[Notation~5.1 and Theorem~5.2]{ParedesSasyk2022}, whose point
height is $H_K$. Write $z=T^\alpha h^{-\beta}$ and choose balanced
integral coefficients as in Lemma~\ref{lem:balance}. Their affine height,
the height of the tuple with $1$ adjoined, is at most $\Gamma_K^k h$.
This is the integral scaling of \cite[Remark~3.15]{ParedesSasyk2022}.

Let $c_{\rm cov},c_{\rm bad}$ be the coefficients in their Theorem~5.2 and
Lemma~3.23. At unit modulus the three surviving terms in the degree
bound, before multiplication by $c_{\rm cov}$, are
\[
 b^{4-1/s}\mathcal R(F)z,\qquad b^{1-1/s}\log T,\qquad 2b^{4-1/s}.
\]

Their bad-reduction factor $\mathcal R(F)$ is the product of
$(\Nm\mathfrak p)^{1/\Nm\mathfrak p}$ over the primes in their
Definition~3.18. With $c_2=\max_{\mathfrak a\in\mathcal A}\Nm\mathfrak a$
in their Proposition~2.2, these are the primes of norm greater than
$\max(27b^4,c_2)$ at which the reduced equation factors over the
algebraic closure of the residue field. Lemma~3.23 bounds the product by
$c_{\rm bad}\max\{1,b^{-2}\log(\Gamma_K^k h)\}$.

This gives~\eqref{eq:ps-raw} with the coefficient in Remark~\ref{rem:ps}.
Substituting
$\log h=(\alpha\log T-\log z)/\beta$ and using
$-z\log z\le1/\mathrm e$ bounds the braces by
$(1+z)(1+\log2+1/(\mathrm e\beta)+\max(1,\alpha/\beta)\log T)$.
Now use $\log T\le T^\eta/(\mathrm e\eta)$.
\end{proof}

\begin{rema}\label{rem:ps}
In~\eqref{eq:ps-raw} one may take
\[
 C_{K,s,b}=c_{\rm cov}\,b^{4-1/s}
        \max\{2,c_{\rm bad}(1+k\log\Gamma_K)\}.
\]
The determinant comparison in the cited covering theorem and the
weighted sum over bad primes in its Lemma~3.23 specify the dependence
of $c_{\rm cov},c_{\rm bad}$ on $K,s$ without numerical coefficients.
They affect the surface auxiliary degree and the conic count through
this same $C_{K,s,b}$.
\end{rema}

For a cubic surface in $\PP^3$ we may take an auxiliary degree $u$ satisfying
\begin{equation}\label{eq:surface-auxiliary}
 u\le C_{K,2,3}D_{2,3}(\eta)T^\eta
             \bigl(1+T^{\sqrt3/2}h^{-1/(6\sqrt3)}\bigr).
\end{equation}
For a geometrically integral conic $C$ in the fixed coordinate plane
$\PP^2$, B\'ezout bounds the number of geometric points of the auxiliary
intersection by twice its degree. Thus
\begin{equation}\label{eq:plane-conic}
 N_K(C,T)\le 2C_{K,1,2}D_{1,2}(\eta)T^\eta(1+T h^{-1/4}).
\end{equation}
Here $h$ is the height of the ternary equation in these coordinates.

For these two fixed degrees the formal proof uses interpolation and
the determinant comparison of Lemmas~\ref{lem:global-minor}
and~\ref{lem:local-minor}. At primes of geometrically integral
reduction, bounded plane sections give the residue count supplied here
by \cite[Claim~3.17 and its proof]{ParedesSasyk2022}. B\'ezout then
gives the conic estimate from its covering degree.

\subsection{Integral fibres of a quadric}
Can one bound points on a quadric uniformly even when its coefficients
are arbitrarily large? We first recover a small defining equation from
the points whenever they determine the quadric. A binary quadratic
subform then turns each fibre into an equation with a fixed product.

\subsubsection{}
How many divisors of a given algebraic integer can occur inside a box?
The two factors will lie in a field which varies with the quadric. For
an integer $D\ge1$ and $\rho>0$ put $\sigma=\rho/(4D^2)$ and define
\begin{align*}
 T_\sigma&=\prod_{p<2^{1/\sigma}}(1-p^{-\sigma})^{-2},
 & U_D&=D^2(2\cdot3^D+1)^D,\\
 A(D,\rho)&=U_D T_\sigma^D
   \left(2+\frac{2D^2}{\mathrm e\rho\log 2}\right)^D .
\end{align*}
The product is over rational primes. This choice is uniform even in the
discriminant of the field containing the factors.

\begin{lemm}\label{lem:factor-pairs}
Let $E$ be a number field of degree at most $D$ and $t$ a nonzero
algebraic integer in $E$. The number of ordered factorizations $t=ab$
in $\mathcal O_E$ with all conjugates of $a,b$ of modulus at most $H\ge1$
is at most $A(D,\rho)H^\rho$.
\end{lemm}
\begin{proof}
With $s=|N_{E/\mathbb Q}(t)|$, the ideal $(t)$ has at most $\tau(s)^D$
ideal divisors. Indeed, above each $p$ there are at most $D$ prime ideals
and each exponent is at most $\operatorname{ord}_p(s)$. The ordinary
divisor function satisfies $\tau(s)\le T_\sigma s^\sigma$. For
$p^\sigma\ge2$ use $j+1\le2^j$, and for the other primes sum
$\sum_{j\ge0}(j+1)p^{-\sigma j}$. If a factorization exists then
$s\le H^{2D}$, so the number of ideal divisors is at most $T_\sigma^D H^{\rho/2}$.

Every conjugate of $a$ has modulus in $[H^{-(D-1)},H]$, by its
nonzero integral norm. Splitting these ranges at powers of two gives
at most $(2+D\log_2 H)^D$ boxes. Within a box two generators of the
same ideal differ by a unit with conjugates of modulus at most two.

Such a unit satisfies a monic minimal polynomial of degree at most $D$
with all coefficients of modulus at most $3^D$, by the elementary
symmetric functions. Counting the polynomials and their roots gives
at most $U_D$ units. Finally $\log H\le 2D H^{\rho/(2D)}/(\mathrm e\rho)$
bounds the number of boxes. Each $a$ fixes $b=t/a$.
\end{proof}

\subsubsection{}
Which binary subform can be isolated with a bounded change of variables?
Write $n=d+2\ge3$, $m=\binom{n+1}{2}$ and $R=\Gamma_K B^{1/k}$.
A quadratic form in characteristic zero is represented by its symmetric
matrix, whose rank is the rank of the form. A geometrically integral
quadric has rank at least three, since over $\kkbar$ a quadratic form
of rank at most two factors into linear forms.

\begin{lemm}\label{lem:quadric-coordinates}
For a geometrically integral quadric $X\subset\PP^{n-1}_K$, either the
chosen lifts of its points of height at most $B$ number at most
$4(1+2R)^{k(n-2)}$, or an injective integral linear map sends them into
a box of radius $S=c_nR$, $c_n=n!6^{n-1}$, on a quadric of the form
\begin{equation}\label{eq:quadratic-fibre}
 ax^2+bxy+cy^2+l(z)x+m_1(z)y+r(z)=0 .
\end{equation}

Here $z$ has $n-2$ coordinates, $l,m_1$ are linear, $r$ is quadratic,
and $a\Delta\ne0$ for $\Delta=b^2-4ac$. All coefficients in this
equation are integral of modulus at most $J=72m!R^{2(m-1)}$ at each
embedding.
\end{lemm}
\begin{proof}
Evaluate the $m$ quadratic monomials at the lifts. If there are two
independent relations, take one to be the given equation. Its geometric
irreducibility makes the other prime to it. Their intersection on the
affine cone has dimension $n-2$ and degree at most four by B\'ezout.
Lemma~\ref{lem:grid} gives the first bound.

Otherwise the signed maximal minors of $m-1$ independent rows give an
integral coefficient vector for the defining form $F$. Expansion of each
minor bounds its conjugates by $(m-1)!R^{2(m-1)}$. The polynomial in
two columns $u,v$ given by $F(u)$ times the discriminant of $F(Xu+Yv)$
has degree six. Diagonalizing $F$ and using two nonsingular coordinate
directions shows that this polynomial is nonzero.

A nonzero polynomial of total degree $j$ cannot vanish on the entire
grid $\{0,\ldots,j\}^h$ in characteristic zero, by successive univariate
interpolation. Choose $u,v$ in the grid for $j=6$ and complete them by
standard coordinate columns to a nonsingular matrix $A$. For an input
$x'$ put $y'=\operatorname{adj}(A)x'$. Then $F(Ay')=(\det A)^2F(x')$.

Each entry of the adjugate (the transpose of the matrix of cofactors)
is at most $(n-1)!6^{n-1}$ in modulus. Each coefficient of $F(Ay')$
is a sum of at most $m$ old coefficients multiplied by integers of
modulus at most $72$. These are the asserted bounds on $S,J$.
\end{proof}

\subsubsection{}
What happens on a fibre where the prescribed product is zero?
For fixed $z$ in~\eqref{eq:quadratic-fibre} put
$u=2ax+by+l$, $M=4am_1-2bl$ and $V=4ar-l^2$. Multiplying out gives
\begin{equation}\label{eq:quadric-norm}
 (2\Delta y-M)^2-\Delta(2u)^2=P(z),\qquad
 P=M^2+4\Delta V .
\end{equation}
Eliminating the invertible binary block leaves the quadratic form
$P/(16a\Delta)$ in $z$, its Schur complement. Since the original rank
is at least three, $P$ is a nonzero polynomial.

\begin{prop}\label{prop:quadric}
For a geometrically integral quadric $X\subset\PP^{n-1}_K$, $n\ge3$,
and $\varepsilon>0$ one has $N_K(X,B)\le C_2(K,n,\varepsilon)
B^{n-2+\varepsilon}$ for $B\ge2$. One may take
\begin{align*}
 H(R)&=40\bigl(n^2\,72m!\,c_n^2 R^{2m}\bigr)^3,\qquad
 \rho=\frac{k\varepsilon}{6m},\\
 C_2(K,n,\varepsilon)&=(1+2c_n\Gamma_K)^{k(n-2)}
                 \bigl(4+A(2k,\rho)H(\Gamma_K)^\rho\bigr).
\end{align*}
\end{prop}
\begin{proof}
Let $L=(1+2S)^k$. In the second case of
Lemma~\ref{lem:quadric-coordinates}, Lemma~\ref{lem:grid} gives at
most $2L^{n-3}$ choices of $z$ with $P(z)=0$. For each $y$ there
are at most two values of $x$ since $a\ne0$. These fibres therefore contain at most $4L^{n-2}$ points.

For $P(z)\ne0$ take $E=K(\sqrt\Delta)$, using $E=K$ in the split
case. The two factors $2\Delta y-M\pm2u\sqrt\Delta$ are algebraic
integers of product $P(z)$. Their ordered pair recovers $y,u$ and then
$x$. The degree of $E$ over $\mathbb Q$ is at most $2k$.

Put $U=n^2JS^2\ge1$. At every embedding the five quantities
$a,b,c,l,m_1$ and the value of $r$ have modulus at most $U$.
Since $S\le U$, we have $|\Delta|\le5U^2$, $|u|\le4U^2$ and
$|M|\le6U^2$. Each factor has modulus at most
$(16+8\sqrt5)U^3\le H(R)$.

Lemma~\ref{lem:factor-pairs} gives at most $A(2k,\rho)H(R)^\rho$
pairs for each of at most $L^{n-2}$ choices of $z$. Now
$H(R)^\rho=H(\Gamma_K)^\rho B^\varepsilon$ and
$L\le(1+2c_n\Gamma_K)^k B$. These bounds also cover the first case
of Lemma~\ref{lem:quadric-coordinates}.
\end{proof}

\subsection{Finite Fourier sums}
How can the distribution of integral points in residue classes be read
from exponential sums? Let $\kappa=\OK/\mathfrak q$ for a prime ideal
$\mathfrak q$ above $p$, and write $Q=p^f=\Nm\mathfrak q$.
The residue degree $f$ is the dimension of $\kappa$ over $\mathbb F_p$.

\subsubsection{}
Which frequencies occur when the variables are reduced modulo $\mathfrak q$?
Fix $\psi(t)=\exp(2\pi i\operatorname{Tr}_{\kappa/\mathbb F_p}(t)/p)$,
where the finite-field trace is $\sum_{j=0}^{f-1}t^{p^j}$, interpreted
modulo $p$. This is a nontrivial additive
character. Over a finite extension of $\kappa$ the character is composed
with the field trace down to $\kappa$.

For $g:\kappa^n\to\mathbb C$ its unnormalized transform and inverse are
\[
 \widehat g(\ell)=\sum_{x\in\kappa^n}g(x)\psi(\ell\cdot x),\qquad
 g(x)=Q^{-n}\sum_{\ell\in\kappa^n}\widehat g(\ell)\psi(-\ell\cdot x).
\]
Indeed $\sum_t\psi(at)$, over $t\in\kappa$, equals $Q$ for $a=0$ and
zero otherwise. The zero frequency gives the sum of $g$ over the whole
space. On a linear hyperplane, two frequencies give the same character
exactly when their difference is in the line spanned by its normal.

The trace-dual lattice of $\OK$ is its inverse different
$\mathfrak d^{-1}=\{u\in K:\operatorname{Tr}_{K/\mathbb Q}(u\OK)
\subset\mathbb Z\}$. That of $\mathfrak q$ is
$\mathfrak q^{-1}\mathfrak d^{-1}$. For $\xi$ in its $n$-th power,
the class modulo $(\mathfrak d^{-1})^n$ gives the frequency $[\xi]$
defined by $\psi([\xi]\cdot\bar x)=\exp(2\pi i\operatorname{Tr}(\xi\cdot x))$
on $x\in\OK^n$. The kernel of this pairing on the dual lattice is
$(\mathfrak d^{-1})^n$, and the quotient has $Q^n$ elements.

For a smooth compactly supported weight on $K_{\mathbb R}^n$ use the
measure of Lemma~\ref{lem:covolume} and the real Fourier transform
\[
 \widehat w(\xi)=\int_{K_{\mathbb R}^n}
              w(x)\exp(-2\pi i\operatorname{Tr}(\xi\cdot x))\,dx .
\]
Poisson summation on each coset of the product lattice $\mathfrak q^{\oplus n}$ gives
\begin{equation}\label{eq:poisson}
 \sum_{x\in\OK^n} w(x)g(\bar x)
 =\frac{1}{v_K^nQ^n}
   \sum_{\xi\in(\mathfrak q^{-1}\mathfrak d^{-1})^n}
                         \widehat w(\xi)\widehat g([\xi]).
\end{equation}
The denominator is the covolume of the lattice in one residue class.

\subsubsection{}
When does a complete polynomial sum exhibit square-root cancellation?
Here \emph{complete} means that all points of the indicated finite
vector space occur. In odd characteristic write $q$ for a quadratic
form and $b_q(x,y)=q(x+y)-q(x)-q(y)$ for its polar bilinear form.

The radical $D$ is the subspace of $h$ with $b_q(h,x)=0$ for all $x$.
If $r=n-\dim D$ is the rank and $\ell$ is a linear form, then
\begin{equation}\label{eq:quadratic-sum}
 \left|\sum_{x\in\kappa^n}\psi(q(x)+\ell(x))\right|=
 \begin{cases}Q^{n-r/2}&\ell|_D=0,\\0&\ell|_D\ne0.\end{cases}
\end{equation}
Indeed the square of the modulus is a sum over differences $h$. The
inner sum over $x$ vanishes off $D$ by orthogonality, and $q(h)=0$ on
$D$. The remaining sum is $Q^n\sum_{h\in D}\psi(\ell(h))$.

The quadratic character $\chi$ is $1$ on nonzero squares, $-1$ on
nonsquares and $0$ at zero. Since $t$ has $1+\chi(t)$ square roots,
the Gauss sum $\sum_t\chi(t)\psi(t)$ equals $\sum_x\psi(x^2)$.
Taking $n=r=1$ in~\eqref{eq:quadratic-sum} gives its modulus $\sqrt Q$.

For a polynomial $f$ of degree $b\ge2$ in $n$ variables, suppose
$p\nmid b$ and its top homogeneous part defines a smooth hypersurface
in $\PP^{n-1}_{\bar\kappa}$. Equivalently, its first derivatives have
no common zero in $\bar\kappa^n\setminus\{0\}$. Under these hypotheses
Deligne's theorem gives the bound \cite[Th\'eor\`eme~8.4]{Weil1}
\begin{equation}\label{eq:smooth-sum}
 \left|\sum_{x\in\kappa^n}\psi(f(x))\right|\le (b-1)^n Q^{n/2}.
\end{equation}
The character is nontrivial over each extension by trace, so the same
estimate applies there with the new field size.

The formal proof of the numerical estimate specializes within the
family with smooth top part. Tame comparison at infinity allows the
factor $(b-1)^n$ to be computed at the Fermat polynomial
$x_1^b+\cdots+x_n^b$, whose sum separates into $n$ one-variable sums
\cite[Lemme~8.5 and (8.10)--(8.11)]{Weil1}.

\section{Projection to a hypersurface}\label{sec:projection}

\subsection{Geometric components}
Which varieties require a projection over $K$? First consider an
integral $X\subset\PP^N_K$ of degree $\delta\ge2$. Its components over
$\kkbar$ are the maximal irreducible closed subsets of $X_{\kkbar}$.
The Galois group permutes them through its action on their equations.

\subsubsection{}
Where can a $K$-point lie if a geometric component has a distinct
conjugate? A $K$-point is fixed by every element of
$\operatorname{Gal}(\kkbar/K)$. Hence membership in one component gives
membership in every conjugate of that component.

\begin{lemm}\label{lem:conjugates}
If $d=0$, an integral $X$ of degree $\delta>1$ has no $K$-point.
If $d\ge1$ and $X$ is integral but geometrically reducible, then
\[
 N_K(X,B)\le \delta^2(1+2\Gamma_K)^{kd} B^d .
\]
\end{lemm}
\begin{proof}
In dimension zero the residue field has degree $\delta$. In positive
dimension $X_{\kkbar}$ is reduced since $K$ is perfect. Its components
form a single orbit. The union of any orbit descends to a closed subset
over $K$ because its reduced ideal is Galois invariant. Irreducibility
over $K$ excludes a decomposition into two such unions.

Fix two distinct components. Every $K$-point lies on both, and their
intersection has dimension at most $d-1$. The intersection of their
affine cones has dimension at most $d$ and total degree at most $\delta^2$.
For the degree bound, take the product of the two cones on separate
coordinates and cut by the diagonal linear equations.

For a cone of dimension $j$ with graded coordinate ring $S$, the
Hilbert series $\sum_{i\ge0}(\dim S_i)t^i$ has leading term
$\deg(S)/(1-t)^j$ at $t=1$, where $\deg(S)$ is the degree of its cone.
The two graded rings tensor, so their series and degrees multiply.
A linear cut preserves a component it contains and cuts each other
component in total degree at most its degree. Apply Lemmas~\ref{lem:balance}
and~\ref{lem:grid} to the resulting cone.
\end{proof}

\subsection{Choosing the linear forms}
How can the coefficients of a projection be bounded independently of
the equations of $X$? Assume $X$ is geometrically integral of
dimension $d\ge1$. We select a linear section and a pencil of hyperplanes
that separates its $\delta$ geometric points.

\subsubsection{}
Which polynomial detects the desired section and pencil?
The Chow form $R_X(H_0,\ldots,H_d)$ is a polynomial in $d+1$ rows of
hyperplane coefficients, defined up to a scalar. It is homogeneous of
degree $\delta$ in each row, and it vanishes exactly when those
hyperplanes have a common point on $X_{\kkbar}$.

An effective $d$-cycle is a finite sum of integral $d$-dimensional
subvarieties with positive integer multiplicities. The Chow parameter
space records such cycles of fixed total degree by their forms up to
scalar. For the cycle $[X]$ of multiplicity one, the linear subspaces of
codimension $d+1$ meeting $X$ form a divisor on the Grassmannian.

Its equation in Pl\"ucker coordinates is the Cayley form
\cite[Ch.~3, \S2.B]{Gelfandal94}. Substitution of the maximal minors of
the row matrix gives $R_X$. For a cycle defined over $K$, this
description is defined over $K$ \cite[Proposition~3.1 and Definition~3.2]{liu}.

\begin{lemm}\label{lem:chow-grid}
Set $M=2(d+1)\delta^2$. There are integer linear forms $u_1,\ldots,u_d,w,v$
with entries in $\{0,\ldots,M\}$ for which
\[
 R_X(u_1,\ldots,u_d,w)\ne0,\qquad
 r(T)=R_X(u_1,\ldots,u_d,v+Tw)
\]
has degree $\delta$ and $\delta$ distinct roots over $\kkbar$.
\end{lemm}
\begin{proof}
Over $\kkbar$ a general codimension-$d$ linear section meets $X$ in
$\delta$ distinct smooth points. Indeed it avoids the singular locus,
which has dimension less than $d$, and successive general hyperplanes
are transverse on the smooth locus by Bertini's theorem
\cite[Tag 0FD6]{stacks}. The hyperplane coordinates generate the linear
system and embed this locus in projective space. Transversality means
that their differentials are independent at the points of intersection,
so each such point has length one.

Choose $w$ nonzero at these points and choose $v$ so that the ratios
$v/w$ at them are pairwise distinct. These choices exclude finitely
many proper hyperplanes in the space of forms. The leading coefficient
of $r$ is $R_X(u_1,\ldots,u_d,w)$, and the negatives of the ratios are
its $\delta$ roots. Thus we obtain a nonzero parameter polynomial
\[
 D=R_X(u_1,\ldots,u_d,w)\operatorname{Res}_T(r,r').
\]

The resultant is the determinant of the Sylvester matrix of the
coefficients of $r$ and its derivative. With nonzero leading coefficient
it vanishes precisely when $r$ has a repeated root. The matrix has
$2\delta-1$ rows, and each entry has parameter degree at most
$(d+1)\delta$. Including the leading factor gives $\deg D\le M$.
Interpolation on the integer grid as in Lemma~\ref{lem:quadric-coordinates}
now gives a tuple with $D\ne0$.
\end{proof}

\subsubsection{}
Why do these forms give both a finite map and an image of full degree?
The centre of a linear projection is the common zero space of its
defining forms. If the centre misses $X$, their values define a morphism
on all of $X$. We use first the $d+1$ forms $w,u_1,\ldots,u_d$ and
then adjoin $v$.

A morphism is finite if the preimage of every affine open
is affine and its coordinate ring is a finite module over that
of the open. For a dominant morphism of integral varieties
the generic degree is the degree of the induced extension of
function fields when this extension is finite. The morphism is
birational if the induced map on function fields is an isomorphism.

The fibre over $y$ is the base change to its residue field $\kappa(y)$.
The generic fibre lies over the function field of the image. Passing to
an algebraic closure of $\kappa(y)$ gives a geometric fibre. A
finite-type map with finite geometric fibres is quasi-finite.

For a dominant map $Z\to Y$ of integral varieties over a field $k_0$,
the generic fibre has dimension $\operatorname{trdeg}_{k_0(Y)} k_0(Z)
=\dim Z-\dim Y$. This is the fibre dimension on a dense open of $Y$
\cite[Tags~0A21 and 05F7]{stacks}.

Applying the formula to the irreducible pieces of a finite stratification
gives the dimension estimates for incidences used below. The same
transcendence-degree proof applies over the algebraic closures of our
residue fields.

\begin{lemm}\label{lem:projection-geometry}
The morphism $\pi=[w:u_1:\cdots:u_d:v]$ is finite and birational onto
a geometrically integral hypersurface $Y\subset\PP^{d+1}_K$ of degree
$\delta$. Each geometric fibre has at most $\delta$ distinct points.
\end{lemm}
\begin{proof}
For $\varphi=[w:u_1:\cdots:u_d]$, the first nonvanishing condition of
Lemma~\ref{lem:chow-grid} excludes a base point. A fibre over a target
point lies in the complement of the hyperplane given by any coordinate
which is nonzero there. A positive-dimensional projective variety
meets every hyperplane, so the fibres are finite.

Each fibre of $\varphi$ is cut on $X$ by $d$ linear equations. Successive
linear cuts bound the total degree by $\delta$, including on an
exceptional fibre. The fibres of $\pi$ are contained in these fibres.
Both morphisms are projective and have finite fibres, hence are finite
onto their images \cite[Tag 02LS]{stacks}.

The reduced image $Y$ is geometrically integral of dimension $d$, hence
a hypersurface. The line $u_1=\cdots=u_d=0$ in the target meets $Y$ in
a finite set, since all its preimages lie over $[1:0:\cdots:0]$ under
$\varphi$. On it the roots of $r$ give $\delta$ different values of
$-v/w$. Restricting an equation of $Y$ to the line gives $\deg Y\ge\delta$.

Pulling back a target hyperplane cuts $X$ by a source hyperplane since
the forms have no base point. The projection formula for $d$ such
sections yields $[K(X):K(Y)]\deg Y=\delta$
\cite[Tag 02SU]{stacks}. Thus $\deg Y=\delta$ and the
function-field extension has degree one.
\end{proof}

\subsection{The height and the remaining degrees}
How does the constant in a hypersurface estimate change under
projection? At the finite places integrality of the matrix
suffices. At infinity we need the bound on its entries.

\begin{theo}\label{thm:bounded-projection}
Let $X\subset\PP^N_K$ be geometrically integral of dimension $d\ge1$
and degree $\delta\ge2$. Put $A=1$ if $N=d+1$ and otherwise put
\[
 A=\bigl(2(N+1)(d+1)\delta^2\bigr)^k .
\]
There exists a finite birational linear projection $\pi$ to a
hypersurface $Y\subset\PP^{d+1}_K$ of degree $\delta$ such that
\begin{equation}\label{eq:projection-count}
 H_K(\pi(P))\le A H_K(P),\qquad N_K(X,B)\le\delta N_K(Y,AB).
\end{equation}
\end{theo}
\begin{proof}
Use the identity if $N=d+1$. Otherwise use Lemmas~\ref{lem:chow-grid}
and~\ref{lem:projection-geometry}. At a finite place each row of the
matrix has norm at most one. At an infinite place the triangle inequality
gives $\|\pi(\mathbf x)\|_v\le(N+1)M\|\mathbf x\|_v$ on coordinate
vectors. The infinite weights sum to $k$ in~\eqref{eq:relative-height}.
Each $K$-point in the image has at most $\delta$ geometric preimages.
\end{proof}

Over $\mathbb Q$, Browning, Heath-Brown and Salberger use a bounded
linear projection in \cite[Lemmas~3 and~6, \S3]{Bro_HeathB_Salb}.
Here the integer grid bounds the entries before the choice of a
number field, and the relative height contributes the power $k$ in $A$.

\subsubsection{}
Which estimates remain to be proved? Fix $d\ge1$ and $\delta\ge3$.
Suppose $C_{\rm hyp}$ is an admissible constant
in~\eqref{eq:dimension-growth} for geometrically integral
hypersurfaces of degree $\delta$ in $\PP^{d+1}_K$. For integral
$d$-folds of the same degree in $\PP^N_K$ we may take
\begin{equation}\label{eq:transfer-constant}
 \max\bigl\{\delta^2(1+2\Gamma_K)^{kd},\
                    \delta A^d C_{\rm hyp}\bigr\}.
\end{equation}
The two terms come from Lemma~\ref{lem:conjugates} and
Theorem~\ref{thm:bounded-projection}, respectively.

\begin{coro}\label{cor:remaining-cubics}
Let $C\subset\PP^N_K$ be an integral curve of degree $b\ge2$.
Then for $T\ge2$ one has
\[
                     N_K(C,T)\ll_{K,N,b}T^{2/b}.
\]
Thus to prove~\eqref{eq:dimension-growth} it suffices to consider
geometrically integral hypersurfaces of dimension at least two.
\end{coro}
\begin{proof}
On a curve which splits over $\kkbar$, the intersections of distinct
conjugate components contain all rational points and have total
degree at most $b^2$. Otherwise project to the plane by
Theorem~\ref{thm:bounded-projection}. In~\eqref{eq:ps-raw} take $s=1$.
The function $h^{-\beta}(1+\log(2h))$ is bounded for $h\ge1$.
Thus the auxiliary curve has degree $O_{K,b}(T^{2/b})$. B\'ezout's
theorem gives the assertion, including the bounded change of height
and the finite fibres of the projection. The last assertion follows
from Lemma~\ref{lem:conjugates} and~\eqref{eq:transfer-constant}.
\end{proof}

For later use, an integral variety of bounded degree at least two
and dimension $a\ge1$ satisfies $N_K(X,B)\ll B^{a+1/5}$. Indeed,
apply the same projection, Proposition~\ref{prop:quadric} with
$\varepsilon=1/10$ and~\eqref{eq:bck-high}--\eqref{eq:bck-cubic}.
Here $2/\sqrt3-1<1/5$. On quadrics we retain the exponent $a+1/10$.

\part{Cubic hypersurfaces of dimensions two to seven}\label{part:low-cubics}

We keep $K$ fixed, take $B\ge2$ and put $n=d+2$ for the number
of homogeneous coordinates of a cubic hypersurface. By
Corollary~\ref{cor:remaining-cubics} we may assume geometric
integrality. Theorem~\ref{thm:surface} gives the bound $O(B^2)$
for a surface.

To pass to higher dimension we choose, through each point, a
linear space of small height. If its intersection with the cubic
is proper, we can count points on a variety of smaller dimension.
If the whole space lies on the cubic, we count such spaces in
the Grassmannian. Theorems~\ref{thm:three}, \ref{thm:fourfold},
\ref{thm:five} and~\ref{thm:five-six} give the bound $O(B^d)$
in dimensions three through six.

In dimension seven the same argument applies under the hypotheses
on the Gauss image or the singular locus in
Theorem~\ref{thm:gaussseven}. For the remaining sevenfolds we
use the shape of the equation to estimate a correlation over
the residue field. Theorem~\ref{thm:dseven} concludes the proof.

\section{Cubic surfaces}\label{sec:surfaces}

\subsection{Lines on a cubic surface}

Can the lines on a cubic surface contribute more than a constant times \(B^2\)? Over
\(\QQ\) Heath-Brown's surface theorem gives the dimension-growth exponent with an
\(\eps\)-loss \cite[Theorem~9]{Heath-Brown}.

Over \(K\) we shall sum the reciprocal Pl\"ucker heights of the lines and obtain an
estimate with exponent exactly two.

For a cubic \(Y=V(F)\subset\PP^3_K\), its Fano scheme of lines parametrizes the vector
planes \(U\in\operatorname{Gr}(2,4)\) for which \(F|_U=0\). We use its reduced
underlying variety \(\mathcal F\). Its incidence variety consists of pairs \((U,x)\)
with \(x\in\PP(U)\).

The normalization of an integral parameter curve is the finite birational curve
obtained by taking the integral closures of its affine coordinate rings in its
function field. The surface is ruled if over \(\kkbar\) the union of the lines in a
positive-dimensional family is dense in it.

A constructible set is a finite union of locally closed sets (intersections of opens
with closed sets). Bounded complexity in the incidence arguments means a fixed bound
on the number of affine charts, coordinates, equations, inequations and their degrees.
The parameters of the cubic may vary in these families.

For a fixed chart, closing and projecting the corresponding incidence gives a uniform
degree bound by elimination and B\'ezout.

\subsubsection{}

Why does the degree of a family of lines control this sum? On the Grassmannian the
lines meeting a fixed test line form a hyperplane in the Pl\"ucker embedding. Its
intersection with a family can also be counted on the cubic surface.

\begin{lemm}\label{lem:ruling-degree}
If \(Y\) is geometrically integral, the total degree of \(\mathcal F\subset\PP^5\) is
at most \(D=6\cdot3^4\cdot2^4\). Each positive-dimensional geometric component is a
curve of Pl\"ucker degree \(3a\), where \(a\) is the degree of its incidence map to
\(Y\).
\end{lemm}

\begin{proof}
On each of the six standard charts, restriction of $F$ to
the line spanned by the two columns of the chart matrix gives
a binary cubic. Its four coefficients have degree at most
three in the four chart coordinates. B\'ezout's theorem gives
a bound $3^4$ for the total degree on the chart. The Pl\"ucker
coordinates have degree at most two, so a general linear
section of the image introduces a factor at most $2^4$.
Every component meets at least one of these charts.

Each positive-dimensional irreducible family of distinct lines sweeps \(Y\). Through a
smooth point every such line lies in the tangent plane, whose intersection with \(Y\)
is a plane cubic with at most three line components. Hence every positive-dimensional
component \(\Gamma\) of \(\mathcal F_{\overline K}\) is a curve.

Pull the universal line back to the normalization of $\Gamma$.
The evaluation map from this ruled surface to $Y$ is generically
finite, say of degree $a$. To compute the Pl\"ucker degree of
$\Gamma$, consider the Schubert hyperplane of lines meeting a
general line $l$ in $\PP^3$.

The line $l$ meets $Y$ transversely in three points in the
finite \emph{\'etale} locus of the evaluation map. Hence the two
planes defining $l$ cut out $3a$ points on the ruled surface.

Each ruling line incident with $l$ meets it in just one point.
Locally the two plane equations are linear in the fibre
coordinates. Eliminating these coordinates gives their determinant,
the Schubert equation, with the same intersection multiplicity.
Thus $\deg_{\rm Pl}\Gamma=3a$.
\end{proof}

\subsubsection{}

How many lines have height between $R$ and $2R$? For a
parameter curve defined over $K$ we can use a curve estimate.
A rational point on any other component lies also on a distinct
conjugate of that component.

\begin{lemm}\label{lem:reciprocal-lines}
With \(D\) as above, let \(c_1=c_1(K,5)\) be as in~\eqref{eq:bck-curve} and put
\[
 C_{\mathcal F}=D+D^2+c_1 3^{2k/3}D^2\,3^{1/6}(72/\mathrm e)^{12}.
\]
Then \(\sum_{U\in\mathcal F(K)}J_U^{-1}\le S_K=2^{5/6}C_{\mathcal F}/(1-2^{-1/6})\).
\end{lemm}

\begin{proof}
The isolated points contribute at most \(D\) and all conjugate intersections at most
\(D^2\). On the \(K\)-curves the sum of the squares of the degrees is at most \(D^2\),
and every degree is at least three by Lemma~\ref{lem:ruling-degree}.

For \(R\ge2\), equations~\eqref{eq:bck-curve} and~\eqref{eq:absorb-log} bound the
total number of lines of height at most \(R\) by \(C_{\mathcal F}R^{5/6}\). Sum the
bounds \(2^{-j}C_{\mathcal F}2^{5(j+1)/6}\) for \(2^j\le J_U<2^{j+1}\), \(j\ge0\).
\end{proof}

The formal verification uses two test planes of bounded height with integral cubic
sections, both missing a point vertex when present. Their existence follows by Bertini
and the grid argument of Lemma~\ref{lem:chow-grid}.

Each section meets a surface line in one point, whose height is at most \(3^k J_L
H_K([\lambda])\) for plane normal \(\lambda\). Indeed each coordinate of the
contraction of \(\lambda\) with \(u\wedge v\) has at most three terms.

Each test point lies outside the vertex. At a smooth point the tangent
plane section contains at most three lines. At a double point the
quadratic and cubic forms in the projective plane of directions have
at most six common zeros. A common curve of directions would sweep
the whole integral surface by lines through that point, making the
point a vertex.

Write \(C_1,C_2\) for the test sections and put
\(A=3^k\max_i H_K([\lambda_i])\). At most
\(6\sum_{i=1}^2 N_K(C_i,AR)\) lines have height at most \(R\).
Equations~\eqref{eq:bck-curve} and~\eqref{eq:absorb-log} with
\(\eta=1/12\) give exponent \(2/3+1/12=3/4\), which suffices for
convergence of the reciprocal-height sum.

\subsection{The auxiliary intersection}

How does the degree of an auxiliary equation enter the count
away from the lines? In~\eqref{eq:bck-curve} a component of
degree $j$ contributes a factor $B^{2/j}$. For $j>\log(3B)$
this factor is bounded. It then suffices to sum the squares
of the component degrees.

\begin{lemm}\label{lem:surface-components}
Let an auxiliary hypersurface of degree \(u\) cut \(Y\) properly. Outside its
\(K\)-line components the number of \(K\)-points of height at most \(B\) is at most
\[
 9u^2+c'\{3u B\,\log^{13}(3B)+9\mathrm e^2u^2\log^{12}(3B)\},
 \qquad c'=3^k c_1(K,3).
\]
\end{lemm}

\begin{proof}
The curve components have total degree at most \(3u\). A component of degree \(j\)
distinct from one of its conjugates contributes at most \(j^2\) intersection points. For the
geometrically integral \(K\)-components of degrees \(2\le j\le\log(3B)\), use
\(B^{2/j}\le B\) and \(\sum j^2\le3u\log(3B)\).

On the remaining components \(B^{2/j}\le\mathrm e^2\) and \(\sum j^2\le9u^2\).
Equation~\eqref{eq:bck-curve} gives the stated estimates.
\end{proof}

\begin{theo}\label{thm:surface}
For every integral cubic surface \(X\subset\PP^N_K\) and every \(B\ge2\) one has
\(N_K(X,B)\le C(K,N)B^2\).
\end{theo}

\begin{proof}
For a geometrically integral surface in \(\PP^3\) take \(\eta=(1-\sqrt3/2)/4\),
\(a=\sqrt3/2+\eta\) and \(V=2C_{K,2,3}D_{2,3}(\eta)\). The coefficient height is at
least one, so \(u\le V B^a\). The contribution of the \(K\)-lines is at most \(3u+c_\ell S_K B^2\) by
Corollary~\ref{cor:line}, with \(c_\ell\) the coefficient there for \(n=4\).

Set \(E_j(t)=3^t(j/(\mathrm e t))^j\). Lemma~\ref{lem:surface-components}
and~\eqref{eq:absorb-log} give the coefficient in \(\PP^3\) as
\[
 C_S=3V+c_\ell S_K+9V^2+
       c'\{3V E_{13}(1-a)+9\mathrm e^2 V^2E_{12}(2-2a)\}.
\]
For the given embedding use \(C(K,N)=\max\{9(1+2\Gamma_K)^{2k},3A^2C_S\}\) with \(A\)
from Theorem~\ref{thm:bounded-projection}. This also covers the conjugate-component
case.
\end{proof}

\subsection{Conics in varying planes}\label{sec:conics}

How can we compare conics lying in different planes? For a
smooth $K$-conic $C\subset\PP^3$ we use its quadratic Cayley
form $\Psi_C$ on the Grassmannian of lines in the given
$\PP^3$. Its zero divisor parametrizes the lines meeting $C$.

The single quadratic relation is \(p_{01}p_{23}-p_{02}p_{13}+p_{03}p_{12}=0\).
Eliminating \(p_{01}p_{23}\) gives a free integral coefficient module of rank \(20\).
Put \(H=H_K([\Psi_C])\) in that basis. Substitution \(p_{ij}=v_iw_j-v_jw_i\) is
injective on the quotient since decomposable bivectors fill the Grassmannian.

This fixed rational linear injection has a fixed rational left inverse on its image.
Likewise, eliminating the nonstandard product for a different fixed ordering only
changes the coefficient basis by a fixed matrix. The product formula compares the
corresponding heights up to a factor depending on \(K\).

The height \(H\) is thus measured in the original \(\PP^3\), including when the plane
of \(C\) moves.

\subsubsection{}

How can the centre of projection be chosen without losing height? Write
\(v(t)=(1,t+a_1,t^2+a_2,t^3+a_3)\). In the plane of directions the six coefficients
are defined by
\[
 \Psi_C(v(t)\wedge(0,z))=\sum_{|I|=2}g_I(t)z^I .
\]
In Stiefel coordinates the two spanning vectors of the test line are the variables of
the Chow form. Their six minors give the Pl\"ucker coordinates of the same line on
which its Cayley form is evaluated \cite[\S3.1]{liu}.

\begin{lemm}\label{lem:conic-substitution}
There is an integral translation \(a\in\{0,\ldots,18\}^3\) for which the coefficients
\(g_I(t)\) of \(\Psi_C(v(t)\wedge(0,z))\) have degree at most six and no common affine
zero. After dividing locally by the coefficient ideal of \(\Psi_C\), the tuple is
primitive at every finite place.
\end{lemm}

\begin{proof}
The bad translations lie in the image closure of \((x,t)\mapsto x-(t,t^2,t^3)\), with
\(x\in C\cap\Aff^3\). Its dimension is at most two. Its degree is at most
\(2\cdot3^2\), by pulling back general linear cuts of the image to the graph and
completing them with general linear cuts of the source.

A proper set of this degree lies on an equation of degree at most \(18\) by linear
projection. Interpolation gives the asserted grid. From a centre outside \(C\), the
directions of lines meeting \(C\) have dimension at most one in the plane of
directions. Each coefficient has degree at most six by the substitution.

Normalize the coefficients of \(\Psi_C\) in a fixed ideal-class representative
\(\mathfrak b\), and balance them by units. At every finite place the minimum
valuation of the coefficients of all the polynomials \(g_I\) equals \(v(\mathfrak
b)\). Here are the details of reduction.

Over the local integer ring make the equation of the plane primitive and extend it to
a unimodular coordinate system. In the plane choose the primitive ternary quadratic
equation. The reduced quadratic is nonzero and defines an effective plane conic,
possibly reducible or double.

For a plane equation \(m\) and a quadratic lift \(q\), the Chow equation on a line is
\(q(m(v)w-m(w)v)\). In the plane coordinates its coefficients are primitive.

A unimodular change acts invertibly on the free integral module of quadrics modulo the
Pl\"ucker relation, so this gives precisely the primitive reduction of \(\Psi_C\), up
to a unit. The translated twisted cubic is contained in no plane over any residue
field, by the independence of \(1,t,t^2,t^3\) as polynomials.

Some geometric centre is outside the plane, and substitution there gives a nonzero
conic. This proves the valuation assertion, including at primes of small residue
characteristic.
\end{proof}

At infinity let \(g_0\) be the minimum, over this finite set of translations and over
complex plane conics of coefficient norm one in Cayley coordinates, of the largest
coefficient modulus in the tuple \(g_I\). Then \(g_0>0\).

At an archimedean embedding the largest coefficient of the tuple \((g_I)\) is at least
a fixed multiple of the coefficient norm of \(\Psi_C\). For this, the plane conics
including degenerations form a compact complex parameter space, the projective bundle
of plane quadrics over the dual projective space.

The preceding substitution is linear in the Chow coordinates and never vanishes on its
Chow image, by the same nonplanarity argument. Compactness and the finite choice of
translations give a uniform lower bound for the ratio.

\subsubsection{}

How many evaluations suffice at the finite and infinite places simultaneously? Write
\(\mathfrak b\) for a balanced coefficient ideal of \(\Psi_C\) and
\(H=H_K([\Psi_C])\). The value of a resultant bounds the possible excess content at
every evaluation node.

\begin{lemm}\label{lem:conicproj}
For \(0<\xi<1\), one of a finite list of integral projections
\(\PP^3\dashrightarrow\PP^2\) restricts to an isomorphism on the plane of \(C\). The
equation of its image has coefficient height at least \(c(K,\xi)H^{1-\xi}\), and point
heights increase by at most \(a(K,\xi)\).
\end{lemm}

\begin{proof}
There is an integral identity \(\sum_I u_I(t)g_I(t)=r\) with \(0\ne r\in\OK\) and
\(|\Nm_{K/\QQ} r|\ll_K (2H)^A\), for an absolute degree bound \(A\) depending at most
on the fixed field and translations. If one \(g_I\) is a nonzero constant, take it for
\(r\).

Otherwise take one nonzero \(g_I\) and a bounded integral linear combination of the
others avoiding all its roots. The resultant and its B\'ezout identity have the
required properties, since degrees are at most six and the balanced coefficients are
\(O_K(H^{1/k})\).

The exponent \(A\) is independent of the number of evaluation nodes below.

At the nodes \(t=1,\ldots,M\), let \(I_t=(g_I(t): |I|=2)\mathfrak b^{-1}\). Their
valuations are nonnegative and individually at most \(v(r)\). At each prime, at most
six nodes have \(v(I_t)>v(\Delta_M)\), where \(\Delta_M=\prod_{1\le i<j\le M}(j-i)\).

Otherwise degree-six interpolation at seven such nodes would put every coefficient
strictly above \(v(\mathfrak b)\). It follows that
\[
 \sum_{t=1}^M\log\Nm I_t\le6\log|\Nm_{K/\QQ}r|+O_{M,K}(1).
\]

Let $G\ge1$ bound the row-sum norms of the finitely many
integral substitutions on coefficients. The condition that a
linear combination vanish at one of the roots in question
excludes at most six hyperplanes. The grid $\{0,\ldots,6\}$
in each coefficient therefore suffices. Expansion of the
Sylvester determinant gives
\(|N_{K/\QQ}r|\le R_0 H^{12}\), where \(R_0=(12!)^k(36G\Gamma_K)^{12k}\).

The same inequality holds if $g_I$ is a nonzero constant.
At each prime we need the bound $v(r)$ for at most six nodes.
At the others $v(\Delta_M)$ suffices. Thus the additive term
above may be taken to be $kM\log|\Delta_M|$.

Choose \(M=6k+3+\lceil72/\xi\rceil\), put \(m_0=M-6k-3\), and let \(V_M\) be the
maximum row-sum norm of the inverses of the seven-node Vandermonde matrices. At any
one embedding at most six evaluations can have norm less than
\(g_0\|\Psi_C\|_\sigma/V_M\). Seven would contradict interpolation.

At most three centres lie in the containing plane, since its pullback to \(v(t)\) has
degree at most three and is nonzero. Among the at least \(m_0\) remaining nodes choose one with
smallest \(\Nm I_t\). The product bound on these ideals gives \(\Nm I_t\le
(R_0^6|\Delta_M|^{kM})^{1/m_0}H^{72/m_0}\), where \(72/m_0\le\xi\).

Thus we may take
\[
 c(K,\xi)=(g_0/V_M)^k(R_0^6|\Delta_M|^{kM})^{-1/m_0},
 \qquad a(K,\xi)=(1+M^3+18)^k .
\]
The projection has coordinates \(x_i-v_i(t)x_0\). A centre outside the containing
plane identifies the latter with \(\PP^2\).
\end{proof}

\begin{rema}\label{rem:conic-min}
The minimum \(g_0\) in Lemma~\ref{lem:conicproj} comes from the compact parameter
space of plane conics, including double lines. It is a fixed real algebraic
optimization in the twenty Cayley coefficients and the plane coordinates, using real
and imaginary parts.

The nonplanarity argument proves positivity without a numerical lower bound. Only the
coefficient in the single-conic estimate uses this minimum.
\end{rema}

\subsubsection{}

How does a surface constrain the number of conics of small height? A plane containing
a smooth conic cuts the cubic in that conic and a residual line. Once this line is
fixed, the planes form a pencil parametrized by \(\PP^1\).

The line bundle \(\mathcal O(1)\) is the hyperplane bundle on a projective space,
whose linear sections cut hyperplanes. The pullback of \(\mathcal O(1)\) under a map
defined on \(\PP^1\) by degree-three binary forms without a common zero is \(\mathcal
O_{\PP^1}(3)=\mathcal O(1)^{\otimes3}\).

This fixes the degree convention for the pencil image.

\begin{prop}\label{prop:conics}
For fixed \(K\) and every \(\eta>0\), a smooth \(K\)-conic in \(\PP^3\) satisfies
\[
 N_K(C,T)\ll_{K,\eta}T^\eta(1+T H_K([\Psi_C])^{-1/4}).
\]
On a geometrically integral non-ruled cubic surface in the same coordinates the number
of smooth \(K\)-conics of Chow height at most \(R\ge2\) is
\(O_{K,\eta}(R^{2/3+\eta})\). All constants are uniform in the surface and the conics.
\end{prop}

\begin{proof}
Use Lemma~\ref{lem:conicproj} and \eqref{eq:plane-conic} with loss \(\eta/2\). If
\(H\le T^8\), then \(H^{\xi/4}\le T^{2\xi}\). If \(H>T^8\) and \(\xi<1/2\), then \(T
H^{-(1-\xi)/4}\le1\). Take \(\xi<\min(1/2,\eta/4)\). This proves the first assertion
with the additive term retained.

For the second assertion, the plane of a smooth \(K\)-conic cuts out the conic and a
residual \(K\)-line \(L\). The non-ruled surface has finitely many geometric lines,
uniformly bounded by the Fano equations above. Fix \(L\). A plane in its pencil has
equation \(m_t=t_0m_0+t_1m_1\).

If \(F\) is the surface equation, the Chow form of the plane section at a test line
\(v\wedge w\) is
\[
 F(m_t(v)w-m_t(w)v).
\]
It is cubic in the Pl\"ucker coordinates and cubic in \(t\). For each parameter it
factors in the Grassmannian coordinate ring as the fixed linear Chow form of \(L\)
times the quadratic Chow form of the residual conic.

This also follows by restricting to lines meeting the plane properly and taking
intersection multiplicities. Multiplication by the fixed line form is an injective
linear map between the fixed degree-two and degree-three pieces. Inverting it on its
image gives binary cubics as coefficient coordinates for the residual cycle.

These coordinates have no common geometric zero because every plane section is proper,
and any nonzero plane-section cycle has a test line disjoint from it. Thus the
pullback of the hyperplane bundle on the Chow coefficient space is \(\mathcal
O_{\PP^1}(3)\).

If there is a smooth member, smooth members form a nonempty open set and each
determines its plane. In characteristic zero the map is consequently birational onto
an integral cubic curve. The curve theorem \cite[Theorem 1]{BCK2025} counts the
rational Chow points directly. Smooth conics are determined by their Chow points.

Summing over the bounded number of residual lines proves the estimate.
\end{proof}

Let $C_1,\ldots,C_m$ be distinct smooth $K$-conics on this
surface, ordered by increasing Chow height. We count a point
once on each conic containing it. For $t=2/3+\eta$ the number
$N(R)$ of conics of Chow height at most $R$ satisfies
$N(R)\le C_D R^t$ for $R\ge1$, where
\[
 C_D=2^t\,9D c_1(K,19)\,3^{2k/3}\,3^\eta(12/(\mathrm e\eta))^{12}.
\]
Indeed each of at most \(D\) lines gives one cubic image in \(\PP^{19}\).
Equations~\eqref{eq:bck-curve} and~\eqref{eq:absorb-log} give this coefficient for
\(R\ge2\). Enlargement to \(R=2\) covers \(1\le R<2\).

For \(\xi=\min(1/4,\eta/8)\) let \(a=a(K,\xi)\) and \(c=c(K,\xi)\) be the projection
constants. The coefficient in the first estimate of Proposition~\ref{prop:conics} may
be taken as \(C_C=4 C_{K,1,2}D_{1,2}(\eta/2)a^{\eta/2}\max(1,a c^{-1/4})\) for
\(T\ge2\).

The \(i\)-th height is at least \((i/C_D)^{1/t}\), so the total is at most
\[
 C_C T^\eta\left(m+
      \frac{T C_D^{1/(4t)}}{1-1/(4t)}m^{\,1-1/(4t)}\right).
\]
Here \(1-1/(4t)=5/8+3\eta/(8t)\), the exponent used below.

\subsubsection{}

How does this coefficient height compare with the metric used in the slope method? For
a Hermitian vector bundle \(\bar E\) over \(\operatorname{Spec}\OK\), \(E\) is a
finite projective module, with inner-product norms at infinity compatible with
conjugation. The determinant line has the induced determinant norms.

For a \(K\)-basis \(s_1,\ldots,s_r\) in \(E\), put \(s=\bigwedge s_i\). Its normalized
Arakelov degree is
\[
 \widehat{\deg}_{\rm n}(\bar E)
   =k^{-1}\left(\log\#(E/\textstyle\sum\OK s_i)
                -\sum_{v\mid\infty}n_v\log\|s\|_v\right).
\]
The slope is \(\widehat{\deg}_{\rm n}(\bar E)/r\). In degree \(D'\) Liu uses the
saturated lattice of restricted sections with the quotient of the John norm on the
original forms. The John unit ball is the largest-volume ellipsoid in the sup-norm
ball.

The normalized degree (or the slope) of this lattice as a function of \(D'\) is the
arithmetic Hilbert--Samuel function \cite[\S\S2.2--2.4]{liu}.

Liu compares the arithmetic height with the height of the Cayley form and gives
covering and point-counting bounds for hypersurfaces in linear subspaces
\cite[Proposition~3.4, Theorem~4.10 and Corollaries~4.12--4.14]{liu}.

For the conic components of his projective auxiliary intersection, Liu sums
his single-conic estimate using the height distribution of the conics
\cite[(37), Corollary~7.7 and Theorem~7.8]{liu}. His covering argument uses the arithmetic Hilbert--Samuel
estimate of \cite[Theorem~5.7]{Liu2024b}, as explained in \cite[\S2.4.3]{liu}.

Here \eqref{eq:ps-raw} follows from the determinant theorem of Paredes and Sasyk.
Lemma~\ref{lem:conicproj} controls the height of the equation in a moving plane at
every place, and Proposition~\ref{prop:conics} counts the cubic Chow image of the
pencil in the original coordinates.

\section{Cubic threefolds}\label{sec:low}

\subsection{Singular plane sections}

We shall prove Theorem~\ref{thm:three} by summing over
hyperplanes of small height. We begin with two estimates for
affine sections, needed later in \S\ref{sec:strong} when we
retain the height of the cubic equation.

How can a singular line help to count points on an affine
surface? We shall choose a pencil of planes meeting the line
in the affine chart. All the sections will then be singular,
with the same three distinct smooth points at infinity.

For a cubic \(F\), put \(D_hF=\sum h_i\partial_i F\). Its vector vertex is
\(V_0=\{h:D_hF\equiv0\}\). In characteristic zero the cubic is constant on cosets of
\(V_0\). It is a cone if \(V_0\ne0\). Its vertex is \(\PP(V_0)\), and its vertex-free
base is the cubic in the projectivization of the quotient.

In \(n\) coordinates the base has dimension \(s-2\), where \(s=n-\dim V_0\). A
generator through a point vertex joins it to a point of the base.

We write \(D_j\) for~\eqref{eq:dimension-growth} on cubics of dimension \(j\), and
\(C_m\) for that estimate when the vertex-free base has dimension \(m\), with a
constant depending on the original ambient dimension.

In an affine slice, relative width \(B\) means that each embedding has radius at most
\(b B^{1/k}\), with a fixed enlargement \(b\). Its scalar grid has size at most
\((1+2b)^k B\) by the packing argument of Lemma~\ref{lem:grid}.

\subsubsection{}

What does integrality impose on the normalization parameter of a singular cubic? In a
plane meeting infinity transversely, the denominator of this parameter has three
different roots. Two of the corresponding linear factors determine the parameter.

For the coefficient bounds used here, if \(m\) monomials of degree at most \(e\) are
evaluated at points of radius \(R\ge1\), each \((m-1)\)-row minor has modulus at most
\((m-1)!R^{e(m-1)}\) at each embedding.

In particular an affine plane cubic determined by its points has a representative of
modulus at most \(9!\max(1,bB^{1/k})^{27}\). A resultant of degrees \(a_1,a_2\) with
entries of modulus at most \(H\ge1\) is at most \((a_1+a_2)!H^{a_1+a_2}\), by its
Sylvester determinant.

\begin{lemm}\label{lem:singular-plane-affine}
Let $C$ be a geometrically integral singular affine plane cubic
whose projective closure meets the line at infinity in three
distinct smooth geometric points. For every $\eta>0$, the
number of integral points of $C$ in a box of relative width
$B$ is $O_{K,b,\eta}(B^\eta)$. The same estimate holds for
$C$ in an affine plane in three-space, with the box taken in
the original three coordinates.
\end{lemm}

\begin{proof}
Drop a coordinate with nonzero coefficient in the plane equation. The other two
original affine coordinates give an isomorphism of that plane with the affine plane
over the ground field and carry its integral points to integral points.

With more than nine points, the ten cubic monomials in homogeneous coordinates give a
unique equation up to scalar by B\'ezout. Its minors give integral coefficients of
conjugate size \(B^{O_K(1)}\). Its unique geometric singularity descends to \(K\) and
has polynomial height.

To bound it, take two coprime bounded linear combinations of the partial derivatives
and eliminate from these two quadrics. On a chart a generic bounded linear coordinate
has its values among the roots of a nonzero bounded-degree resultant of polynomial
coefficient height.

Repeating for independent coordinates bounds the height of every isolated point of
this intersection. Move the singularity to \([0:0:1]\) by a matrix and inverse of
polynomial height. In coordinates with equation \(zQ_2(s,t)+Q_3(s,t)=0\), the
normalization is \([sQ_2:tQ_2:-Q_3]\), with \((Q_2,Q_3)=1\).

In the original chart this gives three integral binary cubics \(P_0,P_1,P_2\) without
common zero, of polynomial coefficient size. The affine denominator \(P_0\) has three
distinct geometric roots by transversality at infinity.

Aside from the singularity, the inverse parameter is projection from that point. Thus
the parameters of points in the box have balanced representatives \(s,t\) of
polynomial size and coordinate ideal in a fixed list. Integrality gives \(P_0(s,t)\mid
P_i(s,t)\) for both numerators.

A bounded linear combination of the numerators coprime to \(P_0\) gives binary
resultant identities for \(r s^m\) and \(r t^m\), with fixed \(m\) and a common \(0\ne
r\in\OK\) of polynomial norm (the homogeneous Sylvester identities suffice).

Accordingly \((P_0(s,t))\) divides the fixed ideal \((r)(s,t)^m\) for each ideal
class. After a bounded binary change take \(a=P_0(1,0)\ne0\). In the splitting field
of degree at most six over \(K\), write \(a^2P_0(s,t)=\prod_{i=1}^3(as-\alpha_i t)\).

The \(\alpha_i\) are distinct algebraic integers of polynomial size, by the monic
polynomial with roots \(a\) times the roots of \(P_0(X,1)\). Each of two distinct
linear factors has its ideal dividing a fixed ideal of polynomial norm. All its
conjugates are polynomially bounded.

The divisor and unit argument of Proposition~\ref{prop:quadric} gives
\(O(B^{\eta/2})\) possible values for each after adjusting the internal loss. The two
values determine \(s,t\). This proves the asserted estimate per plane.
\end{proof}

\begin{lemm}\label{lem:singular-line-slice}
Let the top part of an affine cubic surface be a geometrically integral ternary cubic.
If the projective closure contains a singular line, its integral box count is
\(O_{K,b,\eta}(B^{1+\eta})\).
\end{lemm}

\begin{proof}
Choose a line in the plane at infinity meeting \(G=0\) in three distinct smooth
points, using a bounded integer grid for its normal. Transversality is a nonempty open
condition of bounded degree. The singular line meets infinity in a singular point of
\(G=0\), hence misses the test line.

The affine planes parallel to the test line form a pencil whose integral parameters in
the box take \(O_K(B)\) values. Each plane meets the singular line in an affine point
and cuts a singular cubic. Any geometrically reducible section contains a line through
one of the three smooth points at infinity.

At such a point all surface lines are in its tangent plane, which cuts the integral
surface in a cubic curve. There are at most nine such lines in all and each belongs to
just one affine section. Each exceptional section contributes \(O(B)\) by the grid bound.

Lemma~\ref{lem:singular-plane-affine} applies in each remaining plane. Multiplying its
bound by the number of parameters gives the exponent \(1+\eta\).
\end{proof}

\subsection{Translated cones over a smooth cubic}

How does the location of an affine vertex affect the number of generator directions?
Use the coefficient height at the scale of the given box. A ternary discriminant
measures both the denominator of the vertex and the enlargement parallel to it.

Consider a cone over a smooth plane cubic. The vertex is a single affine \(K\)-point
\(v\), since a vertex at infinity would make \(G\) a binary form, and uniqueness gives
descent. Then \(f(x)=G(x-v)\) after fixing the same scalar.

Evaluate the monomials of degree at most three on the box points. If there is a
relation independent of \(f\), a proper intersection gives \(O(B)\) points. Otherwise
minors represent \(f\) with integral polynomially bounded coefficients.

Scale to a fixed representative \(\mathfrak b\) of its coefficient ideal, balancing
that scalar by units. The same polynomial bound holds. Put \(R=B^{1/k}\) and
\[
 M_\sigma=\max_{0\le i\le3}R^{i-3}\|\sigma(f_i)\|_\infty,\qquad
 M=(\Nm\mathfrak b)^{-1}\prod_{\sigma:K\hookrightarrow\mathbb C} M_\sigma ,
\]
where \(f_i\) is the homogeneous part of degree \(i\). A bounded integral translation
makes \(f(0)\ne0\), changing \(M\) and the enclosing box by bounded factors. The
inverse translation gives the lower comparison as well. Use these translated
coordinates henceforth.

Every generator line containing two different integral points has a direction of
relative height \(J\ll_K B\), by subtraction. After normalizing and balancing its
direction vector, differences of points are multiples of that vector by elements of a
fixed fractional ideal in a box of relative width \(O(B/J)\).

Thus the line contributes \(O_K(1+B/J)\). The directions lie on the smooth plane cubic
\(G=0\), which has $O_K(T^{2/3})$ directions up to height $T$ by
Corollary~\ref{cor:remaining-cubics}. Dyadic summation bounds the points on all these lines by \(O_K(B)\).

\subsubsection{}

How does the discriminant bound the volume of the direction lattice? The discriminant
of a ternary cubic is a fixed normalization of the resultant of its three partial
derivatives. It vanishes exactly when the corresponding plane curve is singular.

Write \(\mathfrak d_v=\{a\in\OK:av\in\OK^3\}\), \(q=\Nm\mathfrak d_v\),
\(s_\sigma=\max(1,\|\sigma v\|_2/R)\), and \(S_\infty=\prod_\sigma s_\sigma\).

\begin{lemm}\label{lem:cone-disc}
The denominator and the archimedean elongation satisfy
\begin{equation}\label{eq:conedisc}
 q S_\infty\ll_K M .
\end{equation}
Directions with three independent representatives admit integral frame coordinates of
relative widths \(V_i\ge1\) with \(V_1V_2V_3\ll_K q B^3 S_\infty\).
\end{lemm}

\begin{proof}
The ternary cubic discriminant \(\Delta(G)\ne0\) has coefficient degree and
determinant weight both twelve. Indeed the resultant of its three quadratic
derivatives has degree four in each, with determinant weights four on their linear
combinations and eight under change of their three variables.

At a finite place with denominator exponent \(e>0\) take local unimodular coordinates
with \(v=\pi^{-e}e_1\). Expand \(G=\sum x_1^i G_{3-i}(x_2,x_3)\). Putting \(x_1=0\) in
\(G(x-v)\) shows that \(\pi^{-ie}G_{3-i}\) has coefficients in \(\mathfrak b\), by
separation according to degree.

Hence \(v_{\mathfrak p}(\Delta(G))\ge12(e+v_{\mathfrak p}(\mathfrak b))\). For \(e=0\)
use \(G=f_3\) directly. At an infinite place apply a unitary (or real orthogonal)
change with first axis along \(\sigma v\) to \(R^{-3}\sigma f(Rx)\).

The same coefficient comparison, together with its top part when \(\|\sigma v\|_2\le
R\), gives \(|\sigma\Delta(G)|s_\sigma^{12}\ll M_\sigma^{12}\). Multiplication over
places proves \eqref{eq:conedisc}.

For an original point \(x\ne v\) write \(x-v=t d\) with direction ideal
\((d_i)=\mathfrak c\) in the fixed list. Since \(\mathfrak d_v (t)\mathfrak c\) is
integral, unit balancing of \(t\), accompanied by the inverse change of \(d\), gives
\(|\sigma t|^{-1}\ll_K q^{1/k}\) at every embedding.

The archimedean body for \(d\) has two transverse radii \(O((qB)^{1/k})\) and
longitudinal radius \(O((qB)^{1/k}s_\sigma)\).

At \(\mathfrak p^e\Vert\mathfrak d_v\), the locally primitive direction lies modulo
\(\mathfrak p^e\) in the rank-one direct summand generated by the primitive vector
\(\pi^e v\), since \(\pi^e(x-v)\equiv-\pi^e v\). Thus the direction vectors in
\(\mathfrak c^3\) lie in a sublattice of index \(q^2\).

Scaling the radii to one gives covolume comparable to \(1/(qB^3S_\infty)\) in the
scaled real space.

If the box directions span fewer than three dimensions over \(K\), their number is at
most three by a line section of the cubic. Otherwise take three independent minimum
vectors in the scaled lattice, with lengths \(\mu_i\ll1\). Scalar multiplication at
embeddings commutes with the changes of metric.

Multiplying each vector by a fixed integral basis of \(\OK\) compares successive
blocks of \(k\) real minima with \(\mu_i\). The reverse inequality follows from the
real dimension of the span of fewer than \(i\) independent \(K\)-vectors.

Minkowski's second theorem in the scaled real space, in the product form of \cite[\S2,
(2.2)]{Browning_Heath05}, shows \((\prod\mu_i)^k\asymp\operatorname{covol}\), so their
\(\OK\)-span has bounded index in the prescribed lattice.

In the frame divided columnwise by \(\mu_i\), each archimedean determinant is bounded
above and the product of their absolute values is bounded below, by this same covolume
comparison. Hence all the inverse matrices are bounded.

After clearing a bounded index the directions have integral frame coordinates of
widths \(V_i\asymp_K\max(1,\mu_i^{-k})\) satisfying
\[
 V_1 V_2 V_3\ll_K q B^3 S_\infty .
\]
The changes of coordinates used for the cubic itself are the three original integral
columns, before the real rescaling. Their sizes, those of the transformed cubic, and
all \(V_i\) are polynomial in \(B\), by \eqref{eq:conedisc}. The transformed ternary
cubic is smooth.
\end{proof}

\subsubsection{}

Which determinant exponent suffices in a rectangular box? The weight of the leading
cubic monomial enters the archimedean estimate. A single local parameter supplies the
divisibility at a smooth prime.

\begin{lemm}\label{lem:rectangular-curve}
For completeness, a smooth ternary cubic of polynomial coefficient size has
\begin{equation}\label{eq:unequalcurve}
 O_{K,\eta}\big(B^\eta(V_1V_2V_3)^{2/9}\big)
\end{equation}
projective points represented in such widths, with constants also depending on the
fixed polynomial bounds.
\end{lemm}

\begin{proof}
Normalize the integral coordinate ideal to a fixed representative, balancing the
scalar. As the original ideal was integral, this enlarges the widths by at most a
field constant. Write \(w_i=\log_B V_i\) in descending order.

In a monomial order refining weighted degree in the fixed homogeneous degree, let
\(x^\alpha\) be a term of highest weight of the cubic. Smoothness at the first
coordinate point if it lies on the cubic ensures \(x_1^3,x_1^2x_2,x_1^2x_3\) do not
all have zero coefficient. Thus \(\alpha\cdot w\ge 2w_1+w_3\ge\sum w_i\).

Of the degree \(t\) monomials, those not divisible by \(x^\alpha\) give \(m=3t\)
independent sections for \(t\ge3\). The total exponent of coordinate \(i\) in them is
\(tm/3+(1-\alpha_i)\binom{t-1}{2}\). Consequently their total weight divided by
\(m(m-1)/2\) is at most \(2\sum w_i/9+O(1/t)\).

Choose a prime ideal of norm \(P\asymp B^\eta(V_1V_2V_3)^{2/9}\) avoiding the nonzero
discriminant and the representative ideals. Its existence follows from the polynomial
bounds and \cite[(2.14)]{ParedesSasyk2022}.

For \(m\) points in one residue class divide the evaluation rows by the \(t\)-th power
of a unit coordinate locally. At the common smooth reduction a single affine
coordinate is a parameter. The integral implicit function expansion about one lift
expresses every row as a series in the parameter difference in \(\mathfrak p\).

In a determinant the chosen exponents must be distinct, so the valuation is at least
\(0+\cdots+(m-1)\). Division by the unit has preserved the valuation. The original
determinant has absolute norm at most a constant depending on \(K,t\) times \(B\) to
the total weight.

First choose \(t\) large in terms of \(\eta\) and the width exponents. All such
determinants vanish for sufficiently large \(B\). There is then an independent
covering section of degree \(t\) in each class, including classes with fewer than
\(m\) points. B\'ezout bounds that class by \(3t\) points.

The smooth cubic has \(O(P)\) residue points by the grid bound on affine charts. This
proves \eqref{eq:unequalcurve}.
\end{proof}

\begin{lemm}\label{lem:affineruled}
Let $f\in K[x_1,x_2,x_3]$ have degree three and suppose that
its highest part defines a smooth plane cubic. If the projective
closure of $f=0$ is a cone, the number of affine integral points
in the box is $O_{K,b}(B)$, uniformly in $f$.
\end{lemm}

\begin{proof}
Remove the vertex and the generators containing at least two
integral points. The sum over directions at the beginning of
this subsection bounds their contribution by $O(B)$. It remains
to count the generators containing just one point.

For \(M\ge B\), choose a rational prime \(l\asymp R\) not dividing the nonzero norm of
\(f(0)\), using its polynomial bound and the prime number theorem. The injection
\(x\mapsto[l:x]\) gives relative point height \(O_K(B)\) on the integral cubic with
form \(\sum l^i f_i(X)X_0^{3-i}\).

Its coefficient ideal is \(\mathfrak b\), by the choice of \(l\), and its relative
coefficient height is comparable to \(B^3M\). By \eqref{eq:surface-auxiliary} its
auxiliary intersection has degree \(O_{K,\eta}(B^{5/(6\sqrt3)+\eta})\), say \(O(u)\).

A plane avoiding the vertex cuts the cone in a plane cubic isomorphic to the base. A
plane through it cuts out generator lines. Thus there is no geometrically integral
conic on the cone, and any line is a generator. Pull the auxiliary equation back to
the original affine coordinates.

The remaining generators contribute \(O(u)\), since each has at most one original
point. Conjugate components contribute \(O(u^2)\). The affine curve estimate \cite[Corollary
12, (28) and (36)]{BCK2025}, split at degree \(\log(3B)\), gives the bound
\(O_{K,\eta}(B^\eta(u^2+uB^{1/3}))\) for degrees at least three.

Both powers are below \(B\) for sufficiently small \(\eta\).

Suppose now that $M<B$. If the remaining directions lie on
a line, there are at most three by B\'ezout. Otherwise
Lemmas~\ref{lem:cone-disc} and~\ref{lem:rectangular-curve} bound
their number by $O(B^{2/3+\eta}M^{2/9})=O(B^{8/9+\eta})$.
Taking $\eta<1/9$ proves the assertion in this case.
\end{proof}

\begin{rema}\label{rem:slice-coefficients}
Three coefficients enter this count. The factor for the binary divisor estimate is the
one in Lemma~\ref{lem:factor-pairs} with splitting degree at most \(6k\).

For the direction body take the maximum of the norm of the ternary discriminant on the
unit coefficient cube after unitary changes of coordinates, and then its \(k/12\)-th
power in~\eqref{eq:conedisc}.

The undetermined threshold in~\eqref{eq:unequalcurve} is the first dyadic interval in
the prime ideal estimate \cite[(2.14)]{ParedesSasyk2022} with more primes than the
polynomially bounded discriminant can exclude. Its dependence is on \(K,\eta\), the
width exponents and the coefficient bound.
\end{rema}

\subsection{A short hyperplane through a point}

What changes over a number field in the five-variable theorem? Browning and
Heath-Brown prove the uniform estimate for hypersurfaces in five variables over
\(\QQ\) \cite[Theorem~3]{Browning_Heath05}.

For general \(K\) we use the saturated normal lattice of a balanced representative and
sum surface bounds over its short hyperplanes.

A domain is normal if it is integrally closed in its fraction field. For a variety
this is required of every local ring. The normalization of an integral variety uses
those integral closures on affine charts. The depth of a local ring is the maximal
length of a regular sequence in its maximal ideal.

Serre's conditions \(S_i\) require depth at least the minimum of \(i\) and the local
dimension, and \(R_1\) requires regularity in codimension at most one.

\subsubsection{}
Which height bound should we use in the coordinates of a
section? We shall see that the first minimum of the section
divides the original bound $B$. Write $L_i=\lambda_i^k$ for
the relative minima in increasing order. We call a $K$-basis
of integral columns realizing these minima a minimum frame.
As before, width $T$ means radii $O(T^{1/k})$ at infinity.

\begin{lemm}\label{lem:section-frame}
Let $U\subset K^n$ have rank $r$. There is a minimum frame
$u_1,\ldots,u_r$ of $U$ such that
\[
 \prod_{i=1}^r L_i\asymp J_U,\qquad
 H_K([z_1:\cdots:z_r])\ll B/L_1
 \quad\text{if}\quad H_K\bigl([\textstyle\sum z_i u_i]\bigr)\le B .
\]
The number of points of height at most $B$ on $\PP(U)$ is
$O(B^{r-1}+B^r/J_U)$.
\end{lemm}
\begin{proof}
Take independent columns realizing the minima. Of the ordinary real
successive minima, the one of index $k(i-1)+1$ is at least a constant
times $\lambda_i$, since a space of rank $i-1$ has real dimension
$k(i-1)$. Minkowski's second theorem and Lemma~\ref{lem:covolume}
give the upper bound for the product. The minors give the reverse
bound.

For an integral balanced representative $x=\sum z_i u_i$, the vector
of minors obtained on replacing column $i$ by $x$ is $z_i$ times
the original vector of minors. Take the height of the tuple of all
these vectors. It equals $H_K([z])J_U$. Integrality at finite places
and expansion at the other places bound it by
$O(B\prod_{j>1}L_j)$. Finally, representatives spanning a proper
subspace contribute $O(B^{r-1})$ by the grid bound. If they span $U$, use
$r$ independent representatives in the volume argument of
Corollary~\ref{cor:line}.
\end{proof}

A direction of height $R$ has $O(T/R)$ nonzero integral representatives
of width $T$. Indeed, the difference of any two has archimedean
radius at least $R^{1/k}$ by the product formula. Pack balls in the
real space of dimension $k$ belonging to that direction. Consequently
a projective bound $M R^a$ with $a>1$ gives $O(MT^a)$ nonzero vectors
in the cone, by summation over powers of two up to a fixed multiple
of $T$. We use dyadic intervals for positive heights and widths
throughout.

\begin{lemm}\label{lem:all-shears}
There are $O(D^n)$ subspaces of rank $r$ in $K^n$ with $J_U\le D$.
For hyperplanes in $K^{r+1}$ and $0<p<r$ one has
\begin{equation}\label{eq:hyper-moment}
 \sum_{J_U\le D}L_1(U)^{-p}\ll_{K,r,p} D^{r+1-p/r}.
\end{equation}
\end{lemm}
\begin{proof}
Fix dyadic intervals for the $L_i$ and put $E=\prod L_i$, using
their lower ends. The columns lie in boxes containing $O(E^n)$
matrices. For each $i<j$ add to column $j$ a multiple of the
original column $i$, the multiplier being integral of width
$L_j/L_i$. An integral basis of $\OK$ supplies $\gg L_j/L_i$
choices. The resulting matrices are distinct and lie in fixed
enlargements of the boxes. Thus we can divide by
\begin{equation}\label{eq:all-shears}
 \prod_{i<j}L_j/L_i
       =\prod_{i<r}(L_{i+1}/L_i)^{i(r-i)} .
\end{equation}
For given ratios and $E$ there is at most one first scale. All
the sums over ratios converge, and $\sum_{E\ll D} E^n\ll D^n$.

For $X\le D$ a hyperplane with $L_1\le X$ contains a direction
of height $h\le X$. Its normal lies in a space of height $h$,
hence has $O(D^r/h)$ choices by Lemma~\ref{lem:section-frame}.
Summing over the directions gives $O(D^r X^r)$ hyperplanes.
Sum this estimate with weight $X^{-p}$ up to $D^{1/r}$ and
use the unweighted count above that threshold.
\end{proof}

\begin{lemm}\label{lem:bad-three-columns}
Let $Y=V(F)\subset\PP^{m+1}$ be a geometrically integral hypersurface
of fixed degree $b\ge2$, with $m\ge2$. At most $O(D^3)$ hyperplanes
of height at most $D$ cut a section which fails to be geometrically
integral.
\end{lemm}
\begin{proof}
Choose an $(m+2)\times3$ matrix $A$ of bounded integers for which
$F(Az)$ is geometrically integral. Indeed, successive general
sections are integral by Bertini \cite[Tags~0G4F and~0FD6]{stacks}.
Reducible ternary forms, including zero, form a closed cone, by
properness of the finitely many multiplication maps on projective
spaces of forms. One defining polynomial $P$ is nonzero at $F(Az)$.
Its degree is bounded in terms of $b$, so the grid lemma gives the
choice of $A$. We use this bounded choice also for other fixed
degrees and numbers of columns below.

Represent a hyperplane by a balanced integral row $a$ of width $D$.
There are $O(D^3)$ possibilities for $v=aA$. Fix $j$ with $a_j\ne0$.
The columns of $A-e_j v/a_j$ lie in the hyperplane. If its section
is bad, then $1/a_j$ is a root of
\[
                P\bigl(F((A-t e_jv)z)\bigr).
\]
This polynomial has nonzero constant term. To count the remaining
entries, the same test applies to every nonzero $a_i$, with $e_i$
in place of $e_j$. Each has boundedly many choices.
\end{proof}

\subsection{Linear divisors and points on short lines}

How many points can lie on the linear components of the
hyperplane sections just considered? Each such component is
a divisor on the original hypersurface.
Let $Y$ be as in Lemma~\ref{lem:bad-three-columns}, now with $b\ge3$.
A linear divisor means an $(m-1)$-plane contained in $Y$. We shall
need the following estimates also when the ambient $\PP^{m+1}$ is
a linear subspace of a larger projective space. Heights are always
taken in the given coordinates.

\begin{lemm}\label{lem:linear-divisors}
For $R\ge1$ the linear divisors defined over $K$ satisfy
\[
 \#\{\Pi:J_\Pi\le R\}\ll R^{2/b},\qquad
 \sum_{J_\Pi>R}J_\Pi^{-1}\ll R^{2/b-1}.
\]
Those with $J_\Pi\le B^{b/2}$ together contain $O(B^m)$ points
of height at most $B$. If each divisor contains at most $W^b$
members of a selected set of such points, the contribution of
any $q$ divisors is
\begin{equation}\label{eq:linear-cap}
             \ll qB^{m-1}+W^{b-2}B^{2m/b}.
\end{equation}
\end{lemm}
\begin{proof}
In the Grassmannian the condition $F|_\Pi=0$ has bounded degree
on each standard chart. All component degrees in the Pl\"ucker
embedding are therefore bounded. Every positive-dimensional
irreducible family of divisors sweeps $Y$. Over a smooth point
the members are components of the tangent hyperplane section,
so there are at most $b$. Thus the family is a curve. If the
incidence over its normalization has generic degree $a$ over $Y$,
its Pl\"ucker degree is $ba$. Indeed, intersect with the Schubert
hyperplane of spaces meeting a general line. The line cuts $Y$ in
$b$ general points with $a$ preimages each. Eliminating the fibre
coordinates gives the determinant defining the Schubert hyperplane,
with the same multiplicities. Linear inclusion of the ambient
space preserves this degree.

Apply Corollary~\ref{cor:remaining-cubics} to the parameter curves.
Isolated points and intersections of distinct conjugate curves
have bounded total degree. This proves the first estimate, and
dyadic summation gives the second. Lemma~\ref{lem:section-frame}
now gives the assertion for $J_\Pi\le B^{b/2}$. For the last
assertion use $W^b$ up to $R=B^m/W^b$ and sum
$B^{m-1}+B^m/J_\Pi$ above $R$. When $R<1$ use the bounded sum
of all reciprocal heights.
\end{proof}

\begin{lemm}\label{lem:capped-surface}
Let $Y\subset\PP^3_K$ be a geometrically integral surface
of degree $b\ge3$ and put $s=3/(2\sqrt b)$. There are $O(T^s)$
lines on $Y$ defined over $K$ whose union contains all but
$O(T^{1+s})$ points of $Y(K)_{\le T}$. If $\mathcal S$ is a
subset of $Y(K)_{\le T}$ with at most $W^b$ points on each
$K$-line, then
\[
                   \#\mathcal S\ll T^{1+s}+W^{b-2}T^{4/b}.
\]
Moreover every integral surface of degree $b\ge3$ in $\PP^N_K$
satisfies $N_K(Y,T)\ll_{K,N,b}T^2$.
\end{lemm}
\begin{proof}
By~\eqref{eq:ps-raw} the auxiliary degree is $u\ll T^s$, since
$h^{-\beta}(1+\log(2h))$ is bounded. The sum of the component
degrees is at most $bu$. Conjugate intersections contribute $O_b(u^2)$.
Use Corollary~\ref{cor:remaining-cubics} for conics. For
$3\le e\le\log(3T)$ use~\eqref{eq:bck-curve}, which gives
$O(T^{2/3}\log^{14}(3T))=O(T)$ per curve. For larger $e$ the same
bound summed over the curves gives $O_b(u^2\log^{12}(3T))$.
Since $s<1$, this is $O_b(T^{1+s})$. Apply~\eqref{eq:linear-cap}
to the lines. Without a restriction on their points use instead
Corollary~\ref{cor:line} and the convergent sum of reciprocal
heights. Projection and Lemma~\ref{lem:conjugates} give the last
assertion.
\end{proof}

\subsubsection{}
How do we remove the restriction on the number of points per
line? On a line of large height it follows from
Corollary~\ref{cor:line}. To count the other lines we shall
use the desired estimate on the same hypersurface at a smaller
height. The dependence on the induction constant is important.

\begin{lemm}\label{lem:short-line-induction}
Let $m\ge3$, $D=tB^{(m-2)/(m-1)}$, $0<t\le1$. Assume on $Y$ that
$N_K(Y,R)\le M R^m$ for $2\le R\le B/2$, where $M\ge1$.
For $B$ sufficiently large the number of points of $Y(K)_{\le B}$
on $K$-lines of height at most $D$ is at most
\[
                  A M B^2D^{m-1}=A M t^{m-1}B^m ,
\]
where $A$ is independent of $t,M,Y$. If for each fixed $t$
there are $O_t(B^m)$ remaining points, then $N_K(Y,B)\ll B^m$.
\end{lemm}
\begin{proof}
For the two minima of a line take dyadic widths $R\le S$.
Then $RS\ll D$ and both enlarged widths are at most $B/2$ for
large $B$. Count pairs of columns $x,y$ spanning such a line.
If $D_xF\ne0$, the estimate for the affine cone gives $O(MR^m)$
choices of $x$. The second column belongs to the proper
intersection $F(y)=D_xF(y)=0$, of affine dimension at most
$m$. Hence it has $O(S^m)$ possible values by the grid bound.
If $D_xF=0$, the first column belongs to the vertex. In this
case the grid bound gives $O(R^m)$ choices of $x$ and the
induction hypothesis gives $O(MS^m)$ choices of $y$.

The shear $y\mapsto y+c x$ gives $\gg S/R$ pairs per line in
fixed enlargements of the boxes. Thus there are $O(M(RS)^m R/S)$
lines. Sum first over the ratios and then over the products, with
weight $O(B^2/(RS))$ by Corollary~\ref{cor:line}. This proves the
estimate. Choose $t$ with $At^{m-1}\le1/2$ and then choose $M$ to
cover twice the remaining coefficient and the bounded initial
range. Induction on dyadic height intervals concludes the proof.
\end{proof}

\begin{theo}\label{thm:three}
For an integral cubic threefold $Y\subset\PP^N_K$ one has $N_K(Y,B)\ll_{K,N} B^3$.
\end{theo}
\begin{proof}
By projection and conjugate intersection assume $Y\subset\PP^4$
geometrically integral. First select points with at most $W^3$
on any $K$-line in $Y$. Remove points on planes of height at most
$B$, which together contribute $O(B^3)$ by Lemma~\ref{lem:linear-divisors}. Through
each remaining point take a hyperplane of height $\ll B^{1/4}$ by
Corollary~\ref{cor:short-normal}. There are $O(B^{3/4})$ bad
sections by Lemma~\ref{lem:bad-three-columns}. In each, a remaining
plane contributes $O(B^2)$ by Lemma~\ref{lem:section-frame}, a nonlinear
component $O(B^{2+1/5})$, and conjugate intersections $O(B^2)$.

On a good section take $T=cB/L_1$ by Lemma~\ref{lem:section-frame},
with $c$ large enough that $T\ge2$. The restriction on lines is
unchanged in these coordinates. In~\eqref{eq:hyper-moment} with
$r=4$, a term $T^p$ sums to $O(B^{5/4+15p/16})$. For
the first term of Lemma~\ref{lem:capped-surface} the difference
from the desired exponent is
\[
             3-\frac54-\frac{15}{16}\Bigl(1+\frac{\sqrt3}2\Bigr)
                 =\frac{26-15\sqrt3}{32}>0 .
\]
For the second term, $p=4/3$ gives exponent $5/2$. Thus
the selected set has cardinality
\begin{equation}\label{eq:cubic-three-cap}
                        O(B^3+WB^{5/2}).
\end{equation}
Off the lines of height at most $tB^{1/2}$ we can take
$W\ll_t B^{1/2}$ by Corollary~\ref{cor:line}. Apply
Lemma~\ref{lem:short-line-induction}.
\end{proof}

\section{Cubic fourfolds}\label{sec:fourfold}

\subsection{A ternary restriction of large height}

How much of the height $h=H_K([F])$ can be retained on a
plane section? For a normal cubic we seek a smooth plane
section whose equation has height $\gg h^{1-\xi}$. If
$h\ge B^\mu$ with $\mu>6-3\sqrt3$, a sufficiently small fixed
$\xi>0$ will then give an auxiliary degree strictly below
$B^{1/2}$ by a fixed power. We separate the choice of a smooth
section from the estimate of its height.

\begin{lemm}\label{lem:ternary-geometry}
For a normal geometrically integral cubic \(F\) and \(F(v_0)\ne0\), some plane through
\([v_0]\) cuts out a smooth ternary cubic. The discriminant in the other two columns
is a nonzero polynomial of bounded degree.
\end{lemm}

\begin{proof}
To check smoothness with the first column prescribed, start with an integral
hypersurface of dimension \(j\ge2\) obtained at an intermediate step, with equation
\(f\), \(f(v_0)\ne0\) and singular dimension at most \(j-2\). At a smooth point \(x\),
its tangent hyperplane contains \([v_0]\) only if \(D_{v_0}f(x)=0\).

This polar cuts the hypersurface properly since it has degree two and
\(D_{v_0}f(v_0)=3f(v_0)\ne0\). These tangent hyperplanes thus have parameter dimension
at most \(j-1\), while all hyperplanes through \([v_0]\) have dimension \(j\). A
general one cuts the old singular locus properly and introduces no new singularities.

Its section has singular dimension at most \(j-3\). A reducible projective
hypersurface of dimension \(j-1\) has intersecting components with intersection
dimension at least \(j-2\), and a repeated component is singular along that component.
Thus the section is integral and the argument iterates to a smooth plane cubic.

Consequently the plane discriminant in the two remaining columns is a nonzero
polynomial of bounded degree.
\end{proof}

\begin{lemm}\label{lem:smooth-ternary-height}
Fix $n\ge4$, $b\ge3$ and $\xi>0$. There is a finite set of
integral $n\times3$ matrices, depending only on $K,n,b,\xi$,
with the following property. For every geometrically integral
form $F$ of degree $b$ in $n$ variables, some matrix $A$ in the
set gives a geometrically integral ternary form $G(z)=F(Az)$ with
\[
                     H_K([G])\gg_{K,n,b,\xi}H_K([F])^{1-\xi}.
\]
If $b=3$ and $V(F)$ is normal, we can require $V(G)$ to be smooth.
\end{lemm}

\begin{proof}
Normalize the coefficient ideal to a fixed representative \(\mathfrak b\). Use vectors
\(v(t)=(1,t,t^E,t^{E^2},\ldots)\), with \(E\) a sufficiently large fixed integer.
Substitution encodes distinct monomials of any prescribed bounded degree in the affine
coordinates as distinct powers.

After setting the first coordinate to one this applies in particular to the
homogeneous form \(F\). At each infinite embedding, interpolation at any sufficiently
large fixed number of integer nodes shows that at most \(\deg F(v(t))\) nodes have
value smaller than a fixed multiple of the coefficient norm.

We can choose a bounded first column \(v_0\) working at every embedding, with
\(a=F(v_0)\ne0\).

For a normal cubic use the discriminant in
Lemma~\ref{lem:ternary-geometry}. In general, hyperplanes through
$[v_0]$ form a base point free system on the hypersurface. Projection
from $[v_0]$ is finite, so Bertini's irreducibility theorem applies
down to a curve. The general member is smooth on the smooth locus
and has no embedded components. As in
Lemma~\ref{lem:bad-three-columns}, take a nonzero polynomial test
for this choice of section. We may take a multihomogeneous part
in the two remaining columns, since the excluded set is invariant
under their separate dilations. Choose $E$ larger than $b$ and the
degree of the test in the second column. Substitution there into
a nonzero coefficient of the test excludes only boundedly many nodes.

At a finite place the minimum valuation of the coefficients of \(F(v(t))\) is
\(v(\mathfrak b)\). Among \(M_0\) integer nodes, at most \(\deg F(v(t))\) can have
excess evaluation valuation above \(v(\prod_{i<j}(j-i))\), by interpolation.

The excess of the ideal \((a,F(v(t)))\mathfrak b^{-1}\) is individually bounded by
\(v((a)\mathfrak b^{-1})\). Multiplying over the nodes, the sum of the logarithmic
norms of these ideals is therefore at most \(\deg F(v(t))\log(|\Nm a|/\Nm\mathfrak
b)+O_{M_0,K}(1)\).

Let $D_0=\deg F(v(t))$ and let $D_1$ bound the degree of the
nonzero coefficient of the geometric test after substitution.
Both bounds are fixed before we choose $M_0$. Take
$M_0>D_1+D_0/\xi+1$. At least $M_0-D_1$ nodes are admissible.
Since $|\Nm a|/\Nm\mathfrak b\ll h$, the preceding sum shows
that at one of them the ideal has norm $O_{K,n,b,\xi}(h^\xi)$.
The constant involves the product of the differences of the
nodes, as in Lemma~\ref{lem:conicproj}.

Use this node for the second column and choose the third on
a bounded grid where the test is nonzero. The first coefficient
of the restriction retains the required size at every infinite
place. The first two pure powers bound the norm of the content
ideal by $O((\Nm\mathfrak b)h^\xi)$. Taking the quotient gives
the asserted lower bound for the height.
\end{proof}

\subsubsection{}

Which curves can exhaust the auxiliary degree in one affine
slice? Consider first the case of a smooth ternary cubic at
infinity. A conic may meet it in two distinct points or have
a single point at infinity of multiplicity two.

For a finite separable map of smooth projective curves the ramification index at a
point is the order of pullback of a local parameter. The genus is the dimension of the
space of regular differentials. Here projection of a smooth plane cubic from one of
its points has degree two.

Riemann--Hurwitz gives total ramification \(2g-2-2(-2)=4\) in characteristic zero
since \(g=1\).

For a geometrically integral non-ruled cubic surface with geometrically integral
section at infinity, Liu bounds the number of smooth geometric conics tangent to
infinity by \(162\). For each smooth \(K\)-conic with two distinct geometric points at
infinity he proves the integral point bound \(O_{K,\eta}(B^\eta)\).

His estimate for a finite collection gives \(O_{K,\eta}(B^{1/\sqrt3+\eta})\) for the
geometrically integral conic components of his affine auxiliary intersection
\cite[Propositions~8.1 and~8.7, Theorem~8.8 and Corollary~8.10]{liu}.

When the degree of the auxiliary intersection is strictly
smaller than a square root of the width by a fixed power, we
can count the conics together with all the nonlinear curves.
For this purpose the curve at infinity need only be geometrically
integral.

\begin{lemm}\label{lem:large-slice-curves}
Let the highest homogeneous part of $f\in K[x_1,x_2,x_3]$
define a geometrically integral plane curve of degree $b\ge3$.
Suppose that the integral zeros of $f$ in the box of relative
width $B$ lie on a proper auxiliary intersection of degree
at most $A B^{1/2-\rho}$, where $A,\rho>0$ are fixed. Then
there are $O_{K,b,A,\rho}(B)$ such zeros.
\end{lemm}
\begin{proof}
Write $u$ for the degree of the intersection. Distinct conjugate
components meet in $O(u^2)$ points in all. By~\eqref{eq:bck-affine},
separating the degrees at $\log(4B)$, the nonlinear curves contribute
\[
          O\bigl((u^2+u B^{1/2})(\log(4B))^{\kappa_a+1}\bigr).
\]
This is $O(B)$.

Count one point per affine line. A line with further points has a
direction of height $R\ll B$ on the curve at infinity and at most
$O(B/R)$ further points by subtraction and packing. Through each
point at infinity there are boundedly many lines on the surface.
Indeed, a positive-dimensional family would sweep the integral
surface, making it a cone with that vertex. The highest part would
then be a binary form in suitable coordinates. In the finite case
the equations on directions bound their number. Now
Corollary~\ref{cor:remaining-cubics} gives a convergent sum of
reciprocal heights, since $2/b<1$.
\end{proof}

\begin{lemm}\label{lem:coarse}
Let $F$ be geometrically integral of degree $b\ge3$ in $d+2$
variables, $d\ge2$. If $h=H_K([F])\ge B^\mu$, then
\eqref{eq:dimension-growth} holds, with the constant also depending
on $\mu$, in the following ranges
\[
  b=3,\quad\mu>6-3\sqrt3,\qquad b=4,\quad\mu>0,\qquad
  b\ge5,\quad\mu=0 .
\]
\end{lemm}
\begin{proof}
Choose the ternary restriction $G$ of
Lemma~\ref{lem:smooth-ternary-height}, and complete its columns
to a bounded integral matrix of full rank. Its adjugate sends
balanced representatives into a box of comparable width.
Fixing the last $d-1$ coordinates gives $O(B^{d-1})$ affine
slices, all with highest part $G$. In particular each is
geometrically integral.

Put $h_0=H_K([G])$. At trivial modulus the first alternative in
\cite[Theorem~5.14]{ParedesSasyk2022} gives an auxiliary degree
\[
 \ll 1+\log(2B)+B^{1/\sqrt b} h_0^{-1/(2b\sqrt b)}
                  (1+\log(2h_0)+\log(2B)).
\]
Equivalently one can use~\eqref{eq:ps-raw} after the dilation in
Lemma~\ref{lem:affineruled}. If the evaluations already have a
second independent relation of degree at most $b$, use it. Otherwise
the minors of the evaluation matrix give polynomial height. Translate
by a bounded vector to make the constant coefficient nonzero and
dilate with a rational prime of size $\asymp B^{1/k}$ avoiding its
norm after integral normalization. The new coefficient height is
$\gg B^b h_0$ and the point height is $O(B)$, giving the displayed
bound by decreasing the height to this lower bound up to constants.

For $b=3$ take $\xi$ with $\mu(1-\xi)>6-3\sqrt3$, and otherwise
take $\xi=1/2$. Since $h_0\gg B^{\mu(1-\xi)}$, the exponent
$1/\sqrt b-\mu(1-\xi)/(2b\sqrt b)$ is strictly less than $1/2$.
The logarithms thus leave a fixed $\rho>0$ in
Lemma~\ref{lem:large-slice-curves}. Summing $O(B)$ per slice
proves the assertion.
\end{proof}

\subsection{Quotients by short vertex directions}

How does projection from the vertex affect the count? The
product of the widths in the quotient increases by a factor
comparable to the height of the subspace divided out. The
bound for the number of points in each fibre contains the
reciprocal factor. We must keep both until we multiply the
two estimates.

\subsubsection{}

How does a common-width estimate control an unequal box? Take a cone \(Z\) whose count
is uniform in all \(K\)-linear coordinates. Fix the last nonzero coordinate and reduce
the preceding coordinates modulo small ideals.

\begin{lemm}\label{lem:unequal-box}
Suppose \(Z\subset K^m\) is a cone and its nonzero integral vectors have the
common-width bound \(O_\delta(T^{u+\delta})\) for every \(\delta>0\), uniformly in all
invertible \(K\)-linear coordinate systems.

For \(1\le T_0\le T_m\le\cdots\le T_1\ll B^C\), let \(N_Z(T_1,\ldots,T_m)\) count the
integral vectors of \(Z\) in these relative widths. Then
\begin{equation}\label{eq:unequalbox}
 N_Z(T_1,\ldots,T_m)\ll_{K,m,C,\eta} B^\eta T_0^u\prod_{i=1}^m(T_i/T_0)
\end{equation}
with the same uniformity as the common-width bound.
\end{lemm}

\begin{proof}
Let \(j\) be the last nonzero coordinate and choose \(\tau>0\) small. For each \(i<j\)
use a prime ideal of norm comparable to \(B^\tau T_i/T_j\) which does not divide
\(z_j\). The norm of \(z_j\) is polynomially bounded.

Consequently only boundedly many primes in any such interval can divide it, and a
fixed list of one more prime in the interval suffices for all points. The prime ideal
theorem supplies the list.

One can also use rational primes \(p\asymp(B^\tau T_i/T_j)^{1/k}\) avoiding
\(\lvert\Nm_{K/\QQ} z_j\rvert\), chosen by successive applications of Bertrand's
postulate.

Then \(z_j\) is invertible modulo \(p\mathcal O_K\), and an integral basis gives
representatives for its \(p^k\) residue classes of archimedean size \(O_K(p)\).

For the prime-ideal construction, write the chosen ideal as \((\rho_i)\mathfrak a_i\)
in a fixed ideal class with \(\rho_i\) balanced, and choose an integral representative
\(b_i\) for \(z_i/z_j\) with \(|\sigma b_i|\ll_K(B^\tau T_i/T_j)^{1/k}\) using a
fundamental domain for that ideal.

Then \((z_i-b_i z_j)/\rho_i\in\mathfrak a_i\subset\OK\) has relative width
\(O_K(T_j)\). For each choice of primes and residues the change is homogeneous and
invertible over \(K\). The common-width bound and the elementary bound in the first
\(j\) coordinates give, apart from \(O(B^{(j-1)\tau+C\delta})\),
\[
 T_j^{\min(u,j)}\prod_{i<j}(T_i/T_j)
 = \biggl(\prod_{i\le j}T_i\biggr)T_j^{\min(u,j)-j}
 \le T_0^u\prod_i(T_i/T_0).
\]
Choose \(\tau,\delta\) so the loss is at most \(B^\eta\). Adding the zero vector
proves \eqref{eq:unequalbox} for the nonnegative exponents \(u\) used here.
\end{proof}

\begin{rema}\label{rem:unequal-prices}
For the rational-prime proof of~\eqref{eq:unequalbox}, suppose \(|\Nm z_j|\le cB^C\)
with \(c\ge1\). Take \(\tau=\eta/(2m)\), \(\delta=\eta/(2\max(1,C))\), increasing
\(C\) to bound every width exponent as well. At most \(J=\lfloor k(C+\log_2
c)/\tau\rfloor\) rational primes exceeding \(B^{\tau/k}\) divide this norm.

Bertrand's postulate applied in \(J+1\) successive dyadic intervals starting at
\((B^\tau T_i/T_j)^{1/k}\) supplies an admissible prime below \(2^{J+2}(B^\tau
T_i/T_j)^{1/k}\). Residues modulo \(p\OK\) have representatives \(\sum
a_\nu\omega_\nu\), \(0\le a_\nu<p\), of radius at most \(kWp\).

Put \(h=1+kW\) and \(L=(J+1)2^{k(J+2)}\). For \(i<j\) the primes
and residues give at most \(L B^\tau T_i/T_j\) choices. Each
\((z_i-b_i z_j)/p\) has archimedean radius at most \(hT_j^{1/k}\).

If \(C_0 T^{u+\delta}\) is the common-width bound on nonzero vectors,
the coefficient in~\eqref{eq:unequalbox} for these vectors is at most
\[
 \max(1,C_0)\,U_{K,m}(u,\delta,J),\qquad
 U_{K,m}(u,\delta,J)=mL^{m-1}
        \max\{h^{k(u+\delta)},(1+2h)^{km}\}.
\]
The two factors in the maximum come from the common-width estimate at
\(h^k T_j\) and the grid bound in \(j\) coordinates. The sum over the
last nonzero coordinate gives the factor \(m\).
\end{rema}

\subsubsection{}
Can we dispense with the factor $B^\eta$ in~\eqref{eq:unequalbox}
when the common exponent is $m-2$? The choice of a prime
avoiding a particular coordinate introduced this factor. We
now fix one prime once and for all and sum over the minimum
valuation of the three narrowest coordinates.

\begin{lemm}\label{lem:exact-box}
Suppose the common-width bound for the cone in
Lemma~\ref{lem:unequal-box} is $O(T^{m-2})$ in every linear
coordinate system, $m\ge3$. Then for $T_1\ge\cdots\ge T_m\ge T_0\ge1$,
\begin{equation}\label{eq:exact-box}
 N_Z(T_1,\ldots,T_m)\ll\prod_{i\le m-2}T_i
                \le T_0^{m-2}\prod_{i\le m}(T_i/T_0).
\end{equation}
\end{lemm}
\begin{proof}
Enlarge the last three widths to $U=T_{m-2}$. When these three
coordinates vanish the assertion follows by counting the others.
Fix a prime ideal $\mathfrak l$ of norm $q$. For each $a\ge0$
write $\mathfrak l^a=(\rho_a)\mathfrak a_a$ with $\mathfrak a_a$
in a fixed set of integral class representatives prime to $\mathfrak l$.
Balance by units so that $|\sigma\rho_a|\asymp q^{a/k}$.

Let $a$ be the least valuation of the last three coordinates.
Divide the three by $\rho_a$. They are integral of width
$O(U_a)$, $U_a=Uq^{-a}\gg1$, and one of them, say $w$, is a
unit at $\mathfrak l$. For $i\le m-3$ choose $q^{b_i}\asymp T_i/U_a$.
Group the vectors according to $z_i/w$ modulo $\mathfrak l^{b_i}$.
Each class has a representative $c_i$ of width $O(q^{b_i})$ by
the balanced fundamental domains of these ideals. Replace $z_i$ by
$(z_i-c_iw)/\rho_{b_i}$. These new coordinates are integral and of
width $O(U_a)$. The change in each group is linear and invertible.
Hence for fixed $a$ the total is
\[
      \ll U_a^{m-2}\prod_{i\le m-3}(T_i/U_a)
             =U q^{-a}\prod_{i\le m-3}T_i .
\]
The last power of $q$ makes the sum converge.
\end{proof}

\begin{lemm}\label{lem:shortquotient}
Let $V(F)$ be a geometrically integral hypersurface of dimension
$d$ and degree $b\ge3$. Let $U$ be an $a$-dimensional subspace
of its vector vertex with all relative minima $O(B)$. Suppose
the hypersurface in the quotient has dimension $e=d-a\ge1$
and satisfies~\eqref{eq:dimension-growth} uniformly in the
equation in every system of $K$-linear coordinates. Then
$V(F)$ satisfies the same estimate in dimension $d$.
\end{lemm}

\begin{proof}
In the saturated lattice of \(U\) the product of relative minima is comparable to its
Pl\"ucker height \(J_U\) by the minors and minima arguments above. The lattice
projected orthogonally at all embeddings onto the quotient has covolume comparable to
\(J_U^{-1}\), by the exact sequence of lattices with its orthogonal metric.

Its relative minima \(\nu_i\) are \(O(1)\), since the unit columns span. A minimum
frame has bounded index, and the argument before \eqref{eq:unequalcurve} with these
quotient norms gives integral frame coordinates (after multiplication by a fixed
integer) in boxes of relative widths \(T_i\asymp B\max(1,\nu_i^{-1})\).

Their product of excess factors is \(\prod(T_i/B)\asymp J_U\). Arrange the widths in
descending order and enlarge constants so that \(T_i\ge B\). All are polynomial in
\(B\) because \(J_U\ll B^a\). Each fibre in the original box contains \(O(B^a/J_U)\) vectors, by the
same full-rank lattice argument as in Corollary~\ref{cor:line}.

If $e>1$, summing the multiples of each direction as after
Lemma~\ref{lem:section-frame} gives $O(T^e)$ vectors. If $e=1$,
Corollary~\ref{cor:remaining-cubics} gives the sum
$\sum_{R\ll T} (T/R)R^{2/b}\ll T$ for degree $b\ge3$.
Thus~\eqref{eq:exact-box} with $m=e+2$ and $T_0=B$ bounds
the number of images by $O(B^eJ_U)$. On returning to the
original box we obtain
\[
                 N_K(V(F),B)\ll B^eJ_U\,\frac{B^a}{J_U}=B^d .
\]
\end{proof}

\subsubsection{}

How large can the vertex height be for a cubic surface base? In the quotient data each
nonzero monomial gives a weight inequality. The inequalities restrict the number of
vertex minima that can exceed \(B\).

\begin{prop}\label{prop:c2}
The bound \eqref{eq:dimension-growth} holds for a geometrically integral cubic
hypersurface of dimension at least two whose vertex-free base has dimension at most
two.
\end{prop}

\begin{proof}
Use the maximal vector vertex $V$ and put $H_F=H_K([F])$.
We can suppose $H_F<B^{9/10}$ by Lemma~\ref{lem:coarse}.
There are three or four essential variables, namely the dimension
of the quotient by $V$.

In a minimum frame of the orthogonal quotient lattice take integral lifts and
substitute them into \(F\). A coefficient \(G_\alpha\) of the resulting
cubic is integral after scaling \(F\) to its fixed integral coefficient-ideal
representative.

At infinity vertex components of the lifts disappear from all polarized coefficients.
Hence
\[
 G_\alpha\ne0\quad\Longrightarrow\quad
 1\le|\Nm G_\alpha|\ll_{K,n} H_F\prod_i \nu_i^{\alpha_i}.
\]
Write \(w_i=\log\max(1,\nu_i^{-1})/\log H\) in descending order with \(H=C_{K,n}H_F\).
The \(\nu_i=O(1)\) allow \(C_{K,n}\) so large that each occurring monomial has
\(\alpha\cdot w\le1\). Each \(w_i\le1\) since the cubic is essential.
In three variables $w_2\le1/3$, since otherwise every monomial
would contain the last variable. Also $w_1+2w_3\le1$. Thus
$J_V\ll H_F^{4/3}$. Two minima of $V$ exceeding $B$ are
impossible for large $B$. Dividing by the span of the short
vectors therefore leaves a curve or a surface, as required by
Lemma~\ref{lem:shortquotient}. We now consider four variables.

A variable of weight \(>1/2\) occurs linearly with quadratic derivative in the
remaining low-weight variables. Those derivatives are independent. With no such
variable \(\sum w_i\le2\). With one, \(w_1+2w_4\le1\) and \(w_2,w_3\le1/2\).

With two, \(w_2+w_3+w_4\le1\), since otherwise both derivatives would be multiples of
the lowest variable squared. Three would need three independent quadrics in one
variable. Thus \(J_V\asymp\prod\nu_i^{-1}\ll H_F^2\).

Two vertex minima exceeding \(B\) would give \(J_V\gg B^2\), since nonzero integral
vectors have relative minimum bounded below. This is impossible for large \(B\).
Divide by the span of the remaining short vertex vectors using
Lemma~\ref{lem:shortquotient}.

The quotient has dimension two or three, already treated, also when the short subspace
is zero.
\end{proof}

\begin{rema}\label{rem:minima-frame}
For these rectangular estimates let \(m\) be the \(K\)-rank, \(q=mk\), and \(W\) the
integral-basis bound of Corollary~\ref{cor:line}. In the Euclidean product norm the
real minima in block \(i\) lie between the \(i\)-th \(K\)-minimum \(\mu_i\) and
\(\max(1,W)\mu_i\).

For the real unit ball \(U_q\), Minkowski's second theorem gives
\[
 \frac{\operatorname{vol}(U_q)}{2^q}\prod_i\mu_i^k
 \le\operatorname{covol}\Lambda\le
 \frac{q!\operatorname{vol}(U_q)}{2^q}\max(1,W)^q\prod_i\mu_i^k .
\]
Hadamard on the \(q\) integral-basis multiples then bounds the index of the minimum
frame by \(2^q\max(1,W)^q/\operatorname{vol}(U_q)\). Its ceiling factorial clears all
the frame denominators. Lemma~\ref{lem:covolume} gives the conversion to Pl\"ucker
height in the chosen sup norm.
\end{rema}

\subsection{A double linear space}

What does failure of normality imply for the equation of a
cubic? A general plane detects the entire divisorial part of
the singular locus. We use this observation first to find a
linear space and then to estimate its height.
\begin{prop}\label{prop:nonnormal}
Every geometrically integral nonnormal cubic hypersurface satisfies
\eqref{eq:dimension-growth}.
\end{prop}
\begin{proof}
A hypersurface satisfies $S_2$. By Serre's criterion
\cite[Tag~031S]{stacks} the singular locus has a component of
codimension one. A general plane cuts out an integral cubic and
meets the divisorial part of the singular locus transversally
at its general points. An integral plane cubic has at most one
singular point, as the line through two would be a component.
Thus the divisorial part has degree one. Its affine cone is a
$K$-space $S$ of rank $d$. It contains the vector vertex $V$,
since translations by $V$ preserve the singular locus and hence
its unique component of largest dimension.

The assertion in dimensions at most three follows from
Corollary~\ref{cor:remaining-cubics} and Theorems~\ref{thm:surface}
and~\ref{thm:three}. Suppose $d\ge4$ and argue by induction. By
Lemma~\ref{lem:shortquotient} we can suppose that the difference
box contains no nonzero vector of $V$. Indeed, a
quotient by such a direction still has a singular divisor. By
Proposition~\ref{prop:c2} assume the number of essential variables
is at least five, and by Lemma~\ref{lem:coarse} take $H_F<B^{81/100}$.

Choose a matrix $L$ of two rows with kernel $S$. Since $S$ is
singular, for $s\in S$ the polar $D_sF$ is a binary quadric in
$Lx$. Its kernel as a function of $s$ is $V$. Thus there are
exactly five essential variables and all binary quadrics occur.
In particular $V$ has rank $d-3$. We claim that, for $J=J_S$,
\begin{equation}\label{eq:double-height}
                      J^2 J_V\ll H_F^3 .
\end{equation}
Write $\operatorname{Hess}_F(s)=L^{\mathsf t}A(s)L$, where
$A(s)$ is a symmetric two by two matrix. Extend its three entries
from $S$ to linear forms $D$ on the whole space. The five rows
$[L;D]$ have common kernel $V$. Replace the last three rows by the
entries of the Hessian on a coordinate pair $i,j$. Modulo the
first two rows this is the symmetric square of the corresponding
two-column matrix of $L$, with determinant $\det(L_{ij})^3$.
At each place take the maximum over the pairs and over the five
columns of a maximal minor. Expansion along the last three rows
bounds this maximum by the maximum two-row minor of $L$ times
the cube of the coefficient norm, up to a bounded factor at
infinity. The product formula gives~\eqref{eq:double-height}.
Since $J_V\gg B^{d-3}$ and $d\ge4$, we obtain
$J\ll B^{(243/100-1)/2}\ll B$.

The points on $S$ contribute $O(B^d)$. Each remaining representative
$x$ determines $W=S+Kx$, of height $R$. On this hyperplane
\[
                      F(ax+s)=a^2 D_sF(x).
\]
Thus the points outside $S$ lie on a single linear divisor
$U\subset W$, since $W$ cannot be a component. Whenever the
representatives span $U$, count them by $O(B^d/J_U)$. Each
such divisor determines $W$ and the sum converges by
Lemma~\ref{lem:linear-divisors}.

The box meets $O(J(1+B/R))$ classes modulo $S$ in $W$ and
$O(JB^2)$ classes in the whole space. Indeed, add to one
representative per class $\gg B^d/J$ integral vectors of $S$
in a fixed enlargement of the box. These vectors are obtained
by independent multiples of the minimum columns. Distinct classes
stay disjoint. Use the volume or proper-span bound of
Lemma~\ref{lem:section-frame} in $W$, or the ambient box bound.

For $R\le B$ the remaining representatives in $W$ span a space
of rank at most $d-1$ meeting the complement of $S$. The
differences in a class have rank at most $d-2$, hence contribute
$O(B^{d-2})$. The normal rows belong to a line of height $J$
in the dual projective space. Corollary~\ref{cor:line} gives
$O(1+X^2/J)$ choices up to $X$. Count the bounded number below
$\sqrt J$ separately. Summing $J(1+B/R)$ above it gives
$O(B^2)$, and the first group contributes $O(JB)\ll B^2$ as well.

For $R>B$ the representatives, one per class, number $O(JB^2)$.
Each further point gives a difference $0\ne h\in S$
from that representative. The nonzero binary quadric $D_hF$
vanishes on $W$, so $h$ determines at most two possible $W$.
Each has $O(J)$ classes. Within each class $h$ recovers the
point. There are $O(B^{d-1}+B^d/J)$ differences by the lattice
bound in $S$. The resulting total is $O(B^d)$.
\end{proof}

\subsection{Good sections and contained planes}

Which surface sections have only finitely many lines? For the
rest of this argument we call a cubic section \emph{regular}
if it is geometrically integral, normal and has at least four
essential variables. The number of essential variables of a
form $F$ is the rank of $v\mapsto D_vF$. In particular a regular
cubic surface has at most isolated singularities and is not
a cone. We use the word regular here in this restricted sense.

At a smooth point the Gauss map sends \(x\) to \([\nabla F(x)]\), its tangent
hyperplane in the dual space. Its second fundamental form is the quadratic term of the
local tangent section on tangent directions (up to the choice of normal). In
characteristic zero its rank is the rank of the Gauss differential.

A subspace is totally isotropic for this form if the restricted quadratic polynomial
is zero.

\begin{lemm}\label{lem:threefold-planes}
For a geometrically normal cubic threefold in \(\PP^4\) with vector vertex of
dimension at most one, the hyperplanes with nonregular section form a proper set in the dual space. There
are boundedly many geometric planes on the threefold.
\end{lemm}

\begin{proof}
A general hyperplane section is an integral normal non-conical surface. It is integral
by Bertini, is smooth away from the original singularities, and meets those in
dimension at most zero.

A double original singularity becomes a triple point only when its nonzero tangent
quadric vanishes on the whole hyperplane direction, giving at most two hyperplanes per
singular point. The singular locus has dimension at most one. A general section avoids
a point vertex as well.

A cubic surface cone necessarily has a triple point. Hence the excluded hyperplanes
lie in a proper subset of bounded complexity of the dual space. This follows also from
the projective incidences for positive-dimensional singular loci or triple points on a
section.

If there is a point vertex, every plane contains it (its image otherwise is a plane in
the base), and the base is a normal non-conical cubic surface. That surface has only
finitely many geometric lines.

In fact a line avoiding the finite singular set is isolated, since its normal
deformations obey \(l_1q_1+l_2q_2=0\) for coprime binary quadrics \(q_i\) and linear
\(l_i\). A positive-dimensional family of the other lines would sweep the surface
through a fixed singular point and make it a cone.

For a vertex-free threefold, a positive-dimensional irreducible family of planes must
sweep it. If general pairs meet in a line, fix a general pair. Every general member
belongs to their hyperplane span or contains their intersection line, by intersecting
it with that span.

Both alternatives contradict integrality of degree three or the absence of a vertex.
If general pairs meet in a point, that point is singular because the two planes span
\(\PP^4\).

A general member meets the singular locus in finitely many points, since containing a
curve in it would force the family to contain one of its finitely many curve
components and general pairs could not meet in a point. Fixing such a member,
irreducibility then makes the family pass through a single point, again a vertex.

Bounded-degree Grassmann equations make both finiteness assertions uniform.
\end{proof}

\subsubsection{}

How many low-height planes can sweep the fourfold? At a smooth point a contained plane
gives a line of directions. Their equations give the dimension and the Pl\"ucker
degree restriction of a sweeping parameter family.

\begin{lemm}\label{lem:four-spaces}
On a normal geometrically integral cubic fourfold with at least
five essential variables there are boundedly many contained
three-spaces. Every sweeping component of the Fano scheme of
planes is a surface of degree at least three. Its members of
height at most $R\ge2$ number $O(R^2)$.
\end{lemm}

\begin{proof}
There are boundedly many three-spaces contained in \(Y\). The plane argument of
Lemma~\ref{lem:threefold-planes} applies with the following dimensions. In the vertex-free case
a covering family has general pairs meeting in planes or in lines. In the former case
the family lies in a hyperplane or contains a fixed plane.

In the latter case each intersection line lies in the singular locus, and a general
member can contain no two-dimensional component of that locus, since then general
pairs would have a common surface. Fixing one member leaves finitely many intersection
lines, so the whole family contains a fixed line and gives a vertex.

For a point vertex, the three-spaces must contain it and correspond to planes on its
normal vertex-free cubic threefold base. Thus all contained three-spaces contribute
\(O(B^4)\).

A Fano component whose planes do not sweep \(Y\) contributes only a bounded-degree
subset of dimension at most three, contributing \(O(B^4)\). On a covering component,
finitely many planes pass through a general point \(x\).

Indeed write the tangent section at \(x\) as \(uQ_x(w)+C_x(w)=0\) with four tangent
direction coordinates \(w\). The directions of lines through \(x\) are cut out by
\(Q_x=C_x=0\) in \(\PP^3\), with \(Q_x\ne0\) at a general point. A common linear
factor would give a contained three-space through \(x\).

If \(Q_x\) is irreducible and divides \(C_x\), the tangent section is a fixed
contained three-space and a residual quadric of rank at least three with \(x\) in its
vertex.

Hyperplanes through each of the finitely many three-spaces form a pencil, and each
residual vertex has dimension at most one, so this occurs on a set of dimension at
most two. Else the direction set has dimension at most one and any plane through \(x\)
gives a distinct line component.

The incidence of members with points is thus generically finite
over $Y$. Its fibres over the parameter space are planes. Hence
each sweeping component has dimension $4-2=2$.

If the parameter surface were a plane or a quadric, through
a general geometric member there would pass a Pl\"ucker line.
Such a line consists of the three-spaces in the vector sense
between a fixed two-space and a fixed four-space. Indeed the
tangent space to the Grassmannian at either endpoint shows that
two decomposable vectors spanning a pencil of decomposable
vectors have factors meeting in codimension one. The union of
the corresponding planes is a contained projective three-space.
Finitely many three-spaces cannot sweep $Y$. The parameter surface
therefore has degree at least three, bounded above by the equations
of the Fano scheme. Apply Lemma~\ref{lem:capped-surface}.

Rational points on non-descended components lie in bounded-degree intersections of
dimension at most one and contribute $O(R^2)$.
\end{proof}

\begin{theo}\label{thm:fourfold}
Every integral cubic fourfold $X\subset\PP^N_K$ satisfies
$N_K(X,B)\ll_{K,N} B^4$.
\end{theo}
\begin{proof}
By projection, conjugate intersection and
Propositions~\ref{prop:c2} and~\ref{prop:nonnormal} we may
suppose that $X$ is a geometrically integral normal hypersurface
with at least five essential variables. We first estimate the
size of a subset of $X(K)_{\le B}$ containing at most $L^3$
points on any $K$-line and $P^3$ on any $K$-plane in $X$,
where $L,P\ge1$. Both restrictions persist on taking sections.

On a regular cubic surface the corresponding bound at height
$T$ is $O(T^{7/4}+L^3)$. The proof of
Lemma~\ref{lem:threefold-planes} bounds the number of lines
uniformly. For the remaining components
use an auxiliary degree $u\ll T^{87/100}$ and
Proposition~\ref{prop:conics}. At most $O(R^{3/4})$ conics have
Chow height at most $R$. Among $O(u)$ conics the sum of inverse
fourth roots of these heights is $O(u^{2/3})$, by splitting at
$u^{4/3}$. Together with~\eqref{eq:bck-curve} for degrees at least
three, split at $\log(3T)$, the contribution is
\[
      \ll T^{1/100}(u^2+Tu^{2/3}+u T^{2/3}+u)\ll T^{7/4}.
\]

Take hyperplanes of height $\ll B^{1/r}$ through the points on
a regular cubic in $r+1$ variables, $r=4,5$. There are $O(B)$
nonregular sections. Indeed a smooth ternary restriction exists
by Lemma~\ref{lem:ternary-geometry}. It extends to a four-column
restriction of polar rank four. To see this, take a general
fourth column $v$. If all extensions have rank three, the fourth
derivative on the ternary space is a linear combination of its
three independent derivatives. Subtracting that combination of
columns from $v$ gives a vertex of the restriction. As $v$
varies these corrected columns fill a linear complement. Expanding
the cubic on the direct sum shows that it depends on the three
original variables alone, a contradiction. A hyperplane containing
the four columns is regular. Project them into variable hyperplanes
as in Lemma~\ref{lem:bad-three-columns}. The nonvanishing of the
discriminant and of a polar minor gives a nonzero test of bounded
degree in the normal. The grid bound proves the assertion.

On a regular section a term $T^z$ becomes $O(B^{f_r(z)})$ where
\[
              f_r(z)=z+(r+1-z/r)/r,\qquad 0\le z<r ,
\]
by Lemmas~\ref{lem:section-frame} and~\ref{lem:all-shears}.
At $z=0$ this is simply the count of the hyperplanes. For
$r=4$ the geometrically integral nonregular sections contribute
$O(B^{2+\sqrt3/2}+LB^{7/3})$ by
Lemma~\ref{lem:capped-surface}. For $r=5$ they contribute $O(B^4)$ by
Theorem~\ref{thm:three}. There are only $O(B^{3/r})$ geometrically
nonintegral sections. Remove the linear divisors of height at most
$B$ in the original coordinates first. The others contribute $O(B^{r-2})$
each. Nonlinear components of these sections have degree two and
contribute $O(B^{r-2+1/10})$. For $r=4$ the removed divisors contribute
$O(B^{8/3}+PB^2)$ by~\eqref{eq:linear-cap}, and for $r=5$ they
contribute $O(B^4)$ by Lemma~\ref{lem:linear-divisors}.

Consequently on the regular threefold the total is
$\ll B^{29/10}+LB^{7/3}+PB^2+L^3 B^{5/4}$.
Applying $f_5$ to these four exponents gives on the fourfold
\[
             \ll B^4+LB^{86/25}+PB^{78/25}+L^3B^{12/5}.
\]
Here $f_5(29/10)=3.984$. To remove the restrictions, count the
points on lines up to height $D=B^{2/5}$ by
$O(D^6+B^2D^5)$ using Lemma~\ref{lem:all-shears} and
Corollary~\ref{cor:line}. The planes in nonsweeping families contribute
$O(B^4)$ by the grid bound on their union. For the other planes
of height at most $R=\sqrt B$, Lemma~\ref{lem:four-spaces}
gives $O(R^2)$ choices. Summing the bound of
Lemma~\ref{lem:section-frame} gives $O(B^2R^2+B^3R)$. We may now take $L\asymp B^{8/15}$ and
$P\asymp B^{5/6}$. The last three exponents are respectively
$298/75,593/150,4$.
\end{proof}

\begin{rema}\label{rem:incidence-degrees}
For the bounded degrees in the plane and three-space counts one may form the
restriction coefficients in the standard Grassmann charts, append the gradient minors
for the singular incidence and eliminate the marked points. Fibre dimension is
stratified using these incidence equations.

The degree entering Lemma~\ref{lem:grid} is the maximum of the sums of the component
degrees of the resulting strata on the universal cubic family, also taking their
closures. The stratification argument gives dependence on \(n\) and the indicated
ranks. It does not give a numerical degree for the triple-point incidence.

This factor enters the counts of bad frames and the finite Fano counts in dimensions
three through six.
\end{rema}

\section{Cubic fivefolds}\label{sec:mid}

\subsection{The threefold base and the section height}

Why retain the coefficient height of a surface section? When
we square the auxiliary degree in~\eqref{eq:surface-auxiliary},
the height of the restricted equation occurs to the power
$-1/(3\sqrt3)$. We shall estimate the sum of these negative
powers over three-spaces. First we treat cones whose base is
a threefold.

\begin{lemm}\label{lem:c3}
A geometrically integral cubic hypersurface of dimension at least three whose
vertex-free base has dimension at most three satisfies \eqref{eq:dimension-growth}.
\end{lemm}

\begin{proof}
Proposition~\ref{prop:c2} treats bases of dimension at most two. For a threefold base
we can assume normality and \(H_F<B^{9/10}\) as before. For \(v\) vertex directions
let \(t\) be the number of relative minima exceeding \(B\). If \(t\le1\),
Lemma~\ref{lem:shortquotient} uses at most Theorem~\ref{thm:fourfold}.

If \(t\ge2\), keep the notation of Proposition~\ref{prop:c2} with five quotient
weights. At least two weights are at most \(1/3\), since otherwise every occurring
monomial would have the same linear factor. If all weights are at most \(1/2\), their
sum is at most \(13/6\).

The bound \(J_V\gg B^2\) contradicts \((9/10)(13/6)<2\). There are at most two weights
above \(1/2\), for three would give a singular plane on the normal cubic threefold
base. The largest variable is linear.

The other four weights sum to at most two, directly with just one large weight and,
with two large weights, by \(w_2+w_4+w_5\le1\) from independence of two quadratic
derivatives.

In integral quotient frame coordinates the equation is \(z_1q(z')+g(z')=0\), with
\(q,g\) coprime. Integral lifts of the frame may be chosen of polynomial size, since
\(J_V\ll (C H_F)^5\) by the weight bound and hence a fundamental domain of the vertex
lattice has polynomial diameter.

All coefficients and all values in the resulting rectangular boxes are polynomially
bounded. The locus \(q=0\) contributes \(O(B^d)\) in the original coordinates by a proper
intersection. Otherwise \(q(z')\) divides \(g(z')\).

Make a bounded integral shear in the other four variables so that \(q\) has a nonzero
pure square in one coordinate \(z_j\) and the widths \(T_i\asymp B\max(1,\nu_i^{-1})\)
are preserved up to constants. If only a mixed term is available, add the narrower
variable to the wider in that pair and use the narrower as \(z_j\).

The resultant in \(z_j\) of \(q\) and \(g\) is a nonzero polynomial in the other three
variables, since they are coprime. At a nonzero value it is divisible by \(q(z')\), so
there are \(O(B^\eta)\) values of \(q(z')\) and at most two choices for \(z_j\) per
value.

On the zero resultant locus the unequal grid bound saves at least one of the three
widths. Thus both cases save at least \(B\) from the product of the four widths, and
\(z_1\) is determined. A translate of the vertex lattice in the box contributes
\(O(B^{v-t})\).

To see this, choose a minimum frame for the full vertex lattice. After a fixed common
index denominator, the differences from one point have coordinate widths
\(O(\max(1,B/\lambda_i))\) by the bounded left inverse in the normalized frame.

Their product is \(O(B^{v-t})\), since \(\lambda_i\gg1\) and precisely \(t\) of them
exceed $B$. The resulting bound is
$O(B^d+B^{d-t+\eta}(C H_F)^2)$. Here $t\ge2$ and $H_F<B^{9/10}$,
so the second term is $O(B^{d-1/5+\eta})$. We may take
$\eta=1/10$.
\end{proof}

\subsubsection{}

Which frame should we use on a three-space? Fix a dyadic
interval for each relative minimum. Among the frames obtained
by shearing a minimum frame, choose one for which the coefficient
height is largest. Its negative power is then at most the average
of the corresponding negative powers over the shears.

For $n\in\{7,8,9\}$ put $D_*=cB^q$, $q=(n-4)/(n-1)$, with
$c$ sufficiently large, and use four-column frames as in
Lemma~\ref{lem:section-frame}. Assume the original cubic has integral polynomially bounded
coefficients, as follows by evaluating the \(\binom{n+2}{3}\) cubic monomials at the
original points.

An independent equation cuts out a proper intersection contributing \(O(B^{n-2})\). Otherwise
maximal minors give a coefficient vector of polynomial size. Normalize its coefficient
ideal to a fixed representative and balance by units.

For a three-space of height \(\asymp D\) with dyadic minimum widths
\(J=L_1\le\cdots\le L_4\), choose a frame giving maximum projective coefficient height
\(h_S\) among the frames obtained by the shears of a minimum frame in the fixed
enlarged boxes.

Such shears preserve the index and bounded left inverse after rescaling the columns.

\begin{lemm}\label{lem:negative-moment}
For \(0<\alpha<1/3\) and each fixed set of dyadic ranges as above,
the proper geometrically integral cubic surface sections satisfy
\begin{equation}\label{eq:neg}
 \sum_S h_S^{-\alpha}\ll_{K,n,\alpha,\eta} B^\eta D^{n-1}J^4
 \big(H_F^{-\alpha}J^{-3\alpha}+J^{-3/4}+J^{-1}\big).
\end{equation}
\end{lemm}

\begin{proof}
Write \(H_F=H_K([F])\). Average over all matrices in the frame boxes, of
total capacity \(O(D^n)\), and divide by the shear multiplicity \(\gg D/J^4\). The
first column \(x\) has \(F(x)=0\) on a proportion \(O(1/J)\), by the grid bound.

Otherwise the coefficient ideal \(I\) of \(F(Az)\) divides \((F(x))\) and has
\(O(B^\eta)\) choices after decreasing the internal loss. For a prime factor of \(I\)
of norm \(P\ge J^{1/4}\), each of the other three columns must satisfy
\(F=0\bmod\mathfrak p\).

Outside a fixed finite set a bounded shear to a unit leading coefficient gives a
proportion \(O(P^{-1}+L_i^{-1})\) in column \(i\), since one coordinate lies in at
most three classes, each with \(O(1+L_i/P)\) values by ideal lattice packing.

The shear with first entry one exists by polynomial interpolation on a fixed integer
grid. At the fixed remaining primes it gives leading coefficient of bounded valuation
by the same interpolation and the normalized coefficient ideal. Those primes in this
large-prime case only matter for bounded \(J\).

The three proportions yield \(O(J^{-3/4})\).

If \(\Nm I>J\) and all its prime factors have smaller norm, choose a divisor of norm
\(U\in[J^{3/4},J]\) by multiplying prime factors with repetitions.

Modulo \(\mathfrak p^e\) any root in the varying coordinate lies near one of three
algebraic roots with valuation at least \((e-a)/3\), where \(a\) is the leading
coefficient valuation. Two integral inputs near that root agree to precision
\(\max(0,\lceil(e-a)/3\rceil)\).

Thus the local density, then the Chinese remainder theorem, gives \(O(U^{-1/3+\eta})\)
per column, using the ideal divisor bound for the factor \(3^{\#\{\mathfrak p\}}\).
This local estimate allows a different bounded shear at each prime.

All classes modulo the combined ideal have \(O((L_i/U)^n)\) lifts since \(U\le J\le
L_i\), so the same density bounds the box count. The three columns again save
\(J^{-3/4}\) up to a small power. For \(\Nm I\le J\) the identical three-column
calculation gives \(O((\Nm I)^{-1+O(\eta)})\) for that divisor.

This absorbs the factor \((\Nm I)^\alpha\) in \(h_S^{-\alpha}\le(\Nm I/|\Nm
F(x)|)^\alpha\).

Finally choose a bounded shear with the cubic leading coefficient in the varying
coordinate comparable at every infinite place to the local coefficient maximum, by the
interpolation argument of Lemma~\ref{lem:smooth-ternary-height}. Let \(V=H_FJ^3\). With the other
coordinates fixed, factor at all embeddings.

For \(0<|\Nm F(x)|\le U\) the product of the nearest root distances divided by
\(J^{1/k}\), each truncated above at one, is \(O((U/V)^{1/3})\). Group these radii
dyadically, truncating below at \(B^{-C}\) for a fixed \(C\) large enough since \(1\le
U\) and \(V\) is polynomially bounded.

Use the original coordinate interval or disk when the upper truncation applies. The
groups consist of translated real or complex boxes, with complex radii counted twice.
A unit balances each group. Its number of lattice points in the varying coordinate is
\(O(1+J(U/V)^{1/3})\), uniformly in the centres.

There are only polylogarithmically many groups. Restoring the other \(n-1\)
coordinates and summing on dyadic \(U\le C_K V\) with weight \(U^{-\alpha}\) gives
relative contribution \(O(B^\eta(V^{-\alpha}+J^{-1}))\), since \(\alpha<1/3\). This proves
\eqref{eq:neg}.
\end{proof}

On a regular section let $u$ denote the auxiliary degree
in~\eqref{eq:surface-auxiliary}. To sum $u^2$ we use~\eqref{eq:neg}
with $\alpha=1/(3\sqrt3)$. Since $H_F\ge1$ and $3\alpha<3/4$,
the contribution of the term involving the coefficient height
in a fixed range satisfies
\[
 (B/J)^{\sqrt3}\sum_S h_S^{-\alpha}\ll_\eta B^{\sqrt3+O(\eta)}
     D^{n-1}J^{4-\sqrt3-3\alpha}
 \ll_\eta B^{\sqrt3+q(n-1/\sqrt3)+O(\eta)} .
\]
In the last step we used $J\ll D^{1/4}$ and $D\ll B^q$.

For \(n=7,8,9\), respectively, the exponents before the loss are
\[
 \frac72+\frac{5\sqrt3}{6},\qquad
 \frac{32}{7}+\frac{17\sqrt3}{21},\qquad
 \frac{45}{8}+\frac{19\sqrt3}{24}.
\]
They are less than \(5,6,7\), respectively. In the last case this
requires \(19\sqrt3<33\), which follows from \(1083<1089\).

The constant term contributes $O_\eta(B^{O(\eta)}D_*^n)$,
where $nq<n-2$. For conics, split the Chow heights at
$u^{3/2}$ in Proposition~\ref{prop:conics}. At height
$T\asymp B/J$ their contribution is
$O_\eta(T^\eta(u+Tu^{5/8+\eta}))$. For curves of degree at least
three we have $O_\eta(T^\eta(u^2+uT^{2/3}))$.

Using $u\ll T^{\sqrt3/2}$ in the two mixed terms gives the
exponent
\[
           b=\max(1+5\sqrt3/16,\,2/3+\sqrt3/2)<8/5
\]
up to $O(\eta)$. Shearing by the first column gives
$O(D^{n-1}J^4)$ spaces per range. The resulting sum of
$(B/J)^b$ is bounded in each range by
$O(B^b D^{n-b/4})$. For $n=7,8,9$ the exponent
$qn+(1-q/4)b$ is less than $49/10,208/35,279/40$,
respectively. These strict inequalities allow us to absorb
both the small powers of $B$ and the number of dyadic ranges.

For the lines there is equality $2+q(n-1)=n-2$. Use the original
coordinates. Up to height $D_*$ all lines together contribute
$O(D_*^n+B^2D_*^{n-1})$ by Lemma~\ref{lem:all-shears} and
Corollary~\ref{cor:line}. Above that height use $O(1+B^2/D_*)$
per line and $O(D_*^n)$ sections by the same lemma. This counts
the lines without any summation over minimum intervals.

\subsection{Flags through a given point}

Which normal vectors produce an integral section of the required height? The same two
flags work for \(d=5\) and \(d=6\), with different indices. The sixfold use of the
construction requires \(D_5\) for the abnormal hyperplanes.

\begin{lemm}\label{lem:mid-fano}
Let \(d=5,6\) and let \(Y\) be a geometrically normal cubic hypersurface with vertex
of vector dimension \(v\le d-4\). Its contained \(\PP^{d-1}\)'s are finite in bounded
number. Sweeping components parametrizing contained \(\PP^{d-2}\)'s are nonlinear
Pl\"ucker surfaces of degree at least three. All points of
height at most $B$ on the contained $K$-spaces of projective
dimension $d-2$ and height at most $B$ number $O(B^d)$.
\end{lemm}

\begin{proof}
There are boundedly many contained \(\PP^{d-1}\). The argument with general pairs in
the fourfold proof works in dimension \(d\). The two members meet in dimension \(d-2\)
or \(d-3\). In the latter case their span is the full ambient space and the
intersection is singular.

A general member has at most a \((d-3)\)-dimensional intersection with the singular
locus, since otherwise the family contains a fixed \((d-2)\)-dimensional singular
component. A fixed member then yields finitely many possible general intersections.

Projection from the vertex reduces this statement to the
vertex-free case. Indeed every linear divisor contains the
vertex, since adjoining a missing vertex direction would give
a linear space of the same dimension as the cubic. Likewise every sweeping component of the parameter space of
contained \(\PP^{d-2}\)'s is a nonlinear Pl\"ucker surface.

At a general point the direction scheme \(Q_x=C_x=0\) in \(\PP^{d-1}\) has dimension
at most \(d-3\), since a common linear factor gives a contained \(\PP^{d-1}\) through
the point, and an irreducible quadratic common factor gives a residual quadric vertex
of dimension at most \(d-3\) as the tangent hyperplane runs in a pencil.

The latter points have dimension at most \(d-2\). The \(\PP^{d-3}\) arising from the
contained spaces through a general point are therefore actual components and finite in
number.

The sweeping parameter component thus has dimension two.
The argument with Pl\"ucker lines in Lemma~\ref{lem:four-spaces}
excludes both planes and quadrics. Lemma~\ref{lem:capped-surface}
gives $O(R^2)$ rational members up to height $R$. Nonsweeping
families have proper bounded-degree union. In particular, all
members of height at most $B$ together contribute
$\ll B^d+\sum_{R\ll B}R^2(B^{d-2}+B^{d-1}/R)\ll B^d$.

All incidences below have bounded complexity by applying fibre-dimension
stratification in fixed Grassmannian charts to the universal cubic.
\end{proof}

\begin{lemm}\label{lem:mid-incidence}
For \(k_0\)-dimensional vector sections the locus with section singular set of
dimension at least \(t_0\ge1\) has codimension at least
\[
 \min\{(t_0+1)(n-k_0-b_0+t_0),\,t_0+1\},
 \qquad b_0=\dim\Sing(Y_{\overline K}).
\]
Suppose further that $7\le n\le9$ and $Y$ is normal with at
least five essential variables. Consider geometrically integral
cubic surface sections which are nonnormal or conical, cut out
by three-spaces of height at most $D_*\ll B^{(n-4)/(n-1)}$.
The number of distinct $K$-points of height at most $B$ on
their union is $O(B^{n-2})$.
\end{lemm}

\begin{proof}
For a component in the original singular locus choose \(t_0+1\) independent points on
it. The incidence has dimension at most \((t_0+1)b_0+(k_0-t_0-1)(n-k_0)\) and fibres
of dimension at least \((t_0+1)t_0\).

On the smooth locus use the tangency incidence of dimension \(n-2+(k_0-1)(n-k_0-1)\)
and fibres of dimension at least \(t_0\). For three-spaces with integral section the
nonnormal or conical locus has codimension at least two. The positive-dimensional
singular case was just counted.

A triple point in the original smooth locus imposes total isotropy of three directions
on the tangent quadric. A nonzero quadric has codimension at least three on such
frames (each of three independent columns lies on it), and the Gauss-differential-zero
locus has codimension at least one in the smooth locus.

Adding these to the tangency incidence gives codimension at least two. At an original
double point the same three conditions are additional to passing through the point.
Original triple points form the projective vertex. If its
vector dimension is $v$, meeting it imposes $n-4-v+1\ge2$
conditions.

On the open set of frames the codimension is unchanged. The
grid bound saves $J^2$ in each set of minimum intervals. Division
by the $\gg D/J^4$ shears gives $O(D^{n-1}J^2)$ spaces.
First count all lines of height at most $\sqrt B$ in the ambient
space. Their points contribute $O(B^{2+(n-1)/2})\ll B^{n-2}$.
On every other line there are $O(B^{3/2})$ points. Since
$J^4\ll D_*\ll B^{4/5}$, take $T=cB/J\ge B^{4/5}$. By
Lemma~\ref{lem:capped-surface} the remaining points per section
number
\[
 \ll T^{1+\sqrt3/2}+B^{1/2}T^{4/3}\ll B^{-1/40} T^2 .
\]
In the last inequality the second term saves $B^{1/30}$.
There are $O(D_*^{1/40})$ sets of minimum intervals, so their
total is $\ll B^{2-1/40}D_*^{n-1+1/40}\ll B^{n-2}$.
\end{proof}

\subsubsection{}

What remains after removing the singular members of the first flag? Let \(E_i\) be the
successive spans in the annihilator lattice of the point. We need a normal fourfold
section smooth at the chosen point.

\begin{lemm}\label{lem:mid-normal-flag}
Assume \(D_{d-1}\) for \(d\in\{5,6\}\) and the hypotheses of Lemma~\ref{lem:mid-fano}.
For all but $O(B^d)$ points of $Y(K)_{\le B}$, the first flag
provides a fourfold \(Z\subset\PP^5\) normal and smooth at the given point \(x\). For
\(d=6\) the first hyperplane section is also smooth there.
\end{lemm}

\begin{proof}
Let \(x\) be an original point, and let \(E_i\) be the span of the first \(i\)
independent minima in its annihilator, of ordered relative widths \(M_i\) with product
\(O(B)\). The first hyperplane \(H=E_1^\perp\) has height \(O(B^{1/(n-1)})\).

Abnormal hyperplanes, those giving reducible or nonnormal sections,
form a proper locus of bounded degree by Bertini and the bound on
$\dim\Sing Y$. The grid bound gives $O(B)$ such hyperplanes.
For geometrically integral sections use the exact bound in
dimension $d-1$. Only $O(B^{3/(n-1)})$ remain by
Lemma~\ref{lem:bad-three-columns}. Count the finitely many
linear divisors once by Lemma~\ref{lem:mid-fano}. All other
components contribute $O(B^{d-1+1/5})$ per section, including conjugate
intersections. Singular points on normal hyperplane sections
contribute $O(B^{d-2+n/(n-1)})$ in all.

For $d=6$ put $T_0=E_2^\perp\simeq\PP^5$, of height
$\le D=c B^{2/7}$. If the first minimum of $T_0^\perp$ is at
most $D^{1/10}$, count on all $O(D^{4/5})$ corresponding
hyperplanes. Apart from linear divisors already counted each
contributes $O(B^{5+1/5})$. Otherwise use the codimension four given by
Lemma~\ref{lem:mid-incidence} with $k_0=6,t_0=3,b_0\le4$ for
zero, reducible and nonnormal sections. In dyadic widths
$A\le C$ for the two normals, the grid bound and the shear
multiplicity $C/A$ give
\[
             \ll (AC)^7 A^{-2}\ll D^{7-1/5}.
\]
All ranges together give $O(D^{69/10})$ choices. Zero sections
are linear divisors. Four-spaces of height at most $B$ on $Y$
have already been counted by Lemma~\ref{lem:mid-fano}. Each
remaining proper section contributes $O(B^{4+1/100})$, by the fourfold
theorem, Proposition~\ref{prop:quadric} with $\varepsilon=1/100$,
conjugate intersection and Lemma~\ref{lem:section-frame}.
Here $4+1/100+69/35<6$. Singular points on normal $T_0$ sections
contribute $O(B^3 B^{16/7})$ by Lemma~\ref{lem:all-shears}.

We can therefore use a normal fourfold \(Z=Y\cap H\) for \(d=5\), or \(Z=Y\cap T_0\)
for \(d=6\), smooth at \(x\). In dimension six we have also retained smoothness of
\(Y\cap H\) at \(x\).
\end{proof}

For \(d=5\) the two lists of normal indices are \((1,4,5),(2,3,6)\). For \(d=6\) they
are \((1,2,5,6),(1,3,4,7)\). An admissible list \(i_1,\ldots,i_l\) means the \(j\)-th
normal is a linear combination of the first \(i_j\) vectors.

In a nonempty open set of such choices bounded integer combinations suffice, since
rank and geometric integrality are constructible of bounded complexity and integrality
is open on nonzero cubics. The resulting spaces have height \(O(\prod M_{i_j})\).

The two products have geometric mean \(O(B^{1/2})\) and \(O((BM_1)^{1/2})=O(B^{4/7})\)
respectively. We show that both families admit an integral section unless a contained
three-space of height \(O(D_*)\) has already been found.

\begin{lemm}\label{lem:mid-short-section}
For each of these two lists a bounded choice of the indicated linear combinations cuts
an integral cubic surface, unless there is a contained three-space of height
\(O(D_*)\) through \(x\). For at least one list the resulting space has height \(O(D_*)\).
\end{lemm}

\begin{proof}
The first family ranges over all three-spaces in the ambient \(\PP^5\) of \(Z\)
through the line \(E_5^\perp\) or \(E_6^\perp\), respectively. The intermediate flag
conditions are automatic by dimensions. The line contains \(x\) and has finite
intersection with the singular locus of \(Z\).

In the four-dimensional parameter family, a fixed singular point outside the line
imposes two conditions, and such points have dimension at most two. A smooth point
\(y\) outside the line giving tangency must have that line in \(T_yZ\), hence
\(D_xF_Z(y)=0\).

This nonzero quadratic (since \(x\) is smooth) cuts the fourfold properly. For each of
its at most three dimensions of points the three-space through the line and \(y\) in
\(T_yZ\) has at most one parameter.

Points of the line that are smooth give at most \(1+2=3\) parameters of incident
tangencies, its finitely many singular points are harmless. Thus a general member has
at most finite singular set and is an integral cubic surface.

For the second family let \(W=E_3^\perp\) or \(E_4^\perp\), respectively. It already
has the required height. If \(W\not\subset Y\), choose a general plane \(\Pi\subset
W\) through \(x\) on which \(F\) is nonzero. For \(d=5\) it meets the vector vertex of
\(Y\) in dimension at most one. For \(d=6\) work in \(Y\cap H\).

If \(W\) met its vertex in vector dimension at least three, its nonzero restriction
would be a cube of a linear form with zero set in that vertex, contradicting
smoothness at \(x\). Thus a general \(\Pi\) again has vector intersection of dimension
at most one.

The second list allows all three-spaces through this \(\Pi\) in the respective ambient
space (within \(H\) for \(d=6\)), by the dimension inequalities with \(E_2,E_3\), or
\(E_1,E_3,E_4\). In coordinates \(u\) along \(\Pi\), dehomogenize one complementary
coordinate and write the ambient integral cubic as \(F(u,1,v')\).

It is irreducible in \(\overline K[u,v']\) and retains \(u\)-degree three. Its
homogeneous generic section is irreducible over \(\overline K(v')\) by Gauss's lemma.
If it split geometrically its three linear factors would be conjugate and their
restrictions to \(\Pi\) nonzero.

Since they divide the fixed cubic on \(\Pi\), each is proportional to the same
constant linear form there. Differentiating in its two kernel directions makes both
ambient derivatives vanish, by varying \(v'\). This contradicts the vertex
intersection bound.

This establishes the promised choice of an integral section in both families.
\end{proof}

\begin{rema}\label{rem:flag-price}
A choice in the first or second flag requires one nonzero coefficient for a nonempty
open of combinations. Let \(g\) be the degree of such a certificate from the
integral-section and flag-rank conditions of Lemma~\ref{lem:mid-short-section}. A grid
\(\{0,\ldots,g\}\) suffices.

For a list \(i_1,\ldots,i_l\), the wedge expansion gives a height multiplier at most
\((l!)^k\prod_{\nu=1}^l(i_\nu\max(1,g))^k\) times the product of the relative column
radii. The nonnumerical degree \(g\) enters \(D_*\) here and again for the two lists
in Lemma~\ref{lem:seven-flag}.

It depends on the ranks and the cubic degree through the elimination described in
Remark~\ref{rem:incidence-degrees}.
\end{rema}

\begin{theo}\label{thm:five}
For every integral cubic fivefold in \(\PP^N_K\) one has
\(N_K(X,B)\ll_{K,N}B^5\).
\end{theo}

\begin{proof}
Apply Corollary~\ref{cor:remaining-cubics}, Proposition~\ref{prop:nonnormal} and
Lemma~\ref{lem:c3}. Theorem~\ref{thm:fourfold} supplies the lower-dimensional input of
Lemma~\ref{lem:mid-normal-flag}.

Lemma~\ref{lem:mid-short-section} gives a three-space through
each remaining point. For proper sections, the summation
following~\eqref{eq:neg} and Lemma~\ref{lem:mid-incidence}
give a total of $O(B^5)$.

A contained three-space of height $D$ contributes $O(B^4/D)$,
since $D\ll D_*\ll B^{1/2}$. By Lemma~\ref{lem:mid-fano}
the nonsweeping families have proper union and the sweeping
families contain $O(D^2)$ such spaces in a dyadic range.
Summation gives $O(B^4D_*)$ for the latter. This proves $D_5$,
which we shall use for hyperplane sections of sixfolds.
\end{proof}

\begin{rema}\label{rem:moment-constant}
In~\eqref{eq:neg} the three finite-place factors come from three independent columns
after the first is fixed. For a divisor with \(r\) prime factors the number of residue
tubes per column is at most \(3^r\), with repetitions omitted. Absorption uses the
fixed-degree divisor bound in Lemma~\ref{lem:factor-pairs}.

Summation over \(|\Nm F(x)|\) has geometric ratio \(2^{-(1/3-\alpha)}\). The factor is
at most \((1-2^{-(1/3-\alpha)})^{-1}\). The remaining geometric degree in the two flag
choices is the incidence degree of Remark~\ref{rem:incidence-degrees}, now for the
indicated flag charts.
\end{rema}

\section{Cubic sixfolds}\label{sec:six}

\subsection{Three-spaces inside four-spaces}

How many three-spaces of height $D$ on a cubic sixfold can lie
in a four-space on the same sixfold? The preceding proof gives
$O(B^4/D)$ points per three-space. Since $D\ll B^{4/7}$,
a bound with exponent strictly less than $9/2$ in $D$ will
suffice.

Under the hypotheses of Lemma~\ref{lem:mid-fano}, let $Y^\circ$
be the open set obtained by removing the proper closed loci
of bounded degree considered there, including the exceptional
fibres of the incidence of four-spaces. Through each point of
$Y^\circ$ there are only boundedly many geometric four-spaces,
and the scheme of line directions has dimension at most three.
We count separately the points on $K$-four-spaces of height at
most $B$, using the same lemma. This last restriction on the
points does not enter the definition of $Y^\circ$.

For each $K$-three-space $W\subset Y$ meeting $Y^\circ$, call
a geometric four-space $\Pi$ with $W\subset\Pi\subset Y$ a
parent of $W$. For fixed $D$ a candidate in $\Pi$ is a
$K$-hyperplane of $\Pi$ of Pl\"ucker height at most $2D$.

\begin{lemm}\label{lem:six-parents}
Let $1\le D\ll B^{4/7}$. After counting nonsweeping families
on their proper unions, there are
$O_{K,\eta}(B^{O(\eta)}D^{4+O(\eta)})$ spaces $W$ of height
in $[D,2D)$ satisfying one of the following conditions. Either
$W$ has no parent, or it has at least two parents, or its unique
parent has height $R>B$ and contains at least two candidates.
\end{lemm}

\begin{proof}
Three-spaces with no parent have parameter dimension at most four on sweeping
families. At a general \(x\) the direction planes must lie in nonlinear components of
a direction set of dimension at most three (a linear three-dimensional component would
give a parent).

There is at most a one-dimensional family of planes on a nonlinear irreducible
threefold. Indeed a higher-dimensional family sweeping it has positive-dimensional
general point fibres, whose planes would sweep the tangent three-space and force
linearity. A nonsweeping family there consists of finitely many planes.

Thus the incidence bound is \(6+1-3=4\). With at least two parents \(W\) is their
intersection, so the product of two covering parameter surfaces gives dimension at
most four as well. Nonsweeping three-space components only contribute a proper subset
of \(Y\).

A linear four-dimensional Pl\"ucker component of these parameters would either consist
of spaces in a fixed four-space (a proper union), or contain a fixed plane throughout.
In the latter case the linear quotient directions fill all of \(\PP^4\) and the union
is \(\PP^7\), impossible.

We used here the description of Pl\"ucker lines in
Lemma~\ref{lem:four-spaces}. Thus the sweeping components
contribute $O_\eta(D^{4+\eta})$ spaces $W$. In dimension four
use Theorem~\ref{thm:fourfold} for cubics, Proposition~\ref{prop:quadric}
for quadrics and~\eqref{eq:bck-high} after projection in higher
degree. In smaller dimension the grid bound suffices.

All closures and intersections used here have uniformly bounded degree.

If $W$ has a unique parent $\Pi$, then $\Pi$ descends to $K$.
We have already counted its points when $J_\Pi\le B$. Suppose
therefore that $R=J_\Pi>B$ and consider all the candidates in $\Pi$.

Their normals in the dual of the saturated lattice of \(\Pi\) have relative width
\(O(D/R)\), after ideal-class normalization and balancing.

Indeed for independent normals spanning a saturated dual sublattice \(L\), the
Pl\"ucker height of their common kernel is comparable to \(R\operatorname{covol}L\),
by quotient and dual covolumes. Three independent short normals would give \(1\ll
D^3/R^2\), impossible at \(D\ll B^{4/7}\).

Two independent normals require \(R\ll D^2\). If there is more than one candidate,
count in their rank-two saturated span of covolume \(\gg1/R\) by the two-direction
lattice bound. There are \(O(D^2/R)\) candidates per parent. Summing over
\(O(R^{2+\eta})\) parents per height range \(R\ll D^2\) gives \(O(D^{4+O(\eta)})\).
\end{proof}

\subsubsection{}

How can we count $W$ when it is the sole candidate in its
parent? The largest minimum of $W$ determines whether we use
a point in $Y^\circ$ or the plane spanned by the three shortest
directions.

\begin{lemm}\label{lem:six-isolated}
In the same dyadic range the number of spaces $W$ with a unique
parent of height $R>B$ in which $W$ is the only candidate is
$O_{K,\eta}(B^{O(\eta)}D^{13/3})$.
\end{lemm}

\begin{proof}
Suppose first that the largest relative minimum of $W$ satisfies \(L_4\le
D^{2/3}\). A bounded grid of frame combinations supplies a point in \(W\cap
Y^\circ(K)\) of height \(O(D^{2/3})\), since \(W\) meets the open set. Each witness
has boundedly many parents and one candidate per parent.

By \cite[Theorem 4, (6)]{BCK2025}, the total is \(O(D^{(2/3)(5+2/\sqrt3)+\eta})\). It
suffices to use the weaker bound \(O_{K,\eta}(T^{37/6+\eta})\) at witness height
\(T\ll D^{2/3}\). For sufficiently small \(\eta>0\) the resulting exponent is below
\(13/3\), which suffices for the same sum.

Otherwise the plane \(P_0\) of the three shortest directions has height \(E\asymp
D/L_4\ll D^{1/3}\), since its first three minima agree up to constants with those in
\(W\). Each sweeping parent parameter surface has at most a curve of members
containing this plane.

If its entire family contained \(P_0\), every direction of that vector three-space
would be a vertex direction of \(Y\), contrary to \(v\le2\). In the ambient vector
quotient by \(P_0\) these parents give a family of lines with union of dimension at
most two.

A linear surface component lifts to a previously counted \(\PP^5\) in \(Y\). The other
components have projective bound \(O(T^{2+\eta})\), by the surface and higher-degree
results or the grid bound in smaller dimension.

The line \(W/P_0\) has an integral representative of relative quotient width
\(O(D/E)\) by the same quotient covolume formula and rank-one balancing. The quotient
lattice has total excess-width factor \(O(E)\).

Equation \eqref{eq:unequalbox}, with \(u=2\) and base width \(D/E\), thus gives
\(O(B^\eta D^2/E)\) candidates per \(P_0\). Here \(E\ll D^{1/3}\), so the widths are
polynomial in the base width. Bounded \(D\) is harmless. Counting all ambient planes
in their minimum frames gives \(O(E^{8+\eta})\) choices per height range.

Summing over $E\ll D^{1/3}$ gives
$O_\eta(B^{O(\eta)}D^2(D^{1/3})^7)=O_\eta(B^{O(\eta)}D^{13/3})$.
\end{proof}

\begin{theo}\label{thm:five-six}
For integral cubic sixfolds in \(\PP^N_K\) one has
\(N_K(X,B)\ll_{K,N}B^6\). Hence~\eqref{eq:dimension-growth} holds for
every integral cubic of dimension five or six.
\end{theo}

\begin{proof}
Use \(D_5\) from Theorem~\ref{thm:five} in Lemma~\ref{lem:mid-normal-flag}. Apply the
two flags, the negative moment and the incidence bound as for \(D_5\). The remaining
three-spaces are those in Lemmas~\ref{lem:six-parents} and~\ref{lem:six-isolated}.

The largest exponent of $D$ in these two lemmas, before the
terms in $\eta$, is $13/3$. Multiplication by $B^4/D$ and
summation up to $D\ll B^{4/7}$ give the exponent
$4+(4/7)(13/3-1)=124/21$. Since $6-124/21=2/21$, we can
choose $\eta$ small enough to absorb the factors $B^{O(\eta)}$
and the powers of $\log(3B)$ from the remaining dyadic sums.
\end{proof}

\subsection{Cones over fourfolds}

When can a four-dimensional base be counted using the bounds through dimension six? If
at most two vertex minima are long, divide out all short vertex directions. The cutoff
ruling out three long minima applies in every original dimension.

\begin{prop}\label{prop:c4}
Cubic cones with geometrically integral base of dimension at most four satisfy
\eqref{eq:dimension-growth} for every vertex rank.
\end{prop}

\begin{proof}
Only a normal, vertex-free four-dimensional base remains. Use the coefficient
threshold \(B^{5/6}\) in Lemma~\ref{lem:coarse}. Its proof works for any fixed
exponent greater than \(6-3\sqrt3\). In the six essential variables of the quotient
retain the weights of Proposition~\ref{prop:c2}.

If at most one weight exceeds \(1/2\), their sum is at most \(7/2\). Otherwise the two
independent derivatives in the first two variables imply \(w_2+w_5+w_6\le1\). At most
three weights can exceed \(1/2\), since four would require four independent quadrics
in the other two variables.

Thus the other three weights \(w_1,w_3,w_4\) sum to at most \(5/2\). In all cases
\(J_V\ll H_F^{7/2}\ll B^{35/12}\), excluding three long vertex minima. The saturated
quotient by the short directions then has dimension at most six. Apply
Lemma~\ref{lem:shortquotient} and the bounds just proved.
\end{proof}

\begin{rema}\label{rem:six-sum}
For an exponent \(b\le13/3\) of \(D\) in the candidate count, summation of
\(B^4D^{b-1}\) up to \(cB^{4/7}\) gives at most \(2^{b-1}c^{b-1}/(1-2^{1-b})\) times
\(B^{4+4(b-1)/7}\) for \(b>1\), before the frame constants. At \(b=13/3\) the exponent
is \(124/21<6\).

Any additional powers of \(\log(3B)\) from the minimum intervals
use~\eqref{eq:absorb-log}.
\end{rema}

\section{Cubic sevenfolds}\label{sec:seven}

Let $Y$ be a geometrically integral cubic hypersurface in $\PP^8_K$.
We first consider cones. A vertex of vector dimension two leaves a
base of dimension five. For this case we need a more precise relation
between the number of points and the height of the equation.
Once the cones with vertex of vector dimension at least two have
been treated, the dimension of the general fibre of the Gauss map
will determine which estimate we use. Theorem~\ref{thm:gaussseven}
treats fibres of dimension at most two. We also introduce here the
method of differencing used in \S\ref{sec:dseven} and illustrate it
on a smooth sevenfold.
\subsection{A determinant at a specified prime}\label{sec:strong}

How large must $H_F$ be for the determinant method alone to give
the required estimate? We shall see in Theorem~\ref{thm:strong}
that $H_F\ge B^{15199/20000}$ suffices. The precise exponent will
be used in \S\ref{sec:c5}. To obtain it we estimate the valuations
of the same evaluation minors first away from a specified prime,
then at that prime.

By Proposition~\ref{prop:nonnormal} and the restriction argument
in Lemma~\ref{lem:coarse}, it suffices to bound by $O(B)$ the number
of points on an affine cubic surface in a box of relative width $B$.
Its highest homogeneous part defines a smooth plane cubic and its
weighted coefficient height satisfies $M\gg H_F^{1-\xi}$.
The singular locus of the projective closure is finite, since it
does not meet the plane at infinity. If the surface is ruled, the
line argument in Lemma~\ref{lem:threefold-planes} shows that it is
a cone, and Lemma~\ref{lem:affineruled} applies.

Suppose henceforth that the surface is non-ruled. Its lines and
singular points are bounded in number and contribute $O(B)$ points
in the original box. By the argument with evaluation minors we
may assume that the coefficients are polynomially bounded in $B$.

An \(i\)-jet at a smooth point is a function modulo the \((i+1)\)-st power of its
maximal ideal. The local parameters of Lemma~\ref{lem:local-minor} identify it with
Taylor terms of total degree at most \(i\).

At the specified prime two lifts having the same residue differ by elements of its
maximal ideal, and their common tangent imposes a second-order condition.

Let \(g\in\mathcal O_K[x_1,\dots,x_r]\) define a geometrically integral affine
hypersurface of degree \(e\), with \((r,e)=(3,3)\) or \(r=2,\ 2\le e\le4\). Denote its
weighted coefficient height at relative width \(T\) by \(M_T(g)\), as
in~\eqref{eq:weighted-height}.

Fix \(A\ge1\) so that \(1\le T\le B^A\), the norm \(P\) of any prescribed prime is at
most \(B^A\), and the polynomial coefficient bounds above hold with this exponent
after normalization. The implied constants in this calculation may depend on \(A\).
Write \(N_t=\binom{t+r}{r}\), \(s_t=N_{t-e}\), \(m=N_t-s_t\).

If degree \(t\) does not yet supply a covering equation independent of \(g\), choose
\(m\) independent evaluation rows and put them in a matrix \(E\). For a prime
\(\mathfrak l\) write \(v^*(E)\) for the minimum valuation of its maximal minors.

The sum of all degrees of the monomials of degree at most \(t\) is
\(S(t)=r\binom{t+r}{r+1}\).

\begin{lemm}\label{lem:affine-minors}
\begin{equation}\label{eq:minors}
 \sum_{\mathfrak l}v^*_{\mathfrak l}(E)\log\Nm\mathfrak l
 \le [S(t)-S(t-e)-es_t]\log T-s_t\log M_T(g)
       +O_{K,e}(tm+m\log(2t)+s_t).
\end{equation}
\end{lemm}

\begin{proof}
The complementary maximal minors of multiplication by \(g\) and of \(E\)
differ, up to signs, by one scalar \(a\). Multiplication by the locally primitive
polynomial stays injective on reduction, so \(v^*(E)=v(a)+s_t v(\mathfrak b(g))\),
with \(\mathfrak b(g)\) the coefficient ideal.

Scale the variables at infinity by \(T^{1/k}\) and the polynomial by \(T^{-e/k}\). The
complementary scalar now acquires the factor \(T^{-[S(t)-S(t-e)-es_t]/k}\). The row
wedge norm on the scaled box is at most \(\exp(O(tm+m\log(2t)))\) by Hadamard.

In the orthonormal monomial basis on the unit torus the Gram determinant of
multiplication by the scaled polynomial \(g_0\) is at least its Mahler measure to the
power \(2s_t\). Indeed use an orthonormal eigenbasis \(b_i\) of its domain.

Jensen with probability measure \(|b_i|^2\) bounds \(\log\int|g_0 b_i|^2\) below by
\(\int |b_i|^2\log |g_0|^2\), and \(\sum |b_i|^2=s_t\) pointwise. For fixed degree the
Mahler measure controls the largest coefficient up to a fixed factor, by applying the
univariate coefficient bound successively in the variables.

The product formula gives \eqref{eq:minors}.
\end{proof}

\begin{rema}\label{rem:affine-error}
In~\eqref{eq:minors}, if the archimedean box radii are at most \(bT^{1/k}\), an upper
bound for the additive error is
\[
 km\big(t\log\max(1,b)+\tfrac12\log N_t\big)+k s_t r e\log 2.
\]
Indeed the scaled evaluation rows have length at most \(\sqrt{N_t}\max(1,b)^t\). The
scaled \(r\)-variable polynomial of degree \(e\) has Mahler measure at least
\(2^{-re}\) times its largest coefficient, by the univariate coefficient inequality in
each variable. These are the two norm comparisons in the proof.
\end{rema}

\begin{lemm}\label{lem:other-primes}
For \(B^\eta\le t\le B^A\), excluding one specified prime leaves a valuation sum at
least \(\sqrt3\,t^3\log t-O_{K,A,\eta}(t^3\log\log(3B)+t^2\log(3B))\) on the surface.
For a curve replace the main term by \((e^2/2)t^2\log t\) and the error by
\(O_{K,e,A,\eta}(t^2\log\log(3B)+t\log(3B))\).
\end{lemm}

\begin{proof}
Take \(B^\eta\le t\le B^{O(1)}\). Exclude the prescribed prime \(\mathfrak p\). At a
good prime of norm \(l\) between \((\log(3B))^2\) and \(t\), partition the rows of
smooth reduction by their residues.

There are at most \(l^{r-1}+O_e(l^{r-3/2})\) classes by the finite-field point
estimate in \cite[Claim 3.17 and its proof]{ParedesSasyk2022}, applied to the
geometrically integral projective closure. At each smooth residue class choose
implicit-function parameters about one actual lift.

The expansions in the \(r-1\) free coordinates have integral coefficients. In an
exterior product of \(d'\) rows from one class the distinct Taylor monomials give a
valuation of at least \(\binom{d'}2\) for curves and \((2\sqrt2/3)(d')^{3/2}-O(d')\)
for surfaces, by listing the monomials by total degree.

Thus the lower bound applies to every original maximal minor. Geometry of the good
reduction follows by preserving a nonzero defining value for the complement of the
reducible forms, a bounded-degree closed union of projective multiplication images.

Discard the finitely many characteristic-zero singular points for the argument on
curves as well. Fix one nonzero integral partial derivative per row. If \(u_l\) of
these vanish at this prime, omit their rows from its valuation bound. Convexity
applied to the remaining classes gives respectively
\[
 \sqrt3\,t^3/l-O(t^3/l^{3/2}+t u_l/l+t^2),\qquad
 e^2t^2/(2l)-O_e(t^2/l^{3/2}+t u_l/l+t).
\]
Here the first expression is for the surface. The certificate and each chosen
derivative have logarithmic norm \(O(\log B)\), so any one of them removes
\(O(1/\log(3B))\) from the sum of \(\log l/l\) in this range.

By \cite[\S2.4, (2.12)--(2.14)]{ParedesSasyk2022} the resulting lower bounds, after
multiplying by \(\log l\) and summing, are \(\sqrt3\,t^3\log t\) and \((e^2/2)t^2\log
t\), up to errors \(O(t^3\log\log(3B)+t^2\log(3B))\) and
\(O_e(t^2\log\log(3B)+t\log(3B))\).

Omitting one additional prime changes these errors by at most a constant times \(t^3\)
or \(t^2\).
\end{proof}

\subsubsection{}

What do we gain at the specified prime by restricting the points
to a single smooth residue class? On the surface the tangent
linear form vanishes to order at least two. For a plane curve
we shall use the drop in degree of a locally primitive equation
upon reduction.

Work in the completed local ring of $\OK$ at this prime.
Let $\pi$ be a uniformizer and $P$ the norm of the prime.
Write \(e_i\) for the Smith indices of \(E\). The image modulo \(\pi^j\) needs exactly
\(\#\{i:e_i<j\}\) generators.

A submodule of a module on \(b\) generators needs at most \(b\) generators, by taking
its inverse image in a free module over the DVR. Thus upper bounds on these numbers
may be chosen separately at each precision in \(v^*(E)=\sum_{j\ge1}\#\{i:e_i\ge j\}\).

\begin{lemm}\label{lem:tangent-jets}
At a prime of residue characteristic \(>5\) where the cubic surface retains its degree
and geometric integrality, the minors on a single smooth residue class have valuation
at least \(7t^3/4-O(t^2)\).

For a plane curve of degree \(e\le4\) with reduced affine degree \(1\le b<e\) the
extra valuation on all its points is at least \((e-b)t^2/(2b)-O_e(t)\).
\end{lemm}

\begin{proof}
For the surface estimate take a prime of residue characteristic greater than five
where the reduced cubic has degree three and is geometrically integral. Form \(E\)
from points reducing to a single smooth point of this cubic. Choose the tangent affine
form \(l_0\) at one of these lifts.

Every other point in the class has \(v(l_0)\ge2\) by Taylor expansion. The degree
filtration modulo the cubic has ranks \(m_t=3t(t+1)/2+1\) for \(t\ge1\).

Multiplication by \(l_0^i\) embeds the piece of degree \(t-i\) as a saturated
sublattice in degree \(t\), since its reduction is injective because the reduced cubic
is integral, has degree three, and the reduced tangent form is nonzero. The assertion
on the filtered quotient follows by primitivity of the highest part.

Modulo \(\pi^j\), the image of this summand uses at most \((j-2i)(j-2i+1)/2\)
two-parameter Taylor monomials for \(2i\le j\), each multiplied rowwise by \(l_0^i\).
The complementary summand needs at most \(m_t-m_{t-i}\) more generators. Put
\(x=j/t\).

For \(0\le x\le3/2\) use \(i=0\), for \(3/2\le x\le2\) take \(i\) within one of
\((2x-3)t\) on the admissible side. The lower bounds on the deficit divided by \(t^2\)
are \(3/2-x^2/2\) and \(3(2-x)^2/2\), up to \(O(1/t)\). Their integrals are \(27/16\)
and \(1/16\).

Thus the original matrix has valuation at least \(7t^3/4-O(t^2)\).

For a plane curve of degree \(e\) whose primitive equation has reduced
affine degree \(1\le b<e\), choose the last coordinate axis where the
reduced leading part is nonzero. If the residue field has at most \(b\)
elements, first extend the local ring unramified to a larger residue
field. This preserves the valuations of all original minors. A
unimodular linear change then puts the chosen direction on the last axis.

Write \(g=g_b+\pi g'\) with \(g_b\) monic of degree \(b\) in that variable and of
total degree \(b\), after multiplication by a unit. Divide the monomials by \(g_b\)
and replace its value by \(-\pi g'\). Each further division increases the permitted
total degree by at most \(e-b\) and the remaining error valuation by one.

Modulo \(\pi^j\) the image is generated by monomials of last degree \(<b\) and total
degree \(\le t+(j-1)(e-b)\). Subtracting their number from \(e(t+1)-e(e-1)/2\) gives
deficit at least \((e-b)(t-b(j-1))-O_e(1)\). Summation gives \((e-b)t^2/(2b)-O_e(t)\).
\end{proof}

\begin{rema}\label{rem:jet-integers}
The integer lower bound before replacing the jet sum by an integral on the surface is
\[
 \sum_{j=1}^{2t}\max_{0\le i\le\min(t,\lfloor j/2\rfloor)}
      \max\{0,m_{t-i}-\tbinom{j-2i+1}{2}\},\qquad m_0=1 .
\]
For a plane curve put \(m=N_t-N_{t-e}\) in two variables and \(T_j=t+(j-1)(e-b)\). One
may use \(\sum_{j=1}^{t+1}\max(0,m-\sum_{u=0}^{b-1}\max(0,T_j-u+1))\). Thus the two
local error terms can be computed from \(t,e,b\) at each indicated precision without
an asymptotic coefficient.
\end{rema}

\begin{prop}\label{prop:local-cover}
Let \(g\) define a geometrically integral affine hypersurface in relative width \(1\le
T\le B^A\) and suppose its normalized coefficients have polynomial bound with exponent
\(A\). For a cubic surface choose a prime of norm \(P\le B^A\) as in
Lemma~\ref{lem:tangent-jets} and one smooth residue point.

For a plane curve of degree \(2\le e\le4\), suppose its primitive equation reduces to
affine degree \(1\le b<e\). Then
\begin{align}
 u &\ll_{K,A,\eta} B^\eta\max(1,T^{1/\sqrt3}M_T(g)^{-1/(6\sqrt3)}P^{-7/(4\sqrt3)}),\label{eq:jetdegree}\\
 N_{\rm aff}(g,T)&\ll_{K,e,A,\eta} B^\eta
 \big(1+T^{1/e}M_T(g)^{-1/e^2}P^{-(e-b)/(be^2)}\big).\label{eq:drop}
\end{align}
The first line bounds a covering degree for this single residue class. The second
counts all integral points on the plane curve in the prescribed box.
\end{prop}

\begin{proof}
For the surface the coefficient of \(\log T\) in \eqref{eq:minors} is
\(t(t+1)(2t+1)/2\), and \(s_t=t^3/6+O(t^2)\). For curves they are \(et^2/2+O_e(t)\)
and \(t^2/2+O_e(t)\).

Write \(M=M_T(g)\). After division by \(t^3\) on the surface or
\(t^2/2\) on the curve, Lemmas~\ref{lem:other-primes}
and~\ref{lem:tangent-jets} show that full row rank requires, respectively,
\[
\begin{aligned}
 \sqrt3\log t &\le \log T-\tfrac16\log M-\tfrac74\log P+E,\\
 e^2\log t &\le e\log T-\log M-\tfrac{e-b}{b}\log P+E .
\end{aligned}
\]
With \(t\ge B^{\eta/2}\) the error in either line is
\(E=O_{K,e,A,\eta}(1+\log\log(3B)+t^{-1}\log(3B))\).

Take \(t\) to be the ceiling of \(B^\eta\) times the larger of \(1\)
and the product of powers of \(T,M,P\) in the corresponding bound.
Its polynomial size allows it in Lemma~\ref{lem:other-primes} after
enlarging \(A\). For large \(B\) the gain of at least \(\eta\log B\)
exceeds \(E\), contradicting full rank. A fixed enlargement covers
the bounded initial interval.

In the surface case this bounds the degree of an auxiliary equation for the points in
this one smooth residue class. On the original affine surface we take \(T=B\) and
\(M_B(g)=M\). The second estimate counts integral points on the geometrically integral
plane curve by B\'ezout.

It holds without the \(P\)-factor if no degree drop has been specified, by the same
calculation at the other primes. For a varying plane equation, more than \(e^2\)
actual points determine it up to scalar by evaluation minors, supplying the polynomial
coefficient bound used above.
\end{proof}

\subsubsection{}

We choose primes of norm $\asymp B^{9/22}$. To control the first
minimum of the tangent lattice, we first count the short directions
that are tangent over $K$. For every other direction it suffices
to count the primes at which it becomes tangent.

\begin{lemm}\label{lem:tangent-box}
With the choices of primes and residue classes made below, all
but $O_K(B)$ points of the original non-ruled slice are retained
for at least half the primes. In each retained class we can write
$x=a+\rho Az$ with the widths specified in the proof. For a given
prime, $O(P)$ of these classes lie on lines of the reduced surface.
\end{lemm}

\begin{proof}
Put \(P\asymp B^{9/22}\), \(Y_0=B^{3/22-\zeta}\) with fixed small \(\zeta>0\). In the
prime pool retain the smoothness of the highest ternary part and finiteness of the
Fano scheme of lines in the projective closure.

The smooth plane cubic at infinity is geometrically integral, so the reduced affine
equation still defines a geometrically integral cubic. These bounded-degree
constructible tests have certificates of polynomial norm, by the nonzero minors or
elimination equations of their strata in the fixed cubic coefficient space.

First count points with a true tangent direction of relative height \(O(Y_0)\). Here a
true tangent direction \(h\) satisfies \(D_h f=0\) at the point over \(K\). Its polar
cuts the surface properly since the smooth ternary top has no derivative identically
zero.

The original lines have already been counted, so its bounded-degree components give
\(O(B^{1/2+\eta})\) points by the affine curve theorem. There are \(O(Y_0^3)\)
directions, which together contribute $O(B^{9/22-3\zeta+1/2+\eta})=O(B)$ for $\eta<1/22$ in all.

For any remaining point, each of the \(O(Y_0^3)\) nonzero integral vectors in a fixed
multiple of the width-\(Y_0\) box has a nonzero pairing of polynomial norm with its
gradient. Each pairing and one nonzero gradient component rule out \(O(1)\) primes.

Since \(Y_0^3=o(P/\log P)\), at least half the pool keeps that point smooth and its
tangent lattice free of such short vectors.

Fix a prime and one retained residue with centre \(a\). Write \(\mathfrak
p=(\rho)\mathfrak a\) with \(\mathfrak a\) in the fixed ideal list, \(v_{\mathfrak
p}(\rho)=1\), and \(|\sigma\rho|\asymp P^{1/k}\).

Differences divided by \(\rho\) lie in the index-\(P\) lattice in \(\mathfrak a^3\)
defined by the tangent congruence. Its relative minima have product \(\asymp P\) and
first minimum \(\gg Y_0\). A minimum frame and a bounded index denominator, as before
\eqref{eq:unequalcurve}, give \(x=a+\rho A z\) with \(z\) integral and
\[
 T\ll B^{5/11+\zeta},\qquad
 \prod_\sigma\|\sigma A\|\ll P^{1/3} B^{2\zeta}.
\]
The matrix \(A\) has bounded denominators and is a basis of this lattice locally at
\(\mathfrak p\). On an affine plane one may instead use the saturated intersection
with its direction plane, with the same lower bound for the first minimum and the same
bound for \(T\).

Recentring at another integral point of the class preserves the tangent congruence. A
class containing any retained point has the asserted minimum bound, since its tangent
congruence depends only on that residue. There are \(O(P^2)\) classes, of which
\(O(P)\) lie on the bounded number of geometric lines in the reduction.

Call the others ordinary.
\end{proof}

\subsubsection{}

What happens to a curve at infinity after the tangent change of coordinates? A
retained class is ordinary when its point is on no geometric line of the reduced
surface. We compare the vertical special fibre and the horizontal boundary on the
closure of each low-degree component.

Over the local discrete valuation ring, the closure is taken with the saturated
homogeneous ideal of the generic fibre. Its coordinate modules are torsion-free over
that ring, which gives flatness. A horizontal divisor dominates the base. A vertical
divisor lies over the closed point.

The boundary of an affine curve is its intersection with \(X_0=0\) in the projective
closure.

Locally use tangent columns \(d_1,d_2\) at \(a\) and a column \(e_0\) with
\(df_a(e_0)=1\). They may be taken to give a unimodular frame before scaling. In the
new coordinates put \(z'=d_1u+d_2v+\pi e_0 w\). Dividing the translated surface
equation by \(\rho^2\) and homogenizing with \(X_0\) gives
\begin{equation}\label{eq:flat}
 X_0 A_2+\rho f_3(z')=0,\qquad
 A_2=(\pi/\rho)X_0w+Q_a(z').
\end{equation}
Here \(Q_a\) is its quadratic Taylor part. The binary reductions of \(Q_a(d_1u+d_2v)\)
and \(f_3(d_1u+d_2v)\) have no common projective zero, since any such direction gives
a line of the reduced surface through the centre.

\begin{lemm}\label{lem:boundary-depth}
In an ordinary class, suppose the closure of a geometrically integral component of
degree \(e\le4\) has no special-fibre component at infinity. Its geometric boundary
points coincide modulo the maximal ideal to depth at least \(1/2\).

In the scaled frame, the height of every boundary direction
defined over $K$ is $\gg P^{2/3}B^{-2\zeta}$.
\end{lemm}

\begin{proof}
Consider a geometrically integral \(K\)-component of degree \(e\le4\) in the auxiliary
intersection. The contribution is \(O_e(1)\) if there are at most
\(e(e+1)^2\) points of this class on the component.

Beyond this threshold even a projection with fibres of size at most \(e\) has more
than \(e^2\) distinct images, as required for reconstruction by minors. Otherwise
these points span its affine linear span, since any hyperplane not containing the
curve meets it in at most \(e\) geometric points.

Their integral differences span its direction space over \(K\), bounding its Pl\"ucker
height and the minima of its saturated lattice polynomially. Recentring can always use
a point of the component in this class.

In the flat projective closure of the curve in the scaled lattice, the minimal
components of the special fibre have dimension one by the dimension theorem over a
DVR. Suppose first that none lies at infinity. On the normalization, the rational
section \(f_3(z')/X_0\) of \(\mathcal O(2)\) extends everywhere.

At horizontal divisors use \(-A_2/\rho\) by \eqref{eq:flat}. A vertical divisor maps
onto a component of the special fibre by finiteness of normalization over the
excellent local ring, so \(X_0\) is a unit at its generic point in a local
trivialization. Normality gives extension across the remaining locus.

Extend a geometric generic boundary point by properness after finite local extension.
Normalize its valuation by \(v(\pi)=1\). At this point \(A_2\in\pi R'\) in primitive
coordinates and \(f_3(z')=0\). Consequently all boundary points reduce to
\([0:0:0:1]\) in \([X_0:u:v:w]\).

In the chart \(w=1\), if the smaller of \(v(u),v(v)\) were \(<1/2\), division by the
square and the cube of a coordinate of that valuation in the two equations would give
a common root of the two binary reductions. Thus the points coalesce to depth at least
\(1/2\), and a \(K\)-rational boundary point to depth at least one.

For the latter, in global frame coordinates \(Z\), the matrix image \(AZ\) gains one
power of \(\mathfrak p\) in its coordinate ideal, up to the bounded denominators away
from that prime. Therefore
\[
 1\le H_K([AZ])\ll P^{-1}\prod_\sigma\|\sigma A\|\,H_K(Z),
 \qquad H_K(Z)\gg P^{2/3}B^{-2\zeta}.
\]
\end{proof}

\begin{lemm}\label{lem:ordinary-conic}
For a conic contributing more than \(e(e+1)^2\) points in the ordinary class,
the saturated tangent-frame model has no component at infinity in its special fibre.
Its boundary therefore satisfies Lemma~\ref{lem:boundary-depth}.
\end{lemm}

\begin{proof}
A conic satisfies this last height conclusion even before excluding a vertical
component. On its original saturated direction plane the restricted cubic factors as
its primitive conic times a residual line, up to a unit, because the highest ternary
part stays smooth.

That residual line misses the centre on reduction, and the reduced conic is smooth,
since a linear component passing through the centre would contradict ordinariness. In
a plane basis \(d,e_1\) with \(d\) exactly tangent and \(D_{e_1}g(a)=b_1\) a unit, its
scaled equation at the centre is
\[
 (\pi/\rho)b_1 X_0w+\gamma u^2+\pi\alpha u w+\pi^2\delta w^2=0.
\]
Here the plane frame gives the genuine conic closure, since its displayed equation is
primitive. The coefficient \(\gamma\) is a unit since the reduced conic does not
contain its tangent.

Its special fibre is a smooth conic in a plane of the scaled lattice (the intersection
lattice is saturated), with no component at infinity. All its boundary points have
\(u/(\pi w)\) integral by the displayed quadratic. This verifies the required boundary
depth in the global frame also.
\end{proof}

\begin{lemm}\label{lem:boundary-projection}
For such a component with more than \(e(e+1)^2\) points in the residue class, a
bounded integral projection is finite in both fibres and birational on the generic
fibre.

It separates generic boundary points, preserves their multiplicities and retains
height \(\gg P^{2/3-\omega}\) for each rational boundary point in the no-drop case,
for any fixed \(\omega>0\) and sufficiently small \(\zeta\).
\end{lemm}

\begin{proof}
Project the space curve from a point \([i:j:1]\) at infinity by
\((X_0,Z_1-iZ_3,Z_2-jZ_3)\). A sufficiently large fixed integer grid of centres gives
projections finite in both fibres, birational in the generic fibre, separating its
boundary points.

Indeed avoid their joining lines and the generic and special supports of the curve at
infinity. Avoid also the directions from one smooth affine geometric point to other
points of the curve and its tangent.

These exceptional sets occupy \(O_e(h)\) nodes of an \(h\)-by-\(h\) grid in either
characteristic, for large residue characteristic, by bounded degree. The centre then
misses the entire flat family, and projectivity and the line-fibre description give
finiteness. At the selected smooth point the image fibre has length one.

For this finite map the direct image of the structure sheaf is a finite
module over the image. At the length-one fibre the class of \(1\)
generates modulo the maximal ideal. Nakayama's lemma therefore makes
\(1\) a generator locally, giving degree one on the function fields.

The image has degree \(e\) by pullback of
\(\mathcal O(1)\), and each fibre has at most \(e\) geometric points. The pullback of
\(X_0\) on the common normalization is the original hyperplane section, so the
separated boundary multiplicities are preserved.

The unique geometric preimage of a \(K\)-rational point of the projected boundary is
fixed by Galois and is a \(K\)-rational point of the space curve. This supplies the
rational boundary height used below, even at a singular image point.

The special image contains a line at infinity precisely when the special space curve
has an infinity component, since the finite projection preserves dimensions and
\(X_0\).

More explicitly the primitive image equation defines the flat hypersurface closure,
and the image of the projective flat curve is closed, contains its generic image
densely and surjects onto this closure.

One can require as well that every rational boundary point retain a proportion
\(1-\tau\) of its logarithmic height. For \(Z=[a:b:c]\) let
\(I_{ij}=(a-ic,b-jc)(a,b,c)^{-1}\). A positive extra valuation requires locally
primitive \(c\) to be a unit. At most one pair has valuation exceeding \(v(h!)\) at a
given prime.

The maximum valuation is bounded by the valuation of \(\prod_i(a-ic)(a,b,c)^{-h}\), or
the analogous product with \(b\), whichever is nonzero. At least one is nonzero when
\(Z\) exceeds the heights of all grid centres. Thus \(\prod_{ij}\Nm I_{ij}\ll_{K,h}
H_K(Z)^h\).

At each embedding at most one centre loses more than a fixed archimedean factor, by
separation of the nodes and the bound on \(|c|\) required for such a loss. Excluding
\(O_{K,e}(h/\tau)\) further centres suffices.

The remaining choice gives projected rational boundary heights \(\gg P^{2/3-\omega}\),
for any fixed \(\omega>0\) on choosing \(\tau,\zeta\) small.
\end{proof}

\begin{lemm}\label{lem:boundary-height}
For the projected equation \(g\), a drop of degree gives \(M_T(g)\ge P\). Without a
drop, if \(j\) is the total multiplicity of rational roots of the top binary part
\(g_e\), then
\[
 M_T(g)\ge H_K([g_e])\gg P^{(e-j)/4+(2/3-\omega)j}.
\]
A plane cubic in its saturated tangent frame always has a degree drop.
\end{lemm}

\begin{proof}
Write \(g_e\) for the binary highest part of the projected curve. If the primitive
affine equation drops degree on reduction then \(1\le b<e\), since an actual integral
point precludes a nonzero constant reduction.

A nonzero coefficient of \(g_e\) belongs to \(\mathfrak p\,\mathfrak b(g)\), so its
absolute norm is at least \(P\Nm\mathfrak b(g)\). The top coefficients have weight one
in \(M_T(g)\), giving \(M_T(g)\ge P\). Otherwise there is no vertical infinity
component.

In a coordinate chart at the common reduced point the root differences have valuation
at least \(1/2\), by the depth above and a unit projection denominator. An irreducible
binary factor of degree \(m'\ge2\) has nonzero discriminant with excess valuation at
least \(m'(m'-1)/2\) by the root formula.

Here one can use a local unimodular coordinate change to make the leading coefficient
a unit after taking local content. Its determinant is a unit, so it preserves the
discriminant valuation. Normalize the factor's global coefficient ideal in the fixed
list.

Taking the norm and using discriminant degree \(2m'-2\) gives height \(\gg P^{m'/4}\).
The projective height of a linear factor equals the height of its root. Use
finite-place Gauss multiplicativity and multiply the archimedean Mahler measures of
the factors.

Degree is at most four, so the coefficient comparison of Lemma~\ref{lem:global-minor}
gives the displayed estimate.

For a plane cubic use its own saturated plane lattice. If the gradient on the original
plane is nonzero modulo \(\mathfrak p\), its image on the congruence sublattice is
exactly \(\pi R\), giving a scaled linear coefficient of valuation two.

If it vanishes on the entire reduced plane, the plane equals the tangent plane in
directions and its quadratic restriction is nonzero by the common-root test above.
This gives a quadratic coefficient of valuation two. All cubic coefficients have
valuation at least three.

Its primitive affine reduction therefore has degree one or two. The common width is
still \(T\).
\end{proof}

\subsubsection{}

Which low-degree components need more than a divisor estimate? A smooth conic or a
twisted cubic with distinct points at infinity has two independent linear factors in
its normalization denominator. A single boundary point instead calls for the
coefficient estimate just proved.

\begin{lemm}\label{lem:two-boundary}
A geometrically integral nonplanar space curve of degree at most three is a twisted
cubic. Such a curve, or a smooth conic, has \(O_{K,\eta}(B^\eta)\) integral points in
the original box if it has at least two distinct geometric points at infinity.
\end{lemm}

\begin{proof}
The following exhausts the nonplanar components of degree at most three. Over
\(\overline K\), the pullback of \(\mathcal O(1)\) to the smooth normalization of a
nondegenerate curve in \(\PP^3\) is a line bundle of degree \(e\) with at least four
independent sections.

Subtraction of one smooth point lowers the dimension of sections by at most one, while
a line bundle of negative degree has no section. Hence \(e\ge3\). At \(e=3\),
subtracting two points produces a degree-one line bundle with two independent
sections.

It is base-point-free, since a degree-zero line bundle has at most one section. Its
pencil maps the normalization to \(\PP^1\) with degree one. The original four sections
are then the full cubic system on \(\PP^1\), which embeds it as a smooth twisted
cubic.

In particular every conic used here is planar, and every cubic is planar or of this
last type.

A smooth conic or twisted cubic with at least two distinct geometric boundary points
has \(O(B^\eta)\) points in the original box. Given sufficiently many such points,
parametrize the conic by projection from one, or the twisted cubic by the planes
through the secant of two.

The latter pencil has degree one on the curve after removing the secant divisor of
degree two. The plane or secant and the pencil can be chosen of polynomial coefficient
size from the points (for a conic reconstruct its plane from three). The parameter
heights are polynomial except at the base points, counted separately.

The binary forms of degree \(e\) giving the inverse are reconstructed by minors from
\(2e+1\) distinct non-base parameter values and their actual points. Indeed the
cross-products of two solutions vanish identically by degree, and a primitive
representation of degree \(e\) has no common root, giving uniqueness up to scalar.

In a splitting field of bounded degree, two distinct integral linear factors of the
affine denominator have ideals dividing a fixed ideal of polynomial norm.

This follows from the binary resultant and fixed coordinate ideals as in
Lemma~\ref{lem:singular-plane-affine}, using a bounded binary change to give nonzero leading
coefficient and clearing its powers. Both factor values have polynomial size and
determine the parameter. The same unit count applies.
\end{proof}

\begin{theo}\label{thm:strong}
If a geometrically integral cubic hypersurface of dimension \(d\ge2\) has coefficient
height \(H_F\ge B^{15199/20000}\), then \eqref{eq:dimension-growth} holds.
\end{theo}

\begin{proof}
For a projected curve take \(P\asymp B^{9/22}\) and its tangent-frame
width \(T\ll B^{5/11+\zeta}\) from Lemma~\ref{lem:tangent-box}.
Combining the preceding estimates with~\eqref{eq:drop} gives the following bounds
in an ordinary residue class, up to additive constants and \(B^{O(\eta+\omega+\zeta)}\).
\[
\begin{array}{lcc}
\text{component}&\text{bound}&\text{exponent in }B\\
\text{conic, one boundary point}&T^{1/2}P^{-1/3}&1/11\\
\text{plane cubic or twisted cubic with drop}&T^{1/3}P^{-1/6}&1/12\\
\text{twisted cubic, one point, no drop}&T^{1/3}P^{-2/9}&2/33\\
\text{quartic}&T^{1/4}P^{-1/16}&31/352\\
5\le e\le\log(3B)&e^2T^{1/e}(\log(3B))^{\kappa}&\le1/11
\end{array}
\]
The last exponent omits powers of logarithms. For the quartic use \(M_T\gg P\) in both
alternatives. For degrees greater than \(\log(3B)\), the sum of squared component
degrees is \(O(u^2)\), also sufficient for conjugate intersections.

In~\eqref{eq:jetdegree} take $T=B$, retaining the maximum
before extracting the power of $B$. Put
\[
 \mu_*=(75-24\sqrt3)/44,\qquad
 \Delta=\frac{(15199/20000)(1-10^{-4})-\mu_*}{6\sqrt3}>0 .
\]
The sign follows already from $\sqrt3>34641/20000$.
With $\xi=10^{-4}$ in Lemma~\ref{lem:smooth-ternary-height}
we obtain
\[
 u\ll B^\eta\max\{1,B^{1/\sqrt3}M^{-1/(6\sqrt3)}
                           P^{-7/(4\sqrt3)}\}
       \ll B^{1/11-\Delta+\eta}.
\]
The ordinary classes together contribute
$O(B^{O(\eta+\omega+\zeta)}P^2(u^2+u B^{1/11}))$.
Before these small powers the two exponents are $1-2\Delta$
and $1-\Delta$. In the $O(P)$ classes on reduction lines use
the affine curve bound directly. This gives
$O(B^{O(\eta+\zeta)}P(u^2+uT^{1/2}))$ with the tangent width
$T\ll B^{5/11+\zeta}$. The corresponding exponents are at most
$13/22$ and $8/11$. Choose $\omega$ first, then the projection
parameters and $\zeta>0$ as above, finally the internal losses
$\eta$, so that their combined exponent is less than $\Delta/2$.
Lemma~\ref{lem:tangent-box} applies for every fixed $\zeta>0$.
On averaging over the primes we count each remaining point with
weight at least $1/2$. Thus each slice contributes $O(B)$ points,
including those on lines. The same estimate holds for the ruled
slices. Since there are $O(B^{d-1})$ slices, the theorem follows.
\end{proof}

\begin{rema}\label{rem:specified-prime}
In Theorem~\ref{thm:strong} the input of~\eqref{eq:jetdegree} is \(T=B\). The input
of~\eqref{eq:drop} on a projected curve is its actual, possibly smaller, tangent-frame
width. In the valuation integral the two numerical gains are \(27/16+1/16=7/4\).

The remaining prime-sum constants in Lemma~\ref{lem:other-primes} are those in
\cite[Claim~3.17 and (2.12)--(2.14)]{ParedesSasyk2022}. Their thresholds depend on
\(K,e,A,\eta\). They enter the choice of \(t\) and the first admissible prime pool.

The geometric degrees excluded there are those of the line incidence and ternary
discriminant in the fixed surface parameter space.
\end{rema}

\subsection{Cones with a five-dimensional base}\label{sec:c5}

By Proposition~\ref{prop:c4} we may assume that the vertex-free
base is normal of dimension five. There are seven essential
variables. What happens when two successive minima of the vertex
exceed $B$? We first exploit divisibility in a variable occurring
linearly. In the remaining cases we use the differences of the
points in each fibre to restrict the possible fibres.

Write \(k_0=d-5\) for the vector dimension of the vertex \(V\), \(J_A\) for the
relative Pl\"ucker height of a vector space \(A\), and \(t\) for the number of vertex
minima exceeding \(B\). Keep the ordered weights and the number \(H=C_{K,d}H_F\) from
Proposition~\ref{prop:c2}.

If \(W=\sum_{i=1}^7w_i\), then \(J_V\asymp H^W\gg B^t\). For the inverse image \(A_i\)
of the first \(i\) quotient columns, covolume multiplication and saturation give
\(J_{A_i}\ll H^{\sum_{j>i}w_j}\). Each vertex fibre contributes \(O(B^{k_0-t})\).

All widths, integral lifts and coefficient norms below are polynomial in \(B\), by the
cutoff, the bounded indices, and \(0\le w_i\le1\).

\begin{lemm}\label{lem:linear-cone}
If an essential direction occurs linearly, let \(U\) be its inverse image in the
original space. If \(t\) vertex minima exceed \(B\), the number of points in the original box is
\begin{equation}\label{eq:linearcone}
 O_{K,d,\eta}(B^d+B^{d-t+\eta}J_U).
\end{equation}
\end{lemm}

\begin{proof}
For any linear variable in the quotient, let \(U\) be the full inverse image of its
direction. If its relative direction minimum in the quotient is \(\nu\), then
\(J_U\asymp J_V\nu\). In the quotient by \(U\), choose a minimum frame, and lift it to
integral columns \(e_i\).

Fix an integral lift \(v\in U\setminus V\) of polynomial size. Put \(q(z)=D_vF(\sum
z_i e_i)\), \(g(z)=F(\sum z_i e_i)\). The polynomials are coprime since the equation
in the enlarged frame is \(u q+g\). The locus \(q=0\) is a proper intersection in the
original coordinates.

For a solution with \(q\ne0\), clear the bounded frame index first. Writing
its lift as \(\sum z_i e_i+p\) with \(p\in U\) integral gives \(q(z)\mid\kappa g(z)\),
where \(\kappa\) is one fixed nonzero integral coefficient of \(D_vF\). Indeed the
multiplier in \(D_pF\in K D_vF\) has denominator dividing \(\kappa\).

The resultant argument of Lemma~\ref{lem:c3} saves one relative width among the six,
all \(\gg B\). A nonzero \(q(z)\) determines the one remaining coordinate modulo
\(V\). The vertex fibre bound times the six remaining widths, with one saved by
divisibility, gives~\eqref{eq:linearcone}.

We may take the shears in that argument from a bounded integer grid, adding narrow
variables to wide ones, so the rectangular widths used here are preserved.
\end{proof}

Two weights are at most \(1/3\), since otherwise every monomial is divisible by the
same variable. Call the \(j\) weights above \(1/2\) large. The corresponding variables
occur only linearly and their derivatives are independent quadrics in the other
\(7-j\) variables. Hence \(j\le4\).

For \(j\ge2\) we have \(w_2+w_6+w_7\le1\), since otherwise both first derivatives
would be multiples of the last variable squared. For \(t\ge3\) use
Lemma~\ref{lem:coarse} with threshold \(5/6\). With \(j=0\), one has \(W\le19/6\),
contradicting \(J_V\gg B^3\).

With \(j=1\), \(W-w_1\le8/3\), and for \(j\ge2\), \(W-w_1\le 7/2\) by the preceding
derivative inequality, \(w_3,w_4\le1\) and \(w_5\le1/2\). Formula
\eqref{eq:linearcone} in the first direction suffices because \((5/6)(7/2)<3\).

It remains to prove the assertion for vertex rank two with two long directions. Indeed
if \(t=2\) and \(k_0>2\), quotient by the span of the first \(k_0-2\) vertex minima.
Lemma~\ref{lem:shortquotient} requires a bound on the rank-two quotient in each new
coordinate system and at its own common width.

Recompute its two vertex minima at that width. With at most one long direction the
argument using dimensions five and six already applies. With two long directions apply
the rank-two argument below, including the coefficient cutoff for the transformed
equation.

This gives the uniform hypothesis of the lemma for every coordinate system. In the
rank-two model write \(B\) for its width and take \(H\ll B^{19/25}\) by
Theorem~\ref{thm:strong}. For a linear direction whose inverse
image satisfies $J_U\ll H^{13/5}$, the second term
in~\eqref{eq:linearcone} is bounded as follows
\[
 B^{d-2+\eta}J_U
 \ll B^{d-2+\eta+(19/25)(13/5)}
 = B^{d-3/125+\eta}.
\]
For example, $\eta=1/125$ gives $O(B^{d-2/125})$ for this
term. The contribution from the proper intersection remains
$O(B^d)$.

\subsubsection{}

Which binary quadratic estimate applies with at most two large weights? Write
\(j=\#\{i:w_i>1/2\}\). The binary block has generic rank zero, one or two. The last
case leaves an inhomogeneous binary norm equation.

\begin{lemm}\label{lem:c5-smallweights}
In the rank-two vertex model with two long minima and \(H_F<B^{19/25}\), the bound
\(D_d\) holds when \(j\le2\) or \(W-w_1\le13/5\).
\end{lemm}

\begin{proof}
If \(j=0\) and \(W-2w_7\le13/5\), apply \eqref{eq:unequalbox} to the affine cone of
the base using the fivefold theorem and \(u=5\). The smallest width is \(\asymp B
H^{w_7}\) and before counting the lifts along the vertex we obtain \(O(B^{5+\eta}H^{W-2w_7})\).

Continue with $j=0$ and suppose $W-2w_7>13/5$. Then
$w_2>1/3$, since otherwise $W-2w_7\le1/2+5/3$. The degree
in the first two variables is at most two. The quadratic part
is a binary form with coefficients linear in the other five variables.
If its generic rank is zero, the two independent quadratic derivatives give
\(W-w_1\le1+w_3+w_4+w_5\le5/2\).

At generic rank one the coefficient matrices have a common image line, since any two
nonproportional binary squares span a pencil of generic rank two. Write a nonzero
coefficient as \(\lambda(l_1x_1+l_2x_2)^2\), for the coefficient of \(x_i\),
\(i\ge3\). The line is defined over \(K\).

Normalize \((l_1,l_2)\) in a fixed integral ideal. Integrality makes
\(|\Nm\lambda|\gg_K1\), and balancing by unit squares gives \(|\sigma\lambda|\gg_K1\)
at every embedding. The balanced original cubic and the archimedean quotient column
norms give \(|\sigma l_h|\ll H^{(1/2-w_h-w_i/2)/k}\) for \(h=1,2\).

For \(v=l_2e_1-l_1e_2\) this gives \(J_U\ll H^{1/2+w_3+w_4+w_5+w_6+w_7/2}\le
H^{5/2}\). This direction occurs linearly, since all the coefficient quadrics kill it
and the cubic is essential. At generic rank two, complete the binary square over the
rational function field of the five remaining variables.

The critical value is nonzero there. If it vanished identically, the graph of the
rational critical centre would be singular on the cubic by differentiation in the five
parameters. Its projectivization would have dimension four, contradicting normality of
the fivefold.

Discard the zeros of the determinant and of the critical value numerator by proper
intersection on the original cone. For every other parameter the binary norm count of
Proposition~\ref{prop:quadric} is \(O(B^\eta)\), uniformly as these coefficients
have polynomial size.

The remaining excess width exponent is at most \(W-w_1-w_2\le3/2+2/3\).

If \(j=1\), the first derivative gives \(w_7\le(1-w_1)/2<1/4\), hence
\(W-w_1\le2+1/3+1/4<13/5\). For \(j=2\), the two-derivative inequality gives
\(W-w_1\le5/2\). Both use \eqref{eq:linearcone}. The same bound applies for any \(j\)
with \(W-w_1\le13/5\).
\end{proof}

\subsubsection{}

How do differences within a fibre restrict the choice of a hyperplane? With three large
weights the derivatives span binary quadrics. Their values restrict the pencil to at
most two directions for each nonvertex difference.

If \(W-w_1>13/5\), neither \(w_3+w_4+w_7\) nor \(w_3+w_5+w_7\) is at most one, since
adding \(w_2+w_6\le1-w_7\) and the other weight \(\le1/2\) would give \(W-w_1\le5/2\).
The three derivatives therefore form the full space of binary quadrics in \(x_6,x_7\).
Put \(A=A_3, S=A_5\), so \(J_A\ll H^2\) and \(J_S\ll H^{2/3}\).

For a fixed direction \([x_6:x_7]\) in the resulting hyperplane pencil, let \(l\) cut
out \(S\) there. Up to linear choices on this hyperplane its equation is
\[
 l^2 u + l R_2(v,w)+R_3(v,w)=0 ,
\]
where \(v,w\) are the two directions in \(S/A\). Indeed at least one binary derivative
is nonzero on that direction, and absorbs all remaining terms divisible by \(l^2\).
The pure binary cubic \(R_3\) on \(S/A\) is independent of the direction, and \(R_2\)
varies linearly in it.

Its coefficients are homogeneous linear functions of a representative of the pencil
direction. The points on \(S\) contribute \(O(B^d)\) by the grid bound there. Take \(G\)
equal to this equation when \(R_3\ne0\), or divide by \(l\) when \(R_3=0\).

In the latter case \(R_2\) vanishes identically for at most one direction, since
vanishing for two would allow the full binary quadratic derivatives to absorb the
entire remaining cubic, leaving two additional vertex variables. Such an exceptional
hyperplane contributes \(O(B^d)\).

In every retained hyperplane \(G|_S\) is a nonzero form pulled back from \(S/A\). All
these spaces and coefficients have polynomial height.

Indeed a hyperplane with a point of the box outside \(S\) has height \(O(J_S B)\) by
taking their span, and restricting the original form or dividing by the primitive
linear equation requires only fixed-size linear systems of polynomial height.

\subsubsection{}
The following observation allows us to shorten the differences
within each fibre while keeping the original box for the points.

\begin{lemm}\label{lem:fibre-packing}
Suppose a finite set of vectors of width $B$ is partitioned into
fibres, each contained in an affine space of dimension at most $j$.
For $1\le r\le B$ it is a union of $O((B/r)^j)$ sets in each of
which two vectors in the same fibre have difference of width $O(r)$.
\end{lemm}
\begin{proof}
Choose a maximal $r^{1/k}$-separated subset in each fibre, using
the maximum archimedean distance. Disjoint balls of half this radius
in the underlying real space of dimension at most $kj$ give
$O((B/r)^j)$ centres. Number the centres separately in each fibre,
and assign to each point the number of a nearest centre.
\end{proof}

\begin{lemm}\label{lem:c5-threeweights}
In the nine-variable case with two long vertex directions,
$j=3$ and $W-w_1>13/5$, the points on the retained pencil members
number $O(B^7)$ in all.
\end{lemm}
\begin{proof}
Take $r=B^{99/100}$ and partition by the image modulo $A$. The
equation in each fibre off $S$ is affine linear and nonconstant,
so its solutions lie in an affine four-space. By
Lemma~\ref{lem:fibre-packing} there are $O(B^{4/100})$ sets to
count. Work in one of them. Let $U\subset A$ be spanned by the
integral vectors of width $O(r)$ in $A$, with the constant covering
all these differences. Put $a=\dim U\le5$.

On a retained pencil hyperplane $H'$ the number of images modulo
$A$ off $S$ is
\begin{equation}\label{eq:three-pencil-images}
                \ll B^{174/25}r^{-a}J_U .
\end{equation}
Indeed the three coordinates of $H'/A$ have widths
$O(\max(1,B/\rho_i))$ in a minimum frame, with $\rho_i$ the
relative minima in the induced lattice. These are at least the
corresponding minima of the ambient quotient by $A$. Hence any
two widths have product $O(B^2J_A)$, and also
$O(B^2 H)$ since all four remaining weights are at most $1/2$.
Indeed the last four columns of the minimum frame modulo $V$
project to a frame of bounded index modulo $A$. After division
by their original lengths they still have bounded inverse on
the quotient, by the determinant comparison in
Lemma~\ref{lem:cone-disc}. This gives the asserted comparison
of minima. Clear the bounded index in $H'/A$ and let $b_i$ be
integral lifts of the columns of its minimum frame.

Choose an index $i$ with $c=l(b_i)\ne0$. For an integral lift \(x\) solving \(G=0\), the
value \(l(x)\) divides \(G|_S(cx-l(x)b_i)\), by reduction of the homogeneous
polynomial modulo \(l(x)\). Clear polynomially bounded fixed denominators of the forms
first.

The right side is independent of the \(i\)-th quotient coordinate and is a nonzero
polynomial in the others, since the displayed projection surjects onto \(S/A\) and
\(G|_S\) descends there. At a nonzero value the divisor bound determines the \(i\)-th
coordinate up to \(O(B^\eta)\) choices.

At zero, the grid bound in the other coordinates gives the same
bound by the largest product of two widths. Here the division
argument concerns the image modulo $A$ since $G|_S$ factors
through $S/A$. With $\eta=1/100$ we obtain $O(B^{2+1/100}J_A)$
if $a=5$, when $U=A$, and $O(B^{2+1/100+19/25})$ otherwise.
This proves~\eqref{eq:three-pencil-images}, as
$174/25-5(99/100)=2+1/100$.

In each fibre having a nonvertex difference fix two points with
such a difference. Every point differs from one of the two by
$h\in U\setminus V$. For a fixed $h$ the nonzero binary quadric
$D_hF$ allows at most two pencil directions. Given the image
modulo $A$, the chosen point and $h$ recover the point counted.
The $O(r^a/J_U)$ possible differences thus account for $O(B^{174/25})$
per set by~\eqref{eq:three-pencil-images}. Fibres with only vertex
differences have bounded size and there are $O(B^4J_A)$ images,
with $J_A\ll H^2$. Multiply by $O(B^{4/100})$ to conclude.
\end{proof}

\subsubsection{}

Which pencils of singular ternary quadrics remain with four large weights? Take the
span of the differences of integral points in a fibre of the three-dimensional
quotient. Its derivative image consists of quadrics through the corresponding quotient point.

Put \(S=A_4\), \(J=J_S\), \(T=K^{d+2}/S\). It has dimension three and the quadratic
derivatives along \(S\) span a four-dimensional subspace \(P\subset\mathrm{Sym}^2
T^*\) with kernel \(V\). For \(a\ge b\ge c\) the final three weights, four quadratic
monomials must have weight strictly less than \(1/2\).

If \(2b\ge1/2\) there are at most three involving the last variable. If \(a+c\ge1/2\)
there are at most three in the last two. Thus \(b<1/4\), \(a+c<1/2\), and
\[
 J\ll H^{3/4}\ll B^{57/100}.
\]
All minima of \(S\) lie in a fixed multiple of the relative box. In the
three-dimensional original quotient there are \(O(JB^3)\) candidates \(y\), of which
\(O(JB^{3-i})\) belong to a fixed space of codimension \(i\), by coordinate projection
in the minimum frame.

Each fixed proper hyperplane section of the original hypersurface contributes \(O(B^d)\) by
the grid bound. We use this for bounded unions of hyperplanes. Moving pencils below
are summed with their multiplicities.

\begin{lemm}\label{lem:c5-singular-pencils}
In the same nine-variable case, suppose $j=4$. After removing
$O(B^7)$ points, the remaining points can be partitioned into $O(B^{5/100})$ sets.
Within each set the differences in each fibre have derivative
image a two-dimensional pencil with a common linear factor,
and their span has dimension $k_0+2$, where $k_0=2$.
\end{lemm}
\begin{proof}
Remove the proper section $y=0$ in $T$. The derivatives in $P$
have no common zero outside a bounded union of hyperplanes
(one nonzero ternary quadric has at most two linear components,
and two independent ones meet off their common components in
finitely many points). Remove these hyperplanes too. Each fibre
of the remaining points lies in an affine five-space. Apply
Lemma~\ref{lem:fibre-packing} with $r=B^{99/100}$.
Within one set let $L_y\subset S$ be the span of the differences
in the fibre over $y$. Its image consists of quadrics vanishing
at $y$. Put $b'=\dim L_y$, $D=J_{L_y}$, with $J_0=1$.
The fibre contains $O(r^{b'}/D)$ points since its differences span $L_y$.

If the image contains a nonsingular ternary quadric, there are
$\gg r^{b'}/D$ short integral combinations of the minimum columns
of $L_y$ whose images are nonsingular.
Indeed the determinant polynomial in the coefficients is nonzero of degree three.

Enlarge the individual coefficient boxes of widths \(r/L_i\) by a fixed factor,
giving at least six choices per coordinate. Slicing the grid gives at most a fraction
\(3/\min_i |\mathcal A_i|\le1/2\) of zeros, by the usual polynomial grid bound with
degrees summed.

All these $h$ lie in a box of width $O(r)$ in $S$. As
$J\ll B^{57/100}\ll r$, they number $O(r^6/J)$. For each such
$h$ the smooth conic $Q_h=0$ has $O(J B^{1+1/100})$ possible
integral quotient vectors by~\eqref{eq:unequalbox} with $u=1$,
using the conic bound summed over multiples. Thus the total contribution of these fibres
is $\ll B^{5/100}r^6 B^{1+1/100}=B^7$ over all sets.

It remains to consider linear families of singular ternary quadrics. Over the
algebraic closure, such a family has a common factor or depends on two fixed
variables. If it contains \(2xy\), write the last column of a general member as
\((d',e',f')\).

The first two determinant coefficients in its pencil with \(2xy\) give \(f'=d'e'=0\).
Swap \(x,y\) so that \(e'=0\) on the family. The last coefficient gives \(c'(d')^2=0\)
with \(c'\) the coefficient of \(y^2\). This gives the two stated alternatives. A
rank-one-only family has dimension at most one.

Write \(N=P^\perp\subset\mathrm{Sym}^2 T\), of dimension two. A three-dimensional
family with common factor must be \(l T^*\) with \(l\) in the common kernel of \(N\),
of dimension at most one by independence.

A three-dimensional binary family requires a plane on which all of \(N\) vanish, and a
single nonzero member has at most two linear factors. These possibilities give
boundedly many families and \(y\)'s in a bounded union of hyperplanes, by choosing one
nonzero singular member per family.

These hyperplanes depend only on $P$. Even when defined over
an extension, they contribute $O(B^7)$ in all by the grid bound
in the original coordinates.

Fibres with $b'\le k_0+1$ contribute $O(J B^{k_0+4})$ per set, hence
$O(B^{6+57/100+5/100})$ in all. The remaining $L_y$ contain
$V$ and are full inverse images of two-dimensional pencils
$R\subset P$.
Their parameter height is the original height \(D\).

Wedging the fixed vertex with lifts of two generators gives a linear projective
embedding of their Pl\"ucker coordinates, preserving degrees. If \(R\) has binary
support \(U_2\) and \(y\) evaluates nontrivially there, then \(R=lU_2\) where \(l\)
vanishes at \(y\). Otherwise \(U_2=y^\perp\) for \(y\ne0\).

Since \(R\subset P\), some nonzero member of \(N\) vanishes on \(U_2\), giving \(y\)
as one of its linear factors. There are at most three singular projective members of
\(N\) unless all are singular.

In the latter case the same classification shows all factor directions belong to a
fixed plane or to the union of a fixed line and a fixed plane. All these \(y\)'s are
covered by boundedly many proper hyperplanes.
\end{proof}

\begin{theo}\label{thm:c5}
A geometrically integral cubic hypersurface of dimension at least five whose
vertex-free base has dimension at most five satisfies \eqref{eq:dimension-growth}.
\end{theo}

\begin{proof}
For \(t\le1\) apply Lemma~\ref{lem:shortquotient} and Theorems~\ref{thm:five}
and~\ref{thm:five-six}. The inequalities following~\eqref{eq:linearcone} cover
\(t\ge3\) and reduce \(t=2\) to vertex rank two. Lemmas~\ref{lem:c5-smallweights}
and~\ref{lem:c5-threeweights} leave \(j=4\).

By Lemma~\ref{lem:c5-singular-pencils} we need only count common-factor pencils.

For the common-factor pencils write \(R=lA_l\), and let \(M_1,M_2\) span \(N\). Off
their common kernel the multiplier plane is uniquely determined by the proportional
nonzero span of \(M_1l,M_2l\). Their dependence locus in \(\PP(T^*)\) is proper.

Indeed if one map has rank at least two, independent image vectors and their sum force
the proportionality scalar to be constant, followed by adding a vector of independent
image for each other input, including vectors in its kernel.

In the rank-one case proportionality at every input would give a common image line
and, by symmetry, proportional matrices. Thus the moving parameter has dimension at
most one. Its Pl\"ucker image has bounded degree by its fixed-degree formulas on minor
charts.

A curve component cannot be a Pl\"ucker line, since all its pencils would contain a
fixed nonzero quadric, which has at most two linear factors, whereas \(l\) varies and
determines \(R\). By the curve theorem (and conjugate intersections) there are
\(O(D^{1+\eta})\) candidates per height range.

For each, \(O(JB^2)\) quotient vectors suffice, by the linear factors of a nonzero
member. Each fibre contains \(O(B^{k_0+2}/D)\) points.

In the common kernel the unique possible factor \(l_0\) descends. Discard its zero
hyperplane. For \(R=l_0 A_2\) the remaining \(y\)'s annihilate a two-dimensional
space, hence number \(O(JB)\) per pencil. The planes \(A_2\) fill a linear parameter
plane in the original Pl\"ucker embedding and have \(O(D^3)\) candidates.

Compare with the bound by all \(O(JB^3)\) quotient vectors, each assigned its own
actual \(L_y\). At height \(D\) the result is
\[
 \ll J\min(B^{k_0+3}D^2,B^{k_0+5}/D)
 \le J B^{k_0+13/3}.
\]
There are $O(\log(3B))$ ranges in each of $O(B^{5/100})$ sets.
Since $5/100+57/100+13/3<5$, their total is $O(B^7)$.
For the moving pencils the exponent after restoring the sets is
at most $k_0+4+57/100+5/100+O(\eta)$, also strictly less
than seven. This proves the assertion.
\end{proof}

\begin{rema}\label{rem:c5-sum}
The two numerical margins in the rank-two vertex estimate are
\(2-(19/25)(13/5)=3/125\) in~\eqref{eq:linearcone} and \(5-5/100-57/100-13/3=7/150\) in the
common-kernel pencil. The rank-three determinant used to count short combinations
removes at most \(3/6\) of a coefficient grid.

Averaging over the remaining combinations therefore introduces
a factor of at most two, in addition to the lattice factors of
Remark~\ref{rem:minima-frame}. For the moving pencils let $C$ be
the Pl\"ucker image of $l\mapsto lA_l$, defined on the minor charts
of $M_1l,M_2l$. Its degree enters~\eqref{eq:bck-curve} through
the factor $c_1(K,m)(\deg C)^2$.
\end{rema}

\subsection{The Gauss image and short sections}

Write $\gamma$ for the Gauss map of $Y$ and put
$a=7-\dim\overline{\gamma(Y_{\rm sm})}$. If $a\le2$, how many
three-spaces of small height contained in $Y$ can pass through
a given smooth point? We study their directions in the tangent
space. At the end of this subsection we relate the condition
$a\le2$ to the dimension of the singular locus.

Assume normality by Proposition~\ref{prop:nonnormal}. A vertex of vector dimension at
least two is covered by Theorem~\ref{thm:c5} and Proposition~\ref{prop:c4}. Any short
vertex direction gives the sixfold bound by Lemma~\ref{lem:shortquotient}.

We can therefore assume that the vertex has vector dimension at most one and contains
no nonzero integral vector of relative width \(O(B)\), with the fixed constants needed
below.

\begin{lemm}\label{lem:gauss-open}
If $a\le2$, there exists an open subset $O$ of $Y_{\rm sm}$
disjoint from every five- or six-space contained in $Y$, with
$N_K(Y\setminus O,B)\ll_K B^7$. In each pencil through a six-space
all retained residual radical points are singular on $Y$.
\end{lemm}

\begin{proof}
Suppose first that \(a\le2\). On the smooth open set of maximum Gauss rank the tangent
quadratic form in seven direction variables has radical dimension \(a\). Its totally
isotropic spaces have dimension at most \(a+\lfloor(7-a)/2\rfloor\le4\). Thus no
contained five- or six-space meets this open set.

The six-spaces are components of its complement and are bounded in number. For each
such six-space remove also the preimage of its hyperplane pencil. On the maximum-rank
set its dimension is at most \(a+1\), by the tangent space bound on Gauss fibres.

The smooth points where the Gauss differential vanishes have boundedly many different
tangent hyperplanes, since on each irreducible stratum a morphism with zero
differential is constant in characteristic zero. Delete those hyperplane sections.

In each pencil through a contained six-space there are only boundedly many exceptional
hyperplanes after whose deletion every radical point of its residual quadric is
singular on \(Y\). To verify this, take the six-space \(y=z=0\) and put \(z=ty\). The
equation restricts to \(yR_t\) with
\[
 R_t=x^{\mathsf t}A(t)x+y b(t)^{\mathsf t}x+y^2 d(t),\qquad A(t)=A_0+t A_1 .
\]
Away from the zeros of a generic-rank minor, every vector in \(\ker A(t)\) extends to
a local rational kernel section. Differentiating its zero quadratic value gives
\(x^{\mathsf t}A_1x=0\). This gives both normal derivatives at radical points with
\(y=0\). For \(y=1\) solve \(2A(t)x+b(t)=0\).

Off the finitely many exceptional augmented minors it is either inconsistent
everywhere or has a rational section. The critical value along it is independent of
the chosen solution. Exclude its boundedly many zeros if it is generically nonzero.

If it is identically zero, extend each solution along the pencil and differentiate its
zero value. This gives the missing normal derivative in the \(z\) direction. Delete
these exceptional hyperplane sections and the parameter at infinity. Denote the
remaining open set by \(O\).

All deleted loci have bounded degree and dimension at most six and contribute \(O(B^7)\) by
the grid bound.
\end{proof}

\begin{lemm}\label{lem:gauss-four-parameter}
The contained four-spaces meeting \(O\) have parameter dimension at most four.
\end{lemm}

\begin{proof}
Through any \(x\in O\) the family of contained four-spaces has dimension at most one.
A four-dimensional totally isotropic direction space is impossible for \(a=0\). For
\(a=1,2\) it contains the full radical.

In the nondegenerate quotient its projectivization is a maximal plane on a smooth
four-dimensional quadric or a line on a smooth three-dimensional quadric,
respectively.

On the four-dimensional quadric, realized as \(\mathrm{Gr}(2,4)\), the planes in each
ruling are parametrized by \(\PP^3\), those through a given point by a parameter line.
A closed family of dimension at least two therefore sweeps the quadric.

On the three-dimensional quadric such a family of lines must also sweep, since on a
swept surface infinitely many lines through its general point would fill the tangent
plane and make that surface a plane, which this quadric does not contain.

Sweeping the quotient forces the cubic tangent direction form to vanish on the entire
tangent quadric, since each of the allowed spaces contains the radical. The tangent
hyperplane section would then have a linear six-space component, excluded on \(O\).

It follows that the four-spaces meeting \(O\) have parameter dimension at most
\(7+1-4=4\).
\end{proof}

\subsubsection{}

The eight successive minima of the annihilator give a flag through
each point of $O$. We count the proper sections first. For a
three-space contained in $Y$ we shall instead choose a point of
least height on it and count the spaces through that point.

\begin{lemm}\label{lem:seven-flag}
For all but \(O_K(B^7)\) points the flag gives an integral cubic
surface section or a contained three-space of height \(D\ll B^{5/8}\). The proper
sections contribute \(O_K(B^7)\).
\end{lemm}

\begin{proof}
Use the flag of eight annihilator minima of \S\ref{sec:mid}. The projective six-space
\(E_2^\perp\) and five-space \(E_3^\perp\) have heights \(\ll B^{2/8},B^{3/8}\).

The incidence estimate of that section with \(n=9,b_0\le5\) gives codimension at least
two and three, respectively, for zero, reducible or nonnormal sections (use
\(t_0=4,3\)). They give \(O(D^{8+\eta})\) bad spaces per dyadic height.

For two ordered normal widths \(M_1,M_2\), divide the grid count \(D^9/M_1^2\) by
\(\gg M_2/M_1\). For three divide \(D^9/M_1^3\) by \(\gg(M_3/M_1)^2\), from the three
elementary shears. We estimate first the points off the geometric
linear components of a nonzero restriction. Put $i=2,3$ for the
number of normals, $u=7-i$, $D=cB^{i/8}$, $T=B^{1/100}$ and
$\eta=1/1000$. If the second minimum of their common kernel is
at most $T$, choose two independent integral columns there. There
are $O(T^{18})$ choices. Each normal of width $M$ now has $O(M^7)$
choices. Including the minimum intervals gives
$O(T^{18}D^{7+\eta})$ spaces. Each contributes $O(B^{u+\eta})$ by
the fivefold and fourfold bounds, the quadric estimate and
conjugate intersection. The exponent is at most
$7-i/8+18/100+(1+i/8)\eta<7$.

Otherwise we obtain integral coordinates of width $O(B)$ in
the first position and $O(B/T)$ in all the others. Indeed,
adjoin to the coordinate tuple $z$ the entries
$\lfloor T^{1/k}\rfloor z_i$ for $i\ge2$. Multiply this tuple
by each maximal minor as in Lemma~\ref{lem:section-frame}.
The expansion for $z_i$ omits the $i$-th column, whose relative
width is at least $T$ for $i\ge2$. This absorbs the integer
multiplier at infinity, and all the entries obtained are integral.
The enlarged tuple thus has height $O(B)$. Balance one of its
representatives. For the nonlinear
components the common-width cone bound is $O_\nu(X^{u+\nu})$
for every $\nu>0$. Equation~\eqref{eq:unequalbox} now gives
$O(B^\eta (B/T)^u T)$ per space. The $O(D^{8+\eta})$ choices
therefore give $O(B^7)$ in all.

Components over an extension are treated by conjugate intersection. A rational
four-space component of a five-space which meets \(O\) requires that five-space to
contain one of the four-spaces just parametrized. Its parameter dimension is at most
\(4+3=7\).

The family of frames of three normals has dimension at most
$7+9=16$. Take dyadic intervals with lower ends $x,y$ for
$M_2/M_1,M_3/M_2$, respectively. Put $t=(cB/(x^7y^6))^{1/8}$. The eight
minima have product $O(B)$, so the first three widths are
$O(t),O(tx),O(txy)$. Enlarge the first to $O(tx)$. The grid
bound gives $O((tx)^7(txy)^9)$ frames. For each space, multiply
the first original row by a nonzero integer of $\OK$ of width
$x$ and add multiples of that original row to the next two
rows, of widths $x,xy$ respectively. This gives $\gg x^3y$
distinct frames. Division leaves $O(B^2/(xy^4))$ spaces. Both
ratio sums converge.

Each resulting linear component contributes \(O(B^5)\). Larger linear components miss \(O\).
For the normal sections remove the singular points. In the two
cases the contributions per slice are $O(B^4)$ and $O(B^3)$,
respectively, and there are $O(B^{9/4})$ and $O(B^{27/8})$
slices. We can now take both sections to be normal and smooth at $x$.

The two lists of indices for the final five normals are \((1,2,3,6,7)\) and
\((1,2,4,5,8)\), with geometric mean of their height bounds \(O((BM_1M_2)^{1/2})\ll
B^{5/8}\). The first ranges over three-spaces in \(E_3^\perp\) through \(E_7^\perp\),
a line through \(x\).

The fourfold tangency incidence of \S\ref{sec:mid} gives a general integral section.
For the second work on the normal fivefold in \(E_2^\perp\) with \(W=E_5^\perp\). A
contained \(W\) has the required height for this list, since \(M_3\le M_8\).

Otherwise the vector vertex of the fivefold meets \(W\) in rank at most two, since
rank three would force a pure cube on \(W\), with every zero there in the vertex,
contrary to smoothness at \(x\). A general plane in \(W\) through \(x\) has nonzero
restriction and vertex intersection rank at most one.

The second family contains all three-spaces through that plane in \(E_2^\perp\), by
the flag dimension inequalities. The generic irreducibility argument in
\S\ref{sec:mid} applies. Bounded grids in both nonempty parameter opens give the
claimed heights.

Thus either an integral section or a contained three-space is available
at \(D\ll B^{5/8}\). For the good sections apply
Lemma~\ref{lem:negative-moment} with \(n=9,q=5/8\).
The squared-degree and intermediate-degree terms have exponents at most
\(45/8+19\sqrt3/24\) and \(279/40\) before the loss. The lines use
\(2+8q=7\).

For the nonnormal and conical integral sections use
Lemma~\ref{lem:mid-incidence} with $D_*\ll B^{5/8}$.
\end{proof}

\begin{lemm}\label{lem:seven-directions}
For a fixed smooth witness \(p\), the family of contained three-spaces through \(p\)
meeting \(O\) has dimension at most four. Every sweeping four-dimensional component of
its direction parameters is nonlinear in the Pl\"ucker embedding.
\end{lemm}

\begin{proof}
For a fixed smooth \(p\), only count spaces meeting \(O\). In its tangent hyperplane
write the equation as \(x_0 Q_p+C_p\). If the tangent hyperplane contains no six-space
on \(Y\), then \(Q_p,C_p\) cut out a direction variety of dimension at most four.

Indeed a shared factor would give a linear component in the tangent section, and the
hyperplanes with \(Q_p=0\) have been removed. A family of direction planes sweeping a
nonlinear fourfold has dimension at most four.

At its general smooth point the directions of the planes are lines of a proper closed
subset of the tangent \(\PP^3\), since otherwise the entire tangent four-space would
lie in the fourfold.

Lines on a surface have parameters of dimension at most two (through a smooth point
their directions are in its tangent line of directions). Incidence gives \(4+2-2=4\).
Swept linear four-spaces lift to a five-space missing \(O\).

For a swept locus of dimension at most three the planes have at most three parameters,
by incidence in the tangent space.

If the tangent hyperplane contains a six-space on \(Y\), it belongs to the residual
pencil above. A three-space meeting \(O\) lies in the residual quadric. The chosen
parameter is outside the exceptional hyperplanes, so smoothness of \(p\) on \(Y\)
excludes the residual radical.

The quadric rank \(R\) is at least five, because at rank at most four each geometric
point belongs to a contained five-space. The tangent quotient \(p^\perp/Kp\) has
radical dimension \(b=8-R\) and rank \(r=R-2\). A totally isotropic three-space
meeting its radical in dimension \(j\) has parameter dimension
\[
 j(b-j)+m(r-m)-m(m+1)/2+m(b-j),\qquad m=3-j .
\]
This chooses the radical intersection, an isotropic \(m\)-space in a nondegenerate
quadratic space, and a linear lift.

The middle count follows by imposing the \(m(m+1)/2\) independent pairings on
independent columns and dividing by the frame group, or by successively choosing a
nonzero isotropic vector in its predecessor's orthogonal quotient. For \(R=5,6,7,8\)
the maxima are \(4,4,3,3\).

A four-dimensional linear family of direction planes would lie in one three-space,
having at most three parameters, or have a common line. In the latter case its linear
quotient sweeps a six-space of directions, giving a seven-space contained in \(Y\).
This again uses the Pl\"ucker line criterion of \S\ref{sec:fourfold}.
\end{proof}

\begin{lemm}\label{lem:seven-witness}
The union of the projective three-spaces over $K$ of height
$\ll B^{5/8}$ contained in $Y$ and meeting $O$ contains
$O_K(B^7)$ points of height at most $B$.
\end{lemm}

\begin{proof}
Let $D$ denote the height of such a space. It contains a point
$p$ of relative height $\ll D^{1/4}$. If $p$ is singular and
lies outside the vertex, the entire space is contained in the
proper polar intersection $Y\cap V(D_pF)$.

Each polar contributes \(O(B^{6+\eta})\) on \(O\), by the bounds in dimension six and the
fact that every linear sixfold component misses \(O\). There are \(O(B^{30/32})\)
singular witnesses by the grid bound. A vertex witness was covered by the short
quotient.

For each smooth $p$, Lemma~\ref{lem:seven-directions} bounds
the dimension of the parameter space by four. The fourfold bound
and the estimates in the other degrees give $O(D^{4+\eta})$
parameters. To see why the constant is uniform in $p$, choose
a coordinate with $p_i\ne0$ and represent each direction plane
by the intersection with $x_i=0$.

Its Pl\"ucker coefficients are the subset of those of the original three-space with
index \(i\), up to common scalar. The height is at most that of the original space.
Conversely the plane and \(p\) determine the space. All parameter loci have bounded
degree in this embedding.

The bound \cite[Theorem 4, (6)]{BCK2025} on \(Y\) itself counts all smooth witnesses
with exponent \(6+2/\sqrt3\) at height \(D^{1/4}\). The number of original points per
space is \(O(B^4/D)\), as all minima are \(O(B)\). Summing over $D\ll B^{5/8}$ gives the exponent
\[
       4+\frac58\left(\frac{6+2/\sqrt3}{4}+4-1\right)+O(\eta)
              =\frac{109+5/\sqrt3}{16}+O(\eta).
\]
Since $5/\sqrt3<3$, we may fix $\eta$ so that this is less
than seven.
\end{proof}

The formal verification uses the witness bound obtained by slicing with a smooth
ternary top. Equations~\eqref{eq:bck-cubic} and~\eqref{eq:absorb-log} also give its
numerical witness exponent \(43/6+1/200\), and the fourfold bound gives \(4+1/200\)
for the parameter count per witness.

Then \((43/6+1/200)/4+4+1/200=2783/480<29/5\). Multiplying by \(B^4/D\) and summing up
to \(D\ll B^{5/8}\) gives \(O_K(B^7)\) for these spaces.

\subsubsection{}

What does a small singular locus imply about the Gauss fibres? In characteristic zero
a general Gauss fibre fills a linear space. The rank of the gradient restricted to
this space determines the dimension of an incidence with the singular locus.

\begin{theo}\label{thm:gaussseven}
If \(a\le2\), or if \(\dim\Sing Y_{\overline K}\le3\), then
\(N_K(Y,B)\ll_K B^7\).
\end{theo}

\begin{proof}
If \(a\le2\) apply Lemmas~\ref{lem:gauss-open}--\ref{lem:seven-witness} and take the
internal loss small. For the alternative assumption we have already removed the large
vertices.

Put \(b=\dim\Sing Y_{\overline K}\le3\) and retain the reduction to vertex vector
dimension at most one. No six-space is contained in \(Y\), since its two normal
quadratic derivatives would have a common zero locus of dimension at least four there.

In characteristic zero the closure of a general Gauss fibre is a linear \(\PP^a\). In
detail, write \(l\) for the general normal. Differentiating \(l(x)=0\) and using
\(l(dx)=0\) puts the fibre in the annihilator of the vector tangent space to the cone
of the Gauss image at \(l\).

By generic smoothness that annihilator projectivizes to a space of dimension \(a\),
which the fibre fills. On it the gradient is a fixed covector times a nonzero
quadratic. If that quadratic has rank at least two, a general line in the fibre
through a general point meets two distinct singular points.

The incidence of singular pairs and a point of their secant has dimension at most
\(2b+1\), while the points and lines just found give dimension at least \(7+a-1\) if
\(a\ge3\). This is impossible.

In the remaining case the quadratic is a square. Its double hyperplane is
\(\PP(\ker\operatorname{Hess}F(x))\) for general \(x\) in the fibre. Indeed
differentiation of the gradient along the kernel of the square's linear factor kills
those vectors.

Conversely the Hessian kernel identifies with the Gauss differential kernel on
projective tangents, since \(\operatorname{Hess}F(x)x=2\nabla F(x)\), and so has
dimension \(a\). The incidence of \(x\) and singular \([p]\) in that hyperplane has
dimension \(7+a-1\).

For fixed \(p\), symmetry puts \(x\) in \(Y\cap\PP(\ker\operatorname{Hess}F(p))\). At
rank at least two this has dimension at most five, using the absence of six-spaces.
Rank zero points are vertices. The rank-one singular points have dimension at most
two.

Indeed for two such points \(p,p'\),
\(\operatorname{Hess}F(p)p'=\operatorname{Hess}F(p')p=0\) by independent image lines,
or by proportional symmetric matrices and singularity. Their span is singular. A
three-dimensional component would fill its three-space since \(b\le3\).

There the Hessian image consists entirely of rank at most one matrices and has
dimension at most one (the sum of independent squares has rank two). Its kernel would
have dimension at least three, impossible for our vertex.

Thus each incidence stratum has dimension at most eight, using \(3+5\) at rank at
least two, \(2+6\) at rank one, and the vertex bound at rank zero. It follows that
\(a\le2\), as required.
\end{proof}

\begin{exem}
The two hypotheses give different geometric ranges. For instance take
\(F=x_0^3+\cdots+x_5^3\) in \(\PP^8\). Its six nonzero partials cut out the vertex
\(\PP^2\) set-theoretically. On the smooth locus its Gauss map factors through the
smooth cubic fourfold in \(\PP^5\), followed by coordinatewise squaring.

The latter map is finite, so the Gauss image has dimension four.
Proposition~\ref{prop:c4} proves the bound on this cone. This is the reason for
removing large vertices before deducing a bound on the Gauss defect from the singular
dimension.
\end{exem}

\subsection{Differencing at two prime ideals}\label{sec:primes}

How can we use congruences to save two powers of $B$ in a box
with $n$ integral coordinates? We use two prime ideals. The
smaller one controls the density of points and the larger one
allows us to estimate the Fourier transform of the intersection
of two translates. Their norms will have product $\asymp B^2$.
More precisely, let $0<\theta<1$, put $L=B^\theta$ and choose
distinct prime ideals with
\begin{equation}\label{eq:scales}
 P=\Nm\mathfrak p\in[B/L,2B/L],\qquad
 Q=\Nm\mathfrak q\in[BL,2BL].
\end{equation}

Hereafter a good prime for a given argument is a prime where the explicitly indicated
open or constructible conditions survive reduction. Its residue field is
\(\kappa(\mathfrak q)=\OK/\mathfrak q\) of order \(p^f=Q\), with residue
characteristic \(p\) and residue degree \(f\).

The arithmetic Frobenius on its algebraic closure is \(z\mapsto z^Q\). For trace
functions we use its inverse, geometric Frobenius.

\begin{lemm}\label{lem:cubic-reduction}
The points either lie in a proper cubic intersection contributing \(O_{K,n}(B^{n-2})\), or
one can normalize the equation to satisfy
\begin{equation}\label{eq:polyheight}
 \max_{\sigma,\alpha}|\sigma(F_\alpha)|\ll_{K,n} B^{3(\binom{n+2}{3}-1)/k}.
\end{equation}
Any fixed finite list of constructible geometric conditions holding on \(F\) can then
be preserved at the large prime of~\eqref{eq:scales} for sufficiently large \(B\).
\end{lemm}

\begin{proof}
Evaluate all cubic monomials on the balanced representatives of the points to
be counted. With \(m_3=\binom{n+2}{3}\), one may take
\((m_3-1)!\max(1,\Gamma_K)^{3(m_3-1)}\) as the coefficient on the right
of~\eqref{eq:polyheight}, by the permutation expansion of a minor.

A second independent cubic relation cuts the original integral hypersurface properly
and the grid bound gives \(O(B^{n-2})\) points. If the kernel has dimension one, use
signed maximal minors of independent rows to represent \(F\). Each entry in a row is
\(O(B^{3/k})\) at each embedding.

For fixed \(K\) the prime ideal theorem gives \(\gg_K X/\log X\) prime ideals with
norms in \([X,2X]\), for all large \(X\). See \cite[\S2.4, (2.14)]{ParedesSasyk2022}.
Thus a fixed list of nonzero integral values of norm \(O(B^A)\), \(A\) fixed, can be
kept nonzero at either prime.

This also handles bounded geometric conditions with no chosen integral normal form. In
the fixed coefficient space over \(\mathbb Z\), an incidence described by finitely
many fixed polynomial conditions, projections and fibre dimensions is constructible.

Write it as a finite union of locally closed sets in affine coordinates. Choose a
piece containing the coefficient tuple in characteristic zero, preserve its nonzero
defining values, and discard the fixed residue characteristics used to define that
piece. Its defining equalities persist.

Consequently the same geometric condition holds at the chosen prime. The description
is independent of \(F\), and \eqref{eq:polyheight} bounds the norms of its nonzero
values.

In particular, when a characteristic-zero Bertini argument produces a quadratic form
of rank at least a given integer in a linear system with base points, retain the
nonvanishing of a coefficient of the corresponding minor in the system parameters. The
resulting geometric rank bound then holds at the chosen prime.

At the smaller prime retain at least one nonzero coefficient. Bounded initial \(B\) is
covered by the ambient height ball.
\end{proof}

\subsubsection{}

How do displacements and frequencies enter the same dimension count? Use the trace
pairing of~\eqref{eq:poisson}. The saving from a stratum is its codimension in the
original pair of coordinates for the shift and the frequency.

Fix an integral basis of \(\OK\). Take the product of a fixed nonnegative smooth
compactly supported one-variable cutoff in the integral-basis coordinates. Scale by
\(B^{1/k}\) to obtain a weight \(w=w_B\) at least one on the original box and
supported in a box of relative width \(MB\), for a fixed \(M\ge1\).

This follows from the equivalence of the two norms on the fixed real vector space
\(K\otimes_\QQ\mathbf R\). Enlarge \(M\) to bound the relative widths of the permitted
differences as well. Write \(A_{\mathfrak p}(x)=\mathbf1_{F(x)=0\bmod\mathfrak p}\).
At the other prime put
\[
 g(x)=\mathbf1_{\bar F(\bar x)=0}-Q^{-1},\qquad
 C(h)=\sum_{x\in\OK^n}w(x+h)w(x)g(x+h)g(x).
\]

Here bars denote reduction at \(\mathfrak q\). The original integral zeros are bounded
by the sum of the nonnegative weight \(w A_{\mathfrak p}\mathbf1_{\bar F=0}\).

Each zero class at \(\mathfrak p\) has \(O((B/P)^n)\) lifts and there are
\(O(P^{n-1})\) zero classes. The term from \(Q^{-1}\) is therefore \(O(B^n/(PQ))\).

Average the error \(E=\sum_x A_{\mathfrak p}(x)w(x)g(x)\) over translations in a set
\(\mathcal H\subset\mathfrak p^n\) of size \(\asymp L^n\) in a fixed multiple of the
box. Indeed the finitely many ideal classes and unit balancing identify \(\mathfrak
p\) with a lattice whose real minima are comparable to \(P^{1/k}\).

A sufficiently wide fixed multiple of the box therefore supplies \(\asymp L^n\)
shifts. The small-prime indicator is invariant under these translations. With
\(H_0=|\mathcal H|\) we have \(H_0E=\sum_x A_{\mathfrak p}(x)\sum_{u\in\mathcal
H}(wg)(x+u)\). The translated supports together meet \(O(B^n/P)\) admissible \(x\).

Cauchy--Schwarz there and enlargement of the sum of nonnegative squares to every \(x\)
give
\[
 H_0^2|E|^2\ll (B^n/P)\sum_x\left|\sum_{u\in\mathcal H}(wg)(x+u)\right|^2 .
\]
Expanding now, each difference has multiplicity at most \(H_0\), whence
\begin{equation}\label{eq:difference}
 |E|^2\ll \frac{B^n}{P L^n}\sum_{h\in\mathcal H-\mathcal H}|C(h)|.
\end{equation}
The notation \(\sum_h\) below is over these differences. A bound
\(L^{-n}\sum_h|C(h)|\ll B^{n-3-\theta}\) proves \(N_K(Y,B)\ll B^{n-2}\) since
\(B^n/(PQ)\ll B^{n-2}\).

\begin{prop}\label{prop:budget}
Let \(B\ge2\), \(0<\theta<1\), and \(L=B^\theta\). Assume \(PL\ge B\), \(BL\le
Q\le2BL\), and \(2^k MB<PQ\). Use the integral-basis product cutoff above. For
\(\kappa=\OK/\mathfrak q\) take the unnormalized transform
\[
 S_{\bar h}(\ell)=\sum_{x\in\kappa^n}g(x+\bar h)g(x)\psi(\ell\cdot x).
\]
The zero frequency counts the centred correlation without a twist. Suppose a summand
is supported on a constructible subset of the \emph{original} joint displacement and
frequency space, of geometric codimension at least \(j\) and bounded complexity, and
is uniformly \(O(Q^\beta)\) there.

The sum of the absolute values of its Fourier contributions on the trace-dual lattice,
with the averaging and Poisson factors, converges and is \(O(Q^\beta L^{-j})\). The
constant is uniform in the primes, the height and the summand for fixed field,
dimension, cutoff, complexity bound, exponent and amplitude constant.

This fits the desired estimate provided
\begin{equation}\label{eq:budget}
 (1+\theta)\beta-\theta j\le n-3-\theta .
\end{equation}
\end{prop}

\begin{proof}
Use the trace pairing on \(K\otimes_\QQ\mathbf R\). If \(W_h(x)=w(x+h)w(x)\), Poisson
summation with the Lebesgue measure of~\eqref{eq:poisson} gives
\[
 C(h)=\frac{1}{v_K^n Q^n}
 \sum_{\xi\in(\mathfrak q^{-1}\dd^{-1})^n}
       \widehat W_h(\xi)\, S_{\bar h}([\xi]).
\]
Here \(\dd\) is the different, and \([\xi]\) is reduction modulo \((\dd^{-1})^n\),
identified with \(\FF_Q^n\) after choosing a nontrivial additive character. On a dual
annulus of radius \(R B^{-1/k}\), \(R\ge1\), the normalized Fourier weight is
\(O_A((B/Q)^n(1+R)^{-A})\) by integration by parts.

A frequency coordinate has \(O_K(R^k L)\) possible values by packing, since the
nonzero dual lattice vectors have norm \(\gg_K Q^{-1/k}\) in Minkowski space. The
reduction is injective for \(R<c_K B^{1/k}\). Beyond that injectivity range, count all
lattice frequencies in the annulus, including repeated residues.

Together with the displacement widths this gives \(O(R^{kn}L^{2n})\) pairs. The
amplitude bound and the decaying weight give \(O(Q^\beta(1+R)^{kn-A})\) per annulus
after averaging. Choosing \(A>3kn+1\) gives a total tail \(O(Q^\beta B^{-2n})\), which
is \(O(Q^\beta L^{-j})\) when the support is nonempty.

Each displacement coordinate has \(O_{K,M}(L)\) values by \(PL\ge B\). If two lifts
agree modulo \(\mathfrak q\), their difference belongs to \(\mathfrak p\mathfrak q\)
and has absolute norm at most \(2^k MB<PQ\), so the reduction is injective.

Lemma~\ref{lem:grid} bounds the number of near pairs on the indicated stratum by
\(O((R^kL)^{2n-j})\). Multiplication by \(L^{-n}(B/Q)^n\ll L^{-2n}\), followed by
summation over dyadic \(R\), proves the claim. The same grid computation gives the
discrete estimate for any dyadic boxes with these width and weight bounds.

Geometric changes of coordinates at the good prime preserve the dimension and degree
of a stratum under pullback. The grid estimate is applied after this pullback. The
chosen prime windows give \(PQ\ge B^2\), so the separation condition holds once
\(B>2^kM\).
\end{proof}

A displacement in the vertex of the reduced cubic satisfies \(|C(h)|\le C(0)\) by
Cauchy--Schwarz and translation. If the preserved essential rank is \(s\), the grid
bound counts \(O(L^{n-s})\) such displacements. Hence \(C(0)\ll B^n/Q\) bounds their
normalized contribution by \(O(B^n/(QL^s))\).

This is sufficient for \eqref{eq:difference} when \(s\theta\ge2\).

\begin{rema}\label{rem:prime-constant}
If a nonzero certificate has norm at most \(C B^A\), at most \(\lfloor\log(CB^A)/\log
X\rfloor\) primes of norm at least \(X\) divide it. With \(m\) certificates sum these
\(m\) bounds.

The lower threshold for~\eqref{eq:scales} is the first scale above the threshold of
\cite[(2.14)]{ParedesSasyk2022} for which the dyadic prime lower bound exceeds this
sum, also requiring \(B>2^k M\). The nonnumerical inputs are its prime density and the
degrees of the constructible certificates.

In the number-field formalization the dyadic supply follows from the
Wiener--Ikehara theorem for the logarithmic derivative of the Dedekind
zeta function after removing the contribution of higher prime powers.

At smaller \(B\le B_0\) the ambient grid bound supplies \((1+2\Gamma_K)^{kn}B_0^2
B^{n-2}\).
\end{rema}

\subsection{The smooth sevenfold}

For a smooth sevenfold the method already gives the exponent
seven. The product of the two translated sums leads to a cubic
phase in nine variables. When the two additive scalars are
opposite, the cubic terms cancel and the rank of the Hessian
at the displacement governs the resulting quadratic sum.

For the symmetric trilinear polarization \(\mathcal T\) normalized by \(\mathcal
T(x,x,x)=F(x)\), we have \(D_hF(x)=3\mathcal T(h,x,x)\) and the Hessian matrix
\((\partial_i\partial_jF(h))_{ij}\) represents the bilinear form \(6\mathcal
T(h,\cdot,\cdot)\). Write \(\Delta_hF(x)=F(x+h)-F(x)\). Its quadratic top is \(D_hF\).

\begin{lemm}\label{lem:smooth-nine-phase}
In nine variables with smooth cubic reduction of characteristic \(>3\), an incomplete
sum whose cubic part is a nonzero scalar multiple of \(\bar F\) is \(O_K(Q^{9/2})\). A
quadratic sum of rank \(r\) is \(O_K(B^{9-r}Q^{r/2})\). The rank-\(r\) Hessian
displacements in the short grid number \(O_K(L^r)\).
\end{lemm}

\begin{proof}
Preserve the cubic discriminant in Lemma~\ref{lem:cubic-reduction}.
Equation~\eqref{eq:smooth-sum} bounds each complete cubic sum by \(2^9 Q^{9/2}\),
including the linear frequency. For a rank-\(r\) symmetric matrix write it \(U D
U^{\mathsf t}\) with \(D\) invertible, and retain \(r\) independent rows of \(U\).

Sum first in those coordinates using~\eqref{eq:quadratic-sum}.

In either case packing in the trace-dual lattice for \(m=9\) or \(m=r\) gives, for
\(A>km\),
\[
 (B/Q)^m\!\!\sum_{\xi\in(\mathfrak q^{-1}\dd^{-1})^m}
          (1+B^{1/k}\|\xi\|)^{-A}\ll_{K,n,A}1
 \qquad(Q\ge B).
\]
Poisson summation bounds the incomplete sum by the complete bound times
\(O_K(B^{9-m})\). For the shifts, intersect \(\{(h,z):\operatorname{Hess}\bar
F(h)z=0\}\) with \(z=h\). Only the origin remains by smoothness and Euler's identity.
Every component is a cone through the origin, so its dimension is at most nine.

Fibres over a rank-\(r\) shift have dimension \(9-r\). Apply Lemma~\ref{lem:grid} in
the injective displacement grid.
\end{proof}

\begin{prop}\label{prop:smoothseven}
A smooth cubic hypersurface in \(\PP^8_K\) satisfies \(N_K(Y,B)\ll_K B^7\).
\end{prop}

\begin{proof}
Take \(L=B^{2/9}\), \(n=s=m=9\) in~\eqref{eq:difference}. Orthogonality and
\(g^2=(1-2/Q)\mathbf1_{\bar F=0}+Q^{-2}\) give \(C(0)\ll B^9/Q+Q^{9/2}\ll B^9/Q\).
Since \(s\theta=2\), this gives the required bound for the diagonal. For other displacements expand the
centred product as
\[
 Q^{-2}\sum_{a,b\in\FF_Q^\times}\psi(a\bar F(x+h)+b\bar F(x)).
\]

For \(a+b\ne0\) Lemma~\ref{lem:smooth-nine-phase} gives a saving of
\((1-\theta)(1+9/2)=77/18\) from \(2n\) in the squared estimate. For \(a+b=0\) and
\(r\ge3\), substitute its quadratic estimate and the rank count in
\((B^n/P)L^{r-9}Q^{-1} B^{n-r}Q^{r/2}\). The saving is
\(2+9\theta+(1-3\theta)r/2=4+r/6\).

For \(r=1,2\), first sum over the scalar to obtain
\(Q^{-1}\mathbf1_{\Delta_hF=0}-Q^{-2}\). In the point grid reduction is injective once
\(Q\) exceeds the norm of every coordinate difference, which is \(O_K(B)\). The
nonzero quadratic has \(O(B^8)\) zeros in the grid, so we save \(3+\theta(9-r)>4\).

Taking square roots and adding \(O(B^9/(PQ))\) gives the assertion.
\end{proof}

\section{Cubic sevenfolds with small Gauss image}\label{sec:dseven}

It remains to consider a normal cubic sevenfold whose Gauss image
has dimension at most four and whose singular locus has dimension
at least four. The determinant of a $3\times3$ matrix illustrates
the case of equality in both conditions. We first prove the
estimate for the determinant and certain of its hyperplane sections.
We then show how the span of a singular component leads to these
equations or to a system of quadrics in the normal variables.
The proof of Theorem~\ref{thm:dseven} at the end of the section
assembles the cases.

\subsection{Determinants over the residue field}\label{sec:detlocal}

On the space of $3\times3$ matrices we use the pairing
$(A,M)\mapsto\operatorname{tr}(AM)$. A hyperplane has equation
$\operatorname{tr}(\Lambda M)=0$. Its normal $\Lambda$ is determined
up to scalar, and its rank distinguishes three types of geometric
sections.

The Segre embedding sends $([u],[v])$ to $[uv^{\mathsf t}]$.
Its image is the projective locus of matrices of rank one.
The affine cone also contains the zero matrix. The singular locus
of the determinant hypersurface is precisely this Segre variety,
since the partial derivatives are the signed minors of order two.
More generally, in characteristic different from three the partial
derivatives of a cubic cut out its singular locus by Euler's identity.

Our object is the Fourier transform of the product of two translates
of the centred indicator of the singular matrices. Restriction to a
hyperplane replaces a frequency by a coset of the normal line.
Averaging along this line saves a factor $Q^{-1}$ on a bounded
set of exceptional lifts. We must also count the lines on which
a general lift is exceptional.

All bounds below are uniform in the characteristic \(>3\) and in the nontrivial
additive character \(\psi\) of \(k=\FF_Q\).

For \(k_2=\FF_{Q^2}\) write \(U^*=(U^{(Q)})^{\mathsf t}\). A Hermitian matrix has
\(U^*=U\), so \(U[u]=u^*Uu\) lies in \(k\). The characteristic polynomial of \(J\) is
\(\chi_J(X)=\det(XI-J)\). Its discriminant vanishes exactly when two of its geometric
roots coincide.

The rank of \(h\mapsto D_hF\), and the existence on its quotient of either specified
geometric model, are constructible conditions on the coefficients. For example,
compare the cubic coefficients after an unknown invertible linear substitution, with
an extra variable inverting its determinant.

Use respectively the full determinant and its restrictions with normal
\(\operatorname{diag}(1,1,0)\) or \(I\). Section~\ref{sec:primes} supplies a good
prime \(\mathfrak q\) in the required interval. The effective quotient is defined over
its actual residue field.

\begin{lemm}\label{lem:matrix-automorphisms}
An automorphism of the full geometric determinant or a section with trace-normal rank
two or three is induced by \(M\mapsto UMV\), possibly followed by transpose.
\end{lemm}

\begin{proof}
Over \(\bar k\) the singular locus of the full determinant is the rank-one Segre
variety. For the hyperplane \(H=\{M:\operatorname{tr}(\Lambda M)=0\}\) its reduced
singular locus is the section of the Segre variety defined by \(\phi(\Lambda w)=0\) on
rank-one points \(w\otimes\phi\).

Indeed at rank two the determinant normal has rank one and cannot be a multiple of
\(\Lambda\). This section is integral since its bilinear equation has rank at least
two. It spans \(\PP(H)\), since every bilinear equation of the same bidegree vanishing
on it is a scalar multiple of its equation.

The vertex is zero because the line from a vertex to any other singular point would be
singular, whereas a general second rank-one point with both factors different gives a
secant of generic rank two.

A linear automorphism preserving the cubic extends on the effective matrix model to a
transformation \(M\mapsto U M V\), possibly composed with transpose. For the full
matrix space the two families of maximal planes in the Segre recover the factors.

For the section use lines in its singular locus which lie in no plane contained in
that locus. A line of rank-one matrices has a fixed column line or a fixed row line,
since a sum of two pure tensors with independent factors on both sides has rank two.

Fixing \(w\) gives a line for \(\Lambda w\ne0\) and an exceptional plane otherwise.
The other projection has the same description. In the indicated open locus of lines
the two families are disjoint and closed there, by the rank-one conditions on the
common column or common row span.

Each family is a plane, with one point removed in rank two. Its inverse
parametrization takes the common column or row span, a regular map by constant rank.

A projective-plane automorphism on these parameter spaces extends across the omitted
point since the Picard group and the sections of \(\mathcal O(\pm1)\) extend across
codimension two, and the positive generator has three sections. After diagonalizing
\(\Lambda\), transpose realizes the possible interchange.

The two projective factor actions give left and right multiplication agreeing on the
general singular point, which is the intersection of its two ruling lines. The induced
maps agree on the entire projective span since the fixed points of their quotient lie
in a finite union of eigenspaces and this integral variety spans.

A scalar absorbs the remaining linear factor.
\end{proof}

\begin{lemm}\label{lem:det-descent}
Over its actual residue field \(k=\FF_Q\), the effective model of a geometric full
determinant or a rank-two or rank-three trace section is the corresponding split or
Hermitian model, with a \(k\)-rational trace normal in the hyperplane case.
\end{lemm}

\begin{proof}
In these geometric coordinates the residue Frobenius therefore extends as \(M\mapsto U
M^{(Q)} V\) or \(U(M^{(Q)})^{\mathsf t} V\). For completeness the equation \(S^{(q)}=S
D\) has an invertible solution over \(\bar k\) for any invertible \(D\) and power
\(q\) of \(Q\).

The semilinear operator \(T(v)=v^{(q)}D^{-1}\) on row vectors has finite-order descent
over a sufficiently large finite extension. First put \(D\) in \(\FF_{q^m}\), then
raise \(T^m\) through the finite order of its matrix part. On this larger extension
\(E=\FF_{q^l}\) one has \(T^l=1\).

The fixed rows \(\sum_{i=0}^{l-1}T^i(av)\), \(a\in E\), span the row space over \(E\).
Any annihilating linear functional would give a polynomial in \(a\) with distinct
powers \(q^i<|E|\), forcing its coefficient at \(a\) to vanish for every \(v\). Choose
a basis of fixed rows.

In the first Frobenius model solve separately for the two changes of basis. In the
transpose model set \(X=S M T_0\), with \(S^{(Q^2)}=S U(V^{(Q)})^{\mathsf t}\) and
\(T_0=V^{-1}(S^{(Q)})^{\mathsf t}\). Frobenius becomes \(X\mapsto (X^{(Q)})^{\mathsf
t}\).

Thus the two residue spaces are \(\mathcal M=\operatorname{Mat}_3(k)\) and \(\mathcal
M=\operatorname{Herm}_3(k_2/k)\), \(k_2=\FF_{Q^2}\). The trace pairing is
nondegenerate in both (it becomes the full matrix pairing geometrically).

An invariant hyperplane has a \(k\)-defined normal in this pairing, of its original
geometric rank. No change of archimedean coordinates enters this descent.
\end{proof}

\subsection{The matrix correlation}

Where can the Fourier transform exceed its generic bound $O(Q^3)$?
We describe four exceptional sets of pairs $(h,A)$, consisting of
a displacement and a frequency. The same definitions apply to the
split and Hermitian forms after extension of scalars.

Write \(g(M)=\mathbf1_{\det M=0}-Q^{-1}\), and
\[
 \Phi(A,h)=\sum_{M\in\mathcal M}g(M)g(M+h)\psi(\operatorname{tr}(AM)),\qquad J=Ah .
\]
Here \(h\ne0\). Define the following unions of conditions, with all ranks geometric. A
matrix is cyclic if its minimal polynomial has degree three. Write \(Z_L\) for
\(Ah=0\) and \(Z_R\) for \(hA=0\).
\begin{center}\small
\begin{tabularx}{\linewidth}{@{}lX@{}}\toprule
Set & Alternatives defining the set\\ \midrule
\(E_4\)&\(\det A\,\det h\,\operatorname{disc}(\chi_J)=0\).\\
\(E_5\)&\(\rk A\le1\).\\
& \(h\) invertible and \(J\) noncyclic.\\
& \(\rk h=2\) and either \(hAh\in\bar k h\) or
  \((\rk J\le1,\ \operatorname{tr}J=0)\).\\
& \(\rk h=1\) and at least one of \(Z_L,Z_R\).\\
\(E_6\)&\(A=0\).\\
& \(\rk A=1\) and at least one of \(\rk h=1,Z_L,Z_R\).\\
& \(h\) invertible and \(J\) scalar.\\
& \(h\) singular and both \(Z_L,Z_R\).\\
\(E_7\)&\(\rk h=1,\ A=0\).\\ \bottomrule
\end{tabularx}
\end{center}

We shall prove the estimate
\begin{equation}\label{eq:detstrata}
 |\Phi(A,h)|\ll Q^3+\sum_{a=4}^7 Q^a\mathbf1_{E_a}(h,A).
\end{equation}

\subsubsection{}

How do kernel dimensions bound the split transform? Express the indicator by subspaces
of the kernel. For a pair of prescribed kernels the remaining summation is an additive
orthogonality relation on an affine linear space.

Let \(N_i\) count vector \(i\)-spaces in \(\ker M\). For each possible kernel
dimension, counting its subspaces gives \(\mathbf1_{\det M=0}=N_1-QN_2+Q^3N_3\). For
one factor, a prescribed \(i\)-space \(U\) contributes \(Q^{3(3-i)}\) precisely when
\(\operatorname{im}A\subset U\), and zero otherwise.

Thus \(\widehat g(A)\) at ranks \(3,2,1,0\) is \(O(Q^3),O(Q^4),O(Q^6),O(Q^7)\). At
zero frequency subtract \(Q^8\), using
\(\#\operatorname{GL}_3(k)=(Q^3-1)(Q^3-Q)(Q^3-Q^2)\).

Expand the uncentred two-factor product. For a kernel pair \(U,V\) of \(M,M+h\) the
affine constraints are consistent precisely when \(h(U\cap V)=0\). Their Fourier sum
vanishes unless \(\operatorname{im}A\subset U+V\), and otherwise has absolute value
\(Q^{3(3-\dim(U+V))}\) before the two expansion coefficients.

\begin{lemm}\label{lem:split-kernel-lines}
In the split expansion of \(\Phi\), the pairs of two kernel lines satisfy the right
side of~\eqref{eq:detstrata} after including the centring terms at zero frequency.
\end{lemm}

\begin{proof}
For distinct lines put \(S=U+V\), \(V=kz\). The complements \(U\) correspond to
\(\lambda\in S^*\), \(\lambda(z)=1\). On \(S\), \(M=-hz\otimes\lambda\). Orthogonality
leaves only \(Jz\in kz\), giving at most \(Q^4\) per surviving \((S,V)\). At frequency
rank two, \(S=\operatorname{im}A\).

There are at most two eigenlines unless \(J|_S=\alpha I\). In that case \(J^2=\alpha
J\). If \(h\) is invertible \(J\) is noncyclic. For \(\rk h=2,\rk J=2\), injectivity
of \(A|_{\operatorname{im}h}\) gives \(hAh=\alpha h\). For \(\rk h=2,\rk J<2\),
\(\alpha=0\) and the trace is zero.

For \(h=x\otimes\eta\) of rank one, \(AhA=0\) forces \(Ax=0\) or \(\eta A=0\). These
account for the possible \(Q^5\). At rank-one frequency \(A=x\otimes\eta\), the
\(O(Q)\) planes \(S\) contain \(x\). The line \(V\) is \(kx\) or lies in \(\ker(\eta
h)\).

If \(\eta h\ne0\), all but at most one \(S\) give at most two choices, and the
exceptional plane gives \(O(Q)\). The total is \(O(Q^5)\). Otherwise \(O(Q^6)\)
suffices. At \(A=0\) the distinct-line total is \(Q^3(Q^2+Q+1)(Q^2+Q)=Q^7+O(Q^6)\).

The two centring terms and the constant then give
\(-2Q^{-1}\#\{\det=0\}+Q^7=-Q^7+O(Q^6)\). Equal kernel lines force \(hU=0\) and
\(\operatorname{im}A\subset U\). The contribution is \(Q^6\) per line. A rank-one
frequency fixes that line. At zero frequency only rank-one \(h\) permits \(O(Q)\)
choices.
\end{proof}

\begin{lemm}\label{lem:split-kernel-planes}
The split matrix model satisfies~\eqref{eq:detstrata}.
\end{lemm}

\begin{proof}
For a line \(U\) in a kernel plane \(V\) each pair contributes at most \(Q^4\). Rank-two \(A\)
determines \(V\), with at most one possible \(U\) unless \(hA=0\), when \(h\) has rank
one. At rank one there are \(O(Q)\) planes \(V\) and each contains at most one allowed
\(U\) except for \(V=\ker h\), which contributes \(O(Q)\) lines.

At rank zero there are \(O(Q^2)\) planes with the same exception. For complementary
\(U=ku,V=\ker\lambda\), \(\lambda(u)=1\), the only \(M\) is \(-h+hu\otimes\lambda\).
The \(\lambda\)-sum gives at most \(Q^3\), including the coefficient, per eigenline of
\(J\).

Simple spectrum gives at most three, a nonscalar matrix \(O(Q)\), a scalar \(O(Q^2)\).
For singular \(h\) the scalar case has \(Ah=0\), which implies \(\rk A\le1\) if \(\rk
h=2\). Interchanging kernel dimensions is justified by translating \(M\) and replacing
\(h\) by \(-h\).

Distinct kernel planes meet in a line in \(\ker h\). Rank-two \(h\) gives \(O(Q^2)\)
pairs, each contributing at most \(Q^2\).

Suppose $h=x\otimes\eta$ and neither plane equals $\ker\eta$.
The pairs correspond to matrices $M=-x\otimes\gamma$ with
$\gamma\notin k\eta$, since the two planes are the kernels of
$\gamma$ and $\gamma-\eta$ and the restrictions determine $M$.
Their total contribution is
\[
 Q^2\big(Q^3\mathbf1_{Ax=0}-Q\mathbf1_{\eta(Ax)=0}\big).
\]
Pairs involving \(\ker\eta\) contribute \(O(Q^4)\). Equal planes require rank-one \(h\), the
plane \(\ker h\), and \(hA=0\), contributing at most \(Q^5\). A three-dimensional kernel fixes
\(M\). Its pair with a line or plane contributes \(O(Q^4)\) and requires singular \(h\).

When \(h,A\) are invertible and \(Ah\) has simple spectrum, only the complementary line-plane terms
survive before centring. The nonzero-frequency centring terms are bounded by
\(2|\widehat g(A)|/Q\). This proves \eqref{eq:detstrata} in the split form.
\end{proof}

\subsubsection{}

Which cancellations occur in the Hermitian model? The number of isotropic lines of a
single Hermitian form depends only on its rank. In the two-form sum we group lines by
the ratio of the two evaluations.

Put \(H[u]=u^*Hu\). Write \(I(H)\) for the number of isotropic \(k_2\)-lines of a
ternary Hermitian form. For ranks \(3,2,1,0\) these numbers are
\[
 Q^3+1,\qquad Q^3+Q^2+1,\qquad Q^2+1,\qquad Q^4+Q^2+1 .
\]
Indeed \(\sum_z\psi(a\,\operatorname{Nm}_{k_2/k}z)=-Q\) for \(a\ne0\) by counting norm
fibres. Diagonalization gives the vector sum \((-1)^r Q^{6-r}\) at rank \(r\).
Orthogonality, removal of the zero vector and division by \(Q^2-1\) give the displayed
counts.

In dimension two the respective nonzero-rank line counts are \(Q+1,1\). The kernel
expansion now reads \(N_1-Q^2N_2+Q^6N_3\). The transform at one kernel line is \(Q^4\)
if its dual plane is totally isotropic for \(A\), and zero otherwise. The numbers of
such planes at ranks \(3,2,1,0\) are \(0,Q+1,1,Q^4+Q^2+1\).

A two-plane in a nondegenerate ternary space cannot be totally isotropic, and a
totally isotropic plane at rank two must contain the radical. For a kernel plane the
analogous underlying sum is \(Q\) per isotropic dual line. Including centring gives
the same four bounds for \(\widehat g\) as in the split case.

In two variables the centred singular-matrix transform equals \(Q\) for an invertible
frequency block and \(Q-Q^2\) for either smaller rank, by \(N_1-Q^2N_2\).

\begin{lemm}\label{lem:hermitian-kernel}
For \(\rk h\ge2\), the nonisotropic kernel-line terms are given by~\eqref{eq:hermline}
and the higher-kernel terms by~\eqref{eq:hermplane} and~\eqref{eq:hermplanetwo}.
\end{lemm}

\begin{proof}
Suppose first \(\rk h\ge2\). Expand the first \(g\) and retain the second \(g\). For
its kernel line \(k_2u\), make \(u\) the first basis vector by congruence,
transforming \(A\) by inverse congruence. Then \(M\) has only a lower binary Hermitian
block \(X\). Write \(h=(a,b^*;b,H_0)\) in blocks, \(a=h[u]\).

At \(a\ne0\), translating \(X\) by \(H_0-bb^*/a\) gives a binary determinant. Its
frequency block is singular precisely when \((\operatorname{adj}A)[u]=0\), by the
cofactor formula in the adapted basis.

The translation contributes phase \(\psi(-\operatorname{tr}J+R(u))\),
\(R(u)=(hAh)[u]/h[u]\), by direct block multiplication. Thus the kernel-line
contribution from \(a\ne0\) is
\begin{equation}\label{eq:hermline}
 \psi(-\operatorname{tr}J)(Q S_1-Q^2 S_2),\quad
 S_1=\sum_{h[u]\ne0}\psi(R(u)),\quad
 S_2=\sum_{\substack{h[u]\ne0\\(\operatorname{adj}A)[u]=0}}\psi(R(u)).
\end{equation}
Both sums run over projective \(k_2\)-lines. If \(a=0,\ hu\ne0\), the determinant is
the nonconstant affine-linear form \(-b^*\operatorname{adj}(X+H_0)b\). Centring and
orthogonality give a contribution of size \(Q^3\) only at a nonzero scalar multiple of its linear frequency.

That binary frequency annihilates \(b\) (its matrix is proportional to
\(\operatorname{adj}(bb^*)\)), so \(Ju\in k_2u\). If \(hu=0\), there is at most one
kernel line and the trivial bound is \(Q^4\).

The combined kernel-plane and three-dimensional-kernel contribution equals
\begin{align}
 &-Q^2\sum_{h^{-1}[u]\ne0}\psi(-A[u]/h^{-1}[u])+Q^2 I(A)-Q^5,
       &&h\ \text{invertible},\label{eq:hermplane}\\
 &Q^2 I(A)-Q^3 I(A|_{\operatorname{im}h})-Q^5,
       &&\rk h=2.\label{eq:hermplanetwo}
\end{align}
Here the restricted \(I\) counts lines in the indicated plane. Indeed matrices with a
specified kernel plane are \(xuu^*, x\in k\), for its dual line. Sum the indicator of
\(\det(h+xuu^*)=\det h+x(\operatorname{adj}h)[u]=0\) over \(x\), with phase
\(\psi(xA[u])\).

The constant \(-Q^{-1}\) contributes \(Q^2 I(A)\) after the factor \(-Q^2\). For rank
two the vanishing coefficient occurs exactly on \(\operatorname{im}h\), and the
\(Q^4\) lines outside give only \(x=0\). Adding \(Q^6g(h)\) gives the formulas. The
last term of the kernel expansion, \(-Q^{-1}\), contributes at most \(|\widehat g(A)|/Q\).
\end{proof}

\begin{lemm}\label{lem:hermitian-simple}
At invertible \(A,h\) for which \(J\) has simple spectrum, the Hermitian correlation
has size \(O(Q^3)\). For invertible \(A\) and cyclic \(J\), the sum \(S_2\)
in~\eqref{eq:hermline} is \(O(Q^2)\).
\end{lemm}

\begin{proof}
For \(H_0\ne0\), group the lines with \(H_0[u]\ne0\) by the quotient
\(H_1[u]/H_0[u]\). The sum of its additive character is \(\sum_{t\in k}\psi(t)
I(H_1-tH_0)\), since common zero lines cancel. Outside \(O(1)\) parameters the pencil
has constant rank, by its minors.

If \(H_1,H_0\) are independent, the rank counts above give \(O(Q^3)\). If \(H_0\) is
invertible and \(H_0^{-1}H_1\) is cyclic, every drop is to rank two and the bound is
\(O(Q^2)\).

For invertible \(A\) and cyclic \(J\), one also has \(S_2=O(Q^2)\), including for
singular \(h\). In the preceding identity count common isotropic lines of \(A^{-1}\)
and \(hAh-th\) at each \(t\). Double additive orthogonality gives their number from
the vector sums of \(s A^{-1}+r(hAh-th)\).

Divide by \(Q^2\), remove the zero vector, and divide by \(Q^2-1\). Group the nonzero
scalar pairs by projective direction. Relative to a common rank-three baseline, each
rank-two direction adds \(Q\) and each rank-one direction subtracts \(Q(Q-1)\).

This follows by multiplying the differences of the vector sums by
\((Q-1)/(Q^2(Q^2-1))\). Left multiplication by \(A\) gives \(sI+r(J^2-tJ)\). For a
cyclic \(J\), the kernel dimension of \(f(J)\) is \(\deg\gcd(f,\chi_J)\) by the
cyclic-vector basis. No direction gives rank zero.

At each \(t\) there are at most three drops, and rank one requires the monic quadratic
\(X^2-tX+s/r\) to divide \(\chi_J\), allowing at most three \(t\)'s. The baseline
vanishes upon summing against \(\psi(t)\). This proves the asserted bound.

At invertible \(A,h\) and simple spectrum we need one more power of \(Q\). The
characteristic polynomial of \(J\) is in \(k[X]\) since \(J^*=hA\) is similar to
\(J\). The single-pencil identity gives \(S_1=Q^2\sum_{\lambda\in
k\cap\operatorname{Spec}J}\psi(\lambda)\).

In the double pencil just considered, a drop occurs for each distinct \(k\)-value
\(\lambda^2-t\lambda\). Two distinct eigenvalues coalesce under this polynomial
exactly at \(t=\lambda_i+\lambda_j\). With three rational eigenvalues two rank-two
directions become one rank-one direction, a change of \(-Q(Q+1)\).

With one rational eigenvalue a new rank-one direction appears at the sum of the two
conjugates, a change of \(-Q(Q-1)\). For an irreducible cubic no eigenvalue satisfies
a quadratic equation over \(k\). Consequently
\[
 S_2=
 \begin{cases}
 -Q(Q+1)\sum_{i<j}\psi(\lambda_i+\lambda_j),&\text{three rational roots},\\
 -Q(Q-1)\psi(\lambda_2+\lambda_3),&\lambda_2,\lambda_3\text{ a conjugate pair},\\
 0,&\text{irreducible cubic}.
 \end{cases}
\]
The quotient sum in \eqref{eq:hermplane} equals \(Q^2\sum_{\lambda\in
k\cap\operatorname{Spec}J}\psi(-\lambda)\). Since \(\operatorname{tr}J\) is the sum of
the three roots, its contribution of order \(Q^4\) cancels the leading term of
\(-Q^2\psi(-\operatorname{tr}J)S_2\) root by root.

In this case \(Q^2I(A)-Q^5=Q^2\), there are at most three isotropic eigenlines in the
\(a=0\) sum, and the total is \(O(Q^3)\).
\end{proof}

\begin{lemm}\label{lem:hermitian-strata}
The Hermitian correlation satisfies~\eqref{eq:detstrata} at all other pairs with
nonzero displacement.
\end{lemm}

\begin{proof}
In \eqref{eq:hermline}, invertible \(A\) and cyclic \(J\) give \(O(Q^4)\) since
proportionality of \(hAh,h\) would imply \(J^2\in kJ\). For noncyclic \(J\) use
\(O(Q^5)\) since \(I(A^{-1})=O(Q^3)\). At rank-two \(h\) in the latter case \(J\) has
rank two with a two-dimensional eigenspace at some \(\alpha\ne0\).

Thus \(J^2=\alpha J\) and \(hAh=\alpha h\). For rank-two \(A\) the second sum has at
most \(Q^2+1\) lines. The first gives \(O(Q^4)\) after its multiplier unless \(hAh\in
kh\), which here requires singular \(h\). Rank-one \(A\) gives \(S_2=S_1\), giving
\(O(Q^5)\) unless \(hAh\in kh\).

Then \(hAh=0\), and writing \(A=a vv^*\) shows \(hv=0\), hence both zero-product
conditions. The term with \(A=0\) contributes \(O(Q^6)\).

For \(a=0,\ hu\ne0\), a non-scalar \(J\) has at most three eigenlines or has a plane
eigenspace and at most one other eigenline. A plane on which \(h\) is nonzero has at
most \(Q+1\) isotropic lines. A totally isotropic plane forces rank-two \(h\).

With rank-two \(J\) this gives \(hAh=\alpha h\) as above, using injectivity on
\(\operatorname{im}h\). With rank-one \(J\) the plane is \(\ker J\). It contains
\(\ker h\) and is its own orthogonal for \(h\). Self-adjointness \(J^*h=hJ\) implies
\(\operatorname{im}J\subset\ker J\), hence \(\operatorname{tr}J=0\).

These are precisely the cases in \(E_5\) where we allow \(O(Q^2)\) lines. A scalar \(J\)
contributes \(O(Q^6)\). If \(h\) is also singular, then \(Ah=hA=0\).

In \eqref{eq:hermplane}, rank at least two for \(A\) gives \(Q^2 I(A)-Q^5=O(Q^4)\).
The quotient sum is \(O(Q^4)\) with its multiplier for cyclic \(J\), \(O(Q^5)\) for
nonscalar noncyclic \(J\), and \(O(Q^6)\) for scalar \(J\). At rank-one \(A\) the same
ratio estimate for independent forms gives \(O(Q^5)\) altogether.

At zero frequency \(O(Q^6)\) suffices. In \eqref{eq:hermplanetwo} the plane has at
most \(Q+1\) isotropic lines unless \(hAh=0\), which lies in \(E_5\). The same
single-form counts bound the other two terms.

For rank-one \(h\) make it \(\operatorname{diag}(\lambda,0,0)\), and write
\(M=(m,b^*;b,X)\), \(A=(a,c^*;c,D)\). The two determinants vanish together exactly
when \(\det X=0\) and \(b^*\operatorname{adj}(X)b=0\). For rank-one \(X\) this means
\(b\in\operatorname{im}X\), by the norm on \(k_2\). At \(X=0\) all \(b\) occur.

Summing over \(m\) forces \(a=0\). For \(c\ne0\) there is only one possible nonzero
image line for \(X\), namely \(c^\perp\), and the total is \(O(Q^4)\). For \(c=0,\
D\ne0\) the rank-one terms are \(Q^3\{Q I(D)-(Q^2+1)\}\) by summing over nonzero
multiples of each binary pure tensor.

Including \(X=0\) gives \(O(Q^5)\), with \(Ah=0\). At frequency zero the sum before centring is
\(O(Q^7)\). The centring terms use the single-form bounds above. This finishes the
proof of \eqref{eq:detstrata}.
\end{proof}

\subsubsection{}

How do the exceptional sets change upon restriction to a
hyperplane $H$? We compute dimensions over $\bar k$ for both
forms. The displacement belongs to $H$ and the frequency to
$H^*=\mathcal M/k\Lambda$. For a representative $A$ of $\bar A$,
additive orthogonality gives
\[
 \Phi_H(\bar A,h)=Q^{-1}\sum_{t\in k}\Phi(A+t\Lambda,h).
\]

\begin{lemm}\label{lem:det-codim}
In \(H\times\mathcal M\) the exceptional sets \(E_4,E_5,E_6,E_7\) have codimensions at
least \(1,3,7,13\), respectively. The same bounds hold on \(\mathcal M^2\).
\end{lemm}

\begin{proof}
First in the space \(H\times\mathcal M\) of dimension 17 the codimensions of
\(E_4,E_5,E_6,E_7\) are at least \(1,3,7,13\). Indeed \(H\) contains invertible
matrices (take \(\operatorname{diag}(1,-1,1)\) or \(\operatorname{diag}(1,1,-2)\) for
the two diagonal normals).

One can arrange \(Ah\) to have simple invertible spectrum. Rank-two and rank-one
displacements have dimension at most seven and four, since the full rank varieties are
integral and span. With invertible \(h\), noncyclic \(Ah\) lies in the six-dimensional
union of scalar translates of the rank-at-most-one cone.

If \(\rk h=2\), proportionality of \(hAh\) and \(h\) imposes three frequency conditions on
a four-dimensional quotient matrix block. Rank at most one for \(Ah\) imposes two
conditions on the three-by-two matrix \(A|_{\operatorname{im}h}\). At rank-one \(h\),
a zero product imposes three conditions.

For \(E_6\) at fixed rank-one \(A\), each zero product imposes three conditions on \(h\)
independent of the trace equation, since their conormal span consists of
rank-at-most-one matrices. At fixed rank-\(r\) singular \(h\), both zero products
leave \((3-r)^2\) coordinates of \(A\).

At fixed invertible \(h\), a scalar \(Ah\) leaves one coordinate. These counts include
\(A=0\) and give the asserted dimensions. In the full space \(\mathcal M^2\) the same
codimension bounds follow by using \(8,5\) for the two singular displacement
dimensions, and omitting the trace equation.
\end{proof}

In projecting onto \(H\times H^*\) a finite intersection of a frequency line with any
stratum has uniformly bounded cardinality by the fixed degrees. Its amplitude drops by
one power of \(Q\), and its codimension drops by at most one.

For a dense intersection some member of the finite union defining the stratum holds at
the generic point of the line. We count these cosets separately.

\begin{lemm}\label{lem:det-coset}
For the trace sections of rank two and three the amplitude and codimension pairs are
bounded by the rows in the following table.
\[
\begin{array}{c|cc}
 &(\beta,j)\text{ on finite intersections}&(\beta,j)\text{ on dense intersections}\\ \hline
 E_4&(3,0)&(4,1)\\
 E_5&(4,2)&(5,6)\\
 E_6&(5,6)&(6,12)\\
 E_7&(6,12)&\text{empty}
\end{array}
\]
\end{lemm}

\begin{proof}
For \(E_4\) the fibre dimension bound gives codimension at least one. An entire pencil
of frequencies of rank at most one is impossible since \(\rk\Lambda\ge2\).

Let \(h\) be invertible and \((A+t\Lambda)h\) generically noncyclic. Its repeated
eigenvalue \(\mu(t)\) belongs to \(\bar k(t)\), by the gcd of the characteristic
polynomial and its derivative for a double root, and by the trace divided by three for
a triple root. It is integral over \(\bar k[t]\), hence polynomial.

Its degree is at most one, since the \(i\)-th coefficient of the monic cubic has
degree at most \(i\). Thus \(J+t\Lambda h-\mu(t)I\) is a rank-at-most-one pencil. Its
leading coefficient \(T=\Lambda h-\mu_1 I\) satisfies \(\mu_1\ne0\) and
\(\operatorname{tr}T=-3\mu_1\). It has rank exactly one.

The eigenvalues of \(\Lambda h\) are \(\mu_1,\mu_1,-2\mu_1\), forcing invertible
\(\Lambda\). There are at most five parameters for \(T\), which determines \(\mu_1\)
and \(h\). The constant matrix of the rank-one pencil shares its image or row line
with \(T\), by the two-by-two minors of a sum of pure tensors.

At fixed \(h\) this permits three parameters, and one more for \(\mu(0)\). Passing to
the coset removes one. Thus the joint dimension is at most eight in dimension 16.

For rank-two \(h\) with \(h(A+t\Lambda)h\) proportional to \(h\), its scalar is
\(\operatorname{tr}((A+t\Lambda)h)/2=\operatorname{tr}(Ah)/2\), seen on
\(\operatorname{im}h\). Hence \(h\Lambda h=0\). Necessarily \(\rk\Lambda=2\),
\(U=\operatorname{im}h\) contains \(\ker\Lambda\), and \(\ker h=\Lambda U\).

There is one parameter for \(U\) and at most four for \(h\) with those image and
kernel. The three proportionality equations at fixed \(h\) leave at most five
frequency parameters after the quotient. The joint codimension is at least six.

For rank-two \(h\) with \(\rk((A+t\Lambda)h)\le1\) and zero trace, \(\Lambda|_U\) has
rank one, \(U\supset\ker\Lambda\), and \(\rk\Lambda=2\). At fixed \(U\), the six
coefficients of \(h\) mapping into \(U\) satisfy one nontrivial trace equation since
\(\Lambda|_U\ne0\). Thus \(h\) has at most six parameters including \(U\).

The pencil of restrictions to \(U\) has common image or common kernel. Common image
leaves two coordinates for \(A|_U\). In the common-kernel case \(A|_U=x\otimes\eta\)
with fixed \(\eta\ne0\), and \(\eta(hx)=0\) leaves two coordinates since \(h\) maps
onto \(U\). Extension off \(U\) adds three and the coset removes one.

This gives at least six joint conditions again.

At rank-one \(h\), one zero product along the line leaves at most \(6-1=5\) coset
parameters, so together with \(h\) their dimension is at most nine. For \(E_6\) the
invertible-\(h\) scalar pencil would require \(\Lambda h\) scalar of trace zero, which
is impossible.

Every remaining dense case requires singular \(h\) with both products zero and
\(\Lambda h=h\Lambda=0\). Then \(\rk\Lambda=2\), \(h\) belongs to a one-dimensional
space, and the two zero products leave at most \(4-1=3\) coset parameters. This gives
codimension at least twelve. The set \(E_7\) has finite intersections only.
\end{proof}

\begin{theo}\label{thm:detlocal}
Let \(Y=V(F)\subset\PP^{n-1}_K\) be a geometrically integral cubic. Suppose its
quotient by the vector vertex over \(\overline K\) is the determinant on the space of
\(3\)-by-\(3\) matrices, or its restriction to a hyperplane whose trace normal has
rank two or three.

Then \(N_K(Y,B)\ll_{K,n}B^{n-2}\), uniformly in \(F\), for every \(B\ge2\).
\end{theo}

\begin{proof}
Take \(\theta=1/4\) in \eqref{eq:scales}. For \(s=8,9\) essential coordinates the
criterion of Proposition~\ref{prop:budget} is \(5\beta-j\le4s-13\). A vector vertex of
dimension \(b=n-s\) adds \(b\) to both \(\beta\) and \(j\), leaving this effective
test unchanged.

Indeed the sum in its \(b\) free coordinates is \(Q^b\) on their annihilator and zero
elsewhere. The table satisfies the bound 19 and \eqref{eq:detstrata} in the full space
satisfies the bound 23.

It remains to check the diagonal before using the differencing inequality. On the full
matrix space the four single-frequency rank bounds, of codimensions \(0,1,4,9\), give
in the smooth Poisson sum
\[
 O\big(B^b(Q^3+Q^4L^{-1}+Q^6L^{-4}+Q^7L^{-9})\big)\ll B^n/Q .
\]
This uses the same grid argument as Proposition~\ref{prop:budget}, with frequency
variables alone. On a normal line a nonzero two-by-two minor of \(\Lambda\) restricts
to a quadratic with nonzero leading coefficient, so at most two members have rank at
most one.

The restricted single-frequency bound is \(O(Q^5+Q^6\mathbf1_{\bar A=0})\). Its contribution
\(O(B^b(Q^5+Q^6 L^{-8}))\) is also \(O(B^n/Q)\). Using
\(g^2\le\mathbf1_{\det=0}+Q^{-2}\), including the uniform density term for the single
indicator, yields \(C(0)\ll B^n/Q\).

Vertex displacements contribute \(O(B^n/(Q L^s))\), which suffices since
\(s\theta\ge2\). All finite-field maps on displacements and their dual frequencies are
pulled back to the original grid before Proposition~\ref{prop:budget} is used. Now
use~\eqref{eq:difference}.
\end{proof}

\begin{exem}
For the determinant on all \(3\times3\) matrices, both the singular locus and the
Gauss image are Segre fourfolds. The normal at a rank-two matrix is its adjugate under
the trace pairing, and every rank-one projective normal occurs. Neither geometric
hypothesis of Theorem~\ref{thm:gaussseven} holds.

Theorem~\ref{thm:detlocal} nevertheless gives \(N_K(Y,B)\ll_K B^7\).
\end{exem}

\subsection{Recognition from a spanning component}

When does the singular locus determine the equation of a cubic?
Suppose that it has codimension three in the hypersurface and
that a component of maximal dimension spans the ambient space.
We project this component from a general point on it. The resulting
quadratic and cubic equations lead to two scrolls whose minors
recover the original cubic.

Let \(c=d-\dim\Sing(Y_{\kkbar})\) with \(\dim\varnothing=-1\). The linear span of a
component is the smallest projective linear space containing it. A secant joins
distinct points of the component, and its secant variety is the closure of their
union. A nondegenerate variety spans its ambient space.

Its degree is at least its codimension plus one, by successively cutting to spanning
reduced points. Equality defines a variety of minimal degree.

Over an algebraically closed field of characteristic zero the minimal-degree
classification consists of linear spaces, quadrics, rational normal scrolls, the
Veronese surface and cones over these varieties \cite[Theorem~0.1]{eghp}. A scroll has
blocks \(u_i(s^{a_i},s^{a_i-1}t,\ldots,t^{a_i})\) over \([s:t]\in\PP^1\).

Its positive block sizes sum to its degree. The Veronese surface is the image of
\(\PP^2\) by all six quadratic monomials.

A complete intersection in a smooth ambient space is cut out locally by a regular
sequence of length equal to its codimension. A regular sequence consists of successive
nonzero divisors modulo their predecessors, generating a proper ideal. Its local rings
are Cohen--Macaulay, meaning their depths equal their dimensions.

An associated prime is the annihilator of a nonzero local ring element
when that annihilator is prime. It is embedded if it is not minimal.
A complete intersection has no embedded associated primes. For a
projective curve \(C\) write \(p_a(C)=1-\chi(\mathcal O_C)\), where
\(\chi(\mathcal O_C)=\dim H^0(C,\mathcal O_C)-\dim H^1(C,\mathcal O_C)\).

\begin{lemm}\label{lem:span-inner}
Suppose a maximal singular component spans, with \(c=3\), and the vertex-free base has
dimension \(m\ge6\). Its induced component \(\Sigma\) on the base has degree at least
six. Its inner projection \(Z\) lies on a reduced complete intersection \(V(q,c_3)\)
and has degree \(\deg\Sigma-1\).
\end{lemm}

\begin{proof}
We first work over \(\overline K\). Remove the vertex by the kernel of the directional
derivatives. Away from the vertex the singular locus is the pullback of that on the
base, so the corresponding component \(\Sigma\) still spans and has dimension \(m-3\)
in \(\PP^{m+1}\), where \(m\) is the base dimension.

Assume \(m\ge6\). The component cannot itself be a cone, since a vertex vector \(w\)
would give \(\nabla F(p+tw)=0\) on its affine cone. Differentiation gives
\(\operatorname{Hess}F(w)p=0\) for all its vectors \(p\). Spanning then forces
\(D_wF=0\) in the vertex-free base.

Nondegeneracy in codimension four gives \(\deg\Sigma\ge5\). At equality the
minimal-degree classification \cite[Theorem 0.1]{eghp} gives a smooth rational normal
scroll with positive block degrees \(a_i\) of sum five and number of blocks
\(r=m-3\ge3\). Its secants fill the ambient space.

To see this, differentiate the sum of two affine scroll points at the base parameters
\([1:0],[0:1]\), using block coordinates \(u_i s^{a_i-j}t^j\). Varying the \(u_i\)'s
independently gives the two end coordinates of every block. For \((3,1,1)\) the two
base derivatives supply the two inside coordinates.

For \((2,2,1)\) their components in the two inside coordinates are independent for
general fibre parameters. For \((2,1,1,1)\) there is only one missing coordinate and
for five unit blocks none. These are all partitions with \(r\ge3\).

Every secant of two distinct singular points lies on the cubic by the two double zeros
of its restriction to that line. This contradiction gives \(\deg\Sigma\ge6\).

At a general smooth \(p\in\Sigma\), write \(p=[1:0:\cdots:0]\), \(F=x_0q+c_3\) with
\(q,c_3\) homogeneous of degrees two and three on \(\PP^m\). We have \(q\ne0\) by
vertex-freeness, and \(q,c_3\) are coprime by integrality. The projection \(Z\) of
\(\Sigma\), taking closure, spans and lies on \(q=0\). Thus \(\rk q\ge3\).

At a general image point some derivative \(q_j\) is nonzero and \(x_0=-(c_3)_j/q_j\)
gives the rational inverse. A general three-space in \(\PP^m\) misses the bad locus of
this inverse and the projective tangent directions to \(\Sigma\) at \(p\) (of
dimension \(m-4\)).

Its inverse four-space therefore meets \(\Sigma\) transversely at \(p\), and away from
\(p\) in \(\deg Z\) points. Hence \(\deg Z=\deg\Sigma-1\ge5\).

The complete intersection \(D=V(q,c_3)\) is reduced of pure dimension \(m-2\). Indeed
no component lies in the radical of \(q\), of dimension at most \(m-3\).

A generically multiple component would have dependent gradients at its general point,
giving by Euler's identity and \(x_0=-(c_3)_j/q_j\) a component of
\(\operatorname{Sing}V(F)\) of dimension at least \(m-2\). Generic reducedness
suffices since a complete intersection is Cohen--Macaulay and has no embedded primes.
\end{proof}

\begin{lemm}\label{lem:span-scrolls}
Under the hypotheses of Lemma~\ref{lem:span-inner}, write \(F=x_0q+c_3\)
at the chosen point and \(D=V(q,c_3)\). Exactly two components of \(D\)
contain the projected variety \(Z\). Both are cubic scrolls, allowing
cones, and their minors express \(q\) as a \(2\times2\) determinant.
The quadratic form \(q\) has rank three or four.
\end{lemm}

\begin{proof}
The gradient equations give \(Z\subset\operatorname{Sing}D\).
A general three-space cuts \(D\) in a reduced complete intersection curve
\(C\), with integral component sections by Bertini. The two equations
give the exact sequence on \(\PP^3_{\kkbar}\)
\[
 0\longrightarrow\mathcal O(-5)\longrightarrow
 \mathcal O(-2)\oplus\mathcal O(-3)\longrightarrow
 \mathcal O\longrightarrow\mathcal O_C\longrightarrow0 .
\]
The vanishing of \(H^1,H^2\) of the line bundles on \(\PP^3\) gives
\(H^0(C,\mathcal O_C)=\kkbar\), so \(C\) is connected. The alternating
sum of their Hilbert polynomials is \(6t-3\), hence \(p_a(C)=4\).

If only one component contains \(Z\), its section has at least \(\deg Z\) distinct
singular points, away from all other components. Indeed restricting dependent
gradients cannot yield a smooth point of the complete intersection curve.
Normalization gives this integral section arithmetic genus at least \(\deg Z\).

For a union of curves \(A,B\) meeting in a finite scheme, the difference
of restrictions maps \(\mathcal O_A\oplus\mathcal O_B\) onto
\(\mathcal O_{A\cap B}\) with kernel \(\mathcal O_{A\cup B}\). Hence
\(p_a(A\cup B)=p_a(A)+p_a(B)+\operatorname{length}(A\cap B)-1\).
Adding each integral component along a nonempty intersection cannot
lower the genus. This contradicts \(p_a(C)=4\), since \(\deg Z\ge5\).

Thus two components contain \(Z\). Each spans, has codimension two, and has degree at
least three. The degree sum six forces exactly two cubic scrolls, possibly cones, by
the same classification. Their general three-space sections are twisted cubics.

Their intersection there has length five by the union sequence, also giving \(\deg
Z=5\). Each scroll is given off its vertex by the two-by-two minors of a matrix with
two rows and three columns.

The scroll blocks have degrees \((3),(2,1)\), or \((1,1,1)\), with adjacent-coordinate
columns \((x_j,x_{j+1})^{\mathsf t}\) in each block. On the nonzero-entry charts the
common ratio of the two rows gives the scroll parameter and the recursions in each
block, proving the scheme description.

The three independent minors span the space of quadrics containing the scroll. Indeed
restriction of these quadrics to a general hyperplane is injective since the scroll
spans. Iterate to a plane containing three noncollinear section points, where the
dimension is three. At each intermediate step the section still spans.

The sequence for the hyperplane divisor and \(H^0(\mathcal O)=\overline K\) give this
assertion, including the final reduced hyperplane section of the integral curve. A
column operation therefore makes \(q\) the determinant of the first two columns for
each scroll, since every bivector in three dimensions is decomposable.

Its rank is three or four.
\end{proof}

\begin{lemm}\label{lem:scroll-matrix}
With \(F=x_0q+c_3\) as in Lemma~\ref{lem:span-scrolls}, there are a
\(2\times2\) block \(A_0\), two binary columns \(v_1,v_2\) and a form
\(\ell\), all with linear entries, for which \(q=\det A_0\) and, up to
linear coordinates,
\[
 F=\det\begin{pmatrix}A_0&v_1\\v_2^{\mathsf t}&x_0+\ell\end{pmatrix}.
\]
\end{lemm}

\begin{proof}
In rank four use \(q=\det A_0,\
A_0=\left(\begin{smallmatrix}a&b\\c&d\end{smallmatrix}\right)\). The first two columns
on either scroll can be made \(A_0\) or \(A_0^{\mathsf t}\) by left and right basis
changes.

Both use the four essential linear forms of \(q\), and the automorphism of their
smooth quadric preserves or interchanges its two rulings. On \(q=0\) put
\(A_0=(u,v)^{\mathsf t}(s,t)\) and keep all radical coordinates \(z\). Give
\((u,v),(s,t),z\) bidegrees \((1,0),(0,1),(1,1)\).

On \(A_0\ne0\) the parametrization is a \(\mathbf G_m\)-torsor.
Each fibre consists of the factorizations obtained by multiplying
\((u,v)\) by \(\lambda\ne0\) and \((s,t)\) by \(\lambda^{-1}\).
Normalizing a nonzero coordinate of the first factor gives a local
product with \(\mathbf G_m\), so the parametrization is smooth.

For a third column \((e_i,f_i)^{\mathsf t}\) on a scroll, its equation
on this torsor is \(u f_i-v e_i\) or \(s f_i-t e_i\),
according to the ruling.

Its zero divisor is the reduced pullback of that scroll there. Both omitted loci have
codimension two in the parameter affine space. The product of these two equations is
therefore a scalar multiple of the pullback of \(c_3\), since the two reduced divisors
exhaust \(D\), and polynomial rings are factorial.

Bidegree \((3,3)\) requires opposite rulings. Up to sign the product is the pullback
of \(v_2^{\mathsf t}\operatorname{adj}(A_0)v_1\), where \(v_i=(e_i,f_i)^{\mathsf t}\).

For rank three take \(q=ac-b^2\) with symmetric block
\(A_0=\left(\begin{smallmatrix}a&b\\ b&c\end{smallmatrix}\right)\). Each four-entry
presentation spans three linear forms. Its matrix hyperplane has invertible normal,
since a rank-one normal would restrict the determinant to rank two.

Left and right operations identify that hyperplane with symmetric matrices. The two
presentations of \(q\) there differ projectively by an automorphism of its smooth
plane conic, thus by a congruence, using the quadratic embedding of \(\PP^1\). Put
\((a,b,c)=(u^2,uv,v^2)\).

Off \((u,v)=0\) this is an \emph{\'etale} double cover, with the remaining coordinates
free. The two reduced pullbacks have equations \(u f_i-v e_i\), whose product is again
\(v_2^{\mathsf t}\operatorname{adj}(A_0)v_1\), up to scalar.

Factoriality extends the identity across the omitted codimension-two locus even if a
pullback splits.

Both parametrizations dominate \(q=0\). The identity modulo the irreducible \(q\) thus
gives, after rescaling a column and absorbing a linear multiple of \(q\) into
\(x_0q\), the asserted determinant formula.
\end{proof}

\begin{prop}\label{prop:span}
Suppose that the singular locus of a geometrically integral cubic hypersurface has
codimension three in the hypersurface and has a component of maximal dimension
spanning the ambient projective space over \(\overline K\). Its vertex-free base has
dimension at most seven.

In base dimensions six and seven it has one of the two forms of
Theorem~\ref{thm:detlocal}. For every vertex dimension one has
\eqref{eq:dimension-growth}.
\end{prop}

\begin{proof}
Apply Lemmas~\ref{lem:span-inner}--\ref{lem:scroll-matrix} when \(m\ge6\).

The entries involve at most nine independent forms, so vertex-freeness gives
\(m\le7\). For \(m=7\) the forms are independent. For \(m=6\) there is one relation.
If its normal had rank one, we could take \(M_{33}=0\). Its rank-one singular points
satisfy \(w_3\phi_3=0\), so their last row or last column vanishes.

Its rank-two singular points have adjugate a nonzero multiple of \(E_{33}\), so both
vanish. No singular component then spans. Theorem~\ref{thm:detlocal} applies for
\(m=6,7\), including every original vertex dimension.

For \(m\le5\) use the cone bounds of \S\S\ref{sec:mid}, \ref{sec:c5} and the preceding
low-dimensional sections. The classification takes place over \(\kkbar\), and the
arithmetic count uses the original coordinates.
\end{proof}

\begin{rema}\label{rem:det-parameters}
The formal proof recognizes the determinant model by inner projection
from a smooth point. In the eight-variable quintic case a second inner
projection yields a Segre matrix frame for Theorem~\ref{thm:detlocal}.
The classification used above is \cite[Theorem~0.1]{eghp}.

The factors in~\eqref{eq:detstrata} count lines and planes in vector dimension three,
with at most three eigenlines for a cyclic matrix and at most two roots of a nonzero
minor on a line of trace normals.

The uniform degrees needed for Proposition~\ref{prop:budget} come from the rank minors
of \(A,h,Ah,hAh\) and the cubic discriminant \(\operatorname{disc}(\chi_{Ah})\). For
whole frequency lines one substitutes \(A+t\Lambda\) and sets every coefficient of the
resulting polynomial in \(t\) equal to zero.

These equations, followed by B\'ezout in their fixed matrix charts, determine the
incidence-degree factors in the determinant estimate.
\end{rema}

\subsection{Frequencies on the two endpoint fibres}\label{sec:eightvars}

We now turn to cubics with a singular linear space. Summing in
the variables which occur linearly imposes a relation between the
values of a system of quadrics at the two points $t$ and $t+p$.
We call these points the endpoints of the displacement $p$.
Some fibres of this relation are surfaces. For these fibres the
point count alone does not suffice. We shall estimate the dimension
of the set of frequencies at which cancellation can fail.

For geometric coordinates \(F(a,t)=a\cdot H(t)+G(t)\), \(H=(H_i)\) is a tuple of
quadratic forms in the normal coordinates \(t\). The linear space \(t=0\) is singular.
The projective base scheme is defined by the homogeneous ideal \((H_i)\). Off its
support the \(H_i\) define a projective map to their coefficient space.

The fibre of the affine map \(H\) over a value \(v\) is defined by the equations
\(H_i(t)-v_i\).

Write \(h=(c,p)\) and \((v,\ell)\) for the original shift and frequency in adapted
coordinates over the algebraic closure. Let $b,r$ be the two nonzero
additive scalars. We call them opposite if $b+r=0$ and nonopposite
if $b+r\ne0$. In the latter case we first require that both
$H(t)$ and $H(t+p)$ be nonzero, and put
\[
 X_{p,v}=\{(t,b,r):\ br(b+r)\ne0,\ H(t),H(t+p)\ne0,\
                  bH(t)+rH(t+p)=-v\}.
\]
The phase is \(bG(t)+rG(t+p)+c\cdot rH(t+p)+\ell(t)\). The coefficient map
\begin{equation}\label{eq:twoendpoints}
 (t,b,r)\longmapsto (rH(t+p),\,t)
\end{equation}
is geometrically injective. Its last coordinates recover \(t\), any nonzero coordinate
of \(H(t+p)\) recovers \(r\), and any nonzero coordinate of \(H(t)\) recovers \(b\).
At fixed \((p,v)\) the independent Fourier parameters are \((c,\ell)\).

Set \(\sigma=b+r\), \(\rho=r/\sigma\), \(U=\sigma\rho(1-\rho)\), \(T=t+\rho p\).
Polarization of each quadratic gives \(\sigma H(T)=-v-UH(p)\). Both identities are
used only where the denominators are invertible.

\subsubsection{}

For fixed $(p,v)$ the remaining sum is a sum of an additive
character on $X_{p,v}$. The trace formula expresses it as an
alternating sum of traces on compactly supported cohomology.
In degree $i$ the weight bound gives a factor $Q^{i/2}$ for each
dimension of the cohomology group.

An \'etale map is smooth of relative dimension zero. The \'etale site of \(X\) uses
these maps to \(X\) and jointly surjective \'etale covers. A sheaf gives compatible
local sections which glue uniquely over a cover.

Fix a prime \(\ell_0\ne p\) and coefficients in \(\overline{\mathbb Q}_{\ell_0}\) with
an embedding in \(\mathbb C\). We may take \(\ell_0=2\) in odd characteristic.

A lisse sheaf is locally constant of finite rank at each finite coefficient level,
with its compatible \(\ell_0\)-adic system. Its geometric stalk is the fibre at a
geometric point and its rank is the stalk dimension. A constructible sheaf is lisse on
each member of a finite locally closed stratification.

The support dimension is the dimension of the closure of the nonzero stalk locus.

For a constructible complex \(A\), write \(\mathcal H^i(A)\) for its ordinary
cohomology sheaf, with \(\mathcal H^i(A[m])=\mathcal H^{i+m}(A)\). For \(f:X\to S\),
\(Rf_!A\) is the derived direct image with proper supports.

Its stalk in degree \(i\) at a geometric point \(s\) is \(H_c^i(X_s,A)\), the
cohomology with compact supports of that geometric fibre. The dimensions of these
groups are the compact Betti numbers.

A sheaf is pure of weight \(w\) if at a closed point of residue size \(q_x\) every
geometric Frobenius eigenvalue has absolute value \(q_x^{w/2}\) under each complex
embedding. A mixed sheaf has a finite filtration with pure graded pieces.

For the pullback of a weight-zero character sheaf the weights on \(H_c^i\) are at most
\(i\) \cite[Th\'eor\`eme~3.3.1]{Weil2}. The trace formula identifies the sum of its
stalk traces on the rational points with
\(\sum_i(-1)^i\operatorname{tr}(\operatorname{Frob}_Q\mid H_c^i)\)
\cite[Tag~03V2]{stacks}.

For the descended additive phases used here, the formal proof compares
the traces of all powers of Frobenius on the same cohomological
realization, also after a quadratic twist. Deligne's weight theorem
applies to the compact direct image of a general mixed complex.

For a regular phase \(f\), the Artin--Schreier sheaf \(\mathcal L_{\psi(f)}\) is the
character summand of the finite \'etale additive cover \(u^Q-u=f\) chosen to have
trace \(\psi(f)\). On an extension use the character induced by trace.

For an invertible function \(g\), the sign summand of \(u^2=g\) is the quadratic
Kummer sheaf. Tensor product multiplies the two trace functions. A rational phase is
used on the open where its denominator is invertible.

Excision for an open and its closed complement is the long exact sequence of compact
cohomology. On a smooth connected \(e\)-fold Poincar\'e duality pairs \(H_c^i\) with
the dual-coefficient group in degree \(2e-i\), with a Tate twist.

The twist \((-1)\) multiplies geometric Frobenius eigenvalues at a rational point by
\(Q\). Thus the top group for a geometrically constant rank-one sheaf is
one-dimensional with twist \((-e)\). For a geometrically nontrivial rank-one local
system it vanishes.

\begin{lemm}\label{lem:topphase}
Let \(X\) of dimension \(e\ge1\) be a locally closed affine-space subset of bounded
complexity over \(k=\FF_Q\). Let \(P:X\to\Aff^1\), \(D:X\to\Aff^m\) have
bounded-degree polynomial coordinates, and suppose \(D\) has finite geometric fibres.

For a nontrivial additive character \(\psi\) of \(k\), the sum of \(\psi(P+w\cdot D)\)
on \(X(k)\) is \(O(Q^{e-1/2})\) outside a constructible set of \(w\)'s of geometric
codimension at least \(e\). Everywhere it is \(O(Q^e)\).

This is uniform for fixed complexity, for residue characteristic sufficiently large in
terms of that complexity. In a family defined over \(k\) with uniformly bounded joint
domain and phase graphs, the exceptional set on each fixed fibre-dimension stratum has
bounded complexity in the original parameters and frequencies.
\end{lemm}

\begin{proof}
Take as exceptional those \(w\) for which the phase is constant on some geometric
component of dimension \(e\). On each such component the differences of the values of
\(D\) span a space of dimension at least \(e\), since its image has dimension \(e\).

Two frequencies giving constant phases differ by an annihilator of that space. There
are boundedly many components. For uniform constructibility one can use the condition
that for some scalar \(b\) the level \(P+w\cdot D=b\) in the given fibre has dimension
\(e\).

All these operations take place in fixed finite-type families.

On a top-dimensional component with nonconstant phase \(f\), its Artin--Schreier sheaf
is geometrically nontrivial on the smooth dense open. To see this, intersect its
projective closure with a general linear space to obtain an integral curve on which
\(f\) is nonconstant.

The assertion follows by Bertini and intersecting two distinct general fibres of \(f\)
with the same linear space, meeting each in the given open. For \(e=1\) take the
component itself.

On the normal projective curve the pole divisor of \(f\) has degree at most the curve
degree times the phase degree, by homogenizing the polynomial. It has a positive pole
order smaller than the residue characteristic.

A nonzero scalar multiple of \(f\) therefore cannot be of the form
\(z^p-z+\text{constant}\) there, where \(p=\operatorname{char}k\). This works for
every nontrivial additive character, which is induced by a nonzero scalar and the
trace to \(\FF_p\).

Poincar\'e duality on each smooth open now gives \(H_c^{2e}=0\) for the phase sheaf.
The complement and lower-dimensional components have dimension at most \(e-1\). The
open-closed sequence gives the same vanishing on the whole fibre.

The Grothendieck trace formula on the original finite field gives the signed trace
\cite[Tag 03V2]{stacks}. Deligne's weight bound in the remaining degrees is \(2e-1\)
\cite[Th\'eor\`eme 3.3.1]{Weil2}.

For a uniform constant use \cite[Theorem 12]{katzbetti} for a polynomial phase on a
closed affine scheme, with no multiplicative characters. One may partition open
conditions into boundedly many disjoint charts and introduce the inverse of each
required nonzero polynomial as an affine coordinate.

Equivalently use the open-closed sequence to bound the Betti numbers of their union.
This gives a bound for the total compact Betti number independent of the fibre and the
field. The trivial estimate follows from the bounded-degree point count.

On finite \emph{\'etale} charts of plane curves the pole test on each nonconstant
component leaves compact cohomology only in degrees zero and one. The same trace and
Betti estimates then give the curve bound.
\end{proof}

\subsubsection{}

The adapted coordinates need only exist over the algebraic
closure. How, then, can we estimate a sum over the original
residue field? We eliminate the linear variables in cohomology
before taking traces. The degrees in which the resulting groups
vanish are unchanged by a geometric change of coordinates.

\begin{lemm}\label{lem:geomorth}
Fix a bound on the number of variables and the complexity of the endpoint open. Let
\(k=\FF_Q\) have residue characteristic sufficiently large in terms of that bound and
fix a nontrivial additive character \(\psi\) of \(k\).

Let a cubic over \(k\) have geometric coordinates in which \(F(a,t)=a\cdot
H(t)+G(t)\), with \(f\) coordinates in \(a\). Let the endpoint open set be defined
over \(k\) and depend only on \(t\) in these geometric coordinates. Fix an original
displacement and frequency over \(k\).

For the two-scalar sum with \(br(b+r)\ne0\), define \(X_{p,v}\) by the two endpoint
opens and \(bH(t)+rH(t+p)=-v\). Its phase is
\[
 bG(t)+rG(t+p)+r\,c\cdot H(t+p)+\ell(t).
\]
If its geometric compactly supported cohomology with the phase sheaf vanishes in
degrees \(>u\), the original sum divided by \(Q^2\) is \(O(Q^{f-2+u/2})\). For the
single-scalar version use one endpoint, set \(r=0\) and divide the original sum by
\(Q\).

The bound is then \(O(Q^{f-1+u/2})\) under the same degree cutoff for that reduced
phase. The constants are uniform for the fixed complexity bound.
\end{lemm}

\begin{proof}
Use the Artin--Schreier sheaf for the chosen additive character on the original space
of points and scalars. After a geometric coordinate change, integration along \(a\) is
the compactly supported direct image of the phase \(a\cdot A\), where
\(A=bH(t)+rH(t+p)+v\). It vanishes off \(A=0\).

Indeed a nonzero linear phase on the affine line has zero compact cohomology in all
degrees. The cover \(z\mapsto z^p-z\) proves this by decomposing its direct image into
characters of \(\FF_p\). The translation group acts trivially on the sole compact
cohomology of the covering affine line.

The product formula gives the assertion in \(f\) variables. On \(A=0\), base change
gives the constant sheaf in degree \(2f\) with twist \((-f)\). The open-closed
triangle extends this complex by zero. The projection formula adds the remaining
phase. Hence the original geometric cohomology vanishes in degrees \(>2f+u\).

This vanishing is intrinsic even when Frobenius permutes the coordinate presentations.
In the original \(k\)-coordinates the phase sheaf has weight zero. The trace formula
and \cite[Th\'eor\`eme 3.3.1]{Weil2} give the asserted bound after the factor
\(Q^{-2}\), or \(Q^{-1}\) for one scalar.

Uniform Betti bounds follow from \cite[Theorem 12]{katzbetti} on affine charts as in
Lemma~\ref{lem:topphase}.
\end{proof}

\subsubsection{}

For how many frequencies can the cohomology in degree $i$ be
nonzero? The map~\eqref{eq:twoendpoints} has finite fibres. This
allows us to use the support inequalities for middle perverse
sheaves on the dual affine space. The resulting bound improves
as $i$ increases.

For a constructible complex \(A\), let \(\mathbb D A\) be its Verdier dual (derived
sheaf Hom into the dualizing complex). A middle perverse sheaf satisfies
\(\dim\operatorname{supp}\mathcal H^i\le-i\) for both \(A\) and \(\mathbb D A\). On a
smooth \(e\)-fold a lisse sheaf shifted by \([e]\) is perverse.

For an open immersion its intermediate extension is the perverse extension having no
subobject or quotient supported on the complement.

On \(\Aff^m\times(\Aff^m)^*\) write \(\pi_1,\pi_2\) for the projections and \(\langle
x,w\rangle\) for the pairing. The normalized Fourier--Deligne transform is
\(R\pi_{2!}(\pi_1^*A\otimes\mathcal L_{\psi(\langle x,w\rangle)})[m]\). Its stalks
compute the compact cohomology of the twisted fibres by base change.

The affine span of \(D(C)\) is the translate through one image point of the vector
space spanned by all differences \(D(x)-D(y)\).

\begin{lemm}\label{lem:top-stalk}
In the setting of Lemma~\ref{lem:topphase}, nonvanishing of \(H_c^{2e}\) for
\(P+w\cdot D\) requires a constant phase on a component \(C\) of dimension \(e\).
Frequencies giving a constant on \(C\), if any, form a coset of the annihilator of its
affine-span directions.
\end{lemm}

\begin{proof}
For the top degree, a zero-dimensional fibre gives the claimed codimension zero. If
\(e>0\), choose disjoint smooth dense opens in the top-dimensional components of the
geometric fibre. The complement has dimension at most \(e-1\), so excision identifies
the degree-\(2e\) group with the sum of those on the opens.

On one such open let \(f=P+w\cdot D\) be nonconstant. Put \(p=\operatorname{char}k\)
and \(Q=|k|\). The additive cover \(u^Q-u=f\) of this open is geometrically connected.
If it were disconnected, the stabilizer of a component in the additive group of \(k\)
would be proper.

A nonzero trace functional \(\operatorname{Tr}_{k/\FF_p}(\alpha\,\cdot)\) vanishing on
that stabilizer would give a solution of \(v^p-v=\alpha f\) in the function field, by
applying the trace polynomial to \(\alpha u\) on the component. This is impossible by
the bounded-order pole test of Lemma~\ref{lem:topphase}.

In dimension one take the normalization of the projective curve, and in higher
dimension use a general curve section meeting the domain of the purported solution.
The characteristic bound makes its positive pole order less than \(p\).

Write \(U\) for this smooth connected cover and \(\Lambda=\mathbb Z/2^a\).
The trace identifies \(H_c^{2e}(U,\Lambda)\) with \(\Lambda(-e)\).

Deck transformations act trivially and the trace identifications commute with
reduction. After scalar extension to a ring containing the character values, the
nontrivial character projector therefore kills the top group at every level. The group
order \(Q\) is odd and hence invertible at each level.

The finite cohomology groups satisfy the Mittag--Leffler condition, so the vanishing
passes to the \(2\)-adic phase. Thus a nonzero top group implies that \(P+w\cdot D\)
is constant on a top component \(C\). If \(w_0\) is one frequency with this property
on \(C\), all such frequencies on \(C\) form
\[
 w_0+\big\langle D(x)-D(y):x,y\in C\big\rangle^\perp .
\]
Its codimension is the affine span dimension of \(D(C)\), and there are finitely many
top components.
\end{proof}

Here the Mittag--Leffler condition means that, at each fixed coefficient level, the
images of all sufficiently high levels stabilize. It holds for finite groups and
removes the derived inverse-limit term.

For any proper compactification \(\bar U\) of the geometric cover \(U\), put
\(Z=\bar U\setminus U\) and \(\Lambda=\mathbb Z/2^a\). The open--closed sequence gives
\[
 H^{2e-1}(Z,\Lambda)\longrightarrow H_c^{2e}(U,\Lambda)
 \longrightarrow H^{2e}(\bar U,\Lambda)\longrightarrow H^{2e}(Z,\Lambda).
\]
The outer groups vanish since \(\dim Z\le e-1\). This identifies the two
middle groups at every finite coefficient level \cite[Tags~0F7H, 095L and 095U]{stacks}.

\begin{lemm}\label{lem:fouriersupport}
Fix a complexity bound for a constructible affine family \(X_z\) defined over a finite
field \(k\) and for the joint polynomial phase \(P(z,x)+w\cdot D(z,x)\), including the
ambient dimensions and the degrees of \(P,D\). Suppose \(D(z,\cdot)\) has finite
geometric fibres on every \(X_z\).

Take \(k\) of sufficiently large characteristic in terms of the bound and \(\psi\) a
nontrivial additive character of \(k\). Fix \(e\ge0\), and let \(X=X_z\) be a
geometric fibre of dimension \(e\). The locus of \(w\in\Aff^m\) with
\[
 H_c^i(X_{\bar k},\mathcal L_{\psi(P+w\cdot D)})\ne0
\]
has codimension at least \(\max(0,i-e)\). The support on the fibre-dimension-\(e\)
parameter stratum has uniformly bounded complexity in the full parameters. In degree
\(2e\) the codimension is at least the minimum affine span dimension of \(D(C)\) over
the top-dimensional components \(C\).
\end{lemm}

\begin{proof}
Stratify the geometric fibre into smooth affine locally closed sets. On a stratum of
dimension \(d'\le e\) the phase sheaf shifted by \([d']\) is perverse. Its compactly
supported direct image under \(D\) is perverse since the map from the affine stratum
to affine space is affine and quasi-finite \cite[Corollaire~4.1.3, p.~103]{bbd}.

Indeed affine vanishing gives left perverse exactness \cite[Corollaire~4.1.2]{bbd}.
For right exactness the finite fibres have compact cohomology only in degree zero,
and taking the image of each ordinary cohomology support cannot increase its
dimension. The normalized Fourier transform on \(\Aff^m\) preserves
perversity \cite[Th\'eor\`eme 1.3.2.3]{laumon}.

By compactly supported base change its ordinary cohomology in degree \(i-d'-m\) has
the displayed stalk on the stratum. The perverse support inequality gives dimension at
most \(m+d'-i\). Excision gives the assertion for \(X\).

The top-degree assertion is Lemma~\ref{lem:top-stalk}.

For uniformity take the compactly supported direct image of the phase sheaf on the
whole parameter incidence and then its ordinary cohomology sheaves. The stalks are the
cohomology groups of the fibres used above. On charts, inverse variables turn the open conditions
and rational phase into bounded-degree equations and morphisms.

The complexities of the phase sheaf, of the direct image, of its ordinary cohomology
and of their lisse strata are bounded by \cite[Theorem 6.8, Propositions 6.21 and
6.24, Lemma 6.26 and Corollary 7.7]{sawin}. A finite open-closed partition gives the
same boundedness for the entire family.

Thus closures of the nonzero stalk loci have bounded degree. Fibrewise dimensions give
the asserted joint codimensions after adding the other parameters. In particular, with
\(j_0\) conditions already imposed, a term of degree \(i\) has at least
\(j_0+\max(0,i-e)\) conditions.

We use \(\mathcal L_{\psi(f)}\) for the rank-one additive phase sheaf, whose compact
cohomology in degree \(i\) has weights at most \(i\).

The same support bounds apply after tensoring with the quadratic Kummer sheaf of a
bounded-degree polynomial \(g\) that is a unit on the family. On each stratum use the
finite \emph{\'etale} cover \(u^2=g\).

Its sign summand gives the required twist, the pullback of \(D\) still has finite
fibres, and each component dominating a top-dimensional stratum has the same image
span. The cover preserves the uniform complexity bound.

For a regular unit given by a bounded-complexity graph, use its graph as the domain
and the graph coordinate as the polynomial unit. The projection is an isomorphism and
preserves the fibres and image spans of \(D\).
\end{proof}

\begin{rema}\label{rem:betti-cost}
For a phase chart with \(m\) ambient variables, take as its amplitude constant the
total compact Betti bound in \cite[Theorem~12]{katzbetti} for its equations, the graph
of the phase and one inverse variable per nonzero condition. Sum over disjoint charts.
For a quadratic twist apply the same bound on the double cover.

Excluding residue characteristics up to the product of the degree of a curve section
and that of its phase suffices for the pole test in Lemma~\ref{lem:topphase}.

The additional incidence-degree factor for Lemma~\ref{lem:fouriersupport} comes from
the stratification of the compact direct image and its ordinary cohomology sheaves
\cite[Theorem~6.8, Propositions~6.21 and 6.24, Lemma~6.26 and Corollary~7.7]{sawin}.

These results bound the degrees of the strata in terms of the
original graphs. We use this uniform bound in~\eqref{eq:budget}
without evaluating it numerically.

The formal estimates use \(2\)-adic coefficients in odd characteristic.
Hyperplane sections bound the Betti numbers of the phase graphs.
For the support degrees the proof takes a common open of bounded degree
on which the cohomology sheaves are lisse, then repeats the construction
on its closed complement.
\end{rema}

\subsubsection{}

What changes when the two additive scalars sum to zero? In midpoint coordinates the
phase becomes quadratic. A frequency must annihilate its radical before a nonzero
Gauss sum is possible.

For a quadratic form in characteristic different from two write
\(B_q(u,v)=(q(u+v)-q(u)-q(v))/2\). Its radical is \(\ker B_q\), its rank the dimension
of its nondegenerate quotient. Denote by \(\chi\) the quadratic character of
\(k^\times\).

For an additive quadratic phase the complete sum on the nondegenerate quotient is
evaluated in~\eqref{eq:quadratic-sum}.

\begin{lemm}\label{lem:opposite-eight-nine}
Let \(s=8\) or \(9\) and \(\theta=1/4\). At a nonvertex displacement of codimension
\(i_0\) with quadratic rank \(R\), the square-root scalar sum meets~\eqref{eq:budget}
if \(i_0+3R/2\ge11/2\). The full even-rank scalar sum meets it if \(i_0+3R/2\ge7\).
\end{lemm}

\begin{proof}
On the two-endpoint open the opposite scalars give
\[
 M(t)M(t+p)\{Q^{-1}\mathbf1_{\Delta_hF=0}-Q^{-2}\},
\]
where \(M\) is the endpoint indicator. If its complement has codimension \(u\ge2\),
dropping the two endpoint indicators introduces an error of \(O(B^{n-u}/Q)\) per displacement on the original grid.
This is within \(B^{n-3-\theta}\).

In midpoint coordinates the difference is \(D_hF+F(h)/4\). If \(g=\rk dH_p\),
elimination of the \(g\) independent pairs in the cross term gives \(R=2g+\rk((c\cdot
H+D_pG)|_{\ker dH_p})\). Fourier summation forces \(s-R\) radical conditions.
Completing squares contributes \(Q^{s-2-R/2}\) times a unit phase and
\[
 \sum_{r\in k^\times}\chi(r)^R\psi\big(rF(h)/4-D/(4r)\big),
\]
where \(D\) is a nondegenerate quadratic on the \(R\) quotient frequencies.

With odd rank, or with a nonconstant additive phase at even rank, the scalar sum is
\(O(\sqrt Q)\). On \(\mathbf G_m\) any nonconstant phase here has a simple pole at
zero or infinity, so the top cohomology vanishes, also after the tame quadratic twist.
For a constant phase the odd character sums to zero.

Apply Lemma~\ref{lem:topphase} or the pole argument on the quadratic cover. At even
rank the \(O(Q)\) bound for a constant phase requires \(D=0\), one more independent
condition. Substitution of these two amplitudes and codimensions in
\(5\beta-j\le4s-13\) gives the two tests.
\end{proof}

\subsection{The trilinear and ternary models}

Take $L=B^{1/4}$. There are two types of equations to consider.
A hyperplane section of the determinant with normal of rank one
gives the four products of two pairs of variables. A singular
linear space of codimension three gives a system of five or six
independent ternary quadrics in the cases of interest here.

\begin{lemm}\label{lem:ternary-six}
If the nine-dimensional effective vector space has cubic \(a\cdot(xx^{\mathsf t})\),
with all six symmetric outputs, then \(N_K(Y,B)\ll_{K,n}B^{n-2}\) for any additional
vertex.
\end{lemm}

\begin{proof}
Its singular subspace \(x=0\) on the effective quotient is unique, so this model is
obtained over the residue field by the same tangent-derivative identification. Work at
\(\theta=1/4\), with test \(5\beta-j\le23\). The endpoint mask \(x\ne0\) has
complement of codimension three.

The single transform is \(O(Q^6)\) by its nonzero fibres of size at most two,
enough for \(B^9/Q\), and \(9\theta>2\). For nonopposite scalars the total incidence of
\((p,x,b,r)\) has dimension eight, with target \((p,v)\) of dimension nine. A
one-dimensional fibre imposes at least two conditions, giving \((\beta,j)=(5,2)\).

A two-dimensional fibre requires the whole output line on the square cone, giving at
least five conditions, including \(p=0\). Lemma~\ref{lem:topphase} gives \((11/2,5)\)
or \((6,7)\). Zero-dimensional fibres give \(\beta=4\). For opposite scalars the polar
rank is at least six at \(p\ne0\).

At \(p=0\), \(R=\rk c=1,2,3\) gives displacement codimensions \(i=6,4,3\)
respectively. Lemma~\ref{lem:opposite-eight-nine} requires \(i+3R/2\ge11/2\) in the
square-root case, and \(i+1+3R/2\ge8\) for the full even scalar sum including its dual
zero condition. Both tests hold for the corresponding ranks.

Removing the two endpoint conditions introduces an error of \(O(B^{n-3}/Q)\) per shift. This proves the
nine-variable estimate with any vertex, in the original coordinates.
\end{proof}

\subsubsection{}

For the two models in eight variables we need an open set defined
over the residue field on which both endpoints have nonzero image.
We preserve the geometric presentation at the chosen prime and
describe the open set by derivatives along a distinguished
singular space. We can then apply the trace formula over the
original field.

In the trilinear case write \(F=a\cdot H(t)\), \(H(x,y)=x\otimes y\), \(t=(x,y)\). The
rank-one-normal section can be written \(M_{33}=0\) in a three-by-three determinant.
Expansion gives the claimed trilinear form after permuting and signing the four
entries of its upper block.

The reduced singular locus of the trilinear form has a unique linear component,
\(S=\{x=y=0\}\). Indeed the gradient in \(a\) forces \(x=0\) or \(y=0\). On
\(y=0,x\ne0\) the equation \(M^{\mathsf t}x=0\) gives a rank-two vector bundle over
nonzero \(x\).

Its closure has dimension four and spans the six-space \(y=0\), since it contains the
binary axis and every rank-one matrix direction in its span. The other component is
obtained by exchanging \(x,y\). Neither closure contains an invertible matrix at
\(x=y=0\).

Thus \(S\) descends and the open where some derivative along \(S\) is nonzero is
intrinsic. Geometrically it means \(x,y\ne0\). Its complement has codimension two. The
proof uses geometric cohomology via Lemma~\ref{lem:geomorth} and includes the case
where the two binary factors are exchanged by Frobenius.

In the five-output case the geometric normal map is \(H(t)=[tt^{\mathsf t}]\) with
values in \(\operatorname{Sym}^2(k^3)/N\), where \(N\) is a line. Its common
projective base is empty if the generator of \(N\) has rank two or three. In this case
the singular space is unique.

For rank one take \(t=(x,z)\), \(x\) binary, so \(H=(xx^{\mathsf t},zx)\). Every cubic
monomial containing an \(x\) is a linear multiple of one of these five entries. After
a linear shift the residual cubic is \(\kappa z^3\).

The five-dimensional vector space \(S=\{x=z=0\}\) is again the unique largest linear
singular component. At \(x=0,z\ne0\) a nonzero \(\kappa\) precludes singularity. For
\(\kappa=0\) the two coefficients of \(zx\) must vanish, leaving a locus of dimension
four.

Thus the open \(H(t)\ne0\) is defined over \(k\) in every case and its complement has
codimension at least two. The eight coordinates are essential since \(dH_p\) is
nonzero at every nonzero direction and the outputs are independent.

In both models the complement of the open contributes \(O(B^{n-2})\) on the original grid.
For the trilinear model a nonzero output fibre has dimension one. For five outputs
every nonzero fibre is finite of bounded degree. Indeed the lifts of a prescribed
value on the symmetric rank-one cone lie on an affine translate of \(N\).

A line of rank-one symmetric matrices is contained in a single radial line, by the
rank of a sum of two independent squares. A nonzero coset is disjoint from the origin.
Each lift has at most two preimages. The single-scalar incidence therefore has
dimension at most two for four outputs and at most one for five.

Lemma~\ref{lem:geomorth} bounds the single transform by \(O(Q^5)\) in either case.
This gives \(C(0)\ll B^8/Q\), and \(8\theta=2\) suffices for all vertex displacements as
in \S\ref{sec:primes}.

\subsubsection{}

What happens on the exceptional fibres of the tensor-product map?
Put \(H(x,y)=x\otimes y\) for two binary vectors. On \(X_{p,v}\) use the
centre \(T=t+\rho p\), the output \(e_p=H(p)\) and the coefficient map
\(D=(rH(t+p),t)\) of~\eqref{eq:twoendpoints}. The centre satisfies
\(\sigma H(T)=-v-Ue_p\).

\begin{lemm}\label{lem:tensor-critical-fibres}
On the stratum where \(H(T)\ne0\), \(e_p\ne0\) and \(v\) shares
exactly one tensor factor with \(e_p\), degree-six cohomology requires
joint codimension at least six. On the piece \(H(T)=e_p=0\), the base has
codimension at least six, and degrees seven and eight require joint
codimensions at least nine and eleven, respectively.
\end{lemm}

\begin{proof}
In the first case write \(p=(P,Y)\), \(v=P\otimes V\) with \(V,Y\)
independent, exchanging the factors if needed. This gives two conditions
on \(v\) at fixed \(p\). The centre constraint forces
\(x=\lambda P\) with \(\lambda\ne0,-1\). Write \(y=dV+t_0Y\). The two output
coefficients in the original endpoint equation give \(d\ne0\) and
\[
 b\lambda+r(\lambda+1)=-1/d,\qquad r(\lambda+1)=t_0/d.
\]

Thus \((\lambda,d,t_0)\) recover both scalars, and
\(rH(t+p)=P\otimes(t_0 V+t_0(t_0+1)Y/d)\). On this open in affine
three-space the functions \(1,\lambda,d,t_0,t_0(t_0+1)/d\) are linearly
independent. The image of \(D\) spans at least four affine directions.
Lemma~\ref{lem:fouriersupport} gives \(2+4=6\) conditions in top degree.

In the second case \(v=0\). At \(p=0\) both endpoints would have zero
output. Otherwise take \(p=(0,Y)\), \(Y\ne0\), after an exchange.
The two endpoint opens force \(T=(X,0)\), \(X\ne0\). There are two
conditions on \(p\) and four on \(v\). The four variables \((X,U,\rho)\) give
\[
 D=(U X\otimes Y,\, X,-\rho Y).
\]
In degree seven Lemma~\ref{lem:fouriersupport} adds \(7-4=3\) frequency
conditions. The functions \(1,X_1,X_2,\rho,UX_1,UX_2\) are linearly
independent, so the same lemma adds five conditions in degree eight.
The two joint codimensions are at least \(6+3=9\) and \(6+5=11\).
\end{proof}

\begin{lemm}\label{lem:tensor-correlations}
For four tensor-product outputs on the double open, all terms with
\(br(b+r)\ne0\) satisfy \(5\beta-j\le19\).
\end{lemm}

\begin{proof}
Lemma~\ref{lem:geomorth} gives the factor \(Q^2\), so cohomology in
degree \(i\) contributes with \(\beta=2+i/2\). The map \(D\) is
geometrically injective. Apply Lemma~\ref{lem:fouriersupport} on each
piece. If its coordinates require a field extension, use the
trace-induced character there and excision for cohomology over \(\bar k\).

In dimension at most two, \(i\le3\) gives \(\beta\le7/2\).
Degree four requires at least two frequency conditions. For \(H(T)\ne0\)
the output has a one-dimensional fibre in \(T\), and the remaining
parameters are \(U,\rho\). Dimension three therefore requires \(v+Ue_p\) to lie in
the rank-one cone for all \(U\).

If \(e_p\ne0\), an independent \(v\) must share a row or column factor
with \(e_p\). A proportional \(v\) imposes three conditions. If \(e_p=0\),
there are two conditions on \(p\) and at least one on the rank of \(v\).
For \(H(T)=0\) and \(e_p\ne0\), \(v\in\bar k e_p\) fixes \(U\), leaving
at most two coordinates of \(T\) and the scalar \(\rho\).

Thus a three-dimensional piece imposes at least two base conditions.
For \(i\le4\) these suffice, and \(i=5\) gives \(\beta=9/2\) with \(j\ge4\).
For \(i=6\) the image of \(D\) has dimension three, giving at least three
frequency conditions. When there are only two base conditions,
Lemma~\ref{lem:tensor-critical-fibres} gives the required fourth.

The remaining piece has \(H(T)=e_p=0\). For \(i\le6\) the six base
conditions suffice since \(\beta\le5\). In degrees seven and eight the
same lemma gives \(5(11/2)-9=37/2\) and \(5\cdot6-11=19\) as upper
bounds for \(5\beta-j\).
\end{proof}

\subsubsection{}

For five ternary quadrics the projection of the space of
symmetric matrices has a one-dimensional kernel $N$. Which
lines in the image give rise to surfaces in the incidence at
the two endpoints? A generator of $N$ of rank one allows one
additional family.

\begin{lemm}\label{lem:five-output-lines}
With five ternary outputs the nonopposite-scalar fibres have dimension at most two. All
contributions meet \(5\beta-j\le19\) except possibly the two-dimensional fibres on the
nonproportional rank-one-centre chart described below.
\end{lemm}

\begin{proof}
The multiplier is \(Q^3\). The total incidence \((p,t,b,r)\) has dimension eight,
equal to that of the parameter pair \((p,v)\). A one-dimensional fibre thus imposes at
least one condition, sufficient for \(\beta=4\). A zero-dimensional fibre has
\(\beta=3\). We determine when a two-dimensional fibre is possible.

At nonzero centre output this requires the whole line \(v+Ue_p\) in the closed image
cone \(Z\), since the nonzero fibres of \(H\) are finite. At zero centre output the
affine base has dimension at most one. If \(e_p\ne0\) then \(U\) is fixed and \(v\)
proportional to \(e_p\) gives four conditions.

If \(e_p=v=0\) the affine base is zero or a single vector line. Both \(p,T\) lie there
and the endpoints exclude this case. Hence no fibre has dimension greater than two.

For a generator of \(N\) of rank at least two, the base-free map on \(\PP^2\) is
finite, with pullback \(\mathcal O(2)\). Two distinct projective points with the same
image force a rank-two generator with image \(E\) spanned by the two vectors.

The line \(\PP(E)\) then maps onto the projective line of \(\operatorname{Sym}^2
E/N\). A curve mapping onto any other line lies on the inverse image of a hyperplane
through that line not containing the surface. Its degree is at most two and its map is
generically one-to-one on geometric points.

Its degree over the line is twice its degree in \(\PP^2\), by pullback of the
hyperplane class. In characteristic \(> 4\) this degree, at most four, is separable, a
contradiction. For an independent \(v,e_p\) the output line therefore requires \(p\in
E,\ v\in\operatorname{Sym}^2 E/N\), giving four conditions.

If \(v\) is proportional to a nonzero \(e_p\) there are also four. At \(p=0\), three
displacement conditions and \(v\in Z\) suffice.

For \(N\) of rank one write \(p=(P,a_0)\), \(v=(V,\nu)\) in the two blocks
\((xx^{\mathsf t},zx)\). At \(P=0\), a nonzero \(v\in Z\) and the two displacement
conditions give at least four.

At \(P\ne0\), if the whole line has nonzero centre lifts for a dense set of \(U\), the
binary determinant of \(V+U PP^{\mathsf t}\) vanishes identically. In a basis with
\(P=(1,0)\) the linear and constant coefficients give \(V_{22}=V_{12}=0\). Then the
second output must be proportional to \(P\). This leaves
\[
 V=\mu PP^{\mathsf t},\qquad \nu=\eta P .
\]
There are three conditions. The proportional case \(\eta=a_0\mu\) gives a fourth. On
every two-dimensional piece with at least four base conditions, degrees at most three
give \(\beta=9/2,\ j\ge4\).

The degree-four support imposes at least two more frequency conditions by
Lemma~\ref{lem:fouriersupport}, giving \(\beta=5,\ j\ge6\).
\end{proof}

\begin{lemm}\label{lem:five-output-chart}
On the nonproportional chart the degree-three term has \(\beta=9/2,\ j\ge4\). The
degree-four term vanishes for nonzero residual cubic on the axis, and otherwise has
\(\beta=5,\ j\ge6\).
\end{lemm}

\begin{proof}
It remains to sharpen degree four in the three-condition case and to locate degree
three. Put \(\Delta=\eta-a_0\mu\ne0\). Then \(x=\lambda P,\ z=y+a_0\lambda\), and the
equations give
\[
 b\lambda^2+r(\lambda+1)^2=-\mu,\qquad
 y\{b\lambda+r(\lambda+1)\}=-\Delta .
\]
In particular \(\lambda(\lambda+1)y\ne0\) and \(r(\lambda+1)=-\mu+\lambda\Delta/y,\
b\lambda=\mu-(\lambda+1)\Delta/y\). This is an affine open in two variables obtained
by also excluding \(br(b+r)=0\). Its complement in this chart is a bounded union of
curves.

Write \(c\cdot H(x,z)=C(x)+z\,l_c(x)\) and \(M_0=C(P)+a_0l_c(P)\). With zero residual
cubic the phase, up to a constant, is
\[
 \Delta M_0\,\lambda(\lambda+1)/y+D_0\lambda+E_0y,\qquad
 D_0=\ell(p)-\mu M_0+\Delta l_c(P),\quad E_0=\ell_z-\mu l_c(P).
\]
This follows by substituting the expression for \(r\) in \(r\,c\cdot H(t+p)+\ell(t)\).
For residual \(\kappa z^3\) add \(\kappa\{b(y+a_0\lambda)^3+r(y+a_0(\lambda+1))^3\}\).
Its polar part at \(\lambda=0\) has coefficient \(\kappa y^2(\mu y-\Delta)\) at
\(1/\lambda\), as is seen directly from \(b\lambda\).

For all \(\kappa\), the free pair \(\ell(p),\ell_z\) still couples independently to
\(\lambda,y\). Lemma~\ref{lem:fouriersupport} with \(D=(\lambda,y)\) gives at least
one further condition for degree three. Thus \(\beta=9/2\) has \(j\ge4\).

For \(\kappa\ne0\) the simple pole along \(\lambda=0\) prevents geometric
Artin--Schreier triviality for every twist, so degree four vanishes by duality. For
\(\kappa=0\), a constant phase on the open requires \(M_0=D_0=E_0=0\).

The first condition is nontrivial on \(c\), since \(H(p)\ne0\), and the last two fix
two independent coordinates of \(\ell\). This gives \(j\ge6\) for \(\beta=5\). Degrees
at most two have \(\beta\le4\) on this piece.
\end{proof}

\begin{theo}\label{thm:eightvars}
Let \(Y\subset\PP^{n-1}_K\) be a geometrically integral cubic. In either of the
following geometric models one has \(N_K(Y,B)\ll_{K,n} B^{n-2}\) for \(B\ge2\), with
arbitrary additional vertex directions.

In the first model the essential equation is \(x^{\mathsf t}My=0\), where \(x,y\) are
binary vectors and the four entries of \(M\) are independent variables. This is the
rank-one trace-normal hyperplane section of the ternary matrix determinant.

In the second model \(Y\) is singular along a linear space of vector codimension
three. The directional derivatives along that space span at least five independent
ternary quadrics.
\end{theo}

\begin{proof}
For six ternary outputs the quadrics span all quadrics in three variables. Every
ternary cubic is a sum of their linear multiples, so translating the \(a\)-coordinates
absorbs the residual cubic. Use Lemma~\ref{lem:ternary-six}.

For \(s=8\) the diagonal bound above and
Lemmas~\ref{lem:tensor-correlations}--\ref{lem:five-output-chart} handle the unequal
scalars. For the opposite ones use Lemma~\ref{lem:opposite-eight-nine}.

In the trilinear case \(dH_p\) has rank three if both factors of \(p\) are nonzero and
rank two on a single axis off the origin, by differentiating the tensor product. The
latter has \(i_0\ge2\). In the ternary case the full differential \(t\mapsto
pt^{\mathsf t}+tp^{\mathsf t}\) has rank three for \(p\ne0\).

A drop to two after projection requires \(p\) to divide the generator of \(N\) as a
symmetric binary product of linear factors in three variables. This gives at most two
projective directions and \(i_0\ge2\). The polar rank is at least twice the
differential rank. These estimates suffice in all cases with \(p\ne0\).

At \(p=0,c\ne0\) the trilinear polar has rank \(2\rk c\ge2\) and \(i_0\ge4\). The
ternary polar is the nonzero symmetric form \(c\cdot H\), with \(i_0\ge3\). For rank
at most two there is one more determinant equation. It is nontrivial on the
five-dimensional system. For a square generator one may take \(x_1z+x_2^2\).

For rank two or three diagonalize the generator geometrically and choose three nonzero
diagonal coefficients orthogonal to it. This verifies both tests, including rank one.
Further vertices give the same factor \(Q^b\) and \(b\) conditions as in
\S\ref{sec:detlocal}. Applying \eqref{eq:difference} completes both counts.
\end{proof}

\begin{exem}
The trilinear form occurring in the recognition can also be displayed as a rank-one
trace-normal determinant section. For \(x,u,v\) binary, expand the determinant of
\[
 \begin{pmatrix}0&y&z\\ x_1&-v_2&u_2\\ x_2&v_1&-u_1\end{pmatrix}
\]

to obtain \(x\cdot(yu+zv)\).
\end{exem}

\subsubsection{}

Can the nonproportional chart be checked by a one-variable sum? On the chart with
nonzero residual cubic the remaining two-variable trace also has a Kloosterman
description. Its conductor gives a numerical bound.

The geometric fundamental group classifies finite \'etale covers after extension to
the algebraic closure. A lisse sheaf gives a continuous representation on its stalk,
its monodromy. At a missing point the inertia group measures local ramification. Its
fixed vectors are the inertia invariants.

Ramification is tame if the wild inertia (the pro-\(p\) part) acts trivially. The Swan
conductor is the sum of the positive upper ramification breaks times their
multiplicities. The compact Euler characteristic is \(\sum_i(-1)^i\dim H_c^i\).

\begin{rema}\label{note:kloosterman-sum}
In the five-output case of Theorem~\ref{thm:eightvars}, consider the rank-one
projection centre with nonzero residual cubic on its axis. On the nonproportional
chart one can also obtain the local estimate from published results.

Over \(k=\mathbf F_q\) of characteristic \(>3\), the sum reduces, up to an error of at
most \(3q\), to
\[
  \sum_{x\in k}\psi(R(x))\,\mathrm{Kl}_{\psi}(1,P(x)),\qquad
  \mathrm{Kl}_{\psi}(1,z)=\sum_{t\in k^\times}\psi(t+z/t),
\]
where \(\deg P\in\{4,6\}\), \(\deg R\le3\), and \(\psi\) is any nontrivial additive
character.

On \(P\ne0\), Katz's description of the rank-two Kloosterman sheaf \cite[Theorem
4.1.1, Corollary 4.1.2 and \S7.4.1]{katzgkm} identifies the summand with the negative
of the trace of its pullback by \(P\), twisted by the additive character sheaf of
\(R\). Write \(d=\deg P\) and \(p=\operatorname{char} k\).

Since \(p\nmid d\), the polynomial map is separable and finite of degree \(d\).
Removing its finite branch locus shows that the image of the geometric fundamental
group has finite index. Its normal core contains a nonzero power of the unipotent
Jordan block at zero.

If the core preserved a line, that line would be the unique invariant line of this
power. Normality would make it invariant under the whole group, contrary to geometric
irreducibility. Thus the pullback remains irreducible, and its rank-one twist has no
geometric coinvariants.

On \(\mathbf P^1\) the finite punctures are the distinct roots of \(P\), at most
\(d\), and the pullback is tame there. The ramification index at infinity is \(d\),
prime to \(p\), so its Swan conductor before twisting is \(d\).

The twist adds at most \(6\) to this upper bound since its rank is one, its Swan
conductor is at most three and the pullback has rank two. With \(H_c^0=H_c^2=0\), the
Euler--Poincar\'e formula gives \(\dim H_c^1\le2(d-1)+d+6\le22\).

The trace formula and Deligne's weight bound \cite[Corollaire 3.3.4]{Weil2} give an
absolute bound of \(q\) for each eigenvalue on this group. The omitted rational zeros
of \(P\) contribute at most \(\deg P\), giving \(O(q)\) uniformly in \(P,R,\psi\).

Consequently the indicated chart, including the initial reduction error, has absolute
value at most \(25q+6\). Lemma~\ref{lem:five-output-chart} also identifies the support
in the original frequencies by the vanishing of \(H_c^4\).
\end{rema}

\subsection{Spans of the singular components}

We return to a normal cubic sevenfold with Gauss image of
dimension at most four. By $C_5$ and Theorem~\ref{thm:gaussseven}
we may assume that there are eight or nine essential variables and
that a component $\Sigma$ of maximal dimension in the geometric
singular locus has dimension four or five. We distinguish the cases
according to the dimension of its linear span.

Throughout this subsection we work over an algebraically closed
field of characteristic zero. Taking the quotient by the vector
vertex preserves the dimension of the Gauss image. In coordinates
adapted to the quotient we also see that each component of the
singular locus is a cone with this vertex.

\subsubsection{}

How large is the quadratic ideal of the span? Two elementary bounds control the
partial derivatives along that span. In singular codimension two a transverse
three-space reduces the degree calculation to singular points on a surface.

\begin{lemm}\label{lem:seven-span-bounds}
For a nondegenerate integral variety of codimension \(a\) the dimension of its space
of quadratic equations is at most \(a(a+1)/2\). For a normal cubic of singular
codimension two the total degree of the maximal singular components is at most four.

If one spans the ambient space, the vertex-free base has dimension at most four.
\end{lemm}

\begin{proof}
If an integral projective variety spans its ambient space and has codimension \(a\),
its quadratic ideal has dimension at most \(a(a+1)/2\). Cut by general hyperplanes
until there are spanning reduced points in \(\PP^a\).

At each step the new section spans by the hyperplane divisor sequence and constancy of
global regular functions on the preceding integral projective variety. Restriction of
its quadratic ideal is injective since a quadratic vanishing on the whole hyperplane
is its linear equation times a linear form.

The last section contains \(a+1\) independent points. These impose independent
conditions on quadrics.

For a normal integral cubic of dimension \(m\) with singular dimension \(m-2\), the
degrees of the maximal singular components sum to at most four.

A general three-space cuts an integral cubic surface with isolated singularities,
meeting these components transversely in their smooth parts and smooth away from them
by Bertini. To bound its singular points project from one of them, writing
\(x_0q+c_3=0\) over a plane. For \(q=0\) the cone has only an isolated vertex.

Otherwise \(q,c_3\) are coprime. A second singular point gives a nontransverse
intersection at which \(\nabla q\ne0\), since \(\nabla q=\nabla c_3=0\) there would
give a whole singular line. Each projected point lifts to at most one other
singularity and contributes at least two to the intersection number six.

This proves the bound.

In particular a spanning maximal component in this codimension has degree four by the
minimal-degree bound. After taking the vertex quotient, the component has no vertex of
its own by the Hessian argument of Proposition~\ref{prop:span}.

The minimal-degree classification gives the Veronese surface or a smooth rational
normal scroll of degree four. Scrolls with at least two blocks have dense secants by
the two endpoint tangents used in Proposition~\ref{prop:span}.

The positive block sizes are \((3,1),(2,2),(2,1,1),(1,1,1,1)\), and those tangents
supply both end coordinates in each block and all the missing inner coordinates. This
contradicts containment of the secants in the cubic. The remaining scroll is a
rational normal quartic in \(\PP^4\).

The secants of the Veronese surface fill the rank-at-most-two ternary symmetric
matrices, a cubic hypersurface in \(\PP^5\). In the two surviving cases the
vertex-free cubic has dimension at most four \cite[Theorem~0.1]{eghp}.
\end{proof}

\subsubsection{}

Which cubics can be singular along a component of dimension five? Its span in
\(\PP^8\) has dimension between five and eight. In the nonlinear proper-span case one
normal derivative supplies the quadratic equation of the component.

\begin{lemm}\label{lem:seven-singfive}
If \(\dim\Sigma=5\), either \(C_5\) or Theorem~\ref{thm:eightvars} applies, or the
Gauss image has dimension at least five.
\end{lemm}

\begin{proof}
Let \(\Sigma\) have dimension five. The spanning case has just been treated. A span
\(\PP^7\) is impossible. The nonzero restriction of \(F\) to this hyperplane has its
partials in the at most three-dimensional quadratic ideal of \(\Sigma\), hence depends
on at most three variables.

The singular locus of a nonzero ternary cubic, including a reducible one, is a finite
union of proper linear spaces after taking a cone. A reduced plane cubic has finitely
many singularities, and a repeated factor of a ternary cubic is linear. This
contradicts spanning.

If \(\Sigma\) is a five-space, let \(f\) be the number of independent ternary normal
quadrics. The equation uses at most \(f+3\) variables. The effective-rank assumption
forces \(f=5\) or six, so Theorem~\ref{thm:eightvars} applies.

In the remaining span \(\PP^6\), \(\Sigma\) is an integral hypersurface of degree at
least two. Its quadratic ideal has dimension at most one, so the restricted cubic
vanishes. Otherwise its sole essential derivative would be a square, which cannot
vanish on \(\Sigma\).

Some external derivative is nonzero since the span is larger than the singular locus.
It follows that \(\Sigma\) is an integral quadric, of rank \(R\ge3\). The same
argument applies below to a four-dimensional component spanning \(\PP^5\).

Choose the normal coordinate \(y\) giving this quadratic term. On \(y=1\), with one
further normal parameter \(z\), the equation on the essential quotient is
\[
 f=q(x+C(z))+u\cdot b(z)+P(z).
\]
Here \(q\) is nondegenerate in \(R\) variables, \(C,b\) have degree at most two, and
\(P=p-q(C)\) for a polynomial \(p\) of degree at most three. This completes squares on
the chart. The quadratic and linear parts of \(F\) along the span give the formula.

Its \(r\) effective radical coordinates \(u\) have independent coefficient polynomials
\(b_i\) of degree at most two since dependence gives a vertex in the span. All
vertices belong to the span, where the derivative in a direction forces its \(x\)-part
to vanish by the \(yx\) coefficients. Thus \(R+r\ge6\).

For \(r\ge1\) solve for a root coordinate on \(b_1\ne0\). The graph Hessian has a
nonsingular \(R\)-block in \(x\). If \(r\ge2\), a nonconstant ratio \(b_i/b_1\) adds
an independent cross pair in \(z,u_i\), giving rank at least \(R+2\ge5\). If \(r=1\)
then \(R\ge5\). For \(r=0\) one has \(R\ge6\).

At \(P\ne0\) the restriction of the tangent quadratic to \(z\) fixed is nondegenerate
on the \((R-1)\)-space orthogonal to \(x+C\). If \(P=0\) identically, use the tangent
coordinates \(\dot X=\dot x+C'\dot z\), \(X=x+C\).

The tangent equation is \(B_q(X,\dot X)=0\) and the quadratic form, up to scale, is
\(q(\dot X)+B_q(X,C'')\dot z^2\), with \(B_q\) the polar pairing normalized by
\(B_q(x,x)=q(x)\). Here \(C''\ne0\), since an affine \(C\) and \(P=0\) would make the
homogenized cubic divisible by \(y\).

The null cone of \(q\) spans, so the rank is \(R-2+1\ge5\) at its general point. Each
rank is a lower bound for the Gauss image dimension in characteristic zero. This
finishes the five-dimensional case.
\end{proof}

\subsubsection{}

Suppose $\dim\Sigma=4$. When $\Sigma$ spans a hyperplane,
the classification in singular codimension two on that hyperplane
leads to the symmetric determinant. When $\Sigma$ spans a
five-space, we obtain a quadric in the span and two normal
parameters on an affine chart.

\begin{lemm}\label{lem:seven-hyper}
If \(\dim\Sigma=4\) and \(\langle\Sigma\rangle=\PP^7\), there are at most seven
effective variables or the Gauss image has dimension at least five.
\end{lemm}

\begin{proof}
On a hyperplane \(H=\PP^7\) write \(G=F|_H\ne0\). It is integral since the singular
set of \(LQ\) lies in the union of the hyperplane \(L=0\) and the linear radical of
\(Q\), which cannot contain a spanning integral component. It is also normal.

Indeed for a nonnormal integral cubic, a general plane section is an integral plane
cubic with at most one singular point by its arithmetic genus. Thus its divisorial
singular locus has degree one and is a single linear space.

The equation along this space is linear in its coordinates with binary quadratic
coefficients and a pure binary cubic. A singular point outside it would supply a
common projective zero of those coefficients and the binary cubic, forcing a common
linear factor of the whole equation.

Thus the entire singular locus would be linear.

Now \(\Sigma\) is a maximal component for \(G\), of codimension two in its
hypersurface. The spanning classification above leaves either at most five essential
coordinates for \(G\), or \(G=\det M\) on six symmetric entries. Write \(F=G+yQ+y^2
L\), \(H=\{y=0\}\).

The quadric \(Q\) vanishes on \(\Sigma\) and uses no vertex coordinate of \(G\).
Indeed translating by any vertex vector preserves \(\Sigma\), and the resulting polar
vanishes on its span. In the first case this leaves at most seven variables in \(F\).

In the six-variable case the six partials span the quadratic ideal of \(\Sigma\) in
\(H\) by the span bound with \(a=3\). Translate \(M\) by a fixed symmetric matrix
times \(y\) to absorb \(yQ\). If \(L\) uses a vertex coordinate, take \(L\) as that
coordinate \(u\).

In the chart \(y=1\) the graph \(u=-\det M\) has nonsingular Hessian at \(M=I\), given
up to sign by \(\operatorname{tr}(A)\operatorname{tr}(B)-\operatorname{tr}(AB)\) on
symmetric matrices. Otherwise at most seven variables remain. This treats both spans.
\end{proof}

\begin{lemm}\label{lem:seven-quad}
If \(\dim\Sigma=4\) and \(\langle\Sigma\rangle=\PP^5\) in the remaining essential-rank
range, the Gauss image has dimension at least five.
\end{lemm}

\begin{proof}
On \(y=1\) the same completed equation is \(q(x+C(t))+u\cdot b(t)+P(t)=0\), now with
\(t=(z,w)\), \(R+r\ge5\), and \(R+r=6\) or \(5\). For \(r\ge2\) the nonsingular
\(x\)-block and a nonzero derivative of a coefficient ratio again give Gauss rank at
least \(R+2\). For \(r=1,\ R\ge5\) the \(x\)-block suffices.

At \(r=1,R=4\) use the graph \((q(X)+P)/b\) with \(X=x+C\). After eliminating its
invertible \(x\)-Hessian the remaining two-by-two block is
\[
 -b_{ij}q(X)/b^2+2B_q(X,C_{ij})/b+(P/b)_{ij}\quad(1\le i,j\le2).
\]
This follows by subtracting the \(x\)-mixed rows times the inverse of \(2q/b\). If the
block vanished, comparison of degrees in the free \(X\) would make \(b,C,P/b\) affine
in \(t\). Then \(p=P+q(C)\) has degree at most two and homogenization makes \(F\)
divisible by \(y\).

For \(r=0\) we have \(R=5,6\). Border the affine Hessian by the gradient and a zero
corner. Its rank at a smooth point is two plus the tangent quadratic rank, by choosing
the gradient as the last coordinate. Eliminating the invertible \(2q\) block leaves
\[
 \begin{pmatrix}
 (2B_q(X,C_{ij})+P_{ij})_{i,j}&(P_i)_i\\
 (P_j)_j^{\mathsf t}&2P
 \end{pmatrix}.
\]
The corner uses \(q(X)=-P\). With \(R=6\) rank at most four for the Gauss map would
make this entire block zero. Then \(P=0\), and the null cone spans, forcing \(C\)
affine and reducibility. With \(R=5\) its rank would be at most one. If \(P\ne0\), the
Schur complement gives \(2B_q(X,C_{ij})+P_{ij}-P_iP_j/(2P)=0\).

The quadric \(q(X)=-P\) affinely spans, so \(C\) is affine and \(2PP_{ij}=P_iP_j\). On
a general parameter line the latter equation forces the polynomial degree of \(P\) to
be at most two, by its leading coefficient. Homogenization again contradicts
integrality.

If \(P=0\), the determinant of \((B_q(X,C_{ij}))\) vanishes on \(q(X)=0\). This
determinant uses at most three linear forms and cannot be a nonzero multiple of a
rank-five quadric. Therefore the entire linear matrix space has rank at most one.

It is at most one-dimensional since two nonproportional symmetric squares have a
rank-two sum. Subtract the affine part of \(C\) by a linear change on the homogeneous
variables. What remains is \(C=v\,l(t)^2\) for one binary linear form \(l\), or zero.

Now \(P=0\) gives an equation using only \(l(t)\) out of the two parameters. This
contradicts the essential quotient. The zero quadratic part would give a reducible
equation. The Gauss rank is consequently at least five throughout this branch.
\end{proof}

\subsubsection{}

When does a six-dimensional span give a trilinear form? Take the pencil
\(M(y,z)=yM_1+zM_2\) of the two normal quadrics and compute its generic rank over the
function field of the parameter line. Its common radical is \(\ker M_1\cap\ker M_2\).

Inside its span \(\Sigma\) has codimension two. The quadratic ideal bound and the
ternary-cubic argument used above imply that this six-space is contained in \(Y\). Its
two normal quadrics are independent and coprime, since a common hypersurface would
give at least five singular dimensions.

Each nonzero pencil member has rank at least three since it vanishes on the spanning
\(\Sigma\). Quotient the vertex and put \(y=1\) in the two normal coordinates
\((y,z)\). We obtain
\[
 f=x^{\mathsf t}M(z)x+b(z)^{\mathsf t}x+p(z),\qquad M=M_1+zM_2 .
\]

\begin{lemm}\label{lem:seven-radical}
The generic effective rank of this pencil is at least four. At a general parameter its
radical \(R_z\) and the common radical \(A\) satisfy \(2(\dim R_z-\dim A)\le r\),
where \(r\) is the generic rank.
\end{lemm}

\begin{proof}
There are \(m=6\) or \(7\) coordinates in \(x\). The generic rank \(r\) is at least
four by the following maximal-minor argument. Suppose the homogeneous pencil has
constant rank \(r\) on the geometric projective line. Choose a principal \(r\)-block
\(I\) invertible for the member \(M_2\) at infinity.

The polynomial \(D_I(z)=\det M(z)_{I,I}\) has degree \(r\). For each finite root
\(z_0\) choose a principal \(r\)-block \(J\) invertible at \(z_0\). At each parameter,
a symmetric form of rank \(r\) factors through its nondegenerate \(r\)-dimensional
quotient.

Taking determinants of restrictions to \(I,J\) gives the polynomial identity
\[
 D_I(z)D_J(z)=\big(\det M(z)_{I,J}\big)^2 .
\]
Since \(D_J(z_0)\ne0\), the multiplicity of \(z_0\) in \(D_I\) is even. Over the
algebraic closure this makes \(r\) even. In particular generic rank three and minimum
rank three cannot occur together.

At a fixed general parameter decompose \(x=(w,u)\) into a nondegenerate block and its
radical \(R_z\). Write \(A=\ker M_1\cap\ker M_2\), \(j=\dim R_z-\dim A\). In these
fixed coordinates the radical-radical block of \(M'\) vanishes, and its mixed block
\(L\) has rank \(j\).

In fact the Schur complement of the invertible block at \(z+\tau\) vanishes
identically. Its first two coefficients give the zero radical block and \(L^{\mathsf
t}M_{\rm nd}^{-1}L=0\), so \(2j\le r\). The kernel of \(L\) on \(R_z\) is exactly
\(A\).
\end{proof}

\begin{lemm}\label{lem:seven-pencil}
If \(\Sigma\) is four-dimensional with span \(\PP^6\), its cubic has Gauss image of
dimension at least five or is the trilinear model of Theorem~\ref{thm:eightvars} after
division by the vertex.
\end{lemm}

\begin{proof}
Border the Hessian as above and eliminate \(2M_{\rm nd}\). In the order
\(u,z,\text{border}\) the remaining matrix has the form
\[
 \begin{pmatrix}0&C&h\\ C^{\mathsf t}&*&*\\h^{\mathsf t}&*&E_2\end{pmatrix},
 \qquad h=b|_{R_z},\quad C=2L^{\mathsf t}w+b'|_{R_z}.
\]
When \(h=0\) the corner is \(E_2=2P\), where \(P\) is the critical value obtained by
completing the nondegenerate square. We need total bordered rank at least seven. Rank
\(r=7\) suffices immediately. If \(r=m=6\), the off-diagonal entry in the last two
rows after elimination has quadratic part \(-x^{\mathsf t}M_2x\).

Indeed it equals \(f_z-f_{zx}(2M)^{-1}f_x\). Identical vanishing on the general affine
quadric \(f=0\) would make this quadratic part proportional to \(x^{\mathsf t}Mx\),
contrary to independence of \(M_1,M_2\). For \(r=5,6\) with nonempty radical,
\(h\ne0\) or \(C\ne0\) gives two additional ranks.

If \(h=0\) generically, a fixed radical would give vertices, so \(L\ne0\). Then \(C\)
is nonzero generically, since the nondegenerate quadric in \(w\) affinely spans.

At \(r=4\), the derivatives along independent fixed radicals are independent binary
quadrics, by vertex-freeness. On two such directions the coefficient polynomials
\(b_i\) have nonconstant ratio and the two rows of \(h,C\) are generically
independent.

With just one fixed radical, \(h\) is nonzero there and the moving part of \(C\)
varies in its annihilator and is nonzero. In this case \(w\) is free since \(h\)
solves for a root coordinate. Independence gives four more ranks. With no fixed
radical we must have \(m=6,\ j=2\) since \(2j\le4\).

If \(h\ne0\), the varying part of \(C\) surjects onto the radical dual, again giving
independence. For \(h=0\), \(C\) is generically nonzero and \(P\ne0\) gives three more
ranks. It remains to identify \(h=P=0\) in this last pencil.

The generic two-dimensional radicals at distinct parameters are disjoint and mutually
orthogonal for both generating forms, by their two kernel equations. The same
orthogonality within each follows by specialization.

Their joint span is totally isotropic of dimension at most four for a rank-four form
on six variables, and hence is the direct sum of two general radicals. Take these as
the radicals of the two generators.

Each generator pairs the other radical perfectly with the two-dimensional complement,
since its own radical is exactly two-dimensional. After independent basis changes and
linear shifts to absorb the pure complement terms, the pencil is \(x\cdot(yu+zv)\) in
three binary vectors \(x,u,v\).

The linear terms along \(u,v\) with binary quadratic coefficients \(b_1,b_2\) vanish
on the generic radical by \(h=0\), giving \(z b_1=y b_2\). Thus \(b_1=y L,\ b_2=z L\),
and translating \(x\) by \(L\) absorbs them. A translation of \(u,v\) absorbs the
binary quadratic coefficients of \(x\).

The pure binary cubic left is the generic critical value on the chart and vanishes by
\(P=0\). This is the trilinear model of Theorem~\ref{thm:eightvars}.
\end{proof}

\subsubsection{}

What remains if the four-dimensional singular component is itself linear? Write the
equation in normal and tangential coordinates. The generic rank of the ratios of the
normal quadrics gives a block in the graph Hessian.

After taking the vertex quotient write \(F=a\cdot H(t)+G(t)\), with four normal
variables and \(f=4\) or \(5\) independent quadrics. Let \(e\) be the projective image
dimension of \(H\). The image spans, and a general source line has image of degree at
most two.

This rules out an image curve, as its degree would be at least \(f-1\). The quadrics
have no common factor, since a common linear factor would force \(f=4\) and an image
of dimension three. In any affine normal chart, solve for \(a_1\) on \(H_1\ne0\).

The graph Hessian has cross block of rank \(e\), given by the derivatives of
\(H_i/H_1\). Its rank is \(2e\) plus the rank of the remaining normal quadratic form
on the kernel of this differential. This is ordinary elimination of the nondegenerate
cross pairs. Thus \(e=3\) suffices.

\begin{lemm}\label{lem:seven-projective-image}
In the linear component case of Gauss rank at most four, if the image has dimension
two and degree at least three, a normal coordinate is omitted. Such an omission forces
a larger singular locus or Gauss rank at least five.
\end{lemm}

\begin{proof}
Let \(e=2\). If the quadrics omit a normal coordinate \(z\), the ratios have generic
rank two in the other two affine parameters. The remaining Hessian entry is, up to a
nonzero factor, \(\partial_z^2 G\).

If this vanishes, the cubic lies in the square of the ideal generated by the three
remaining homogeneous normal coordinates, making an entire five-space singular in the
original ambient space. This contradicts the four-dimensional singular locus. We can
assume the quadrics use all four coordinates.

If the image surface has degree at least three, restriction to a general plane gives a
dominant rational map of degree one.

Indeed two general target hyperplanes pull back to conics meeting in length four on
that plane, and the product of the map degree and surface degree uses at least three
of these points with multiplicity.

There is no common curve for the two general conics, since the original base has
dimension at most one and the plane map is generically finite. Dominance follows by
intersecting the general fibre curve closure with a general plane away from its finite
intersection with the base.

In characteristic zero a general plane section of that general fibre closure counts
its degree, including each component, by generic smoothness. Thus the general fibre
closure is a line. The base in the original \(\PP^3\) is finite or has precisely one
curve, a line.

In fact its general plane section has intersection length at most one with the two
conics at the base. In the line case their independent first-order parts at its
general point span the conormal space, since otherwise the intersection multiplicity
on a general transverse plane would exceed one.

On each general fibre line the quadrics are proportional to one binary quadratic. Its
degree-two zero divisor is in the base. Two distinct zeros cannot both lie on the base
line. A double zero on its dense conormal-rank-two open would make the fibre line
tangent to the base line, forcing equality.

Thus the general fibre line passes through a point of a fixed finite set, including
the isolated base points and the exceptional points of the base line. Some fixed
vector \(p\) therefore has \(D_p(H_i/H_1)=0\) identically, by irreducibility of the
source.

Over the rational function field of three complementary coordinates the ratios are
constant in the coordinate along \(p\), in characteristic zero. The \(H_i\) are
collectively coprime in this univariate polynomial ring by Gauss's lemma. Hence each
is constant in that variable, a case already treated.
\end{proof}

\begin{lemm}\label{lem:seven-quadric-image}
In the linear-component case with Gauss rank at most four, suppose the image surface
is a quadric. A smooth image gives the trilinear model. A singular quadric image would
force a projective singular five-space on the original sevenfold.
\end{lemm}

\begin{proof}
The remaining image is an integral quadric surface in \(\PP^3\), so \(f=4\). For a
smooth quadric, factorization in the polynomial ring gives \(H=(ac,ad,bc,bd)\). Indeed
\(H_1H_4=H_2H_3\), and taking the gcd of \(H_1,H_2\) recovers the two pairs. Each pair
is nonproportional, so all four factors are linear by degrees.

They form a basis since all four coordinates are used. In the chart \(a=1\) hold
\(b=s,\ d=ct\) with \(s,t\) fixed. The ratios are constant along this affine fibre
line. Gauss rank at most four forces the second derivative along it of
\(G(1,s,c,ct)/c\) to vanish. The coefficients of \(c^{-1}\) and \(c^2\) must vanish.

Thus every monomial of \(G\) uses both binary groups, and \(G\) is absorbed by the
four outputs. Theorem~\ref{thm:eightvars} applies.

For a singular integral quadric surface, factorization of \(H_1H_3=H_2^2\) gives the
first three outputs \(a^2,ab,b^2\), with independent \(a,b\). In the chart \(a=1,\
b=s\) let the other coordinates be \(z,w\). The fourth output \(J\) is quadratic. The
fibre tangent is tangent to its level in the \(z,w\)-plane.

Rank at most four forces the Hessian of \(J\) to vanish on this tangent, by the
independent coefficient of \(J\) in the graph function. An invertible binary quadratic
part of \(J\) is impossible since its gradient takes all directions.

For a rank-one quadratic part \(\lambda z^2\), a nonzero coefficient of \(w\) gives a
tangent with nonzero \(z\) component. Otherwise the quadrics omit \(w\). With zero
binary quadratic part, two independent coefficients of \(z,w\) reduce \(J\) to
\(az+bw\). Dependence would again omit a coordinate.

Remove its pure \(a,b\) terms using the other outputs.

The fibre tangent is now \((s,-1)\) in the two remaining variables. Its second
derivative on \(G\) must vanish. The part cubic in \(z,w\) consequently has zero
Hessian, by varying \(s\) and comparing the terms linear in \(z,w\).

The part of bidegree \((1,2)\) in \((a,b),(z,w)\) vanishes on \(az+bw=0\), since its
value on \((z,w)=(b,-a)\) is its tangent quadratic there. Thus it is divisible by
\(az+bw\). Every remaining term is absorbed by \(a^2,ab,b^2\). The resulting equation
is \(u_1a^2+u_2ab+u_3b^2+u_4(az+bw)\).

Its subspace \(a=b=u_4=0\) is singular, of vector dimension five in the eight
essential variables. The additional vertex gives a singular five-space in \(\PP^8\),
contradicting the original dimension.
\end{proof}

\begin{theo}\label{thm:dseven}
Fix \(K,N\). For every integral cubic sevenfold \(X\subset\PP^N_K\) and
\(B\ge2\) one has
\[
 N_K(X,B)\le C(K,N,3)B^7.
\]
The coefficient is uniform in \(X\).
\end{theo}

\begin{proof}
Projection and conjugate intersection in \S\ref{sec:projection} reduce the problem to
a geometrically integral cubic in \(\PP^8\). If the singular locus has codimension
one, apply Proposition~\ref{prop:nonnormal}.

If there are at most seven effective variables, use the bounds for cones of base
dimension at most five in the original coordinates. Apply Theorem~\ref{thm:gaussseven}
if the projective Gauss image has dimension at least five or the projective singular
locus has dimension at most three.

There remains a singular component $\Sigma$ of maximal dimension
four or five. If $\dim\Sigma=5$, apply Lemma~\ref{lem:seven-singfive}.
Suppose $\dim\Sigma=4$. If $\Sigma$ spans $\PP^8$, use
Proposition~\ref{prop:span}. For spans of projective dimensions
$7,6,5$ apply Lemmas~\ref{lem:seven-hyper}, \ref{lem:seven-pencil}
and~\ref{lem:seven-quad}, respectively.

Finally, if the span has dimension four, it coincides with $\Sigma$.
According to the dimension of the image of the normal quadrics,
apply Lemma~\ref{lem:seven-projective-image}
or Lemma~\ref{lem:seven-quadric-image}.

All finite-field estimates use the original shift and dual frequency under pullback.
Thus the geometric coordinate changes used for recognition do not enlarge the height
ball over \(K\). Equation~\eqref{eq:transfer-constant} gives the coefficient for the
original embedding.
\end{proof}

\begin{rema}\label{rem:seven-constant}
For each alternative let $C_i$ be the coefficient of the
corresponding estimate with exponent seven in $\PP^8$.

The hypersurface coefficient can be taken as \(\max_i C_i\), since recognition selects
one applicable estimate for the entire hypersurface. For the original embedding
substitute this maximum for \(C_{\rm hyp}\) in~\eqref{eq:transfer-constant} with
\(d=7,\delta=3\).

For the local models the nonnumerical factors are the certificate thresholds of
Remark~\ref{rem:prime-constant}, the rank-stratum degrees of
Remark~\ref{rem:det-parameters} and the cohomology and support bounds of
Remark~\ref{rem:betti-cost}, all taken before the change back to the original
frequency coordinates.
\end{rema}

Theorems~\ref{thm:surface}, \ref{thm:three}, \ref{thm:fourfold},
\ref{thm:five}, \ref{thm:five-six} and~\ref{thm:dseven} now give
$D_2,\ldots,D_7$ over the same fixed number field.

\part{Cubic hypersurfaces of dimension at least eight}\label{part:high-cubics}

The next step is $D_8$. If the vertex contains a short direction,
Lemma~\ref{lem:shortquotient} reduces the question to $D_7$ in
the quotient coordinates. Otherwise we use the geometry of the
singular locus.

Several estimates in \S\ref{sec:eightfold} remain valid when we
adjoin any number of vertex variables. We state them in this
generality, keeping the given height throughout. This uniformity
is needed in \S\ref{sec:induction} to pass from $D_{d-1}$ to $D_d$.
We return to the original embedding for all degrees in
\S\ref{sec:assembly}.

\section{Cubic eightfolds and their singular locus: a summary}\label{sec:eightfold}

Our first aim in this part is to prove the following result.

\begin{theo}\label{thm:eightfold}
For a fixed number field \(K\), a geometrically integral cubic
eightfold \(Y\subset\PP^9_K\) satisfies \(N_K(Y,B)\ll_K B^8\) for
\(B\ge2\), uniformly in its equation.
\end{theo}

We explain how the singular locus determines the choice of a
counting argument. The estimates summarized here are proved in
\S\S\ref{sec:short-sections}--\ref{sec:quadric-components}.
We put them together in \S\ref{sec:eight-conclusion}.

\subsection{The singular locus and the height box}\label{sec:eight-setup}

Let $Y=V(F)\subset\PP^9_K$ be a geometrically integral cubic.
We use two integers to distinguish the cases. The first is the
number $s=10-\dim V$ of essential variables, where
$V=\{h:D_hF=0\}$ is the vector vertex. The second is the
codimension $c$ of the singular locus in $Y_{\kkbar}$, with
$\dim\varnothing=-1$. We use the same notation in $n$ variables,
with $s=n-\dim V$.

If the original box contains a short vertex direction, the
quotient by its line is a geometrically integral cubic sevenfold.
We apply Theorem~\ref{thm:dseven} in the quotient coordinates.
In Lemma~\ref{lem:shortquotient} the height of the line enters
the count of the images and that of the points in a fibre with
opposite exponents. Their product is $O_K(B^8)$.

In all these arguments the effective quotient serves to describe
the geometry. To count points we keep the original height box.
Whenever we divide out a short vertex line, the estimate in
dimension one less is Theorem~\ref{thm:dseven} for $n=10$ and
the induction hypothesis of \S\ref{sec:induction} for $n>10$.
This convention applies also to statements valid in all dimensions.

\subsection{The codimension of the singular locus}\label{sec:eight-cases}

If $s\le7$, the vertex-free base has dimension at most five and
the cone estimates up to Theorem~\ref{thm:c5} apply. For $c=1$
we use Proposition~\ref{prop:nonnormal}. Indeed, a hypersurface satisfies $S_2$,
so in this case it is nonnormal by Serre's criterion. We may
also apply Theorem~\ref{thm:strong} whenever
$H_F=H_K([F])\ge B^{15199/20000}$. In particular we may suppose
$H_F<B^{19/25}$ in the arguments which require this inequality.

For $c=2$ a flag of linear spaces provides two short directions
in a section (\S\S\ref{sec:two-short-directions} and~\ref{sec:quadricflag}).
For $c\ge4$ we study the polars of $F$ to estimate the intersection
of two translates (\S\ref{sec:polar-intersections}).
For $c=3$ a singular component of maximal dimension has dimension
five. The codimension of its span ranges from zero to four.
Table~\ref{tab:spans} lists the estimates for these five cases.

Suppose first that $c=2$. If a maximal singular component is
linear, there are three normal variables. Either $s\le7$ or
Theorem~\ref{thm:eightvars} applies. In the remaining case
Lemma~\ref{lem:intrinsic-quadric} gives a quadric in a space of
codimension two. The gradient along this space determines a
hyperplane. We bound the height of the vertex of the corresponding
section and apply Lemma~\ref{lem:twoshort}. This proves
Theorem~\ref{thm:quadricflag}.

For $c\ge4$ we count pairs of points on the affine cone with a
given difference $h$. If $D_hF\ne0$, the equation
$F(x+h)-F(x)=0$ has degree two and highest part $D_hF(x)$.
The number of variables in a smooth restriction of $F$ determines
which estimate of \S\ref{sec:polar-intersections} we use.
Theorem~\ref{thm:highcodim} treats $c\ge7$ with at least ten
essential variables. Six smooth directions suffice for
Theorem~\ref{thm:polarfive}, which covers $c\ge5$, including
smooth eightfolds.

At $c=4$ we have only five such directions in general.
We consider all the members of a pencil of hyperplane sections
of the intersection. For two exceptional sets of displacements
we must count integral vectors before reduction. In particular,
Lemma~\ref{lem:midpoint-degree} shows that the components of
largest possible dimension in the first set have degree three.
In dimension eight this allows us to use $D_7$ once more.
We conclude the proof of Theorem~\ref{thm:polarfour} in
\S\ref{sec:exceptional-displacements}.

\subsection{Maximal singular components in codimension three}\label{sec:eight-spans}

Let $\Sigma$ be a component of maximal dimension in the geometric
singular locus of a cubic $d$-fold. Put
$j=\operatorname{codim}_{\PP^{d+1}_{\kkbar}}\langle\Sigma\rangle$.
When $c=3$ we have $0\le j\le4$. Before applying the estimates below we identify the component in the case $j=3$.

\begin{lemm}\label{lem:quadric-span-recognition}
If \(c=3\) and \(j=3\), then \(\Sigma\) is an integral quadric in its span. This
conclusion holds for every \(d\ge8\).
\end{lemm}

\begin{proof}
The component has dimension \(d-3\) and its span \(S\) has dimension \(d-2\). A linear
component would equal its span.

The nonlinear hypersurface \(\Sigma\subset S\) has secants filling \(S\).
A general line through a general point of \(S\) meets \(\Sigma\) in
\(\deg\Sigma\ge2\) distinct points, by transversality in characteristic zero.

A cubic on a secant through two distinct singular points has two zeros of multiplicity
at least two, hence vanishes along that line. Thus \(F|_S=0\). All derivatives tangent
to \(S\) vanish there.

At least one normal derivative is nonzero on \(S\), since otherwise \(S\) would be
singular of dimension greater than \(d-3\). The irreducible equation of \(\Sigma\) in
\(S\) divides that quadric and has degree exactly two.
\end{proof}

\begin{table}[htb]
\centering
\caption{Maximal singular components at \(c=3\). The span is taken over \(\overline K\).}\label{tab:spans}
\small
\setlength{\tabcolsep}{3pt}
\begin{tabularx}{\linewidth}{@{}c >{\raggedright\arraybackslash}p{.32\linewidth} c >{\raggedright\arraybackslash}X@{}}
\toprule
\(j\) & Geometry & Section & Result used\\
\midrule
0 & Spans the ambient space & \ref{sec:dseven} & Proposition~\ref{prop:span}\\
1 & Spans a hyperplane & \ref{sec:short-sections} & Theorem~\ref{thm:hypspan}\\
2 & Two independent normal quadrics & \ref{sec:binary-pencils} & Theorem~\ref{thm:twospan}\\
3 & Quadric in its span & \ref{sec:quadric-components} & Theorems~\ref{thm:quadseight} (\(s=8\)), \ref{thm:quadsnine} (\(s=9\)), and~\ref{thm:quadshift} (\(s\ge10\))\\
4 & Linear component & \ref{sec:normal-systems}--\ref{sec:linear-components} & Theorem~\ref{thm:linearall}\\
\bottomrule
\end{tabularx}
\end{table}

For an eightfold the span of $\Sigma$ has dimension $9-j$.
We may choose any component of maximal dimension, since each
row of Table~\ref{tab:spans} bounds the number of points on
the whole hypersurface.

\subsubsection{}

If $j=0$, Proposition~\ref{prop:span} bounds the dimension of
the vertex-free base by seven. In base dimensions six and seven
we use the determinant estimates of Theorem~\ref{thm:detlocal}.

If $j=1$, the restriction of $F$ to the span is, after the
low-dimensional cases, the determinant of a symmetric matrix
of order three. The determinant of its Hessian gives a height
inequality for a flag defined over $K$. This is the second
application of the lattice estimates of \S\ref{sec:short-sections}.

\subsubsection{}

If $j=2$, the cubic vanishes on the span. Its two normal
derivatives there generate a pencil of quadrics, each nonzero
geometric member of which has rank at least three. In
\S\ref{sec:binary-pencils} we divide out the common radical.
The resulting pencil either has a nonsingular member or has
a kernel which varies with the parameter. In the latter case
a common totally isotropic space can give a linear singular
component of maximal dimension. This is why we treat $j=4$
before completing the proof for $j=2$.

If $j=3$, Lemma~\ref{lem:quadric-span-recognition} gives a
quadric in a six-space. In \S\ref{sec:quadric-components}
we distinguish $s=10,9,8$. For $s=10$ we choose a prime by
averaging over a smaller box of displacements. For $s=9$
we also use the fourth moment of \S\ref{sec:ninemoment}.
For $s=8$ we count nearby points in the same coset by
Lemma~\ref{lem:nearby-difference}.

\subsubsection{}

If $j=4$, the component is a linear five-space. In coordinates
adapted to it over $\kkbar$ we have
\[
                 F(a,t)=a\cdot H(t)+G(t),\qquad \dim t=4,
\]
since $F$ and its first derivatives vanish on $t=0$.
Here the entries of $H$ are quadrics and $G$ is cubic.
In \S\ref{sec:normal-systems} we first consider six independent
quadrics and then treat a finite or empty projective base.
In \S\ref{sec:linear-components} we study the lines, plane conics
and planes in a positive-dimensional base. This gives
Theorem~\ref{thm:linearall} even when the five-space is not
defined over $K$.

\subsection{The original coordinates and the constants}\label{sec:eight-frequency}

For the induction in \S\ref{sec:induction} we shall use the same
estimates in $n=d+2$ variables. In each case the required bound is
\[
                   N_K(Y,B)\ll_{K,n} B^{n-2}.
\]
We recall the notation of Proposition~\ref{prop:budget} for
the Fourier estimates in \S\ref{sec:fourier-moments} and
their applications.

Write $\kappa=\OK/\mathfrak q$, $Q=\#\kappa$, and choose $P,Q$
as in~\eqref{eq:scales} with $L=B^\theta$. In the tables below
a pair $(\beta,j)$ means that the unnormalized transform is
$O(Q^\beta)$ on a stratum of codimension at least $j$ in the
space of pairs consisting of a displacement and a dual frequency.
It is this joint codimension that enters~\eqref{eq:budget}.
In these pairs the letter $j$ is independent of the codimension
of the span in Table~\ref{tab:spans}.

The two variables range over the original space of dimension $2n$.
A change of coordinates over $\kappa$ acts on displacements and by
the contragredient on frequencies. If the change is defined only
over $\bar\kappa$, we use it to compute dimensions and apply
Lemma~\ref{lem:geomorth} to interpret the sum over $\kappa$.

\begin{rema}\label{rem:high-input-constants}
In this part a sum of contributions with coefficients \(A_i\) has coefficient \(\sum_i
A_i\). On disjoint alternatives for the equation one may take \(\max_i A_i\).

A row of amplitude \(A Q^\beta\) on a stratum of degree \(D\) uses \(A\) times the
grid and Fourier coefficient of Proposition~\ref{prop:budget} for that stratum.
Passing through the squared estimate~\eqref{eq:difference} takes the square root of
the resulting coefficient before adding the main term.

The cutoff, lattice and prime factors are those of Remark~\ref{rem:prime-constant}.
Uniform Betti bounds for the phase families and degrees for the strata use
Remarks~\ref{rem:betti-cost} and~\ref{rem:det-parameters}.

We do not need numerical values for the degrees of the strata
or the lower bounds on the good primes. In each application we
specify the family on which these constants depend.

More explicitly, let \(A_iQ^{\beta_i}\) be the bound on the \(i\)-th row and let
\(G_i\) be the averaging and Fourier coefficient from Proposition~\ref{prop:budget}
for its support and for amplitude one. Since \(Q\le2B^{1+\theta}\), the coefficient of
\(B^{n-3-\theta}\) from these rows is at most
\[
                   \sum_i 2^{\beta_i} A_iG_i .
\]
A finite fibre of length \(D\) contributes at most \(D\) per level. An untwisted nonsingular
quadratic block has Gauss coefficient one, and the odd scalar sum~\eqref{eq:salie} has
coefficient two. A trace estimate uses as \(A_i\) the total Betti bound before
applying the weight exponent.
\end{rema}

\begin{rema}\label{rem:eight-short-sections}
Why stop the argument by short sections at dimension seven?
Even in the case of high Gauss rank, put \(q=2/3\) and \(J\ll
D^{1/4}\) in the negative moment calculation of \eqref{eq:neg}, whose proof in fixed
ambient rank is unchanged. The squared auxiliary degree then contributes an exponent
\[
 \sqrt3+\tfrac23(10-1/\sqrt3)
 =8+\frac{7-4\sqrt3}{3\sqrt3},
\]
before its factor $H_F^{-1/(3\sqrt3)}$. The excess is positive.
This is where the argument with short surface sections ceases
to give the required uniform estimate. The classification by
the span of a singular component avoids this term.
\end{rema}

\section{Short directions in hyperplane sections}\label{sec:short-sections}

We prove Theorem~\ref{thm:quadricflag} for $c=2$ and
Theorem~\ref{thm:hypspan} for $c=3$ when a maximal singular
component spans a hyperplane. In both cases we find directions
along which the restriction of $F$ to a hyperplane is constant.
Such a direction need not belong to the vertex of $F$.

We first give a counting argument which will also be used in
\S\S\ref{sec:activeeight} and~\ref{sec:quadseight}. We group
points in the same coset according to their differences at a
smaller scale. The saving obtained in this way absorbs the
factor $B^\eta$ in~\eqref{eq:near-images}.

\subsection{Nearby points in a coset}\label{sec:nearby-points}

Suppose a hyperplane
section is invariant under translations by a subspace of small
height. How can this information be used in the original box?
We first count nearby pairs in a coset. We then choose two short
directions in the subspace and count in the quotient by their span.

Put $V=K^n$. For a subspace $E$ write $J_E$ for its relative
Pl\"ucker height, with $J_0=1$. A short vertex vector is an
integral vector in the fixed enlargement of the difference box
used in Lemma~\ref{lem:shortquotient}.

\begin{lemm}\label{lem:nearby-difference}
Let $F$ be a geometrically integral cubic form in $n$ variables
and $\mathcal S$ a set of integral zeros in a box of width $O(B)$.
Assume that a fixed enlargement of the difference box contains
no nonzero integral vector in the vertex. Suppose $F$ is affine linear on cosets of
a $c$-space $C$ and $O(B^{n-2-\lambda})$ cosets meet
$\mathcal S$, with $\lambda>0$. Fix $0<\rho<\lambda/c$ and
$r=B^{1-\rho}$. Among the differences of points in the same coset,
suppose those of width $O(r)$ other than zero are divided into
boundedly many types. For each type
fix a subspace $C_i\subset C$ containing its differences and
let $U_i$ be spanned by the integral vectors of width $O(r)$
in $C_i$. Put $j_i=\dim U_i$. Suppose that for each fixed
difference of this type the number of possible images of its
endpoints modulo $U_i$ is
\begin{equation}\label{eq:near-images}
                    \ll_\eta J_{U_i}B^{n-j_i-2+\eta}
\end{equation}
for every $\eta>0$. Then $|\mathcal S|\ll B^{n-2}$, uniformly
for fixed constants in these hypotheses.
\end{lemm}
\begin{proof}
For each nonzero $U_i$ choose a nonzero short generator $v_i$.
It lies outside the vertex. The points with $D_{v_i}F=0$
contribute $O(B^{n-2})$ by proper intersection. Remove them.
In each coset choose a maximal
separated subset at distance $r^{1/k}$ as in
Lemma~\ref{lem:fibre-packing}. The number of centres is
$O(B^{n-2-\lambda}(B/r)^c)$. Assign every other point to a nearest
centre and record its difference from that centre and its image
modulo $U_i$. For a fixed record the centres lie in one coset
of $U_i$, and in that coset on a proper affine hyperplane since
$D_{v_i}F\ne0$. They are separated in the same coset of $C$.
Thus their number is $O((B/r)^{j_i-1})$. Multiplication gives
\[
   \frac{r^{j_i}}{J_{U_i}}\ J_{U_i}B^{n-j_i-2+\eta}
            (B/r)^{j_i-1}=B^{n-2-\rho+\eta}.
\]
The first factor uses the minima in the smaller box. Take
$\eta<\rho$. The same proof applies when the vertices are
excluded separately in a bounded number of residue classes.
\end{proof}

\subsection{Two short directions in a section}\label{sec:two-short-directions}

\begin{lemm}\label{lem:twoshort}
Fix \(A\ge1\) and \(\kappa>0\). Let \(B\ge2\) and let \(F\) be a geometrically integral,
geometrically normal cubic with \(H_K([F])\le A B^A\). Suppose \(H=\ker y\) and
\(E\subset H\) are defined over \(K\), \(G=F|_H\) is invariant under translation by
\(E\), \(e=\dim E\ge3\), and \(J_E\le A B^{e/3-\kappa}\).

If the integral box of relative width \(A B\) contains no nonzero vertex vector of
\(F\), the integral zeros in the original box number \(O_{K,n,A,\kappa}(B^{n-2})\).
\end{lemm}

Keep the hypotheses of Lemma~\ref{lem:twoshort} in the following local calculations.
When only~\eqref{eq:twodirections} is assumed, take \(D\subset E\) to be the given
two-dimensional subspace.

\subsubsection{}

Consider a flag $D\subset E\subset H\subset V$.
The quotient lattice is the image of the original lattice in
$V/D$. Two integral vectors have the same image if and only if
their difference lies in the saturated lattice of $D$. We shall
need bounds for both minima of this lattice.

\begin{lemm}\label{lem:flag-minima}
Let \(D\) be the plane spanned by the two shortest independent directions in \(E\).
Their relative lengths \(P_1\le P_2\) satisfy
\begin{equation}\label{eq:twodirections}
 P_1P_2\ll B^{1-6\tau},\qquad P_1^{1/2}P_2\ll B^{1/2-\tau},
 \qquad P_2\ll B^{1-2\tau}.
\end{equation}
Here $\tau=\min(1/100,\kappa/(2(n+1)))$. The linear equation
$y$ of $H$ has polynomial height.
\end{lemm}

\begin{proof}
The exclusion at width \(AB\) implies the exclusion in the original box. In fact only
the latter is needed. Partition the original integral points into the \(2^{kn}\)
residue classes modulo \(2\OK^n\). For two points of the same class, half their
difference is integral and lies in the original box.

If their difference is a vertex vector, they are therefore equal. Count separately in
these finitely many classes.

Take the first two vectors of a minimum frame of the saturated lattice of \(E\). Write
\(D\) for their span and \(P_1\le P_2\) for their relative lengths, the \(k\)-th
powers of their balanced archimedean sizes.

The minima and index comparisons of Lemma~\ref{lem:shortquotient} give \(J_D\asymp
P_1P_2\). Each minimum is bounded below by a field constant. Ordering the \(e\) minima
gives
\[
 P_1P_2\ll J_E^{2/e}\ll B^{2/3},\qquad
 P_1^{1/2}P_2\ll J_E^{3/(2e)}\ll B^{1/2-\tau},\qquad P_2\ll B^{1-2\tau}.
\]
For the second inequality use \(P_1P_2^{e-1}\ll J_E\) and \(e\ge3\). For \(v\in D\),
\(D_vF=yL_v\) with \(L_v\) linear. Since \(P_1^2\le P_1P_2\ll B\), for large \(B\) the
shortest vector lies in the original box and is outside the vertex.

The bounded initial range is covered by counting the entire box. The form \(y\) is a
factor of the nonzero integral derivative along that vector. The Gauss norm of a
product at the finite places and the fixed-degree archimedean factor bound give \(y\)
polynomial projective height.

Use the fixed ideal representatives and balance. The section \(y=0\) contributes
\(O(B^{n-2})\) by proper intersection. All proper sections discarded below have
bounded degree and the same original-grid bound.
\end{proof}

\begin{lemm}\label{lem:flag-divisors}
Let \(W=V\) or let \(W\supset D\) be a \(K\)-hyperplane distinct from \(H\), of
polynomial height. Suppose a homogeneous polynomial \(P\) on \(W\), of bounded degree
and polynomial coefficient size after clearing denominators, vanishes at the points
being counted.

Assume \(P|_{W\cap H}\) is nonzero and invariant under \(D\). Put \(b=\dim W-2\). The
number of distinct images of these points modulo \(D\), with \(y(x)\ne0\), is
\begin{equation}\label{eq:divflag}
       O_{K,n,\eta}(J_D B^{b-1+\eta}).
\end{equation}
\end{lemm}

\begin{proof}
The lattice of \(W/D\) is the image of \(W\cap\OK^n\) in the orthogonal
quotient by \(D\). Its successive minima are bounded below by the corresponding minima
of the full quotient. The latter are \(O_{K,n}(1)\) and their product is
\(\asymp J_D^{-1}\).

Thus any \(b-1\) of the relative coordinate widths in a minimum frame have product
\(O(J_D B^{b-1})\), using \(O(\max(1,B/\nu_i))\) for a minimum \(\nu_i\). All frame
vectors have integral lifts of polynomial size.

For this observation the equations of \(W,D\) first supply polynomial-sized spanning
vectors by minors. Then reduce lifts along a fundamental domain in \(D\). The minimum
frame has bounded index as in Lemma~\ref{lem:shortquotient}.

Multiply all representatives by this index to have integral quotient coordinates. For
a lift \(b_i\) with \(a=y(b_i)\ne0\), one has
\[
                  y(x)\mid P(ax-y(x)b_i).
\]
Here \(P\) can be extended integrally to the original coordinates after a common
polynomial-sized denominator is cleared. The right-hand side depends only on the other
quotient coordinates. It is a nonzero polynomial in them, since the induced map onto
\((W\cap H)/D\) is surjective.

At a nonzero value the divisor and unit count of Lemma~\ref{lem:factor-pairs} leaves
\(O(B^\eta)\) values of \(y(x)\), each determining the \(i\)-th coordinate.

At a zero value the polynomial grid bound saves one of the other widths. Indeed, by successive
slicing, the zero count in a rectangular grid is bounded by a constant times the sum
of the products omitting one coordinate. This proves \eqref{eq:divflag}, including for
lattices with some minima above the box.
\end{proof}

\begin{lemm}\label{lem:flag-nonzero-rank}
For binary rank one or two on the fibres modulo \(D\), the three
bounds~\eqref{eq:twodirections} give \(O(B^{n-2})\) points.
\end{lemm}

\begin{proof}
Apply \eqref{eq:divflag} to \(W=V,\ P=F\). On each resulting fibre \(F/y\) has a
binary quadratic part independent of the fibre, since \(D_vD_wF=yL_v(w)\). For rank
two, choose a \(K\)-linear complement to \(D\) and complete the binary square.

The two linear coefficients of \(F\) in the \(D\)-variables are divisible by \(y\), so
the translation is linear in the complementary variables. The cubic remainder is
independent of \(D\) and restricts to \(G\ne0\) on \(H\).

Its vanishing is a proper section of \(V(F)\) because the irreducible cubic depends on
\(D\).

Off it the binary norm equation has a nonzero right-hand side and has \(O(B^\eta)\) solutions
per fibre by the factor count in Lemma~\ref{lem:factor-pairs} and the binary square
completion in Proposition~\ref{prop:quadric}.

Minors of the two short columns give polynomial-sized coordinates and denominators for
this calculation. Thus \(J_D\ll B^{1-6\tau}\) suffices.

For rank one let \(w\) span the binary radical. If \(w\) is a vertex direction the
fibre consists of at most two lines in this direction, each containing at most one
actual point. Otherwise discard the proper section \(L_w=0\).

The remaining fibre is a geometrically integral affine conic, since it is linear with
nonzero constant coefficient in the radical variable and quadratic in a complementary
variable. Take one actual point as origin for integral differences.

In the minimum frame of \(D\), after bounded index clearing both coordinate widths are
\(O(B/P_1)\). The affine curve bound \cite[Corollary~12, (28) and (36)]{BCK2025} gives \(O(B^\eta
(B/P_1)^{1/2})\) points per fibre, uniformly in this affine conic. The total contribution
is
\[
        O(B^{n-5/2+2\eta} P_1^{1/2}P_2).
\]
Both estimates suffice on taking $2\eta<\tau$ in view of~\eqref{eq:twodirections}.
\end{proof}

\begin{lemm}\label{lem:flag-zero-rank}
At binary rank zero the same estimate holds, including fibres on hyperplanes
determined by factors of \(G=F|_H\).
\end{lemm}

\begin{proof}
For rank zero $L_u|_D=0$ for every $u\in D$. The restriction
to each coset of $D$ is affine linear. In each residue class
the total number of images off $H$ is at most
$O(J_D B^{n-3+\tau})\ll B^{n-2-5\tau}$ by~\eqref{eq:divflag}.
Apply Lemma~\ref{lem:nearby-difference} with $C=C_1=D$,
$\lambda=5\tau$ and $\rho=2\tau$. Both minima fit in the
smaller box, so $U_1=D$. For a nonzero difference $u$ the
identity $F(x+u)-F(x)=y(x)L_u(x)$ places the endpoints on
$J=\ker L_u$. If $L_u$
were zero, \(u\) would be a nonzero vertex difference within one residue class. A
nonzero multiple of \(y\) has no actual zeros on our open.

Thus \(J\supset D\) is a hyperplane distinct from \(H\) and of polynomial height. If
\(G|_{J\cap H}\ne0\), apply \eqref{eq:divflag} in \(W=J\) to \(P=F|_J\).

It remains to consider the linear factors of \(G\). If the map \(D\to H^*,\ u\mapsto
L_u|_H\), has rank two, each factor direction lifts to at most one line in \(D\). Its
points lie in a single fixed hyperplane $J$, which cuts the cubic properly. Rank
zero gives no actual nonzero difference.

At rank one only the case where the image is generated by a factor \(t\) requires
work. Extend \(t\) linearly to \(V\). On \(H\) write \(G=t^aG_0\) with \(t\nmid G_0\).
For \(J=\{t=\gamma y\}\), \(F|_J=y P_J\).

The restriction of \(P_J\) to \(H\cap J\) is invariant under \(D\) since
\(D_vP_J=L_v|_J\) and every \(L_v\) vanishes on \(H\cap J\). In coordinates \(t,y,z'\)
write \(F=t^aG_0(t,z')+yF_1(t,y,z')\).

If \(a=1\) this restriction is \(F_1(0,0,z')+\gamma G_0(0,z')\), identically zero for
at most one \(\gamma\). Count this exceptional \(J\) once in the original box. If \(a\ge2\) the restriction
is \(F_1(0,0,z')\).

Its identical vanishing would make every partial of \(F\) vanish along \(\{t=y=0\}\),
a divisor of the cubic, contradicting geometric normality. Thus \eqref{eq:divflag} in
\(W=J\) with \(P=P_J\) applies on every remaining hyperplane.

These polynomials have polynomial size by linear elimination from \(F,y,L_u\) and
exact division by $y|_J$ in bounded degree. In every remaining
case the bound $O(J_D B^{n-4+\eta})$ is~\eqref{eq:near-images}.
The fixed exceptional sections are removed before choosing centres.
\end{proof}

\begin{proof}[Proof of Lemma~\ref{lem:twoshort}]
Take the plane from Lemma~\ref{lem:flag-minima} and apply
Lemma~\ref{lem:flag-divisors} to its quotient images.
Lemmas~\ref{lem:flag-nonzero-rank} and~\ref{lem:flag-zero-rank} cover every binary
rank. Choose \(2\eta<\tau\) in the fibre estimates and sum over the \(2^{kn}\)
residue classes.

This proof also applies whenever the three inequalities~\eqref{eq:twodirections} are
supplied directly.
\end{proof}

\subsection{Singular codimension two}\label{sec:quadricflag}

We now construct the flag required by Lemma~\ref{lem:twoshort}.
The essential geometric case is that of a nonlinear singular
component spanning a subspace of codimension two. The component
is then a quadric, and the restriction of the cubic to the common
tangent hyperplane has a repeated factor.

\begin{theo}\label{thm:quadricflag}
Over every fixed number field, every geometrically integral cubic hypersurface with
singular codimension two satisfies \eqref{eq:dimension-growth} in its original
coordinates, for every vertex dimension.
\end{theo}

Dimensions at most seven and cones with vertex-free base of dimension at most five are
already treated. In the remaining cases induct on \(d\) within singular codimension
two.

The singular cone of a quotient by a vertex line pulls back to
the original singular cone. Thus the quotient has the same
singular codimension. If the line is short, we can apply
Lemma~\ref{lem:shortquotient} in the quotient coordinates.

Hence assume \(n\ge10\), no short vertex difference and \(T=H_K([F])\le B^{19/25}\) by
Theorem~\ref{thm:strong}. The cubic is geometrically normal by the hypersurface
criterion used in the proof of Proposition~\ref{prop:nonnormal}.

\begin{lemm}\label{lem:intrinsic-quadric}
Outside the previously counted branches the singular component is a rank-\(R\) quadric
in a codimension-two span \(S\). Its hyperplane \(H\), radical \(A\) and section
vertex \(E\) descend to \(K\).
\end{lemm}

\begin{proof}
Let \(\Sigma\) be a maximal geometric singular component. The degree-four bound and
the classification by linear span in \S\ref{sec:dseven} apply in every dimension.
For a component spanning the ambient space the secant argument there leaves base
dimension at most four.

If the span were a hyperplane, all partials of the nonzero restricted cubic would lie
in the at most three-dimensional quadratic ideal of a spanning codimension-two
variety. The singular locus of such a cubic depending on at most three variables is
contained in a finite union of proper linear spaces.

If \(\Sigma\) is linear, there are three normal variables. At most four independent
quadratic outputs give at most seven essential variables, and five or six outputs are
treated by Theorem~\ref{thm:eightvars}.

The other span \(S\) has vector codimension two. Within it \(\Sigma\) is an integral
hypersurface of degree at least two. Its quadratic ideal has dimension at most one.
The tangential partials show \(F|_S=0\), since a nonzero cubic with proportional derivatives
is a cube and its derivative is a square.

Both normal partials cannot vanish on all of \(S\) by the singular dimension. Thus the
equation of \(\Sigma\) on \(S\) is a quadric \(q\) of rank \(R\ge3\). In geometric
coordinates \(S=\{y=z=0\}\) the full gradient on \(S\) is \(q\,dy\), and
\begin{equation}\label{eq:flagmodel}
             H=\{y=0\},\qquad F|_H=z^2U\ne0
\end{equation}
for a linear form \(U\) on \(H\). Indeed \(F\) has no term of \(S\)-degree three, and
its part of \(S\)-degree two is \(yq\). Let \(A=\operatorname{rad}(q|_S)\) and \(V_0\)
be the vector vertex of \(F\), of dimension \(k_0\).

The vertex translates each irreducible component of the affine singular cone into
itself, so \(V_0\subset S\), and comparison of the \(yq\) terms gives \(V_0\subset
A\). The polar map along \(A\) has image in the binary quadrics on \(V/S\) with kernel
\(V_0\).

Thus \(r=\dim(A/V_0)\le3\) and the vertex-free base dimension is \(R+r\).

These spaces descend in the range \(R+r\ge6\). Indeed in \(H\) the singular points of
\(F\) lie in \(z=0\) by \eqref{eq:flagmodel}, so there they are exactly \(\Sigma\). On
\(y=1\), complete the square in the \(R\) nondegenerate variables in \(S\).

Their vanishing after translation is necessary for a singular point, leaving at most
\(d-R+1\) affine parameters. For \(R\ge4\) this is less than \(d-2\). For \(R=3\) we
have \(r=3\).

One additional nonzero equation remains, since the residual polynomial is linear in
the \(r\) active radical coordinates with nonzero coefficient polynomials in \(z\).
Thus \(\Sigma\) is unique. It and \(S\), the common tangent hyperplane \(H\) along
\(S\), and \(A\) are defined over \(K\).

The factor \(z\) on \(H\) cuts out \(S\). Consequently
\(E=\operatorname{Vert}(F|_H)\), regarded as a subspace of \(H\), is \(S\) for a pure
cube and is \(S\cap\ker U\) otherwise. In particular \(E\) is defined over \(K\).
\end{proof}

\subsubsection{}

How do the height comparisons descend from the geometric flag? For a rational
inclusion \(D_1\subset D_2\), give \(D_2/D_1\) the quotient metrics. Its determinant
is \(\det D_2\otimes(\det D_1)^{-1}\).

If a geometric flag is computed over a finite extension \(L/K\), use the \([L:K]\)-th
root of each relative height over \(L\). This agrees on \(K\)-rational spaces with
\(J_D=H_K([\bigwedge D])\), using a nonzero top exterior vector for \(D\).

\begin{lemm}\label{lem:intrinsic-heights}
For this flag, with \(T=H_K([F])\), the four determinant inequalities below hold in
the original relative height.
\end{lemm}

\begin{proof}
With relative heights throughout we obtain
\begin{align}
 J_A J_H^{R/2}&\ll T^{R/2}J_S , \label{eq:qdet}\\
 J_EJ_S&\ll T J_H^2 && (U|_S\ne0),\label{eq:qfactor}\\
 J_S&\ll T^{1/3}J_H && (U|_S=0),\label{eq:qpure}\\
 J_S^3 J_{V_0}&\ll T^3 J_A && (r=3).\label{eq:qbinary}
\end{align}
For details, use Euclidean or Hermitian quotient metrics at infinity and the quotient
of saturated integral lattices at the finite places. Products of determinant norms of
rational bases of \(D_2/D_1\) give \(J_{D_2}/J_{D_1}\) up to constants depending only
on \(K,n\).

This follows by wedging a basis of \(D_1\) with lifts and using the product formula,
as for the covolumes in Lemma~\ref{lem:shortquotient}. The tensor obtained by
polarizing \(F\) on \((V/H)\times(S/A)^2\) is well-defined by \(dF|_S=q\,dy\).

Evaluating the determinant on bases gives a nonzero number with product of local upper
bounds \(\ll T^R J_H^{-R}(J_S/J_A)^2\). At a place one may use orthogonal quotient
lifts, or integral lifts at finite places, without changing the tensor. The product
formula gives \eqref{eq:qdet}.

For a rational covector cutting a hyperplane \(D_1\subset D_2\), the product of its
dual norms on \(D_2\) is comparable to \(J_{D_1}/J_{D_2}\), by the same rank-one
quotient formula.

The norm of the product \(z^2U\) bounds the product of the factor norms from below up
to fixed-degree constants at infinity, and with Gauss norm equality at finite places
in integral local coordinates. Restricting \(U\) to \(S\) can only decrease its norm.

This gives \eqref{eq:qfactor} from \((J_S/J_H)^2(J_E/J_S)\), and \eqref{eq:qpure}
follows by using three equal factors. For \eqref{eq:qbinary} the polarized map from
\(A/V_0\) to \(\operatorname{Sym}^2(V/S)^*\) has full rank three.

A change of basis of the binary inputs acts on their quadratic monomials with
determinant the cube of its determinant. The product of the bounds for the nonzero
determinant is \(\ll T^3(J_A/J_{V_0})J_S^{-3}\), proving the claim.

Scalar choices and the fixed factors from polarization disappear in the product
formula or in the field constant.
\end{proof}

\begin{proof}[Proof of Theorem~\ref{thm:quadricflag}]
Use Lemmas~\ref{lem:intrinsic-quadric} and~\ref{lem:intrinsic-heights}. Write \(e=\dim
E\).

In the mixed-factor case \eqref{eq:qdet}--\eqref{eq:qfactor} give
\[
             J_E\ll T^3 J_A^{-4/R}J_S^{4/R-1}.
\]
For \(R\ge4\) this is \(O(B^{57/25})\), using the lower bounds for subspace heights.
Here \(e=n-3\ge7\) and \(57/25<7/3\). For \(R=3\), \(r=3,\ k_0=d-6\ge2\). All vertex
minima exceed a constant times \(B\), so \(J_{V_0}\gg B^{k_0}\). Substitution of
\eqref{eq:qbinary} gives
\[
       J_E\ll T^{10/3}J_A^{-11/9}J_{V_0}^{-1/9}
             \ll B^{104/45},\qquad 104/45<7/3.
\]

In the pure-cube case \(r\le2\), since every derivative along \(A\) vanishes on
\(y=0\) and the binary quadrics divisible by \(y\) have dimension two. Thus \(R\ge4\).
Equations \eqref{eq:qdet} and \eqref{eq:qpure} give
\[
       J_S\ll T^{4R/(3(R-2))}J_A^{-2/(R-2)}
          \ll B^{152/75},\qquad e=n-2\ge8 .
\]
All three bounds imply \(J_E\ll B^{e/3-1/100}\). Lemma~\ref{lem:twoshort} proves the
assertion in the balanced box. This establishes the induction in every original
coordinate system.
\end{proof}

\begin{exem}
A different obstruction occurs when a full member of the pencil vanishes. For example
take two free vertex coordinates and
\[
             F=y\sum_{i=1}^6 X_i^2+z^2(2X_1+z).
\]

It is geometrically integral by primitivity in \(y\). At \(y=z=0\) its singular
component is the rank-six quadric joined to the vertex, of projective dimension six.
At \(y\ne0\) its \(X\)-partials and \(y\)-partial force \(X=z=0\). At \(y=0,z\ne0\)
its first \(X\)-partial is nonzero.

Thus the eightfold has singular codimension two. The shifts \(p_y=p_z=0,\ d_1=0,\
d\ne0\) have codimension three. Their polar is \(2y\sum_i d_iX_i\), of rank two, and
\(F(h)=0\). The unmasked full even scalar test of
\S\ref{sec:opposite-scalars} requires
displacement codimension five at that rank.

Moreover the whole deleted endpoint \(y=0\) lies in the difference. This shows
precisely where separate absolute estimates for the unmasked term and the endpoint
correction lose two conditions.

There is also an exact local check of the choice of method. Use the eight effective
coordinates, the mask \(y\ne0\), and a displacement \((d,0,0)\) with \(d_1=0,\
d\ne0\). Put \(q(d)=\sum d_i^2\).

Over any finite field of characteristic greater than three the two endpoints have the
same \(y\), and their difference is \(y(2d\cdot X+q(d))\). For frequency
\((v,\alpha,\zeta)\) on \((X,y,z)\), summing the nonzero opposite scalar and then
\(z\) gives exactly
\[
 Q^{-1}{\bf1}_{\zeta=0}
 \sum_{y\ne0}\psi(\alpha y)
 \left( Q\!\sum_{2d\cdot X=-q(d)}\!\!\psi(v\cdot X)
                         -\sum_X\psi(v\cdot X)\right).
\]
The bracket vanishes at \(v=0\) and off the line \(k d\). At \(v=2s d,\ s\ne0\), it is
\(Q^6\psi(-s q(d))\). Thus the largest masked term has size \(Q^5(Q-1)\) and joint
codimension ten, obtained from three conditions on the displacement,
five on $v$ and the two equations $\alpha=\zeta=0$.

It gives \(6\beta-j=26\), whereas the target in eight effective variables is \(24\).
At \(\alpha\ne0\) the row is \((5,9)\). The two extra free vertex variables each add
one to both the exponent and the codimension.

Theorem~\ref{thm:quadricflag} counts the entire cubic, including this family in
arbitrary coordinates, by the original lattice calculation above.
\end{exem}

\subsection{A singular component spanning a hyperplane}\label{sec:hypspan}

Suppose next that a singular component of maximal dimension spans
a hyperplane. What can the restriction to this hyperplane be?
After the cases of small essential rank have been removed, we
obtain the determinant of a symmetric $3\times3$ matrix. The
determinant of its Hessian gives a height inequality on the
quotient defined over $K$.

\begin{theo}\label{thm:hypspan}
Let \(F\) define a geometrically integral cubic of singular codimension three over a
fixed number field \(K\). If a maximal geometric singular component spans a
hyperplane, then \eqref{eq:dimension-growth} holds with arbitrary vertex and in
arbitrary coordinates.
\end{theo}

\begin{lemm}\label{lem:hyper-span-determinant}
After the low-base cases the restriction to the hyperplane is the determinant of a
ternary symmetric matrix. The remaining eight-variable model has a descended flag and
one active radical direction.
\end{lemm}

\begin{proof}
Let \(S'\) be the component and \(H=\mathbf P(\ker y)\) its geometric span. Work first
over \(\overline K\) and also use \(H\) for the vector hyperplane. Put \(G=F|_H\ne0\).
The argument in \S\ref{sec:dseven} for a component spanning a hyperplane shows that
\(G\) is geometrically integral and normal.

Indeed the singular support of a reducible cubic is contained in the union of a proper
hyperplane and proper linear spaces (write it as a linear times a quadratic form). For
an integral nonnormal cubic the divisorial singular component is linear by a general
plane section.

Its two normal variables give an equation linear along that space, and a singular
point outside it forces their binary coefficient quadrics and pure cubic to share a
linear factor. Neither possibility admits a spanning integral singular component.

Since \(\dim V_H(G)=d-1\), the component \(S'\) has codimension two there. Normality
makes it maximal. The spanning classification in \S\ref{sec:dseven} leaves for \(G\)
the cubic secant of a rational normal quartic or the determinant of a symmetric
ternary matrix, with extra vertex coordinates.

Write \(A=\operatorname{Vert}(G)\subset H\). The quadratic \(Q=(\partial_y F)|_H\) for
a fixed lift of the transverse direction vanishes on \(S'\). Translating the affine
cone of \(S'\) by \(A\) preserves it, hence \(D_aQ\) vanishes on its span for every
\(a\in A\).

Thus \(Q\) depends only on \(H/A\). The expansion \(F=G+yQ+y^2L\) uses at most seven
variables in the quartic-secant case. In the symmetric case the six independent
partials of \(G\) span the quadratic ideal of the component in \(H\), by the bound
\(3(3+1)/2\) in \S\ref{sec:dseven}.

A translation of the six matrix entries by a constant symmetric matrix times \(y\)
absorbs \(yQ\). If no coordinate along \(A\) now occurs in \(L\), there are again at
most seven variables. Otherwise a linear coordinate change over the geometric field
gives
\[
                    F=\det M+y^2 u,\qquad M=M^{\mathsf t}\quad(3\text{ by }3).
\]
This model has eight effective variables. Its singular support is \(y=0,\ \rk M\le1\),
by the \(u\)-derivative and the six cofactors. It is irreducible and spans \(H\). Thus
\(H\), the space \(A\), and \(V_0=\operatorname{Vert}(F)\subset A\) all descend to
\(K\), with \(\dim(A/V_0)=1\).

The derivatives along \(A\) are multiples of \(y^2\) over \(K\).
\end{proof}

\begin{lemm}\label{lem:hyper-span-height}
The relative determinant identity on the six-dimensional quotient bounds the height of
the active flag in terms of \(T=H_K([F])\) and the actual vertex height.
\end{lemm}

\begin{proof}
We record the height calculation without choosing a symmetric presentation over \(K\).
On the six-dimensional space \(H/A\), in any rational basis, \(G\) satisfies
\[
                         \det\operatorname{Hess}(G)=c\,G^2,\qquad c\in K^\times .
\]
For the split presentation, the congruence \(M\mapsto gMg^{\mathsf t}\) has
determinant \((\det g)^4\) on symmetric matrices (check diagonal matrices, then the
character on \(\mathrm{GL}_3\)).

On the invertible orbit the Hessian determinant consequently transforms by \((\det
g)^4\), the character of \(G^2\), by the chain rule. The Hessian at \(I\) has
nonsingular pairing
\(\operatorname{tr}(X)\operatorname{tr}(Y)-\operatorname{tr}(XY)\), so the scalar is
nonzero.

Polynomial equality follows on the closure. After an arbitrary geometric change of
basis the identity persists. In the rational basis comparison of any nonzero
coefficient of \(G^2\) gives \(c\in K^\times\). Under a further basis change \(T_1\),
\(c\) is multiplied by \((\det T_1)^2\).

Let \(T=H_K([F])\). In a local orthonormal frame, or a saturated quotient frame at
finite places, \(|c|_v\ll\|F\|_v^4\) for that frame. Indeed the numerator has norm
\(O(\|G\|_v^6)\) and \(\|G^2\|_v\gg\|G\|_v^2\).

At finite places the Gauss norm gives constant one and integer derivatives do not
enlarge it. \(G\) on \(H/A\) has norm bounded by that of \(F\) by quotient lifting. In
a rational basis the square of its local determinant norm is an additional factor.
Taking products gives \(1\ll T^4(J_H/J_A)^2\).

In the other direction the nonzero tensor on \((A/V_0)\times(V/H)^2\) obtained from
the \(y^2\)-derivative gives \(1\ll T(J_A/J_{V_0})J_H^{-2}\), with the same
determinant metrics as in \eqref{eq:qdet}. Hence
\[
               J_A\ll T^2J_H,\qquad J_A J_{V_0}\ll T^5 .
\]
\end{proof}

\begin{proof}[Proof of Theorem~\ref{thm:hypspan}]
Use Lemmas~\ref{lem:hyper-span-determinant}--\ref{lem:hyper-span-height} in the
original minimum frame. It remains to compare its exponents with the short-direction
alternatives.

Dimensions at most seven and the smaller essential ranks are covered by \(D_{\le7}\)
and \(C_{\le5}\). In dimension \(d\ge8\) induct on the vertex dimension within the
eight-variable model. If there is a short vertex use Lemma~\ref{lem:shortquotient}.

Otherwise \(k_0=d-6\ge2,\ J_{V_0}\gg B^{k_0}\), and \(T\le B^{19/25}\) by
Theorem~\ref{thm:strong}. Thus \(J_A\ll B^{19/5-k_0}\ll B^{k_0}\). Remove the proper
section \(y=0\). On a coset of \(A\) the equation is linear with derivative in its one
active direction a nonzero multiple of \(y^2\).

Two points of the box in that coset differ by a vertex vector, so there is at most one.
Apply the divisor calculation \eqref{eq:divflag} with \(A\) in place of \(D\). Its
proof uses only translation invariance on \(H\), and gives \(O(J_A B^{n-\dim
A-1+\eta})=O(J_A B^{6+\eta})\) quotient vectors.

Polynomial coefficients for \(y\) follow by differentiating in a polynomial-sized
spanning frame of \(A\) and taking the square factor of a nonzero derivative. This
proves \eqref{eq:dimension-growth}.
\end{proof}

\section{Fourier estimates and fourth moments}\label{sec:fourier-moments}

We give the estimates for the Fourier transform in
Proposition~\ref{prop:budget} which will be used in several of the
remaining cases. When the two additive scalars have sum zero,
we count the frequencies allowed by the radical of a quadratic
form. Otherwise the phase is cubic. In the nine-variable case
of Theorem~\ref{thm:nineblock} a fourth moment bounds the
dimension of the set of frequencies on which the largest
weights occur.

\subsection{Finite incidences and the choice of a prime}\label{sec:finite-incidences}

The choice of a prime in Lemma~\ref{lem:cubic-reduction} sometimes
requires us to preserve a specified linear space over $K$ among
several geometric solutions of the same incidence conditions.
For instance, in \S\ref{sec:ninemoment} we shall have to keep the
span of a particular quadric.

Suppose that, in an affine chart, the parameters of the space
belong to a finite fibre of a fixed system of polynomial equations
over the coefficient space of $F$. Stratify the parameter space
so that a basis of each finite quotient algebra is given by the
same monomials on a stratum. One obtains such a stratification
by computing a Gr\"obner basis at the generic point and applying
Noetherian induction to the complement of the open set where
the calculation specializes.

The characteristic polynomial of multiplication by a coordinate
has coefficients which are rational functions of bounded degree
in the coefficients of $F$. Thus the root-height bound and
\eqref{eq:polyheight} give polynomial height for the chosen
coordinates. We may preserve the nonzero denominators and minors
at a good prime as in \S\ref{sec:primes}. The calculation for a
singular five-space is given in Lemma~\ref{lem:six-plane-prime}.

\subsection{Opposite additive scalars}\label{sec:opposite-scalars}

Let $F$ denote the reduced cubic over $\kappa=\FF_Q$ of
characteristic greater than three. For opposite scalars $r,-r$
the cubic terms cancel. We first sum over the whole space and
estimate the contribution of any omitted endpoints in the
respective applications.

\begin{lemm}\label{lem:salie}
Over a finite field of odd characteristic, let \(\chi\) be the quadratic character and
\(\psi\) a nontrivial additive character. For \(A,D\) in that field the sum satisfies
\begin{equation}\label{eq:salie}
 \left|\sum_{r\ne0}\chi(r)\psi(Ar+D/r)\right|\le 2\sqrt Q .
\end{equation}
\end{lemm}

\begin{proof}
For \(D=0\) this is the quadratic Gauss sum or zero. For \(D\ne0\) the scalar sum
equals \(\tau\chi(D)\sum_{y^2=4AD}\psi(y)\), where \(\tau=\sum_x\chi(x)\psi(x)\) and
\(\chi(0)=0\). To check the identity take the additive Fourier transform in \(A\) with
character \(\psi(-As)\).

Both transforms vanish at \(s=0\). At \(s\ne0\) the transform of the scalar sum is
\(Q\chi(s)\psi(D/s)\). Completing the square in \(\sum_y\psi(y-sy^2/(4D))\) gives the
same transform on the right, using \(\tau^2=\chi(-1)Q\).
\end{proof}

Write $A(h)=\operatorname{Hess}F(h)$ and $R=\rk A(h)\ge1$.
In the midpoint coordinates of Lemma~\ref{lem:opposite-eight-nine}
the quadratic form is $D_hF$ and the constant term is $F(h)/4$.
Summation on the radical forces the frequency to lie in the
image of $A(h)$. Completing the square on the quotient leaves,
up to a factor of modulus one, a sum of the form
\[
 Q^{n-R/2-2}\sum_{r\in\kappa^\times}
       \chi(r)^R\psi\bigl(rF(h)/4-D/(4r)\bigr),
\]
where $D$ is a nondegenerate quadratic form in the $R$ quotient
frequencies. The radical supplies $Q^{n-R}$, the $R$ Gauss sums
have product of absolute value $Q^{R/2}$ and the normalization
is $Q^{-2}$.

For $R$ odd we apply~\eqref{eq:salie}. For $R$ even the phase on
$rz=1$ is nonconstant unless $F(h)=D=0$, so Lemma~\ref{lem:topphase}
gives square-root cancellation in the nonconstant case.
If the displacements under consideration have codimension at
least $i_0$, the resulting pairs $(\beta,j)$ are
\[
 \left(n-\frac R2-\frac32,\,i_0+n-R\right),\qquad
 \left(n-\frac R2-1,\,i_0+n-R+1\right).
\]
In the second pair the additional condition is $D=0$. For
$\theta=1/5$, the two conditions in~\eqref{eq:budget} become,
respectively,
\[
                    i_0+2R\ge7,\qquad i_0+2R\ge9 .
\]
We treat displacements in the vertex separately.

\subsection{A fourth moment in nine frequencies}\label{sec:ninemoment}

We prepare for the case $c=3$, $j=3$ of Table~\ref{tab:spans}.
One of the equations
arising from a quadric in its span has a nondegenerate quadratic
part in six variables. Completing the squares leaves a sum on
an open set of dimension three. How large is the set of frequencies
on which this sum loses cancellation? We estimate its fourth
moment over the nine frequency variables of the original sum.

\begin{theo}\label{thm:nineblock}
Suppose the quotient of \(F\) by its vector vertex admits a presentation over \(K\) of
the form
\[
 F(x,Y,Z)=Yq(x)+2b(Z)^{\mathsf t}x+c(Y,Z),\qquad
 x\in K^6,\quad Z\in K^2 .
\]
Here \(q(x)=x^{\mathsf t}A x\) is nondegenerate, the entries of \(b\) are binary
quadrics spanning a space of dimension \(e\ge2\), and \(c\) is any ternary cubic.

For a geometrically integral hypersurface of this type, with arbitrary vertex and
arbitrary original coordinates, \(N_K(V(F),B)\ll_{K,n}B^{n-2}\).
\end{theo}

Here a fourth moment is the sum of fourth powers of the absolute trace over a
parameter set. For every finite extension \(E/\kappa\) we use
\(\psi\circ\operatorname{Tr}_{E/\kappa}\) and the base-changed sheaf.

This convention is essential when a component carrying the largest weight is defined
only over an extension.

\begin{lemm}\label{lem:weightmoment}
Over a finite field \(k\) of odd characteristic let \(S_z\) be the exponential sums of
a constructible affine family defined over \(k\), with a nontrivial additive character
and an optional quadratic Kummer twist.

Bound the complexity of the domain and the graphs of the regular additive phase and of
the unit defining the twist. Let \(V\) be a constructible piece of bounded complexity
in the geometric parameter space. Suppose the compact fibre cohomology in degrees
\(>i\) vanishes on \(V\).

Suppose \(A\in\mathbb Z\) and a fourth-moment bound \(\sum_{z\in V(E)} |S_z|^4\ll
|E|^A\) holds over every finite extension \(E/k\) embedded in \(\bar k\), with the
trace-induced character and the base change of the twist.

Here \(V(E)\) means the parameters whose images under that embedding lie in \(V\). The
weight-\(i\) locus in \(H_c^i\) on \(V\) has geometric dimension at most \(A-2i\) and
complexity bounded in terms of the family and \(V\). It is empty when \(A<2i\).

The same statement applies on a geometric parameter fibre after taking a finite field
of definition and its extensions.
\end{lemm}

\begin{lemm}\label{lem:moment-lower}
On a pure weight-\(i\) stratum of dimension \(a\) with nonzero highest quotient, the
second moment of its trace is bounded below along a sequence of extensions by a
positive multiple of \(Q^{a+i}\), under the degree cutoff in
Lemma~\ref{lem:weightmoment}.
\end{lemm}

\begin{proof}
Use the uniform lisse stratification of compact direct images for bounded phase
families, as in the proof of Lemma~\ref{lem:fouriersupport}. The trace formula for the
given phase and Deligne's weight bound give integral weights at most the cohomological
degree.

On each stratum the weight-\(i\) quotient \(\mathcal L\) is lisse of constant rank by
\cite[Th\'eor\`eme 3.4.1(ii)]{Weil2}. The intersections of the positive-rank strata
with \(V\) have bounded complexity by the assumption on \(V\).

Take a geometrically connected smooth dense open \(W\) of a component of one such
intersection, of dimension \(a\), and pass to a finite field of definition \(k_0\)
with \(q_0=|k_0|\). The sheaf \(\mathcal E=\mathcal L\otimes\mathcal L^\vee\) is pure
of weight zero.

The top compact cohomology on \(W\) contains the eigenvalue \(q_0^a\), by duality with
geometric invariants in \(\mathcal E^\vee\) and the identity endomorphism. All its
other eigenvalues have modulus at most \(q_0^a\).

There is an increasing sequence of integers \(j\) along which all the normalized
eigenvalues of modulus one have powers tending simultaneously to one, by compactness
of the finite product of circles.

The trace formula for \(\mathcal E\) and the weight bounds in smaller degrees now
give, along this sequence,
\[
 \sum_{z\in W(k_{0,j})} |\operatorname{Tr}(\mathrm{Frob}_z\mid\mathcal L)|^2
       \gg (q_0^j)^{a+i}.
\]
\end{proof}

\begin{proof}[Proof of Lemma~\ref{lem:weightmoment}]
Work over the extensions of Lemma~\ref{lem:moment-lower}.

Here \(\mathrm{Frob}_z\) is the Frobenius relative to the degree-\(j\) extension
\(k_{0,j}\). Purity identifies the squared absolute trace with \((q_0^j)^i\) times the
trace of \(\mathcal E\). Write \(Q=q_0^j\) and
\(T_z=(-1)^i\operatorname{Tr}(\mathrm{Frob}_z\mid\mathcal L)\).

Every term of \(S_z-T_z\) has weight at most \(i-1\), so the bounded ranks give
\(|S_z-T_z|\le E_0 Q^{(i-1)/2}\) on \(W(k_{0,j})\). The point count \(\#W(k_{0,j})\le
P_0 Q^a\) bounds the sum of squared errors by \(P_0 E_0^2 Q^{a+i-1}\).

If \(cQ^{a+i}\) is the lower bound for the second moment of \(T_z\), the error sum is
at most \(cQ^{a+i}/4\) for all sufficiently large members of the sequence. Summing
\(|T_z|^2\le 2|S_z|^2+2|S_z-T_z|^2\) gives \(\sum |S_z|^2\ge cQ^{a+i}/4\) there.
Cauchy--Schwarz gives
\[
 \sum_{z\in W(k_{0,j})}|S_z|^4
 \ \ge\ \frac{c^2}{16P_0} Q^{a+2i}.
\]
The same lower bound holds on \(V\). The moment hypothesis on this unbounded sequence
of extensions gives \(a+2i\le A\), since otherwise the integral exponents differ by at
least one. If \(A<2i\), no positive-rank stratum can meet \(V\).

On a geometric parameter fibre one intersects the piece with that fibre before
applying the argument.
\end{proof}

\subsubsection{}

For fixed scalars and displacement, completing the six squares
translates the two groups of frequencies independently. The
fourth moment is unchanged. The endpoint restrictions still
involve only the three coordinates of the centre.

For \(n=9\) use Theorem~\ref{thm:dseven} and induct on the total number of variables
for \(n\ge10\). Use \(H_F<B^{19/25}\) and \(\theta=1/5\). We explain why a
\(K\)-presentation suffices for the choice of a good prime with uniform constants.

On the essential quotient \(Y=Z=0\) contains the four-dimensional quadric \(q(x)=0\)
of singular points. In \(Y\ne0\), the six \(x\)-partials determine \(x\) and leave at
most two projective dimensions. At \(Y=0,\ Z\ne0\), singularity requires \(b(Z)=0\),
with at most one projective root.

At such a root \(db_Z\) has positive rank, since two independent binary quadrics
cannot both have a double root there.

With \(Z\) normalized the other equations impose a nontrivial affine linear equation
and a quadratic equation with rank at least four on that hyperplane, coming from the
\(Y\)-derivative. Thus there are at most four dimensions.

The original quadric is a maximal singular component and its span is one of boundedly
many such spans. The finite-incidence height argument of \S\ref{sec:finite-incidences} applies
to six-spaces on which the cubic vanishes and whose normal derivatives span a single
quadric of rank six.

Along such a space their common factor determines the normal coordinate \(Y\) up to
scale. The remaining changes use linear algebra, including a linear shift in \(x\)
absorbing all terms involving \(Y\) in its quadratic coefficient vector.

We can therefore retain the \(K\)-presentation at one good prime with all required
ranks, using only original coefficient data of polynomial height. The assumed model
has nine essential variables.

Indeed a vertex first has \(p_Y=0\) by the \(x^2\) term, then \(Au=0,\ db_P=0\) by the
mixed coefficients for a displacement \((u,p_Y,P)\). A pencil of two independent
binary quadrics has a nonsingular member, giving \(P=0\).

At this prime use the endpoint open \(Y\ne0\). Original zeros omitted by this mask
reduce into \(F=Y=0\), of codimension two since \(b\ne0\). The grid bound gives
\(O(B^{n-2})\) for them.

For a single nonzero scalar, completion in the six \(x\)-variables on this open gives
\(O(Q^3)\) for each normal value, hence \(O(Q^6)\) in nine variables after the
normalized scalar sum. Free vertices give a net \(O(B^{n-9})\) under Poisson, as in
\S\ref{sec:detlocal}. This proves \(C(0)\ll B^n/Q\).

A nonzero original shift reducing to the vertex gives a true short vertex by
\(BH_F=o(PQ)\). Its quotient stays in the family and has fewer variables. Now the sole
diagonal contributes \(O(B^n/(Q L^n))\) as \(n\ge10\). For the remaining strata we use the
nine-variable inequality \(6\beta-j\le29\).

\begin{lemm}\label{lem:nine-actual-phase}
At a regular nonzero centre the transformed sum is given by~\eqref{eq:nineactual} in
the six translated quadratic and three normal frequencies.
\end{lemm}

\begin{proof}
Take displacement \(h=(u,p)\), \(p=(p_Y,P)\), and frequency \(\Lambda(x,T)=2v^{\mathsf
t}x+\ell(T)\), \(T=(Y,Z)\). For two nonzero scalars with sum \(\sigma\ne0\) write them
as \((1-\rho)\sigma,\rho\sigma\) and put \(U=\sigma\rho(1-\rho)\), \(\rho\ne0,1\).

Translate to the centre by adding \(\rho h\). The translated cubic phase has terms
\(\sigma F+U D_{\rm centre}F(h)+\Lambda\) and constant
\(UF(h)-\rho(2UF(h)+\Lambda(h))\), by expanding the two translated cubics. Put
\[
 d_0=p_YAu+b(P),\quad \nu=v+Ud_0,\quad
 L_0(T)=\ell(T)+U D_{(0,T)}F(h),\quad q^\vee(v)=v^{\mathsf t}A^{-1}v .
\]
Write \(\langle\ ,\ \rangle_\vee\) for the corresponding bilinear pairing. At
\(Y\ne0\) the six Gauss sums give \(Q^3\) in absolute value and a common sign
independent of \(T\), as their rank is even. After \(Q^{-2}\) the multiplier is \(Q\).
The remaining sum on the three-dimensional open is
\begin{equation}\label{eq:nineactual}
\begin{aligned}
 S(\nu,\ell)&=\sum_{T\in\Omega}\psi\bigl(\sigma c(T)+L_0(T)
                   -q^\vee(\sigma b(Z)+\nu)/(\sigma Y)\bigr),\\
 \Omega&=\{(Y,Z)\mid Y(Y-\rho p_Y)(Y+(1-\rho)p_Y)\ne0\}.
\end{aligned}
\end{equation}
The deletions are precisely the two actual endpoints and the zero centre coordinate.
The changes in \(v,\ell\) at fixed scalars and displacement are translations.
\end{proof}

\begin{lemm}\label{lem:nine-moment-pairs}
In the fourth moment over extensions the matching pairs at nonzero sum of their first
coordinates have the required \(O((Q')^{15})\) bound after the frequency sum.
\end{lemm}

\begin{proof}
Over any finite extension of size \(Q'\), expand \(\sum_{\nu,\ell}|S|^4\).
Orthogonality in \(\ell\) gives \((Q')^3\) and \(T_1+T_2=T_3+T_4\). Let \(\Delta\)
denote the corresponding signed sum on four arguments. The phase in \(\nu\) is
\[
 -\sigma^{-1}\Delta(1/Y)\,q^\vee(\nu)
       -2\langle\nu,\Delta(b(Z)/Y)\rangle_\vee .
\]
If the quadratic coefficient is nonzero the six-variable sum has size \((Q')^3\) and
there are at most \((Q')^9\) quadruples. Otherwise a contribution requires
\(\Delta(b/Y)=0\). We show that \(O((Q')^6)\) quadruples then occur, even
after enlarging the normal domain to every \(Y\ne0\).

Choose two independent binary outputs \(q_1,q_2\) of \(b\).

Write \(a_1,a_2\) for the first two \(Y\)'s, \(s_1=a_1+a_2\), \(V=Z_1+Z_2\). At
\(s_1\ne0\) the sum of inverses determines \(a_1a_2\), so the second pair agrees up to
order. For either binary quadratic \(q_i\),
\[
 q_i(Z_1)/a_1+q_i(Z_2)/a_2
 =q_i(V)/s_1+\frac{s_1}{a_1a_2}\,q_i(Z_1-a_1 V/s_1).
\]
At fixed \(a_1,a_2,V\) the matching pairs for \((q_1,q_2)\) number \(O((Q')^2)\). Each
nonzero joint value has bounded fibre, by intersecting its homogeneous ratio equation
(at most two lines) with a nonzero quadratic level. Its zero fibre is at most one
line, giving the same bound after squaring.

There are at most \((Q')^4\) choices of the fixed data.
\end{proof}

\begin{lemm}\label{lem:nine-moment-zero}
The same fourth-moment bound holds at zero sum, including the ranks lost in the two
binary polars.
\end{lemm}

\begin{proof}
When \(s_1\) vanishes and \(V\ne0\), write the two pairs as \((a,-a)\) and
\((a',-a')\). With \(M_V\) the matrix of the two polar forms \(D_Vq_i\), the matching
equation is
\[
 M_V(Z_3-V/2)=(a'/a)M_V(Z_1-V/2).
\]
A nonsingular pencil member ensures \(M_V\) has positive rank. Its rank-one directions
number at most two, since an operator preserving every line relative to the
nonsingular member would be a scalar. Hence there are \(O((Q')^2)\) choices for
rank-two \(V\) and \(O(Q')\) at rank one.

For each \(a,a',Z_1\) the number of matches is \((Q')^{2-\rk M_V}\), giving the
required total. At \(s_1=V=0\) each pair is determined by three free coordinates. The
zero quadratic coefficient therefore contributes \(O((Q')^{3+6+6})\), including the
frequency sum. In all cases
\[
                 \sum_{\nu,\ell}|S(\nu,\ell)|^4\ll (Q')^{15}.
\]
\end{proof}

\begin{lemm}\label{lem:nine-top-frequencies}
A constant phase at a regular centre imposes~\eqref{eq:ninefull}. The other weights on
this open satisfy the indicated nine-frequency rows.
\end{lemm}

\begin{proof}
For fixed \(\nu\), Lemma~\ref{lem:fouriersupport} with \(T\mapsto T\) puts all degrees
\(i\ge4\) over a positive-codimension locus in the three actual \(\ell\)'s. Degree six
vanishes if the cubic homogeneous part of the rational phase is nonzero.

It gives a pole of order three at the generic point of the hyperplane at infinity, and
so defines a geometrically nontrivial Artin--Schreier sheaf. Duality on the smooth
open of \eqref{eq:nineactual} applies.

If the cubic part vanishes, polynomial comparison in \(Y\) gives \(c=0\) and
\(q^\vee(b)=0\) identically. A nonconstant remaining phase still has zero top
cohomology, by the bounded pole argument on a general line in
Lemma~\ref{lem:topphase}, clearing its linear denominator.

By homogeneity in \(T\) it is constant exactly when
\begin{equation}\label{eq:ninefull}
 q^\vee(\nu)=0,\qquad \nu\in W^\perp,\qquad
 \ell+U\,g_T(h)=0,
\end{equation}
where \(W\) is the \(e\)-dimensional span of the coefficient vectors of \(b\),
perpendicularity is for \(q^\vee\), and \(g_T\) is the normal gradient. Indeed
multiplication of the degree-one term by \(Y\) separates the pure binary quadrics from
terms divisible by \(Y\).

At fixed \(h,\sigma,\rho\) these impose at least six actual frequency conditions. For
\(e=2\) the four-dimensional \(W^\perp\) cannot be totally isotropic for a
nondegenerate six-variable form. For \(e=3\) the perpendicularity and the three normal
equations alone suffice.

On the complement of \eqref{eq:ninefull} in the degenerate case, and everywhere in the
other case, weight five occurs only in degree five. Lemma~\ref{lem:weightmoment} now
gives dimension at most \(15-2\cdot5=5\) in the nine frequencies on every fixed
geometric displacement and scalar fibre.

Thus at weights at most three, four, and five we can use the respective upper bounds
and codimensions \((Q^{3/2},0),(Q^2,1),(Q^{5/2},4)\). These strata include the actual
deletions in \eqref{eq:nineactual}.

Allowing the full two scalar dimensions and the multiplier \(Q\) gives
\[
 (\beta,j)=(9/2,0),\qquad(5,1),\qquad(11/2,4).
\]
If only \(t<2\) scalar dimensions occur, the amplitude exponent decreases by \(2-t\),
and the projected codimension drops by at most \(2-t\), by the fibre dimension theorem
and the bounded-degree grid count over the scalar field. All such strata satisfy
\(6\beta-j\le29\).

At weight six with a scalar fibre of dimension at most one we similarly have
\(\beta\le5\) and at least four joint conditions. A two-dimensional scalar fibre
forces \eqref{eq:ninefull} for a dense set of \(U\). At \(U=0\) there are the six
frequency conditions already proved on \(v,\ell\).

Comparing the coefficient of \(U\) also gives \(g_T(h)=0\). Its \(Y\)-component is
\(q(u)\), since \(c=0\). This proper displacement equation is independent of the six
frequency conditions. Hence \((6,7)\) is valid for the full scalar fibre, exactly at
\(6\beta-j=29\).
\end{proof}

\begin{lemm}\label{lem:nine-centre-zero}
At zero first centre coordinate the two true endpoint restrictions give the additional
conditions needed for \(6\beta-j\le29\).
\end{lemm}

\begin{proof}
The endpoint opens now require \(p_Y\ne0\). Summing over \(x\) leaves \(Q^4\) and
\(\sigma b(Z)=-v-Ud_0\). At fixed \(p\) the vector \(d_0\) varies freely with \(u\).
For a nonzero output the fibre in \(Z\) is bounded, as above.

If \(d_0\notin W\), reducing modulo \(W\) fixes \(U\) and imposes at least \(5-e\)
conditions on \(v\), giving \(\beta=5\). If \(d_0\in W\), then \(v\in W\), imposing
\(2(6-e)\) conditions. This suffices for \(\beta=6\) when \(e=2\). At \(e=3,\
d_0\ne0\), the output is the binary square cone in \(W\).

Either the line meets it finitely, giving \(\beta=5\), or \(v\) is proportional to
\(d_0\), giving at least \(3+5\) conditions. For \(d_0=0\), \(v\) belongs to the
two-dimensional image cone and \(j\ge10\).

At zero output with \(d_0\ne0\), \(U\) is fixed and \(v\in k d_0\) gives five
conditions. With \(d_0=v=0\) there are twelve conditions. The point \(Z=0\) contributes at most
respectively \(Q^5,Q^6\). A nonzero common root lies on at most one vector line \(Z=w
z_*\), possible only at \(e=2\).

At \(c(0,z_*)\ne0\) the cubic sum on \(w\ne0\) is \(O(Q^{1/2})\), giving \((11/2,5)\)
or \((13/2,12)\). Otherwise the slopes on \(w,\rho\) at fixed \(U\) are
\[
 \ell(0,z_*)+U D_{(0,0,z_*)}F(h),\qquad
 -2U F(h)-\Lambda(h).
\]
Both must vanish for an inner sum of size \(O(Q^2)\) to exceed \(O(Q)\), by
orthogonality on \(w\ne0,\ \rho\ne0,1\). They fix two independent coordinates of
\(\ell\) since \(p_Y\ne0\). For \(d_0\ne0\) the full term gives \((6,7)\).

For \(d_0=v=0\), finitely many full \(U\)'s contribute at most \(Q^6\) in total, including
the remaining \(U\)'s. A dense set of full \(U\)'s gives both frequency conditions at
\(U=0\), thus \((7,14)\). This finishes the nonopposite scalars.
\end{proof}

\begin{proof}[Proof of Theorem~\ref{thm:nineblock}]
For nonopposite scalars apply
Lemmas~\ref{lem:nine-actual-phase}--\ref{lem:nine-centre-zero}.
For opposite scalars we first evaluate the quadratic correlation
on the entire grid and then estimate the error from the omitted
hyperplanes.

The summand is the product of the two endpoint indicators and
$Q^{-1}\mathbf1_{\Delta_hF=0}-Q^{-2}$. Each omitted hyperplane
contributes $O(B^{n-2}/Q+B^{n-1}/Q^2)$ if the difference
restricts to a nonzero polynomial there. At \(p_Y\ne0\) its \(x\)-quadratic part is
\(p_Y q\).

At \(p_Y=0,\ P\ne0\), the two hyperplanes coincide and the \(x\)-coefficient there has
nonzero linear part \(db_P\) in \(Z\). At \(p=0\) the restriction is \(2b(Z)^{\mathsf
t}u\), which vanishes identically only after \(3+e\ge5\) displacement conditions.

On these shifts \(O(B^{n-1}/Q)\) is enough owing to \(L^{-5}\). Thus the unmasked
quadratic estimate can be used on the original grid.

Let \(r=\rk D_hF\) for a nonzero effective displacement. The two tests for the
complete quadratic and its scalar sum are \(i_0+2r\ge7\) and, for the full even scalar
sum with the extra dual quadratic equation, \(i_0+2r\ge9\), where \(i_0\) is
displacement codimension.

These follow by completing squares as in \S\ref{sec:opposite-scalars}. At \(p_Y\ne0\) one has
\(r\ge6\). At \(p_Y=0,\ P\ne0\), the cross block is \(YAu+db_P(Z)\) and its rank
counts twice in the lower bound on \(r\).

A rank-one cross block requires one of at most two projective directions of \(P\) and
\(Au\) in its image line, giving at least five further conditions on \(u\). All other
such shifts have \(r\ge4\) and already \(i_0\ge1\). At \(p=0,\ u\ne0\) the polar rank
is \(2+\rk(b(Z)^{\mathsf t}u)\).

Rank two thus needs \(i_0\ge3+e\). These bounds cover every rank. Adding vertices
contributes \(Q\) and an annihilating frequency condition for each, as before. The
original two-prime estimate proves the theorem.
\end{proof}

\section{Polar intersections in singular codimension at least four}\label{sec:polar-intersections}

We prove~\eqref{eq:dimension-growth} when $c\ge4$. For a fixed
displacement $h$ outside the vertex we have to count points on
the intersection of the cubic $F(x)=0$ and the quadric
$F(x+h)-F(x)=0$. With eight smooth directions we estimate the
phases directly. With six we slice the intersection at the
larger prime. This gives Theorem~\ref{thm:polarfive} for $c\ge5$.

For $c=4$ the same argument leaves two sets of exceptional
displacements. We obtain the bounds required for each set
in~\eqref{eq:fourrows} and count the displacements in the original
lattice before completing the proof of Theorem~\ref{thm:polarfour}.

\subsection{A smooth restriction of high rank}\label{sec:high}

We next treat cubic hypersurfaces with a singular locus of high
codimension. A general linear section supplies $c+1$ variables in
which the leading cubic is smooth. When $c+1\ge8$, these variables
alone suffice to save four powers of $B$ in the squared estimate.

\begin{theo}\label{thm:highcodim}
Let \(Y\subset\PP^{n-1}_K\) be a geometrically integral cubic hypersurface with
singular codimension \(c\ge7\) and at least ten effective variables. Then
\(N_K(Y,B)\ll_{K,n}B^{n-2}\).
\end{theo}

\begin{lemm}\label{lem:high-smooth-restriction}
Put $m=c+1\ge8$. After a bounded shear one can choose a good
prime at which the incomplete sum is $O(B^{n-m}Q^{m/2})$ for a
cubic phase with leading part a nonzero multiple of $\bar F$,
and $O(B^{n-r}Q^{r/2})$ for a quadratic phase of rank $r$.
\end{lemm}

\begin{proof}
Use \eqref{eq:polyheight} or count the proper intersection already obtained. Put
\(m=c+1=n-1-\dim\Sing(Y_{\overline K})\ge8\). A general \(\PP^{m-1}\) misses the
singular locus since their dimensions add to \(n-2\). Bertini gives a smooth cubic
restriction.

In a coordinate chart of the Grassmannian such a plane is a graph. Its discriminant is
a nonzero polynomial of bounded degree in the graph entries, so those entries can be
chosen from a bounded integer grid.

The corresponding block shear is unimodular and enlarges the archimedean box by a
bounded factor. Preserve this discriminant and the rank \(s\) of the map \(h\mapsto
D_hF\) at \(\mathfrak q\), in residue characteristic \(>3\).

It follows in particular that the affine cone over the reduced singular set has
dimension at most \(n-m\). Choose \(\theta=1/5\).

For any cubic phase with leading part a nonzero multiple of \(\bar F\), sum first in
the \(m\) smooth directions, fixing the remaining coordinates. The leading
cubic is smooth on this block, so~\eqref{eq:smooth-sum} bounds the complete
sum by \(2^m Q^{m/2}\) for every added linear term.

For fixed complementary coordinates the scaled weight has uniformly bounded smooth
seminorms. Packing in the trace-dual lattice in those \(m\) directions gives, for
\(A>km\),
\[
 (B/Q)^m\!\!\sum_{\xi\in(\mathfrak q^{-1}\dd^{-1})^m}
          (1+B^{1/k}\|\xi\|)^{-A}\ll_{K,n,A}1
 \qquad(Q\ge B).
\]
Poisson summation therefore bounds the incomplete sum by \(O(B^{n-m}Q^{m/2})\). For a
quadratic phase of Hessian rank \(r\), a nonsingular \(r\)-by-\(r\) principal
submatrix and the quadratic Gauss sum give \(O(B^{n-r}Q^{r/2})\) in the same fashion.

Existence of the principal submatrix follows by writing the symmetric matrix as
\(THT^{\mathsf t}\) with \(H\) invertible and selecting \(r\) independent rows of
\(T\).
\end{proof}

\begin{proof}[Proof of Theorem~\ref{thm:highcodim}]
Apply Lemma~\ref{lem:high-smooth-restriction} at \(\theta=1/5\).

The identity \(g^2=(1-2/Q)\mathbf1_{\bar F=0}+Q^{-2}\), followed by additive
orthogonality for \(\mathbf1_{\bar F=0}\), gives \(C(0)\ll B^n/Q+B^{n-m}Q^{m/2}\ll
B^n/Q\). By \(s\ge10\), the reduced vertex contribution satisfies
\eqref{eq:difference} at the required scale.

For other \(h\), expand the product of the two centred indicators as
\[
 Q^{-2}\sum_{a,b\in\FF_Q^\times}\psi(a\bar F(x+h)+b\bar F(x)).
\]
When \(a+b\ne0\), the preceding cubic estimate applies uniformly. Its contribution to
the right side of \eqref{eq:difference} is \(O(B^{2n-(4+2m)/5})\).

For \(a+b=0\) the phase is quadratic with Hessian \(\operatorname{Hess}(\bar F)(h)\).
The incidence \(\{(h,z)\mid\operatorname{Hess}(\bar F)(h)z=0\}\) has dimension at most
\(2n-m\).

Indeed every irreducible component of this cone contains the origin, and on
restriction to \(z=h\) the equations become \(2\nabla\bar F(h)=0\). The diagonal
imposes \(n\) linear conditions.

A rank-\(r\) displacement stratum consequently has dimension at most \(n-m+r\) and
contributes \(O(L^{n-m+r})\) short differences. For \(r\ge3\), use the
quadratic estimate and the \(O(Q^{-1})\) total scalar weight. The right side of
\eqref{eq:difference} is
\[
 \ll (B^n/P)L^{r-m}Q^{-1} B^{n-r}Q^{r/2}
 \ll B^{2n-2-(m+r)/5}.
\]
For \(r=1,2\), first sum over the scalar. This gives \(Q^{-1}\mathbf1_{\Delta_h
F=0}-Q^{-2}\), where \(\Delta_h F(x)=F(x+h)-F(x)\). Its nonzero quadratic part cuts
the injective grid of \(x\)-coordinates in \(O(B^{n-1})\) points.

Indeed a nonzero coordinate difference divisible by \(\mathfrak q\) would have norm at
least \(Q\), whereas its norm in the support is \(O_K(B)\). Also \(B^n/Q^2\ll
B^{n-1}/Q\). The resulting contribution is \(O(B^{2n-3-(m-r)/5})\).

All three exponents in the squared estimate are at most \(2n-4\) for \(m\ge8\). Taking
square roots and adding the main term proves the theorem.
\end{proof}

\subsection{Polar intersections in codimension at least five}\label{sec:polarfive}

How can we proceed with only six smooth directions? We use the
two equations $F(x)=F(x+h)=0$ together. Subtracting them gives
a quadratic equation with leading part $D_hF$. We estimate the
resulting intersection of a quadric and a cubic by slicing at
the larger prime, keeping track of the exceptional displacements
and frequencies.

\begin{theo}\label{thm:polarfive}
Let \(Y\subset\PP^{n-1}_K\) be a geometrically integral cubic hypersurface with
singular locus of codimension at least five in \(Y_{\overline K}\). In every dimension
one has \(N_K(Y,B)\ll_{K,n}B^{n-2}\).
\end{theo}

Use Theorem~\ref{thm:dseven} and the lower-dimensional results up to dimension seven.
For \(n\ge10\) use induction within the indicated family. By Theorem~\ref{thm:strong}
we may assume \(H_F<B^{19/25}\). Write \(s_0=n-7\), so the projective singular
dimension is at most \(s_0\).

As in \S\ref{sec:high} choose six directions \(U\) on which \(F\) restricts to a
smooth cubic \(f\), and preserve this at \(\mathfrak q\). Use \(\theta=1/5\). Take
\(\mathfrak q\) of residue degree one over \(\QQ\).

A prime ideal of higher residue degree and norm at most \(2X\) lies over a rational
prime at most \(\sqrt{2X}\), with at most \([K:\QQ]\) prime ideals above each. Their
\(O_K(\sqrt X)\) contribution leaves the dyadic supply of \S\ref{sec:primes} after
excluding the polynomial-norm certificates.

Thus the zero-frequency estimate is applied over a prime field. The smooth restriction
implies the same singular-dimension bound on the reduction.

If a nonzero original shift in \(\mathfrak p^n\) belongs to the reduced vertex, every
coefficient of \(D_hF\) is divisible by \(\mathfrak p\mathfrak q\). Balance an
integral representative of \(F\) with coefficient ideal from the fixed ideal-class
table.

Each coefficient of that derivative has norm \(O_{K,n}(BH_F)=o(PQ)\). Hence \(h\) is a
genuine short vertex vector. Quotient its line by Lemma~\ref{lem:shortquotient}. The
quotient retains the singular codimension, with \(\dim\varnothing=-1\), and has
smaller dimension.

We can thus take all nonzero shifts to have nonzero polar. The diagonal is
\(O(B^n/Q)\) by the smooth six-variable restriction, since \(B^{n-6}Q^3\ll B^n/Q\),
and \(n\theta\ge2\).

For a complete intersection the defining homogeneous forms are a regular sequence of
the expected codimension. At a smooth point its tangent space is the common kernel of
their differentials.

The projective conormal incidence is the closure of the pairs consisting of a smooth
point and a hyperplane containing its tangent space. The dimension of its fibre
measures the dimension of contact with a fixed hyperplane.

\begin{lemm}\label{lem:polar-infinity}
For the five- and six-variable slices with the infinity conditions below the
exceptional hyperplane sections have singular dimension at most one. The locus of
directions giving singular dimension one has codimension at least three.
\end{lemm}

\begin{proof}
Consider an affine \((2,3)\) intersection in \(M=5\) or 6 variables whose highest
forms cut out \(Z\subset\PP^{M-1}\), with the cubic \(f_0\) smooth. Assume \(Z\) is a
complete intersection with at most isolated singularities. It is integral and spans.

Indeed a complete intersection of dimension \(M-3\ge2\) is connected, is
Cohen--Macaulay, and here is regular in codimension one. Its homogeneous ideal is
saturated with generators \(q_0,f_0\), by the complete-intersection resolution.

The projective closure of the affine intersection in \(\PP^M\) is also a complete
intersection. The dimension at infinity ensures the homogenizations have no common factor or component
supported there, and the Cohen--Macaulay property removes embedded components.

For a nonzero linear frequency \(v\), put \(\delta(v)=\dim\Sing(Z\cap V(v))\), with
value \(-1\) for a smooth section. With \(L=x_0,\ H=v,\ G=1\), Katz bounds the
complete sum by \(O(Q^{(M-1+\delta(v))/2})\)
\cite[Theorems~5 and 15, pp.~879--880, 888]{katz}.

Its hypotheses (H1') and (H2) hold by the complete intersection and the proper section
of the spanning integral \(Z\). At zero frequency, after subtracting \(Q^{M-2}\), the
error is \(O(Q^{(M+\dim\Sing Z)/2})\) uniformly in the lower terms,
by Marmon's affine point count \cite[Proposition~3.2, p.~223]{marmon}.

On a smooth complete intersection of degrees two and three, every hyperplane section
has at most isolated singularities.

Otherwise its fixed nonzero covector would give on a projective curve of contact a
nowhere-zero section of the gradient subbundle \(\mathcal O(-1)\oplus\mathcal O(-2)\)
in the trivial covector bundle.

The independent gradients give this subbundle by the conormal sequence, and both
summands have negative degree on the curve. For \(Z\) with isolated singularities, cut
first with a general hyperplane to get a smooth complete intersection.

A two-dimensional singular section of \(Z\) would leave a curve of singularities on
the further section, since restriction cannot increase Jacobian rank. Thus
\(\delta(v)\le1\). The directions with \(\delta(v)\ge0\) have codimension at least one
by Bertini.

The directions with \(\delta(v)=1\) have codimension at least three. The projective
conormal incidence over \(Z_{\rm sm}\) has irreducible closure of dimension \(M-2\).

If the general fibre over its dual image is positive-dimensional, a general tangent
hyperplane has a curve of smooth contact whose closure meets a singular point by the
same negative-degree argument. There are finitely many singular points.

By irreducibility the whole dual image then consists of hyperplanes through one fixed
\(z\). Thus \(z\) lies in every smooth tangent space and \(D_z q_0,D_z f_0\) vanish on
\(Z\). By the homogeneous ideal, \(D_z q_0=0,\ D_z f_0=cq_0\).

Differentiating the latter at \(z\) gives \(2\nabla f_0(z)=c\nabla q_0(z)=0\),
contrary to smoothness of the cubic.

Hence the conormal projection is generically finite, and its positive-dimensional
fibre locus has dimension at most \(M-4\) by the fibre dimension theorem on the proper
exceptional subset. Positive-dimensional contact can only arise there.

These incidences and their projections have bounded complexity.
\end{proof}

\begin{lemm}\label{lem:polar-slice-error}
At \(\theta=1/5\) the centred incomplete slice error in six variables is
\(O(B^{14/5})\) for smooth infinity and \(O(B^3)\) for at most isolated singularities.
In five variables with at most isolated singularities it is \(O(B^{12/5})\), including
the zero-frequency error.
\end{lemm}

\begin{proof}
For the incomplete sum of the indicator minus \(Q^{-2}\), the absolute Poisson weights
of frequencies on a codimension-\(j\) set sum to \(O(L^{-j})\) as in
Proposition~\ref{prop:budget}. The smooth-at-infinity case therefore contributes
\[
 O(Q^{(M-2)/2}+L^{-1}Q^{(M-1)/2}).
\]
At isolated singularities add \(O(L^{-3}Q^{M/2})\), including the zero-frequency
error. This gives \(O(B^{14/5})\) in six smooth variables, \(O(B^3)\) in six variables
with at most isolated singularities, and \(O(B^{12/5})\) in five such variables.
\end{proof}

\begin{lemm}\label{lem:polar-shift-strata}
For a nonzero polar set \(Z_h=V(F,D_hF)\subset\PP^{n-1}\) in the residue field, let
\(\sigma_h=\dim\Sing Z_h\). It is a complete intersection since the smooth restriction
precludes any factorization of \(F\). Write \(A(x)=\operatorname{Hess}F(x)\).

The cone of rank-\(\le r\) displacements has codimension at least \(6-r\) by the
diagonal incidence of \S\ref{sec:high}. The following bounds hold.
\[
 \begin{array}{c|c}
 \text{condition}&\text{displacement codimension}\\ \hline
 \sigma_h\ge s_0+1 &1\\
 \sigma_h\ge s_0+t,\quad t=2,3&t+1\\
 F(h)=0,\quad \rk A(h)\le r,\quad 1\le r\le4&7-r .
 \end{array}
\]
\end{lemm}

\begin{proof}
To prove them, restrict first to \(\PP(U)=\PP^5\). The gradient of \(f\) is finite
since it is base-free and pulls back \(\mathcal O(1)\) to an ample bundle. On
\(f(x)=0\) the rank of its projective differential at Hessian rank \(b\) is \(b-2\).

Euler's identity shows that the affine tangent contains the whole Hessian kernel, and
taking the quotient by the radial image removes one further rank. Thus the locus of
such \(x\)'s has dimension at most \(b-2\).

This holds in characteristic zero by generic separability on each component of a
finite restriction. Preserve these finitely many dimension bounds on the chosen \(U\)
at the good prime by \S\ref{sec:primes}.

Restricting \(A\) to \(U\) can only lower its rank, so the projective dimension
theorem gives the last row.

The polar singularity condition on \(U\) is \(A_f(x)h\in k\nabla f(x)\). At fixed
\(x\) this leaves at most \(6-b\) projective parameters for \(h\). The total incidence
has dimension at most four.

A projective locus of singularities of \(Z_h\) of dimension at least \(s_0+1\) meets
\(\PP(U)\), and restriction preserves the Jacobian dependence. The projective
dimension theorem then gives the first row in the full displacement space.

For \(t\ge2\), the part outside \(\Sing V(F)\) with \(A(h)x\) a nonzero multiple of
\(A(x)x\) has dimension at most \(s_0+1\). Indeed an affine rescaling \(y\) of \(x\)
satisfies \(\nabla F(y)=A(h)y\).

At infinity the closure of this affine set lies in \(\Sing V(F)\), so its
positive-dimensional components have dimension at most \(s_0+1\). The remaining points
lie in \(\PP(\ker A(h))\cap V(F)\). Hence either \(r=\rk A(h)\le5-t\), or \(r=6-t\)
and \(\PP(\ker A(h))\subset V(F)\).

The first possibility has the asserted codimension. For the second use the closed
projective incidence of a vector \((n-r)\)-space inside \(\ker A(h)\) on which \(F\)
vanishes. On \(\PP(U)\) this forces rank at most \(r\) for \(A_f(h)\).

Rank \(<r\) has dimension at most \(r-2\) by the diagonal incidence on \(U\). At rank
\(r\) the entire restricted kernel lies on \(f\). The incidence \(f(x)=0,\ A_f(x)h=0\)
in \(\PP(U)^2\) has dimension at most \((b-2)+(5-b)=3\) by the preceding rank
stratification.

A whole projective kernel has dimension \(5-r\), leaving at most \(r-2\) parameters
for \(h\). Intersecting with \(\PP(U)\) and applying the dimension theorem once more
proves the second row, and also gives \(r\le3\) when \(t=3\).
\end{proof}

\begin{proof}[Proof of Theorem~\ref{thm:polarfive}]
Use Lemmas~\ref{lem:polar-infinity}--\ref{lem:polar-shift-strata}. On each successive
displacement stratum take the indicated number of slice variables.

For \(\sigma_h\le s_0\) use a six-variable restriction with smooth \(Z_h\) section.
For \(\sigma_h=s_0+1\) use six variables with at most isolated singularities, and for
\(\sigma_h=s_0+2\) use five such variables.

In each case Bertini on the smooth loci and intersection with the singular loci give
the stated nonempty open of directions, also requiring a smooth cubic restriction.
Choose a bounded integral graph matrix on that open by the fixed-degree grid argument
of \S\ref{sec:high}.

Holding the other variables fixed in the two affine equations \(F(x)=0,\
F(x+h)-F(x)=0\) leaves these same leading forms. Thus the slice bounds multiply by
\(O(B^{n-M})\), with uniform smooth weights after the bounded shear.

The main terms for the joint indicator and the two single indicators cancel in
\(C(h)\). Each single-indicator error multiplied by \(Q^{-1}\) is \(O(B^{n-6}Q^2)\) by
the smooth cubic restriction. The three joint errors have sizes respectively
\[
 B^{n-16/5},\qquad B^{n-3},\qquad B^{n-13/5}.
\]
Their displacement proportions are \(O(1),O(L^{-1}),O(L^{-3})\), so each fits
\eqref{eq:difference}.

For \(\sigma_h\ge s_0+3\) there are \(O(L^{n-4})\) shifts. At \(b+r\ne0\) use the
smooth highest cubic part on \(U\) as in \S\ref{sec:high}, giving \(O(B^{n-6}Q^3)\)
per shift. For opposite scalars complete the unmasked polar as in
\S\ref{sec:opposite-scalars}.

With \(R=\rk A(h)\) and displacement codimension \(i_0\), the radical frequencies
impose \(n-R\) conditions. At \(\theta=1/5\), \eqref{eq:budget} reduces to
\(i_0+2R\ge7\) for the square-root scalar sum and to \(i_0+2R\ge9\) for a full even
scalar sum, including its extra dual quadratic condition.

The latter requires \(F(h)=0\). For \(R=1,2,3\), use \(i_0\ge6-R\), strengthened to
\(i_0\ge5\) at \(R=2,F(h)=0\) by the last row of the table. The scalar estimates
follow from \eqref{eq:salie} and the nonconstant phase on \(r z=1\), as before. All
contributions satisfy \eqref{eq:difference}.

Theorem~\ref{thm:strong} and Lemma~\ref{lem:shortquotient}
give the same exponent in the initial alternatives.
\end{proof}

\subsection{Every member of the polar pencil}\label{sec:polarfour}

In codimension four a general smooth restriction has only five
variables. We need a condition on a frequency that holds for
every geometric member of the polar pencil. We shall also
encounter two exceptional sets of displacements for which we
count integral vectors before reduction.

Put $n=d+2$, $b=d-4=n-6$, $A(x)=\operatorname{Hess}F(x)$
and $g(x)=\nabla F(x)$.

\begin{theo}\label{thm:polarfour}
Over every fixed number field, a geometrically integral cubic hypersurface with
singular codimension four satisfies \eqref{eq:dimension-growth}, uniformly in its
equation.
\end{theo}

The parameter space of the pencil is the affine line. At a geometric parameter its
strictly henselian trait is the spectrum of the strict henselization of the local
discrete valuation ring. This ring is henselian (a simple residue root lifts uniquely)
and has separably closed residue field.

Specialization compares a stalk at the closed point with the geometric generic stalk.

A punctual sheaf on this line has finite support. For a local inertia representation
on \(W\), the coinvariants are the quotient by the span of \(gw-w\) for inertia
elements \(g\) and \(w\in W\). Both the point of the pencil and the hyperplane
parameter in the next lemma are allowed to be geometric.

\begin{lemm}\label{lem:allfibres}
Let \(X=V(q,f)\subset\PP^M_k\) be a complete intersection of degrees two and three
over \(k=\FF_Q\), with \(M=4,5\) and \(D=M-2\). Let \(z_0=0\) cut it properly and fix
a nontrivial additive character \(\psi\) of \(k\).

For \(v\ne0\) a linear form in the affine coordinates \(y\), suppose every geometric
section \(X_t=X\cap V(v(y)-t z_0)\), \(t\in\bar k\), has dimension \(D-1\) and
singular locus of dimension at most \(a\), where \(a=0,1\). For residue characteristic
sufficiently large in terms of \(M\),
\[
 \left|\sum_{x\in (X\setminus V(z_0))(k)}\psi(v(y)/z_0)\right|
       \ll_M Q^{(D+a)/2}.
\]
\end{lemm}

\begin{lemm}\label{lem:polar-pencil-specialization}
For the incidence family in Lemma~\ref{lem:allfibres}, compact cohomology of the
affine phase equals that of the twisted family. Above \(D+a\) the untwisted proper
direct images are lisse, and the boundary sheaf has a punctual kernel.
\end{lemm}

\begin{proof}
Use the closed incidence \(\pi:\mathcal X\to\Aff^1\) of these sections. It is proper.
Its hyperplane equation in \(X\times\Aff^1\) is a nonzerodivisor on every fibre since
the fibres of the ambient family are Cohen--Macaulay and the cuts are proper.

The fibrewise flatness criterion gives a flat family of complete intersections of
dimension \(D-1\).

The piece of \(\mathcal X\) with \(z_0\ne0\) is the graph of \(v(y)/z_0\) on
\(X\setminus V(z_0)\). Its complement is \(Z\times\Aff^1\), where \(Z=X\cap
V(z_0,v(y))\). On that closed piece \(\pi^*\mathcal L_\psi\) is pulled back from the
affine-line factor.

The compact cohomology of the nontrivial linear phase on \(\Aff^1\) vanishes in all
degrees, by the additive-cover calculation of Lemma~\ref{lem:geomorth}. K\"unneth
therefore gives zero compact cohomology on the closed piece.

Excision gives a Frobenius-equivariant identification of \(H_c^j(\mathcal X_{\bar
k},\pi^*\mathcal L_\psi)\) with \(H_c^j((X\setminus V(z_0))_{\bar k},\mathcal
L_{\psi(v(y)/z_0)})\) in each degree \(j\).

Put \(j_0=D+a\). The specialization theorem used in the proof of Katz's Theorem 13
applies to this proper flat local complete intersection over each strictly henselian
trait at a geometric parameter.

Its fibre dimension is \(D-1\) and the non-smooth locus in the special fibre has
dimension at most \(a\). The specialization in \(R^i\pi_*\QQ_2\) to the geometric
generic stalk is an isomorphism for \(i>j_0\), and an inertia-equivariant surjection
for \(i=j_0\).

Thus the higher sheaves are lisse, and the boundary sheaf in degree \(j_0\) is an
extension of a lisse quotient by a punctual sheaf. See SGA 7 I, Exp.~I, Cor.~4.3 as
applied in \cite[proof of Theorem 13, p.~886]{katz}.

The fibre hypothesis gives this specialization at every geometric \(t\).
The formal proof constructs the specialization maps for these quadratic--cubic
pencils with \(M=4,5\) and \(a\le1\).
\end{proof}

\begin{proof}[Proof of Lemma~\ref{lem:allfibres}]
Apply Lemma~\ref{lem:polar-pencil-specialization} with \(j_0=D+a\).

All stalk ranks are bounded in terms of \(M\) by \cite[Lemma 6]{katz}. With \(\ell=2\)
and residue characteristic greater than \(2\) to this rank bound, the generic sheaves
are tame, including at infinity, by \cite[Lemma 7 and Corollary 8]{katz}.

This test is applied to a torsion-free \(2\)-adic lattice in the untwisted generic
representation. A geometrically lisse sheaf on the affine line tame at infinity is
geometrically constant, by the triviality of its tame geometric fundamental group.

Tensoring it with \(\mathcal L_\psi\) kills its compact cohomology. In degree
\(j_0-1\) the twisted generic representation has no inertia coinvariants at infinity,
so its \(H_c^2\) vanishes by duality on the lisse open and excision at the finitely
many remaining parameters.

A punctual sheaf has compact cohomology only in degree zero. The compact Leray
sequence therefore leaves total degrees at most \(j_0\), as in \cite[Lemma 11 and
Corollary 14]{katz}.

The preceding comparison gives the same cutoff on the original affine phase. Apply the
trace formula, Deligne's weight bound and the uniform Betti bound \cite[Theorem
12]{katzbetti} to that phase, using the closed affine equations in the chart
\(z_0=1\). The resulting bound is \(O_M(Q^{j_0/2})\).
\end{proof}

\begin{lemm}\label{lem:polar-pencil-exception}
With isolated singularities and no vector as in~\eqref{eq:nopencilvertex}, the
frequencies whose pencil has a positive-dimensional singular locus have codimension at
least two.
\end{lemm}

\begin{proof}
Suppose \(X\) and \(Z=X\cap V(z_0)\) have at most isolated singularities. Then \(X\)
is integral, by connectedness of a projective complete intersection and the normality
criterion in dimension \(D\ge2\). Its saturated ideal is \((q,f)\), so it spans.

Every hyperplane cuts properly and has singular dimension at most one. Indeed a
general further hyperplane cuts \(X\) smoothly.

A surface of singularities would restrict to a curve of singularities of a hyperplane
section of this smooth complete intersection, contradicting the negative-degree
gradient bundle argument in \S\ref{sec:polarfive}. For \(M=4\) the section is already
a curve.

If \(X\) is smooth, that same negative-degree argument gives \(a=0\) for every
hyperplane.

For isolated singularities assume also that there is no nonzero vector \(u\) with
\begin{equation}\label{eq:nopencilvertex}
 D_uq=0,\qquad D_uf\in\langle q\rangle .
\end{equation}
The projective conormal of \(X_{\rm sm}\) has irreducible closure of dimension
\(M-1\). Its map to the dual space is generically finite onto its image. Otherwise a
general contact curve on the smooth locus meets a singular point in its closure, by
the negative-degree argument.

All dual hyperplanes would then contain one fixed singular point, by irreducibility
and finiteness of the singular set. Its vector \(u\) would lie in every smooth tangent
space. The ideal \((q,f)\) gives exactly \eqref{eq:nopencilvertex}, a contradiction.

The exceptional positive-dimensional fibres of the proper conormal projection
consequently have image of dimension at most \(M-3\). Every hyperplane with
positive-dimensional singular section belongs to this image.

Projecting the bad hyperplanes \([v:-t]\) to \([v]\) gives a subset of dimension at
most \(M-3\) in \(\PP^{M-1}\). Its affine cone, together with zero, has codimension at
least two. All these degree bounds are uniform by the fixed conormal incidence.

This projection counts a bad member even when its parameter is defined only over an
extension.
\end{proof}

\begin{lemm}\label{lem:polar-pencil-incomplete}
At \(\theta=1/5\), a five-variable smooth slice contributes \(O(B^{9/5})\). With isolated
singularities the corresponding bounds in five and four variables are \(O(B^2)\) and
\(O(B^{7/5})\) under the preceding exclusion.
\end{lemm}

\begin{proof}
At an exceptional nonzero frequency, Lemma~\ref{lem:allfibres} gives
\(O(Q^{(D+1)/2})\), with frequency weight \(O(L^{-2})\). All other frequencies contribute
\(O(Q^{D/2})\). At frequency zero one subtracts \(Q^D\).

For \(M=5\), Proposition~3.2 of \cite{marmon} gives \(O(Q^2)\) for smooth \(Z\) and
\(O(Q^{5/2})\) for isolated singularities of \(Z\). The zero frequency alone has
weight \(O(L^{-5})\).

For \(M=4\), the geometrically integral affine surface has a single top class
\(\QQ_2(-2)\), by duality on its smooth open and excision on the complement of
dimension at most one. The remaining weights are at most three, giving \(O(Q^{3/2})\)
with uniform Betti bound \cite[Theorem 12]{katzbetti}.

For $\theta=1/5$ the bounds for the incomplete sum of the joint
indicator minus its density $Q^{-2}$ on a single good slice are
\[
\begin{array}{c|c|c}
 M & \text{geometric condition} & \text{bound}\\ \hline
 5 & X,Z\text{ smooth} & B^{9/5}\\
 5 & X,Z\text{ at most isolated},\ \eqref{eq:nopencilvertex}\text{ excluded}& B^2\\
 4 & X,Z\text{ at most isolated},\ \eqref{eq:nopencilvertex}\text{ excluded}& B^{7/5}.
\end{array}
\]
\end{proof}

\subsubsection{}

For which displacements can the slice estimate fail? In midpoint
coordinates we can test the singularities separately at infinity
and in the affine chart. For the last two exceptional sets we
shall use the additional restrictions imposed by the height box.

For \(d\le7\) use the dimension bounds already proved. Induct on \(d\) within singular
codimension four. If the vertex vector dimension \(v_0\) is at least \(b\), the
vertex-free base has dimension at most four and the earlier cone estimates apply.

We may take \(v_0\le b-1\), \(H_F<B^{19/25}\), and \(n\ge10\). Include a smooth
five-variable restriction \(f_0\) and the vertex rank among the good-reduction
conditions at the larger prime. The cubic contains no geometric \(\PP^{n-3}\).

On such a space the two normal derivatives would have common zero locus of dimension
at least \(n-5>b\). The same exclusion holds after reduction. For a nonzero polar put
\[
 \begin{aligned}
 Z_h&=V(F,D_hF)\subset\PP^{n-1},\\
 X_h&=V\big(D_hF(y)+F(h)z_0^2/4,\ 
              F(y)+(g(h)\cdot y)z_0^2/4\big)\subset\PP^n .
 \end{aligned}
\]
These are the two midpoint equations for \(F(y-h/2)=F(y+h/2)=0\). At infinity they
give \(Z_h\), a proper complete intersection since \(F\) is geometrically integral.
Consequently the homogenizations form a regular sequence and no component lies in
\(z_0=0\). Their \(z_0\)-derivatives vanish there.

Write \(\sigma_Z,\sigma_A\) for the projective singular dimension at infinity and the
affine singular dimension, respectively, and \(m_h=\max(\sigma_Z,\sigma_A)\).

\subsubsection{}

At infinity the leading forms define the polar intersection
$V(F,D_hF)$. In the affine chart the singularity condition involves
the gradients at both endpoints. In what follows we always take
the geometric dimension of each locus in its own ambient space.

\begin{lemm}\label{lem:four-polar-infinity}
The singular dimension of the polar intersection at infinity can jump by two only on
the low-rank and kernel loci specified below.
\end{lemm}

\begin{proof}
We give the dimension counts at a good prime and over characteristic zero. The Hessian
rank-\(\le r\) locus has affine codimension at least \(5-r\) by the diagonal incidence
in \S\ref{sec:high}. On \(F(h)=0\) this is at least \(6-r\).

Indeed on the smooth restriction in five variables the locus of projective Hessian
rank \(r\) on \(V(f_0)\) has dimension at most \(r-2\), by the finite Gauss
restriction argument of \S\ref{sec:polarfive}. Preserve these dimensions at the prime.

On \(\PP^4\) the incidence \(A_{f_0}(x)h\in k g_{f_0}(x)\), \(f_0(x)=0\), has
dimension at most \((r-2)+(5-r)=3\). Hence \(\sigma_Z\ge b+1\) imposes at least one
condition in \(h\). Both deductions use the projective dimension theorem on
restricting the closed parameter locus to \(\PP^4\).

If \(\sigma_Z\ge b+2\), the proportional nonzero gradients outside \(\Sing Y\)
contribute dimension at most \(b+1\), by rescaling into \(g(y)=A(h)y\) as in
\S\ref{sec:polarfive}. The rest lies in \(Y\cap\PP(\ker A(h))\). Thus \(\rk
A(h)\le2\), or the rank is three and the entire kernel lies on \(Y\).

This imposes at least three conditions. For the latter assertion use the closed
incidence of an \((n-3)\)-space in the vector kernel and the cubic cone. On the smooth
five-variable restriction either the rank is at most two, or the restricted kernel is
also contained in the cubic.

In the rank-three case the incidence \(f_0(x)=0,\ A_{f_0}(x)h=0\) has dimension at
most \((r-2)+(4-r)=2\) using the rank at \(x\), and the whole projective kernel at
\(h\) has dimension one. Thus at most one projective dimension of \(h\)'s survives in
\(\PP^4\).

For \(\sigma_Z\ge b+3\) a rank-two kernel would be a forbidden \(\PP^{n-3}\), so only
rank one is possible.
\end{proof}

\begin{lemm}\label{lem:four-polar-affine}
The singular affine endpoints with proportional gradients obey the same low-rank
alternatives. Rank-one displacements have codimension at least six.
\end{lemm}

\begin{proof}
For the affine singularities use the original endpoints \(x,x+h\). If one is singular,
their locus has dimension at most \(b+1\), or at most \(b\) when \(F(h)\ne0\), since
then \(F(h)+g(h)\cdot x=0\) cuts the singular cone at a nonzero level (reverse \(h\)
for the other endpoint).

At two smooth ends, \(g(x+h)=a g(x)\) with \(a\ne0\). Euler's formula puts both cross
polars at zero, so their line is on the cubic and \(F(h)=0\). If \(a=1\), \(y=x+h/2\)
lies in the affine \(\ker A(h)\cap V(F)\).

For smooth \(h\) of rank three this kernel cannot lie on \(Y\), since together with
\(h\) it would give the forbidden space, by \(F(u+t h)=F(u)\) on the kernel. If
\(a\ne1\), the vector \(w=(a-1)x-h\) satisfies \(F(w)=0,\ g(w)=a g(h)\), by cubic
polarization.

At smooth \(h\) its value recovers \(a\), and the dimension is at most one more than
the largest projective fibre dimension at \([g(h)]\) of the Gauss map on \(Y_{\rm
sm}\).

Each such fibre has dimension at most \(b+1\), since on its projective closure a
nonzero quadratic gradient coordinate vanishes along its boundary in \(\Sing Y\),
cutting a divisor when the dimension is positive.

At singular \(h\) the vector \(w\) is on the singular cone, leaving at most \(b+2\)
dimensions including \(a\). In particular, at rank at least two one has \(\sigma_A\le
b+3\). At smooth \(h\) equality requires rank two. These arguments also cover
proportional endpoints by homogeneity.

Rank-one displacements have affine codimension at least six. Write \(A(h)=c_h l_h^2\).
For distinct image lines the identity \(A(h)h'=A(h')h\) makes both sides zero.

Representatives with \(F(h)\ne0\) from distinct lines are linearly independent, by
pairing them with the \(l_h\)'s and using \(l_h(h)\ne0\). There are therefore at most
\(n\) such lines, with preimages of vector dimension at most \(v_0+1\). For \(F(h)=0\)
one has \(l_h(h)=0\), hence \(g(h)=0\).

Two such rank-one vectors annihilate each other under the same identity, also when
their image lines coincide. The span of any irreducible locus of them lies in the
singular cone. A projective component of dimension \(b\) would fill its \(b\)-plane.

The Hessian image of this vector plane would be a linear space of symmetric matrices
of rank at most one, of dimension at most one. This would give \(v_0\ge b\). Thus the
rank-one locus has projective dimension at most \(b-1\).
\end{proof}

\begin{lemm}\label{lem:four-polar-slices}
For \(m_h\le b,b+1,b+2\), respectively, the required good slice directions can be
chosen with bounded integral entries in dimensions \(5,5,4\).
\end{lemm}

\begin{proof}
For \(m_h\le b,\ b+1,\ b+2\) take \(M=5,5,4\), respectively, treating each new upper
bound on its successive stratum. For the last two assume \(F(h)\ne0\) or \(g(h)\ne0\).

A general direction \(U\) and offset \(z\) cut out a smooth projective closure and
smooth infinity in the first case and at most isolated singularities in each in the
other two.

Indeed the projective codimension of both cuts is \(n-M\), and general sections meet
the smooth loci transversely by Bertini. Also require a smooth cubic \(F|_U\) and
\(D_hF|_U\ne0\).

For the last two rows, the absence of \eqref{eq:nopencilvertex} is a nonempty open
condition on \((U,z)\), by the full rank of the coefficient map on \((u,\lambda)\)
giving \(D_u q,D_u f-\lambda q\). To check nonemptiness set \(z=0\) in midpoint
coordinates and write \(u=(u',e)\).

At infinity \(D_{u'}F|_U=\lambda D_hF|_U\) and \(D_{u'}(D_hF|_U)=0\). Differentiating
the first identity at \(u'\) gives \(2\nabla(F|_U)(u')=0\), hence \(u'=0\) and then
\(\lambda=0\).

The \(z_0^2\) term of one of the two equations forces \(e=0\) since either
\(F(h)\ne0\) or the general \(U\) has \(g(h)|_U\ne0\). The nonempty opens intersect in
the irreducible space of slices.

Choose the direction in an original coordinate graph chart by a bounded integral
matrix. A nonzero coefficient, as a polynomial in the offsets, of one fixed-degree
open-condition test suffices for this choice. Infinity is then proper on every offset.

A translation by \(h/2\) only translates the offset parameter at the residue field and
the bounded shear preserves the original box up to constants. There are
\(O(B^{n-M-1})\) bad offsets by injectivity and the grid bound.

Each has \(O(B^{M-2})\) points by dimension, and the density term contributes
\(O(B^M/Q^2)\). In the first row all offsets have smooth infinity.

On a bad offset the nonzero-frequency estimate of \S\ref{sec:polarfive} with \(M=5\)
gives \(O(Q^{3/2}+L^{-1}Q^2)\), with zero-frequency error \(O(L^{-5}Q^2)\). This extra
saving is needed in the first row.
\end{proof}

\begin{lemm}\label{lem:four-polar-curve-geometry}
In the rank-at-least-two case \(m_h\le b+3\), \(\sigma_Z\le b+2\), a three-variable
slice has a reduced curve with nonlinear components for general offset.
\end{lemm}

\begin{proof}
For rank at least two with \(m_h\le b+3\), \(\sigma_Z\le b+2\), an additional estimate
uses \(M=3\). The two complete intersections \(X_h,Z_h\) are generically reduced by
these inequalities and hence reduced.

Each component of \(X_h\) has degree at least two, since no component lies wholly at
infinity and a linear component would meet \(z_0=0\) in a forbidden \(\PP^{n-3}\subset
V(F)\).

General successive sections are integral on each original geometric component down to
curves, with degree preserved, and have a smooth finite section at infinity. Thus a
good affine slice is a reduced curve of degree six with no line component. The bad
offsets can also be bounded directly.

For each of the finitely many directions \(v\) at transverse infinity, comparing
coefficients in \(F(x+tv)\) and \(F(x+h+tv)\) gives two affine-linear conditions on
\(x\).

Their linear parts on the three slice coordinates are the gradients of \(F\) and
\(D_hF\) at \(v\), which are independent by transversality. This leaves one candidate
line per offset. Their union over the offsets is an affine subspace of codimension two
in the original space.

If \(F\) vanished on that space, its space of directions would give the forbidden
\(\PP^{n-3}\). An affine-linear section over the offsets through a point where
\(F\ne0\) therefore gives a nonzero polynomial of degree at most three that vanishes
at every offset containing a line of this direction.
\end{proof}

\begin{lemm}\label{lem:four-polar-curve-sum}
The good curve offsets have square-root cancellation outside a frequency set of
codimension two, with the intermediate estimate on a divisor.
\end{lemm}

\begin{proof}
A frequency constant on a component annihilates the directions in its affine span, at
least two independent conditions. Such frequencies, including zero, contribute \(O(Q)\). At
the others a nonconstant linear function on the normalization has a pole of order at
most six.

The trace formula gives \(O(Q^{1/2})\) by the curve argument of
Lemma~\ref{lem:topphase}. This includes the intersections of conjugate components. The
good-slice error is \(O(Q^{1/2}+L^{-2}Q)\). The formal proof obtains the same error
by squaring the curve sum.

A positive-dimensional fibre of the difference map \((x,y)\mapsto x-y\) translates a
component onto a component.

A nonzero translation stabilizing a component would put a line on the curve, since the
defining equations have degree less than the characteristic and vanish on an entire
translation orbit. Thus there are boundedly many exceptional differences, contributing
\(O(Q)\) to the squared sum.

On their complement the difference map has finite fibres. Lemma~\ref{lem:topphase} on
pairs gives \(O(Q^{3/2})\) off a frequency set of codimension two when the pair space
has dimension two, and ordinary point counting suffices in smaller dimension.

The same lemma on the curve gives \(O(Q^{1/2})\) for the original sum off a set of
codimension one. The intermediate term \(L^{-1}Q^{3/4}\) is the geometric mean of
\(Q^{1/2}\) and \(L^{-2}Q\). On the bad offsets use the same \(O(B^{M-2})\) bound with
fixed proper infinity.

At rank one use the grid bound \(O(B^{n-2})\) directly.
\end{proof}

The two single-indicator errors after centring contribute \(O(B^{n-5}Q^{3/2})\) by the
smooth five-variable restriction. The three density terms cancel against the joint
main term with the same weight. Altogether the five successive per-shift bounds and
required proportions are
\begin{equation}\label{eq:fourrows}
\begin{array}{c|cc}
 & |C(h)|\ll & \text{required proportion}\\ \hline
 m_h\le b,\ \rk A(h)\ge2 &B^{n-16/5}&1\\
 m_h=b+1,\ h\notin\{g=0\},\ \rk A(h)\ge2 &B^{n-3}&L^{-1}\\
 m_h=b+2,\ h\notin\{g=0\},\ \rk A(h)\ge2 &B^{n-13/5}&L^{-3}\\
 \text{remaining ranks at least two} &B^{n-11/5}&L^{-5}\\
 \rk A(h)=1&B^{n-2}&L^{-6}.
\end{array}
\end{equation}
Here \(g(h)=0\) implies \(F(h)=0\). The second row lies on the first exceptional polar
locus or on \(Y\). In the third row the polar exceptional set already has codimension
three, and singular displacements have codimension at least five.

\subsection{Exceptional displacements in the original lattice}\label{sec:exceptional-displacements}

In order to apply~\eqref{eq:fourrows}, it remains to count the
smooth displacements which reduce into the following two sets
\[
 T=\{[h]\in Y\mid \dim\Sing X_h\ge b+2\},\qquad
 R=\{[h]\in Y\mid \rk A(h)\le2\}.
\]
For \(T\) use the closed incidence of the two equations and their Jacobian minors,
also on zero polars. It is projective in the point variables. Rescaling \(h\) rescales
affine midpoint coordinates and preserves the dimension condition. Thus \(T,R\) are
closed and have bounded degree.

\begin{lemm}\label{lem:four-polar-tangent-image}
In characteristic zero the largest Gauss fibres involved in the exceptional set \(T\)
have a parameter image of dimension at most two, and its relevant components are
nonlinear.
\end{lemm}

\begin{proof}
Work in characteristic zero. A geometrically integral cubic with singular dimension
\(b'\ge0\) whose generic Gauss fibre has the maximal dimension \(b'+1\) has at least
\(b'+1\) vector vertex directions.

Indeed in the closure of a general fibre component the common gradient is its fixed
normal times a quadratic section. Its zero divisor contains an entire maximal singular
component \(C\) of dimension \(b'\). The whole fibre lies in the tangent hyperplane.

Since there are finitely many choices for \(C\), one of them lies in the tangent
hyperplane on a dense set of smooth points. Each of its vectors \(u\) satisfies \(D_u
F=0\) on \(Y\), and hence identically by degree. The asserted bound follows by taking
its span.

Here \(v_0\le b-1\). The values \(\Gamma\) with largest Gauss fibre dimension \(b+1\)
therefore have non-dense inverse image in \(Y\). The fibre dimension theorem gives
\(\dim\Gamma\le(d-1)-(b+1)=2\).

Outside the polar exceptional set and original singularities, the affine endpoint
calculation puts \(T\) in the union of this inverse image and \(F(h)=0,\ \rk
A(h)\le4\).

The latter set has codimension at least two in affine space, and Gauss differential of
rank at most two on its smooth cubic points. It follows that \(\dim T\le d-1\), and
each component \(W\) of dimension \(d-1\) has Gauss image under \(Y\) of dimension at
most two.

No such component is linear, by the excluded \(\PP^{n-3}\).
\end{proof}

\begin{lemm}\label{lem:midpoint-degree}
Every component $W$ of $T$ of dimension $d-1$ has degree three.
\end{lemm}
\begin{proof}
By Lemma~\ref{lem:four-polar-tangent-image} the affine gradient
image of the cone over $W$ has dimension at most three. We claim
that for some component $Z$ of $\Sing Y$ of dimension $b$, all
the polars $D_vF$, $[v]\in Z$, vanish on $W$. Otherwise a general
point of $W$ is smooth on $Y$ and its tangent hyperplane contains
none of these components. The projective Gauss fibre through this
point has dimension at most $b$. Indeed, in dimension $b+1$ the
zero divisor of the gradient would contain a whole such component,
as in the preceding proof. The fibre of a fixed nonzero affine
gradient has the same dimension bound, since the scale is determined
up to sign. This gives $n-2\le3+b=n-3$, a contradiction.

The vector span of $Z$ has dimension at least $b+1$, whereas
the vertex has dimension at most $b-1$. Hence two independent
quadrics vanish on $W$. If $W$ lies in a hyperplane, it is the
whole section, since a reducible cubic section would contain a
forbidden $\PP^{n-3}$. Otherwise the quadrics have no common
factor, for a common linear factor would force $W$ into a
hyperplane. Their intersection has degree four, and a spanning
variety of codimension two has degree at least three. Equality
with four would make the complete intersection generically
reduced with unique component $W$. A complete intersection has
no embedded primes, hence its ideal is the ideal of $W$.
This would express $F$ as a sum of two linear multiples of the
quadrics, making it reducible or zero on the hyperplane of one
multiplier. This is impossible.
\end{proof}

\begin{lemm}\label{lem:four-polar-cubic-components}
A cubic top component \(W\) of \(T\) is counted by \(D_7\) in dimension eight, and by
lower-base cone estimates in arbitrary dimension.
\end{lemm}

\begin{proof}
In dimension eight, \(D_7\) counts every cubic \(W\) directly. In all dimensions one
can instead use just low-base cones. A spanning cubic \(W\) has codimension two and
minimal degree.

Its scroll has at most three positive blocks, so its vertex-free base has dimension at
most three \cite[Theorem 0.1]{eghp}. The bounded projection in
Theorem~\ref{thm:bounded-projection} is injective on its vertex and the image is
invariant under that vertex, since the centre misses \(W\).

Otherwise \(W\) is the whole cubic section in its spanning hyperplane. Its Gauss image
there has dimension at most two by restriction of the normal at a general point. Its
singular dimension \(b'\le b+1\), since cutting by the remaining normal derivative
gives original singularities.

The bound on each Gauss fibre gives \(b'\ge b\). If \(b'=b\), the preceding
maximal-fibre argument gives base dimension at most two. If \(b'=b+1=\dim W-2\), the
span arguments at the start of \S\ref{sec:dseven} apply in this dimension.

More explicitly, a spanning singular component has degree four and gives a base of
dimension at most four. A component spanning a hyperplane is excluded by the
ternary-cubic argument.

On a quadric component in a space of ambient codimension two the completed-square
chart in \S\ref{sec:dseven} has \(R_0\ge3\) nondegenerate variables and one normal
parameter. Any effective radical coefficient would give graph Hessian rank at least
\(R_0\).

Without such a coefficient the tangent restriction at fixed normal parameter has rank
at least \(R_0-2\), so \(R_0\le4\), leaving at most six essential variables. On a
linear component of ambient codimension three the independent normal outputs are
ternary quadrics.

Four or more have no common factor and their projective image has dimension two, since
a general line maps with degree at most two onto its image, whereas a spanning curve
would have degree at least three.

Solving for one coefficient variable gives graph Hessian cross rank two and total rank
at least four. Thus at most three outputs survive, again leaving at most six
variables. These are all possible spans. The bounds \(C_1,\ldots,C_4\) apply in the
original height after bounded projection.
\end{proof}

\begin{lemm}\label{lem:four-polar-t-count}
In the original shift grid, \(T\) contributes \(O_{K,n}(L^{n-3})\)
displacements.
\end{lemm}

\begin{proof}
By Lemmas~\ref{lem:midpoint-degree} and
\ref{lem:four-polar-cubic-components} the top components defined
over $K$ have the exact exponent $d-1$. Other components and
intersections with distinct conjugates have dimension at most $d-2$.

Balance a generator of \(\mathfrak p\) times a fixed inverse ideal-class
representative. Dividing the displacement by that generator gives an integral vector
of relative width \(O_K(L)\) in a fixed ideal.

Each projective direction of height \(D_0\ll L\) gives \(O_K(1+L/D_0)\) vectors by its
balanced rank-one lattice. Dyadic summation and the grid bound on lower-dimensional
pieces give \(O_{K,n}(L^{d-1})=O(L^{n-3})\) original shifts in \(T\).
\end{proof}

\subsubsection{}\label{note:ranktwo-displacement}

How many integral displacements of rank two can lie in one tangent hyperplane? At a smooth
point of rank two the Gauss differential vanishes. Its hyperplane section has a vertex
whose short integral vectors can be counted before reduction.

\begin{lemm}\label{lem:four-polar-r-count}
The original rank-two set \(R\), together with the singular displacements occurring in
it, contributes \(O_{K,n}(L^{n-5})\), unless the original counting problem is already
settled by two short directions.
\end{lemm}

\begin{proof}
At a smooth point \(h\) of the cubic with \(\rk A(h)\le2\), the rank is two. Indeed
\(A(h)h=2g(h)\ne0\) and \(h^{\mathsf t}A(h)h=0\), so the image of \(h\) in the
nondegenerate quotient is a nonzero isotropic vector.

The tangent hyperplane \(H=h^\perp\) for \(A(h)\) is the preimage of its isotropic
line in the binary quotient. Thus \(A(h)|_{H\times H}=0\). By symmetry of the cubic
polarization, \(D_hF|_H=0\), so \(h\) belongs to the vector vertex \(E\) of \(F|_H\).

On the smooth rank-two locus the Gauss differential has rank zero. In characteristic
zero the Gauss map is therefore constant on each geometric irreducible component of
this locus, and the number of components is bounded by the degree bounds for the
Hessian minors.

For rational smooth shifts we keep the actual tangent hyperplanes defined over \(K\).
Their section vertices cover all such shifts. Singular shifts in the rescaled integral
box of width \(O_K(L)\) already contribute \(O_{K,n}(L^{n-5})\) by the grid bound.

For each section vertex \(E\), consider the span of its integral vectors of width
\(O_K(L)\). If its dimension is at most two, the lattice bound gives \(O_{K,n}(L^2)\)
vectors. Otherwise \(\dim E\ge3\) and the plane of its first two minima has
\(P_1,P_2\ll_{K,n}L\).

As $L=B^{1/5}$ we have
\[
        P_1P_2\ll B^{2/5},\qquad P_1^{1/2}P_2\ll B^{3/10},
                  \qquad P_2\ll B^{1/5}.
\]
These are the three bounds~\eqref{eq:twodirections} with
$\tau=1/100$. The polynomial coefficient bound and the exclusion
of short vertex vectors allow us to apply the last assertion in
the proof of Lemma~\ref{lem:twoshort}.

If this alternative occurs the desired bound is proved. Otherwise summing over the
bounded set of tangent hyperplanes and the singular shifts gives \(O_{K,n}(L^{n-5})\)
for \(R\).
\end{proof}

\begin{proof}[Proof of Theorem~\ref{thm:polarfour}]
Use the local rows~\eqref{eq:fourrows} and Lemmas~\ref{lem:four-polar-t-count}
and~\ref{lem:four-polar-r-count} in the original shift box.

First choose \(\mathfrak p\), which fixes the original shift box. For each nonzero
shift where a characteristic-zero exclusion \(F(h)\ne0,\ \rk A(h)>2,\ [h]\notin T\)
holds, preserve each true exclusion by a nonzero integral certificate.

For the last condition use the projective incidence defining \(T\), or the finite
locally closed description in \S\ref{sec:primes}.

In a fixed chart its defining polynomials in the original coefficients and \(h\) have
bounded degrees and integer coefficients, by elimination in this fixed universal
family. Equalities persist and the product of the needed nonzero values has norm
\(B^{O_{K,n}(1)}\).

Thus each shift fails at only \(O_{K,n}(1)\) primes of norm comparable to \(Q\). As in
\S\ref{sec:polarfive}, primes of residue degree greater than one contribute only
\(O_K(\sqrt Q)\) candidates.

After imposing the global good-reduction conditions there are still \(\gg_K Q/\log Q\)
degree-one primes. Averaging over these gives a single \(\mathfrak q\) with prime
residue field for the zero-frequency estimate and with \(O(L^n\log Q/Q)\) failures.

All its nonzero shifts have nonzero reduced polar unless there is a true short vertex,
by the divisibility and bound \(BH_F=o(PQ)\) of \S\ref{sec:polarfive}. Such a vertex
gives the lower-dimensional case of the same family by Lemma~\ref{lem:shortquotient}.

The failed shifts number $O(L^n\log Q/Q)\ll L^{n-5}$, since
$Q\asymp L^6$. At reduced rank at least two assign each of
them to the appropriate one of the first four rows of
\eqref{eq:fourrows}. The per-shift estimates are over the
residue field and need no characteristic-zero test. Even the
smallest of the four allowances is $L^{n-5}$. At reduced rank
one use the codimension six proved in
Lemma~\ref{lem:four-polar-affine} and the injective shift grid,
giving $O(L^{n-6})$ such shifts in all. Each contributes $O(B^{n-2})$
by proper intersection.

Among passing shifts the two exceptional sets on the smooth
cubic pull back to $T$ and $R$. Apply
Lemmas~\ref{lem:four-polar-t-count} and~\ref{lem:four-polar-r-count}.
The other codimensions follow from the good-prime geometry.
Multiplication of the two columns of~\eqref{eq:fourrows} gives
$O(B^{n-16/5})$ in every row. Finally
$C(0)\ll B^n/Q+B^{n-5}Q^{5/2}\ll B^n/Q$ and
$L^{-n}C(0)\ll B^{n-16/5}$ for $n\ge10$. Substitution
in~\eqref{eq:difference} proves the theorem.
\end{proof}

\begin{rema}\label{rem:polar-four-constants}
The coefficient in the five-row sum~\eqref{eq:fourrows} is the sum of the five
products of a shift-count coefficient and a per-shift coefficient. Its prime-selection
factor comes from the common certificate count in the proof of
Theorem~\ref{thm:polarfour}.

The good-slice degrees, the specialization ranks in Lemma~\ref{lem:allfibres} and the
norm threshold in Remark~\ref{rem:prime-constant} account for the unevaluated factors.
These depend only on \(K,n\).

Marmon's zero-frequency estimate holds over finite fields. At the
common prime of residue degree one, the formal proof obtains its
prime-field case by comparing the proper fibres and applying \(2\)-adic
duality and weights. The singular dimension used there is the one at
infinity, as in the bound above.
\end{rema}

\section{Systems of quadrics in four normal variables}\label{sec:normal-systems}

We begin the case $c=3$, $j=4$ of Table~\ref{tab:spans}.
A linear singular component of maximal dimension gives quadrics
in four normal variables. We prove Theorem~\ref{thm:geomsix}
when six such quadrics are independent, allowing the singular
five-space to have conjugates. We then prove
Theorem~\ref{thm:fourfinite} for a finite or empty projective
base with a variable number of independent quadrics.

The distinction between the projective base and the fibres of
the affine map is important here. Even when the base is finite,
a nonzero fibre can have positive dimension. We shall keep the
frequency conditions at both endpoints of a displacement.

\subsection{The six quadrics of a base-point-free system}\label{sec:four}

Suppose that a five-space is contained in the singular locus of
an eightfold. In coordinates adapted to this space the six
tangential derivatives of $F$ are quadrics in the four normal
variables. We first treat the case where these quadrics have no
common projective zero.

\subsubsection{}

Write $F=a\cdot H(t)+G(t)$, where $t$ denotes the coordinates
on the quotient by the singular vector space. Choose a basis
$H_1,\ldots,H_f$ of the span of the quadrics. Their projective
base scheme is
\[
 \operatorname{Proj}\bigl(\kkbar[t_1,\ldots,t_4]/(H_1,\ldots,H_f)\bigr).
\]

The reduced base is the closed set of common zeros with its reduced scheme structure.
On its complement the rational map sends \([t]\) to \([H_1(t):\cdots:H_f(t)]\). The
affine level over \(u\) is the solution set of \(H(t)=u\).

A positive-dimensional level can occur even when the projective base is finite.

\begin{prop}\label{prop:basefree}
Let \(Y\subset\PP^9_K\) be a geometrically integral cubic eightfold singular along a
geometric five-space. If its six normal quadrics are independent and have no common
projective zero, then \(N_K(Y,B)\ll_K B^8\).
\end{prop}

The underlying singular locus is precisely the given five-space \(S\). Indeed in
coordinates \((a,t)\) adapted to it all six derivatives in the \(a\) directions are
\(H_i(t)\). Thus singularity forces \(t=0\), and all derivatives vanish there.
Uniqueness descends \(S\) to \(K\).

A vertex direction \((c,p)\) must satisfy \(D_pH=0\). Evaluation at \(p\) gives
\(2H(p)=0\), hence \(p=0\), and independence of the \(H_i\) gives \(c=0\). Thus
\(s=n=10\).

Existence of this presentation over the algebraic closure is a constructible condition
on the original cubic. In the Grassmannian incidence for \(S\), the vanishing of the
first derivatives on \(S\) gives equations. In each coordinate chart independence of
the six normal quadrics is a rank condition.

The presence of a base point is the projection of a closed projective incidence in the
normal directions. Section~\ref{sec:primes} supplies a good \(\mathfrak q\) of
sufficiently large residue characteristic. Uniqueness of \(S\) in the good fibre again
gives a five-space over the residue field.

Make a linear change \emph{over that field} to write
\[
 F(a,t)=a\cdot H(t)+G(t),\qquad a\in\FF_Q^6,\quad t\in\FF_Q^4 .
\]
All codimensions below are geometric. The final grid count takes place after the
inverse change on displacements and the dual change on frequencies. Take
\(\theta=1/5\). By Proposition~\ref{prop:budget} each bound \(Q^\beta\) on a set of
joint codimension \(j\) suffices if
\begin{equation}\label{eq:eightbudget}
 6\beta-j\le34.
\end{equation}

\begin{lemm}\label{lem:six-finite-fibres}
For this base-point-free system every affine fibre of \(H\) has at most sixteen
points, and \(\dim\{x:\rk dH_x=g\}\le g\).
\end{lemm}

\begin{proof}
The affine map \(H\) is finite onto its image. The ring generated by the normal
coordinates is finite over the subalgebra generated by the \(H_i\), by reduction in
degree modulo their ideal, whose only geometric zero is the origin. Each fibre has at
most \(16\) geometric points.

Indeed four general linear combinations of the six quadrics have no common projective
zero, by successive proper intersections on \(\PP^3\). Their four inhomogeneous level
equations have no point at infinity and B\'ezout bounds their intersection length by
\(2^4\).

Over the algebraic closure the incidence \(dH_x(u)=0\) has dimension at most four. For
fixed \(x+u\), the identity
\[
 H(x+u)-H(x-u)=2dH_x(u)
\]
puts \(x-u\) in a finite fibre of \(H\). The two endpoints determine \(x,u\), so the
projection to \(x+u\) has finite fibres. Over \(x\) of differential rank \(g\) the
incidence has fibres of dimension \(4-g\). It follows that the rank-\(g\) locus has
dimension at most \(g\).

This argument applies directly in the odd characteristic of the good fibre.
\end{proof}

\begin{lemm}\label{lem:six-free-nonop}
In the preceding presentation the diagonal is \(O(B^{10}/Q)\). At \(r+b\ne0\) the
two rows \((5,0),(6,2)\) suffice.
\end{lemm}

\begin{proof}
For a single phase \(\psi(rF+\lambda)\), where \(r\ne0\) and \(\lambda\) is linear,
summing over \(a\) leaves one prescribed value of \(H(t)\). The complete sum is
\(O(Q^6)\). Here and below \(\psi\) is a fixed nontrivial additive character.

The absolute Poisson weights of a scaled smooth function sum to \(O_K(1)\), by the
packing estimate of \S\ref{sec:primes}. Consequently
\[
 C(0)\ll B^{10}/Q+Q^6\ll B^{10}/Q .
\]
This suffices for every displacement in the reduced vertex. For the other \(h=(c,p)\) expand the
centred product using two scalars \(r,b\ne0\), including \(Q^{-2}\).

Denote the actual linear frequency by \((v,\ell)\in(\FF_Q^6)^*\oplus(\FF_Q^4)^*\),
using the coordinate pairing to identify \(v\) with an output vector. If
\(\sigma=r+b\ne0\), summing over \(a\) gives \(Q^4\) after normalization and imposes
\[
 bH(t)+rH(t+p)=-v .
\]
At each fixed \((p,v,b,r)\), completing the quadratic output rewrites this condition
as \(\sigma H(t+\rho p)=-v-\sigma\rho(1-\rho)H(p)\), with \(\rho=r/\sigma\). Its
fibres in \(t\) are finite. The entire incidence over \((p,v)\) has dimension ten,
since \(p,t,b,r\) determine \(v\).

Its fibres in \((t,b,r)\) have dimension at most two. Those of dimension two occur on
a constructible locus of dimension at most eight in the ten-dimensional space of
\((p,v)\). The equations have bounded degree, so the fibre-dimension strata have
bounded complexity.

The projection from original displacement and dual frequency to \((p,v)\) is a linear
surjection and preserves this codimension. Counting points of the scalar-and-centre
fibres gives \(O(Q^5)\) on fibres of dimension at most one and \(O(Q^6)\) in
codimension at least two on the remaining fibres.

Both rows satisfy \eqref{eq:eightbudget} and include the zero output levels.
\end{proof}

\begin{lemm}\label{lem:six-free-rank}
If \(R=\rk A(h)\) with \(A(h)=\operatorname{Hess}F(h)\), the displacement locus has
dimension at most \(R+2\).
\end{lemm}

\begin{proof}
In the original ten displacement coordinates put \(A(h)=\operatorname{Hess}F(h)\). The
linear map \((h,u)\mapsto(h+u,h-u)\) identifies the incidence \(A(h)u=0\) with the
equal-gradient incidence, since
\[
 \nabla F(h+u)-\nabla F(h-u)=2A(h)u .
\]
In an adapted normal frame write the two endpoints as \((a,x),(a',y)\). Equality of
the free derivatives gives \(H(x)=H(y)\). For fixed \(x\) there are finitely many
\(y\), so the pairs \((x,y)\) with \(\rk dH_x=g\) have dimension at most \(g\).

For a fixed pair the remaining gradient equations take the affine linear form
\[
 (dH_x)^{\mathsf t}a-(dH_y)^{\mathsf t}a'=\nabla G(y)-\nabla G(x).
\]
The coefficient matrix has rank at least \(g\), so each nonempty fibre has dimension
at most \(12-g\). The equal-gradient incidence thus has dimension at most twelve. Over
a rank-\(R\) displacement the Hessian kernel has dimension \(10-R\).

Consequently the rank-\(R\) displacement locus has dimension at most \(R+2\).
\end{proof}

\begin{proof}[Proof of Proposition~\ref{prop:basefree}]
Lemma~\ref{lem:six-free-nonop} controls the diagonal and the terms
with $b+r\ne0$. For opposite scalars apply the rank bound of
Lemma~\ref{lem:six-free-rank}.

Use midpoint coordinates \(X=x_{\rm orig}+h/2\), where \(x_{\rm orig}\) is the
original point variable. Homogeneity and polarization give
\begin{equation}\label{eq:midphase}
 F(X+h/2)-F(X-h/2)=\tfrac12 X^{\mathsf t} A(h) X+F(h)/4 .
\end{equation}
At a nonvertex displacement \(R=\rk A(h)\ge1\) since \(D_hF\) is the homogeneous
quadratic with Hessian \(A(h)\). Summing on the radical forces the original frequency
\(\Lambda\) to lie in \(\operatorname{im} A(h)\), identifying the symmetric matrix
with a map to the dual.

The frequency condition and the displacement bound give
\[
 j\ge (8-R)_++10-R,\qquad (8-R)_+=\max(8-R,0).
\]
These are bounded-complexity strata by the minor charts of \(A(h)\).

Completing the square on the rank-\(R\) quotient and including \(Q^{-2}\) leaves a
factor of absolute value \(Q^{10-R/2-2}\) times a scalar sum of the form
\(\sum_{r\ne0}\chi(r)^R\psi(Ar+D/r)\), where \(A=F(h)/4\) and \(D\) is the completed
dual value.

The midpoint's frequency translation is a factor of modulus one.

Use~\eqref{eq:salie} at odd rank.

At \(R=1\) we get \((\beta,j)=(8,16)\), so \(6\beta-j=32\). For \(2\le R\le10\) we
bound the scalar sum by \(Q\), including the zero dual value. This gives
\(\beta=9-R/2\) and
\[
 6\beta-j\le44-2R-(8-R)_+\le34.
\]
Thus all ranks satisfy \eqref{eq:eightbudget}. Together with the two nonopposite rows
and the diagonal estimate, Proposition~\ref{prop:budget} and \eqref{eq:difference}
prove \(N_K(Y,B)\ll_K B^8\).
\end{proof}

\subsection{A finite base and the frequencies at the two endpoints}\label{sec:finiteinc}

If the projective base is finite, an affine fibre of $H$ may
contain a curve. What replaces the bound of sixteen points?
On the open set where both endpoint values are nonzero, the map
in~\eqref{eq:twoendpoints} recovers the centre and the two additive
scalars. Thus a large fibre imposes extra conditions on the
frequencies for which the sum can attain its full size.

\begin{theo}\label{thm:finiteinc}
Let \(Y\) be a geometrically integral cubic in \(\PP^9_K\) singular along a \(K\)-linear
five-space. In adapted coordinates write \(F(a,t)=a\cdot H(t)+G(t)\), with \(a\) of
length six and \(t\) of length four.

Assume the six quadrics are independent, their common geometric projective zero locus
is finite or empty, and \(H:\Aff^4\to\Aff^6\) is generically finite onto its image.
Then \(N_K(Y,B)\ll_K B^8\), uniformly in the coefficients and the five-space.

If the effective quotient of an \(n\)-variable cubic has this presentation over \(K\),
one likewise has \(O_{K,n}(B^{n-2})\) for every vertex dimension.
\end{theo}

\begin{lemm}\label{lem:six-plane-prime}
Under the hypotheses of Theorem~\ref{thm:finiteinc} the effective rank is ten. The
given rational five-space can be recognized at one good prime with its independence,
base and generic-rank conditions preserved.
\end{lemm}

\begin{proof}
The differential of \(H\) has generic rank four in characteristic zero. In particular
it has no common radical direction. A vertex would first give such a direction in
\(t\), and then a linear dependence of the six quadrics. We first work in the ten
effective coordinates.

We detail the choice of a prime because the given \(K\)-plane need not be unique.
There are finitely many geometric singular five-spaces. Indeed any other one projects
in the \(t\)-space onto a line \(k p\) over a projective base point, since tangential
derivatives give \(H(t)=0\).

On the slice \(t=p\) its \(a\)'s must lie in \(dH_p^{\mathsf t}a=-\nabla G(p)\). Since
\(dH_p\ne0\), the solution space has dimension at most five. A second five-space
projecting onto \(k p\) has a five-dimensional affine slice there, so equality
determines that slice and hence the whole space.

The finite projective base gives only boundedly many choices.

In the fixed Grassmann charts write the gradient restrictions defining singular
five-spaces. The resulting finite geometric fibres give polynomial height bounds for
the coordinates of the given rational plane in a normalized chart.

One way to see the uniformity is to stratify the locus of zero-dimensional affine
fibres of these fixed polynomial equations by their Gr\"obner bases, clearing
denominators on each stratum. There are finitely many strata, by computing at generic
points and using Noetherian induction.

On each, multiplication by a coordinate on the finite quotient algebra has a
characteristic polynomial with rational-function coefficients in the original cubic
coefficients, of bounded degrees. The root-height bound gives polynomial height for
every solution coordinate.

For a vertex quotient first choose a complement and basis by minors of the linear
directional-derivative matrix. A chart basis of the given five-space then supplies
adapted \(K\)-coordinates of polynomial height with inverse of polynomial height.

With \eqref{eq:polyheight}, retain these nonzero denominators and minors by
\S\ref{sec:primes}. Preserve independence, projective-base dimension, and a nonzero
generic rank-four differential minor by the same constructible conditions. These
operations only identify the model over the residue field.

The original archimedean box is used throughout.
\end{proof}

\begin{lemm}\label{lem:six-base-diagonal}
At that prime the complement of the endpoint open contributes \(O(B^{n-3})\). In ten
effective variables the diagonal is \(O(B^{10}/Q)\).
\end{lemm}

\begin{proof}
Take \(\theta=1/5\), \(M(t)=\mathbf1_{H(t)\ne0}\) and
$g=M(t)(\mathbf1_{F=0}-Q^{-1})$ at $\mathfrak q$. Since the affine
base has dimension at most one, the omitted points reduce into
a locus of codimension at least three.

Each coordinate of the balanced box has \(O_K(B)\) possible values, injectively
reduced since a nonzero difference has absolute norm \(O_K(B)<Q\). The original grid
estimate gives \(O(B^{n-3})\) for this locus at this single good prime.

In the differencing identity the \(Q^{-1}M\) term is bounded by the previous
small-prime density estimate.

Every geometric affine fibre of \(H\) has dimension at most one. A two-dimensional
affine fibre would meet infinity along a positive-dimensional subset of the projective
base in its projective closure. All degrees are bounded. The cone \(Z\) which is the
closure of the image has dimension four.

Let \(E\) be the closure in \(Z\) of the outputs with fibre dimension one, together
with zero. It is a cone of dimension at most two. Indeed these fibres lie over a
proper subset by generic finiteness, their inverse images have dimension at most
three, and fibre dimension is one there.

In particular \(\dim H^{-1}(E)\le3\). A single centred Fourier transform after
summing over \(a\) gives at most \(Q^5\) times the number of \((r,t)\) with \(r\ne0,\
rH(t)=-v,\ M(t)=1\). The fibre bound gives \(O(Q^7)\) in all cases.

The Poisson weights have bounded total mass, so \(C(0)\ll B^{10}/Q+Q^7\ll B^{10}/Q\)
(use \(M\mathbf1_{F=0}=g+Q^{-1}M\)). This also handles vertex displacements as
\(10\theta=2\).
\end{proof}

\begin{lemm}\label{lem:six-endpoint-fibres}
For $b+r\ne0$, the nonempty centre and scalar fibres give the four
rows in the table below. Each satisfies~\eqref{eq:eightbudget}.
\end{lemm}

\begin{proof}
Write the actual displacement as \((c,p)\) and frequency as \((v,\ell)\) in the
adapted residue coordinates. Summing over \(a\) gives the factor \(Q^4\) times the
exponential sum on
\[
 X_{p,v}=\{(t,b,r):\ br(b+r)\ne0,\ H(t),H(t+p)\ne0,\
                  bH(t)+rH(t+p)=-v\}.
\]

The phase is \(bG(t)+rG(t+p)+c\cdot rH(t+p)+\ell(t)\). The map
in~\eqref{eq:twoendpoints} is geometrically injective. Its last coordinates recover
\(t\), any nonzero coordinate of \(H(t+p)\) recovers \(r\), and any nonzero coordinate
of \(H(t)\) recovers \(b\).

Thus the variables to which Lemma~\ref{lem:topphase} applies are the independent,
actual pair \((c,\ell)\) at fixed \((p,v)\).

The total incidence has dimension at most ten, since \(v\) is determined by the ten
coordinates \((p,t,b,r)\). Hence fibres of dimension at least two impose at least two
conditions in the ten coordinates \((p,v)\).

To handle dimension three put \(\sigma=b+r,\ \rho=r/\sigma,\ U=\sigma\rho(1-\rho),\
T=t+\rho p\). The output equation becomes
\[
 \sigma H(T)=-v-UH(p).
\]
For each pair \((\sigma,\rho)\) the remaining fibre has dimension at most one. Hence
\(\dim X_{p,v}\le3\). In dimension three a component projects dominantly onto the
two-dimensional scalar space with generic fibre of dimension one. Therefore \(v+U
H(p)\in E\) for a dense set of \(U\), by conicality.

This gives \(v,H(p)\in E\), even for a constant line. In the nonconstant
case take \(U=0\) and the limit after division by \(U\) at infinity. Thus these
\((p,v)\) have dimension at most \(3+2=5\). Lemma~\ref{lem:topphase} gives a further
three conditions on \((c,\ell)\) for full amplitude.

The four bounds to be checked against~\eqref{eq:eightbudget} are
\[
\begin{array}{lrrr}
 &\beta&j&6\beta-j\\
 \dim X_{p,v}\le1&5&0&30\\
 \dim X_{p,v}=2&6&2&34\\
 \dim X_{p,v}=3,\ \text{phase nonconstant on all top components}&13/2&5&34\\
 \dim X_{p,v}=3,\ \text{constant on a top component}&7&8&34 .
\end{array}
\]
\end{proof}

\begin{lemm}\label{lem:six-finite-polar}
For nonvertex differences of polar rank \(R\), the displacement codimension is at
least \((7-R)_+\). For opposite scalars, dropping the endpoint indicators introduces an error of
\(O(B^{n-3}/Q)\) per shift.
\end{lemm}

\begin{proof}
Pointwise, this part before Fourier transformation equals
\[
 M(t)M(t+p)\big(Q^{-1}\mathbf1_{F(x+h)-F(x)=0}-Q^{-2}\big).
\]
For every fixed shift the two omitted subsets of the original grid have codimension at
least three. Replacing both indicators by the constant function one introduces an error of \(O(B^{n-3}/Q)\) per shift, within
the normalized allowance \(B^{n-3-\theta}\). We can thus complete the unmasked
quadratic sum.

The homogeneous quadratic in midpoint coordinates is \(q_h=D_hF\), and the difference
has constant term \(F(h)/4\). Put \(g_p=\rk dH_p,\ W=\ker dH_p\). Eliminating the
\(g_p\) pairs of variables in the cross term \(a\cdot dH_p(t)\) gives
\[
 R=\rk q_h=2g_p+\rk\big((c\cdot H+D_pG)|_W\big).
\]
Indeed choose a complement of \(W\) and dual tangent variables for the nonsingular
cross block. It has rank \(2g_p\), and its inverse has zero block on the normal-normal
part, leaving the displayed restriction.

The finite base and generic finiteness give an equal-output incidence of dimension at
most four. Over a dense open of the image the fibres are finite. Over its complement
the first normal coordinate lies in a set of dimension at most three and the second in
a fibre of dimension at most one.

Polarization identifies this incidence with \(dH_p(u)=0\) by the two endpoints
\(p+u,p-u\). Rank-nullity gives \(\dim\{p:\rk dH_p=g\}\le g\). Thus for equal-output
pairs with first differential rank \(g\) the two normal coordinates have dimension at
most \(g+1\).

Equality of the remaining gradients imposes at least \(g\) affine linear equations on
the twelve free coordinates. The equal-gradient incidence of the original cubic
therefore has dimension at most thirteen.

By the midpoint and half-chord argument of Proposition~\ref{prop:basefree} this is the
dimension bound for the Hessian kernel incidence. The displacement codimension at rank
\(R\) is consequently at least \((7-R)_+\). Every nonzero effective shift has positive
Hessian rank.
\end{proof}

\begin{proof}[Proof of Theorem~\ref{thm:finiteinc}]
Use Lemmas~\ref{lem:six-plane-prime}--\ref{lem:six-finite-polar}. It remains to insert
the frequency conditions for opposite scalars.

At rank \(R\) the Fourier transform vanishes off \(10-R\) independent
radical-frequency conditions. On the remaining frequency space, completing squares
gives \(Q^{8-R/2}\) times a unit phase and
\[
 \sum_{r\in k^\times}\chi(r)^R\psi\big(rF(h)/4-D/(4r)\big)
\]
where \(D\) is a nondegenerate quadratic on the \(R\) quotient frequencies. For odd
rank use \eqref{eq:salie}. At even rank a nonconstant phase gives \(O(\sqrt Q)\) by
the nonconstant-phase argument in Lemma~\ref{lem:topphase} on the curve \(r z=1\).

A constant phase requires \(D=0\), one more independent condition. If \(i\) is the
displacement codimension, the square-root term has \(6\beta-j=41-2R-i\) and the full
even term has \(6\beta-j\le43-2R-i\).

Substituting \(i\ge(7-R)_+\) gives at most 34 for both bounds, with the full scalar
sum used at even rank. The image condition and the dual zero equation have bounded
complexity on the Hessian minor charts.

Additional vertex variables contribute \(Q\) and one zero-frequency condition apiece,
and their diagonal contribution is bounded as in Theorem~\ref{thm:detlocal}. The strata are
pulled back by the linear and dual changes to the original displacement and frequency
variables.

Proposition~\ref{prop:budget} and \eqref{eq:difference} now give the asserted bounds.
\end{proof}

\begin{exem}
In \(\PP^9\) consider \(F=a\cdot H\) with six \(a\)'s, \(t=(x,y,z,w)\), and
\begin{equation}\label{eq:obstruction}
 H=(x^2,xy,y^2,xz,yz,zw).
\end{equation}
The linear polynomial in \(a\) is primitive over \(\overline K[t]\), hence
irreducible. A common derivative direction of the six quadrics is zero, first by
\(x^2,y^2\), then by \(zw\). Independence gives \(s=10\).

The normal projective base consists set-theoretically of \([0:0:1:0]\) and
\([0:0:0:1]\). At these directions the differential has ranks three and one. Off the
singular five-space \(t=0\), fix a representative of either projective normal
direction by setting a nonzero coordinate to one.

The remaining singularity condition is a rank-three or rank-one homogeneous linear
system on the six \(a\)'s. These strata thus have dimensions three and five, and
\(c=3\).

The nonzero output \((1,0,0,0,0,0)\) has every \((1,0,0,w)\) in its fibre, even over
the residue field. For a displacement with \(p=0,\ c'\ne0\) in the \(a\) variables,
both endpoints pass the restriction \(H(t)\ne0\). Thus the fibre bound of sixteen in
\S\ref{sec:four} fails here.

On \(xz\ne0\), the entries \(x^2,xy,xz,zw\) determine \(x,y,z,w\) up to simultaneous
sign. Theorem~\ref{thm:finiteinc} proves \(O_K(B^8)\) for this example by testing the
phase on the joint fibre of centres and scalars.
\end{exem}

\subsection{Six outputs on a line or on conjugate spaces}\label{sec:six-output-descent}

Two cases remain for a system of six independent quadrics.
A positive-dimensional projective base contains a line. If the
base is finite and the normal map has smaller generic rank, the
six quadrics come from the Veronese embedding of a plane.

\begin{prop}\label{prop:sixall}
The bound \(N_K(Y,B)\ll_K B^8\) holds for every geometrically integral cubic eightfold
with a \(K\)-linear singular five-space whose six normal quadrics are independent, for
any projective base locus and any cubic \(G\).

Pulling back such an equation by a linear quotient allows arbitrary additional vertex
dimension, with bound \(O_{K,n}(B^{n-2})\).
\end{prop}

\begin{lemm}\label{lem:six-line-projection}
With a positive-dimensional base, the six independent quadrics arise by projecting the
seven quadrics through a line. Off the base the differential has generic rank four and
every nonzero level has dimension at most one.
\end{lemm}

\begin{proof}
First suppose the projective base has positive dimension.
A nonlinear integral projective curve imposes at least five
conditions on quadrics in $\PP^3$. To see this, project to a
plane so that the image is not a line. At most one independent
plane quadric vanishes on the image.

Such a projection is obtained by choosing three linear forms independent on the curve
and with no common point there. Six independent quadrics therefore force a line in the
base.

For a line with ideal \((x_1,x_2)\) and coordinates \(z_1,z_2\) along it, its
seven-dimensional space of quadrics has output
\[
 V(x,z)=(xx^{\mathsf t},x\otimes z).
\]
The six outputs are the quotient of this space of output vectors by a line \(N\).
Write \(L_0=\{x=0\}\) in the affine normal space. On \(x\ne0\), \(V\) determines
\((x,z)\) up to simultaneous sign, since one can recover \(x\) from \(xx^{\mathsf t}\)
and then \(z\) from \(x\otimes z\).

In projective space the base outside \(\PP(L_0)\) is therefore empty or a single point
\([p_*]\) with \(N=\langle V(p_*)\rangle\). The base line is unique and defined over
the field of the presentation.

Away from zero, all fibres of \(H\) have dimension at most one, by taking inverse
images of affine translates of \(N\) disjoint from zero. The zero fibre consists of
\(L_0\) and possibly the line \(k p_*\).

At \(x\ne0\), \(dV\) has rank four. To see that \(dH\) has generic rank four, observe that at \(z=0\) its
unreduced tangent images are \((xy^{\mathsf t}+yx^{\mathsf t},x\otimes w)\). A fixed
vector in all of them has first component a binary quadratic divisible by every binary
linear form \(x\), hence zero.

Then \(y=0\) and the second component is divisible in its first factor by every \(x\),
hence also zero. Projection by \(N\) thus preserves rank four somewhere, and leaves
rank at least three at every \(x\ne0\).

At \(p=(0,z)\ne0\) the rank is two except possibly on one projective direction where
\(N\subset k^2\otimes z\) in the mixed block and the rank drops to one. These facts
imply that the affine singular locus has dimension at most six.

At \(t=0\) its dimension is six, at normal points of the base with differential rank
\(g\) the allowed \(a\)'s have dimension at most \(6-g\), and the rank-one stratum in
\(L_0\) has dimension at most one. The extra projective point has rank at least three.

In particular the singular five-spaces are among the finitely many maximal components.
The chart height and good-prime argument of Theorem~\ref{thm:finiteinc} applies. The
omitted residue set \(H(t)=0\) has codimension two, contributing \(O(B^{n-2})\) in the
original grid.

The error for removing the two masks in the opposite-scalar term is
\(O(B^{n-2}/Q)=O(B^{n-3-\theta})\).
\end{proof}

\begin{lemm}\label{lem:six-line-centres}
For this projection the nonopposite-scalar terms on a nonzero level satisfy the
finite-fibre rows. On the zero level the full contribution \(Q^8\) requires at least
fourteen conditions.
\end{lemm}

\begin{proof}
Keep \(\theta=1/5\) and the incidence \eqref{eq:twoendpoints}. For \(\sigma H(T)\ne0\)
the earlier dimension argument applies verbatim using the cone of exceptional
\emph{nonzero} outputs and its closure with zero.

The generic rank four and the one-dimensional bound for nonzero fibres give \(\dim
E\le2\). For \(H(T)=0,\ H(p)\ne0\), the scalar \(U\) is determined by \(v=-UH(p)\),
imposing five conditions on \(v\).

One free scalar and at most two centre coordinates remain, so the same dimension-three
estimate applies. The total-incidence dimension bound still applies to each of these
constructible pieces, in particular at dimension two.

For \(H(T)=H(p)=v=0\), a centre on \(k p_*\), if present, leaves at most three
parameters including the two scalars. Here \(p\) is in the affine base, so \(v=0\) and
\(p\) impose at least eight conditions. A centre on \(L_0\) with \(p\in L_0\) is
excluded by both endpoints.

It remains to take \(p\in k^\times p_*\), \(T\in L_0\). This gives nine conditions on
\((p,v)\). Write \(\Gamma_p(T)=H(T+p)-H(T)-H(p)\). Its restriction to \(L_0\) is
injective, being \(z\mapsto x_p\otimes z\) in the mixed block followed by a quotient
whose kernel \(N\) has nonzero first block.

Thus \(H(T+s p)=s\Gamma_p(T)\), and the two masks reduce exactly to \(T\ne0\) for
\(\rho\ne0,1\). The phase in the remaining sum is
\[
 \ell(T-\rho p)+\sigma J(T,\rho),\quad
 J=(1-\rho)G(T-\rho p)+\rho G(T+(1-\rho)p)
                     +\rho(1-\rho)c\cdot\Gamma_p(T).
\]
If \(J\) is not identically zero, sum first on \(\sigma\ne0\). Its zero set in the
three coordinates \((T,\rho)\) has \(O(Q^2)\) points, giving total \(O(Q^3)\) before
the multiplier \(Q^4\).

If \(J=0\) identically it imposes at least two conditions on \(c\), by fixing one
\(\rho\ne0,1\) and testing two independent \(T\)'s. The sums on \(T\ne0\) and
\(\rho\ne0,1\) now separate.

The bound before the multiplier is \(O(Q^3)\) except possibly if \(\ell|_{L_0}=0\) and
\(\ell(p)=0\), three independent conditions. Thus a contribution of order \(Q^8\) requires codimension at least
\(9+2+3=14\).
\end{proof}

\begin{lemm}\label{lem:six-line-opposite}
On the same base line the low polar ranks have sufficient displacement codimension for
the opposite-scalar test.
\end{lemm}

\begin{proof}
For the opposite-scalar quadratic, at \(g_p=1\) the vector \(p=(0,z)\) belongs to the
single possible rank-drop direction. Write \(N=k(x_*\otimes z)\) in the mixed block.
Then \(W=\ker dH_p\) consists of \((u x_*,z')\), with arbitrary \(u,z'\).

The restrictions of \(V\) span the three polynomials \(u^2,u z'_1,u z'_2\), and at
most one is lost under projection. Hence \(R=2\) requires at least \(3+2=5\) conditions
as required.

At \(p=0\) a nonsingular quaternary quadratic occurs in the linear system since projection
of the six quadrics onto their mixed coefficient block has dimension at least three,
while any linear space of singular two-by-two matrices has dimension at most two by
the common-factor criterion.

A nonsingular mixed block makes the whole form on \((x,z)\) nonsingular, since its
\(z,z\) block is zero. Thus \(R=1,2\) have at least five displacement conditions, and
\(R=3,4\) have at least one, since \(g_p\ge3\) off \(L_0\).

These codimensions satisfy \(41-2R-i\le34\) and \(43-2R-i\le34\) for the square-root
and full even bounds of Theorem~\ref{thm:finiteinc}. At \(R\ge5\) the trivial scalar
bound suffices.

The single transform still uses fibres of dimension at most one on the nonzero output
open and gives the same diagonal bound.
\end{proof}

\begin{lemm}\label{lem:six-ternary-recognition}
With finite projective base and smaller generic rank the system is the full system of
ternary quadrics. The residual cubic may be taken to be \(0\), \(\lambda z^3\) or
\(z^2 L(x)\).
\end{lemm}

\begin{proof}
It remains to treat finite projective base when the map is not generically finite. We
give the geometric reduction in characteristic zero. The projective image in \(\PP^5\)
spans.

If it were a curve, its degree would be at least five, while restricting to a
general line on which the map is nonconstant gives degree at most two. If the image is
a surface its degree is at least four.

Restriction to a general plane avoiding the finite base gives a dominant finite
morphism to the surface. Indeed a general plane meets the general fibre curve, and the
pullback of \(\mathcal O(1)\) is ample.

The product of the map degree and image degree is four, by intersecting two general
target hyperplanes. Hence the image has degree four and the restricted map has degree
one.

The general original fibre closure is a line since its intersection with a general
plane consists of a single transverse point by that degree computation and generic
smoothness.

More explicitly, for a general target point every one-dimensional component of the
closed fibre meets the plane away from the finite base, and intersection with the
plane counts its geometric degree.

Special components of the graph over the base are omitted by taking the closure of the
fibre in the domain of definition.

On such a line the six quadrics restrict to multiples of the same nonzero binary
quadratic. Its two projective zeros, counted with multiplicity, belong to the fixed
finite base. A general fibre line cannot join two different points of that finite set.

Thus it has a double zero at a base point \(p_0\). Finitely many choices of \(p_0\)
cover a dense open set of the normal domain. One choice occurs densely, and
\(\Gamma_{p_0}(t)=0\) there by the double zero on the line \(p_0 t\). This polynomial
identity gives a common radical direction.

There is exactly one such vector dimension since six independent quadrics cannot be
supported on two variables. It descends by linear algebra. Write the normal
coordinates as \((x,z)\), with \(x\) ternary.

The six quadrics span \(\operatorname{Sym}^2(x)\), so after a tangent coordinate
change \(H=xx^{\mathsf t}\). Absorbing terms with at least two \(x\)'s in \(G\) by a
linear shift in \(a\) leaves \(\lambda z^3+z^2 L(x)\).

If \(\lambda\ne0\) translate \(z\) by a linear form in \(x\) and absorb the newly
produced terms to leave just \(\lambda z^3\).
\end{proof}

\begin{lemm}\label{lem:six-ternary-nonzero}
For a nonzero residual cubic all the rows satisfy the ten-variable criterion.
\end{lemm}

\begin{proof}
When a nonzero term remains, the singular locus is exactly \(x=z=0\). Indeed \(H=0\)
forces \(x=0\), and either the \(z\)-derivative of \(\lambda z^3\) or an
\(x\)-derivative of \(z^2 L(x)\) then forces \(z=0\).

The five-space is unique, and the model and nonzero coefficients are preserved at a
good prime as above. At nonopposite scalars every nonzero affine output has a fibre of
dimension one (only \(z\) varies after \(x\) is fixed) and the zero output has the
same dimension.

A three-dimensional scalar-centre fibre must therefore have \(v+UH(p)\) on the
rank-one symmetric cone for all \(U\). If \(H(p)\ne0\), this forces \(v\in k H(p)\)
since a line joining two nonproportional squares has a rank-two member. These are five
conditions.

If \(H(p)=0\), its ternary part vanishes and \(v\) belongs to the three-dimensional
rank-one cone, giving six conditions. The dimension-two and three estimates of
Theorem~\ref{thm:finiteinc}, the diagonal and the endpoint masks now apply.

For opposite scalars a nonzero ternary part of \(p\) gives \(g_p=3\). If only
\(p_z\ne0\), three displacement conditions hold. For residual \(\lambda z^3\) the
quadratic rank equals \(1+\rk c\) with \(c\) ternary symmetric.

For residual \(z^2L(x)\) it equals \(2+\rk(c|_{\ker L})\) by eliminating the cross
pair. Thus \(R\le2\) adds at least three conditions in either case. At \(p=0\), \(\det
c=0\) supplies the additional condition.

Thus the displacement codimension is at least five for ranks one and two and at least
one for ranks three and four. The square-root and full even scalar bounds fit
\(6\beta-j\le34\).
\end{proof}

\begin{proof}[Proof of Proposition~\ref{prop:sixall}]
Use Theorem~\ref{thm:finiteinc} at full generic rank and finite base.
Lemmas~\ref{lem:six-line-projection}--\ref{lem:six-line-opposite} handle the base
line. By Lemmas~\ref{lem:six-ternary-recognition}
and~\ref{lem:six-ternary-nonzero} it remains to treat the ternary
system with zero residual cubic. Its equation on the effective
quotient is $a\cdot(xx^{\mathsf t})=0$, with all six symmetric
entries and nine essential variables. Lemma~\ref{lem:ternary-six}
applies with any number of additional vertex variables, in the
original coordinates.
\end{proof}

\subsubsection{}

How can two conjugate five-spaces be used at a prime where neither splits? Their
intersection and sum give a common residue-field frame. We recover the needed
cancellation on an open defined by five polars.

\begin{theo}\label{thm:geomsix}
Let a geometrically integral cubic eightfold in \(\PP^9_K\) have a singular five-space
over \(\overline K\) with six independent normal quadrics. Then \(N_K(Y,B)\ll_K B^8\).

The pullback by any surjective linear map in additional coordinates, whenever the
resulting cubic is defined over \(K\) and has this geometric model, satisfies
\(O_{K,n}(B^{n-2})\).
\end{theo}

\begin{lemm}\label{lem:six-spaces-number}
Except in the descended ternary case there are at most two geometric singular vector
six-spaces in a six-output eightfold.
\end{lemm}

\begin{proof}
Work first in the ten geometric coordinates and denote the vector six-space by \(S\).
In the case of a finite base and smaller image the reduction to the ternary square map
in Proposition~\ref{prop:sixall} was geometric.

Its nonzero residual cubic gives a unique \(S\), and with zero residual cubic the
vertex quotient has a unique singular five-space. These spaces descend.

In the latter case the derivatives along the unique space give all ternary quadrics,
and the pure ternary cubic can be absorbed by a linear shift over the ground field.
The same argument covers extra vector vertices by first taking their intrinsic
quotient at the good prime.

We claim that in all other cases there are at most two singular vector six-spaces,
including ones for which independence was not assumed. For another such \(S'\), its
projection to the four normal coordinates is linear and lies in \(H=0\).

If this projection is a line \(k p\) (here \(k\) is algebraically closed), the
five-dimensional \(S\cap S'\) annihilates \(\operatorname{im}dH_p\), so \(\rk
dH_p\le1\). The generic rank four excludes rank zero at any nonzero direction.

At fixed \(p\) the slice at \(t=p\) then lies in the affine five-space \(dH_p^{\mathsf
t}a=-\nabla G(p)\), hence equals it. This determines \(S'\).

For a finite base this is the only possible projection. There is at most one
projective base point of differential rank one. At one such point, use \(p\) as fourth
axis. Five independent combinations with zero polar at \(p\) descend to quadrics in
the first three coordinates.

At any other projective point the ternary part \(x\) is nonzero. The polars of the
full ternary quadratic system at \(x\) have rank three, so those five combinations
still have rank at least two. For a positive-dimensional base use the projection of
\((xx^{\mathsf t},x\otimes z)\) above.

A rank-one differential is possible only at the single direction on \(L_0\) where the
projection centre is a pure mixed tensor. A two-dimensional projection of \(S'\) would
equal \(L_0\). Its four-dimensional intersection with \(S\) would annihilate all
\(dH_{(0,z)}\) jointly.

Their images span the four mixed coordinates modulo at most one relation, leaving
annihilator dimension at most three. This proves the claim.

Moreover, in the positive-dimensional case with a second six-space the projection
centre is purely mixed, so the extra base point \([p_*]\) of
Proposition~\ref{prop:sixall} is absent.
\end{proof}

\begin{lemm}\label{lem:six-spaces-pair}
If the two spaces are conjugate, their intersection and sum are defined over the
residue field on the effective quotient at a good prime.
\end{lemm}

\begin{proof}
A \(K\)-rational \(S\) is covered by Proposition~\ref{prop:sixall}. For a moving pair
the map of the six normal quadrics is generically finite by the preceding geometric
reduction. The original cubic has effective rank ten.

Choose ten original coordinate vectors whose classes form a basis modulo the vertex,
and let \(F_0\) be the restriction to that coordinate space. Its coefficients are
among the original coefficients.

Use \eqref{eq:polyheight} and retain, at the same \(\mathfrak q\), the effective ranks
of \(F\) and \(F_0\) and the marked pair for \(F_0\), with intersection of dimension
five and sum of dimension seven.

The condition that these are the only two singular six-spaces is constructible by
projecting the incidence for a third space distinct from both and taking the
complement. Preserve this condition and generic finiteness by \S\ref{sec:primes}.

The ten chosen vectors still map bijectively to the effective quotient at \(\mathfrak
q\). Projection along the reduced vertex therefore gives a surjection \(k^n\to
k^{10}\) whose pullback of the reduced \(F_0\) is the reduced original cubic.

Frobenius permutes the two spaces of the section, so their intersection and sum are
defined over \(k\).
\end{proof}

\begin{lemm}\label{lem:six-paired-form}
For a conjugate pair the descended presentation has five ternary quadrics, a
nonsingular binary form and a nonzero linear multiplier. Its endpoint open has the
required diagonal bound.
\end{lemm}

\begin{proof}
In the residue section write \(E=S\cap S'\) and \(J_0=S+S'\). Choose coordinates
\((a,y,x)\) over \(k\) adapted to \(E\subset J_0\), of dimensions \(5,2,3\)
respectively. Cubic polarization vanishes on \(E\times J_0\times k^{10}\) by the
singularity of the two spaces.

The derivatives along \(E\) thus give five independent quadrics \(H_0(x)\). The
restriction of the cubic to \(J_0\) vanishes, and each binary quadratic coefficient of
the three coordinates \(x\) has the two distinct isotropic axes \(S/E,S'/E\) over
\(\bar k\).

Therefore in these coordinates the residue section has the form
\[
 F_0(a,y,x)=a\cdot H_0(x)+\lambda(x)y^{\mathsf t}My+y\cdot J(x)+G_0(x),
\]
where \(M\) is nonsingular symmetric, \(\lambda\) linear, \(J\) quadratic and \(G_0\)
cubic. If \(\lambda=0\), the entire \(J_0\) would be singular, forcing a common
radical direction for the six original normal quadrics by projecting \(J_0\) along
\(S\).

This contradicts generic finiteness, so \(\lambda\ne0\).

The independent \(H_0\) give a linear projection of \(xx^{\mathsf t}\) with
one-dimensional kernel. Its zero fibre is the origin or a line. Its fibres over
nonzero values are finite of bounded size.

In fact a line parallel to the projection kernel and lying in the rank-one cone must
pass through the origin, since a sum of two nonproportional squares has rank two.
Otherwise the minors give a finite intersection with the line in the matrix space and
each square has at most two antecedents.

On the original residue coordinates use the pullback of \(H_0(x)\ne0\), precisely the
open defined by the five polars along \(E\). Its complement has codimension at least
two and contributes \(O(B^{n-2})\) on the original grid.

Write \(g=\mathbf1_{H_0(x)\ne0}(\mathbf1_{F_0=0}-Q^{-1})\) in the section and pull it
back to the original coordinates.
\end{proof}

\begin{lemm}\label{lem:paired-scalar-fibres}
For \(b+r\ne0\) the two-dimensional scalar and ternary-centre fibres impose at least
three conditions before the binary Gauss sum.
\end{lemm}

\begin{proof}
Use displacement \((d,u,p)\) and dual frequency \((v,w,\ell)\), in the order of the
three blocks. Summing over \(a\) imposes \(bH_0(x)+rH_0(x+p)=-v\) and gives \(Q^3\)
after the normalization \(Q^{-2}\). Here \(br(b+r)\ne0\) and both outputs must be
nonzero.

With \(\sigma=b+r,\ \rho=r/\sigma,\ U=br/\sigma,\ T=x+\rho p\), the output equation is
\(\sigma H_0(T)=-v-UH_0(p)\). Its fibre in \((x,b,r)\) has dimension at most two. At
nonzero centre output this follows from the finite fibres at fixed scalars.

At zero output and \(H_0(p)\ne0\), one fixes \(U\) and the centre lies in the at most
one-dimensional zero fibre. If \(H_0(p)=0\) and the centre has zero output, then both
endpoints lie in that same zero fibre, so the mask excludes them.

The two-dimensional fibres impose at least three conditions in \((p,v)\). The
zero-output piece with fixed \(U\) requires \(v\) proportional to \(H_0(p)\), which
leaves at most four parameters. A two-dimensional component on the nonzero-output
piece projects dominantly onto the scalar plane.

Thus \(v+\bar kH_0(p)\) lies in the closed image cone \(Z=\overline{H_0(\Aff^3)}\) of
dimension three. Let \(W_Z\) be the linear subspace of directions under whose full
translation lines \(Z\) is invariant. This is a proper subspace since \(Z\) is proper.

The \(p\)'s with \(H_0(p)\in W_Z\) have dimension at most two by independence of the
quadrics. For every other \(p\), the condition \(v+\bar kH_0(p)\subset Z\) cuts out a
proper closed subset of the irreducible \(Z\), of dimension at most two.

Each part therefore has dimension at most five in the eight \((p,v)\) coordinates.
\end{proof}

\begin{lemm}\label{lem:paired-binary-fibres}
After summing in the binary coordinates, the nonopposite-scalar rows are
\((5,0),(6,4),(13/2,6),(7,8)\).
\end{lemm}

\begin{proof}
In the binary variable \(y\) the quadratic coefficient is \(\sigma\lambda(T)M\) and
the linear coefficient is
\[
 bJ(x)+r\big(J(x+p)+2\lambda(x+p)Mu\big)+w .
\]
When \(\lambda(T)\ne0\) the binary Gauss sum has size \(Q\). The preceding dimension
bounds give rows \((5,0),(6,3)\) for \((\beta,j)\). When \(\lambda(T)=0\) the linear
coefficient must vanish and the binary sum then contributes \(Q^2\).

In the resulting incidence over the twelve coordinates \((p,v,u,w)\), the parameters
\(p,T,b,r,u\) determine \(v,w\), with \(T\in\ker\lambda\). The total dimension is at
most nine. Positive-dimensional fibres therefore impose four conditions.

For a surface fibre there are at least six conditions. Choose a linear combination
\(P_0\ne0\) of the five quadrics \(H_0\) which vanishes on \(\ker\lambda\), since
binary quadrics span only a three-dimensional space. Write \(P_0=\eta\circ H_0\) for
the corresponding linear functional.

If \(P_0(p)\ne0\), then on the nonzero-output piece the scalar pair lies on the proper
curve \((b+r)\eta(v)+brP_0(p)=0\), and the centre is finite at each pair. Thus every
surface component occurs in the incidence restricted by either \(P_0(p)=0\) or
\(H_0(T)=0\).

That restricted incidence has dimension at most eight, since either \(p\) loses a
dimension or \(T\) belongs to the at most one-dimensional zero fibre. The
surface-fibre locus has dimension at most six in \((p,v,u,w)\).

On such a fibre the phase remaining after the binary sum has independent twists
\((d,\ell)\) through \((rH_0(x+p),x)\). This map is injective by the two endpoint
conditions, as in \eqref{eq:twoendpoints}.

Lemma~\ref{lem:topphase} gives a saving of \(Q^{1/2}\) away from at least two further
conditions in \((d,\ell)\). The zero binary coefficient thus gives the rows
\[
 (5,0),\qquad (6,4),\qquad (13/2,6),\qquad (7,8).
\]
All incidence and support conditions are constructible of bounded complexity by the
fixed-degree formulas, fibre dimensions and the uniform exceptional locus in
Lemma~\ref{lem:topphase}.
\end{proof}

\begin{lemm}\label{lem:paired-opposite}
On the five-polar open and at nonzero ternary displacement, opposite scalars give rows
\((6,2),(13/2,7),(7,8)\).
\end{lemm}

\begin{proof}
Write \(r=-b\), \(b\ne0\), and first take \(p\ne0\). The free variables force
\(v=b\,dH_{0,p}(x+p/2)\), a support of codimension at least two in \((p,v)\). The
differential at nonzero \(p\) has rank at least two.

It comes from the injection \(z\mapsto pz^{\mathsf t}+zp^{\mathsf t}\) by projection
along a line. At a rank drop the projection centre has a ternary quadratic expression
divisible by the linear form corresponding to \(p\), hence all such \(p\) belong to at
most two fixed lines.

If \(\lambda(p)\ne0\), the binary Gauss sum has size \(Q\), and at most \(Q\) ternary
points per scalar satisfy the free compatibility equations. This gives \((6,2)\).

For \(\lambda(p)=0\) the binary compatibility joins the preceding equation to give
\[
 (v,w)=b\,\mathcal A_{p,u}(x+p/2),\qquad
 \mathcal A_{p,u}(z)=\big(dH_{0,p}(z),\ dJ_p(z)+2\lambda(z)Mu\big).
\]
When this map is injective, each \(b\) leaves at most one point. The binary factor
\(Q^2\) gives the same row \((6,2)\). Otherwise the map has rank two, \(p\) lies on
the rank-drop lines, and \((v,w)\) belongs to its image.

The parameter count is at most \(1+2+2=5\) for \((p,u,v,w)\), of codimension at least
seven. On a minor chart choose \(t\) with \(\mathcal A_{p,u}t=(v,w)\) and \(e_0\ne0\)
spanning its kernel. The surviving \(x\) are \(b^{-1}t-p/2+s e_0\).

The phase after the binary sum is \(bP_h(x)+\ell(x)\), where \(P_h\) has degree at
most two in \(x\) by cancellation of the original cubic terms. With \(P_{h,2}\) its
quadratic part, the coefficient of \(s\) is
\[
 bA_0+\ell(e_0)+P_{h,2}(t+e_0)-P_{h,2}(t)-P_{h,2}(e_0)
\]
for a scalar \(A_0\) independent of \(b\). Unless the term independent of \(b\)
vanishes, at most one \(b\) can have zero linear coefficient. The two endpoint masks
omit at most two points of the affine line or exclude it entirely. The quadratic sum
on the other lines is \(O(Q^{1/2})\).

Including \(Q^5\) and summing over \(b\) gives \((13/2,7)\). The vanishing of the
independent term gives one more condition in \(\ell\), so the trivial line bound there
gives \((7,8)\).
\end{proof}

\begin{proof}[Proof of Theorem~\ref{thm:geomsix}]
Apply Proposition~\ref{prop:sixall} to a rational space. For a conjugate pair use
Lemmas~\ref{lem:six-spaces-number}--\ref{lem:paired-opposite}. It remains to take the
ternary displacement zero and to lift the table through the vertex.

At \(p=0\), use the unmasked opposite sum at nonzero effective displacement. The rank
and frequency estimates of Theorem~\ref{thm:finiteinc} and the base-line case of
Proposition~\ref{prop:sixall} apply to the geometric six-output presentation.

In the five-polar frame the correction for the missing endpoints is supported on
\(v=0\), since \(p=0\) makes the two outputs identical. On the omitted set there are
at most \(Q\) ternary points, \(Q^2\) binary points and \(Q-1\) scalars.

With \(Q^3\) from the free variables and normalization this gives \((7,8)\), counting
\(p=v=0\). At zero effective displacement the unmasked opposite sum itself vanishes
off zero frequency, with value at most \(Q^9\) at zero frequency.

This adds the row \((9,20)\) and supplies the zero-displacement term of the table.

Every row satisfies \(6\beta-j\le34\). On pulling back by the original residue
surjection, summation in its kernel adds one power of \(Q\) and one frequency
condition for each added coordinate. Thus the lifted test is \(6\beta-j\le5n-16\), the
bound in Proposition~\ref{prop:budget} at \(\theta=1/5\).

The table includes the zero effective displacement and therefore controls all
original vertex shifts as well. With the density term \(O(B^n/(PQ))\), the contribution
of the omitted points and the original differencing inequality \eqref{eq:difference},
the count is \(O_{K,n}(B^{n-2})\).
\end{proof}

\subsection{Four normal variables with finite base}\label{sec:fourfinite}

We keep the four normal variables and allow the number of
independent quadrics to vary. The presentation may be defined only over an extension
of the residue field. Which conditions on the original frequencies
remain valid when Frobenius permutes the singular spaces?
Lemma~\ref{lem:geomorth} allows us to compute them geometrically.
The number $f$ of independent quadrics determines the exponent
required in~\eqref{eq:budget}.

\begin{theo}\label{thm:fourfinite}
Suppose that over \(\overline K\), after allowing extra free variables, a
geometrically integral cubic has the form \(a\cdot H(t)+G(t)\), where \(t\) has four
coordinates, the \(f\) entries of \(H\) are independent quadrics, and their common
projective base is finite or empty.

Then \eqref{eq:dimension-growth} holds in all dimensions for every fixed \(K\). For
\(f\ge6\) one has \(O_{K,n}(B^{n-2})\).
\end{theo}

In particular this covers the cases $f=4,5$ on an eightfold,
even when Frobenius exchanges two presentations. We retain the
entire residue set at both endpoints. The map~\eqref{eq:twoendpoints}
may cease to be injective when an endpoint value is zero. In that
case either the other scalar is determined or both endpoints
belong to a finite union of lines. We use these restrictions to
bound the exceptional contribution.

For \(f\le3\) the effective quotient has at most seven variables, so the
low-dimensional and cone bounds suffice. Let \(4\le f\le10\). Work geometrically at a
good prime preserving the data by \S\ref{sec:primes}. Put \(s=f+4\) for the size of
the displayed block.

We will single out below the case that it has an internal vertex. The test at
\(\theta=1/5\) is \(6\beta-j\le5f+4\) in these \(s\) variables. Extra free variables
contribute equally to \(\beta,j\).

Every affine fibre of \(H\) has dimension at most one, since the projective closure of
an affine surface in a level would meet infinity in a curve in the projective base. In
the single-scalar transform, geometric summation along \(a\) leaves the incidence
\(rH(t)=-v\).

It has dimension at most two and occurs only for \(v\) in the closed image cone of
dimension at most four. By Lemma~\ref{lem:geomorth} the transform of the centred
indicator is \(O(Q^{f+1})\) with at least \(f-4\) frequency conditions. Its contribution to the grid count
is at most \(Q^{f+1}L^{-(f-4)}\ll B^s/Q\).

This proves \(C(0)\ll B^n/Q\), after the free coordinates are restored.

\begin{lemm}\label{lem:finite-normal-generic}
For a generically finite normal map the scalar-centre fibres with two nonzero
endpoints, and the parts on which an endpoint vanishes, satisfy the \(f+4\) variable
test.
\end{lemm}

\begin{proof}
For nonopposite scalars take the entire incidence
\[
 X_{p,v}=\{(t,b,r):br(b+r)\ne0,\ bH(t)+rH(t+p)=-v\}.
\]
By Lemma~\ref{lem:geomorth}, eliminating the linear variables
gives a factor $Q^{f-2}$ in the cohomological estimate. The
incidence in $(p,v,t,b,r)$ has dimension ten, so a fibre of
dimension two imposes at least $f-4$ conditions on $(p,v)$.
This suffices for $\beta=f$.

Dimension at most one gives \(\beta\le f-1\), enough since \(f\le10\). At exactly one
zero endpoint the nonzero vector fixes its scalar for each \(t\), and \(t\) or \(t+p\)
lies on the at most one-dimensional affine base. Hence this piece has dimension at
most two.

With both endpoints zero, a three-dimensional piece requires a curve in the
intersection of the affine base with its translate. This base is a finite union of
radial lines, or just the origin. A curve of intersection requires coincident lines,
so \(p\) is on a base line and \(v=0\).

The codimension is at least \(f+3\), sufficient even for the trivial \(\beta=f+1\).

On the two nonzero endpoints \(D=(rH(t+p),t)\) is injective. At fixed \((p,v)\) its
linear twists are the \(f+4\) independent parameters \((c,\ell)\), where \(c\) is the
coefficient displacement and \(\ell\) the normal frequency.

In centre coordinates the equation is \(\sigma H(T)=-v-UH(p)\), in the notation of
\S\ref{sec:finiteinc}. Its fibre dimension is at most three. At dimension three the
component dominates the two-dimensional scalar space.

If \(H\) has generic rank four, the closure of the outputs with positive-dimensional
fibre, together with zero, is a cone \(E\) of dimension at most two. The inverse image
of \(E\) has dimension at most three.

The line \(v+U H(p)\) lies in \(E\), giving \(v,H(p)\in E\) and at least \(f-1\)
conditions on \((p,v)\). Thus on this piece we have
\[
 (\beta,j)=(f+1/2,f-1)\quad\hbox{or}\quad (f+1,f+2).
\]
The second row uses the three extra conditions on the geometric degree-six support
given by Lemma~\ref{lem:fouriersupport} for the injective map on the two nonzero
endpoints. Excision with the zero-endpoint pieces and Lemma~\ref{lem:geomorth} give
the bound for the original sum over \(k\).

Each row gives \(6\beta-j=5f+4\). This reasoning includes a constant line. A generic
zero centre at fixed \((p,v)\) already requires \(H(p)=v=0\).
\end{proof}

\begin{lemm}\label{lem:finite-normal-surface}
If the normal image is a surface of degree at least three, the possible lines in its
exceptional locus give the additional conditions on the three-dimensional fibres.
\end{lemm}

\begin{proof}
We justify the remaining normal forms in characteristic zero and retain their
geometric description at the prime. A positive-dimensional affine fibre has dimension
at most one, hence the smaller projective image is a surface.

A general plane avoids the finite base and maps finitely onto the surface, since the
pullback of \(\mathcal O(1)\) is ample. Its map degree times the surface degree is
four. A plane image is excluded by independence.

At surface degree four, the restricted map is birational and the general fibre closure
in \(\PP^3\) is a line, by the plane-section argument of
Proposition~\ref{prop:sixall}. The double zero on a general fibre line then gives a
fixed common radical vector by the same finite-base argument.

In a complement write \(t=(x,z)\) with \(x\) ternary. The quadrics depend only on
\(x\) and have no common point in \(\PP^2\), since such a point would give a whole
line in the original base. The finite map from \(\PP^2\) to its degree-four surface is
birational.

The surface contains only finitely many lines. In fact away from the proper closed
locus where this finite map fails to be an isomorphism, the inverse of a line meeting
that open would be birational to the line.

Its degree over the line is twice its plane degree, by pullback of \(\mathcal O(1)\),
which is impossible. Hence every line is contained in that closed locus, of dimension
at most one.

On a dimension-three piece, if \(H(p)=0\), this gives at least three conditions on
\(p\) and \(v\) belongs to the image cone of dimension three. A proportional \(v\) at
\(H(p)\ne0\) gives \(f-1\) conditions. Otherwise \([H(p)]\) and \([v]\) lie on one of
the finitely many lines.

Its inverse on the ternary plane has dimension one, giving at least one condition on
\(p\), and \(v\) is in its two-dimensional vector plane. These are again at least
\(f-1\) conditions, so the preceding two rows apply.

The finite normalization argument can be made at the good prime by retaining the
degree, separability and birationality, or by preserving the characteristic-zero
bounded dimension of the line incidence.
\end{proof}

\begin{lemm}\label{lem:finite-normal-quadric}
In the quadric-image case the singular quadric has four outputs. On a
three-dimensional nonzero-centre component with determined scalars the endpoint map
spans at least four affine directions in the indicated open.
\end{lemm}

\begin{proof}
At surface degree two necessarily \(f=4\). A smooth quadric image would give the four
products of two pairs of linear forms, by the factorization argument of
\S\ref{sec:dseven}. Their common base contains a line. An integral singular quadric
image gives instead
\[
 H=(x_1^2,x_1x_2,x_2^2,J(x,w)),\qquad x,w\text{ binary},\qquad
 J_2(w)=J(0,w)\ne0 .
\]
This follows by factoring \(H_1H_3=H_2^2\). The last inequality is forced by the
finite base. Write \(p=(P,P')\). If \(P=0\), then \(p\) satisfies two conditions and
\(v\) lies on the three-dimensional image cone, giving the required three base
conditions.

At \(P\ne0\) the binary determinant along \(v+UH(p)\) forces the first three
components of \(v\) to equal \(\mu PP^{\mathsf t}\). This gives two conditions. The
proportional case supplies the third. Write the last component as \(\nu\) and assume
\(\Delta=\nu-\mu J(p)\ne0\).

On a three-dimensional component with generic nonzero first centre block, put
\(x=\lambda P,\ w=\lambda P'+z\) at the original endpoint. Then \(J(t)=\lambda^2
J(p)+\lambda l(z)+J_2(z)\), with \(l\) linear. Let \(b'=b\lambda^2,\
r'=r(\lambda+1)^2\). For \(\lambda\ne0,-1\) the two scalar equations are
\[
 b'+r'=-\mu,\qquad
 r'(j_1-j_0)=-\nu+\mu j_0,\qquad
 j_i=J(p)+\frac{l(z)}{\lambda+i}+\frac{J_2(z)}{(\lambda+i)^2}
 \quad(i=0,1).
\]
Where the scalars are determined, a three-dimensional piece is dense in the three
coordinates \((\lambda,z)\). The function \(r'\) cannot be affine there, since the
second identity at \(z=0\) after clearing denominators would assert \(0=-\Delta\).

The \(t\)-coordinates give three affine directions and the first block of \(rH(t+p)\)
gives \(r'\). Hence the affine span of \(D\) has dimension at least four.
\end{proof}

\begin{lemm}\label{lem:finite-normal-remaining}
The undetermined scalars and zero endpoints in the four-output quadric case obey the
same test after separating the lower-dimensional components.
\end{lemm}

\begin{proof}
If \(j_1=j_0\), compatibility requires \(\mu\ne0\) and, writing
\(k_1=\Delta/\mu\ne0\),
\[
 l(z)=(2\lambda+1)k_1,\qquad J_2(z)=-\lambda(\lambda+1)k_1.
\]
These conditions have dimension at most one in \((\lambda,z)\). If \(l=0\) they fix
\(\lambda\) and a nonzero level of \(J_2\). Otherwise substitute
\(\lambda=(l(z)/k_1-1)/2\) into the second equation. Its nonzero constant term
prevents a polynomial identity in \(z\).

One free scalar thus gives dimension at most two. At \(\lambda=0,-1\) one scalar is
fixed, and the other is determined unless the corresponding endpoint has zero output,
already treated.

If the first centre block vanishes generically on a component, then \(U\) is fixed by
\(\mu+U=0\), precluding dimension three. This accounts for all pieces.

At the two-condition stratum, degrees at most four, five, and six in the
three-dimensional endpoint fibre now give respectively
\[
 (\beta,j)=(4,2),\qquad (9/2,4),\qquad (5,6).
\]
Degree five uses the two further conditions of Lemma~\ref{lem:fouriersupport}. Degree
six uses the four actual affine directions just proved. Each row fits
\(6\beta-j\le24\).

The argument uses vanishing on geometric pieces of a single original sum and applies
to its original Frobenius trace by Lemma~\ref{lem:geomorth}.
\end{proof}

\begin{lemm}\label{lem:finite-normal-ranks}
Positive differential rank gives the required polar displacement bounds. A common
radical line reduces to a ternary system or imposes the extra low-rank conditions
below.
\end{lemm}

\begin{proof}
At \(g_p=\rk dH_p\ge1\) use the polar rank formula of \S\ref{sec:finiteinc}. The
generic rank of \(dH\) is at least three. Thus total polar rank \(R\le4\) imposes at
least one displacement condition.

For \(R\le2\) we need \(g_p=1\) and vanishing of the remaining form on the three-space
\(W_p=\ker dH_p\). If \(H(p)=0,\ p\ne0\), there are three base conditions and at least
two independent quadratic restrictions to \(W_p\), by the finite projective base.
Otherwise \(H(p)\ne0\) and \(p\notin W_p\).

The \(f-1\) independent quadrics with zero polar at \(p\) descend to the quotient by
\(k p\), hence stay independent on \(W_p\).

On each component of $g_p\le1$ in characteristic zero, generic
smoothness bounds the dimension of the restricted image by one.
Each fibre has dimension at most one. Thus there are at least
two further conditions on $p$. Preserve this dimension bound at
the chosen prime.

In either case the displacement codimension is at least five. At \(p=0,\ c\ne0\), the
generic combination has rank at least three by Bertini outside the finite base, as a
quaternary form of rank at most two is singular along at least a line. So rank at most
two here also imposes five conditions.

A nonzero \(p\) with \(g_p=0\) is a common radical direction. There is at most one
such vector dimension by independence, and in the coordinates \((x,z)\) it is the
\(z\)-axis. The ternary quadrics in \(x\) are base-free. Write
\[
 G=\kappa z^3+z^2l_1(x)+zq_2(x)+c_3(x).
\]
If \(\kappa=l_1=0\) the entire cubic has ternary normal system with \(f\) or \(f+1\)
independent outputs. Use Theorem~\ref{thm:eightvars} at five or six and the low-base
cone bound at four. In particular this covers an internal vertex. Otherwise the \(s\)
block variables are essential.

At \(p=p_z e_z\ne0\) there are three conditions on \(p\). With \(\kappa\ne0\) the
\(z^2\) term is nonzero, so rank one requires the whole ternary Schur complement to
vanish, imposing \(f\) independent conditions on \(c\). Also \(F(h)=\kappa
p_z^3\ne0\), precluding the full even scalar sum.

With \(\kappa=0,\ l_1\ne0\) the cross pair gives rank at least two. At rank two the
remaining binary form on \(\ker l_1\) must vanish, imposing at least two independent
conditions on \(c\) by base-freeness.

For all nonzero polars the conditions \(i_0+2R\ge7\), and \(i_0+2R\ge9\) for the full
even scalar sum, have now been checked. The unmasked quadratic estimate applies
directly over the residue field.
\end{proof}

\begin{proof}[Proof of Theorem~\ref{thm:fourfinite}]
Combine the estimates for nonopposite and opposite scalars of
Lemmas~\ref{lem:finite-normal-generic}--\ref{lem:finite-normal-ranks}. The coefficient
and vertex alternatives enter at the last step.

For \(f\ge6\) the effective rank is at least ten outside the ternary cases already
treated, and \(s\theta\ge2\) handles all reduced vertices. For \(f=4,5\) start with
\(d\le7\) and otherwise use the strong coefficient cutoff.

A nonzero short reduced vertex lifts to a true vertex as in \S\ref{sec:polarfive}.
Quotienting its line preserves the geometric effective model and lowers the dimension.
If only the zero shift remains in the vertex, \(n\ge10\) suffices for the diagonal.

Proposition~\ref{prop:budget} proves the theorem on the original height ball.
\end{proof}

\section{Positive-dimensional base loci and linear singular components}\label{sec:linear-components}

We complete the proof of Theorem~\ref{thm:linearall} by studying
the common zeros of the normal quadrics in $\PP^3_{\kkbar}$.
With at most three independent quadrics the effective cubic
has at most seven variables. With at least four, a surface in
the base gives a common plane. In the absence of a surface
each curve component is a line or a plane conic, as we show
in Lemma~\ref{lem:linear-base-geometry}.

We first treat two skew lines and systems through a plane conic.
For a single line we distinguish the presence of isolated base
points and the dimension of the image of the normal map.
We then consider a base plane and the remaining systems of
four quadrics through a conic.

\subsection{Systems through two lines or a plane conic}\label{sec:conicbase}

We next consider two positive-dimensional base loci. The quadrics
through two skew lines are spanned by the four products of
complementary binary coordinates. For a plane conic the space of
quadrics is spanned by an equation of the conic and the products
of the plane equation with linear forms.

\begin{prop}\label{prop:conicbase}
Let \(F=a\cdot H+G\) be a geometric presentation in four normal variables, with
arbitrary residual cubic and arbitrary extra vertex. Each of the following hypotheses
gives \(N_K(V(F),B)\ll_{K,n}B^{n-2}\) for geometrically integral \(V(F)\).
\begin{enumerate}
\item Four independent outputs vanish on two skew lines in \(\PP^3\).
\item Five independent outputs vanish on a plane conic of rank at least two in \(\PP^3\).
\end{enumerate}
The second assertion also holds for a double line as conic if the singular locus has
codimension three in the cubic.
\end{prop}

\begin{lemm}\label{lem:normal-skew-lines}
For two skew base lines the four outputs are binary products and the quarter-scale
estimates apply.
\end{lemm}

\begin{proof}
The quadrics through two skew lines are exactly the four products \(x_i y_j\) of
complementary binary coordinate groups. A shift in \(a\) absorbs every mixed cubic
monomial in \(G\), leaving \(C(x)+D(y)\).

The space \(S=\{x=y=0\}\) in the effective quotient is still the unique linear
component of vector dimension four in the singular locus. For example at \(y=0,\
x\ne0\) one needs \(M^{\mathsf t}x=0,\ \nabla C(x)=0\). If \(C\ne0\), the finite
projective root condition leaves dimension at most three.

If \(C=0\), this is the nonlinear component of the trilinear model of Theorem~\ref{thm:eightvars}. The
other axis gives the same alternatives. Thus the open defined by a nonzero derivative
along \(S\) descends and again means \(x,y\ne0\).

All nonopposite estimates for the trilinear form in Theorem~\ref{thm:eightvars}
concern the dimensions and affine spans of the same maps \(D\). Adding
\(bG(t)+rG(t+p)\) changes none of those bounds, since the affine conditions for a
constant phase have the same linear parts in the actual parameters.

At opposite scalars the polar rank is at least twice \(\rk dH_p\), and at \(p=0\) it
is unchanged. The same diagonal estimate, removal of endpoint conditions and eight-variable inequality prove the
first assertion.
\end{proof}

\begin{lemm}\label{lem:normal-conic-form}
In the five-output conic case there is a descended choice of endpoint open on the
effective quotient, allowing conjugate coefficient spaces.
\end{lemm}

\begin{proof}
For the second assertion write \(t=(x,z)\) with \(z\) ternary. The quadratic ideal of
the conic consists in degree two of the four multiples of \(x\) and a lift of its
ternary quadratic. Hence we may take
\[
 H=(x^2,xz_1,xz_2,xz_3,q(z)),\qquad r_q=\rk q\ge2 .
\]
The nine variables are essential, since \(dH_p=0\) first forces \(p_x=0\) and then its
three mixed entries force \(p_z=0\). We need the hyperplane \(x=0\) over the residue
field.

Relative to the displayed singular vector five-space \(S\), any other singular
five-space projects to a subspace of \(x=q=0\). For a one-dimensional projection
\(kP\) its four-dimensional intersection with \(S\) forces \(\rk dH_{(0,P)}\le1\).
This requires \(P\in\operatorname{rad}q\).

There is at most one such projective direction, and the affine solution space in \(a\)
at \(P\), if it supplies another singular five-space, determines that space uniquely.
A two-dimensional projection requires a plane on the ternary null cone, possible only
at rank two.

The derivatives on this plane span its two independent mixed-output directions and the
final output direction. Their annihilator in \(S\) has dimension two, too small for
the required three-dimensional intersection.

With one space, or if the chosen space descends, the projective base conic spans the
desired plane in the normal quotient. If two presentations are conjugate, \(q\) has
rank two. In coordinates \(q=z_1z_2\) their common four-space of coefficient
directions annihilates the \(xz_3\) output.

Its derivatives on the quotient by the sum of the two spaces are
\(x^2,xz_1,xz_2,z_1z_2\). Their common projective base consists of the two points
spanning the line \(x=0\) there. This recovers the hyperplane over the actual residue
field in this case as well.

All geometric incidence and rank conditions persist at a good prime by
\S\ref{sec:primes}.
\end{proof}

\begin{lemm}\label{lem:normal-conic-centres}
For a conic of rank at least two, the quarter-scale test holds at nonzero and zero
first centre coordinate, with both endpoints on the open.
\end{lemm}

\begin{proof}
Use the endpoint mask \(x\ne0\) and \(\theta=1/4\). Omitted original zeros lie in
\(x=F=0\), of codimension two. At \(x\ne0\) the first four outputs have finite fibres
of size at most two. The single-scalar transform is \(O(Q^5)\) by
Lemma~\ref{lem:geomorth}, giving the required diagonal.

On nonopposite scalars the multiplier is \(Q^3\). At nonzero first centre coordinate
the fibre has dimension at most two. Its coefficient map is injective on the two
endpoint opens, so the geometric degree-four support has codimension at least two by
Lemma~\ref{lem:fouriersupport}.

Together with Lemma~\ref{lem:geomorth} on the original sum, degrees through three and
degree four give \((\beta,j)=(9/2,0)\) and \((5,2)\), respectively. The nine-variable
test is \(5\beta-j\le23\).

At first centre coordinate zero the opens require \(p_x\ne0\). The first four
frequency components equal \(-U(p_x^2,p_x p_z)\), which fixes \(U\) and imposes three
conditions. The remaining centre \(Z\) and ratio \(\rho\) satisfy
\[
 q(Z)=\alpha\,\rho(1-\rho),\qquad
 \alpha=-(v_5+U q(p_z))/U .
\]
In the \(t\)-projection of the coefficient map these four affine coordinates are
recovered by the invertible substitution \(t=(0,Z)-\rho p\). For \(\alpha\ne0\) this
quadric spans affine four-space and is geometrically integral, since its
homogenization has rank \(r_q+2\).

At \(\alpha=0,\ r_q=3\) the cone still spans and is integral. At \(\alpha=0,\ r_q=2\)
each component spans an affine three-space and \(v_5\) gives an additional equation.
Thus degree six requires at least seven joint conditions in all cases.

Degree five requires at least \(3+2\) by Lemma~\ref{lem:fouriersupport}. Degrees at most
four already have the three original conditions. This gives \((6,7),(11/2,5),(5,3)\),
each within the nine-variable test. The phase \(G\) is unrestricted.
\end{proof}

\begin{lemm}\label{lem:normal-conic-opposite}
For this conic the deleted endpoints and unmasked opposite-scalar terms satisfy the
original-box bound.
\end{lemm}

\begin{proof}
For opposite scalars each removed endpoint contributes \(O(B^{n-2}/Q+B^{n-1}/Q^2)\) if the
translated difference restricts to a nonzero polynomial on that hyperplane. At
\(p_x\ne0\) the coefficient of the first \(a\)-coordinate there is \(\pm p_x^2\).

At \(p_x=0,\ p_z\notin\operatorname{rad}q\), the last coefficient has nonzero linear
part in \(z\). Otherwise identical vanishing on \(x=0\) requires at least one further
equation on the last coefficient displacement, which multiplies \(q(z)\).

The exceptional displacements therefore have codimension at least \(1+r_q+1\ge4\),
sufficient for the larger error \(O(B^{n-1}/Q)\). These point counts use the descended
hyperplane in the original grid.

For the unmasked polar at \(p_x\ne0\) the rank \(R\) is at least eight. At \(p_x=0,\
p_z\notin\operatorname{rad}q\) the cross block has rank two, giving \(R\ge4\) and one
displacement condition. At \(p_z\ne0\) in the radical there are already \(1+r_q\)
conditions.

Rank two requires the restriction to \(x=0\) of the remaining quadratic to vanish,
imposing at least one more on the last coefficient displacement. At \(p=0\) there are
four conditions and \(R\ge1\) for a nonzero effective shift.

Thus \(i_0+3R/2\ge11/2\) and \(i_0+3R/2\ge7\) in the full even case, precisely the
tests of Lemma~\ref{lem:opposite-eight-nine}. The effective rank satisfies \(9\theta>2\). Adding
vertices and applying Proposition~\ref{prop:budget} proves the rank-at-least-two case.
\end{proof}

\begin{lemm}\label{lem:normal-double-line}
For a double line the extra polar condition on its two-dimensional radical is proper,
and the remaining centre pieces have the required codimensions.
\end{lemm}

\begin{proof}
For the double line take \(q=z_1^2\) and \(C(z)=G(0,z)\). The condition
\[
       D_P C\in k z_1^2,\qquad P\in\operatorname{rad}q
\]
is proper on the indicated two-space. Otherwise both partials in \(z_2,z_3\) are
multiples of \(z_1^2\), so \(C=z_1^2 l(z)\). In that case all of \(G\) can be absorbed
by the outputs.

On \(x=z_1=0\) singularity then requires only \(a_3z_2+a_4z_3=0\), giving an affine
singular set of dimension six in the nine-variable block, contrary to singular
codimension three. At \(p_x=0,\ P\in\operatorname{rad}q\), the leading term on the
endpoint hyperplane is \(c_5 q+D_P C\).

Its vanishing imposes the displayed additional condition on \(P\) and then fixes
\(c_5\). This gives four displacement conditions both for mask failure and for rank
two at nonzero \(P\).

At \(\alpha\ne0\) the homogenized centre quadric has rank three, and at \(\alpha=0\)
its reduced space spans an affine three-space. Thus the same degree bounds hold.
\end{proof}

\begin{proof}[Proof of Proposition~\ref{prop:conicbase}]
Apply Lemmas~\ref{lem:normal-skew-lines}--\ref{lem:normal-double-line}. For the double
line we still have to descend its open and to count the removed endpoints.

For descent in this last case each conjugate of \(S\) is a maximal singular component,
by the stipulated singular dimension. Relative to any conjugate \(S_i\) the hyperplane
\(x_i=0\) is intrinsic.

Indeed, in its four normal variables \(x_i\) is the unique line of linear forms all of
whose linear multiples belong to the output system. Modulo \(x_i\), the system has
dimension one, whereas the multiples of a different linear form have dimension three
there.

The preimage of the base line for \(S_i\) contains the whole singular locus, and lies
in \(x_i=0\). In particular each of these boundedly many hyperplanes contains the
chosen \(S\). Use the complement of their union. It descends and depends only on
normal coordinates for \(S\).

Intersecting the preceding centre pieces with these opens preserves the bounds on
dimension and on the affine span of surviving top components. Each removed hyperplane
and its exceptional displacements satisfy the preceding opposite-scalar counts in its
own geometric coordinates.

Bounded unions preserve the estimates on the original grid.
\end{proof}

\subsection{A single base line and the fibres of the quadratic map}\label{sec:single-base-line}

Suppose now that the reduced base consists of one line. A nonzero
fibre of the affine map $H$ may contain a surface. We first give
the estimate when $H$ is generically finite and all such fibres
have dimension at most one. We then determine when a surface
can occur.

\begin{prop}\label{prop:oneline}
Suppose \(4\le f\le 7\), the common projective base of the four-variable quadrics is
set-theoretically a single line, \(H\) is generically finite, and every nonzero
geometric affine output fibre has dimension at most one.

For the geometric presentation of Theorem~\ref{thm:fourfinite}, with arbitrary \(G\)
and vertex, \eqref{eq:dimension-growth} holds. For \(f\ge6\) the bound is
\(O_{K,n}(B^{n-2})\).
\end{prop}

\begin{lemm}\label{lem:one-line-open}
Under the hypotheses of Proposition~\ref{prop:oneline} the coefficient spaces and
their conjugates give a descended open with error \(O(B^{n-2}/Q)\) per
opposite-scalar shift.
\end{lemm}

\begin{proof}
Let \(S\) be the vector \(f\)-space of coefficient coordinates, and write the normal
coordinates as \((x,z)\) with \(x,z\) binary and the base \(x=0\). Then
\(H=C(x)+M(x,z)\) with \(C\) quadratic and \(M\) bilinear. There is no common radical
by generic finiteness.

The differential at a general \((0,z)\) has rank two. Otherwise all matrices
\(M(-,z)\), with two columns, have rank at most one. Such a pencil has common image
line or common kernel line, by taking the minors of two pure tensors and their sum.

In the first case varying \(z\) at fixed \(x\) gives at most one output dimension, so
the full image has dimension at most three. In the second case fix nonzero \(x_*\) in
the common kernel. Then \(H(x_*,z)=C(x_*)\) for every \(z\).

This is either a nonzero surface fibre or an additional base point, both excluded.
Thus the rank-one directions on the base are finite.

General rank two there, rank at least one everywhere off zero there, and the linear
equations on the \(a\)'s show that the affine singular locus has dimension at most
\(f\). At \(t=0\) it contains \(S\), and on the base strata its dimension is at most
\(2+f-2\) or \(1+f-1\).

In particular the singular \(f\)-spaces are maximal components and there are boundedly
many.

There is a descended mask even for a conjugate system of spaces. For each residue
Frobenius conjugate \(S_i\) of \(S\), the common zero locus of its directional
derivatives is a linear space \(P_i\) of codimension two, since its projective base is
one line.

It contains the whole singular locus, hence contains \(S\). The complement of the
union of the \(P_i\)'s is defined over the residue field, depends only on the normal
coordinates for \(S\), and is contained in \(H(t)\ne0\).

Preserve the geometric hypotheses, including the nonzero-fibre condition, by
constructibility at the chosen prime. This mask omits \(O(B^{n-2})\) original vectors.
For opposite scalars, removing both endpoint conditions introduces an error of \(O(B^{n-2}/Q)\) per shift.
\end{proof}

\begin{lemm}\label{lem:one-line-fibres}
On that open, nonopposite scalars and the diagonal obey the four-normal bounds even
when the centre is on the base line.
\end{lemm}

\begin{proof}
On the retained nonopposite endpoints \(D=(rH(t+p),t)\) is injective. At nonzero
centre output the exceptional cone of positive-dimensional nonzero levels has
dimension at most two and inverse image of dimension at most three.

Thus the three-dimensional piece has \(f-1\) conditions on \((p,v)\) as in
\S\ref{sec:fourfinite}. At zero centre output the centre lies on \(x=0\). If
\(H(p)=0\), so does \(p\), and both endpoints are excluded. Otherwise \(v=-UH(p)\)
fixes \(U\) and imposes \(f-1\) conditions.

At most the two centre coordinates and one scalar remain. The same table and the same
total incidence bound therefore apply. In the single transform there are at most two
dimensions in the scalar and the nonzero output fibre, and the output lies in the
four-dimensional image cone.

This gives the diagonal estimate there as well.
\end{proof}

\begin{proof}[Proof of Proposition~\ref{prop:oneline}]
It remains after Lemmas~\ref{lem:one-line-open}--\ref{lem:one-line-fibres} to bound
the rank of the unmasked polar.

For the unmasked polar, \(g_p=\rk dH_p\ge1\) at \(p\ne0\) and is four generically. At
\(g_p=1,\ H(p)\ne0\), the restricted image dimension and nonzero-fibre bound give at
least two conditions on \(p\), and vanishing on the kernel imposes \(f-1\) further
conditions as before.

At \(g_p=1,\ H(p)=0\) there are three conditions on \(p\). Its differential kernel is
the three-space \(x\in kx_*\) for a fixed direction \(x_*\). At least two independent
quadrics restrict there.

Otherwise their common zero set on that three-space forces their sole nonzero
quadratic to be a multiple of the square of the coordinate along \(x_*\), since its
only projective zeros lie on \(x=0\). This would give the prohibited nonzero surface
fibre at fixed \(x=x_*\).

Finally a general combination of the quadrics has rank at least three, by Bertini away
from the base. If its rank were at most two, its singular line would be the entire
base line and all such general combinations would use only the two \(x\)'s. This
contradicts \(f\ge4\).

These are precisely the required bounds for \(R=1,2,3,4\) in \S\ref{sec:fourfinite}.
The diagonal or short-vertex argument there and Lemma~\ref{lem:geomorth} give the
stated number-field estimates.
\end{proof}

\begin{prop}\label{prop:fiveline}
With five independent quaternary outputs, singular codimension three and projective
base set-theoretically a single line, \eqref{eq:dimension-growth} holds for arbitrary
vertex and every fixed \(K\).
\end{prop}

\begin{lemm}\label{lem:five-line-polar}
A generically finite five-output map with a nonzero surface fibre is the double-line
system. In the smaller-image case the four normal variables reduce to a ternary
quadratic system with a common radical coordinate.
\end{lemm}

\begin{proof}
For a generically finite system with a nonzero surface fibre, write \(H\) as the
projection of \(V(x,z)=(xx^{\mathsf t},x\otimes z)\) by a vector two-space \(N\), in
coordinates with base \(x=0\). Off the base the unprojected map has finite fibres.

Its image closure thus contains the entire affine plane above the prescribed nonzero
output. By homogeneity it contains the three-dimensional vector span of this plane and
\(N\). The first symmetric block therein lies on the binary square cone, where a
vector subspace has dimension at most one.

It is nonzero since a dense part of the plane has actual lifts off the base. Hence the
whole three-space is $\langle x_*x_*^{\mathsf t}\rangle\oplus(x_*\otimes k^2)$,
since the mixed block at a general lift has first factor $x_*$.

A member of \(N\) with nonzero first block would lift to an additional base direction,
by taking a square root and then solving for \(z\). Thus \(N=x_*\otimes k^2\). This is
exactly the double-line system in Proposition~\ref{prop:conicbase}.

All other generically finite cases use Proposition~\ref{prop:oneline}.

If the map has smaller image, its projective image is a surface. A spanning curve in
\(\PP^4\) would have degree at least four while a general source line has image of
degree at most two. A general plane maps dominantly to the surface by intersecting
general fibre curves.

Its two general conics intersect at the base-line point, leaving degree at most three
for the map degree times the surface degree. Spanning gives surface degree at least
three.

As in the general-plane argument of \S\ref{sec:dseven}, this forces map degree one, a
general fibre line, and independent conormals at the general point of the base line.
The quadratic on a fibre line has either two distinct base points or a double base
point.

The former would give the base line itself, and at a general conormal-rank-two point a
double zero would likewise force the fibre line to be tangent to the base line. Thus
general fibre lines go through a fixed exceptional point on that line, by finiteness
and irreducibility.

Their ratios are constant in its coordinate and the collectively coprime quadrics omit
that coordinate in characteristic zero, as in \S\ref{sec:dseven}.
\end{proof}

\begin{lemm}\label{lem:five-line-model}
For that ternary system, the residual cubic and the scalar-centre fibres at
nonopposite scalars give the nine-variable bounds.
\end{lemm}

\begin{proof}
In the remaining ternary system a nonempty projective base forces the annihilator of
the five outputs to be a square. Write
\[
 H=(X X^{\mathsf t},zX),\qquad t=(X,z,w),\quad X\text{ binary}.
\]
Here \(w\) is the common radical coordinate of the quadrics. If \(G\) is at most
linear in \(w\), the full cubic has a ternary normal system with at least five
outputs, covered by Theorem~\ref{thm:eightvars}.

Otherwise the common radical axis off the origin has no singular points, by a nonzero
\(w^3\) or \(w^2 l(X,z)\) term. Use the complement of the union of the linear
preimages of the base line for the Frobenius conjugates of \(S\), as in
Proposition~\ref{prop:oneline}.

Every nonzero output has only \(w\) free, by the finite nonzero fibres of the ternary
map. The same diagonal and the zero-centre argument of that proposition apply.

For nonopposite scalars a three-dimensional centre piece with nonzero output requires
\(v+UH(p)\) to stay in the image closure for all \(U\). At \(p_X=0\), \(v\) lies in
its three-dimensional image cone and \(p_X=0\) gives two more conditions. At
\(p_X=P\ne0\), a proportional \(v\) gives four.

Otherwise the binary determinant along the line forces \(v=(\mu PP^{\mathsf t},\eta
P)\), with \(\eta-\mu p_z\ne0\), as in Lemma~\ref{lem:five-output-lines}.

The endpoint equations of Lemma~\ref{lem:five-output-chart} give the same two independent
coordinates \((\lambda,y)\), with \(X=\lambda P,\ z=y+p_z\lambda\), and the additional
free coordinate \(w\). The endpoint masks can only shrink this open.

The affine span of \(D\) is at least four, since the coefficient of \(PP^{\mathsf t}\)
in \(rH(t+p)\) equals \(-\mu(\lambda+1)+(\eta-\mu p_z)\lambda(\lambda+1)/y\),
independent modulo affine functions of \(\lambda,y,w\).

At base codimension three the top degree therefore has total codimension at least
seven, and degree five has at least five by Lemma~\ref{lem:fouriersupport}. With four
base conditions the usual top-degree count suffices. All give \(6\beta-j\le29\).
\end{proof}

\begin{proof}[Proof of Proposition~\ref{prop:fiveline}]
By Lemmas~\ref{lem:five-line-polar}--\ref{lem:five-line-model} it suffices to control
the opposite scalars in the remaining ternary model.

At opposite scalars a nonzero ternary part of \(p\) gives differential rank at least
two by projection of the ternary square map, and generic rank three. With only
\(p_w\ne0\) the \(w^3\) and \(w^2 l\) cases of \S\ref{sec:fourfinite} give its rank
bounds.

In the latter case the restrictions to the binary \(\ker l\) span at least two
quadrics since the ternary system has codimension one in all ternary quadrics. At
\(p=0\) that system has a rank-three member.

Removal of the codimension-two masks and the short-vertex induction for nine effective
variables give the assertion.
\end{proof}

\begin{prop}\label{prop:onefour}
In singular codimension three, a geometric presentation with \(H=(x^2,y^2,yz,yw)\) has
the bound \(O_{K,n}(B^{n-2})\) for arbitrary \(G\) and vertex.
\end{prop}

\begin{lemm}\label{lem:one-four-mask}
For \(H=(x^2,y^2,yz,yw)\) the nonzero-\(y\) restriction descends after taking its
conjugates and the excluded points contribute \(O(B^{n-2})\). At two retained endpoints the nonopposite rows
obey \(5\beta-j\le19\).
\end{lemm}

\begin{proof}
There are eight effective variables by independence and the absence of a common
radical. Relative to the given coefficient space \(S\) the base is one line. At its
general point the kernel of \(dH\) is \(y=0\), so this hyperplane is intrinsic to the
presentation.

Each residue Frobenius conjugate of \(S\) is a maximal singular component by the
codimension assumption. The preimage of the base line of each conjugate contains the
whole singular locus and lies in its corresponding hyperplane.

Consequently deleting all these hyperplanes gives a descended open depending only on
the normal coordinates for \(S\), as in Proposition~\ref{prop:conicbase}. Their proper
cubic sections contribute \(O(B^{n-2})\) on the original grid.

Take \(\theta=1/4\). On \(y\ne0\) each nonzero output fibre is finite, since \(y,z,w\)
are recovered up to a sign and the square of \(x\) is specified. The single transform
is \(O(Q^4)\). Its diagonal suffices since the essential rank is eight. For
nonopposite scalars the multiplier is \(Q^2\).

At nonzero centre \(y\) the fibre dimension is at most two. Degrees up to three give
\(\beta\le7/2\), and degree four requires at least two conditions on the frequencies by the injective
endpoint map.

At zero centre \(y\) the opens require \(p_y\ne0\), and the last three components of
\(v\) fix \(U\) with two conditions. The centre satisfies
\(X^2=\alpha\,\rho(1-\rho)\), where \(\alpha=-(v_1+Up_x^2)/U\), and the other two
centre coordinates \(Z,W\) are free.

At \(\alpha\ne0\) the conic is geometrically integral and spans its plane, so the
endpoint \(t\), which recovers \(X,Z,W,\rho\), spans affine four-space. At
\(\alpha=0\) the underlying three-space spans three directions and \(v_1\) supplies
one more condition.

Degree six thus gives \((\beta,j)=(5,6)\), degree five gives \((9/2,4)\) by
Lemma~\ref{lem:fouriersupport}, and the smaller degrees give at most \((4,2)\). All
satisfy \(5\beta-j\le19\).
\end{proof}

\begin{proof}[Proof of Proposition~\ref{prop:onefour}]
Use Lemma~\ref{lem:one-four-mask} for the diagonal and nonopposite terms. For opposite
scalars the polar and the endpoint deletion can be tested on each removed hyperplane.

At \(p_y\ne0\) the polar cross block has rank at least three, and the difference on
either removed hyperplane has nonzero coefficient on the \(y^2\)-variable. At
\(p_y=0,\ p_x\ne0\) its restriction has nonconstant coefficient on the
\(x^2\)-variable.

Here the cross rank is at least two unless \(p_z=p_w=0\). In that last case there are
three displacement conditions and the restrictions \(y^2,yz,yw\) to the differential
kernel are independent, so a rank-two polar imposes at least six conditions.

At \(p_x=p_y=0,\ P=(p_z,p_w)\ne0\), the cross rank is one. Put
\(C(x,z,w)=G(x,0,z,w)\). Both polar rank two and identical vanishing on the endpoint
hyperplane require \(D_PC+c_1x^2=0\), where \(c_1\) is the displacement along the
first coefficient.

The condition \(D_PC\in k x^2\) is proper on the binary \(P\)-space. Otherwise \(C=x^2
l(x,z,w)\), and every monomial of \(G-C\) can also be absorbed by the four outputs. On
\(x=y=0\) the resulting cubic is singular whenever \(a_3 z+a_4 w=0\), giving singular
codimension at most two.

Hence these critical shifts satisfy four conditions including the equation on \(c_1\).
When \(p=0\), four displacement conditions already suffice. This proves both quadratic
rank tests of Lemma~\ref{lem:opposite-eight-nine} and the \(L^{-4}\) saving for any identically
vanishing endpoint restriction.

On all other shifts the intersection cut by that restriction has codimension two.
Summing over the bounded set of conjugate hyperplanes and applying the original grid
estimate finishes the proof.
\end{proof}

\begin{exem}
Even on a linear singular five-space the choice of endpoint open matters. For example,
write \(H=(x^2,y^2,yz,yw)\) and \(G=z^3+w^3\). The projective base is the line
\(x=y=0\), the map has generic rank four, and the level \((1,0,0,0)\) contains the
plane \(x=1,y=0\).

The effective cubic has eight variables. It is integral since its coefficient quadrics
are coprime, and its singular locus is the coefficient space, since the
\(z,w\)-derivatives force \(z=w=0\) on the base. Two additional vertex variables give
an eightfold of singular codimension three.

For \(p_y=0,\ p_x\ne0,\ v=(v_1,0,0,0)\), a generic scalar pair leaves both \(z,w\)
free and fixes the square of the centre \(x\). Both endpoint outputs are generically
nonzero. The scalar-centre piece has dimension four and its base has codimension four.

Its coefficient map spans only four affine directions, coming from \(t_x,t_z,t_w\) and
the first coefficient output. At \(\theta=1/5\), a full \(Q^6\) would need twelve
joint conditions.

Proposition~\ref{prop:onefour} removes this piece by requiring the two
\(y\)-coordinates to be nonzero and counting the omitted endpoints.
\end{exem}

\subsection{A base line with isolated points}\label{sec:linepoints}

What additional information does an isolated point
outside a base line provide? The polar at this point detects
both directions of the line. When there are four independent
quadrics, a contracted plane will require a further restriction
at the two endpoints.

\begin{theo}\label{thm:linepoints}
Suppose \(F=a\cdot H(t)+G(t)\) geometrically, with four normal variables, \(f\)
independent outputs and arbitrary extra vertex coordinates.

Assume that the cubic is geometrically integral, its singular locus has codimension
three in the cubic, and the reduced geometric projective base is a line together with
a nonempty finite set of points outside it. Then \eqref{eq:dimension-growth} holds
over every fixed number field.

With a single base line and no outside points the same assertion holds if the normal
map is generically finite onto its image.
\end{theo}

Work first over an algebraic closure in characteristic zero. Write \(B_0\) for the
two-dimensional vector plane of the unique base line. For a base vector \(u\) outside
\(B_0\) the map \(dH_u|_{B_0}\) has rank two. Indeed \(H(z+\lambda u)=\lambda
dH_u(z)\) for \(z\in B_0\).

A nonzero kernel vector would give a second projective base line, joining that vector
to \([u]\). For \(f\le3\) the base of the cubic cone has dimension at most five.

At \(f\ge6\) the conclusion for an outside point already follows in the cases below,
and \(f\le6\) there, since all outputs vanish on both the line and the point. We treat
the larger fibres explicitly for \(f=4\).

\begin{lemm}\label{lem:line-point-tensors}
With a line and an outside point, the normal system is a quotient of the six tensors
below. Its generic rank is four and the differential is injective on the base-line
directions at the isolated point.
\end{lemm}

\begin{proof}
Choose one outside point. Take binary coordinates \((s,t)\) modulo \(B_0\) and
\(z=(z_1,z_2)\) along it, so the point is \([1:0:0:0]\). The full system of quadrics
through the line and point consists of the six entries of
\[
                 (s,t)^{\mathsf t}(t,z_1,z_2).
\]
Our system is the projection of these tensors with vector kernel \(N\) of dimension
\(6-f\). The matrix map is finite-to-one on \(t\ne0\) by the entries
\(t^2,st,tz_1,tz_2\).

Its projective image is dense in the Segre \(\PP^1\times\PP^2\), as is seen by
matching the two displayed copies of \(t\) on the open where both are nonzero. At
\(t=0\) the restriction of the projection to the two coordinates \(sz_i\) is injective
by the preceding differential.

Every nonzero affine level on this hyperplane therefore has dimension at most one.

We claim that the projected map has generic affine rank four for \(4\le f\le6\). For
general projective \(u\in\PP^1\) the plane \(\PP(u\otimes k^3)\) maps to a plane
unless \(N\) meets \(u\otimes k^3\) nontrivially.

If it maps to a plane for general \(u\), a surface image would itself be a plane, by
irreducibility, contradicting the independence of the \(f\) outputs. In the other case
\(\PP(N)\) must be a line consisting of rank-one tensors with varying first factor.

The sum of two pure tensors of independent left and right factors has rank two, so
\(N=k^2\otimes v_*\). If the first coordinate of \(v_*\) is zero this contradicts the
injectivity on \(sz_i\). Otherwise \((t,z_1,z_2)\) proportional to \(v_*\) gives
another base line. This proves the claim.
\end{proof}

\begin{lemm}\label{lem:line-point-plane}
A nonzero level of dimension two, with a base line alone or with the isolated point,
forces one of the displayed four-output contracted-plane forms.
\end{lemm}

\begin{proof}
On \(t\ne0\) a projected nonzero level has dimension at most one if \(\dim N\le1\).
For \(f=4\) a two-dimensional level requires the entire affine plane above its output
to lie in the rank-one tensor cone, by finiteness on this chart.

Homogeneity puts the three-dimensional vector span of the plane in the same cone. Such
a subspace is \(u\otimes k^3\) by the pure-tensor observation. In particular
\(N\subset u\otimes k^3\). The \(t\)-coordinate of \(u\) is nonzero by injectivity on
\(sz_i\).

If the first right coordinate does not vanish identically on \(N\), an open of
\(\PP(N)\) lifts to base points with \(t\ne0\) by the Segre chart. This would be
another base curve. Hence \(N=u\otimes\{v_1=0\}\), with \(v_1\) the first right
coordinate.

Writing \(x\) for a linear form on \((s,t)\) with kernel \(u\), and \(y=t\), the four
outputs are equivalent to
\begin{equation}\label{eq:linepointmodel}
                          xy,\quad y^2,\quad xz_1,\quad xz_2 .
\end{equation}

For a base line alone, write the four outputs as \(C(x,y)+M(x,y)z\). More generally
this description holds for any \(f\). Generic finiteness requires the matrix \(M\) to
have generic rank two.

Also \(C(q)\notin\operatorname{im}M(q)\) at every nonzero binary direction \(q\), or
an outside base point would exist. On \((x,y)=\lambda q\), a prescribed affine level
fixes \(\lambda^2\) in the quotient by \(\operatorname{im}M(q)\).

Thus the regular directions contribute at most one fibre dimension, and the finitely
many rank-one directions also contribute at most one. A nonzero surface fibre requires
\(M(q)=0\). All entries of \(M\) then share a single linear factor \(x\).

For \(f\ge5\) a surface fibre of a four-normal system with a single line is already
treated at five outputs by Proposition~\ref{prop:fiveline}. In fact in this case,
since the mixed span has dimension two, all remaining independent outputs are pure
binary quadrics, so \(f\le5\).

At four outputs a change of output basis gives
\begin{equation}\label{eq:contractplane}
 H=(A(x,y),B(x,y),xz_1+C_1(x,y),xz_2+C_2(x,y)),
\end{equation}
where \(A,B\) are independent. The direction \(x=0\) is the unique zero of the mixed
matrix, intrinsically the pairing of \(B_0\) with the two-space of directions modulo
\(B_0\). In \eqref{eq:linepointmodel} the same description applies.

In both cases \(e=H(0,1,0,0)\ne0\), since otherwise the entire plane \(x=0\) would be
in the base.
\end{proof}

\begin{lemm}\label{lem:line-point-endpoint}
If nonzero fibres have dimension at most one, a descended endpoint open suffices for
the diagonal and the nonopposite terms away from \(v=H(p)=0\).
\end{lemm}

\begin{proof}
With a single line Proposition~\ref{prop:oneline} applies. With outside points, work
geometrically at a good prime preserving the hypotheses above by \S\ref{sec:primes}.
For each conjugate \(S_i\) of the coefficient space, omit the inverse image of its
base line.

These are boundedly many codimension-two spaces. Indeed after taking out the extra
vertex each \(S_i\) is an entire singular component by the codimension hypothesis.
Relative to any presentation, a singular \(f\)-space cannot project to an isolated
base direction.

Its \((f-1)\)-space in the coefficient coordinates would have to annihilate \(dH_u\),
which has rank at least two there. Thus every omitted space contains the original
coefficient space. Their union descends and its tests depend only on the four normal
coordinates in the chosen presentation.

On the original grid it contributes \(O(B^{n-2})\), and at opposite scalars its deletion
introduces an error of \(O(B^{n-2}/Q)\) per shift.

Use \(\theta=1/5\) and the \(f+4\) variable test \(6\beta-j\le5f+4\) of
\S\ref{sec:fourfinite}. For the single transform the nonzero levels have dimension at
most one, and at zero output only finitely many radial lines survive.

The scalar and normal incidence thus has dimension at most two, and the output lies in
a cone of dimension at most four. The diagonal estimate there applies.

For two nonopposite scalars the effective multiplier is \(Q^{f-2}\). At an actual
endpoint of zero output only finitely many radial lines survive. With exactly one zero
endpoint a scalar is fixed once the point is given and the other is free, so the
dimension is at most two.

The general incidence dimension ten gives the required \(f-4\) base conditions in
dimension two. With two zero endpoints a three-dimensional piece requires \(v=0\) and
\(p\) on one of the finitely many radial lines, as in \S\ref{sec:fourfinite}.

On two nonzero endpoints the actual coefficient map \(D=(rH(t+p),t)\) is injective and
the freely varying twists are the coefficient displacement and normal frequency. Here
\(r=\rho\sigma\). At nonzero centre output the three-dimensional pieces have at least
\(f-1\) base conditions.

Indeed the closure of the exceptional nonzero levels of the generically finite map has
dimension at most two and inverse image of dimension at most three away from the zero
level. Its closure with zero still has inverse image of dimension at most three,
including the two-dimensional zero level.

The line \(v+U H(p)\) must lie in that cone. At zero centre output with \(H(p)\ne0\),
\(U\) is fixed, \(v\) is proportional to \(H(p)\), and the dimension is at most three.
The degree bounds in \S\ref{sec:fourfinite} now apply to all these pieces.
\end{proof}

\begin{lemm}\label{lem:line-point-largest}
At \(v=H(p)=0\), the four-dimensional incidence has enough independent endpoint
directions for all three highest rows.
\end{lemm}

\begin{proof}
It remains to take \(v=H(p)=0\). If the centre runs along an isolated radial line its
dimension including scalars is at most three and there are at least \(f+2\)
conditions. If the centre \(T\) belongs to \(B_0\) and \(p\in B_0\), the endpoints are
deleted.

Otherwise \(p\) belongs to a punctured isolated radial line, giving \(f+3\) base
conditions. On this four-dimensional piece the actual map is
\[
                    D=(U dH_p(T),\,T-\rho p).
\]
The second block spans three affine directions. Varying \(U\) adds two independent
first-block directions by injectivity of \(dH_p|_{B_0}\). More explicitly, a constant
affine functional on the image must first annihilate \(dH_p(B_0)\) and then annihilate
\(B_0+kp\) in the second block.

The assertion holds on every surviving four-dimensional component, since it is dense
in the parameter product. Degrees through six, seven and eight therefore give
\[
 (f+1,f+3),\qquad (f+3/2,f+6),\qquad (f+2,f+8)
\]
as upper amplitude and lower codimension, by Lemma~\ref{lem:fouriersupport}. The
respective values of \(6\beta-j\) are \(5f+3,5f+3,5f+4\).
\end{proof}

\begin{lemm}\label{lem:line-point-rank}
For these fibres the opposite-scalar rank and deletion estimates also hold on the
original grid.
\end{lemm}

\begin{proof}
For the opposite scalars let \(g=\rk dH_p\). It is four generically and is positive at
\(p\ne0\) by generic finiteness.

At \(g=1,\ H(p)\ne0\) use the two displacement conditions from the image and fibre
dimensions, and the \(f-1\) independent restrictions to \(\ker dH_p\), as in
\S\ref{sec:fourfinite}. At \(H(p)=0,\ g=1,\ p\ne0\) the point is on \(B_0\). Its
general differential there has rank two.

Otherwise the pencil \(M(-,z)\) would have a common image line or kernel line by the
pure-tensor argument. The first case precludes generic finiteness.

In the second a fixed nonzero pair of normal coordinates gives an entire \(z\)-plane
of constant output, impossible both for a nonzero level and for this base. Thus there
are three displacement conditions on this exceptional \(p\).

On its three-dimensional differential kernel the restricted quadrics vanish on
\(B_0\). If they spanned at most one direction, their common zero set there would be
the whole plane projectively, or contain a second base line, or be a double line.

In the double-line case they are all multiples of one square and give a nonzero
surface fibre on fixing its linear factor. Hence at least two independent restrictions
remain. Rank at most two of the polar requires at least five conditions.

At \(p=0\) a general combination has rank at least three, since by Bertini its
singular line at rank two would have to be the base line, forcing the whole system to
have a common radical. The rank-one alternative would have an entire singular plane.

These estimates give \(i_0+2R\ge7\) and the full even test \(i_0+2R\ge9\) at polar
rank \(R\). The diagonal and short-vertex induction are those of
Theorem~\ref{thm:fourfinite}. This proves the result when the nonzero fibres have
dimension at most one.
\end{proof}

\begin{lemm}\label{lem:contracted-centres}
For the contracted-plane models at four outputs, the endpoint hyperplane can be
omitted by the grid estimate. The nonopposite rows meet the quarter-scale test away
from \(X=0,H(p)\in ke\).
\end{lemm}

\begin{proof}
It remains to treat \eqref{eq:contractplane} with a single base line, or
\eqref{eq:linepointmodel} with an outside point. Use the endpoint condition \(x\ne0\),
and add \(y\ne0\) in \eqref{eq:linepointmodel}.

In the latter case \(y=0\) is the span in the normal space of the base line and its
unique isolated point. Both hyperplanes contain \(B_0\). The hyperplane \(x=0\) is
intrinsic to the mixed matrix.

The union of all their residue conjugates therefore descends and depends only on
normal coordinates, by the singular-space argument above. Proper hyperplane sections
of the reduced cubic contribute \(O(B^{n-2})\).

On this open the pair of pure outputs has bounded nonzero fibres in \((x,y)\), and
division by \(x\) determines \(z\). For a single base line the pure pair cannot vanish
at \(x\ne0\), since the two mixed entries can then be set to zero. The single
transform is \(O(Q^4)\).

Use \(\theta=1/4\) with the eight-variable test \(5\beta-j\le19\). The eight variables
are essential by generic finiteness and output independence.

Write \((X,Y,Z)\) for the centre, \(Z\) binary. At \(X\ne0\) a nonzero pure output
fixes finitely many \((X,Y)\) per scalar pair. A zero pure output here can occur only
in \eqref{eq:linepointmodel}, with \(Y=0\). Its two \(y\)-endpoint opens require
\(p_y\ne0\), so the \(y^2\) component fixes \(U\).

Only the ratio and \(X\) remain. In either case the incidence has dimension at most
two and the injective two-endpoint map gives \((7/2,0)\) in degrees through three and
\((4,2)\) in degree four, including the multiplier \(Q^2\).

At \(X=0\) we have \(p_x\ne0\) and \(\sigma Y^2 e=-v-UH(p)\). If \(H(p)\notin ke\),
then \(U\) is unique and \(v\) lies in a specified two-space, giving two frequency
conditions. The remaining equation is \(Y^2=\alpha\rho(1-\rho)\), and \(Z\) is free.

At \(\alpha\ne0\) the affine span of the conic times the \(Z\)-plane has dimension
four in the actual endpoint coordinates, since \(p_x\ne0\) recovers \(\rho\). At
\(\alpha=0\) the reduced space spans three directions and \(v=-UH(p)\) gives one extra
frequency condition.

Thus degrees through four, five and six give \((4,2),(9/2,4),(5,6)\).
\end{proof}

\begin{lemm}\label{lem:contracted-largest}
On the remaining centre locus \(H(p),v\in ke\), six joint conditions and the affine
span of the endpoint map give the three highest rows.
\end{lemm}

\begin{proof}
If \(H(p)\in ke\) we need \(v\in ke\). These are six joint conditions on this piece.
Indeed if the first two entries of \(e\) vanish, the independent pure quadrics span
\(x\langle x,y\rangle\), precluding \(H(p)\in ke\) at \(p_x\ne0\).

Otherwise proportionality of the two pure outputs to their fixed values at \((0,1)\)
is a nonzero binary quadratic condition. At fixed \(p_x,p_y\), the proportionality
scalar and then the two \(p_z\)'s are determined. This argument includes \(H(p)=0\).

The incidence now has dimension at most four, since \(Y^2\) is fixed at each scalar
pair. On any four-dimensional component the ratio and \(U\) range densely in the
scalar plane, and both \(Z\)'s are free. The original endpoint gives the three
independent directions \(\rho,Z_1,Z_2\).

The last two entries of \(rH(t+p)\) have respective \(Z_i\)-coefficients \(U p_x\).
Thus the affine span in the actual twist variables has dimension at least five.

In detail, a constant affine functional would have to annihilate separately its two
coefficients on these last entries and its two coefficients on the endpoint \(Z\)'s,
by comparing coefficients in \(Z\) at varying \(U\). The independent endpoint
coordinate \(-\rho p_x\) supplies the fifth direction.

This also holds on opens of each reduced top component. Degrees through six, seven and
eight consequently give
\[
                         (5,6),\qquad(11/2,9),\qquad(6,11).
\]
Degrees above six vanish on the smaller components. These and all preceding rows
satisfy the quarter-scale test.
\end{proof}

\begin{lemm}\label{lem:contracted-polar}
The unmasked opposite-scalar term meets both polar rank tests, including the locus of
binary radical directions.
\end{lemm}

\begin{proof}
Finally consider the opposite scalars. At \(p_x\ne0\) the two mixed derivatives give
\(g\ge2\), and \(g=4\) generically. At \(p_x=0,\ p_y\ne0\), \(H(p)=p_y^2 e\ne0\).

If \(g=1\), the other three quadrics polar-orthogonal to \(p\) descend to the quotient
by \(kp\), hence stay independent on \(\ker dH_p\), a complement to \(p\). At polar rank two this imposes
three further conditions on the coefficient displacement. At \(p_x=p_y=0,\
P=p_z\ne0\), \(g=1\) and \(\ker dH_p=\{x=0\}\).

Put \(C_0=G(0,y,z)\). A rank-two polar then requires
\[
                         D_P C_0+(c\cdot e)y^2=0.
\]
The condition \(D_P C_0\in k y^2\) is proper on the \(P\)-plane. Otherwise integration
in characteristic zero gives \(C_0=y^2 l(y,z)\).

On \(x=y=0\) the only remaining gradient equation is the \(x\)-derivative, giving a
singular affine locus of dimension at least five in eight variables, contrary to
\(c=3\). Preserve this proper linear condition at the chosen prime.

The displayed equation then imposes a fourth displacement condition through \(c\cdot
e\). At \(p=0\) there already are four. Thus both quarter-scale rank tests of
Lemma~\ref{lem:opposite-eight-nine} hold.
\end{proof}

\begin{proof}[Proof of Theorem~\ref{thm:linepoints}]
Apply Lemmas~\ref{lem:line-point-tensors}--\ref{lem:contracted-polar}. For the
contracted-plane cases it remains to restore the two endpoint restrictions in the
original coordinates.

On either deleted \(x\)-hyperplane the difference retains a mixed \(z\)-coefficient
when \(p_x\ne0\), or a nonconstant coefficient in direction \(e\) when \(p_x=0,\
p_y\ne0\). At \(p_x=p_y=0\) identical vanishing requires the same displayed
restriction.

On a deleted \(y\)-hyperplane of \eqref{eq:linepointmodel} the \(y^2\) coefficient is
nonzero if \(p_y\ne0\). At \(p_y=0\) one of the \(xz_i\) has nonconstant difference
unless \(p_x=p_z=0\). Thus identical vanishing always imposes four conditions on the displacement.

Apply this argument to each conjugate mask in its own coordinates. All other shifts
give proper intersections on the removed endpoints. The endpoint estimates and diagonal
are therefore as in Proposition~\ref{prop:onefour}.

This last model has \(O_{K,n}(B^{n-2})\) with arbitrary vertex, also when several
presentations are conjugate. This completes the proof.
\end{proof}

\subsection{A single base line with surface image}\label{sec:ruledline}

Suppose that the base consists of a single line and that the
projective image is a surface. With four independent quadrics
the surface has degree two or three. A line contained in it can
give a large fibre in the centre and the scalar variables. We use
the ruling of the surface to describe these fibres and the map
at the two endpoints to bound their contribution.

\begin{theo}\label{thm:ruledline}
Under the geometric presentation and singular codimension hypothesis of
Theorem~\ref{thm:linepoints}, suppose the reduced projective base is a single line.
Then \eqref{eq:dimension-growth} holds with arbitrary residual cubic and arbitrary
vertex.

With four outputs and a surface as projective image the estimate is
\(O_{K,n}(B^{n-2})\).
\end{theo}

Theorem~\ref{thm:linepoints} treats the generically finite case. Up to three outputs
use the small-base cones. For five outputs use Proposition~\ref{prop:fiveline}. A
smaller image with four or more outputs must be a surface.

A spanning curve would have degree at least three, but its parametrization on a
general source line would have degree at most two. A general source plane meets the
base line once and maps dominantly to the surface by intersection with general fibre
curves.

Two general output hyperplanes cut plane conics without a common component. Their
degree-four intersection has at least one point in the base, so the plane map degree
times the surface degree is at most three. This excludes six or more outputs. At four
outputs the surface has degree two or three.

\begin{lemm}\label{lem:ruled-normal-surface}
The quadric image is singular. A cubic surface image with a single base line comes
from a ternary system after dropping a common radical coordinate.
\end{lemm}

\begin{proof}
If it is a quadric, it must be singular. On a smooth quadric image the factorization
of \S\ref{sec:dseven} gives four products of two pairs of linear forms. Their common
base comprises two lines, and coincident lines would make the four products dependent.

For the singular quadric, factoring its relation gives \(H=(XX^{\mathsf t},J(X,z))\),
with \(X,z\) binary. The coprime first and last factors of the square relation are
squares of independent linear forms.

A nonconstant common factor of the three entries would leave only constants or
proportional entries in that relation. The unique base line is \(X=0\). Subtracting
pure binary terms from \(J\), we have \(J=L(X)^{\mathsf t}z\) with \(L\) of rank one
or two. At rank one write \(X=(x,y)\) and \(J=xz_1\).

Suppose the image has degree three. The plane intersection then gives a birational map
on a general plane and transverse conormals at its base point, which uses exactly one
unit of intersection multiplicity.

A general projective fibre curve in \(\PP^3\) has degree one, since its closure meets
a general plane in one point away from the base.

More precisely the part of the graph over the base line is a proper subset of the
three-dimensional graph, and over a general target point it contributes at most
finitely many points, avoided by a general plane.

The general fibre line carries proportional quadrics with a double zero on the base
line: two distinct zeros would give that base line itself. A double zero at a point
where the conormal rank is two would force the fibre line to be the tangent of the
base line there, again the base line.

Consequently an exceptional point from a finite set on the base line belongs to each
general fibre line. One such point belongs to the lines of a dense family by
irreducibility. The ratios of the quadrics are constant in that vector direction.

The quadrics are collectively coprime and homogeneous, so they omit its coordinate in
characteristic zero by the univariate argument of \S\ref{sec:dseven}.
\end{proof}

\begin{lemm}\label{lem:ruled-image-lines}
The normal levels and lines of the cubic image are controlled by the displayed ruling
outside a bounded set of lines.
\end{lemm}

\begin{proof}
Write the omitted coordinate as \(w\). The remaining ternary quadrics in \((X,z)\),
with \(X\) binary and \(z\) scalar, have a single projective base point \(X=0\) and
differential rank two there by transversality. They are four independent projections
of \((XX^{\mathsf t},zX)\).

The projective closure of the full image is the blowup of \(\PP^2\) at that point,
embedded by \(2H-E\), with \(H\) the pullback of a line and \(E\) the exceptional
curve. Indeed each fixed direction \([\alpha:\gamma]\) of \(X\) gives the line with
coordinates
\[
   [\lambda\alpha^2:\lambda\alpha\gamma:\lambda\gamma^2:
                                      \mu\alpha:\mu\gamma].
\]
The direction and the ratio in that line are recovered on the usual nonzero-entry
charts, including \(\lambda=0\), which is \(E\). The point from which this scroll is
projected to \(\PP^3\) lies outside it.

A point on \(E\) would lower the base differential rank, and a point off \(E\) would
give another ternary base point. Projection is therefore finite, since a line through
the exterior centre cannot lie in the scroll. It is birational by the degree-three
computation, or equivalently \((2H-E)^2=3\).

It follows that every nonzero affine level in the ternary
variables is finite. Indeed, the corresponding projective level
is finite and the square of the scalar in each direction is fixed.

All but finitely many lines on the cubic image are images of ruling lines. A line
meeting the isomorphism open of the finite birational map has inverse closure of
degree one for \(2H-E\).

Apart from \(E\), a plane curve of degree \(a\) and multiplicity \(b\) at the base
point would require \(2a-b=1\), where \(b\le a\). Hence \(a=b=1\), a ruling. The
complement of the isomorphism open has dimension at most one, and contains finitely
many lines.

A point lies on boundedly many image rulings because its inverse image is finite and
the scroll rulings are disjoint. All these degree and incidence assertions are of
bounded complexity and can be preserved at one good prime by \S\ref{sec:primes}.
\end{proof}

\begin{lemm}\label{lem:ruled-endpoints}
On the chosen endpoints the nonopposite-scalar fibres satisfy the dimension and
codimension bounds below, except for the remaining two-condition ruling case.
\end{lemm}

\begin{proof}
Use \(\theta=1/4\). In the cubic surface image and rank-two quadric image cases omit
the normal plane \(X=0\) at the two endpoints. In the rank-one case omit \(x=0\). This
hyperplane is recovered from the unique vanishing direction of its mixed coefficient
on the quotient by the base line.

Each conjugate omitted space contains the coefficient space of the chosen presentation
since it contains the whole singular locus. Their bounded union gives a descended mask
depending only on normal coordinates.

The single-scalar transform is \(O(Q^5)\) on at least one frequency condition, since
on these opens each nonzero level has dimension at most one and the output image has
dimension three. With eight essential variables this gives the diagonal.

Essentiality also follows from \(c=3\), since a vertex beyond the coefficient space
would enlarge the linear singular component, and independent outputs preclude a vertex
inside that space. Here and below any extra vertex coordinates have first been
quotiented geometrically.

In the quadric image case work first at centre \(X\ne0\), requiring \(x\ne0\) at the
centre for rank-one \(L\). In the cubic image case work at centre \(X\ne0\).

The nonzero levels have dimension at most one, so an incidence of dimension three must
dominate the scalar plane and the line \(v+UH(p)\) must lie in the image cone. The map
\(D=(rH(t+p),t)\) on the retained endpoints is injective.

When \(H(p)=0\), \(p\) belongs to the base plane and \(v\) lies in the image cone,
three conditions. Proportionality of \(v\) to nonzero \(H(p)\) also gives three.

For the cubic image, a line from the finite exceptional list imposes at least three
conditions: \(v\) is in its vector two-space and \(p\) lies over that line, a proper
condition.

If \([H(p)]\) is outside the isomorphism open, this again imposes at least three, since
\(p\) satisfies a proper condition and there are boundedly many ruling choices for
\(v\). The same count disposes of any ruling contained in the exceptional list.

On the quadric cone the independent projective line is necessarily a ruling, as
follows from the binary determinant \(ac-b^2\).
\end{proof}

\begin{lemm}\label{lem:ruled-affine-span}
On that ruling a three-dimensional piece has the required extra affine direction in
the endpoint map. The zero-centre rows meet the same quarter-scale test.
\end{lemm}

\begin{proof}
In the remaining two-condition case let \(P\ne0\) be the binary part of \(p\). The
ordinary ruling has direction \([P]\).

On a dense open of the component the original endpoint can be written \(X=\lambda P\),
because the centre runs over points of that ruling and \(t\) is obtained by
subtracting \(\rho p\). For the cubic image this uses uniqueness of the inverse at
general points of the ruling.

For the quadric it follows directly from the symmetric square. Write
\[
                    H(t)=\lambda^2 H(p)+\lambda u e_P .
\]
For the quadric \(z=\lambda p_z+z'\), \(u=L(P)^{\mathsf t}z'\) and \(e_P\) is the
fourth output direction. At \(L(P)=0\) in the rank-one case the centre would violate
its current nonzero-\(x\) condition.

For the cubic image \(z=\lambda p_z+u\), and \(e_P\) is the output vector of the mixed
\(zP\) terms. It is nonzero by the base differential. In both cases there is one more
free normal coordinate, the other \(z'\)-coordinate or \(w\). The ruling is the span
of \(H(p),e_P\).

On the cubic scroll, a ruling on which they were dependent would be contracted by the
finite projection. Write \(v=\mu H(p)+\eta e_P\), \(\eta\ne0\). The two endpoint
equations for scalars \(b,r\) are
\[
 b\lambda^2+r(\lambda+1)^2=-\mu,\qquad
                u\big(b\lambda+r(\lambda+1)\big)=-\eta .
\]
Thus \(u\ne0\) and
\[
          r(\lambda+1)^2=-\mu(\lambda+1)
                           +\eta\lambda(\lambda+1)/u .
\]
The two endpoints exclude \(\lambda=0,-1\). On a three-dimensional component the
variables \(\lambda,u\) and the remaining normal coordinate range densely in affine
three-space, since the displayed equations determine the scalars.

The last expression is the coefficient of \(H(p)\) in the first block of \(D\) and is
not affine in these variables. The affine span of \(D\) therefore has dimension at
least four.

At two base conditions this gives \((5,6)\) in degree six and \((9/2,4)\) in degree
five, by Lemma~\ref{lem:fouriersupport}. With three base conditions the usual three
affine directions suffice. In dimension at most two the endpoint map alone gives
\((7/2,0)\) or \((4,2)\).

At centre \(X=0\) with the \(X\ne0\) endpoint mask, \(H(p)\ne0\) and \(v=-UH(p)\).
Thus \(U\) is fixed, there are three base conditions, and at most the ratio and the
two base coordinates remain. The same rows apply. With the rank-one \(x\ne0\) mask, at
centre \(x=0\) we have \(p_x\ne0\).

The \(x^2,xy,xz_1\) output frequencies fix \(U\) with two conditions, and the centre
\(Y\) satisfies \(Y^2=\alpha\rho(1-\rho)\). As in \S\ref{sec:linepoints}, the actual
endpoint spans four directions when \(\alpha\ne0\) and three with an extra output
condition at \(\alpha=0\).

This gives the same quarter-scale bounds.
\end{proof}

\begin{lemm}\label{lem:ruled-opposite}
For the cubic and rank-two quadric normal images the unmasked opposite-scalar and
endpoint estimates satisfy the required rank tests.
\end{lemm}

\begin{proof}
In the rank-two quadric case, at \(P\ne0\) the cross block has rank three. For \(P=0,\
p_z\ne0\) it has rank one, and on its kernel the allowed binary \(X\)'s form a line
\(kX_*\). The \(X_*X_*^{\mathsf t}\) entry and the \(L(X_*)^{\mathsf t}z\) entry give
two independent restrictions.

Rank two therefore requires four conditions on the displacement, including \(P=0\). At \(p=0\) four
conditions already hold.

For the cubic image the unprojected ternary differential has rank three at \(P\ne0\).
Projection removes at most one and gives rank three generically. At \(P=0,\ p_z\ne0\)
it has rank two by the base differential.

At \(P=p_z=0\) there are three displacements and a generic coefficient combination has
ternary rank three. Indeed Bertini gives smoothness off the single ternary base point,
and a general combination is smooth there by the base differential.

Even after adding a fixed \(D_pG\), a rank-three minor is not identically zero in the
coefficients, by its leading part. Thus rank at most two imposes a fourth condition here
as well. The removed normal plane in both cases has codimension two.
\end{proof}

\begin{proof}[Proof of Theorem~\ref{thm:ruledline}]
Combine Lemmas~\ref{lem:ruled-normal-surface}--\ref{lem:ruled-opposite} with the
following calculation for the last rank-one presentation.

For the rank-one quadric case at \(p_x\ne0\) the differential has rank three and at
\(p_x=0,\ p_y\ne0\) it has rank two. At \(p_x=p_y=0,\ p_{z_1}\ne0\) its kernel is
\(x=0\). Both a rank-two polar there and identical vanishing of the endpoint
restriction require
\[
               D_{p_z}G(0,y,z)+(c\cdot e)y^2=0,\qquad e=H(0,1,0).
\]
We obtain two further conditions, first on the binary \(p_z\) and then on \(c\), by the
singular codimension argument following \eqref{eq:contractplane}. At
\(p_x=p_y=p_{z_1}=0\) rank at most two requires another equation on \(c\), since
\(y^2+xz_1\) has rank three.

For identical vanishing on \(x=0\) the displayed derivative condition continues to
apply on the entire \(p_x=p_y=0\) plane. At \(p_x\ne0\) the \(x^2\) difference on
either deleted hyperplane is nonzero, and at \(p_x=0,\ p_y\ne0\) the \(y^2\)
difference is nonconstant.

Hence failure of the endpoint condition imposes four conditions. These arguments include each residue
conjugate in its own coordinates. The tests \(i_0+3R/2\ge11/2\) and \(i_0+3R/2\ge7\)
for a full even scalar sum now hold in all three cases.

With \(8\theta=2\), Proposition~\ref{prop:budget} proves the bound including all
reduced vertex displacements.
\end{proof}

\subsection{A plane in the projective base}\label{sec:baseplane}

If the projective base contains a plane, all the quadrics have
a common linear factor. With four independent quadrics the
remaining cubic reduces to a binary or ternary form. To impose
a condition at both endpoints we must recognize the hyperplane
of the common factor over the residue field, even when Frobenius
permutes the singular spaces.

\begin{theo}\label{thm:baseplane}
Let a geometrically integral cubic be singular along a geometric linear space of
vector codimension four. Suppose its singular codimension is three and the
four-variable normal quadrics vanish on a plane in \(\PP^3\).

Then \eqref{eq:dimension-growth} holds over every fixed number field and in every
original coordinate system. For four independent outputs the estimate is
\(O_{K,n}(B^{n-2})\), with arbitrary vertex.
\end{theo}

The centre on the missing plane leaves a cubic in two or three variables. On the
hyperplane where the scalar ratio has zero linear frequency, a pointwise bound and a
second moment give the fourth moment for Lemma~\ref{lem:weightmoment}.

This works for a reduced ternary cubic whose singular points are permuted by Frobenius
as well.

\begin{lemm}\label{lem:planemoment}
Let \(C\) be a geometrically reduced homogeneous cubic in \(m=2\) or \(3\) essential
variables over a finite field of sufficiently large characteristic. Fix \(U\ne0\) and
a nontrivial additive character \(\psi\) of \(k\). In the actual \(m+1\) frequencies
\(l,\kappa\) consider
\[
 S(l,\kappa)=\sum_{\rho\ne0,1}\sum_{Z\in k^m}
       \psi\big(U C(Z)/(\rho(1-\rho))+l(Z)-\kappa\rho\big).
\]
The compact fibre cohomology vanishes in degrees greater than \(2m\). Weight \(2m\)
occurs only at \(\kappa=0\), on a locus of dimension at most one in the \(m\)
frequencies \(l\). If \(m=3\), degrees at least five have codimension at least one in
the full frequency space.

These strata have bounded complexity, and \(|S(l,\kappa)|\ll Q^m\) uniformly in
\(C,U,l,\kappa\).
\end{lemm}

\begin{lemm}\label{lem:plane-cubic-regular}
For the phase in Lemma~\ref{lem:planemoment} the general support bound holds, and a
smooth binary or ternary cubic satisfies the indicated top-degree exclusion.
\end{lemm}

\begin{proof}
The last codimension assertion follows from Lemma~\ref{lem:fouriersupport} on the open
\((Z,\rho)\mapsto(Z,\rho)\), of dimension \(m+1\). If \(C\) is smooth projectively,
the \(Z\)-sum has fibre cohomology concentrated in degree \(m\).

In the parameter \(v\ne0\) the sheaf \(H_c^m(\Aff^m,\mathcal L_{\psi(vC+l)})\) is
lisse by the smooth-leading-form family of \cite[Lemma 8.5 and (8.10),
pp.~303--305]{Weil1}. Thus the total degree is at most \(m+2\), already strictly below
six for \(m=3\).

For \(m=2\) the binary cubic is smooth projectively. The map from \(\rho\ne0,1\) to
\(v=U/(\rho(1-\rho))\in\mathbf G_m\) induces a surjection on geometric fundamental
groups.

Indeed its quadratic function field extension ramifies above \(v=4U\), so is linearly
disjoint from every connected finite Galois \emph{\'etale} cover of \(\mathbf G_m\).
Such covers remain connected after pullback.

Degree four could survive only if the pullback of the lisse \(Z\)-sheaf had \(\mathcal
L_{\psi(\kappa\rho)}\) as a geometric quotient, by curve duality. By surjectivity this
quotient would itself descend to \(\mathbf G_m\).

But the involution \(\rho\mapsto1-\rho\) changes it by \(\mathcal
L_{\psi(\kappa(1-2\rho))}\), geometrically nontrivial for \(\kappa\ne0\). This
excludes degree four there.
\end{proof}

\begin{lemm}\label{lem:plane-cubic-singular}
For a reduced singular ternary cubic the same exclusion holds on the open of
frequencies specified in the lemma, also for a nonrational geometric singular point.
\end{lemm}

\begin{proof}
For a singular ternary cubic choose a geometric singular point and write \(C(Z)=z_3
q(z')+h(z')\), with \(z'\) binary. Essentiality gives \(q\ne0\). Pull back to the
finite \emph{\'etale} cover of the ratio open with \(U\lambda^2=\rho(1-\rho)\).

Compact cohomology downstairs is a direct summand by the trace map. On putting
\(Z=\lambda W\) the phase becomes \(\lambda(C(W)+l(W))-\kappa\rho\). Geometric
integration in \(W_3\), as in Lemma~\ref{lem:geomorth}, contributes a degree-two Tate
factor on the fixed affine curve \(q(W')=-l_3\).

Its reduction suffices. The remaining variables lie on the product of that curve with
the ratio conic, so total degree is at most six. In degree six the phase must be
geometrically trivial on a two-dimensional component after the Tate factor.

If \(h(W')+l'(W')\) is nonconstant on the curve component, its restriction at a
general nonzero \(\lambda\) has a pole of order at most six on the normalization. If
it is a constant \(b\), the phase on the ratio conic is \(b\lambda-\kappa\rho\).

That conic is geometrically integral and spans its plane, so at \(\kappa\ne0\) the
phase is nonconstant and has a pole of order at most two. Neither case permits top
cohomology, by the same duality and excision as in Lemma~\ref{lem:topphase}.

This proof of vanishing is geometric, also for a singular point outside \(k\).
\end{proof}

\begin{proof}[Proof of Lemma~\ref{lem:planemoment}]
Use Lemmas~\ref{lem:plane-cubic-regular}--\ref{lem:plane-cubic-singular} for the
geometric vanishing. To bound the remaining weight support we take the fourth moment
over every finite extension.

At \(\kappa=0\), over each extension of size \(Q'\), Plancherel gives the exact
identity
\[
 \sum_l |S(l,0)|^2=(Q')^m\sum_Z
 \left|\sum_{\rho\ne0,1}\psi\big(U C(Z)/(\rho(1-\rho))\big)\right|^2
                         \ll (Q')^{2m+1}.
\]
Indeed \(C(Z)=0\) at \(O((Q')^{m-1})\) points. At every other \(Z\) the ratio phase
has two simple poles, so the inner sum is \(O(\sqrt{Q'})\) by the curve conductor and
weight bounds.

The degree cutoff, the trace formula and the uniform Betti bound also give
\(|S(l,\kappa)|\ll (Q')^m\) on every extension. Multiplying the second moment by the
square of this pointwise bound gives \(\sum_l |S(l,0)|^4\ll (Q')^{4m+1}\).

Apply Lemma~\ref{lem:weightmoment} on the bounded-complexity hyperplane \(\kappa=0\)
with \(i=2m\) and \(A=4m+1\). It gives dimension at most one and uniform complexity,
fibrewise in \(U\) and \(C\).
\end{proof}

\subsubsection{}

How can we recover this hyperplane from $F$? On the effective
quotient the Hessian rank is independent of the choice of basis.
Its rank loci therefore descend to the residue field, even when
the chosen presentation of $F$ does not.

\begin{lemm}\label{lem:plane-hessian-descent}
The hyperplane cut out by the common output factor is the Hessian-rank-at-most-five
locus. It descends and the residual nondegenerate quadratic block has dimension
\(6-2m\).
\end{lemm}

\begin{proof}
The quadrics have a common factor \(y\), so at most four are independent. Up to three
use the low-base cone bounds. At four the outputs span all \(y\) times linear forms.
Absorb every term divisible by \(y\) in the residual cubic into the four coefficient
coordinates.

This gives the geometric eight-variable block \(y(a_0y+a'\cdot z)+C(z)\), with \(z\)
ternary. The eight variables are essential by the outputs \(y(y,z)\) and their
independence. On \(y=0,\ z\ne0\) singularity requires \(\nabla C(z)=0,\ a'\cdot z=0\).

A repeated factor would give an affine singular component of dimension at least five,
contrary to singular codimension three. Thus \(C\) is reduced, with \(m=2\) or \(3\)
essential variables.

At a good prime, work in the eight-dimensional quotient by the vertex, the kernel of
\(v\mapsto D_vF\) over the residue field. Off \(y=0\) the differential of
\((y,z)\mapsto y(y,z)\) is invertible, so the four mixed pairs give Hessian rank
eight. On \(y=0,\ z\ne0\) that differential has rank one.

Its kernel there is \(dy=0\), on which the normal Hessian restricts to the ternary
Hessian of \(C\), of rank at most three. At \(y=z=0\) only the four-by-four normal
block can contribute. Thus \(y=0\) is precisely the rank-at-most-five locus and
descends.

On this hyperplane the vertex \(E\) of the restricted cubic also descends. Choose
residue-field coordinates \(z\) on \(\{y=0\}/E\), extend them linearly and write
\(F=C(z)+yD\) with \(D\) quadratic. Put \(A=\operatorname{rad}(D|_E)\).

In the displayed geometric model \(D|_E\) is zero for \(m=3\), and is a product of the
inessential ternary coordinate and its paired coefficient for \(m=2\).

Hence \(\dim A=m+1\), and the polar pairing of \(D\) identifies \(A\) with the dual of
the \((y,z)\)-space, as is seen from its independent coefficient terms. These rank
statements hold over the ground field. A complement of \(A\) in \(E\) carries a
nondegenerate quadratic form of dimension \(6-2m\).

Taking its orthogonal complement removes its mixed terms, and translating the \(m+1\)
coefficient variables removes the remaining quadratic terms in \((y,z)\).

In both cases the essential presentation is consequently
\[
 F=a\cdot y(y,z)+yq(u)+C(z),\qquad
 \dim z=m,\quad \dim a=m+1,\quad \dim u=k_0=6-2m .
\]
Take \(q\) empty at \(k_0=0\). The geometric presentation and singular codimension are
bounded constructible conditions on the coefficients. Apply \eqref{eq:polyheight} and
\S\ref{sec:primes} to preserve them at a prime of sufficiently large characteristic.

The Hessian and the two restricted forms then give the preceding coordinates over its
residue field. The archimedean box stays in the original coordinates. The mask
\(y\ne0\) omits only a proper cubic section. Take \(\theta=1/3\). The effective
eight-variable test is \(4\beta-j\le14\).
\end{proof}

\begin{lemm}\label{lem:plane-centre-regular}
On the two nonzero endpoints the diagonal and regular-centre terms satisfy
\(4\beta-j\le14\).
\end{lemm}

\begin{proof}
A single scalar and a nonzero \(y\) give boundedly many \((y,z)\) at fixed output, and
a factor \(Q^{k_0/2}\) from \(u\). The normalized single transform is
\(O(Q^{m+1+k_0/2})=O(Q^4)\). Free vertices give a net factor \(O(B)\) each, and
\(B^{n-8}Q^4\ll B^n/Q\).

Displacements in the reduced vertex have codimension eight.
They contribute $O(B^n/(QL^8))$, as required in~\eqref{eq:difference}.

Write the effective displacement as \((c,p_y,p_z,d)\), the output frequency as \(v\),
and the remaining frequencies as \((\ell_y,\ell_z,\ell_u)\). For nonopposite scalars
use \(\rho,\sigma,U\) as in \S\ref{sec:eightvars}.

At nonzero centre \(Y\), summing \(a\) contributes \(Q^{m-1}\), and the nondegenerate
\(u\)-sum contributes \(Q^{k_0/2}\), a combined \(Q^2\). Its quadratic character
factor is constant since \(k_0\) is even. The residual phase from completion is
regular on this open.

At fixed scalars the centre output \(Y(Y,Z)\) has at most two preimages, so the
scalar-centre incidence has dimension at most two. Its actual endpoint map
\((rH(t+p),t)\) has finite fibres since both endpoints have nonzero \(y\).

The independent twists in \(c,\ell_y,\ell_z\) give \((\beta,j)=(7/2,0)\) or \((4,2)\)
by Lemma~\ref{lem:topphase}.

In reaching this map one can keep the original endpoint coordinates for \(a,y,z\) and
complete the \(u\)-square separately, so its extra phase does not alter the
coefficient of any twist.
\end{proof}

\begin{lemm}\label{lem:plane-centre-zero}
At zero first centre coordinate the remaining frequencies \(l,\kappa\) are
independent. The binary and ternary cases give the rows below.
\end{lemm}

\begin{proof}
At \(Y=0\) the opens require \(p_y\ne0\). The equation \(v=-U p_y(p_y,p_z)\) fixes
\(U\) and gives \(m\) frequency conditions. The \(u\)-sum is linear and fixes \(k_0\)
further frequencies, leaving a factor \(Q^{m-1+k_0}=Q^{5-m}\).

The centre phase on the remaining variables is exactly that of
Lemma~\ref{lem:planemoment} with \(l\) a translate of \(\ell_z\) and
\(\kappa=2UF(h)+\Lambda(h)\).

After fixing the preceding frequencies, \(l,\kappa\) still vary independently since
the coefficient of \(\ell_y\) in \(\kappa\) is \(p_y\ne0\). For \(m=3\) weights
through four, five and six give respectively
\[
                       (4,3),\qquad(9/2,4),\qquad(5,6).
\]
For \(m=2\) weights through three and weight four give \((9/2,4),(5,6)\). These
include all ratio endpoints of the actual open, and each row meets \(4\beta-j\le14\).
\end{proof}

\begin{proof}[Proof of Theorem~\ref{thm:baseplane}]
The common-factor and nonopposite-scalar alternatives follow from
Lemmas~\ref{lem:plane-hessian-descent}--\ref{lem:plane-centre-zero}. It remains to
count the opposite scalars.

For opposite scalars the square-root and full even tests are \(i_0+R\ge4\) and
\(i_0+R\ge5\). They follow from the same quadratic formula as in \S\ref{sec:opposite-scalars}
at \(\theta=1/3\). At \(p_y\ne0\) the polar has rank eight, from the \(m+1\) cross
pairs and the \(u\)-block.

At \(p_y=0,\ p_z\ne0\) it has a cross pair and the nonzero quadratic \(D_{p_z}C\) in
its kernel restriction, hence rank at least three with \(i_0\ge1\). This gives the
even test starting at rank four. At \(p_y=p_z=0\) there are at least three
displacement conditions.

On either deleted hyperplane the difference retains a mixed coefficient at \(p_y\ne0\)
and retains \(D_{p_z}C\) as its leading part at \(p_y=0,\ p_z\ne0\).

Thus proper intersections contribute \(O(B^{n-2}/Q+B^{n-1}/Q^2)\), and identical vanishing
contributes \(O(L^{-3}(B^{n-1}/Q+B^n/Q^2))\) after averaging nonvertex shifts. Both fit
\(B^{n-10/3}\). The original grid and \eqref{eq:difference} prove the assertion.
\end{proof}

\subsection{A maximal linear singular component}\label{sec:linearall}

We can now complete the case of a linear singular component
of maximal dimension. Since $c=3$, the component has codimension
four in the ambient space. Classifying the projective base of
the four-variable quadrics leaves one case to examine, namely
a system of four independent quadrics through a plane conic.

\begin{theo}\label{thm:linearall}
Suppose the geometric singular locus of a geometrically integral cubic hypersurface
has codimension three in the hypersurface and has a linear component of maximal
dimension. Then \eqref{eq:dimension-growth} holds over every fixed number field,
uniformly in the original cubic.

In particular this gives \(O_K(B^8)\) for every such eightfold,
including conjugate singular five-spaces.
\end{theo}

\begin{lemm}\label{lem:linear-base-geometry}
In the maximal linear component case the previous base estimates leave only a
four-output system through a plane conic of rank at least two, or its five-output case
already covered by Proposition~\ref{prop:conicbase}.
\end{lemm}

\begin{proof}
Write the geometric equation as \(a\cdot H+G\) in the four normal variables to the
given linear space. The vector vertex lies in the given singular space \(S\), since an
outside vertex would enlarge that singular component.

After removing free coordinates, \(S\) has dimension \(f\), the number of independent
outputs. The original singular \(f\)-spaces of the essential block are components, so
there are boundedly many. Up to three independent outputs the vertex-free base has
dimension at most five.

A finite or empty base is covered by Theorem~\ref{thm:fourfinite}.

If the reduced base contains a surface, an irreducible equation of that surface
divides every quadratic. At \(f\ge4\) it is linear. Apply Theorem~\ref{thm:baseplane}.
Otherwise a spanning integral base curve is impossible.

Its general plane section spans the plane, since \(H^1(\mathcal I_C)=0\) follows from
\(H^0(\mathcal O_C)=\bar K\) and a linear equation on that plane section would lift to
the original curve. The space of quadrics containing the curve injects upon plane
restriction since the curve spans \(\PP^3\).

Three noncollinear section points leave dimension at most three. A plane curve of
degree at least three would give the whole base plane. Consequently all curve
components are lines or plane conics. Two skew lines give precisely the space of four
products in Proposition~\ref{prop:conicbase}.

A single line, with or without outside points, is covered by
Theorems~\ref{thm:linepoints} and~\ref{thm:ruledline}. Two intersecting lines
constitute a reduced conic. These alternatives leave only a base containing a plane
conic of rank at least two.
\end{proof}

\begin{lemm}\label{lem:linear-base-types}
Each remaining system of four quadrics through a conic has one
of the forms in~\eqref{eq:conicfourmodels}. The union of the
endpoint hyperplanes descends to the residue field.
\end{lemm}

\begin{proof}
Let its plane be \(x=0\) and its ternary equation there be \(q(z)=0\), of rank at
least two. Its quadratic ideal is spanned by \(q\) and the four linear multiples of
\(x\). Hence \(f\le5\). At five Proposition~\ref{prop:conicbase} applies.

At four the subsystem of multiples \(xR\) has \(\dim R=3\), since the whole base plane
was already treated. The geometric normal map has one of two forms. If \(x\notin R\),
use the three elements of a basis of \(R\) for \(z\), absorbing \(xz_i\) from the last
output.

If \(x\in R\), write \(z=(u_1,u_2,w)\). The respective forms are
\begin{equation}\label{eq:conicfourmodels}
\begin{aligned}
 H&=(xz_1,xz_2,xz_3,q(z)+\gamma x^2),\\
 H&=(x^2,xu_1,xu_2,q(u,w)+\tau xw).
\end{aligned}
\end{equation}
The plane \(x=0\) is intrinsic since it is spanned by the base conic. In the first
case the only possible outside base point is \([1:0:0:0]\), at \(\gamma=0\), with
differential rank three. In the second case there is none.

Thus each geometric conjugate of the corresponding hyperplane contains the chosen
\(S\). Indeed if \(S\) projected into that isolated direction, its three-dimensional
intersection with the conjugate coefficient space would annihilate a rank-three
differential in the four outputs.

Use the complement of all those hyperplanes. It descends and is given by
normal-coordinate tests in the chosen presentation. The cubic cuts every removed
hyperplane properly. Preserve the bounded geometric data at one good prime as in
\S\ref{sec:primes}. In this proof \(\theta=1/4\).

The effective test is \(5\beta-j\le19\).
\end{proof}

\begin{lemm}\label{lem:linear-conic-fibres}
For a nonzero first centre coordinate the ordinary nonopposite fibres of these forms
give the required endpoint rows and diagonal estimate.
\end{lemm}

\begin{proof}
Write \(X\) for the first coordinate at the centre. In the first form the three mixed
outputs fix \(z=b/X\) at any prescribed level \((b,c)\). The scale satisfies \(\gamma
X^4-cX^2+q(b)=0\).

Levels at \(X\ne0\) are finite, with the only possible exception \(\gamma=c=q(b)=0\),
when they have dimension one. These exceptional outputs are in a cone of dimension at
most two. In the second form the first three entries determine \(X,u\) up to sign. The
last is a quadratic in \(w\).

If its quadratic coefficient is nonzero all levels here are finite. If it is linear
with nonzero coefficient polynomial \(l(u)+\tau X\), the exceptional set in the source
is a proper hyperplane there and its positive-dimensional levels are lines. Their
outputs have closure of dimension at most two.

In each of these cases \(H\) is generically finite and the inverse of the exceptional
output closure has dimension at most three, since that closure is proper in the image.

The single-scalar transform on this open is \(O(Q^5)\), since a nonzero level has dimension
at most one and, if the first model has the outside base point, the zero level on the
mask is at most its radial line. This is enough for \(C(0)\ll B^n/Q\).

For $b+r\ne0$ and $H(t),H(t+p)\ne0$, the map $D=(rH(t+p),t)$
is injective and the multiplier is $Q^2$. In the generically finite
cases a three-dimensional part of the incidence with $X\ne0$
must dominate the scalar plane.

Thus \(v+UH(p)\) must lie throughout in the exceptional cone, giving \(v,H(p)\) in
that cone and at least three joint conditions. In dimension three the degree-six
contribution therefore has at least six conditions, and degree five at least five by
Lemma~\ref{lem:fouriersupport}.

In dimension at most two the same lemma gives \((7/2,0)\) or \((4,2)\). If an actual
endpoint has zero output on the mask of the first model it lies on the outside radial
line.

For exactly one zero endpoint, that coordinate on its line and the remaining scalar
give at most two parameters in the fibre. At fixed \(p\), \(v\) is a scalar multiple
of the other output with the endpoint on that line, so lies in dimension at most two.
This suffices for \(\beta=4\).

If both endpoint values vanish, then $v=0$ and $p$ lies on the
line. These conditions suffice even for the trivial bound in
dimension three.
\end{proof}

\begin{lemm}\label{lem:linear-conic-ruling}
In the remaining rank-two ruling four actual affine directions on each
three-dimensional piece give at least six conditions for degree six.
\end{lemm}

\begin{proof}
The second form still admits \(q(u,w)=q(u)\), \(\tau=0\). Now \(q\) has rank two.
Geometrically take \(q=u_1u_2\), so the map is the four products \((x,u_1)^{\mathsf
t}(x,u_2)\), with \(w\) free. On \(X\ne0\) the fibre has at most one dimension and the
single-scalar bound above still holds.

A three-dimensional nonopposite piece requires an entire output line on the smooth
rank-one quadric cone. At \(H(p)=0\) the shift is over the two base lines, of
codimension two in the normal space, and \(v\) lies in the image cone. A proportional
\(v\) at \(H(p)\ne0\) similarly has three conditions.

Otherwise the projective line is one of the two rulings through \([H(p)]\), giving two
conditions on \(v\) for fixed \(p\). If \(p_x=0\) there is a third condition. At
\(p_x\ne0\), suppose for instance that the first factor is fixed. At the original
endpoint the first three coordinates have the form
\[
    (x,u_1,u_2)=(\lambda p_x,\lambda p_1,\lambda p_2+u).
\]
The other ruling interchanges the two subscripts. With \(e_P=(p_x,p_1)^{\mathsf
t}(0,1)\), we have \(H(t)=\lambda^2H(p)+\lambda u e_P\) and \(v=\mu H(p)+\eta e_P\),
\(\eta\ne0\). The two endpoint equations of \S\ref{sec:ruledline} give
\(r(\lambda+1)^2=-\mu(\lambda+1)+\eta\lambda(\lambda+1)/u\).

Together with \(\lambda,u,w\) this supplies four actual affine directions on every
three-dimensional component. Thus degree six has at least six conditions even on the
two-condition base stratum.
\end{proof}

\begin{lemm}\label{lem:linear-conic-zero}
At zero centre the nonopposite rows, including the free-\(U\) alternatives, satisfy
\(5\beta-j\le19\).
\end{lemm}

\begin{proof}
Now \(p_x\ne0\). The centre outputs have only the last coordinate \(q(Z)\) possibly
nonzero. Write \(e\) for its output axis vector. If \(H(p)\notin ke\), the projection
of \(v+UH(p)=0\bmod ke\) gives two conditions and fixes \(U\). The remaining equation
is \(q(Z)=\alpha\rho(1-\rho)\).

If \(\alpha\ne0\) its homogenization has rank \(\rk q+2\ge4\). The integral affine
quadric spans four dimensions in the actual endpoint since \(p_x\ne0\) recovers the
ratio.

At \(\alpha=0\) each component spans at least three and the last output frequency
supplies the fourth condition in this count of extra directions and equations. Thus
the rows are \((4,2),(9/2,4),(5,6)\).

A free \(U\) here is possible only in the first model at \(p_z=0\), with the first
three \(v\)'s zero. These give six conditions. The centre incidence over \((U,\rho)\)
is the family of affine levels of \(q(Z)\) with value
\[
                -\rho(1-\rho)\big(v_4/U+\gamma p_x^2\big).
\]
Its dimension is at most four. Each four-dimensional component dominates the scalar
plane. At generically nonzero level the quadric spans all three \(Z\)-directions. At
identically zero level each component spans a fixed subspace of dimension at least
two, also when the quadric splits.

The endpoint retains \(-\rho p_x,Z\), and the first three entries of \(rH(t+p)\) are
\(Up_x Z\). Comparing an affine functional on these entries at varying \(U\) shows
that at least two directions from \(Z\) and two further directions from \(UZ\) are
independent, in addition to the ratio.

In the nonzero-level case this follows by taking the differences on each spanning
fibre, and in the zero-level case by restricting to the same component plane or
spanning cone. Removing the conjugate hyperplanes or any zero actual endpoint leaves
opens of these components.

Degrees through six give \((5,6)\). Degrees seven and eight give \((11/2,9)\) and
\((6,11)\), respectively. All meet the quarter-scale test.
\end{proof}

\begin{proof}[Proof of Theorem~\ref{thm:linearall}]
Lemmas~\ref{lem:linear-base-geometry}--\ref{lem:linear-conic-zero}
classify the base and bound the terms with nonopposite scalars.
It remains to check the polar rank and the endpoint conditions
for the two remaining conic systems.

Put \(s=p_x,\ P=p_z\). In both models \(s\ne0\) gives cross rank at least three. In
the first at \(s=0,\ P\notin\operatorname{rad}q\) the cross rank is two. At a nonzero
radical vector the kernel is \(x=0\).

One coefficient times the nonzero \(q\) on that kernel provides a further equation in
addition to \(1+\rk q\) displacement conditions for polar rank two. In the second
model the same argument applies when the two \(u\)-components of \(P\) are not both
zero.

If \(s=p_{u_1}=p_{u_2}=0\), rank at most two imposes a fourth condition on the
coefficient displacement. Indeed \(q+\tau xw+\lambda x^2\) has rank at least three for
general \(\lambda\), as one sees on \(x\) and a nondegenerate binary restriction of
\(q\).

Its nonzero three-minor is still nonzero as a polynomial in the coefficients after a
fixed shift from \(D_pG\). The case \(p=0\) already has four conditions. These bounds
give both quarter-scale polar tests.

On either deleted hyperplane there is a nonzero mixed coefficient difference or the
\(x^2\) difference if \(s\ne0\). At \(s=0,\ P\notin\operatorname{rad}q\) the last
output has nonconstant difference on \(x=0\).

Otherwise identical vanishing there requires the coefficient of \(q\) from the
displacement to cancel \(D_PG(0,z)\), imposing one further equation after \(1+\rk
q\ge3\). Each removed conjugate may be treated with these same tests. Its contribution follows
as in Proposition~\ref{prop:conicbase}.

Finally \(8\theta=2\) suffices for all reduced vertex shifts using the single-transform
bound above. Applying \eqref{eq:difference} completes the estimate in the original
height, with \(O_{K,n}(B^{n-2})\) for these four-output conic models. Combining the
base types proves the theorem.
\end{proof}

\section{Pencils of quadrics and singular components spanning a codimension-two space}\label{sec:binary-pencils}

We prove Theorem~\ref{thm:twospan}, which treats $c=3$, $j=2$.
If $S$ denotes the span of the chosen component, then $F|_S=0$
and the two normal derivatives on $S$ generate a pencil of
quadrics of minimum geometric rank at least three. We justify
these assertions in Lemma~\ref{lem:two-span-pencil}.

We first describe an eight-variable model with a moving kernel.
We next study regular pencils, first with zero common radical
and then on the quotient by the common radical. For eight
essential variables we use Lemma~\ref{lem:nearby-difference}
to count pairs in a fibre of the quotient. Finally we study
the span of the moving kernels. At generic rank four this can
lead either to the initial model or to a linear singular
component already treated in \S\ref{sec:linear-components}.
At generic rank five we use the weights of a minimum frame
to treat the two possible kernel chains.

\subsection{A moving kernel in eight effective variables}\label{sec:moving}

We shall need a pencil whose kernel line varies with the binary
parameter. A regular centre and a singular direction leave different
numbers of free coordinates. In both cases we keep the scalar
ratio as a variable until we have counted the relations on the
frequencies.

\subsubsection{}

For a quadratic form $q$ in characteristic different from two
we use the pairing $(q(u+v)-q(u)-q(v))/2$. Its kernel is the
radical of $q$. If $q$ vanishes on a subspace $U$, then $U$ is
totally isotropic and the pairing induces a form on $U^\perp/U$.

For a pencil $M(t)=t_1A+t_2B$ the common radical is
$\ker A\cap\ker B$. What remains of the generic kernel after we
divide out the common radical? We take this kernel over the
function field of the parameter line. If it is nonzero we say
that the radical moves. Otherwise the quotient pencil is regular
and its singular directions are the roots of its determinant.
The minimum geometric rank of the original pencil is
$\min_{[t]\in\PP^1(\bar K)}\rk M(t)$.

\begin{theo}\label{thm:moving}
Suppose the vertex-free quotient of a geometrically integral cubic has the following
geometric presentation in eight variables. Write \(t,x,a\) for binary vectors and
\(\xi,a_0\) for scalars. Let
\begin{equation}\label{eq:movingmodel}
 F=a^{\mathsf t}(t\xi+b(t))+a_0 H(t)+G(t,x),\qquad
 G=x^{\mathsf t}M(t)x+B_0(t)^{\mathsf t}x+P_0(t).
\end{equation}
Here \(b,B_0,H\) are homogeneous quadratic, \(H\ne0\), \(P_0\) is cubic, and \(M\) is
a symmetric binary linear pencil with nonzero determinant polynomial and \(M(t)\ne0\)
for every nonzero geometric \(t\).

Then \eqref{eq:dimension-growth} holds over every fixed \(K\), in all original
coordinates and with any number of vertex variables.
\end{theo}

In this family the kernel of the moving part of the pencil at \(t\ne0\) is the line of
\(a\)'s perpendicular to \(t\). The direction \(a_0\) is common to the quadratic
pencil but differentiates the cubic to \(H(t)\). The two roots of \(\det M\) may be
distinct, conjugate or coincident.

The eighth joint condition needed on an eightfold comes from different coordinates at
the zero centre and at the singular directions of the pencil.

\begin{lemm}\label{lem:moving-residue-form}
The coefficient space and its common radical descend, and the moving-kernel
presentation can be arranged at a good prime in the original height calculation.
\end{lemm}

\begin{proof}
First take the intrinsic quotient by the vertex. The displayed variables are
essential. In a vanishing directional derivative the coefficient of \(a\xi\) first
forces the displacement of \(t\) to be zero.

The coefficients of \(a t\) and \(x\) then force the displacements of \(\xi,x\) to
vanish, since the pencil is regular. The coefficients of \(t\xi\) and \(H(t)\) kill
the remaining three directions.

The six-dimensional vector space \(S=\{t=0\}\) is the unique such space on the cubic.
If another six-space projects to one normal dimension, its five-dimensional
intersection with \(S\) is totally isotropic for a form of rank \(2+\rk M(t)\ge3\) on
\(S\), an impossibility.

For a two-dimensional projection its four-dimensional intersection is totally
isotropic for the full pencil. It then contains the radical of a general member of
rank four, hence contains the common radical line \(a_0\).

But differentiation along that line would make \(H\) vanish on the entire
two-dimensional projection. Thus \(S\) and the common radical descend.

Here are details for obtaining coordinates at controlled primes. In a basis of \(S\)
modulo its common radical, the kernel of a general member of the pencil is generated
by a vector linear in \(t\) with independent coefficient vectors. The geometric model
proves existence.

Solving the coefficient equations over \(K\) recovers this vector up to scale, since
the two linear entries in the model have no common factor. Its coefficient span,
lifted together with the common radical, is a three-space \(A\).

The pairing of \(A\) against \(S\) in the pencil vanishes on a fixed hyperplane of
\(S\), the coordinate hyperplane \(\xi=0\) within \(S\) in the displayed model. Choose
two columns of that hyperplane modulo \(A\) for \(x\) and a complement for \(\xi\).

The two independent moving pairings identify \(a\) with the dual of the normal
two-space. The terms involving \(\xi\) other than \(a^{\mathsf t}t\xi\) are linear
combinations of \(t_i\xi\) times linear forms, and translations of \(a\) remove them.
This yields \eqref{eq:movingmodel} over \(K\).

The unique \(S\) is isolated in the fixed Grassmann equations and has polynomial
height in the coefficients, by the finite-incidence argument of \S\ref{sec:finite-incidences}.
Every subsequent choice above is obtained by solving fixed linear systems on nonzero
minor charts.

Preserve their nonzero minors, \(H\ne0\), some nonzero coefficient of \(\det M\), and
independence of two entries of \(M\) as linear forms at the larger prime. This gives
the same presentation there with coefficient-uniform constants.
\end{proof}

\begin{lemm}\label{lem:moving-open}
The polynomial test on the binary direction and the retained open give the
eight-variable bound~\eqref{eq:movebudget} as the sufficient row inequality.
\end{lemm}

\begin{proof}
Put \(\pi_q(d)=q_1d_2-q_2d_1\) and \(P(t)=\pi_t(b(t))\). Test by a linear system
whether \(P(t)=H(t)\pi_t(b_*)\) for a constant vector \(b_*\). If so,
\(b(t)-H(t)b_*=tJ(t)\) for a linear \(J\), by coprimality of \(t_1,t_2\). Replace
\(\xi\) by \(\xi+J(t)\) and \(a_0\) by \(a_0+a^{\mathsf t}b_*\).

Henceforth use \(b=0\) in this case. Preserve this distinction at the prime by the
same minor test.

Use \(L=B^{1/5}\) and the prime ideals of \eqref{eq:scales}. At both endpoints use the
open \(\xi H(t)\det M(t)\ne0\). Each omitted geometric hyperplane intersects the
reduced integral cubic properly, so its original points contribute \(O(B^{n-2})\) by the
injective grid at \(Q>B\).

In the effective eight variables the test is
\begin{equation}\label{eq:movebudget}
                       6\beta-j\le24.
\end{equation}
Each extra vertex gives \(Q\) and one zero frequency. On an eightfold the test becomes
\(6\beta-j\le34\).
\end{proof}

\begin{lemm}\label{lem:moving-centre-zero}
The centred equations are~\eqref{eq:moveroot}. At zero binary centre they give
\((4,0)\) or \((5,6)\).
\end{lemm}

\begin{proof}
Use shift \(h=(c,c_0,p,w,d)\) and frequency \(\Lambda=(v,v_0,\ell_t,\ell_\xi,\ell_x)\)
in coordinates \((a,a_0,t,\xi,x)\). Let \(\sigma\ne0\) be the sum of the two nonzero
scalars, \(\rho\ne0,1\) the ratio of the second to their sum and
\(U=\sigma\rho(1-\rho)\).

Translate to the centre \((T,X,Z)=(t,\xi,x)+\rho(p,w,d)\). Put
\[
 E=(E_m,E_*)=(pw+b(p),H(p)),\qquad
 C(U)=\ell_x+U(2M(p)d+B_0(p)).
\]
Summing the three coefficient coordinates gives the effective multiplier \(Q^{3-2}=Q\)
and the equations
\begin{equation}\label{eq:moveroot}
 \sigma(TX+b(T),H(T))=-(v,v_0)-UE .
\end{equation}
The remaining phase is
\[
 \sigma G(T,Z)+C(U)^{\mathsf t}Z+L_U(T,X)
          +UF(h)-\rho\big(2UF(h)+\Lambda(h)\big).
\]
Here \(L_U=\ell_t+\ell_\xi+U D_{(0,0,T,X,0)}F(h)\) denotes a linear form on \((T,X)\).
This is the cubic Taylor identity used in \S\ref{sec:ninemoment}. In particular the
coefficient of \(X\) is \(\ell_\xi+U c^{\mathsf t}p\).

The two endpoint tests are imposed at the translated arguments with shifts \(-\rho
h,(1-\rho)h\).

If \(T=0\), the opens give \(H(p)\det M(p)\ne0\). Equation \eqref{eq:moveroot} fixes
\(U\) and imposes two conditions on the three output frequencies. Complete the \(X,Z\)
sums. A full term requires \(C(U)=0\) and \(\ell_\xi+U c^{\mathsf t}p=0\), three more
conditions.

Removing the at most two excluded \(X\)'s for each ratio introduces an error of \(O(Q^4)\), including
the multiplier. The ratio sum is \(O(1)\) except when
\[
                         2UF(h)+\Lambda(h)=0 .
\]
This gives a sixth independent condition on the still free \(\ell_t(p)\), since
\(p\ne0\). We have obtained \((\beta,j)=(4,0)\) or \((5,6)\).
\end{proof}

\begin{lemm}\label{lem:moving-singular-scale}
At a singular projective direction the three vector coefficients determine the scale
up to bounded multiplicity when \(K_q\ne0\), with the stated extra conditions for a
free scalar.
\end{lemm}

\begin{proof}
Take \(T=\lambda q\) with \(\lambda\ne0\) and a fixed rational projective root \(q\)
of \(H\det M\). A nonrational root gives no such \(T\). The endpoints imply
\(\pi_q(p)\ne0\). Write \(M_q=M(q)\), \(r=\rk M_q\in\{1,2\}\) and \(R=\ker M_q\).

The map \(d\mapsto(M(p)d)|_R\) is onto \(R^*\), because \(M(p)\) and \(M(q)\) have no
common radical. Set \(\mu=\sigma\lambda^2\) and form three vectors in a space of
dimension \(4-r\) by the formulas
\[
\begin{aligned}
 A&=(\pi_q(v),v_0,\ell_x|_R),\\
 D&=(\pi_q(E_m),H(p),(2M(p)d+B_0(p))|_R),\\
 K_q&=(P(q),H(q),B_0(q)|_R).
\end{aligned}
\]
Output compatibility and the linear sum along \(R\) are exactly \(A+UD+\mu K_q=0\).
Once compatible, \(X\) is unique for fixed \((U,\rho,\lambda)\), and the \(Z\)-sum has
size \(Q^{2-r/2}\).

If \(K_q\ne0\), there are at most two scales for each \((U,\rho)\). A single possible
\(U\) contributes at most \(Q^{4-r/2}\). If \(U\) is free we have \(A,D\in k K_q\), where
\(k=\FF_Q\). For \(r=2\) the bound \(Q^4\) suffices. For \(r=1\) the bound is
\(Q^{9/2}\).

Requiring \(A\in kK_q\) imposes two independent conditions on the frequencies. At fixed \(p\), variation of
\(w,d\) varies the first and the last coordinates of \(D\) independently. Their affine
two-plane cannot be contained in \(kK_q\). This gives a third joint condition.
\end{proof}

\begin{lemm}\label{lem:moving-radical-scale}
If \(K_q=0\) the scale sum on a nonconstant phase saves a square root. A full scale
and ratio sum requires six joint conditions.
\end{lemm}

\begin{proof}
If \(K_q=0\), then \(H(q)=P(q)=0\) and the scales are free whenever \(A+UD=0\). Fix
any such \(U,\rho\). Write \(b(q)=b_\parallel q\), \(v+UE_m=v_\parallel(U)q\). The
output equation gives
\[
          X=-\lambda b_\parallel-v_\parallel(U)/(\sigma\lambda).
\]

After completing squares on a fixed nondegenerate complement to \(R\), the scale sum
has the factor \(\chi(\lambda)^r\), where \(\chi\) is the quadratic character. Its
additive phase up to a constant is
\[
 \sigma c_q\lambda^3+A_q(U)\lambda+D_q(U)/(\sigma\lambda).
\]
This follows by pairing \(C(U)+\sigma\lambda^2 B_0(q)\) with the inverse binary form
on the complement and dividing by \(-4\sigma\lambda\). All endpoint tests omit a
bounded number of scales or the entire sum.

For odd \(r\) the quadratic character has nontrivial tame monodromy at zero, which an
additive twist of order \(p\) cannot cancel. For even \(r\), a nonconstant phase has a
pole of order at most three, prime to the residue characteristic.

The compact trace formula and the curve conductor bound therefore give \(O(Q^{1/2})\)
in both cases whenever the resulting rank-one sheaf is geometrically nontrivial, by
duality on the open curve and the weight bound of Deligne as in
Lemma~\ref{lem:topphase}.

For a fixed \(U\) this gives at most \(Q^4\), also using the trivial scale estimate at
\(r=2\). If \(U\) is free, \(A=D=0\). The first equation imposes \(4-r\) conditions on the frequencies. The second
imposes \(4-r\) conditions on the displacement, one on \(p\) from \(H(p)=0\), one on \(w\) since
\(\pi_q(p)\ne0\), and \(2-r\) on \(d\).

At \(r=1\) even the square-root scale estimate now gives \((5,6)\). At \(r=2\) it
gives \((9/2,4)\). The trivial scale bound can reach \(Q^5\) only when the scale phase
is constant for a dense set of \(U\). Indeed \(A_q,D_q\) are polynomials of bounded
degree in \(U\) on \(A=D=0\).

Finitely many exceptional \(U\)'s contribute \(O(Q^4)\). If both polynomials vanish
identically, evaluation at \(U=0\) gives
\[
\begin{aligned}
 D_q(0)&=-\ell_\xi v_\parallel(0)-\tfrac14\ell_x^{\mathsf t}M_q^{-1}\ell_x,\\
 A_q(0)&=\ell_t(q)-\ell_\xi b_\parallel
                  -\tfrac12\ell_x^{\mathsf t}M_q^{-1}B_0(q).
\end{aligned}
\]
If \(v_\parallel(0)\ne0\) the first equation determines \(\ell_\xi\). Otherwise
\(v=0\) supplies an extra equation within the allowed line \(kq\). The second then
determines \(\ell_t(q)\). Thus the full term again has at least six actual conditions.
\end{proof}

\begin{lemm}\label{lem:moving-regular-scale}
The remaining directions have bounded multiplicity unless a polynomial vanishes
identically. In that exceptional case the ratio sum gives the rows displayed below.
\end{lemm}

\begin{proof}
At \(H(q)\det M(q)\ne0\) equation \eqref{eq:moveroot} requires
\[
 H(q)\pi_q(v+UE_m)=(v_0+UE_*)P(q),\qquad v_0+UE_*\ne0 .
\]
Unless this direction polynomial vanishes identically there are boundedly many
directions per \(U\), two scales per ratio, and a binary Gauss factor \(Q\). This
contributes \(O(Q^4)\). The identity requires precisely the compatible form of \(P\) treated
before choosing the open.

In those coordinates \(b=0\), \(X=0\), \(v+U pw=0\). A fixed \(U\) gives only \(O(Q)\)
possible \(T\)'s per ratio by the nonzero \(H\)-level, and again contributes \(O(Q^4)\). A
free \(U\) forces \(v=0,pw=0\). The two \(\xi\)-opens give \(w\ne0\), hence \(p=0\).
There are already four joint conditions.

Now fix \(T\) and put \(\sigma=-v_0/H(T)\). The sum in \(Z\) is independent of
\(\rho\), of size \(Q\). One has \(F(h)=0\). The remaining ratio sum is exactly
\[
 \sum_{\rho\ne0,1}\psi\big(\sigma\rho(1-\rho)L(T)-\rho\Lambda(h)\big),
 \qquad L(T)=w c^{\mathsf t}T+d^{\mathsf t}M(T)d .
\]
All ratios in the displayed open occur. If \(L\ne0\), a quadratic Gauss bound off its
line of zeros gives \(O(Q^{9/2})\) after summing \(T\) and restoring the multipliers.
If \(L=0\), its two coefficients determine \(c\) as \(w\ne0\), and the trivial
estimate gives \((5,6)\).

All the conditions in this computation are polynomial rank, coefficient or
compatibility conditions of bounded degree in the original shift and frequency after
pullback. The effective rows, with repetitions suppressed and rounded upwards, are
\[
                     (4,0),\qquad(9/2,3),\qquad(5,6).
\]
Each gives equality in \eqref{eq:movebudget}.
\end{proof}

\begin{lemm}\label{lem:moving-quadratic-shifts}
At opposite scalars the unmasked polar meets both rank tests, and its endpoint
corrections have the required bound on average.
\end{lemm}

\begin{proof}
In the unmasked quadratic calculation of \S\ref{sec:opposite-scalars} let \(m=\rk D_hF\) and
\(i_0\) be the displacement codimension. We need \(i_0+2m\ge7\), strengthened to
\(i_0+2m\ge9\) for a full even scalar sum. At \(p\ne0\) the cross block from
\((t,\xi)\) to the three coefficient coordinates is
\[
 (t,\xi)\longmapsto(p\xi+tw+D_p b(t),D_pH(t)).
\]
At rank \(g_0\) of this block one has \(m\ge2g_0+\rk M(p)\), by restriction to its
kernel and then to the \(x\)-plane. Rank at most four requires \(g_0=1\), which imposes
one condition on \(w\) by testing \(\pi_p(tw+D_pb(t))\) at a \(t\) independent of
\(p\). Rank at most two is impossible.

At \(p=0,w\ne0\) one has \(m\ge4\). At \(p=w=0\), rank at most two requires
\(t\mapsto(c^{\mathsf t}t,2M(t)d)\) to have rank at most one. If \(d=0\) there are
five conditions already.

Otherwise one of the finitely many singular directions \(q\) satisfies \(M(q)d=0,\
c^{\mathsf t}q=0\), supplying two further independent equations. These counts give
both required rank bounds for nonvertex shifts.

Each removed endpoint is a hyperplane of the form \(\xi=0\), or a root line in \(t\),
or a translate. At \(p\ne0\) the difference retains \(a^{\mathsf t}p\,\xi\) on a root
line and retains \(x^{\mathsf t}M(p)x\) on a \(\xi\)-hyperplane.

At \(p=0\) identical vanishing on a root line \(kq\) requires \(w=0,\ c^{\mathsf
t}q=0,\ M(q)d=0\), by successively reading the coefficient of \(a,\xi,x\). On a
\(\xi\)-hyperplane it requires \(w=0,d=0\), using regularity of \(M\).

Thus identical vanishing imposes at least five conditions on the displacement in all cases, also over the
algebraic closure. The subset of shifts has proportion \(O(L^{-5})\). Off it each
deleted endpoint meets the difference properly and contributes \(O(B^{n-2}/Q+B^{n-1}/Q^2)\)
in the opposite scalar term.

On it we may bound the whole term by \(O(B^{n-1}/Q+B^n/Q^2)\), since the nonvertex
quadratic cuts properly. This proves the masked estimate on the original grid.
\end{proof}

\begin{proof}[Proof of Theorem~\ref{thm:moving}]
Use Lemmas~\ref{lem:moving-residue-form}--\ref{lem:moving-quadratic-shifts} and sum
the single scalar on the retained open for the diagonal. Restore the original vertex
and use Lemma~\ref{lem:shortquotient} when a short vertex occurs.

For the single-scalar sum, each scalar specifies a nonzero level of \(H(t)\), with
\(O(Q)\) choices of \(t\), and determines \(\xi\) once \(t\) is fixed. Gaussian
summation in \(x\) gives \(Q\). Including \(Q^{3-1}\) and summing the scalar gives
\(O(Q^5)\) in eight variables.

A vertex coordinate gives \(Q\) and one zero frequency, a net factor \(O(B)\) after
Poisson summation. Thus \(C(0)\ll B^n/Q+B^{n-8}Q^5\ll B^n/Q\). Start from the
dimension-six and dimension-seven theorems.

For \(n\ge10\) take \(H_F<B^{19/25}\) by Theorem~\ref{thm:strong}, with the nonnormal
case already treated. Any nonzero shift reducing to a vertex gives a genuine short
vertex by \(BH_F=o(PQ)\).

Lemma~\ref{lem:shortquotient} then applies by induction in this same family on the
number of vertex coordinates. Otherwise the diagonal alone remains and satisfies the bound since
\(n/5\ge2\). Proposition~\ref{prop:budget} and \eqref{eq:difference} finish the count
with the original relative height.
\end{proof}

\subsection{Regular binary pencils in seven or more quadratic variables}\label{sec:largeregular}

We prepare for the case where the span has codimension two.
The two normal parameters give a symmetric pencil
$M(t)=t_1M_1+t_2M_2$. We begin with a regular pencil, so that
$\det M(t)$ is not identically zero. Away from the roots of
the determinant we complete the square in all the quadratic
variables. At a root we must also impose the compatibility
condition on the radical.

\begin{theo}\label{thm:largeregular}
Suppose the vertex-free quotient of a geometrically integral cubic has geometric
equation
\[
 F=X^{\mathsf t}M(t)X+b(t)^{\mathsf t}X+C(t),\qquad
       \dim X=m\ge7,\quad \dim t=2,
\]
where \(M\) is a symmetric linear pencil with \(\det M\not\equiv0\), \(b\) is
quadratic and \(C\) cubic. Suppose every nonzero geometric member has rank at least
three. The estimate \eqref{eq:dimension-growth} holds over every fixed number field
and with arbitrary vertex.

For \(m\ge8\) the bound is \(O_{K,n}(B^{n-2})\).
\end{theo}

\begin{lemm}\label{lem:regular-large-open}
The containing space and the endpoint determinant open descend. After centring, the
quadratic coefficient is \(\sigma M(T)\) and the translated frequency and constant
terms are as below.
\end{lemm}

\begin{proof}
On the essential quotient the \(m\)-space \(t=0\) is unique on the cubic. A second
such space projecting to one normal dimension would give an \((m-1)\)-dimensional
totally isotropic space for a member of rank at least three.

For projection to two dimensions it would give an \((m-2)\)-dimensional totally
isotropic space for a nonsingular member, whereas \(m-2>\lfloor m/2\rfloor\).

Thus the space descends, its Grassmann coordinates have polynomial height as in
\S\ref{sec:moving}, and a basis and the displayed tensors over \(K\) require only
linear algebra. Independence of the two forms rules out a vertex displacement in
\(t\).

Regularity then rules out a common radical in \(X\). Choose a good prime retaining the
ranks by \S\ref{sec:primes}. Use \(\theta=1/5\) and the descended mask \(\det
M(t)\ne0\). It deletes boundedly many proper hyperplane sections. With \(s=m+2\)
effective variables the test is
\[
                            6\beta-j\le5m-6 .
\]

Write the shift as \((d,p)\) and frequency as \((v,l)\) in the \(X,t\) coordinates.
For nonopposite scalars use \(U,\rho,\sigma\) as in \S\ref{sec:moving}.

At the centre \((Z,T)\) the phase has \(Z\)-linear coefficient \(\sigma b(T)+v+UD_0\),
with \(D_0=2M(p)d+b(p)\), and \(Z\)-quadratic coefficient \(\sigma M(T)\). Its other
terms are
\[
 \sigma C(T)+l(T)+U D_{(0,T)}F(h)+UF(h)
                       -\rho(2UF(h)+\Lambda(h)).
\]
\end{proof}

\begin{lemm}\label{lem:regular-large-centre}
At a regular centre the scalar-fibre bounds in the true frequencies meet the
fifth-scale criterion for \(m\ge7\).
\end{lemm}

\begin{proof}
At \(\det M(T)\ne0\) integration in \(Z\) gives a factor \(Q^{m/2}\), with the quadratic
character of \(\sigma^m\det M(T)\). At fixed displacement, scalars and \(v\), the
remaining sum is on an open of the \(T\)-plane with the two original endpoint masks.
Its linear twists are the two actual \(l\)'s.

The quadratic-twist form of Lemma~\ref{lem:fouriersupport} gives codimension at least
\(i-2\) for degree \(i\ge2\). At \(m=7\) fix a nonopposite pair of scalars and sum
first on the full regular centre locus.

On a regular ray \(T=\lambda t_0\), homogeneity gives a Laurent phase
\(c_3\lambda^3+c_1\lambda+c_{-1}/\lambda\) up to a constant. The determinant supplies
the factor \(\chi(\lambda)\).

Its sum over \(\lambda\ne0\) is half the difference of the sums after \(\lambda=s^2\)
and \(\lambda=\zeta s^2\) for a nonsquare \(\zeta\). In the nonconstant case at least
one of the two points \(0,\infty\) is a pole on each parametrization, of order at most
six.

In characteristic greater than six this order precludes an Artin--Schreier coboundary.
Thus the top compact group on each punctured line vanishes by duality. The uniform
Betti bound and the weight bound in degree one give \(O(Q^{1/2})\). In the constant
case the two sums cancel.

Thus the regular centre plane contributes \(O((Q+1)Q^{7/2}Q^{1/2})=O(Q^5)\) for the
fixed scalar pair. Restoring the two endpoint masks removes portions of at most
fourteen affine lines in this plane, since each mask is the translate of the
complement of the pencil's at most seven root directions.

Their total contribution is at most \(14Q\cdot Q^{7/2}=O(Q^{9/2})\). This proves the same
\(O(Q^5)\) bound on the actual open at every frequency.

For a full two-dimensional scalar fibre the two scalar sums cancel the normalization
\(Q^{-2}\). When \(m=7\), the regular part has amplitude \(O(Q^{9/2})\) off the union
of the degree-three and degree-four supports.

This union has codimension at least one, and its amplitude is \(O(Q^5)\) by the radial
estimate. Thus the two rows \((9/2,0),(5,1)\) satisfy \(6\beta-j\le29\). For \(m=8\),
use degrees through four with \(\beta=(m+i)/2\) and \(j=\max(0,i-2)\).

For \(m\ge9\), absolute summation over the normal plane gives \(6(m/2+2)\le5m-6\).
Over a locus with scalar fibre dimension \(t'<2\) one loses at most \(2-t'\) of the
projected conditions and gains \(2-t'\) powers in the amplitude, as in
\S\ref{sec:ninemoment}.

Thus these are bounds on the original displacement and frequency.
\end{proof}

\subsubsection{}

What do the roots of the binary determinant contribute? Each projective root gives one
singular direction of the regular pencil. Its multiplicity is the order of vanishing
after dehomogenizing at that point. A squarefree binary form has no repeated geometric
root.

A common root of several outputs is a projective direction at which they all vanish.

\begin{lemm}\label{lem:regular-large-singular}
On a singular direction the compatibility vector bounds the scale and yields the
stated single-\(U\) and free-\(U\) rows. In the borderline free case a further
independent linear frequency is fixed.
\end{lemm}

\begin{proof}
For \(T=\lambda q\ne0\) at a root of \(\det M\), set \(r=\rk M(q)\), \(k_1=m-r\),
\(R=\ker M(q)\). We need only rational directions in the descended coordinates. The
opens give \(p\notin kq\). Consequently \(M(p)|_R\) is injective, by regularity of the
pencil, and \(d\mapsto D_0|_R\) is surjective.

With \(\mu=\sigma\lambda^2\) put \(A=v|_R,\ D=D_0|_R,\ K_1=b(q)|_R\). The
compatibility equation is \(A+UD+\mu K_1=0\). The Gauss factor including its radical
is \(Q^{m-r/2}\) before normalization.

If \(K_1\ne0\), the scale is determined up to sign at each \(U,\rho\). At a single
possible \(U\) we have \(\beta=m-r/2-1\) and \(A\in\langle D,K_1\rangle\), giving
\(j\ge\max(0,k_1-2)\). At free \(U\), both \(A,D\) belong to the line of \(K_1\). Thus
\(\beta=m-r/2,\ j\ge2(k_1-1)\).

These conditions are in \(v,d\) separately at fixed \(p\). The respective values of
\(6\beta-j\) are at most \(5m-2r-4\) and \(4m-r+2\).

If \(K_1=0\), the scale is free. At a single possible \(U\), \(\beta=m-r/2\) and
\(A\in kD\) imposes \(k_1-1\) conditions. For odd \(r\) one gains \(1/2\) in \(\beta\),
since completion on the nondegenerate quotient gives the scale character
\(\chi(\lambda)^r\).

As in \S\ref{sec:moving}, the scale phase is a linear combination of
\(\sigma\lambda^3,\lambda,1/(\sigma\lambda)\) up to a constant, and the mask omits
boundedly many scales or the entire contribution. Thus \(6\beta-j\le5m+1-2r\),
improved by three at odd rank. This fits at \(r\ge3\).

At free \(U\), \(A=D=0\), imposing \(2k_1\) conditions. Trivial summation gives
\(6\beta-j=4m+6-r\), again improved by three at odd rank. For \(m\ge7,\ r\ge3\) the
only uncovered pair is \(m=7,r=4\). If the scale phase is nonconstant we again gain
\(1/2\) by the curve bound.

Finitely many exceptional \(U\)'s contribute within the bound for a fixed \(U\) above. If the coefficient
of \(\lambda\) vanishes identically in \(U\), evaluate at \(U=0\) to obtain
\[
             l(q)-\tfrac12 v_{\rm nd}^{\mathsf t}M_{\rm nd}^{-1}
                                                   b(q)_{\rm nd}=0 .
\]
The subscript denotes a fixed complement to \(R\). The restrictions vanish on \(R\).
This is one independent actual frequency condition after \(A=D=0\), which lowers
\(4m+6-r\) to \(29\) in the remaining pair.
\end{proof}

\begin{lemm}\label{lem:regular-large-zero}
At zero centre and at opposite scalars the invertible endpoint and polar rank
conditions give the required original-grid bounds.
\end{lemm}

\begin{proof}
At \(T=0\) the endpoint masks imply \(M(p)\) invertible. The \(Z\)-sum imposes
\(v=-UD_0\). At \(D_0\ne0\) it fixes \(U\) and gives \(m-1\) conditions. The remaining
ratio sum is \(O(1)\) unless \(2UF(h)+\Lambda(h)=0\).

Since \(p\ne0\), this supplies the additional independent frequency \(l(p)\), giving
\(\beta=m-1,\ j=m\) on the full sum. At \(v=D_0=0\) there are \(2m\) conditions and
even \(\beta=m\) suffices. The mask imposes no further ratio restrictions here.

For opposite scalars at \(p\ne0\) the polar contains the \(M(p)\) block. Rank three or
four therefore requires a root direction and imposes at least one condition on the displacement, whereas
rank at most two is impossible. At \(p=0,\ d\ne0\), the cross block \(t\mapsto M(t)d\)
has rank two or one.

In the latter case \(d\) belongs to the radical of a singular member, so there are at
least \(2+3=5\) displacement conditions. The polar rank is at least twice the cross
rank. This gives \(i_0+2R'\ge7\), and \(i_0+2R'\ge9\) for the full even sum, with
\(R'\) the polar rank.

On a removed endpoint line the difference retains \(X^{\mathsf t}M(p)X\) at \(p\ne0\).
At \(p=0\) identical vanishing on a root direction \(q\) requires \(M(q)d=0\), again
imposing at least five conditions on the displacement. The two endpoint estimates are as
in \S\ref{sec:moving}.
\end{proof}

\begin{proof}[Proof of Theorem~\ref{thm:largeregular}]
Apply Lemmas~\ref{lem:regular-large-open}--\ref{lem:regular-large-zero} to the
correlations. To handle the reduced vertex shifts complete the single transform on the
endpoint open.

Finally the single transform on the mask is \(O(Q^{m/2+2})\) by the regular Gauss
bound. With arbitrary added vertices this gives \(C(0)\ll B^n/Q\), since
\(Q^{m/2+3}\ll B^{m+2}\). At \(m\ge8\) the reduced vertex displacements have
codimension \(m+2\ge10\), sufficient at this scale.

At \(m=7\) use \(D_7\) in the vertex-free case and the short-vertex induction of
\S\ref{sec:moving} after the strong coefficient cutoff, so that only the zero shift
remains when \(n\ge10\). This proves the stated estimates in the original height.
\end{proof}

\subsection{The scalar ratio in a six-variable pencil}\label{sec:sixregular}

For a regular pencil in six quadratic variables, the elementary
Fourier support estimate falls short by two conditions in the
first critical case. Example~\ref{ex:square-determinant} at the
end of the subsection illustrates the difficulty. We recover
these conditions by retaining the scalar ratio after Gaussian
summation and comparing the two square classes at the same
frequencies.

\begin{lemm}\label{lem:dilationlisse}
Let \(k\) be a finite field and fix a nontrivial additive character
\(\psi:k\to\overline{\QQ}_2^\times\). Take \(\overline{\QQ}_2\)-coefficients. Let
\(W\) be locally closed in affine space and \(f:W\to\Aff^1\) regular.

Fix a complexity bound for \(W\) and the graph of \(f\), bounding the ambient
dimension and the number and degrees of the defining equations and inequations.

Let \(\mathcal K\) be the constant rank-one sheaf or the quadratic Kummer sheaf of a
regular unit \(g\) on \(W\), with the graph of \(g\) subject to the same bound. For
residue characteristic sufficiently large in terms of these bounds, the sheaves
\[
 \lambda\longmapsto H_c^i(W_{\bar k},
                   \mathcal K\otimes\mathcal L_{\psi(\lambda f)})
\]
are geometrically lisse on \(\mathbf G_m\), uniformly in the indicated complexity.
\end{lemm}

\begin{lemm}\label{lem:ratio-tame}
Before adding the character, the bounded ranks give tame generic constituents at
infinity. For a simple middle extension the dimensions after a nonzero Fourier twist
are constant on \(\mathbb G_m\).
\end{lemm}

\begin{proof}
Work first over \(\QQ_2\), before introducing the additive character. The fibre
\(f^{-1}(t)\) is a section of the graph of \(f\). Its compact Betti numbers are
uniformly bounded by the affine Betti estimate of \cite[Theorem~12]{katzbetti}, using
the open charts of \S\ref{sec:fourfinite}.

In the quadratic case apply the same argument to \(u^2=g\) above this fibre and take
the sign summand. Compactly supported base change now bounds the generic ranks of
\(R^j f_!\mathcal K\) independently of the coefficients. If \(r_0\) bounds these
generic ranks, choose \(p>2^{r_0}\).

Katz's tameness criterion then applies to the \(\QQ_2\)-sheaves \(R^j f_!\mathcal K\)
before extension of coefficients and before tensoring with an additive character sheaf
\cite[Corollary~8, pp.~882--883]{katz}.

On a smooth dense open of the target, perverse truncation is ordinary truncation up to
shift. The generic local systems of the simple perverse constituents over
\(\overline{\QQ}_2\) consequently have tame inertia at infinity.

A punctual constituent has lisse Fourier transform. For a simple middle extension
\(j_*\mathcal V[1]\), tensor its underlying sheaf with \(\mathcal L_{\psi(\lambda
t)}\), where \(\lambda\ne0\). Compactly supported \(H^0\) vanishes by the
middle-extension property.

Compactly supported \(H^2\) vanishes by duality since the tame representation at
infinity acquires a nontrivial wild character. At each finite puncture the additive
character sheaf extends lisse across the puncture.

Tensoring by it preserves the dimension of inertia invariants in the middle-extension
stalk and the Swan conductor there. At infinity \(\mathcal V\) is tame and the
additive character has break one, so the Swan conductor of the tensor product is
\(\operatorname{rank}\mathcal V\).

The Euler--Poincar\'e formula therefore gives the same dimension for \(H_c^1\) at
every \(\lambda\ne0\) \cite[Notation and conventions, Euler--Poincar\'e characteristic
formula]{sawin}.
\end{proof}

\begin{proof}[Proof of Lemma~\ref{lem:dilationlisse}]
Apply Lemma~\ref{lem:ratio-tame} to the constituents of the compact direct image.
Fourier inversion and the support criterion identify the lisse sheaves of the
assertion.

The normalized Fourier transform preserves simple perverse sheaves \cite[Th\'eor\`eme
1.3.2.3 and Corollaire 1.3.2.4]{laumon}. A punctual transform is supported at zero by
the preceding vanishings.

Otherwise it is a middle extension, and its stalk in degree \(-1\) has full generic
rank on \(\mathbf G_m\). At a puncture this stalk is the space of inertia invariants,
so full rank implies lissity.

Extensions and the perverse truncation triangles give lisse ordinary cohomology
sheaves on \(\mathbf G_m\) for the transform of \(Rf_!\mathcal K\). Compactly
supported base change identifies their stalks, up to the Fourier shift, with the
groups in the statement.
\end{proof}

For the application below one may work with constant coefficients on the fixed cover
\(u^2=g\) of the graph of \(f\). Apply Lemma~\ref{lem:dilationlisse} there to the
pullback of \(f\). The deck involution acts on the resulting lisse sheaves on
\(\mathbf G_m\).

Its sign projector over \(\overline{\QQ}_2\) gives the lisse summand with the
quadratic Kummer twist at every nonzero scalar. Adjoining the single equation
\(u^2=g\) preserves the required uniform bound on the graph complexity.

\begin{theo}\label{thm:sixregular}
The bound \eqref{eq:dimension-growth} in Theorem~\ref{thm:largeregular} also holds for
\(m=6\), with arbitrary vertex.
\end{theo}

\begin{lemm}\label{lem:six-regular-height}
After removing a short vertex, the remaining pencil count reduces to \(n=10\) and
\(B^{14/25}<H_F<B^{19/25}\).
\end{lemm}

\begin{proof}
Use Theorems~\ref{thm:five-six} and~\ref{thm:dseven} for \(n=8,9\). For \(n\ge10\)
apply Theorem~\ref{thm:strong} at \(H_F\ge B^{19/25}\). A vertex vector of relative
length \(O(B)\) is handled by induction in the same effective family using
Lemma~\ref{lem:shortquotient}.

The constant in this length test can be chosen uniformly in the cubic and \(B\).

We now reduce the remaining count to \(n=10\) and \(B^{14/25}<H_F<B^{19/25}\). First the
Hessian has rank eight at some point of the effective quotient. To see this choose
independent pencil parameters \(q_1,q_2\) with \(M(q_1)\) invertible.

The irreducible quadric \(X^{\mathsf t}M(q_1)X=0\) contains an \(X\) with \(X^{\mathsf
t}M(q_2)X\ne0\), since the pencil members are independent. At \((X,sq_1)\) the tangent
block is \(sA\), \(A=2M(q_1)\).

In the normal frame \(q_1,q_2\), let \(B_0\) be the mixed block at \(s=0\), with
columns \(2M(q_j)X\). The coefficient of \(s^{-1}\) in the normal Schur complement is
\(-B_0^{\mathsf t}A^{-1}B_0\).

Its \((1,1)\)-entry is zero and the off-diagonal entry is \(-2X^{\mathsf t}M(q_2)X\),
so this coefficient matrix is invertible. The full Hessian determinant is then nonzero
for general \(s\).

Use the quotient weights \(w_1\ge\cdots\ge w_8\) of \S\ref{sec:c5}, \(H=C_{K,n}H_F\),
and \(W=\sum_i w_i\). Independence of the two heaviest partials gives
\(w_2+w_7+w_8\le1\), since otherwise both would be supported on the square of the
lightest variable.

If \(w_1\le1/2\), it follows that \(W\le7/2\). For \(w_1>1/2\), its variable occurs
linearly. A nonzero full Hessian determinant gives \(2W\le8\) by counting the row and
column weights in a nonzero determinant term, so \(W-w_1\le7/2\). Put \(t=n-8\).

When \(H_F\le B^{7t/25}\), the first branch gives \(J_V\ll B^t\), and a vertex minimum
\(O(B)\) by the product formula for minima. In the linear branch its inverse-image
space \(A_1\) has \(J_{A_1}\ll B^{49t/50}\).

The resultant argument of \eqref{eq:linearcone} in the seven remaining quotient
coordinates gives \(O_{K,n}(B^{n-2})\), since all \(t\) vertex minima exceed
a fixed multiple of \(B\) and $49t/50<t$.

This handles \(H_F\le B^{14/25}\) at \(n=10\) and the whole remaining height range at
\(n=11\), where \(7t/25=21/25>19/25\).

For \(n\ge12\), the same weight argument needs only \(W\le4\) if \(w_1\le1/2\), or
\(W-w_1\le5\) otherwise by the partials inequality and \(w_i\le1\). Since
\(5(19/25)<4\le t\), these bounds again give a short vertex or the linear-variable
count throughout the remaining height range.

This completes the arithmetic reduction.
\end{proof}

\begin{lemm}\label{lem:six-regular-boundary}
At the fifth scale the singular directions, zero centre, opposite scalars and removed
determinant lines are within the eight-effective-variable bound, with the
regular-centre contribution below still to be estimated.
\end{lemm}

\begin{proof}
For the ten-coordinate count, the uniqueness argument for the six-space in
\S\ref{sec:largeregular} still applies. Choose the two primes and the determinant mask
as there.

The single transform on the mask is \(O(Q^5)\) in the eight effective variables, so
Poisson summation gives \(C(0)\ll B^n/Q+B^{n-8}Q^5\ll B^n/Q\). A nonzero shift
reducing to a vertex would be a genuine short vertex because \(BH_F=o(PQ)\), as in
\S\ref{sec:moving}.

Thus the sole diagonal contributes \(O(B^n/(QL^n))\). The same opposite-scalar and endpoint
tests apply. At zero centre \((\beta,j)=(m-1,m)\) and \((m,2m)\) both fit
\(6\beta-j\le24\).

At a singular direction the estimates with a determined scale or a single \(U\) in
\S\ref{sec:largeregular} still fit at \(m=6,r\ge3\), including the odd-rank saving.
When \(U\) and the scale are both free, the square-root scale bound gives
\(4m+3-r\le24\). The remaining even rank is \(r=4\).

A full scale sum on a dense set of \(U\) forces two equations at \(U=0\). The
coefficient of \(\lambda\) determines \(l(q)\) as above, and the coefficient of
\(1/(\sigma\lambda)\) gives \(v_{\rm nd}^{\mathsf t}M_{\rm nd}^{-1}v_{\rm nd}=0\). The
radical frequencies have already vanished.

The latter is a nonzero quadratic on the four independent quotient frequencies. These
are the two additional conditions needed for \((5,6)\). Boundedly many exceptional
\(U\)'s satisfy the bound for a fixed \(U\).

On \(\det M(T)\ne0\) remove the two translated determinant masks temporarily. In the
\(T\)-plane each removed set consists of boundedly many affine lines for each scalar
pair.

Gaussian summation gives \(Q^3\) before normalization, so the total contribution including
\(Q^{-2}\) is \(O(Q^4)\) at every shift and frequency. No centre with singular
\(M(T)\) has been included in this enlargement.
\end{proof}

\subsubsection{}

Why do two conics occur in the calculation? The substitution
$U\lambda^2=\rho(1-\rho)$ accounts for the ratios $\rho$ for
which $\rho(1-\rho)/U$ is a square. Choose a nonsquare $d_0$
in the residue field. The twist by $d_0$ accounts for the other
ratios. Both conics must enter the same frequency estimate.

\begin{lemm}\label{lem:six-ratio-twists}
The regular-centre sum is the half-sum on the two conics for \(d=1,d_0\), with phase
\(\eta f_{\nu/d,l'/d}-\kappa\rho\). Their graphs have bounded complexity.
\end{lemm}

\begin{proof}
Put \(\nu=v+UD_0,\ l'=l+U D_{(0,\,\cdot\,)}F(h)\), using the notation of
\S\ref{sec:largeregular}. On \(W=\{\det M(W')\ne0\}\subset\Aff^2\) write
\[
 f_{\nu,l'}(W')= C(W')+l'(W')
 -\tfrac14\big(b(W')+\nu\big)^{\mathsf t}
                        M(W')^{-1}\big(b(W')+\nu\big).
\]
At fixed \(U\ne0\) the scalar ratio \(\rho\) ranges over \(\rho\ne0,1\). On the finite
\emph{\'etale} double cover \(U\lambda^2=\rho(1-\rho)\) change variables \(T=\lambda
W'\), so \(\sigma=\lambda^{-2}\).

Homogeneity gives the phase \(\lambda f_{\nu,l'}(W')-\kappa\rho\), up to a constant,
with \(\kappa=2UF(h)+\Lambda(h)\). The determinant character is \(\mathcal K=\mathcal
L_{\chi(\det M(W'))}\) from \(W\) alone, since \(m=6\) is even.

The trace map for this finite \emph{\'etale} cover, divided by two on
\(\overline{\QQ}_2\)-coefficients, splits pullback, so compact-degree vanishings
descend. At the level of sums over \(k\), fix a nonsquare \(d_0\in k^\times\) and set
\(a=\rho(1-\rho)/U\).

Exactly one of \(s^2=a\) and \(s^2=d_0a\) has solutions in \(k\), and it has two. Thus
the original ratio sum is half the sum over these two conics with the summand pulled
back to each. More explicitly, take \(d=1\) or \(d=d_0\), and write
\(s^2=d\rho(1-\rho)/U\).

With \(T=sW'\) one has \(\sigma=d/s^2\). Setting \(\eta=ds\) gives
\((U/d^3)\eta^2=\rho(1-\rho)\), and the phase is \(\eta
f_{\nu/d,l'/d}(W')-\kappa\rho\) up to the same constant. The determinant contributes
the same quadratic character on both charts, since its degree is six.

At the level of these remaining sums the multiplier from Gaussian summation and the
original normalization is \(Q^{3-2}=Q\). Write \(D=\det M\). The entries of \(M\) are
linear, so \(D\) has degree at most six and the entries of \(\operatorname{adj}M\)
have degree at most five.

The entries of \(b\) have degree at most two. Thus
\[
 N=(C+l')D-\tfrac14(b+\nu)^{\mathsf t}\operatorname{adj}(M)(b+\nu)
\]
has degree at most nine. The graph of \(f_{\nu,l'}\) on \(W\) is given by \(D\ne0\)
and \(D z=N\). The Kummer function is \(D\) itself. These bounds hold for every
displacement, frequency and residue field of sufficiently large characteristic.
\end{proof}

\begin{lemm}\label{lem:six-ratio-involution}
On either of the smooth ratio conics the nonzero ratio twist kills the compact group
in base degree two for the lisse spatial groups.
\end{lemm}

\begin{proof}
Apply Lemma~\ref{lem:dilationlisse} to the graph \(Dz=N\) with the determinant unit
\(D\). On \(\lambda\ne0\) the ordinary spatial groups used in the ratio calculation
are lisse with ranks equal to those at \(\lambda=1\).

Their pullback to the ratio conic admits a quotient \(\mathcal L_{\psi(\kappa\rho)}\)
only when \(\kappa=0\). On either conic write \(c\lambda^2=\rho(1-\rho)\), with
\(c=U/d^3\). The double cover of the \(\lambda\)-line ramifies at the two nonzero
values \(4c\lambda^2=1\).

Its quadratic function field is therefore linearly disjoint from every finite Galois
\emph{\'etale} cover of the punctured line, giving surjectivity on geometric
fundamental groups as in Lemma~\ref{lem:planemoment}. A quotient descends along this
surjection and is invariant under the involution.

The involution changes the proposed quotient by the character of \(\kappa(1-2\rho)\)
when \(\kappa\ne0\). Nontriviality also follows from a simple pole on the conic at
infinity. Thus \(H_c^2\) on the ratio curve after twisting vanishes for all these
lisse sheaves at \(\kappa\ne0\).
\end{proof}

\begin{lemm}\label{lem:six-ratio-support}
For a nonconstant spatial phase the full exceptional scalar fibre has row \((9/2,3)\)
on the union of the two square-class frequency supports.
\end{lemm}

\begin{proof}
First restrict to \(U\)'s where \(f_{\nu,l'}\) is nonconstant. In the spatial variable
write \(f_{\nu,l'}=f_3+f_1+f_{-1}\) by homogeneity. Then
\(f_{\nu/d,l'/d}=f_3+d^{-1}f_1+d^{-2}f_{-1}\), and, for \(a^2=d\) in \(\bar k\), one
has \(f_{\nu,l'}(aW')=a^3 f_{\nu/d,l'/d}(W')\).

Scalar multiplication preserves \(W\), so the two rational twists are nonconstant
together. On a general affine line meeting the determinant open each nonconstant phase
has a pole of positive order below the residue characteristic.

Its geometrically nontrivial additive character, of odd prime order, stays nontrivial
after the quadratic twist. Duality on the smooth determinant open therefore kills the
spatial degree-four group on both conics, for every nonzero dilation.

The remaining rows of compact Leray have spatial degree at most three and base degree
at most two. Only the term of bidegree \((2,3)\) could contribute above total degree
four.

It vanishes if \(\kappa\ne0\) by the ratio calculation, and it also vanishes if the
degree-three spatial group at \(\lambda=1\) for the covector on that conic is zero, by
lissity on the punctured scalar line. The trace and Betti bounds give \(O(Q^2)\) per
\(U\) in these cases.

Multiplying by \(Q\) and summing over \(U\) gives \(O(Q^4)\). The remaining \(U\)'s
contribute \(O(Q^{5/2})\) each before the multiplier. To have a one-dimensional set of
such \(U\)'s requires \(F(h)=\Lambda(h)=0\). It also requires the frequency line
\[
                  U\longmapsto (v+UD_0,\ l+U D_{(0,\,\cdot\,)}F(h))
\]
to meet a fixed proper closed set densely. Take this set to be the closure \(E\) of
the nonvanishing degree-three support on \(W\) at \(\lambda=1\), in the eight actual
\((\nu,l')\)-coordinates.

At fixed \(\nu\) the two \(l'\)-coordinates twist the identity map of \(W\), with the
determinant unit giving a lisse quadratic twist. Lemma~\ref{lem:fouriersupport} bounds
the dimension of the constructible degree-three support in these two coordinates by
one.

The joint constructible support therefore has dimension at most \(6+1=7\), as does its
closure \(E\) in the eight frequencies. In the two rational conic sums above, the
covectors are \(w=(\nu,l')\) and \(d_0^{-1}w\).

Taking \(E\cup d_0 E\) gives a common closed exceptional set of dimension at most
seven. Use this enlarged \(E\) for both sums. Bounded complexity follows from the same
compact direct images and the invertible scalar change of coordinates.

Lissity in \(\lambda\) makes this test necessary on the conic. Taking \(U=0\) in the
closed condition gives \((v,l)\in E\).

For these nonzero frequencies the shifts satisfy \(F(h)=0,\Lambda(h)=0\), a proper
hyperplane section of the geometrically integral cubic in its original eight effective
variables. This supplies two displacement conditions after the one on the frequency.
Zero frequency already has eight conditions.

Thus the one-dimensional exceptional scalar set gives \((9/2,3)\), and boundedly many
exceptional \(U\)'s contribute \(O(Q^{7/2})\). The use of a closed frequency support here
does not require continuity of a compact cohomology stalk under specialization.
\end{proof}

\begin{lemm}\label{lem:six-ratio-constant}
For a dense family of constant phases, two regular parameters give two independent
quadratic equations on the displacement and four independent frequency conditions.
\end{lemm}

\begin{proof}
It remains to bound the \(U\)'s for which \(f_{\nu,l'}\) is constant. All such \(U\)
satisfy the coefficient equations below, including those at which the determinant
character kills the top group. The homogeneous parts of degrees three, one and minus
one must vanish separately.

In particular, at each regular \(t\),
\begin{equation}\label{eq:regularcoeff}
 \nu^{\mathsf t} M(t)^{-1}\nu=0,\qquad
     l'(t)=\tfrac12 b(t)^{\mathsf t}M(t)^{-1}\nu .
\end{equation}
A single \(U\) contributes \(O(Q^4)\) even by trivial summation in \(\rho,W'\). For a dense
set of \(U\)'s these identities hold at \(U=0\). At two independent regular parameters
\(t_1,t_2\), the two quadrics in \(v\) are nonproportional and nondegenerate, hence
have no common factor.

The two other equations then fix both \(l\)'s. Comparing the linear coefficient of
\(U\) in the second identity gives, for \(i=1,2\),
\[
 D_{(0,t_i)}F(d,p)
       -\tfrac12 b(t_i)^{\mathsf t}M(t_i)^{-1}
                                       (2M(p)d+b(p))=0 .
\]
For every \(p\) their leading quadratic parts in \(d\) are \(d^{\mathsf t}M(t_i)d\),
again coprime and nonproportional. Hence the affine equations give two independent
displacement conditions, including at singular \(M(p)\).

This proves \((5,6)\) uniformly, even for the square determinant in
Example~\ref{ex:square-determinant}. The parameters \(t_i\) can be chosen from a fixed
finite grid avoiding the degree-six determinant and each other's direction. The scalar
partitions above have bounded complexity.

The zero-dimensional sets of \(U\)'s therefore have bounded cardinality. Uniform Betti
bounds after rational substitution and a finite double cover follow from the bounded
equations as in Lemma~\ref{lem:fouriersupport}. All three effective rows
\((4,0),(9/2,3),(5,6)\) satisfy the original-box test.

This finishes the induction within the stated pencil family.
\end{proof}

\begin{proof}[Proof of Theorem~\ref{thm:sixregular}]
The height range, singular centres and regular ratio are covered by
Lemmas~\ref{lem:six-regular-height}--\ref{lem:six-ratio-constant}. In particular the
top-weight estimate includes both square classes before projecting to displacements.

Proposition~\ref{prop:budget} returns the bound to the original eight effective
variables with their vertex.
\end{proof}

\begin{exem}\label{ex:square-determinant}
For six quadratic variables and two normal parameters the effective eight-variable
fifth-scale test is \(6\beta-j\le24\). At a regular centre, weights three and four of
the two-parameter sum would require respectively three and six joint conditions at
full scalar dimension.

The elementary Fourier support count alone gives one and two. For a square determinant
this deficit already has a fixed-scalar manifestation. Take the six diagonal entries
in equal pairs \(l_1,l_1,l_2,l_2,l_3,l_3\) of distinct binary directions, with
\(b=C=0\).

At fixed scalars and shift let \(\nu,L\) be the translated frequencies on the
quadratic and normal variables. The regular-centre phase is
\[
 L(T)-\frac1{4\sigma}\sum_{i=1}^3
              \frac{\nu_{2i-1}^2+\nu_{2i}^2}{l_i(T)} .
\]

Its determinant character is constant. The phase is constant exactly at \(L=0\) and
vanishing of the three numerators, by their distinct polar divisors. These are five
independent geometric conditions. The open still has a top class there.

\S\ref{sec:sixregular} recovers two displacement equations by comparing the scalar
coefficients and handles the next weight on the ratio conic.
\end{exem}

\subsection{A common radical in eight effective variables}\label{sec:activeeight}

We next allow the two quadrics to have a common radical.
On the effective quotient the derivatives in a basis of the
radical are independent binary quadrics. We shall use them to
count differences in a fibre. When the determinant has a root
of high multiplicity we can refine this count along a flag.

\begin{theo}\label{thm:activeeight}
Suppose the vertex-free quotient of a geometrically integral cubic has eight variables
and contains a geometric vector six-space \(S_b\). The two normal derivatives restrict
to a pencil of quadratic forms on \(S_b\).

If each nonzero geometric parameter gives rank at least three and the pencil is
regular after quotient by its common radical, then \eqref{eq:dimension-growth} holds
over every fixed number field, in every original coordinate system and with any number
of vertex variables.
\end{theo}

\begin{lemm}\label{lem:eight-radical-descent}
The containing six-space and its common radical descend. After quotienting short
vertices the remaining problem has \(k_0\ge2\) and \(T\le B^{19/25}\).
\end{lemm}

\begin{proof}
Denote by \(V_0\) the full vertex, by \(S\) the preimage of \(S_b\), and by \(A\) the
preimage of the common radical. Write \(k_0=\dim V_0\), \(f=\dim(A/V_0)\),
\(b=\dim(S/A)=6-f\), \(n=k_0+8\), \(T=H_K([F])\) and \(J_0=J_{V_0}\). The case \(f=0\)
is Theorem~\ref{thm:sixregular}.

For \(b\le3\) the minimum rank is impossible, since in dimension three a
positive-degree binary determinant has a geometric root. Thus \((b,f)=(5,1)\) or
\((4,2)\). The derivatives along \(A/V_0\) are independent binary quadrics on \(V/S\).

The space \(S_b\) is unique. Another six-space with one-dimensional normal image would
give a five-space totally isotropic for a member of rank at least three. With
two-dimensional image its intersection with \(S_b\) would be a four-space totally
isotropic for a general member.

At rank five this is impossible. At rank four it must contain the two-dimensional
radical, namely \(A/V_0\). Its derivatives would vanish on that six-space although its
normal image is full. This contradicts independence of the binary derivatives. Thus
\(S,A\) descend.

Their equations have polynomial height in \(T\), since the unique geometric Grassmann point
is an isolated solution of the fixed-degree coefficient equations on the vertex-free
quotient, and elimination as in \S\ref{sec:finite-incidences} bounds its coordinates.

The quotient and the subsequent radicals are obtained from minors. This polynomial
bound suffices for integral lifts and divisor counts, while the smaller height
exponents below are needed for counting images.

Use \(D_6,D_7\) for \(k_0\le1\). For \(k_0\ge2\) induct within the same geometric
family, using Lemma~\ref{lem:shortquotient} when there is a short vertex. Henceforth
\(J_0\gg B^{k_0}\), there is no nonzero vertex difference, and \(T\le B^{19/25}\) by
Theorem~\ref{thm:strong}.
\end{proof}

Put $\lambda_0=1/1000$ and $a_*=2-\lambda_0$. The distinction
between the lower bound $B^2$ for $J_0$ and the smaller threshold
$B^{a_*}$ for $J_A$ will be used twice.

\begin{lemm}\label{lem:eight-radical-pairs}
If $J_A\ll B^{a_*}$ the required estimate holds. Otherwise,
after removing $O(B^{n-2})$ points, the remaining points have
distinct images modulo $A$.
\end{lemm}

\begin{proof}
For \(f=1\), discard the zero set of its nonzero derivative by proper intersection.
Each image modulo \(A\) now has at most one actual point. The resultant argument in
\eqref{eq:linearcone} counts \(O(J_A B^{n-\dim A-1+\eta})=O(J_A B^{6+\eta})\) such
images.

The divisor argument works in every dimension. In the quotient
frame the nonzero derivative divides a fixed multiple of the
residual cubic at each integral solution. The two polynomials
are coprime, so their resultant saves one width.

Thus when $f=1$ take $\eta<\lambda_0$ in the small range
and use only injectivity in the other range.

For $f=2$ remove $\PP(S)$. In the small range there are
$O(J_A B^6)\ll B^{n-2-\lambda_0}$ images modulo $A$.
Use Lemma~\ref{lem:nearby-difference} with $C=C_1=A$,
$\rho=\lambda_0/(2n)$. For the image estimate let $U$ be the
span in $A$ of the smaller box, $j=\dim U$. For each nonzero
difference $u$ the polar $D_uF$ is a
nonzero binary quadratic on \(V/S\), with at most two normal projective roots. On the
hyperplane \(W\) corresponding to such a \(K\)-root the equation has the form
\(F|_W=zP_W\), with \(S\) given by \(z=0\) in \(W\).

Here \(P_W|_S\) is the nonzero member of the pencil and is invariant under \(A\).
Apply the argument of \eqref{eq:divflag} in \(W\), with \(U\) in place of the plane,
to the residual polynomial \(P_W\) and the linear form \(z\). It gives \(O(J_U
B^{n-j-2+\eta})\) actual images.

The roots and equations have polynomial height by factorization
of the binary derivative. This proves~\eqref{eq:near-images} and
finishes the small range.

Suppose next $J_A>B^{a_*}$. In the normal quotient take a minimum
frame of relative lengths $\tau_1,\tau_2\ll1$. Applying the
determinant computation at the start of
Lemma~\ref{lem:eight-heavy-root} with $b=4$ gives
$J_A\ll T^2J_S$. Hence $J_S\gg B^{479/1000}$. Put
$\gamma=1/(100n)$. First remove the sections on all hyperplanes
$W$ through $S$ of height at most $B^{2\gamma}$. There are
$O(B^{2n\gamma})$ such hyperplanes and off $S$ each contributes
$O(B^{n-3+1/10})$ by the rank of $P_W|_S$ and the quadric bound.

Keep one point of each occupied coset of $A$. For each further
point record its difference $u$ from this representative and its
image modulo $U$, now spanned in $A$ by the full difference box.
This pair determines the point. There are $O(B^j/J_U)$
differences. Again fix one of the at most two hyperplanes $W$
determined by $u$. We must bound the images by $O(J_U B^{n-j-2})$.

Write $m=n-1-j$ and $\nu_1\le\cdots\le\nu_m$ for the minima
of $W/U$. Their product is comparable to $J_W/J_U$.
In~\eqref{eq:divflag} the coordinate widths are
$O(\max(1,B/\nu_i))$. At a zero boundary value the grid bound
already gives the assertion. At a nonzero value we choose the
eliminated coordinate as follows.
\begin{itemize}
\item If $\nu_m\le B^\gamma$, omitting any width leaves product
$\ll J_U B^{m-1+\gamma}/J_W\ll J_U B^{m-1-\gamma}$.
\item Otherwise, if $z$ is nonzero on an earlier column, use
that column. The last width is $\ll B^{1-\gamma}$ and the
other $m-2$ widths have product $\ll J_U B^{m-2}$. The same
argument works for any permissible choice if $\nu_{m-1}>B^\gamma$.
\item In the remaining case the first $m-1$ columns span $S/U$.
Since $J_S\ll J_U\prod_{i<m}\nu_i$, their widths have product
$\ll J_U B^{m-1}/J_S$.
\end{itemize}
In every case we may take $\eta<\gamma$ in the divisor bound.
Summing over $u$ counts the further points only, as required.
\end{proof}

\begin{lemm}\label{lem:eight-heavy-root}
Outside the easy height range, a root of high multiplicity determines a descended flag
with determinant height relations~\eqref{eq:heavyflags}.
\end{lemm}

\begin{proof}
Take a minimum frame of the normal quotient \(V/S\), with relative lengths
\(\tau_1\le\tau_2\ll1\) and \(\tau_1\tau_2\asymp J_S^{-1}\). Let \(\mu\) be the
multiplicity of the first frame direction in the determinant, allowing \(\mu=0\). The
nonzero coefficient of \(t_1^{b-\mu}t_2^\mu\) gives
\[
        1\ll T^b (J_S/J_A)^2 \tau_1^{b-\mu}\tau_2^\mu .
\]
To see this use integral quotient frames of bounded index and polarize in the two
normal lifts and a frame of \(S/A\). Each determinant coefficient is integral up to a
fixed field factor and uses the determinant of the tangential frame twice.

At each embedding the lifts can be orthogonally projected as usual. If \(\mu\le b-2\),
then \(J_S^2\tau_1^{b-\mu}\tau_2^\mu\ll1\). Indeed, for \(\mu\le2\) use \(\tau_1\le\tau_2\),
and for \(b=5,\mu=3\) the remaining factor is \(\tau_2\). Thus \(J_A\ll T^{b/2}\ll
B^{19/10}<B^{a_*}\).

In the remaining case there is a unique such multiple root, of multiplicity \(\mu\ge
b-1\), and its hyperplane \(H=\{y=0\}\) is rational. Write \(z=0\) for \(S\) inside
\(H\). The restriction is \(F|_H=zP\), and \(P|_S\) is the corresponding member of
rank \(r\ge3\).

Write \(R\subset S\) for its radical and \(R'\subset R\) for the radical of the second
member restricted to \(R\). Write \(s=\dim(R/R')\). Both radicals are independent of
the complementary normal direction and descend.

Evaluating the full determinant on \(S/A\) as a polynomial on the original \(V\), its
height is \(O(T^b(J_S/J_A)^2)\) using integral minimum columns and lifts. The factor
\(y^\mu\) has height comparable to \(J_H^\mu\), and coefficient height of a nonzero
complementary factor is bounded below.

Using the fixed-degree factor bounds for the first inequality
and the determinant on \((H/S)\times(S/R)^2\) as in~\eqref{eq:qdet}
for the second, we obtain
\begin{equation}\label{eq:heavyflags}
   J_H^\mu J_A^2\ll T^b J_S^2,\qquad
   J_R^2 J_S^{r-2}\ll T^r J_H^r .
\end{equation}
\end{proof}

\begin{lemm}\label{lem:eight-heavy-derivatives}
For the flag of Lemma~\ref{lem:eight-heavy-root}, put \(C=R'\).
On \(C\) the derivatives have the two-factor form~\eqref{eq:heavyder}.
\end{lemm}

\begin{proof}
On \(S/A\), split the first pencil member into its nonsingular block \(D\) of size
\(r\) and its radical. Write the second member in these blocks as
\(\left(\begin{smallmatrix}U_1&V_1\\ V_1^{\mathsf t}&W\end{smallmatrix}\right)\),
with \(\rk W=s\). In a local parameter \(t\) vanishing at the root, the determinant is
\[
  \det(D+tU_1)t^{\,b-r}
      \det\bigl(W-tV_1^{\mathsf t}(D+tU_1)^{-1}V_1\bigr).
\]
If \(s=b-r\), its order of vanishing is precisely \(b-r\), contradicting \(\mu\ge
b-1\). Hence for \(b=5\) the possibilities are \((r,s)=(4,0),(3,1),(3,0)\), and for
\(b=4\) there is only \((3,0)\).

The cubic is linear along the whole space \(R'\), as both pencil members vanish on
\(R'\times R'\). In particular \(C=R'\) satisfies the identities
\begin{equation}\label{eq:heavyder}
 D_uF=yL_u+a(u)z^2\quad (u\in C),\qquad
 L_u|_S=0\quad\Longleftrightarrow\quad u\in A .
\end{equation}
Here \(a\) is linear and the \(L_u\) are linear forms. Indeed the first member kills
\(R\) against \(S\), and on \(S\) the other pairing has common kernel exactly \(A\) on
\(R\). Fix any linear extension of \(z\) to \(V\).
\end{proof}

\begin{lemm}\label{lem:eight-heavy-height}
The determinant and derivative inequalities imply \(J_C\ll B^{\dim C-2-\lambda_0}\) for every
admissible rank of this flag.
\end{lemm}

\begin{proof}
We may assume \(J_A\gg B^{a_*}\) and \(J_0\gg B^2\). For \(b=5,r=4\),
\eqref{eq:heavyflags} gives \(J_C=J_R\ll T^{9/2}/J_A\). For \(b=5,r=3,s=1\), evaluate
the nonzero tensor on \((V/H)\times (R/C)^2\) to get \(J_C\ll T^{1/2}J_R J_H^{-1/2}\).
Thus \(J_C\ll T^2 J_H/J_S^{1/2}\ll T^{13/4}J_A^{-1/2}\).

For \(b=5,r=3,s=0\), \(C=R\) and \eqref{eq:heavyflags} gives
\[
                    J_R\ll T^{11/4}J_H^{1/2}J_A^{-1/2}.
\]
The nonzero derivative along the line \(A/V_0\) is a binary quadric of projective
height \(O(TJ_A/J_0)\) in the original coordinates, since an integral minimum lift has
relative quotient size \(O(J_A/J_0)\) and vertex components do not contribute.

When this quadric has rank two, its radical in \(V\) is \(S\). Taking its binary
determinant on \(V/S\) gives \(J_S\ll T J_A/J_0\). Consequently \(J_H^4\ll T^7/J_0^2\)
by \eqref{eq:heavyflags}. If the derivative is a square with hyperplane \(H_b\), then
\(J_{H_b}^2\ll T J_A/J_0\).

For \(H_b=H\) insert this directly in the displayed bound for \(J_R\). Otherwise
\(S=H_b\cap H\) gives \(J_S\ll J_{H_b}J_H\) by wedging the two linear forms, so
\(J_H^{\mu-2}J_A J_0\ll T^6\). In these three cases the bounds for \(J_C\) are
respectively
\[
 T^{29/8}J_A^{-1/2}J_0^{-1/4},\qquad
 T^3J_A^{-1/4}J_0^{-1/4},\qquad
 T^{17/4}J_A^{-3/4}J_0^{-1/4}.
\]
For all five rows with \(b=5\) we have \(J_C\ll B^{3/2}\), and \(\dim C=k_0+6-r-s\ge
k_0+2\).

Finally take \(b=4,r=3,s=0\). Equations \eqref{eq:heavyflags} give \(J_C=J_R\ll
T^{7/2}J_S^{1/2}/J_A\). A bounded combination of a minimum frame of \(A\) has a
derivative of binary rank two, since two independent binary quadrics cannot span a
pencil of squares.

Its projective coefficient height is \(O(TJ_A)\), using the bounded lower bound for
all the other minima. The binary determinant on \(V/S\) gives \(J_S\ll T J_A\), as
above. We obtain \(J_C\ll T^4 J_A^{-1/2}\ll B^{2.0405}\). In this case \(\dim
C=k_0+3\). Thus every case gives \(J_C\ll B^{\dim C-2-\lambda_0}\).
\end{proof}

\begin{proof}[Proof of Theorem~\ref{thm:activeeight}]
Use Lemmas~\ref{lem:eight-radical-descent}--\ref{lem:eight-heavy-height} and group
actual points by their image modulo \(C\).

Remove $y=0$. By Lemma~\ref{lem:eight-heavy-height} there
are $O(J_C B^{n-\dim C})\ll B^{n-2-\lambda_0}$ occupied classes.
By Lemma~\ref{lem:eight-radical-pairs} a nonzero difference $u$
within such a class is outside $A$. Apply
Lemma~\ref{lem:nearby-difference} with $\rho=\lambda_0/(2n)$.
For $a(u)\ne0$ use $C$ and for $a(u)=0$ use $C\cap\ker a$
as the subspace of the corresponding type. Let $U$ be the
span of its vectors of width $O(B^{1-\rho})$ and put $j=\dim U$.

For \(a(u)\ne0\), \(y,z,L_u\) are independent by \eqref{eq:heavyder}, so the
derivative is a rank-three quadric. It descends to the quotient by \(U\) since \(F\)
is linear along \(C\).

Proposition~\ref{prop:quadric} and the homogeneous rectangular bound
\eqref{eq:unequalbox} give \(O(J_U B^{n-j-2+\eta})\) possible images, including zero.
For \(a(u)=0\) take \(W=\ker L_u\supset U\). In this class \(U\subset\ker a\) and
\(F|_H\) is invariant along \(U\).

The quadratic \(P\) in \(F|_H=zP\) is geometrically irreducible since \(P|_S\) has
rank at least three. Its only linear factor in \(F|_H\) is therefore \(z\), whereas
\(L_u|_S\ne0\). Thus \(F|_{H\cap W}\ne0\), and the divisor argument \eqref{eq:divflag}
in \(W\) modulo \(U\) gives the same bound.

This verifies~\eqref{eq:near-images} for both types, even
when both occur in one class, and proves the assertion.
\end{proof}

\subsection{Regular pencils with an arbitrary common radical}\label{sec:activegeneral}

What changes when the common radical has arbitrary dimension?
The derivatives along it span a space of binary quadrics of
dimension at most three. At a singular member of the regular
quotient pencil we impose their equations together with the
compatibility conditions on the radical of that member.

\begin{theo}\label{thm:regularall}
Suppose the geometric vertex-free quotient of a geometrically integral cubic contains
a vector space \(S_b\) of codimension two. Assume the induced binary pencil on
\(S_b\), modulo its common radical, is regular, and each nonzero geometric parameter
gives rank at least three.

Then \eqref{eq:dimension-growth} holds with arbitrary vertex, over every fixed number
field. With at least ten effective variables one has \(O_{K,n}(B^{n-2})\).
\end{theo}

\begin{lemm}\label{lem:active-regular-form}
After the previous small-rank cases the active and regular variables admit the
displayed presentation over a good residue field, with a common endpoint open.
\end{lemm}

\begin{proof}
In effective coordinates write
\[
 \begin{gathered}
 F=X^{\mathsf t} M(t)X+b(t)^{\mathsf t}X+a^{\mathsf t} H(t)+C(t),\\
 \dim X=m,\qquad \dim a=f,\qquad \dim t=2,\qquad N=m+f .
 \end{gathered}
\]
Here \(a\) ranges along the common radical, the \(f\) quadrics \(H_i\) are
independent, \(f\le3\), and \(M\) is regular. If \(f=0\) use the small-base estimates
and Theorems~\ref{thm:largeregular} and~\ref{thm:sixregular}. For \(N\le5\) the base
has dimension at most five.

For \(N=6\) use Theorem~\ref{thm:activeeight}. Hence take \(N\ge7,\ 1\le f\le3\). The
minimum geometric rank implies \(m\ge4\). The space \(S_b\) is unique. A second space
projecting to one normal dimension would contain a totally isotropic \((N-1)\)-space
for a member of rank at least three.

For projection to two dimensions the intersection would have dimension \(N-2\),
greater than \(f+\lfloor m/2\rfloor\) if \(m\ge5\). If \(m=4\) equality forces
containment of the entire generic radical. As in \S\ref{sec:activeeight}, its nonzero
binary derivatives rule this out.

Thus the space, its common radical and a presentation descend over \(K\) by linear
algebra, with polynomial height on minor charts and at suitable primes by
\S\ref{sec:primes}.

Use the fifth scale and require \(\det M(t)\ne0,\ H(t)\ne0\) at both endpoints. The
deleted directions in \(\PP^1\) are finite and stable under the ground field. Their
hyperplanes cut the cubic properly, so their contribution on the original grid is
\(O(B^{n-2})\) at a good prime.

The inequality on the effective quotient is \(6\beta-j\le5N-6\). Use \((d,c,p)\) for the shift in
\(X,a,t\), \((v,w,l)\) for the frequency, and \(\sigma,\rho,U\) as in
\S\ref{sec:moving}. On a nonopposite pair the centre \(T\) satisfies
\begin{equation}\label{eq:activeH}
                  w+UH(p)+\sigma H(T)=0 .
\end{equation}
Integration in \(a\) gives \(Q^f\), before the two-scalar normalization \(Q^{-2}\).
The linear coefficient in the translated \(X\) is \(v+U(2M(p)d+b(p))+\sigma b(T)\).
The remaining phase in \(T\) has the same homogeneous degrees as in
\S\ref{sec:largeregular}, with the actual \(l(T)\) still present.
\end{proof}

\begin{lemm}\label{lem:active-regular-centre}
At a regular centre the binary outputs impose the required conditions in the actual
frequencies for \(f=1,2,3\).
\end{lemm}

\begin{proof}
At a centre outside the deleted directions, the quadratic Gauss factor is \(Q^{m/2}\).
For \(f=1\) and fixed nonzero scalars the centres lie on a curve of degree at most two
by \eqref{eq:activeH}. Thus \(\beta\le m/2+2\), sufficient for \(m\ge7\).

For \(m=6\) all terms up to cohomological degree one on the curve fit. Degree two
requires at least one condition on the two actual \(l\)-frequencies. On each geometric
curve component a full top class requires the rank-one twisted phase to be
geometrically trivial.

The difference of two possible linear twists is constant on this component, since a
nonconstant linear function there has a pole of order at most two on its
normalization, so its additive character is nontrivial in large characteristic. Their
frequency space therefore has codimension at least one.

Removing finitely many points or retaining a finite stratum only affects lower
degrees. Equivalently one can use Lemma~\ref{lem:fouriersupport}. The full scalar row
is \((5,1)\), giving \(29=5N-6\).

For \(f=2,3\), every nonzero fibre of \(H:\Aff^2\to\Aff^f\) is finite of bounded size.
Its projective direction is in a finite fibre of the nonconstant projective map from a
line after its common factor is removed, and each direction gives at most two scales.

Thus \(\beta\le m/2+f\), sufficient when \(2m\ge f+6\). The only remaining
regular-centre case is \(m=4,f=3\). The full binary Veronese cone is a proper surface
in \(\Aff^3\), so \eqref{eq:activeH} at fixed scalars gives one condition on the three
independent \(w\)'s. This gives \(6\beta-j\le29\).

In both regular-centre arguments the codimension is measured before removing the two
scalars. On projecting a piece with scalar-fibre dimension \(t'<2\) the joint
codimension drops by at most \(2-t'\), but its amplitude exponent also drops by
\(2-t'\), as in \S\ref{sec:ninemoment}.

Complexity is bounded by the fixed degree equations and the compact direct images of
Lemma~\ref{lem:fouriersupport}.
\end{proof}

\begin{lemm}\label{lem:active-regular-singular}
At a nonzero singular centre the joined radical equation gives the single- and
free-scale estimates, with the lower-rank square-root saving when necessary.
\end{lemm}

\begin{proof}
Consider a nonzero centre \(T=\lambda q\) on a deleted direction, of rank \(r=\rk
M(q)\ge3\). The two endpoint opens imply that \(p\) is independent of \(q\). On
\(R=\ker M(q)\) put \(t_0=m-r\), \(k_1=t_0+f=N-r\).

With \(\mu=\sigma\lambda^2\) combine the radical equations into the single vector
equation
\[
 \begin{gathered}
 A+UD+\mu K_1=0,\qquad A=(v|_R,w),\\
 D=((2M(p)d+b(p))|_R,H(p)),\qquad K_1=(b(q)|_R,H(q)).
 \end{gathered}
\]
The \(X\)-part of \(D\) is surjective on the \(t_0\) coordinates at each permitted
\(p\): the pairing \(M(p)|_R\) is injective since \(M(p),M(q)\) span a regular pencil.
The Gaussian multiplier before normalization is \(Q^{N-r/2}\).

For \(K_1\ne0\), a single \(U\) determines \(\mu\), hence the scale up to sign at
fixed \(\rho\). Then \(\beta=N-r/2-1,\ j\ge\max(0,k_1-2)\) by \(A\in\langle
D,K_1\rangle\). For free \(U\) both \(A,D\) belong to the line of \(K_1\). This imposes
\(2(k_1-1)\) conditions and gives \(\beta=N-r/2\).

Indeed \(A\) is unrestricted before the test. For \(D\), if \(H(q)\ne0\), its scalar
multiplier on this line is fixed by \(p\), and its \(t_0\) coordinates impose \(t_0\)
conditions on \(d\). For \(f=2\) proportionality \(H(p)\in kH(q)\) imposes another
condition by the nonconstant projective map.

For \(f=3\) it is impossible by the Veronese embedding and \(p\notin kq\). If
\(H(q)=0\), free \(U\) requires \(H(p)=0\). For \(f=2\) independent binary quadrics
have at most one common projective zero, and for \(f=3\) none.

For \(f=1\) this imposes one condition on \(p\), followed by \(t_0-1\) linear conditions
on \(d\), as \(b(q)|_R\ne0\). This proves the stated codimensions.

For \(K_1=0\), at a single \(U\) we have \(A\in kD\), giving \(\beta=N-r/2,\ j\ge
k_1-1\). At free \(U\), \(A=D=0\). Only \(f=1\) is possible by the common-zero
argument.

The equation \(H(p)=0\) and the surjectivity in \(d\) give \(k_1\) displacement
conditions, independent of the \(k_1\) frequencies. Thus \(\beta=N+1-r/2,\ j\ge2k_1\).

In both scale sums the character is \(\chi(\lambda)^r\), and completing the quadratic
on a fixed complement of \(R\) gives the phase with powers
\(\sigma\lambda^3,\lambda,1/(\sigma\lambda)\) described in \S\ref{sec:largeregular}.

The endpoint conditions delete at most a bounded number of scales for each scalar
pair. Odd \(r\) gains a half power by the curve estimate, also when the additive phase
is constant.

These are precisely the four inequalities of \S\ref{sec:largeregular} with \(m\) there
replaced by \(N\). Explicitly, the bounds for \(6\beta-j\) are \(5N-2r-4,\ 4N-r+2,\
5N+1-2r,\ 4N+6-r\), with three subtracted at odd rank in the last two.

The only excess is the full scale at \(N=7,r=4,K_1=0\), free \(U\). A nonconstant
scale phase gains a half power. If its linear coefficient vanishes for a dense set of
\(U\), evaluation at \(U=0\) fixes \(l(q)\), independently of \(A=D=0\), exactly as in
\S\ref{sec:largeregular}.

Indeed its coefficient is \(l(q)-b(q)_{\rm nd}^{\mathsf t}M(q)_{\rm nd}^{-1}v_{\rm
nd}/2\) there. The extra radical contributes no scale phase. Exceptional isolated
values of \(U\) satisfy the bound for a fixed \(U\).
\end{proof}

\begin{lemm}\label{lem:active-regular-opposite}
Zero centre and opposite scalars also satisfy the fifth-scale test, with proper
endpoint deletions counted in the original box.
\end{lemm}

\begin{proof}
At \(T=0\), the endpoint conditions give \(M(p)\) invertible and \(H(p)\ne0\). The
full \(X,a\)-frequency equals \(-U(2M(p)d+b(p),H(p))\). This fixes \(U\) and imposes
\(N-1\) conditions on the frequency. The ratio sum is \(O(1)\) unless
\(2UF(h)+\Lambda(h)=0\), which fixes the additional \(l(p)\).

All ratios except zero and one occur because the masks are homogeneous. The largest
row is \((N-1,N)\), at equality.

For opposite scalars and \(p\ne0\), the polar contains the \(M(p)\) block, and its
rank is at least \(\rk M(p)+2\rk dH_p\). Indeed match the independent radical rows
from \(a\) to the normal columns and take these pairs with a nonsingular \(X\)-block.

Rank three or four can therefore occur only if \(dH_p=0\), a proper displacement
condition, and rank at most two is impossible.

For \(p=0,d\ne0\) the cross block is \(t\mapsto M(t)d\), so rank below four requires
\(d\in\ker M(q)\) at one of the finitely many roots and imposes at least \(2+3=5\)
conditions on the displacement. For \(p=d=0\) the codimension is \(m+2\ge6\), and a nonvertex shift has
positive rank.

Thus the opposite-scalar tests \(i_0+2r'\ge7\), and \(i_0+2r'\ge9\) in the full even
case, hold for every nonvertex polar rank \(r'\). On a deleted endpoint the difference
retains \(X^{\mathsf t}M(p)X\) at \(p\ne0\).

At \(p=0\) identical vanishing on a deleted line \(kq\) requires \(M(q)d=0\), again
imposing at least five conditions on the displacement. The endpoint estimates of \S\ref{sec:moving} now
apply.
\end{proof}

\begin{proof}[Proof of Theorem~\ref{thm:regularall}]
The correlations are
Lemmas~\ref{lem:active-regular-form}--\ref{lem:active-regular-opposite}. The single
transform on the same mask controls the diagonal.

For a single transform on the mask, \(\sigma H(t)=-w\) determines at most one nonzero
scalar for each \(t\). Gaussian summation yields \(O(Q^{m/2+f+1})\) in the effective
variables. This gives \(C(0)\ll B^n/Q\), since \(Q^{m/2+f+2}\ll B^{N+2}\) for
\(m\ge4,\ f\le3\).

For $N+2\ge10$ the estimate of \S\ref{sec:primes} suffices for
every displacement in the reduced vertex.

For nine essential variables start with $D_7$ and induct on the
number of vertex variables as in \S\ref{sec:moving}. After the
coefficient cutoff, any nonzero shift reducing into the vertex
gives a short vertex direction over $K$. Otherwise only the
diagonal remains and $n\ge10$ suffices. This proves the theorem.
\end{proof}

\subsection{Moving radicals in larger pencils}\label{sec:movinggeneral}

Suppose that the radical still moves after the common radical
has been divided out. For a fixed centre the frequency must
satisfy linear conditions on the corresponding kernel. If these
conditions hold along a curve of centres, the span of the kernels
gives a stronger bound. We use this observation to treat all
remaining pencils in at least nine essential variables.

\begin{theo}\label{thm:movinggeneral}
Suppose an essential cubic in \(N+2\ge9\) variables contains geometrically an
\(N\)-space \(S_b\) on which the binary normal pencil has minimum geometric rank at
least three. Then \eqref{eq:dimension-growth} holds with arbitrary vertex and
\(O_{K,n}(B^{n-2})\) holds for \(N\ge8\).
\end{theo}

\begin{lemm}\label{lem:moving-general-plane}
The common spaces descend and a fixed principal minor supplies the generic chart.
Directions omitted from this chart satisfy the fixed-direction bounds for the joined
compatibility equation.
\end{lemm}

\begin{proof}
By Theorem~\ref{thm:regularall} assume the pencil still has a moving radical after the
common radical is removed. Write \(F=X^{\mathsf t}M(t)X+b(t)^{\mathsf t}X+C(t)\), this
time including all \(N\) tangential coordinates in \(X\).

Set \(r=\operatorname{rk}_{K(t)}M(t)\), \(h=N-r=f+g\), with common radical \(A\) of
dimension \(f\le3\) and \(g\ge1\). For a general direction \(q\) let \(R_q=\ker
M(q)\), and let \(W\) be the span of these radicals, of dimension \(w\). Two
independent parameters have radical intersection \(A\).

The pairings of vectors from the two radicals vanish for both parameters, hence for
the whole pencil. By density of distinct pairs on the product of the generic kernel
bundles, \(W\) is totally isotropic for each member. Thus \(w\ge f+2g\) and
\(g\le\lfloor r/2\rfloor\).

The maximal-minor argument in \S\ref{sec:dseven} rules out constant rank three, so the
generic rank is at least four. In particular \(r\ge5\) when \(f=0\) and \(N\ge7\). For
\(r\ge5\) the totally isotropic dimension bound gives uniqueness of \(S_b\) as in
Theorem~\ref{thm:regularall}.

At \(r=4\), a competing \(N\)-space with full normal image must contain the common
radical, which here is active and nonzero. Its derivatives cannot vanish on a full
normal image. One-dimensional normal image is excluded by the minimum rank.

Hence the same descent, coefficient bounds and choice of primes apply.

Use a fixed nonsingular principal \(r\)-block on a dense open of the direction line.
In this chart the generic radical is given by the inverse of the block. Put
\(\eta(q)=b(q)|_{R_q}\), in these local frames. Delete the zeros of the principal
minor in the two endpoint directions.

If \(\eta\) is generically nonzero delete also the zeros of one generically nonzero
numerator. For \(f>0\) use a nonzero component of \(b(t)|_A=H(t)\) for this purpose.
These are homogeneous masks in \(t\), with boundedly many excluded directions, defined
over the residue field.

Their contribution and good reduction are as in Theorem~\ref{thm:regularall}. In particular
the generic ranks, the alternatives for \(\eta\), and the dimensions of the spaces
below are preserved as bounded constructible conditions.

For shifts \((d,p)\) and frequencies \((v,l)\) write \(D=2M(p)d+b(p)\). At a
nonopposite pair, integrating the tangential coordinates leaves multiplier
\(Q^{N-r/2}\) at a generic centre \(T=\lambda q\), before the scalar normalization.
The necessary equation is
\[
           (v+UD)|_{R_q}+\sigma\lambda^2\eta(q)=0 .
\]
On any fixed nonzero exceptional direction the entire calculation of
Theorem~\ref{thm:regularall} applies instead at its actual rank. Indeed \(M(p)\) on
\(\ker M(q)\) has kernel precisely \(A\) when \(p,q\) are independent.

This gives exactly the asserted surjectivity on the part complementary to \(A\). The
common part has displacement \(H(p)\). For \(f=0\) use the same four rows of
\S\ref{sec:largeregular}. No regularity of the full determinant enters those
fixed-direction bounds.
\end{proof}

\begin{lemm}\label{lem:moving-general-centre}
With positive-dimensional normal-output constraints, the ordinary generic-centre and
curve-of-centres terms have the stated displacement and frequency codimensions.
\end{lemm}

\begin{proof}
We give the generic-centre count. With scalars fixed, codimensions below refer to the
actual frequency and displacement. If the scalar fibre later has dimension \(t'<2\),
its projection loses at most \(2-t'\) conditions and its amplitude gains \(2-t'\)
powers, as in \S\ref{sec:ninemoment}.

On a curve of possible \(T\)'s, top degree adds at least one condition on \(l\), by
its affine span or Lemma~\ref{lem:fouriersupport}. On a surface of centres, degree
\(i\) adds \(\max(0,i-2)\) conditions on \(l\).

The rank-one phase and quadratic character on the chosen principal chart have bounded
complexity. In a finite set of centres, compatibility gives \(h\) independent linear
equations on \(v\) at fixed \(T\). Projecting the two centre coordinates reduces the codimension by at most
two. Thus
\[
 \beta=N-r/2,\qquad j\ge\max(0,h-2),\qquad
 6\beta-j\le5N-2r+2\le5N-6.
\]

If \(f\ge2\), the nonzero binary outputs determine a finite set of \(T\)'s for each
scalar pair as in Theorem~\ref{thm:regularall}. Suppose next \(\eta\ne0\) generically
and \(f\le1\). At each given direction the scale is determined up to sign.

For a curve of centres it is necessary that \(\nu=v+UD\) belong to the linear subspace
\[
          P=\bigcap_{q\ {\rm general}}
                \{\nu:\ \nu|_{R_q}\in\langle\eta(q)\rangle\}.
\]
It suffices here and below to impose identities of bounded-degree rational functions
of \(q\). At \(f=0\), two independent general radicals are disjoint, giving
\(\operatorname{codim}P\ge2(h-1)\).

At \(f=1\) the scalar on each radical is determined by the common coordinate of
\(\nu\), since \(H(q)\ne0\). The complementary \(g=h-1\) coordinates on each of two
radicals give the same bound.

A single possible \(U\) for this curve has \(\beta\le N-r/2\) and
\(j\ge\max(0,2h-3)\), by eliminating \(U\). This satisfies the inequality for finitely many centres. At
free \(U\) both \(v,D\in P\).

For \(p\ne0\) the restriction \(d\mapsto (2M(p)d)|_{R_q}\) for one independent generic
\(q\) is surjective modulo the common radical. This imposes \(h-1\) displacement
conditions for either \(f=0\) or \(f=1\), since in the latter case the multiplier is
already determined by \(H(p)\).

For \(p=0\) there are two conditions instead. Together with the top-degree condition
on \(l\), the curve row is
\[
   \beta=N-r/2+1,\qquad j\ge2(h-1)+\min(h-1,2)+1 .
\]
This fits when \(N+r+\min(h-1,2)\ge13\). This inequality holds for \(N\ge7,\ r\ge4\)
throughout this range. Indeed for \(N=7\) and \(r=4,5,6\) the last summand is respectively \(2,1,0\). Lower
degrees gain a half power while losing at most the one condition on \(l\).
\end{proof}

\begin{lemm}\label{lem:moving-general-free}
When the output on the moving kernel is generically zero, the single- and free-\(U\)
alternatives satisfy the test except for top degree at \(N=7,r=6\).
\end{lemm}

\begin{proof}
It remains to handle \(\eta=0\) generically, so \(f=0\), \(h=g\), \(w\ge2h\), and
\(r\ge5\). First suppose that \(v+UD\) does not annihilate \(W\). There are finitely
many possible directions, since the restriction must vanish on their radicals.

At fixed scalars the union of the annihilators of the \(R_q\) has codimension at least
\(h-1\). For even \(r\ge6\), a full scale sum gives \(\beta=N-r/2+1\) with the
additional condition on \(l\) along its line of centres. Thus
\(6\beta-j\le5N-2r+6\le5N-6\).

At odd \(r\) the scale character is \(\chi(\lambda)^r\). The scale phase has powers
three, one and minus one as in \S\ref{sec:largeregular}, giving a half-power saving
even for constant additive phase. Now \(6\beta-j\le5N-2r+4\le5N-6\).

If only one \(U\) gives \((v+UD)|_W=0\), the unrestricted plane of centres has
\(\beta\le N-r/2+1,\ j\ge w-1\ge2h-1\). This suffices for \(N+r\ge13\). At \(N=7,r=5\)
use degree at most three on the plane, since the principal determinant of odd degree
\(r\) is nonsquare at the line at infinity.

As in \S\ref{sec:largeregular} its character cannot be cancelled by an additive phase.
This saves another half power.

At free \(U\) the conditions \(v|_W=D|_W=0\) give at least \(j_0=2h+\min(h,2)\)
conditions. For \(p\ne0\), \(M(p)\) is injective on one independent generic \(R_q\),
and for \(p=0\) there are two displacement conditions.

For odd \(r\), degrees through three on the plane suffice since
\(N+r+\min(h,2)\ge14\), including \(N=7,r=5\). For even \(r\), degrees through four
suffice when \(N+r+\min(h,2)\ge16\). These follow by inserting \(\beta=N-r/2+i/2\),
\(j=j_0+\max(0,i-2)\) in~\eqref{eq:budget}.

The remaining case is \(N=7,r=6\). Only degree four needs attention.
\end{proof}

\begin{lemm}\label{lem:moving-general-top}
In that last case constancy of the completed phase imposes the additional quadratic or
linear condition in the original frequencies.
\end{lemm}

\begin{proof}
At that degree the completed phase is geometrically constant on the plane open.
Nonconstant bounded-degree additive phases cannot be trivial, by restriction to a
general line and a pole of order less than the residue characteristic.

The prime-to-characteristic determinant character cannot cancel such a phase. On a
fixed regular principal chart the homogeneous-degree comparison in
\eqref{eq:regularcoeff} applies on the nondegenerate quotient. Its terms of degrees
minus one and one give
\[
 \begin{aligned}
 \nu_{\rm nd}^{\mathsf t}M_{\rm nd}(q)^{-1}\nu_{\rm nd}&=0,\\
 l(q)+U D_{(0,q)}F(d,p)
       &=\tfrac12 b(q)_{\rm nd}^{\mathsf t}M_{\rm nd}(q)^{-1}\nu_{\rm nd},
 \qquad \nu=v+UD .
 \end{aligned}
\]
Here indices refer to the fixed complement of \(R_q\). \(\nu\) and \(b(q)\) annihilate
\(R_q\). These identities are independent of the ratio. A bounded set of \(U\)'s has
the preceding single-\(U\) bound (already \(w-1\ge1\)). Otherwise compare coefficients
in \(U\).

At \(U=0\) two independent choices of \(q\) fix both \(l\)'s. For \(w\ge4\) the
original \(w\) frequency conditions, at least one displacement condition and these two
suffice for \((6,7)\).

For \(w=3\) the inverse quadratic at one \(q\) is still nonzero on the annihilator of
\(W\): it has rank six on \(R_q^\perp\) and we restrict by only two more linear
equations. For \(w=2\) it likewise supplies one condition.

In the latter case $M(p)|_W$ has rank one for each $p\ne0$.
Indeed, $R_p$ is generically a line in $W$, so specialization
gives the upper bound one. An independent generic radical gives
the lower bound.

Comparing the coefficient of \(U\) in the second identity gives another equation with
quadratic part \(d^{\mathsf t}M(q)d\) in \(d\). On the affine hyperplane \(D|_W=0\)
for fixed \(p\ne0\) it has rank at least four, hence is nonzero. At \(p=0\) the two
displacement conditions already suffice.

Thus all cases have seven conditions. Lower scalar-fibre dimensions are handled with
the preceding projection rule.
\end{proof}

\begin{lemm}\label{lem:moving-general-boundary}
At zero centre the scalar restriction gives the required rows, and polar ranks bound
the opposite-scalar sum and both endpoint corrections.
\end{lemm}

\begin{proof}
At zero centre the endpoint masks give \(p\ne0,\ \rk M(p)=r\). For \(D\ne0\),
\(v=-UD\) and the ratio condition give the zero-centre rows of
\S\ref{sec:largeregular}. If \(D=v=0\), \(f=0\) by the mask, and the codimension is at
least \(N+r\).

For a free \(U\) giving a full ratio sum one additionally needs \(2UF(h)+l(p)=0\)
identically in \(U\), hence the unused frequency condition \(l(p)=0\). Otherwise the
sum of the ratio characters over \(\rho\ne0,1\) is bounded except at one \(U\), giving
\(O(Q^{N-1})\).

The full \(Q^N\) now fits even at \(r=5\).

For the opposite scalars, rank three or four at \(p\ne0\) requires a rank-drop
direction if \(r\ge5\). For \(r=4\) there is an active common radical, and low rank
requires \(dH_p=0\) by the cross-block argument of Theorem~\ref{thm:regularall}.

At \(p=0\), a tangential displacement outside \(A\) giving rank at most two must lie
in some \(\ker M(q)\). Their union has codimension at least \(\min(r-1,3)\ge3\),
counting the direction parameter only on the generic stratum.

Along \(A\) itself a nonvertex polar of rank one or two has displacement codimension
\(2+N-f\ge6\). The fixed deleted directions likewise require \(p=0,\ M(q)d=0\) for
identical vanishing on an endpoint. This proves all opposite-scalar and endpoint
bounds.
\end{proof}

\begin{proof}[Proof of Theorem~\ref{thm:movinggeneral}]
Apply Lemmas~\ref{lem:moving-general-plane}--\ref{lem:moving-general-boundary} and
complete the single transform for the remaining diagonal contribution.

The single transform on the generic-rank mask is bounded by \(Q^{N-r/2+2}\) for
\(f=0\), and \(Q^{N-r/2+1}\) when \(f>0\) since the scalar is then determined at fixed
\(t\). For \(f=0\), \(N\le3r/2\) and \(N\ge7\) give \(3r\ge N+8\), also at
\(N=7,r=5\).

For \(f>0\), \(N\le 3r/2+3\) and \(r\ge4\) give \(3r\ge N+2\). These inequalities are
exactly sufficient for \(C(0)\ll B^n/Q\). Return to height as in
Theorem~\ref{thm:regularall}, including the short-vertex induction for nine effective
variables. This completes the proof.
\end{proof}

\subsection{A singular component spanning a codimension-two space}\label{sec:twospan}

We now apply the pencil estimates. On a span of codimension two
the two normal derivatives restrict to a pair of quadrics.
In eight essential variables the remaining moving kernels give
chains of length one or two. To distinguish them we use the
weights of a minimum frame in the original coordinates.

\begin{theo}\label{thm:twospan}
In every dimension a geometrically integral cubic of singular codimension three
satisfies \eqref{eq:dimension-growth} if a maximal geometric singular component spans
a space of vector codimension two.
\end{theo}

\begin{lemm}\label{lem:two-span-pencil}
The geometric ideal on the span reduces the problem to the preceding pencil estimates
or to the eight-variable moving cases. Generic rank four is covered by the linear or
moving model.
\end{lemm}

\begin{proof}
The component has codimension two inside its span \(S\). Its quadratic ideal in \(S\)
has dimension at most three by \S\ref{sec:dseven}. If \(F|_S\ne0\) it depends on at
most three variables and its singular support is contained in a finite union of proper
linear spaces, contrary to spanning.

Thus \(F|_S=0\). The two normal quadrics are independent, since otherwise their common
zero set would give a singular locus of dimension at least \(d-2\). Every nonzero
geometric combination has rank at least three, since its zero set contains the
spanning integral component.

The full vertex belongs to \(S\) by translation invariance of the component. Use
Theorems~\ref{thm:regularall} and~\ref{thm:movinggeneral}, and the small-base
estimates. It remains to treat \(N=6\) with a moving kernel in the essential quotient.
Write \(r,f,g,W\) as in \S\ref{sec:movinggeneral}.

Then \(r=4\) or \(5\). Any totally isotropic four-space for both members in \(S_b\)
pulls back to a maximal linear singular component, treated by
Theorem~\ref{thm:linearall}, since the gradient on \(S\) consists of the two normal
quadrics.

For \(r=4,\ f=0\), the two generic radicals span such a four-space. At \(r=4,\ f=1\),
pass to \(S_b/A\). If the generic radical lines there span at least three variables we
have the same linear component after restoring \(A\).

In the remaining case the primitive kernel is linear with independent coefficient
vectors. Indeed in the two-dimensional span one nonzero row of the pencil gives a
linear syzygy between two coprime entries of the kernel.

Its moving pairings thus have the form \(a^{\mathsf t}t\xi\) with two coefficient
directions \(a\) and one cross variable \(\xi\).

On their common orthogonal space modulo the kernel span the remaining binary block
\(M_0(t)\) is regular, with every nonzero member of rank at least one, since the cross pair
splits off rank two. The common radical gives one more coefficient \(a_0 H(t)\),
\(H\ne0\).

A translation of the two \(a\)'s by linear forms in \(\xi,X\) removes the \(\xi^2t,\xi
Xt\) terms. A further translation by linear forms in \(t\) removes the residual
\(\xi\)-term of binary degree two.

The resulting geometric equation is precisely \eqref{eq:movingmodel}, so
Theorem~\ref{thm:moving} applies.
\end{proof}

\subsubsection{}

What determines the length of the last two kernel chains? A primitive homogeneous
kernel vector \(u(t)\) has polynomial coordinates of the same degree \(e\), with no
common nonconstant factor, and satisfies \(M(t)u(t)=0\). Write it as \(\sum_{i=0}^e
w_i t_1^{e-i}t_2^i\).

Comparing coefficients gives \(Aw_0=0\), \(Aw_i+Bw_{i-1}=0\) for \(1\le i\le e\), and
\(Bw_e=0\).

\begin{lemm}\label{lem:two-span-chains}
At generic rank five with no fixed radical, the primitive kernel vector has degree
\(e=1\) or \(2\). The pencil on its remaining quotient is regular and the flags can be
evaluated in the original minimum frame.
\end{lemm}

\begin{proof}
It remains to consider \(r=5,f=0\). The adjugate on the six-space is a binary
polynomial times \(v(t)v(t)^{\mathsf t}\), for the primitive homogeneous kernel vector
\(v\): cancellation of denominators follows from coprimality of its entries at each
irreducible binary factor.

Thus \(e=\deg v\) is one or two. The coefficient span has dimension \(e+1\), since a
two-dimensional span gives \(e=1\) by the linear syzygy argument. Choose geometric
coordinates in this span, now denoted by \(W\), in which the entries are all
degree-\(e\) binary monomials.

For pairing against \(W\), the row polynomials are their linear syzygies. These form
an \(e\)-dimensional space generated by adjacent pairs \((-z,y)\), by comparison of
coefficients. They are all obtained, since the generic pairing on \(W\) has rank
\(e\).

Let \(D\subset S_b\) be the common orthogonal of \(W\). Then \(\dim(S_b/D)=e\) and
\(W\subset D\). For each nonzero normal \(t\) the cross pairing \(S_b/D\to W^*\) is
injective by the adjacent-pair matrix.

Splitting off the \(e\) cross pairs at a generic \(t\) shows that the pencil on
\(D/W\), of size \(5-2e\), is regular.

Use \(D_6,D_7\) when there is at most one vertex coordinate and induct on the vertex
rank for any short vertex as before. Otherwise \(k_0\ge2\), there is no short vertex
difference, and \(H=C_{K,n}H_F\ll B^{19/25}\).

Reuse the eight weights \(w_1\ge\cdots\ge w_8\) of the original vertex quotient as in
Proposition~\ref{prop:c2}. Write \(T_w=\sum_i w_i,\ M=w_1\). The box widths are \(O(B
H^{w_i})\), the vertex height is \(\asymp H^{T_w}\), and each nonzero monomial has
weight at most one.

To adapt a geometric basis to $W\subset D\subset S_b$ while
retaining the weights, intersect the flag with each successive
prefix of the original ordered basis. Choose a new vector in
the smallest member of the flag in which the intersection grows.

Its expansion uses only original columns of at least its assigned weight. Consequently
no nonzero polarized coefficient on the adapted columns can have total weight greater
than one. The integral estimates below always use the original minimum frame.
\end{proof}

\begin{lemm}\label{lem:two-span-weights}
For both chain lengths the sum \(T_w\) of the quotient weights satisfies
\(T_w-M\le5/2\), with \(M\) the largest weight.
\end{lemm}

\begin{proof}
Let \(u\ge v\) be the two normal weights. For \(e=1\) the single cross column of
weight \(z_1\) pairs with the \(u\)-direction and some column of \(W\) of weight
\(a\), giving \(u+z_1+a\le1\). The other weight in \(W\) is at most \(M\).

A nonzero determinant coefficient on the ternary block \(D/W\), of total column weight
\(T_X\), gives \(2T_X+3v\le3\). Adding yields \(T_w-M\le1+v+T_X\le5/2\).

For \(e=2\) let \(z_1\ge z_2\) be the two cross weights and \(T_A\) the sum on \(W\).
Pair the first normal direction with both cross columns, and complete these two
independent vectors in \(W^*\) by one pairing with the other normal direction.

Conversely pair the first cross column with both normal directions and complete by one
other pairing. Independence in the second construction follows from injectivity for
every nonzero \(t\), and spanning in both constructions follows directly from the
adjacent-pair matrix.

The two nonzero three-row determinants give
\[
 T_A+2u+v+z_1+2z_2\le3,\qquad
 T_A+u+2v+2z_1+z_2\le3 .
\]
The scalar residual block of weight \(\omega\) gives \(2\omega+v\le1\). Adding the two
inequalities and \(T_A\le3M\) yields \(T_w-M\le2+\omega\le5/2\).
\end{proof}

\begin{proof}[Proof of Theorem~\ref{thm:twospan}]
Use Lemmas~\ref{lem:two-span-pencil}--\ref{lem:two-span-weights} to count the quotient
vectors in the remaining height range. In the last binary fibre computation rank one
requires the additional argument below.

We give the arithmetic consequence of this common weight bound. If \(M>1/2\), the
first variable occurs linearly and the preimage of its direction together with the
vertex has height \(O(H^{T_w-M})\). The resultant argument \eqref{eq:linearcone}
suffices, since \((5/2)(19/25)<2\).

Otherwise \(T_w\le3\). If \(T_w-2w_8\le50/19\), use \(D_6\) in \eqref{eq:exact-box} at
common width \(B H^{w_8}\). Its excess factor is \(H^{T_w-2w_8}\) and
\((50/19)(19/25)=2\). Each original vertex fibre has at most one point.

In the remaining case \(w_2>1/3\) (otherwise \(T_w-2w_8\le1/2+6/3\)), and
\(w_7\le1/3\) by integrality, since otherwise every monomial uses the last variable.
The degree in the first two variables is at most two. If its
quadratic part vanishes, both variables occur linearly. For
$M\ge2/5$ use $T_w-M\le13/5$. Otherwise the two independent
quadratic derivatives imply $w_2+w_7+w_8\le1$, since they
cannot both be multiples of the last square. Thus
$T_w-M\le1+4M<13/5$. In either case~\eqref{eq:linearcone}
suffices.

If it has rank two, its generic critical value is nonzero. Otherwise its rational
critical centre would be singular by differentiation in all six free parameters,
yielding projective singular dimension at least five on the normal sixfold.

Remove the determinant and the critical-value numerator by proper intersection in the
original box. The binary norm count now leaves \(O(B^{6+\eta}H^{T_w-w_1-w_2})\)
quotient vectors and \(T_w-w_1-w_2\le7/3\).

For generic rank one all coefficient matrices have the same image line. Write a
nonzero binary coefficient of a remaining variable \(x_j\) as
\(\lambda(l_1x_1+l_2x_2)^2\) over \(K\), normalizing \((l_1,l_2)\) in a fixed integral
ideal representative.

Then \(\lvert\operatorname{Nm}\lambda\rvert\gg_K1\) by the finite-place content. The
direction \(l_2e_1-l_1e_2\) occurs linearly. Its relative quotient minimum is
\(O(H^{1/2-w_1-w_2-w_j/2})\).

Indeed the two diagonal coefficients satisfy \(|\sigma(\lambda l_i^2)|\ll
H^{(1-2w_i-w_j)/k}\) by the original column lengths, as in \S\ref{sec:c5}. Multiply by
the length of the opposite column and take the product over embeddings, balancing by
units.

The height of the preimage of this direction is therefore
\(O(H^{T_w+1/2-w_1-w_2-w_8/2})\). Since \(T_w-w_8\le w_1+5w_2+1/3\le3(w_1+w_2)+1/3\),
the exponent is at most \(2T_w/3+11/18\le47/18\). Its product with \(19/25\) is
\(893/450<2\). The same linear resultant count finishes this final case.

Quotient lifts and all coefficients in the divisor bounds have polynomial size by the
minimum-frame construction of \S\ref{sec:c5}. This proves the theorem.
\end{proof}

\section{Quadric singular components spanning a codimension-three space}\label{sec:quadric-components}

We treat the remaining case of Table~\ref{tab:spans} and conclude
the proof of Theorem~\ref{thm:eightfold}. For $c=3$, $j=3$,
Lemma~\ref{lem:quadric-span-recognition} gives a quadric in
its span $S$. The cubic vanishes on $S$ and its gradient
there is the equation of the quadric times a fixed covector.
This covector determines a hyperplane.

For $s\ge10$ we count the displacements reducing into the
vertex of the corresponding section. Averaging over a smaller
box allows us to choose the larger prime without a logarithmic
loss. We then estimate the diagonal at the same prime.
For $s=9$ we also use the fourth moment of
\S\ref{sec:ninemoment}. For $s=8$ we compare the heights of
the subspaces defined by the quadric and count differences
in their cosets. These three arguments give
Theorems~\ref{thm:quadshift}, \ref{thm:quadsnine}
and~\ref{thm:quadseight}, respectively.

\subsection{Three normal variables and two independent binary outputs}\label{sec:ternaryhigh}

We turn to a singular component which is a quadric in its span.
There are three normal parameters. Setting one of them equal to
zero gives a system of binary quadrics. How do these quadrics
affect the rank of the polar at a common zero? Their differentials
still enter the mixed block of the polar.

\begin{theo}\label{thm:ternaryhigh}
Suppose the vertex-free quotient has a presentation over \(K\)
\[
 F=y q(X)+b(y,z,w)^{\mathsf t}X+C(y,z,w),\qquad
                    \dim X=m\ge7 ,
\]
with \(q\) nonsingular, \(b\) quadratic and \(C\) cubic. Suppose the coordinates of
\(b(0,z,w)\) span at least two binary quadrics. Then \(N_K(V(F),B)\ll_{K,n} B^{n-2}\)
for geometrically integral \(F\), in arbitrary original coordinates and with arbitrary
vertex.
\end{theo}

\begin{lemm}\label{lem:ternary-good-span}
The displayed model has \(m+3\) effective variables, singular codimension three, and a
good prime preserving the required flags and ranks.
\end{lemm}

\begin{proof}
There are \(m+3\) effective variables. A vertex derivative first has zero
\(y\)-component by restriction to \(S=\{y=z=w=0\}\). The binary outputs have no common
constant derivative direction, since two independent binary quadrics cannot both be
squares of the same linear form.

Comparing the \(X\)-terms at \(y=0\) and then at general \(y\) kills the other
displacement coordinates. The singular locus contains the quadric on \(S\), and on
\(y=1\) its dimension is at most two by the \(X\)-derivatives.

In \(H=\{y=0\}\), outside \(S\), only common zero directions of the binary outputs can
occur.

There is at most one, and along it the \(H\)-derivatives impose at least one
nontrivial affine linear condition on \(X\) once the scale is fixed, since a common binary root
cannot be double for all the independent outputs.

The \(y\)-derivative has quadratic part \(q\) and stays nonconstant on this hyperplane
since \(m\ge7\). The singular locus thus has codimension three. To choose a good prime
uniformly, the given \(S\) is the span of a maximal component of this bounded-degree
singular locus.

There are boundedly many such spans, all of polynomial height in the original
coefficients by elimination on the component Chow forms (or by the finite-incidence
argument of \S\ref{sec:finite-incidences} applied to pairs consisting of the span and its
rank-\(m\) quadric).

Indeed such a quadric contained in the singular set has maximal dimension, hence is a
component. The gradient on \(S\) gives \(H\), and all subsequent coordinates over
\(K\) require only linear systems.

If the binary outputs have no common projective root, the quadric on \(S\) is the
unique maximal component and the same presentation descends from \(\overline K\).
Vertex quotients in these observations are defined by the original polar kernel.
\end{proof}

\begin{lemm}\label{lem:ternary-good-centres}
With both endpoints on \(y\ne0\), a nonzero first centre coordinate meets the
fifth-scale test. At zero first coordinate the nonzero normal outputs give the
required codimensions.
\end{lemm}

\begin{proof}
Use the mask \(y\ne0\) at the fifth scale. Its complement on the cubic is proper at a
good prime. The inequality on the effective quotient is \(6\beta-j\le5m-1\). At nonopposite scalars and
regular centre \(T_y\ne0\) Gaussian summation gives \(Q^{m/2}\).

The remaining sum is on an open in the three normal variables with their three actual
linear twists. At fixed scalars, degree \(i\) imposes \(\max(0,i-3)\) frequency
conditions by Lemma~\ref{lem:fouriersupport}. For \(m\ge8\) all \(i\le6\) fit.

At \(m=7\) the determinant has odd valuation along \(T_y=0\), so its quadratic
character is geometrically nontrivial of order two on the regular open. An
Artin--Schreier character has order dividing the odd residue characteristic.

Their tensor product is geometrically nontrivial, and duality on the smooth
three-dimensional open kills degree six. Degrees through five fit, with \(6(6)-2=34\)
at the top. As before, a smaller scalar fibre gains more in amplitude than it loses in
projected codimension.

At \(T_y=0\), \(p_y\ne0\) by the endpoint mask. Write \(D_0=2p_y M d+b(p)\), with
\(M\) the matrix of \(q\) and \(d\) the \(X\)-displacement. This is surjective in
\(d\) for every \(p\) here. The \(X\)-sum gives \(Q^m\) with the equation
\[
               v+U D_0=-\sigma b(0,T_z,T_w).
\]
The output cone has dimension two and its nonzero levels are finite, by the binary
projective map. For a single \(U\) on a nonzero level, \(\beta=m-1,\ j\ge m-3\).
Comparing with \(5m-1\) gives two units to spare.

For free \(U\) the whole line lies in the closure of the output cone, in particular
both \(v,D_0\) lie in the span of the outputs. For two independent quadrics this imposes
\(2(m-2)\) conditions. For three the cone is a linear image of the rank-one symmetric
binary cone.

Its lines are radial (two independent squares span a pencil containing rank two), so
\(v,D_0\) lie in the same radial line. This imposes at least \(2m-3\) conditions,
including zero endpoints. Both give the required bound for \(\beta=m\) when \(m\ge7\).
\end{proof}

\begin{lemm}\label{lem:ternary-zero-level}
For zero binary output the scale and ratio on its surviving lines give the full row
\((m,m+1)\) or a smaller contribution.
\end{lemm}

\begin{proof}
For output zero the bound \(\beta=m+1,\ j=2m\) suffices at free \(U\), since
\(v=D_0=0\) and the binary zero level has dimension at most one. Otherwise \(U\) is
fixed by \(v=-UD_0\), imposing \(m-1\) conditions. A zero-dimensional zero level gives
\(\beta=m-1\).

A common zero line in the \(T_z,T_w\) plane has parameter \(T=\lambda q_0\) and the
full line is permitted by the endpoints. The scale phase is
\[
    \sigma C(q_0)\lambda^3+
          \bigl(l(q_0)+U D_{(0,q_0)}F(h)\bigr)\lambda
\]
up to a \(\lambda\)-independent term. A nonconstant phase saves a half power, enough
since \(6(m-1/2)-(m-1)=5m-2\). A constant phase fixes \(l(q_0)\). Summing the
remaining ratio \(\rho\ne0,1\) gives \(O(1)\) unless \(2UF(h)+\Lambda(h)=0\).

This fixes \(l(p)\) independently because \(p_y\ne0\) and \((q_0)_y=0\). The full
scale and ratio row is \((m,m+1)\), at equality.
\end{proof}

\begin{proof}[Proof of Theorem~\ref{thm:ternaryhigh}]
Use Lemmas~\ref{lem:ternary-good-span}--\ref{lem:ternary-zero-level}. For opposite
scalars we need the differential at every nonzero binary displacement, including
directions in the projective base.

For opposite scalars, \(p_y\ne0\) gives polar rank at least \(m\). For \(p_y=0\),
write \(p'=(p_z,p_w)\). At \(p'\ne0\), the cross block from these two normal columns
to \(X\) is the Jacobian of the binary output at \(p'\). Choose two independent binary
outputs and denote the pair by \(H\).

Its nonzero levels are finite by the nonconstant projective ratio and homogeneity, and
the zero level has dimension at most one. Thus \(\{(x,y):H(x)=H(y)\}\) has dimension
at most two. Putting \(x=p'+u,\ y=p'-u\) identifies this locus with \(dH_{p'}(u)=0\)
in odd characteristic.

Each rank-\(r\) stratum of \(dH\) consequently has dimension at most \(r\). In
particular the Jacobian has generic rank two. At any nonzero displacement, including a
common projective root, one may also check nonvanishing directly in coordinates with
\(p'=(1,0)\).

If every differential vanished there, the coefficients of \(z^2\) and \(zw\) would
vanish in every output and all outputs would be multiples of \(w^2\). Independence
excludes this, so the Jacobian has rank at least one.

Rank at most two of the full polar then requires a rank-one Jacobian and the remaining
\(y\)-column to lie in its image. The latter column is \(2M d\) plus a term fixed by
\(p\), giving \(m-1\) further conditions. At \(p=0,\ d\ne0\) the \(y\)-column is
nonzero.

Splitting off its cross pair, the block remaining on \(z,w\) is the binary quadric
\(d^{\mathsf t}b(0,z,w)\). A rank-two polar needs its vanishing, at least two
conditions in addition to \(p=0\). Thus the opposite-scalar rank tests hold.

On the deleted endpoint the difference retains \(p_y q(X)\) for \(p_y\ne0\). For
\(p_y=0,\ p'\ne0\) its \(X\)-linear coefficient cannot vanish identically by the
binary derivative test. For \(p=0\) identical vanishing again requires \(d^{\mathsf
t}b(0,z,w)=0\).

This gives the five conditions for an exceptional endpoint. Finally the single
transform is \(O(Q^{m/2+3})\) and \(Q^{m/2+4}\ll B^{m+3}\). The \(m+3\ge10\)
effective directions suffice for all reduced vertex shifts. Proposition~\ref{prop:budget}
gives the claimed original-height bound.
\end{proof}

\begin{lemm}\label{lem:squarefree-binary-section}
Suppose that the span \(S\) of a maximal singular quadric has codimension three and
rank \(R\ge5\) on its nondegenerate quotient. If \(S\) and its tangent hyperplane
\(H\) descend and \(F|_H\) is a squarefree binary cubic on \(H/S\), then the original
height bound holds.
\end{lemm}

\begin{proof}
Indeed \(E=\operatorname{Vert}(F|_H)=S\). The discriminant of the binary cubic is
nonzero, of coefficient degree four and determinant weight six (also obtained by
multiplying the squared pairwise brackets of its three linear factors).

The determinant metrics of \eqref{eq:qdet} give \(1\ll T^4(J_H/J_S)^6\), with
\(T=H_K([F])\). The rank-\(R\) determinant in \eqref{eq:qdet} applies unchanged, so

\[
          J_S\ll T^{5R/(3(R-2))}J_A^{-2/(R-2)},\qquad
          A=\operatorname{rad}(q|_S).
\]
For \(n\ge10,\ T\le B^{19/25}\) the exponent is at most \(19/9<7/3\le\dim(S)/3\). Use
Lemma~\ref{lem:twoshort}, with \(D_{\le7}\), the strong cutoff and short-vertex
induction in the same descended family. This argument allows active radical
directions.
\end{proof}

\subsection{A quadric span in at least ten effective variables}\label{sec:quadshift}

For a quadric in its span there is an exceptional set of
displacements for which the finite-field estimate alone does
not suffice. The gradient along the span determines a hyperplane
over the ground field. We count the short displacements reducing
into the vertex of the restriction to this hyperplane by using
the original lattice.

\begin{theo}\label{thm:quadshift}
Let \(Y=V(F)\) be a geometrically integral cubic in \(n\) variables over a fixed number field with
singular codimension three. Suppose a maximal geometric singular component is a
quadric spanning a space of vector codimension three. If the cubic has \(s\ge10\)
effective variables, then
\[
                    N_K(Y,B)\ll_{K,n} B^{n-2}.
\]
The span of the quadric may be defined over an extension. In particular, every
geometrically integral cubic hypersurface with at least ten effective variables
satisfies this bound.
\end{theo}

For the final assertion, the other singular codimensions are covered by
Proposition~\ref{prop:nonnormal} and Theorems~\ref{thm:quadricflag},
\ref{thm:polarfour} and~\ref{thm:polarfive}.

At \(c=3\) the ambient, hyperplane and linear cases are Proposition~\ref{prop:span}
and Theorems~\ref{thm:hypspan} and~\ref{thm:linearall}. For a span of codimension two,
the reduction in the proof of Theorem~\ref{thm:twospan} gives two independent normal
quadrics of minimum rank at least three.

Here \(s-2\ge8\), so Theorem~\ref{thm:movinggeneral} applies directly. The same list
of other cases applies when \(s=9\), with \(s-2=7\). We now treat the quadric in a
codimension-three span. Its exceptional translations preserve a hyperplane section.

Two short independent directions there give a divisor estimate, and in their absence
one prime suffices to count the exceptional translations. When the quadratic
coefficient vanishes at the centre, retaining the scalar ratio supplies a third
independent linear twist.

\begin{lemm}\label{lem:quad-shift-flag}
Writing \(s=N+3\), the cubic has the geometric form~\eqref{eq:quadshiftmodel}. The
common gradient hyperplane \(H\) descends, as does its section vertex \(E\).
\end{lemm}

\begin{proof}
Remove the vector vertex for the geometric description, writing \(s=N+3\). The vertex
is contained in the span of the component since translations by the vertex preserve
each component of the singular cone. Write \(S\) for the span on the essential space,
with vector dimension \(N\).

The tangential partials vanish on $S$. Indeed the quadric spans
$S$, its secants fill $S$, and the cubic vanishes on each line
through two singular points. The gradient on $S$ is
\(q\,dy\) for a quadric of rank \(R\ge3\) and some nonzero normal \(y\). Otherwise all
of \(S\) would be singular.

With \(t=(y,z,w)\), write over the algebraic closure
\begin{equation}\label{eq:quadshiftmodel}
 F=y q(x)+b_x(t)^{\mathsf t}x+b_a(t)^{\mathsf t}a+C(t),
 \qquad \dim x=R,\quad \dim a=r=N-R.
\end{equation}
The \(r\) ternary quadrics in \(b_a\) are independent by essentiality. Put
\(b=(b_x,b_a)\), \(\Phi(Z)=b(0,Z)\), \(Z=(z,w)\), and let \(W\) be the linear span of
the values of \(\Phi\) in the tangential dual. Write \(e=\dim W\le3\) and
\(e_a=\dim\operatorname{pr}_{a^*}W\).

In particular \(r-e_a\le3\), since the corresponding independent ternary quadrics are
divisible by \(y\).

The hyperplane \(H=\ker y\) descends. To see this, all maximal singular components are
contained in \(H\). In the chart \(y=1\) the \(R\) partials determine \(x\), leaving
at most \(s-1-R\) dimensions before imposing \(b_a(1,Z)=0\). The required comparison
is with \(s-5\).

For \(R=4\) there is at least one nonzero equation since \(N\ge7\). For \(R=3\) there
are at least four independent ternary quadrics. They have no common curve, since
multiples of one linear form span at most three quadrics. Their common zero set in
this chart has dimension at most zero.

These observations give a strict inequality in each case.

Write \(G=F|_H\). It is nonzero and squarefree, since a repeated linear factor would give a
vector space of ambient codimension two on which all \(H\)-derivatives vanish. The
remaining derivative would produce a singular locus of projective dimension at least
\(s-4\).

For \(e=0\), \(G\) is a squarefree binary cubic and its singular set in \(H\) is
\(S\). For \(e>0\), singular points in \(H\) outside \(S\) can only have one of
finitely many directions \(Z\) at which \(\Phi\) and \(C(0,Z)\) vanish.

For such a direction write its equation as \(w'=0\), using \(z'\) for the other
coordinate. Then \(G=w'G_2\) and \(G_2|_{w'=0}=z' L\) for a nonzero linear form \(L\)
on \(w'=0\). Thus the singular points there with \(z'\ne0\) lie in \(\{w'=L=0\}\) in
\(H\).

If a conjugate quadric spans a different \(N\)-space, that space must equal one of
these spaces, by irreducibility and dimension. All \(H\)-derivatives of \(G\) vanish
on the entire space. The nonzero gradient line on it is again \(K_{\rm alg}\,dy\).

This also holds for a conjugate with span \(S\), proving the descent. Consequently
\(E=\operatorname{Vert}(G)\subset H\), with the original vertex restored, is defined
over \(K\).
\end{proof}

\begin{lemm}\label{lem:quad-shift-open}
A squarefree binary section with no active binary output gives the bound
arithmetically. With one to three independent outputs the required endpoint open
descends with proper deletions.
\end{lemm}

\begin{proof}
If \(e=0\), then \(E=S\) (in the original space this means its full inverse image).
The squarefree case after Theorem~\ref{thm:ternaryhigh} covers \(R\ge5\). The only
further possibility is \(R=4,r=3\).

Here the derivatives along \(A=\operatorname{rad}(q|_S)\) modulo the vertex \(V_0\)
give all \(y\) times the three linear forms on the normal quotient. Factoring \(y\)
and evaluating the determinant of this isomorphism gives
\[
 J_S J_H^3 J_{V_0}\ll T^3 J_A,\qquad T=H_K([F]).
\]
Indeed the three linear forms have product determinant norm on \(V/S\), and the three
copies of \(y\) have dual norm product \(J_H^3\). This is the same quotient-metric
product formula as in \eqref{eq:qbinary}. With \eqref{eq:qdet} it gives
\(J_H^5J_{V_0}\ll T^5\).

The binary discriminant gives \(J_S\ll T^{2/3}J_H\ll T^{5/3}\). After the strong
cutoff we have $J_S\ll B^{19/15}$, with $19/15<\dim S/3-1/100$
since $\dim S=n-3\ge7$. Short vertex
directions are removed by induction on \(n\) within this family using
Lemma~\ref{lem:shortquotient}.

Lemma~\ref{lem:twoshort} treats the remaining box.

Henceforth \(1\le e\le3\). We take both endpoints on \(y\ne0\). One additional open
will be used when \(R=4,r=3\) and the entries of \(b_a\) have a common linear factor
\(l\) independent of \(y\). They then span \(l\langle y,z,w\rangle\). Require
\(l\ne0\) and the same for its conjugates.

These are all normal linear conditions in the coordinates of
\eqref{eq:quadshiftmodel}. Indeed the factor is intrinsic for its span, as the common
factor of the derivatives along \(A/V_0\). If there is another conjugate span then
\(G\) has a linear factor on \(H\) by the preceding argument.

Here \(e\ge2\). Any linear factor of \(G\) involving tangential variables would leave
a pure binary quadratic cofactor and give \(e\le1\). A binary linear factor divides
every output, and two different ones would again give \(e\le1\).

The unique factor is proportional to \(l|_H\) since it divides both independent
entries of \(l|_H\langle z,w\rangle\). The conjugates of \(l\) therefore belong to
\(\langle l,y\rangle\). The resulting open is defined over \(K\).

There are boundedly many candidate spans and normal lines, since they arise from
maximal components of a fixed-degree singular locus. Their equations, those of \(E\),
and the product of the distinct hyperplanes used in the open have polynomial
projective height in the original coefficients.

To apply the elimination argument of \S\ref{sec:finite-incidences}, impose
containment of a spanning rank-\(R\) quadric of dimension \(s-5\) in the singular
locus. The dimension makes it a component, so the parameter fibre is finite.

The gradient recovers \(H\), and the common factor in the extra open is unique for its
span. These finite incidences and the indicated ranks persist at the primes of
\S\ref{sec:primes} after excluding fixed-degree certificates. No splitting condition
on a prime is used.

The complement of the open on the cubic contributes \(O(B^{n-2})\) by the original grid
after reduction at \(Q>B\).
\end{proof}

\subsubsection{}

How can we choose the larger prime without losing a logarithm?
Averaging the congruence defining $E$ over the full box of
displacements introduces a factor $\log Q$. We average first
on a box smaller by a factor $X=L^{1/n}$ in relative width.
If the vectors satisfying the congruence in the original box
span a proper subspace, packing saves a factor $X$ and absorbs
the logarithm. If they span the whole space, we use the index
of the congruence lattice.

\begin{lemm}\label{lem:quad-shift-prime}
Unless two short directions settle the point count, one can
choose the larger prime with all the prescribed good-reduction
conditions so that $O(L^n/Q)$ shifts reduce into $E$.
\end{lemm}

\begin{proof}
Take \(\theta=1/5,\ L=B^{1/5}\) in \eqref{eq:scales}. The strong cutoff and
short-vertex induction allow \(T\ll B^{19/25}\) and no true short vertex difference.

If two independent vectors of the saturated \(E\)-lattice have relative lengths
\(O_{K,n}(L)\), take the minimum frame of their saturated plane. It has \(P_1P_2\ll
L^2\) and \(P_1^{1/2}P_2\ll L^{3/2}\). Together with
$P_2\ll L=B^{1/5}$ these estimates give~\eqref{eq:twodirections}
with $\tau=1/100$.

The divisor, conic and rank-zero calculations on this plane count the original points.

Otherwise divide the shifts by a balanced generator of
$\mathfrak p$ times a fixed inverse ideal-class representative.
The shifts belonging to $E$ over $K$ then lie on at most one
$K$-line in a box of relative width $O_K(L)$. Rank-one lattice
packing gives $O_{K,n}(L)$ such shifts. Choose the constant in
the preceding length test large enough to include this box.

For each original shift outside $E$, at least one of the integral
linear forms defining $E$ takes a nonzero value of norm
$B^{O_{K,n}(1)}$. Thus this shift can reduce into $E$ at only
$O_{K,n}(1)$ primes of norm comparable to $Q$.

Average over the primes using only the box of relative width
$cB/X$ in $\mathfrak p^n$, with $c$ fixed to include differences.
It contains $O((L/X)^n)$ vectors. The number of primes in the
dyadic interval gives a good prime $\mathfrak q$ for which
$O((L/X)^n\log Q/Q)$ vectors outside $E$ in this box reduce
into $E$. By preserving one more nonzero minor we may also
ensure that a coordinate vector remains outside $E$ on reduction.

Let $\Lambda$ be the submodule of $\mathfrak p^n$ reducing into
$E$. If its vectors in the original box fail to span, a maximal
separated set at scale $(B/X)^{1/k}$ has $O(X^{n-1})$ elements
by packing. Subtract a nearest centre. The smaller box contains
$O(L)$ shifts belonging to $E$ over $K$. Hence the total number is
\[
        \ll X^{n-1}L+\frac{L^n\log Q}{QX}\ll L^n/Q ,
\]
since $Q\asymp L^6$, $\log Q\ll_n X$ and $n\ge10$.

If the vectors in the original box span $K^n$, choose $n$ independent vectors among them. Reducing
the coefficients in their basis modulo a fundamental domain of
$\OK$ gives a representative of width $O(B)$ for every class
of $\mathfrak p^n/\Lambda$. There are at least $\Nm\mathfrak q$
classes, by multiplying the retained coordinate vector by elements
of $\mathfrak p$ with distinct residues. Add to each representative
all the original shifts in $\Lambda$. The translates are disjoint and remain
in an enlarged box containing $O(L^n)$ vectors of $\mathfrak p^n$.
This proves the same bound. Finally a nonzero shift cannot reduce
into the vertex. The coefficients of $D_hF$ would be divisible
by $\mathfrak p\mathfrak q$ and have norms $O(BT)=o(PQ)$,
giving a true short vertex.
\end{proof}

\begin{lemm}\label{lem:quad-shift-cost}
At this prime the nonzero shifts reducing into $E$ have normalized
contribution~\eqref{eq:quadshiftarithmetic}. If the other nonzero shifts
have normalized absolute correlation sum $O(B^{n-16/5})$, the
diagonal has this bound as well.
\end{lemm}

\begin{proof}
At any remaining nonvertex shift the entire masked correlation satisfies \(|C(h)|\ll
B^{n-2}\). The two translated cubics meet properly, since proportionality would, by
comparison of leading parts and then of the quadratic difference, make the shift a
vertex.

Use the injective original grid for this intersection and for the two single terms
with their factors \(Q^{-1}\). We can therefore discard all shifts reducing into
\(E\), at normalized contribution
\begin{equation}\label{eq:quadshiftarithmetic}
                O(B^{n-2}/Q)=O(B^{n-16/5}).
\end{equation}
For the diagonal, let $f$ be the centred indicator with the
endpoint mask and the smooth weight between zero and one, and
put $E_0=|\sum_x f(x)|$, $W_0=B^n/Q$, $Y_0=B^{n-16/5}$.
Pointwise $f^2\le f+2/\Nm\mathfrak q$ on the support. Hence
$C(0)\ll E_0+W_0$. Apply Cauchy--Schwarz to the average of
the translates of $f$ by $\mathfrak p^n$ of width $O(B)$,
without imposing a condition at $\mathfrak p$. There are
$\asymp L^n$ translates, their supports lie in a box of
cardinality $O(B^n)$, and each difference occurs $O(L^n)$
times. Consequently
\[
 E_0^2\ll B^n(Y_0+L^{-n}C(0))\ll W_0^2+W_0 E_0 .
\]
Thus $C(0)\ll W_0$, and $L^{-n}W_0\ll Y_0$ since $n\ge10$.
We may now use~\eqref{eq:difference} with its condition at the
smaller prime, at the same two primes and with the same weight.
\end{proof}

\begin{lemm}\label{lem:quad-shift-regular}
At a regular centre, the image and fibre dimensions of the active outputs give the
effective test \(6\beta-j\le5N-1\) in the indicated ordinary ranks.
\end{lemm}

\begin{proof}
Use the centre and the scalar variables \(\sigma,\rho,\ U=\sigma\rho(1-\rho)\) of
\S\ref{sec:ninemoment}. Write \(h=(d_x,d_a,p)\), \(\Lambda=(v,\ell)\) for tangential
and normal frequencies, and \(M\) for the symmetric matrix of \(q\). Put
\[
                  D=(2p_y M d_x+b_x(p),\, b_a(p)).
\]
The effective test is \(6\beta-j\le5N-1\). In fact if \(b=n-s\), integration in the
vertex gives \(Q^b\) on the annihilator of the vertex and zero elsewhere. In the
original test \(6(\beta+b)-(j+b)\le5n-16\), the two sides both increase by \(5b\).

All cohomological tests below can be made after geometric base change. The endpoint
tests and the centre tests \(y=0\) or \(y\ne0\) are defined over the residue field.

For fixed rational scalars and actual twist, compactly supported base change permits
the sum over the geometric coordinate fibres to be performed first. A linear variable
gives a degree-two Tate factor on its compatibility equation and zero off it.

A nondegenerate quadratic block gives cohomology only in degree \(R\), with
determinant Kummer factor. The resulting degree bounds give the asserted absolute
trace bounds over the residue field by Weil II, even for nonsplit spans.

For the geometric cohomology use Lemma~\ref{lem:fouriersupport}, including its
quadratic twist on the unit locus. Its top-degree clause uses the affine span of the
image on each component. The pole test in the proof of Lemma~\ref{lem:topphase} also
detects geometric nontriviality on a curve section.

Their bounded-complexity statements apply to the original joint parameter space after
a geometric linear change. Frequencies are counted on the original grid.

For centre \(y\ne0\), integration in \(x,a\) gives \(Q^{R/2+r}\) before the scalar
normalization, on
\[
                      b_a(t)=-(v_a+U b_a(p))/\sigma .
\]
At fixed scalars stratify by the dimension \(k\) of this centre fibre. If the values
with fibre dimension \(k\) form a set of dimension at most \(b_k\), compact degree
\(i\le2k\) for the normal sum gives
\[
 \beta=R/2+r+i/2,\qquad j\ge r-b_k+\max(0,i-k)
\]
when both scalar dimensions occur. The first conditions are on \(v_a\), the others on
the independent three normal twists. A scalar fibre of dimension \(2-t\) lowers
\(\beta\) by \(t\) and loses at most \(t\) in the fixed-scalar codimension. The upper
bound for \(6\beta-j\) increases with \(i\).

At \(i=2k\) its excess over \(5N-1\) is at most \(5k+b_k+1-2R\le4k+4-2R\), since
\(b_k\le3-k\). Thus \(R\ge2k+2\) suffices for every \(N\). For \(k=3\) necessarily
\(r=0\). At \(R=7\) the quadratic character of the linear coordinate \(y\) is
geometrically nontrivial on the open three-space.

Its order two cannot be cancelled by the additive character of order equal to the odd
residue characteristic. This kills degree six, and \(i\le5\) fits as in
\S\ref{sec:ternaryhigh}.
\end{proof}

\begin{lemm}\label{lem:quad-shift-low-rank}
The remaining regular-centre alternatives of ranks three through five also satisfy
this test, using the scalar dimension and the actual normal twists.
\end{lemm}

\begin{proof}
For \(k=2\) and \(R=4,5\) we have \(r\ge2\). A nonzero level of dimension two would,
on dilation, make the projective map of the independent quadrics constant on a dense
subset of \(\PP^2\). A zero level of dimension two requires a common linear factor.
Thus \(b_k=0\) and \(r\le3\).

At \(R=5,i=4\) the fixed-scalar test is short by one condition. A two-dimensional
scalar fibre requires \(v_a=b_a(p)=0\). The second equation gives a further
displacement condition, independently of all the fixed-scalar frequency tests. A
smaller scalar fibre already suffices.

At \(R=4\) we must have \(r=3\), with common factor \(l\) and the remaining factors
spanning all ternary linear forms. For \(l\) proportional to \(y\) the plane is
outside the regular centre. Otherwise the additional endpoint open excludes the whole
plane when \(b_a(p)=0\), since then \(l(p)=0\).

When \(b_a(p)\ne0\) the zero level fixes \(U\). At \(i=4\) the fixed-scalar excess is
three, and losing one scalar dimension saves five units in \(6\beta-j\). This also
treats smaller \(i\).

The remaining possibility outside \(R\ge2k+2\) is \(R=3,k=1\). Here \(r\ge4\). The map
of the ternary quadrics is generically finite on affine space. Otherwise its
projective image would be a curve spanned by the quadratic image of a general line, so
would span at most a plane.

It has no two-dimensional zero level. The values with one-dimensional fibre form a
cone of dimension at most one, since their inverse image is proper in three-space. At
\(i=2\) there are \(r-1\) conditions on \(v_a\) and one on the normal twists. One
further displacement condition suffices.

For free scalars the entire line \(v_a+U b_a(p)\) lies in the union of the finitely
many exceptional rays and zero. Its direction \(b_a(p)\) lies there too. This cuts a
proper subset of the displacement space by generic finiteness. Smaller scalar fibres
and \(i\le1\) fit directly.

This exhausts regular centres.
\end{proof}

\begin{lemm}\label{lem:quad-shift-zero-centre}
At zero first centre coordinate, the cases of at least two binary outputs and of a
single nonzero level satisfy the test. The latter uses the independent ratio twist.
\end{lemm}

\begin{proof}
Here \(p_y\ne0\) by the endpoints. The tangential sum gives \(Q^{N-2}\), including the
two normalizing factors, on
\begin{equation}\label{eq:quadshiftzero}
                 v+UD=-\sigma\Phi(Z),\qquad
                 \sigma=U/(\rho(1-\rho)),\quad \rho\ne0,1 .
\end{equation}
For fixed \(p\), \(D_x\) varies freely with \(d_x\). In particular \(D\in W\) imposes
\(N-e\) displacement conditions. Indeed, projection to \(a^*/\operatorname{pr}_{a^*}W\)
imposes the \(r-e_a\) independent linear forms obtained after division by \(p_y\).

In \(x^*\) there are \(R-e+e_a\) further conditions. Similarly \(D=0\) imposes at least
\(N-e_a\) conditions. Empty incidences satisfy these bounds as well.

For \(e\ge2\), each nonzero level of \(\Phi\) is finite. Two independent entries give
a nonzero binary ratio equation, followed by a nonzero quadratic level on each line.
Its image cone has dimension two.

If only finitely many \(U\)'s occur at a nonzero level, we have
\((\beta,j)=(N-1,N-3)\), by allowing one \(U\) in the support and one free \(\rho\) in
the amplitude. With \(U\) free both \(v,D\) lie in \(W\). For \(e=2\) this imposes
\(2N-4\) conditions.

For \(e=3,D\ne0\) the binary square cone has only radial lines, giving \(v\in\langle
D\rangle\) and again at least \(2N-4\) conditions. At \(D=0\) use \(v\) in the image
cone, giving \(2N-e_a-2\) conditions. These bounds suffice for \(\beta=N\).

For \(e=1\) write \(\Phi(Z)=w_0 b_0(Z)\) with a fixed nonzero vector \(w_0\). At fixed
\(U\) with \(v+UD\in\langle w_0\rangle\), a nonzero level in \eqref{eq:quadshiftzero}
is the surface
\[
                       b_0(Z)=\mu\rho(1-\rho),\qquad \mu\ne0.
\]
It is geometrically integral and affinely spans the three coordinates \((Z,\rho)\). At
binary rank two its homogenization has rank four. At rank one it is a cylinder over a
smooth conic. The endpoint opens either leave a dense open or remove the component.

The dependence of the phase on the normal twists is precisely
\(\ell(0,Z)-\rho\ell(p)\), up to a constant. These are three independent twists since
\(p_y\ne0\). Thus the surface contributes \(O(Q^{3/2})\), except at a locus of
codimension three in \(\ell\) where \(O(Q^2)\) applies.

Indeed two twists allowing top cohomology must differ by a geometrically constant
additive phase. A nonconstant affine linear form on this quadric cannot be
Artin--Schreier trivial in sufficiently large characteristic, by the bounded-degree
criterion of Lemma~\ref{lem:topphase}.

For finite \(U\) the support already imposes \(N-2\) conditions. The resulting pairs are
\((N-1/2,N-2)\) and \((N,N+1)\). If \(U\) is free, requiring \(D,v\in W\) imposes \(2N-2\) conditions. The
ordinary contribution has \(\beta=N+1/2\). Finitely many top \(U\)'s contribute only
\(O(Q^N)\).

A one-dimensional family of top \(U\)'s preserves all three additional twist
conditions by the fibre dimension theorem, and has \(\beta=N+1\). All pass the test.
\end{proof}

\begin{lemm}\label{lem:quad-shift-zero-output}
The zero levels of a nonzero binary output give the required estimates on their lines,
including geometrically conjugate lines.
\end{lemm}

\begin{proof}
For any \(e\ge1\), the zero level of \(\Phi\) consists of the origin or at most two
lines. On each line times the ratio variable there are two independent twists, one on
that line and one on \(\rho\). The point \(Z=0\) alone contributes at most \(Q\) per \(U\).

The top and ordinary bounds on a plane are \(Q^2,Q^{3/2}\). For \(D\ne0\) the equation
\(v=-UD\) fixes \(U\) and imposes \(N-1\) conditions. In the top case add the two
twists. For \(D=v=0\) there are already \(2N-e_a\) conditions. If there is a line then
\(e_a\le e\le2\).

An ordinary sum over \(U\) gives \(\beta=N+1/2\). For a dense family of top \(U\)'s
there are two more conditions and \(\beta=N+1\). In particular \(2N-e_a+2\ge N+7\)
since \(N\ge7\). This proves the required inequality also at zero output.

These calculations at fixed \(U\) sum the \(\rho\)-variable jointly with \(Z\). The
full fixed-\(U\), zero-centre sum and its compatibility equation come from the
original rational phase and the descended hyperplane.

The geometric vanishing and degree bounds therefore give its trace estimate also when
the individual output lines are conjugate.
\end{proof}

\begin{lemm}\label{lem:quad-shift-polar}
The unmasked opposite-scalar test holds for nonzero first displacement coordinate and
for the nonzero binary differential on the hyperplane, after excluding the previously
counted shifts.
\end{lemm}

\begin{proof}
For a nonzero polar of rank \(m\) on a displacement locus of codimension \(i_0\), the
fifth-scale quadratic calculation of \S\ref{sec:ninemoment} requires
\[
  i_0+2m\ge7,\qquad i_0+2m\ge9\quad\hbox{for the full even scalar sum}.
\]
For example the ordinary quadratic and scalar factors give \(\beta=s-m/2-3/2\), with
\(s-m\) radical frequency equations. In the full even case the factor is \(s-m/2-1\)
in the exponent and the dual quadratic supplies one more frequency equation.

A deleted endpoint on which the difference is nonzero contributes
$O(B^{n-2}/Q+B^{n-1}/Q^2)$. If it vanishes identically, the bound
$O(B^{n-1}/Q+B^n/Q^2)$ suffices on a displacement locus of codimension five.

At \(p_y\ne0\) the rank is at least \(R+2\rk db_a(p)\), by eliminating the
nondegenerate \(x\)-block. If \(R=3,4\) the active system is nonzero and \(db_a(p)=0\)
is a proper condition. Each deleted hyperplane retains the nonzero \(p_y q(x)\) part
of the difference.

At \(p_y=0\) the tangential by normal cross block has last two columns \(d\Phi(p')\),
\(p'=(p_z,p_w)\), and a first column whose \(x^*\)-part varies freely with \(d_x\). A
cross block of rank at least two gives polar rank at least four and cannot vanish on
an affine normal hyperplane.

The one displacement condition \(p_y=0\) suffices.

Suppose \(d\Phi(p')\ne0\) and the whole cross block has rank one. Its first column
must be on the image line. This imposes at least \(R-1\) conditions in \(d_x\), or \(R\)
if the line projects nontrivially to \(a^*\), since then its scalar is fixed by \(p\).

For \(e\ge2\), rank one of the binary Jacobian also restricts \(p'\) to finitely many
projective directions by the ratio map of two independent binary quadrics in odd large
characteristic. This gives at least five conditions for \(R\ge4\).

At \(R=3\) the \(r\ge4\) active quadrics cannot all have the nonzero \(p\) in their
radical, since binary quadrics span only three dimensions. Thus the cross line
projects nontrivially to \(a^*\) and there are again five conditions. For
\(e=1,R\ge5\) the count \(1+R-1\) already suffices.

If \(e=1,R=4,e_a=1\) the count is \(1+R\). In the other small cases (\(R=4,e_a=0\), or
\(R=3\)) we have \(r-e_a=3\). Three independent active combinations form \(y\langle
y,z,w\rangle\). Their \(y\)-column at \(p'\ne0\) is nonzero modulo
\(\operatorname{pr}_{a^*}W\), making cross rank one impossible.
\end{proof}

\begin{proof}[Proof of Theorem~\ref{thm:quadshift}]
Apply Lemmas~\ref{lem:quad-shift-flag}--\ref{lem:quad-shift-polar} and consider the
last locus where the binary differential vanishes.

Finally suppose \(d\Phi(p')=0\). If the first column is nonzero it gives a cross pair
with \(y\). The residual binary quadratic on \(z,w\) is the restriction \(D_hG\),
since there are no other mixed columns. Outside \(E\) this is nonzero and the polar
rank is at least three.

The difference on the deleted \(y\)-hyperplane has this nonzero highest part. Any
other deleted hyperplane has normal independent of \(y\), hence retains the mixed term
from the first column. If the first column is zero there are at least \(R\) conditions
in \(d_x\).

At \(p'=0\) the total is at least \(3+R\). For \(p'\ne0\) all binary outputs have
\(p'\) in their radical. This requires \(e=1\) and restricts \(p'\) to a single line.
Thus \(i_0\ge R+2\ge5\). This completes both rank and endpoint tests.

The case removed in \eqref{eq:quadshiftarithmetic} was estimated in physical space for
the entire correlation. Proposition~\ref{prop:budget} on all other shifts and
\eqref{eq:difference} prove the theorem.
\end{proof}

\begin{exem}
The change from two independent outputs to one can be detected by an exact
calculation. Over any number field take
\[
  q(X)=2X_1X_2+X_3^2+\cdots+X_7^2,\qquad
  F=yq(X)+X_1z^2+w^3 .
\]
This eightfold is geometrically integral by primitivity in \(y\) and has no vertex by
its derivatives. On \(y=0\), singularity forces \(z=w=0,\ q(X)=0\). On \(y=1\) it
forces \(w=X_1=X_3=\cdots=X_7=0,\ X_2=-z^2/2\).

Thus there is a unique maximal singular component, a five-dimensional quadric of rank
seven spanning a six-space. On \(E=\{y=z=w=X_1=0\}\) the restricted quadratic has rank
five.

On a shift \(p=0,\ d_1=0,\ d\ne0\) the masked difference is \(y(2B_q(d,X)+q(d))\),
with \(B_q\) the symmetric bilinear form associated to \(q\).

At frequencies \(v=2s B_q(d,\cdot),\ s\ne0,\ l_y=l_z=l_w=0\), the normalized
opposite-scalar term has absolute value \(Q^7(Q-1)\), by the same two character
orthogonalities as at the end of \S\ref{sec:quadricflag}. The support stratum has
codimension \(4+6+3=13\). It gives \(6\cdot8-13=35>34\).

The geometric fifth-scale estimate fails on this actual masked opposite-scalar term.
In the displayed coordinates \(E\) has height one.
Equation~\eqref{eq:quadshiftarithmetic} and its preceding short-direction alternative
cover this row in arbitrary original coordinates.
\end{exem}

\subsection{A quadric span in nine effective variables}\label{sec:quadsnine}

With nine essential variables and $\theta=1/5$ we need
$6\beta-j\le29$. The rank of the quadric on its span determines
whether the support estimate at a regular centre suffices.
In rank six we shall also use a fourth moment.

\begin{theo}\label{thm:quadsnine}
Let \(Y=V(F)\subset\PP^{n-1}_K\) be a geometrically integral cubic with nine effective
variables and arbitrary vector vertex. If \(c=3\) and a maximal geometric singular
component is a quadric spanning a space of vector codimension three, then
\(N_K(Y,B)\ll_{K,n}B^{n-2}\).

Together with the other singular codimensions and spans, this gives the same bound for
every such \(Y\) with nine effective variables.
\end{theo}

Theorem~\ref{thm:dseven} treats the case without a vertex. For \(n\ge10\) the other
codimensions and spans are covered by the results listed at the start of
\S\ref{sec:quadshift}, using Theorem~\ref{thm:movinggeneral} at \(s-2=7\) in the
codimension-two span.

It remains to treat the stated quadric component. We retain the notation of
\S\ref{sec:quadshift}, now with \(N=6\). The pairs \((R,r)\) are
\((6,0),(5,1),(4,2),(3,3)\). The hyperplane still descends.

At \(R=3\), even when the active quadrics have a common linear factor, their zero
locus on \(y=1\) has dimension at most one. At a general point on any curve component
at least one differential is nonzero, since a common double factor is incompatible with
independence.

The normal derivatives then impose a further affine linear condition on \(a\). At the
remaining finitely many normal points the two normal parameters have already been
fixed. This proves the necessary strict singular-dimension comparison.

All later uses of geometric coordinates, the averaged prime, short-vertex induction
and the estimate for shifts in \(E\) apply as in \S\ref{sec:quadshift}. The effective
test is \(6\beta-j\le29\).

\begin{lemm}\label{lem:nine-quad-binary}
For a squarefree binary section the determinant inequalities suffice also in the
smaller ranks of the nine- and eight-variable cases stated below.
\end{lemm}

\begin{proof}
We record the zero-output argument also for \(N=5\). For \(R\ge5\) use the
discriminant argument after Theorem~\ref{thm:ternaryhigh}. In the other cases
\(b_a=y(l_1,\ldots,l_r)\), with independent ternary linear forms. For \(R=3\) there
are at least two.

On \(y=1\) their common zero set is empty or has codimension at least two, so \(H\)
and \(S=E\) descend also in this case. At \(r=3\) the determinant argument in
\S\ref{sec:quadshift} gives \(J_H^{3+R/2}J_{V_0}\ll T^{3+R/2}\).

At \(r=2\) the two independent homogeneous quadrics have differential of generic rank
two, by Euler's identity and the nonconstant ratio. Thus the generic ambient Hessian
has rank \(m\ge R+4\ge7\). At \(R=4,r=1\) the same lower bound \(m\ge7\) holds.

Indeed if \(b_a=y l\) has rank two, the Hessian of \(b_a\) restricted to the kernel of
\(db_a(t)\) has rank one at a general \(t\). After splitting off the \(x\)-block and
the cross pair with \(a\), the coefficient of \(a\) on this residual block is
precisely this restriction.

For \(b_a\) proportional to \(y^2\), shift \(x\) to absorb the \(y\)-divisible
\(b_x\). The \(z,w\) Hessian of \(C\) has nonzero determinant by the squarefree
restriction at \(y=0\). On \(H\) the ambient Hessian has rank at most four, since
\(G\) is binary.

Along the divisor \(y=0\) all \(m\)-minors are divisible by \(y^{m-4}\), by elementary
divisors over its discrete valuation ring. Coefficient factor bounds give \(J_H\ll
T^{7/3}\), hence in all cases \(J_S\ll T^{2/3}J_H\ll T^3\ll B^{57/25}\). This suffices
since \(\dim S=n-3\ge7\).
\end{proof}

\begin{lemm}\label{lem:nine-quad-boundary}
At \(N=6\) the zero-centre and opposite-scalar estimates apply with the additional
low-rank and endpoint tests below.
\end{lemm}

\begin{proof}
For \(e\ge1\) the zero-centre estimates in \S\ref{sec:quadshift} pass at \(N=6\)
except potentially the line in the zero level with \(e=e_a=2,\ D=v=0\) and a dense
family of top \(U\)'s. Here one more displacement condition suffices.

For \(r=2\) the nonzero system \(b_a(p)=0\) at \(p_y\ne0\) adds one to the bound
\(N-e_a=R\) on \(D=0\). For \(r=3\) it gives at least two conditions when the quadrics
have no common factor. With a common factor they are \(l\langle y,z,w\rangle\). The
assumptions imply \(l\) is independent of \(y\).

Use the extra endpoint open of \S\ref{sec:quadshift}. The same uniqueness-of-factor
argument applies since \(e_a=2\). Now \(p\in\ker l\), and the only common zero
direction of \(\Phi\) on \(H\) has \(l=0\). Its endpoints are both excluded.

For the opposite scalars keep the previous rank and deletion tests. We detail the
changes at \(p_y=0\), \(d\Phi(p')\ne0\), cross rank one. At \(R=4,e=1,e_a=0\), two
independent active quadrics are \(y l_1,y l_2\). Both \(l_i(p)\) must vanish for the
first column to lie on the output line.

This adds at least one condition on \(p'\ne0\), since the two linear forms cannot both
be proportional to \(y\). At \(R=3,e=1,e_a=1\) the same two independent multiples of
\(y\) add a condition, and the output line projects nontrivially to \(a^*\), fixing
the first-column scalar.

At \(e_a=0,r=3\) the three multiples of \(y\) exclude cross rank one. At \(R=3,e\ge2\)
use the previous five conditions unless \(db_a(p)=0\). In this last case the three
independent active quadrics are the full binary system on the quotient by \(K_{\rm
alg}p\).

The normal covectors defining this binary quotient are fixed. There are already four
displacement conditions from the binary Jacobian direction and the two conditions on
\(d_x\).

Rank two of the full polar requires the remaining normal quadratic on the
two-dimensional kernel of the cross block to vanish. The contribution from \(d_a\) is
an arbitrary binary quadratic of those two fixed covectors.

Their simultaneous kernel has dimension one, so their quadrics do not all vanish on
that two-plane. This supplies a fifth independent condition. On the deleted
\(y\)-endpoint \(d\Phi(p')\ne0\) already gives a nonzero mixed term.

The extra \(l\)-open is used only for \(b_a=l\langle y,z,w\rangle\), which has no
nonzero common radical. All remaining shift tests are exactly those of
\S\ref{sec:quadshift}.
\end{proof}

\begin{lemm}\label{lem:nine-quad-low-centres}
At ranks four and three the top regular-centre term satisfies the required independent
conditions on a common-factor plane or a generically finite active system.
\end{lemm}

\begin{proof}
At \(R=4,r=2\) the only exceptional dimension is \(k=2\), necessarily a common-factor
plane \(\Pi\) in the zero level. If \(\Pi=\{y=0\}\) in normal three-space there is no
regular centre on it. Otherwise at full scalar dimension \(v_a=b_a(p)=0\). There is at
least one condition on \(p\).

At \(i=3\) this suffices along with \(v_a=0\) and one normal twist. At \(i=4\) two
normal twists are fixed and the phase must be constant on \(\Pi\). Comparison along
dilations of \(t\) in this vector plane forces its degree minus one term to vanish,
hence
\[
                         q^\vee(v_x+U D_x)=0 .
\]
Here \(q^\vee\) is the inverse quadratic form. A fixed nonzero scalar factor is
immaterial. For a dense set of \(U\)'s this gives \(q^\vee(v_x)=0\). If \(p\) lies off
the common-factor plane, \(b_a(p)=0\) already restricts it to the line where both
independent residual linear factors vanish.

On the plane, \(p_y=0\) imposes a second condition, since the plane meets \(y\ne0\). At
\(p_y\ne0\), either \(D_x=0\) imposes four conditions or \(\langle
v_x,D_x\rangle_\vee=0\) is independent of \(q^\vee(v_x)=0\), since a three-space cannot be
totally isotropic for a nondegenerate four-form.

In all cases there are at least \(r+5\) conditions for \(\beta=r+4\). A finite set of
\(U\)'s saves five units net against the fixed-scalar test and suffices even without
this comparison.

At \(R=3,r=3\), first suppose the projective active map is generically finite onto a
surface. Its one-dimensional affine fibres satisfy the exceptional-ray argument of
\S\ref{sec:quadshift}. A two-dimensional fibre is a zero-level common-factor plane.

The extra endpoint open removes this plane for free scalars, exactly as above. With a
lost scalar dimension even \(i=4\) gives \(\beta\le11/2,\ j\ge r+2-1=4\).

If the projective image is a curve, it spans a plane and a general line maps onto it
by quadrics, so it is a conic. In geometric coordinates \(b_a=(l_1^2,l_1l_2,l_2^2)\).
Indeed the three forms have no common factor (otherwise their linear residuals are
independent).

The conic relation \(b_1b_3=b_2^2\) and unique factorization give the displayed
presentation. The nonzero levels consist of parallel affine lines. If \(y\) is
independent of \(l_1,l_2\), its quadratic character is nontrivial on each such line
and on the zero-level line.

Since \(R\) is odd, the compactly supported cohomology of the line vanishes in
degree two. At \(i\le1\) the output
value imposes at least one condition and the required inequality follows.
\end{proof}

\begin{lemm}\label{lem:nine-quad-image-curve}
For three active quadrics with conic image the remaining rank-three regular-centre
model gives the additional equation for top degree.
\end{lemm}

\begin{proof}
Otherwise put \(b_a=(y^2,yz,z^2)\) and let \(w\) be the remaining normal coordinate.
Shifts of \(x\) absorb \(y\)-multiples in \(b_x\). Shifts of \(a\) remove the \(z^2x\)
term and all cubic terms in \((y,z)^2\). What remains besides \(yq(x)+a\cdot b_a\) is
\[
     x^{\mathsf t}(b_1 zw+b_2 w^2)+(\alpha y+\gamma z)w^2+\delta w^3 .
\]
The zero level has no regular centre. With full scalar dimension and \(b_a(p)\ne0\),
the output line lies on the binary square cone. Hence \(v_a\) is proportional to
\(b_a(p)\), imposing two conditions, and \((y,z)\) at the centre is proportional to
\((p_y,p_z)\) with \(p_y\ne0\).

Degree two on the \(w\)-line requires the \(w\)-slope to be zero, fixing \(\ell_w\).
If \(b_2\ne0\) the coefficient of \(w^2\) fixes \(\langle v_x+UD_x,b_2\rangle_\vee\)
independently at fixed scalars. At \(b_2=0\), a nonzero \(\delta\) already kills the
top.

Otherwise the quadratic coefficient requires
\[
                \alpha p_y^2+\gamma p_y p_z-q^\vee(b_1)p_z^2/4=0 .
\]
When this polynomial is identically zero and \(b_1\ne0\), the equations \(y=z=0,\
q(x)=b_1^{\mathsf t}x=0\) contain a maximal linear singular space. Indeed \(b_1\) is
isotropic for the inverse ternary form, whose primal form restricts to rank one on
that hyperplane.

Its reduced zero set there is a line in \(x\), with the three \(a\)'s and \(w\) free,
hence vector dimension five. Apply Theorem~\ref{thm:linearall}. At \(b_1=0\) identical
vanishing would make \(w\) a vertex.

Finally \(b_a(p)=0\) gives two displacement conditions, one output-cone frequency
condition and the \(w\)-twist. This supplies four conditions for the top
\(\beta=11/2\) in all cases. Finite scalar fibres fit by their net gain.
\end{proof}

\begin{lemm}\label{lem:nine-quad-rank-five}
At rank five the normal-frequency support and the cubic phase control the top weight
outside the nonsingular single-output height alternative.
\end{lemm}

\begin{proof}
Here \(b_a\) is one quadratic. On any two-dimensional component in \(y\ne0\) of
\(b_a(t)=c_0\), the Kummer character of \(y\) is geometrically nontrivial except
possibly on a plane \(y=\mathrm{constant}\ne0\). On a zero level this follows by
scaling on the cone.

For nonzero level and rank at least two the projective closure has at infinity a
reduced conic or two distinct lines. At least one component is not contained in
\(y=0\), and its generic point gives a simple pole of the affine coordinate \(y\).

At rank one the components are planes, where a nonconstant linear coordinate has a
simple zero. Thus \(i\le3\) suffices except when \(b_a\) is proportional to \(y^2\).
The degree-three support requires one condition on the normal twist, giving \(6\cdot5-1=29\).

In the exceptional case absorb the \(y\)-divisible terms of \(b_x\) into \(x\). On a
constant-\(y\) plane the quadratic coefficients of the completed phase impose \(e\)
independent linear conditions on \(v_x\), through its pairings with the coefficients
of \(b_x(0,Z)\).

The two linear coefficients fix two normal twists. Thus \(e\ge2\) suffices. If \(e=1\)
and its binary generator is a square, the pure cubic \(C(0,Z)\) is nonzero after the
absorption, since otherwise \(G\) would have a repeated factor.

It is the degree-three part in \(Z\) on the plane and kills the top.
\end{proof}

\begin{lemm}\label{lem:nine-quad-node-height}
A single nonsingular binary output obeys~\eqref{eq:nodeheight}. At rank five its two
short directions complete the count in the original lattice.
\end{lemm}

\begin{proof}
For a nonsingular single binary output use the original flag. The covector on \(S/E\)
times a nondegenerate binary form on \(H/S\) is the restriction of the polar tensor of
\(G\). Its binary determinant, with the same quotient metrics as \eqref{eq:qdet},
gives
\begin{equation}\label{eq:nodeheight}
                   1\ll T^2(J_S/J_E)^2(J_H/J_S)^2,\qquad J_E\ll T J_H .
\end{equation}
This computation also works on a geometric flag using all places of a field of
definition and dividing logarithmic heights by its degree over \(K\). Here \(G\) uses
three coordinates, so the full Hessian has rank at most five on \(H\).

To see that it has generic rank nine, split off the five \(x\)-directions and the \(a,y\)
cross pair. The coefficient of the output linear form in \(x\) on the remaining
\(z,w\) block is the nonsingular binary Hessian, giving a nonzero leading determinant.

The ninth exterior power of the original Hessian is a scalar polynomial times the
square tensor of the vertex-annihilator Pl\"ucker vector. The polynomial is divisible
by \(y^4\). Consequently \(J_{V_0}^2J_H^4\ll T^9\).

Without a short vertex \(J_{V_0}\gg B\), hence \(J_E\ll B^{197/100}\), within the
two-short-direction criterion since \(\dim E=n-4\ge6\).
\end{proof}

\subsubsection{}

In rank six a single binary quadric may have a double root.
To bound the locus on which the largest remaining weight occurs,
we take a fourth moment over the original frequency space after
extension of the residue field.

\begin{lemm}\label{lem:nine-quad-six-hessian}
At rank six two independent binary outputs admit the extension-field moment estimate.
For one nonsingular output the generic Hessian has full rank and \(E\) meets the
two-direction height criterion.
\end{lemm}

\begin{proof}
For \(e\ge2\) use the extension-field moment and top-weight comparison in
\S\ref{sec:ninemoment}. On each fixed geometric displacement and scalar fibre, if the
cubic homogeneous part of the regular phase is nonzero, the pole test gives
\(H_c^6=0\) everywhere.

If this part vanishes, the same conclusion holds off \eqref{eq:ninefull}. Apply
Lemma~\ref{lem:weightmoment} with \(i=5\) and \(A=15\) on the degree-six vanishing
locus. On the constant-phase locus count the separate row by \eqref{eq:ninefull} as in
\S\ref{sec:ninemoment}.

For a conjugate span take a finite field of definition of degree \(a\) over the
residue field, and use all its extensions in the moment bound. Frobenius on the
original stalk is replaced by its \(a\)-th power.

The identity \(|\alpha^a|=(Q^a)^{w/2}\) is equivalent to \(|\alpha|=Q^{w/2}\), so the
resulting weights also bound the original descended phase on its endpoint and centre
opens. This removes the need to choose a split prime for this application.

For a single nonsingular binary output put \(Z=(z,w)\). Completing the terms divisible
by \(y\) in the mixed coefficient gives, in geometric coordinates,
\[
 F=yq(x)+L(x)b(Z)+C(y,Z),\qquad q(x)=x^{\mathsf t}Mx,\quad L\ne0.
\]
Write \(B_b=\operatorname{Hess} b\) and let \(l\) be the coefficient column of \(L\).
At \(y\ne0\) split off the invertible block \(2yM\) of the Hessian. In the remaining
three-by-three symmetric matrix the entries are
\[
 \begin{aligned}
 S_{yy}&=C_{yy}-2q(x)/y, &
 S_{yZ}&=C_{yZ}-L(x)(\nabla b)^{\mathsf t}/y,\\
 S_{ZZ}&=C_{ZZ}+L(x)B_b
       -\frac{l^{\mathsf t}M^{-1}l}{2y}\nabla b(\nabla b)^{\mathsf t}.
 \end{aligned}
\]

Only \(S_{yy}\det S_{ZZ}\) can have degree four in \(x\). Its degree-four term is
\[
 -2q(x)L(x)^2\det B_b/y,
\]
a nonzero polynomial in \(x\) over \(\bar K(y,z,w)\). Thus the generic Hessian has
rank nine. On \(H\) the restricted cubic uses only \(L,z,w\), so adjoining the
transverse row and column gives rank at most five. The exterior-power argument above
yields \(J_{V_0}^2J_H^4\ll T^9\).

Equation~\eqref{eq:nodeheight}, \(J_{V_0}\gg B\) and \(T\ll B^{19/25}\) now give
\[
 J_E\ll T^{13/4}J_{V_0}^{-1/2}\ll B^{197/100}.
\]
Since \(\dim E=n-4\ge6\), Lemma~\ref{lem:twoshort} counts the original box. The
Hessian rank calculation is geometric. The heights in this last step are those of the
descended spaces.
\end{proof}

\begin{lemm}\label{lem:nine-quad-square-moment}
With one square output at rank six the fourth moment of the regular phase in the nine
frequencies is \(O((q')^{15})\) over every finite extension of size \(q'\).
\end{lemm}

\begin{proof}
It remains to treat a single square output. After completing the \(y\)-divisible mixed
terms write \(b_x(0,z,w)=b z^2\) with \(b\ne0\). Only the \(y\)-endpoint mask is used.

We prove the same \(O((Q')^{15})\) fourth moment as in \S\ref{sec:ninemoment}, at
fixed scalars and shift and over every field of definition and all its extensions.
Write \(q'=Q'\). Its proof already bounds the part with \(\Delta(1/y)\ne0\).

On the other part summing the six quadratic-block frequencies gives \((q')^6\) and
requires \(\Delta(z^2/y)=0\). Summing the three normal frequencies gave \((q')^3\) and
equality of the paired coordinate sums. It suffices to bound the remaining signed sum
by \(O((q')^6)\).

There are \(O((q')^4)\) possible base quadruples \((y_i,z_i)_{i=1}^4\). For nonzero
\(y_1+y_2\), the second \(y\)-pair is the first up to order. After fixing their common
\(z\)-sum and \(z_1\) the variance identity in \S\ref{sec:ninemoment} leaves at most
two \(z_3\)'s.

For zero \(y\)-sum write the pairs \((a,-a),(a',-a')\). A nonzero \(z\)-sum determines
\(z_3\) for fixed \(a,a',z_1\) and that sum. At zero \(z\)-sum both \(z_1,z_3\) are
free.

Put \(W'=w_1+w_2=w_3+w_4\), \(s'=y_1+y_2\), and \(t'=z_1+z_2\). The rational term in
the completed phase depends only on \(y,z\). The \(w\)-terms in \(C\) are \(c
w^3+L(y,z)w^2+Q_2(y,z)w\). If \(c=0\) and the \(z\)-coefficient of \(L\) vanishes,
\(G=F|_H\) is divisible by \(z^2\).

Squarefreeness excludes this case. Write \(L_i=L(y_i,z_i)\), \(D_i=Q_2(y_i,z_i)\). In
a pair \((i,j)\), substitute \((w_i,w_j)=(u,W'-u)\). Apart from a constant and the
common nonzero multiplier \(\sigma\), the pair phase becomes \(A u^2+B_{ij}u\), where
\[
 A=3cW'+L(s',t'),\qquad
 B_{ij}=D_i-D_j-2W'L_j-3c(W')^2 .
\]
The sign in the fourth moment conjugates the second pair sum. When \(A\ne0\), each sum
has absolute value \((q')^{1/2}\), so summing over the \(O((q')^4)\) base quadruples
and \(q'\) values of \(W'\) gives \(O((q')^6)\).

If \(A=0\), orthogonality gives zero unless \(B_{12}=B_{34}=0\), and the absolute
value is then \((q')^2\). For \(c\ne0\) there is at most one such \(W'\) per base
quadruple.

For \(c=0\) the \(z\)-coefficient of \(L\) is nonzero. If \(s'\ne0\), \(A=0\)
determines \(t'\). The ordered first \(y\)-pair, the order of the second, and \(z_1\)
then leave at most two choices for \(z_3\). This gives \(O((q')^3\cdot
q'\cdot(q')^2)\). If \(s'=0\), then \(t'=0\) as well.

At \(W'=0\) the trivial pair bound suffices. At \(W'\ne0\), the inputs in each pair
are negatives of one another, so \(D_i=D_j\) and \(L_j=-L_i\). Both slope equations
now require \(L(a,z_1)=L(a',z_3)=0\). For fixed \(a,a'\) this determines both
\(z_1,z_3\).

The resulting bound is \(O((q')^2\cdot q'\cdot(q')^2)\). For each permitted base quadruple the
endpoint conditions leave both \(w\)-sums complete, since the masks depend only on the
\(y_i\). The estimates hold for every nontrivial additive character over every field
of definition and its finite extensions.

Restoring the \((q')^9\) from orthogonality gives the asserted \(O((q')^{15})\).
\end{proof}

\begin{proof}[Proof of Theorem~\ref{thm:quadsnine}]
Use Lemmas~\ref{lem:nine-quad-binary}--\ref{lem:nine-quad-square-moment} and exclude
the top weight on the remaining regular-centre open.

The degree-three homogeneous part of the regular-centre phase is nonzero, since clearing its
denominator gives a nonzero multiple of \(yC-q^\vee(b)z^4/4\), and \(C(0,z,w)\)
contains a \(w^3\) or \(zw^2\) term. Hence degree six vanishes by the pole test.

Lemma~\ref{lem:weightmoment} puts weight five in codimension at least four in the nine
actual frequencies. The rows \((9/2,0),(5,1),(11/2,4)\) of \S\ref{sec:ninemoment} now
apply. Together with the other centres, shifts, and diagonal this proves the theorem.
\end{proof}

\subsection{A quadric span in eight effective variables}\label{sec:quadseight}

With eight essential variables the vertex-free base has dimension
six. What happens if two vertex minima exceed $B$? The rank of
the quadric on the effective span is three, four or five.
According to the rank, we use a polar estimate or bound the
height of a section defined over $K$.

\begin{theo}\label{thm:quadseight}
Suppose a geometrically integral cubic has eight effective variables, singular
codimension three, and a maximal geometric quadric singular component whose span has
vector codimension three. In every vertex rank it satisfies
\eqref{eq:dimension-growth}.
\end{theo}

Keep \eqref{eq:quadshiftmodel} with \(N=5\), so \((R,r)=(5,0),(4,1),(3,2)\). Write
\(k_0=n-8\) for the original vector vertex dimension, \(S\) now for the full preimage
of the five-space, \(A\) for the radical of its quadratic form (including \(V_0\)),
and \(T=H_K([F])\).

Use \(D_6,D_7\) when \(k_0\le1\), then induct on \(k_0\) for short vertex differences.
Hence \(k_0\ge2,\ J_0=J_{V_0}\gg B^{k_0}\) and \(T\ll B^{19/25}\). The descent of
\(H\) in \S\ref{sec:quadshift} still works.

At \(R=3\) the two independent active quadrics either meet properly or have a common
linear factor with at least one nonzero differential at a general point of that
factor, as in \S\ref{sec:quadsnine}. The squarefree binary case \(e=0\) was proved
there.

For \(e>0\) we have \(E=\operatorname{Vert}(G)\subset S\) and \(\dim E=n-3-e\). Indeed
a vertex projection to \(H/S\) must annihilate the derivatives of all the binary
outputs. A nonzero such projection forces a single square output, say \(z^2\).

Its complementary derivative of \(C(0,z,w)\) would have to be proportional to \(z^2\),
which makes \(G\) divisible by \(z^2\), contrary to squarefreeness. On \(S\) the
kernel of the \(e\) output functionals is exactly \(E\).

\begin{lemm}\label{lem:eight-quad-polar}
On the essential five-space the polar test gives the required quotient-weight bound
for the indicated rank-three and rank-four restrictions.
\end{lemm}

\begin{proof}
In this paragraph work on the essential quotient. For any nonzero direction \(v\) on
the binary normal space \(H/S\), suppose there is a \(w\) there such that the covector
\(\lambda=F^{(3)}(-,v,w)|_S\) is nonzero and \(q|_{\ker\lambda}\) has rank at least
three.

Here \(F^{(3)}\) is the symmetric polar tensor. Changing lifts inside \(H\) leaves
this covector unchanged. We claim \eqref{eq:dimension-growth} in this case. Use the
original eight quotient weights of Proposition~\ref{prop:c2}, with sum \(W_0\) and
maximum \(M_0\).

Adapt the weight basis geometrically to \(S\subset H\) by intersecting each prefix
with the flag as in \S\ref{sec:twospan}. All nonzero polarized entries still have
weight sum at most one. Let \(u\) be the weight transverse to \(H\) and \(v_1\ge v_2\)
those on \(H/S\).

Use the direction of the $v_1$-column in the test. Pairing this
column with itself gives weight $2v_1$. Otherwise adjust the
second column by the first to obtain the chosen partner of
weight $v_2$.

Adapt once more on \(S\) to \(\ker\lambda\), where the remaining column weight \(c\)
satisfies \(c+v_1+v_2\le1\). If \(j=3,4\) is the rank of the restricted quadratic,
select \(j\) columns giving a basis modulo its radical. The corresponding principal
determinant is nonzero.

Each selected weight occurs twice and each entry has the transverse weight \(u\).
Consequently
\[
                  W_0\le 1+u+j(1-u)/2+(4-j)M_0 .
\]
For \(j=4\) this gives \(W_0\le3\). For \(j=3\) it gives \(W_0-M_0\le5/2\). In either
case \(M_0>1/2\) gives \(W_0-M_0\le5/2\), and \(M_0\le1/2\) gives \(W_0\le3\).

We are thus in one of the cases treated at the end of
\S\ref{sec:twospan}. Apply either the resultant estimate
\eqref{eq:linearcone} or the argument in eight variables using
rectangular boxes, binary norms and rank one.

That argument only uses these weight bounds, geometric normality of the essential
sixfold, \(D_6\), the coefficient cutoff and \(k_0\ge2\). All its counting is in the
original minimum frame.

For \(R=5\) any nonzero \(\lambda\) suffices. Thus this test covers \(e\ge2\) and the
nonsingular single binary output at \(R=5\). In any rank a binary output which is
nonsingular on some direction of \(A\) also suffices, since for each \(v\) we can choose a partner
with pairing nonzero on that radical direction.

Then \(\ker\lambda\) maps onto \(S/A\).
\end{proof}

We use again $\lambda_0=1/1000$, $a_*=2-\lambda_0$.
The lower bound for the vertex height remains $J_0\gg B^{k_0}$.

\begin{lemm}\label{lem:eight-quad-small-images}
Suppose \(A\) descends and \(J_A\ll B^{a_*}\). One active radical direction gives the
bound. For two directions it suffices to count split factors of the nonzero derivative
pencil on the actual differences.
\end{lemm}

\begin{proof}
When \(A\) descends and \(J_A\ll B^{a_*}\), both \(r=1,2\) are sufficient. For \(r=1\) use
\eqref{eq:linearcone} on this direction, which gives \(O(B^{6+\eta}J_A+B^{n-2})\). The
same statement holds for any descended space containing the vertex in codimension one
along which \(F\) is linear. Take $\eta<\lambda_0$.

For $r=2$ there are $O(J_A B^6)\ll B^{n-2-\lambda_0}$
images modulo $A$. The equation is affine linear on each coset.
Use Lemma~\ref{lem:nearby-difference} with $C=C_1=A$ and
$\rho=\lambda_0/(2n)$. Write $U$ for the span of the integral
vectors in $A$ of width $O(B^{1-\rho})$, $j=\dim U$. For
a nonzero difference $h$ in this box, $D_hF$ vanishes on the
coset and $h$ is outside the vertex.

The nonzero derivatives form a pencil of ternary quadrics. At rank three, the
homogeneous quadric bound in the quotient by \(U\), with \eqref{eq:unequalbox}, gives
\(O(J_U B^{n-j-2+\eta})\). Two conjugate linear factors impose two linear conditions
over \(K\), with the same bound by the grid.

When the pencil determinant is nonzero, the finitely many
singular projective derivatives can be treated together by
proper intersection with $Y$. An identically singular pencil
has a common linear factor or a common binary support by the
classification in \S\ref{sec:c5}.

For clarity, choose a rank-two member \(2xy\). The determinant coefficients force the
third diagonal entry of the other member to vanish and the product of its two mixed
entries with the third direction to vanish.

If one mixed entry survives, the other diagonal coefficient opposite it vanishes,
giving a common factor. Otherwise there is binary support. The unique common factor or
the common binary support descends because the derivative pencil on the original space
is defined over \(K\).
\end{proof}

\begin{lemm}\label{lem:eight-quad-small-radical}
With two active directions in this small radical, split factors also give
\(O(B^{n-2})\) points.
\end{lemm}

\begin{proof}
Discard \(y=0\) and any common linear factor globally. Consider a remaining split
factor hyperplane \(J\) of \(D_hF\). It contains \(S\), is different from \(H\), and
the pencil on \(J\) consists of multiples of a nonzero quadratic \(b_J\) splitting
over \(K\).

Indeed the common-factor case retains that factor and a linear form. On binary support
the surviving binary normal has one dimension. In a linear lifting of \(J/U\), let
\(P\) be the restricted cubic.

The original integral solutions satisfy \(b_J\mid \kappa P\) there after
polynomial-size denominator clearing. The scalar multiplier of \(b_J\) obtained from
an integral change of lift along \(U\) has denominator dividing one fixed nonzero
coefficient of an integral \(b_J\).

The part of \(P\) quadratic along \(S/U\) is \(yq\), independent of the lift since
\(U\subset A\). Thus a normal linear factor of \(P\) must be proportional to \(y\),
and \(y^2\nmid P\). Use a factor of \(b_J\) not proportional to \(y\), if present.

For \(b_J\) proportional to \(y^2\), cancel one \(y\) if \(y\mid P\). In either case
the linear divisor has a nonzero boundary polynomial. The projection \(x\mapsto
l(b_i)x-l(x)b_i\) in \eqref{eq:divflag} saves one further width in \(J/U\), including
the zero-value boundary by the grid estimate.

The largest \(n-j-2\) widths there have product \(O(J_U B^{n-j-2})\) by comparison
with the full quotient minima. All equations and lifts have polynomial size by minors,
fixed-degree factorization and bounded-index minimum frames.

This proves the required bound~\eqref{eq:near-images} and hence the small radical alternative.
\end{proof}

\begin{lemm}\label{lem:eight-quad-hessian}
At rank three, and at rank four in the single nonsingular-output case when still
needed, the full Hessian test yields \(J_H\ll B^{26/25}\) outside the already counted
alternative.
\end{lemm}

\begin{proof}
We will need \(J_H\ll B^{26/25}\) at \(R=3\), and at \(R=4\) only for a single
nonsingular binary output when the polar test fails. In those cases we prove that the
generic Hessian on the essential ambient eight-space has rank eight unless a maximal
linear singular space already applies.

On $H$ its rank is at most six. Indeed, the tangential block of
the Hessian of $G$ is zero and only two columns remain in $H$.
Adjoining the transverse row and column increases the rank by
at most two. Therefore, by the exterior-power identity used in
\S\ref{sec:quadsnine},
\[
                         J_H^2 J_0^2\ll T^8 .
\]
Indeed the tensor of the eighth minors is a scalar polynomial times the square tensor
of the fixed annihilator of the vertex. The scalar polynomial has at least two factors
\(y\) by elementary divisors at \(H\). The product and factor norm comparisons at all
places give the displayed inequality.

Since \(J_0\gg B^2\), this gives the claimed exponent.

At \(R=3\) absorb the \(y\)-divisible terms of \(b_x\) by translating the \(x\)'s
linearly. At a generic normal parameter \(t\), \(db_a(t)\) has rank two. Let \(k_t\)
span its kernel in normal three-space.

After splitting off \(2yM\) and these two cross pairs, the last entry is the Schur
complement evaluated on \(k_t\). If it vanishes identically, its term quadratic in
\(x\) is a nonzero scalar multiple of \(dy(k_t)^2 q(x)/y\), giving \(dy(k_t)=0\).

Its terms linear in \(a,x\) now force \(b_a(k_t)=b_x(k_t)=0\). The nonzero binary map
\(\Phi\) has only finitely many projective zeros, so the kernel line is constant.
Choose its direction as the \(w\)-axis. Then \(b_a\) depends on \(y,z\) alone and
\(b_x=b_1z^2+b_2zw\).

The last Hessian entry is \(C_{ww}-q^\vee(b_2)z^2/(2y)\). Identical vanishing gives
\(C_{ww}=q^\vee(b_2)=0\) by polynomial comparison. On \(y=z=0\) the only possible
nonzero derivatives are \(q(x)\) and \(w b_2^{\mathsf t}x\). At \(b_2=0\) the singular
dimension is too large.

At \(b_2\ne0\) its isotropic dual makes the ternary quadratic on \(b_2^{\mathsf
t}x=0\) a square up to scalar. The reduced zero set gives one \(x\)-line, both \(a\)'s
and \(w\) free, a maximal linear singular component.

At \(R=4\) in the specified nonsingular-output case, the polar test handles a nonzero
restriction of the output to \(A\). Otherwise \(b_a=y l\) and the mixed \(x\)-term
after translation is \(L(x)b_0(z,w)\) with \(b_0\) nonsingular.

If \(l\) is proportional to \(y\), splitting off \(a,y\) leaves a binary Hessian with
nonsingular leading term in \(L(x)\). Otherwise choose \(z=l\), absorbing new
\(y\)-terms by translation. On the kernel of \(d(yz)\) take \(k=(y,-z,0)\) and the
\(w\)-axis.

The \(kk\) entry after the \(x\)-block has nonzero quadratic part proportional to
\(yq(x)\). If \(b_0(0,1)\ne0\), the \(ww\) entry has nonzero linear part proportional
to \(L(x)\), and the residual determinant has nonzero cubic part. Otherwise
\(b_0=a'z^2+b'zw\) with \(b'\ne0\).

The \(ww\) entry is independent of \(x\). The mixed \(kw\) entry has linear part
\(-2b'zL(x)\), one term from the original Hessian and one from subtracting the
\(x\)-block. Its square cannot cancel a multiple of the rank-four \(q(x)\). This
proves full rank here too.
\end{proof}

\begin{lemm}\label{lem:eight-quad-one-height}
For a single square output the determinant inequalities give \(J_E\ll B^{1.983}\) with
\(\dim E\ge6\).
\end{lemm}

\begin{proof}
Use \(J_A J_H^{R/2}\ll T^{R/2}J_S\) from \eqref{eq:qdet}, which only uses the
transverse tensor \(dy\,q\). All flag equalities and estimates may first be checked on
a common geometric field of definition with relative heights normalized back to \(K\).

With \(e=1\) and a nonsingular output the remaining cases have the height bound for
\(H\) just proved. The determinant on \((S/E)\times(H/S)^2\) in \eqref{eq:nodeheight}
uses only the nonsingular binary output. Applying it to the present flag gives
\(J_E\ll TJ_H\ll B^{9/5}\).

For a square output use \(w^2\) as its generator and write \(T_1=\ker(w|_H)\). The
reduced singular locus of \(G\) is \(S\), since after shifting its single tangential
coordinate, \(G\) has the form \(a w^2+c z^3\) or \(w(a w+c z^2)\), \(c\ne0\).

This follows by eliminating the \(z^2w\) term by a translation of \(z\) when the
\(z^3\) coefficient is nonzero. In particular \(S,A\) descend. Use the small radical
alternative or \(J_A\gg B^{a_*}\). At \(r=0\) the latter follows from \(A=V_0\).
Evaluation of the tangential coefficient of \(w^2\) gives
\[
                  J_E J_{T_1}^2\ll T J_S J_H^2 .
\]
In the first form the cubic restricted to \(T_1\) gives \(J_S\ll T^{1/3}J_{T_1}\).

In the second, divide by \(w\) and evaluate the remaining square on \(T_1\) to get
\(J_S^2\ll T J_H J_{T_1}\). Substitution of \eqref{eq:qdet} gives respectively
\[
 J_E J_A J_H^{R/2-2}\ll T^{5/3+R/2},\qquad
 J_E J_A^3 J_H^{3R/2-4}\ll T^{3+3R/2}.
\]
For $3\le R\le5$ the first inequality gives the exponent
\[
 (5/3+R/2)(19/25)-a_*+\max(0,2-R/2)(26/25)<1.168 .
\]
Here the upper bound for $J_H$ is used only at $R=3$. The
second gives at most $(3+15/2)(19/25)-3a_*=1.983$.
Since $\dim E=n-4\ge6$, Lemma~\ref{lem:twoshort} applies.
\end{proof}

\begin{lemm}\label{lem:eight-quad-several-heights}
With several binary outputs the relatively prime and common-root cases give \(J_E\ll
B^{\dim E/3-1/100}\) under the descent alternatives below.
\end{lemm}

\begin{proof}
For \(e=3\), or \(e=2\) with relatively prime outputs, \(S\) is the unique reduced
singular space of \(G\), so \(A\) descends. Rank five is already covered by the polar
test. For \(R=3,4\) take \(J_A\gg B^{a_*}\) after the small alternative.

At \(e=3\) the determinant of the isomorphism from \(S/E\) to binary quadrics gives
\(J_EJ_S^2\ll T^3 J_H^3\). The determinant of the binary quadratic representation has
weight three. Thus \(J_E J_A^2 J_H^{R-3}\ll T^{R+3}\), giving \(J_E\ll B^{1.322}\) and
\(\dim E=n-6\ge4\).

At \(e=2\) the nonzero binary resultant has degree four, determinant weight two in the
output basis and four in the input basis. It follows that \(J_EJ_S\ll T^2J_H^2\),
hence \(J_EJ_A J_H^{R/2-2}\ll T^{2+R/2}\).

This gives \(J_E\ll B^{1.181}\) using the \(R=3\) upper bound on \(J_H\), with \(\dim
E=n-5\ge5\).

For two outputs with a common root use \(zw,w^2\) and \(T_1=\{w=0\}\) in \(H\). The
determinant of \(S/E\to w(H/S)^*\) gives \(J_E J_{T_1}^2\ll T^2 J_H^3\). If
\(G|_{T_1}\ne0\) its nonzero cube gives \(J_S\ll T^{1/3}J_{T_1}\). Then \(S,A\)
descend by the description of the singular set of \(G\).

Off the small radical case,
\[
                  J_E J_A^2 J_H^{R-3}\ll T^{8/3+R}.
\]
In particular \(J_E\ll B^{1.069}\). All height bounds just obtained satisfy \(J_E\ll
B^{\dim E/3-1/100}\), since in particular \(1.322<4/3-1/100\). Lemma~\ref{lem:twoshort} applies.
\end{proof}

\subsubsection{}

Which parts of two conjugate flags are visible on the original lattice? Their
intersection and sum descend. The last difference count uses these spaces and the
equation on their common hyperplane.

\begin{lemm}\label{lem:eight-quad-two-spaces}
For the remaining factorization on \(H\), the two singular spaces give a height bound
for their common flag or a small radical. When neither settles the count, their
radicals lie in their intersection.
\end{lemm}

\begin{proof}
In the remaining case \(G=wQ_H\). The quadratic factor on \(H/E\) has rank four, from
the independent \(zw,w^2\) coefficients, so \(w\) is the unique linear factor and
\(T_1\) descends. On \(T_1\), \(Q_H\) is a product of two distinct linear factors.

Their hyperplanes \(S,S'\) in \(T_1\) are the two maximal singular spaces of \(G\).
Put \(D=S\cap S'\). Evaluating \(w\) and those two factors gives
\[
                        J_S J_{S'}\ll T J_H J_{T_1}.
\]
Along \(S'\) the full gradient is \(q' dy\). Rank zero contradicts singular
codimension three, rank one or two gives a maximal linear singular component, and rank
five satisfies the polar test since the two binary outputs on \(S'\) are again
independent.

Indeed \(Q_H|_{T_1}\) has two distinct factors, and rank four of \(Q_H\) supplies an
independent second tangential coefficient on each space. Equivalently the vertex of
\(G\) has codimension two on each. Thus take both ranks \(R,R'\) in \(\{3,4\}\).

If both radical heights are \(\gg B^{a_*}\), use \eqref{eq:qdet} on the two spaces
together with the preceding determinant inequalities. The result is
\[
        J_E(J_A J_{A'})^2 J_H^{R+R'-5}\ll T^{R+R'+4},
        \qquad J_E\ll B^{1.124}.
\]
This suffices as before. For individually descended spaces a smaller radical is the
small alternative. For conjugate spaces their normalized heights agree. A common
radical descends and also admits that alternative. Suppose therefore \(A,A'\) are
distinct conjugates of height \(O(B^{a_*})\).

If \(A\not\subset D\), along a vector of \(A\setminus D\) the derivative of \(G\) is
\(w(cz+c'w)\), \(c\ne0\), since the other factor of \(Q_H|_{T_1}\) is nonzero on this
vector. This is the nonsingular output on a radical direction in the polar test.
\end{proof}

\begin{lemm}\label{lem:eight-quad-radical-sum}
In this remaining case the descended sum \(C_1=A+A'\) can be taken of height
\(O(B^{a_*})\). Differences in a \(C_1\)-class have the indicated restrictions on \(T_1\).
\end{lemm}

\begin{proof}
We can now take \(A,A'\subset D\). Choose a \(K\)-linear lifting of \(H\) and write
\(F=wQ_H+yQ^*\), extending both factors of \(G\) constantly along the transverse
direction. The radicals of \(Q^*|_S,Q^*|_{S'}\) are \(A,A'\), since the transverse
derivative on \(H\) is \(Q^*|_H\).

Put \(I=A\cap A'\), \(C_1=A+A'\). Both descend, and
\(C_1=\operatorname{rad}(Q^*|_D)\): it is contained in this radical, whose dimension
is at most \(\dim A+1\) by restricting the nondegenerate form on \(S/A\) to a
hyperplane. Thus \(\dim(C_1/V_0)=6-R,\ \dim(I/V_0)=4-R\).

The intersection and sum inequality gives \(J_{C_1}J_I\ll J_AJ_{A'}\). At \(R=4\),
\(I=V_0\). At \(R=3\) use the one-direction resultant if \(J_I\ll B^{a_*}\). We may
therefore take \(J_{C_1}\ll B^{a_*}\).

The cubic is linear along \(C_1\) since both quadrics vanish there bilinearly and
\(y,w\) annihilate it. For \(u\in C_1\),
\[
              D_uF=y L_u+\alpha(u)w^2,\qquad L_u|_{T_1}=0
                               \ \Longleftrightarrow\ u\in I.
\]
Indeed \(D_uQ_H|_{T_1}=0\) because both factors vanish on \(D\). Orthogonality to
\(S+S'=T_1\) for \(Q^*\) is exactly membership in both radicals. If \(I/V_0\) is a
line, remove the zero set of its one nonzero derivative by proper intersection.

There are now no actual nonzero differences in \(I\) within an occupied \(C_1\)-class.
Taking one representative per class gives \(O(J_{C_1}B^{R+2})\).
\end{proof}

\begin{proof}[Proof of Theorem~\ref{thm:quadseight}]
Use Lemmas~\ref{lem:eight-quad-polar}--\ref{lem:eight-quad-radical-sum}.
In the last case there are $O(J_{C_1}B^{R+2})\ll
B^{n-2-\lambda_0}$ occupied cosets of $C_1$. Apply
Lemma~\ref{lem:nearby-difference} with $\rho=\lambda_0/(2n)$.
For $\alpha(u)\ne0$ take the short span in $C_1$. Since
$u\notin I$, the forms $y,w,L_u$ are independent and $D_uF$
has rank three.

As in the small radical alternative, in the quotient by the span \(U\) of the short
\(C_1\)-vectors this derivative gives a bound of \(O(J_U B^{n-\dim U-2+\eta})\) per difference.
For $\alpha(u)=0$ take the short span in
$\ker(\alpha|_{C_1})$, always at relative width $O(B^{1-\rho})$.

A nonzero difference imposes \(L_u=0\). This hyperplane contains \(U\). On \(H\) its
equation is not proportional to \(w\), as \(L_u|_{T_1}\ne0\). Thus the boundary of
\(F\) there is nonzero, and is invariant under \(U\) since \(D_vG=0\) for \(v\in U\).

Linear divisibility by \(y\) in that hyperplane, using \eqref{eq:divflag} with the
indicated quotient rank as above, gives the same count per difference.

Thus~\eqref{eq:near-images} holds for both types of difference,
which proves the last case.
\end{proof}

\begin{rema}\label{rem:quad-span-constants}
In Theorems~\ref{thm:quadshift}--\ref{thm:quadseight} the lattice comparisons use the
relative determinant factors in~\eqref{eq:qdet}--\eqref{eq:qbinary} and the
minimum-frame coefficient of Lemma~\ref{lem:shortquotient}.

The factors in the moment estimate are the bounded Betti ranks of the explicit phase
graphs in Lemmas~\ref{lem:weightmoment} and~\ref{lem:nine-quad-square-moment}.

Numerical values of these ranks and of the good-reduction thresholds have the
limitations of Remarks~\ref{rem:betti-cost} and~\ref{rem:prime-constant}.
\end{rema}

\subsection{The bound in dimension eight}\label{sec:eight-conclusion}

We now apply the classification of \S\ref{sec:eightfold} in
the original height box.

\begin{proof}[Proof of Theorem~\ref{thm:eightfold}]
If the original box has a short vertex direction, apply Lemma~\ref{lem:shortquotient}
to its line. The quotient is a geometrically integral sevenfold.
Theorem~\ref{thm:dseven} applies in its quotient coordinates.

For \(s\le7\) the vertex-free base has dimension \(s-2\le5\).
Theorem~\ref{thm:c5} counts the cone with its full original vertex.

The dense smooth locus gives \(c\ge1\). For \(s\ge8\) and no short vertex,
\(c=1\) gives nonnormality by Serre's criterion, so Proposition~\ref{prop:nonnormal}
applies. At \(c=2\) use Theorem~\ref{thm:quadricflag}. At \(c=4\) and \(c\ge5\) apply
Theorems~\ref{thm:polarfour} and~\ref{thm:polarfive}, respectively. The latter
includes the smooth case.

At \(c=3\) the maximal component has dimension five, so its span has dimension
\(5,6,7,8\) or \(9\). Table~\ref{tab:spans} covers the five possibilities. For \(j=3\)
use Lemma~\ref{lem:quadric-span-recognition} and the estimates at \(s=8,9,10\).

For \(j=4\) a five-dimensional component in a five-space is that space. Each row
counts in the original box, so no height factor for a geometric normal frame enters
the conclusion.
\end{proof}

This proves $D_8$. For $d\ge9$ a maximal singular component at
$c=3$ has dimension $d-3$ in $\PP^{d+1}$. The codimension of its
span still ranges from zero to four. The estimates summarized
in \S\ref{sec:eightfold} apply in the original coordinates when
there is no short vertex direction. In \S\ref{sec:induction}
we use $D_{d-1}$ in the quotient by a short vertex line.

\section{Induction in the dimension}\label{sec:induction}

\subsection{The quotient of a short vertex line}\label{sec:vertex-induction}

Fix $d\ge9$ and assume $D_{d-1}$ over the same number field.
We shall use its uniformity in the equation when choosing
coordinates on a quotient. The estimates of \S\ref{sec:eightfold}
apply directly in $n=d+2$ variables whenever no short vertex
direction occurs.

\subsubsection{}

How much does a quotient by one vertex direction enlarge the box?
Put \(r=n-1\) and use the volume \(V_{kr}\) and the covolume \(v_K\)
of \S\ref{sec:heights-lattices}. In terms of the balancing
constant \(\Gamma_K\) in~\eqref{eq:balance-constant}, set
\[
 E=\max\{1,2^{kr}v_K^r/V_{kr}\},\qquad
 A=E^2\sqrt n\,\Gamma_K,\qquad a_{K,n}=A^{kr}n^{k/2}.
\]

\begin{lemm}\label{lem:vertex-frame-prices}
Let \(U\subset K^n\) be a line of height \(J_U\). In suitable
\(K\)-linear coordinates on \(K^n/U\), the images of the integral
vectors of archimedean radius at most \(\Gamma_K B^{1/k}\) are
integral and have relative widths \(T_i\ge B\) satisfying
\(\prod_{i=1}^r(T_i/B)\le a_{K,n} J_U\).

If \(U\) contains a nonzero integral vector of radius at most
\(t B^{1/k}\), \(t\ge1\), each occupied fibre contains at most
\(b_{K,n}(t)B/J_U\) points, where \(b_{K,n}(t)=(t+4\Gamma_K)^k\).
\end{lemm}

\begin{proof}
The image lattice has real covolume
\(D=v_K^n/\operatorname{covol}(U\cap\OK^n)\) in the orthogonal quotient.
Choose a frame at its successive \(K\)-minima \(\lambda_i\) for the
maximum of the local Euclidean norms. The projected unit columns span,
so \(\lambda_i\le1\).

Let \(\mu_j\) be the real successive minima for the Euclidean unit ball
in this quotient. A \(K\)-space of dimension \(i-1\) has real dimension
\(k(i-1)\) after extension to \(K_{\mathbb R}\), whence
\(\lambda_i\le\mu_{k(i-1)+1}\). Applying Minkowski's second theorem
to this ball \cite[Theorem~1.3]{Henk02} gives
\[
 P_\lambda=\prod_i\lambda_i^k\le\prod_{j=1}^{kr}\mu_j
       \le 2^{kr}D/V_{kr}.
\]
At each infinite place let \(d_v\) be the modulus of the determinant
of the frame in orthonormal coordinates after dividing column \(i\)
by \(\lambda_i\). Hadamard gives \(d_v\le1\). The index of the
\(\OK\)-span of the frame in the quotient lattice is
\[
 I=\frac{v_K^r P_\lambda}{D}\prod_{v\mid\infty} d_v^{n_v}.
\]
Thus \(1\le I\le E\), \(d_v\ge E^{-1}\), and
\(P_\lambda\ge D/v_K^r\ge (n^{k/2}J_U)^{-1}\)
by Lemma~\ref{lem:covolume}.

A projected vector has local Euclidean norm at most
\(\sqrt n\,\Gamma_K B^{1/k}\). Cramer's rule bounds its \(i\)-th frame
coordinate in modulus by \(E\sqrt n\,\Gamma_K B^{1/k}/\lambda_i\).
Multiplication by \(I\) makes all coordinates integral. Take
\(T_i=A^k B/\lambda_i^k\) and multiply the widths.

Distinct points in a fibre differ by a nonzero integral vector of
height \(J_U\), hence of radius at least \(J_U^{1/k}\).
Translate by one point of the fibre. Packing in the resulting ball
of radius \(2\Gamma_K B^{1/k}\) in the real \(k\)-space gives at most
\((1+4\Gamma_K(B/J_U)^{1/k})^k\) points. Use \(J_U\le t^k B\).
\end{proof}

\begin{lemm}\label{lem:high-vertex-step}
If a nonzero integral vertex vector has relative width \(O_{K,n}(B)\), then
\(D_{d-1}\) implies the bound for \(Y\) in the original coordinates.
\end{lemm}

\begin{proof}
Let $U$ be the $K$-line spanned by the given vector and $J_U$
its Pl\"ucker height. We use the saturated lattice $U\cap\OK^n$.
The cubic descends to $K^n/U$. The resulting hypersurface has
dimension $d-1$ and is geometrically integral, since its pullback
is geometrically integral. Its vertex is $V/U$, so the effective
cubic is unchanged.

Fix $t$ as in Lemma~\ref{lem:vertex-frame-prices}. In the
coordinates of that lemma apply~\eqref{eq:exact-box} with $T_0=B$
to the nonzero quotient vectors, using $D_{d-1}$ and summing
over multiples as in Lemma~\ref{lem:shortquotient}. The product
of the width ratios is at most $a_{K,n}J_U$. Thus there are
$O_{K,n}(B^{d-1}J_U)$ possible images, including zero. Each
image has at most $b_{K,n}(t)B/J_U$ lifts in the box. Multiplying
these bounds gives
\[
 N_K(Y,B)\ll_{K,n} B^{d-1}J_U\,\frac{B}{J_U}=B^d .
\]
In particular the height of the chosen line cancels.
\end{proof}

\subsubsection{}

If there is no short vertex direction, we compute $c$ and,
when $c=3$, $j$ on the original geometric cubic. The estimates
in Table~\ref{tab:spans} allow a vertex of arbitrary dimension.

\begin{prop}\label{prop:high-induction-step}
For geometrically integral cubic hypersurfaces and $d\ge9$,
the estimate $D_{d-1}$ implies $D_d$.
\end{prop}

\begin{proof}
Use Lemma~\ref{lem:high-vertex-step} at any occurrence of a short vertex. In the other
case put \(s=n-\dim V\). For \(s\le7\) the base has dimension at most
five, so Theorem~\ref{thm:c5} counts the original box.

With \(s\ge8\), Proposition~\ref{prop:nonnormal} covers \(c=1\), and
Theorems~\ref{thm:quadricflag}, \ref{thm:polarfour} and~\ref{thm:polarfive} cover
\(c=2,4,\ge5\), respectively.

For \(c=3\) the dimension of the component is \(d-3\), so \(0\le j\le4\) as before.
Use the five rows of Table~\ref{tab:spans}. In its quadric row the alternatives
\(s=8,9,\ge10\) cover all effective ranks left, by
Lemma~\ref{lem:quadric-span-recognition}.

The prime and lattice estimates in those rows use the original \(n\) coordinates. Any
internal quotient by a short vertex has smaller dimension, so the same induction
hypothesis applies.
\end{proof}

\begin{rema}\label{rem:induction-coefficients}
Write $C_e$ for the hypersurface coefficient in dimension $e=d-1$,
and $R_d$ for the largest of the finitely many coefficients in
the cases without a short vertex. Fix the threshold $t$ before
choosing the vertex line. By the cone count following
Lemma~\ref{lem:section-frame} and~\eqref{eq:exact-box}, the
number of quotient vectors is at most $c_{K,n}(1+C_e)B^e a_{K,n}J_U$.
Thus one may take
\[
 C_d=\max\{R_d,\ c_{K,n}(1+C_e)a_{K,n}b_{K,n}(t)\}.
\]
No parameter in this recursion depends on the equation.
The geometric and arithmetic constants in $R_d$ include those
of Remarks~\ref{rem:high-input-constants} and~\ref{rem:quad-span-constants}.
\end{rema}

\part{Quartic hypersurfaces and the other degrees}\label{part:quartics}

\section{Quartics of dimension at most five}\label{sec:quartic-low}

We return to the relative height of \S\ref{sec:heights-lattices}.
For a quartic surface the auxiliary equation has degree
$O(B^{3/4})$. If we count $O(B)$ points on each conic, we obtain
$O(B^{7/4})$ points away from the lines. For the successive
hyperplane sections used below we need a smaller exponent.
We shall obtain $17/10$ by comparing the height of a conic
with that of its plane.

\subsection{The plane of a conic}

\begin{lemm}\label{lem:quartic-conic-plane}
Let $C$ be a smooth conic in $\PP^3_K$ with plane $\Pi$ and Chow
form $\Psi_C$ as in \S\ref{sec:conics}. Then
\[
                       J_\Pi^4\ll_K H_K([\Psi_C])^3 .
\]
On any geometrically integral quartic surface the number of such
$K$-conics of Chow height at most $R$ is $O_K(R^{9/4})$.
\end{lemm}
\begin{proof}
Write $\Pi=\{y=0\}$ and lift the equation of the conic to a
quadratic form $Q$ in four variables. On the line spanned by $v,w$
we may normalize the Chow form by
\[
                  \Psi_C(v\wedge w)=Q(y(v)w-y(w)v).
\]
Let $M_i$ be the symmetric matrix of the right-hand side in $w$
at $v=e_i$. The joint height of the four matrices is
$O_K(H_K([\Psi_C]))$, since their entries are fixed linear
combinations of Chow coordinates. For a basis matrix $Z$ of the
plane, $Z^{\mathsf t}M_i Z$ represents $y_i^2 Q|_\Pi$ in that
basis. Since $Q|_\Pi$ is nondegenerate, the four determinants
form a nonzero scalar multiple of $(y_1^6,\ldots,y_4^6)$.
Their joint height is therefore $H_K([y])^6$. By Cauchy--Binet
each determinant is quadratic in the maximal minors of $Z$ and
cubic in the entries of $M_i$. We obtain
\[
                 J_\Pi^6\ll J_\Pi^2 H_K([\Psi_C])^3 .
\]
This proves the first assertion. If $H_K([\Psi_C])\le R$, then
$J_\Pi\ll R^{3/4}$. Each such plane cuts out a reducible quartic
and contains at most two distinct conic components. Applying
Lemma~\ref{lem:bad-three-columns} with $D\ll R^{3/4}$ gives
$O_K(R^{9/4})$ possibilities.
\end{proof}

\begin{lemm}\label{lem:quartic-surface-selection}
Let $T\ge2$ and let $\mathcal S$ be a set of $K$-points of height
at most $T$ on a geometrically integral quartic surface in
$\PP^3_K$. Suppose that each $K$-line on the surface contains
at most $L^2$ points of $\mathcal S$, where $L>0$. Then
\[
                    \#\mathcal S\ll_K T^{17/10}+LT .
\]
\end{lemm}
\begin{proof}
By~\eqref{eq:ps-raw} the points lie on a proper intersection
of total degree $u\ll T^{3/4}$. Intersections of distinct
conjugate components account for $O(u^2)$ points. For the
geometrically integral components of degree at least three
we separate the degrees at $\log(3T)$. By~\eqref{eq:bck-curve}
their contribution is
$O((u^2+uT^{2/3})\log^{13}(3T))$.

Let $H_i$ be the Chow heights of the distinct smooth $K$-conics
among the components. There are at most $u$ of them. In the range
$R\le H_i<2R$, Lemma~\ref{lem:quartic-conic-plane} gives
\[
 \sum_{R\le H_i<2R} H_i^{-1/4}
   \ll R^{-1/4}\min\{R^{9/4},u\}.
\]
Splitting the dyadic sum at $R=u^{4/9}$ gives
$\sum_i H_i^{-1/4}\ll u^{8/9}$. Hence by Proposition~\ref{prop:conics}
the conics contribute
\[
 \ll_\eta T^\eta(u+Tu^{8/9})\ll_\eta T^{5/3+\eta}.
\]
We may take $\eta=1/100$.

Finally, on each of the $O(u)$ lines we use the smaller of $L^2$
and the bound of Corollary~\ref{cor:line}. Splitting at height
$(T/L)^2$ and applying Lemma~\ref{lem:linear-divisors} gives
$O(u+LT)$ in all. When $L>T$ the bound for the sum of reciprocal
heights alone suffices.
\end{proof}

\subsection{Three successive restrictions}

Consider a geometrically integral quartic hypersurface of
dimension $m$ in $\PP^{m+1}_K$. Let $\mathcal S$ be a set of
$K$-points of height at most $T$, where $T\ge2$. Suppose that
each contained $K$-line, plane or three-space contains at most
$L^2$, $P^2$ or $A^2$ points of $\mathcal S$, respectively,
with $L,P,A>0$. These bounds on the number of selected points
are preserved under passage to the coordinates of a linear
section, even though their heights may change.

\begin{prop}\label{prop:quartic-selected}
For $2\le m\le5$ one has
\[
         \#\mathcal S\ll_{K,m} T^u+LT^v+PT^w+AT^z ,
\]
where the exponents are given in the following table. A blank
entry means that the corresponding term is omitted.
\[
\begin{array}{c|rrrr}
 m&u&v&w&z\\ \hline
 2&17/10&1&&\\
 3&57/20&35/16&3/2&\\
 4&197/50&33/10&66/25&2\\
 5&5&35/8&56/15&28/9
\end{array}
\]
\end{prop}
\begin{proof}
The first row follows from Lemma~\ref{lem:quartic-surface-selection}.
Suppose $3\le m\le5$ and put $r=m+1$. Through each selected
point choose a hyperplane of height $\ll T^{1/r}$. For the
geometrically integral sections, summation replaces each exponent
$p$ in the preceding row by
\[
                        f_r(p)=p+\frac{r+1-p/r}{r}
\]
by Lemma~\ref{lem:section-frame} and~\eqref{eq:hyper-moment}.
Here $0<p<r$ in each application.

There are $O(T^{3/r})$ other sections by
Lemma~\ref{lem:bad-three-columns}. First count the linear divisors
of the original hypersurface of height at most $T$. For $m=3,4$
their contributions are respectively
\[
               O(T^{5/2}+PT^{3/2}),\qquad O(T^{7/2}+AT^2)
\]
by~\eqref{eq:linear-cap}, with $W^4=P^2$ or $A^2$. In dimension
five use simply $O(T^5)$ by Lemma~\ref{lem:linear-divisors}.
Each remaining linear component defined over $K$ contributes $O(T^{m-1})$.
Use the same bound for intersections of conjugates, the cubic
bound for cubic components and Proposition~\ref{prop:quadric}
with $\varepsilon=1/10$ for quadrics. The resulting exponent
$m-1+1/10+3/r$ is $57/20$ for $m=3$ and is smaller than the
corresponding entry in the column headed $u$ for $m=4,5$. Finally
$f_4(17/10)<57/20$, $f_5(57/20)<197/50$ and
$f_6(197/50)<5$. Applying $f_r$ to the other columns gives
the stated bounds.
\end{proof}

\begin{theo}\label{thm:quartic-five}
For every integral quartic $X$ of dimension $d\le5$ in $\PP^N_K$,
\[
                         N_K(X,B)\ll_{K,N}B^d .
\]
\end{theo}
\begin{proof}
By Theorem~\ref{thm:bounded-projection} and Lemma~\ref{lem:conjugates}
we may assume that $X$ is a geometrically integral hypersurface.
Corollary~\ref{cor:remaining-cubics} treats curves. For surfaces
apply Lemma~\ref{lem:capped-surface} with $b=4$ and
$W\asymp B^{1/2}$, using Corollary~\ref{cor:line} on each line.
Assume henceforth that $3\le d\le5$.

We first remove the points on planes and three-spaces of small
height. For fixed vector dimension $i$, the number of contained
$K$-linear spaces of height at most $D$ is $O(D^{d+1/25})$.
Indeed take their minimum columns
as projective points. By~\eqref{eq:bck-high} there are
$O(R^{d+1/50})$ possibilities for a column of relative width $R$.
The widths have product $O(D)$, so the number of dyadic ranges
is $O(D^{1/50})$. The projective columns determine the space.
By Lemma~\ref{lem:section-frame}, summing over these spaces gives
\[
    \sum_{J_U\le D} N_K(\PP(U),B)
        \ll B^{i-1}D^{d+1/25}+B^iD^{d-1+1/25}.
\]
In dimension four count planes up to height $B^{8/25}$. In
dimension five count planes and three-spaces up to $B^{12/25}$
and $B^{6/25}$ respectively. In each case the contribution is $O(B^d)$.
For the remaining points we may take
\[
\begin{array}{c|cc}
 d & P & A\\ \hline
 3 & cB^{3/2} &\\
 4 & cB^{67/50} & cB^2\\
 5 & cB^{63/50} & cB^{47/25}.
\end{array}
\]
Here $c$ depends only on $K$ and the dimension. The entries
without a height restriction follow from the grid bound. In
dimension five the terms involving $P$ and $A$ in
Proposition~\ref{prop:quartic-selected} have respective exponents
\[
 \frac{56}{15}+\frac{63}{50}=\frac{749}{150},\qquad
 \frac{28}{9}+\frac{47}{25}=\frac{1123}{225}.
\]
Both are strictly less than five.

Fix $0<t\le1$. After removing the points on lines of height
at most $tB^{(d-2)/(d-1)}$, Corollary~\ref{cor:line} allows us to
take $L\ll_t B^{d/(2(d-1))}$. In dimensions three, four and five
the line terms have respective exponents $47/16$, $33/10+2/3$
and $35/8+5/8=5$. Thus for each fixed $t$ the remaining points
number $O_t(B^d)$. Lemma~\ref{lem:short-line-induction} now gives
the result.
\end{proof}

\section{Lines and conics on a general quartic section}\label{sec:quartic-geometry}

For $n=d+2\ge8$ we shall cut the quartic by projective
three-spaces. Can the lines on a general surface section cover
it? Can a smooth conic on the section pass through two general
points? The first question leads to a plane curve in a tangent
hyperplane. For the second we transform the conic into a line
on a quintic. This explains the simultaneous treatment of
degrees four and five below.

Throughout this section we work over an algebraically closed
field of characteristic zero and write $V$ for the vector space
of dimension $n$.

\subsection{Restrictions to a family of hyperplanes}

Let $(H_i)$ be a family of hyperplanes in $V$ parametrized by
an irreducible variety. We say that the normals span if their
image in $\PP(V^*)$ is contained in no hyperplane. In this case
a general normal avoids any prescribed proper linear subspace
of $V^*$. Its image in any fixed nonzero quotient has the same
property.

\begin{lemm}\label{lem:quartic-normal-family}
Let $A_i\subset V^*$ be an irreducible family of two-dimensional
spaces spanning $V^*$, with zero common intersection. If $G$ is
a nonzero form of degree $b$ and $n\ge b+3$, then $G$ does not
vanish identically on a general $A_i^\perp$.
\end{lemm}
\begin{proof}
We argue by induction on $b$. For $b=1$ the assertion follows
from the hypothesis on the common intersection. Suppose $b\ge2$.
At most one two-space $P$ meets a general $A_i$ nontrivially.
Indeed, if both $P$ and $Q$ do so, a general $A_i$
is not contained in $P+Q$ since $n\ge5$. Its intersections with
$P,Q$ must then be the same line. If $P\ne Q$ this line is fixed,
a contradiction. Take $P=0$ if there is no such space.

For any $h\notin P$ the images of the general $A_i$ modulo
the line spanned by $h$ are still two-spaces
spanning the quotient, with zero common intersection. A common
nonzero class would give an exceptional two-space containing $h$.
Suppose now that $G$ vanishes on the general $A_i^\perp$. Fix
one such $A$ different from $P$. Choose $h\in A\setminus P$ so
that $G|_{\ker h}\ne0$, avoiding the finitely many linear factors
of $G$. For $a\in A$ independent of $h$ we have
\[
                    G|_{\ker h}=(a|_{\ker h})G_1 .
\]
Since $A\cap A_i=0$ for general $i$, the first factor does not
vanish identically on $A_i^\perp\cap\ker h$. Thus $G_1$ vanishes
there. Apply induction on $\ker h$ to the restricted normals.
\end{proof}

\begin{lemm}\label{lem:quartic-gluing}
Suppose the normals of $H_i$ span and $n\ge4$. Let $P_i$ be
forms of degree $e$ on $H_i$ varying algebraically on a dense open
of the parameter variety. If $P_i=P_j$ on $H_i\cap H_j$ for a
general pair, there is a form $P$ of degree $e$ on $V$ restricting
to $P_i$ for general $i$.
\end{lemm}
\begin{proof}
Constants agree by evaluation at zero. In positive degree fix
a general $H_o=\ker h_o$ and extend $P_o$ to $V$. On $H_i$
write $P_i-P_o=h_o Q_i$. The quotients vary algebraically after
shrinking the parameter open, by division in a fixed chart.
Three general normals are independent, so $h_o$ cancels on
$H_i\cap H_j$. Apply induction to the $Q_i$ and take $P=P_o+h_oQ$.
\end{proof}

\begin{prop}\label{prop:quartic-spanning-sections}
If $G$ is irreducible of degree four or five, $n\ge8$, and the
normals of $H_i$ span, then $G|_{H_i}$ is irreducible for general $i$.
\end{prop}
\begin{proof}
First, an irreducible form of degree $b\ge2$ in dimension
$n\ge b+3$ cannot have a linear factor on the general $H_i$.
Otherwise, after passing to an irreducible parameter variety
dominating the original one, choose such a factor. The two
equations of the resulting subspace of codimension two span
a space $A_i$ containing the normal of $H_i$. The intersection
of the $A_i$ is
zero. Indeed a common $a\ne0$ would make the restriction of
$G$ to $\ker a$ divisible by the restrictions of the general
normals. The restriction is nonzero and has only finitely many
linear factors. This contradicts spanning. Now apply
Lemma~\ref{lem:quartic-normal-family}.

If the general section splits, the degrees of its two irreducible
factors must therefore be $2,2$ or $2,3$. Again take an irreducible
family of factorizations and write $G|_{H_i}=P_iR_i$. On
$H_i\cap H_j$ for general $i,j$ both factors stay irreducible,
by the first assertion applied on the fixed $H_i$ to degrees
two and three. Nonproportional factors of the same degree remain
nonproportional. Indeed if they become proportional for general
$j$, compare the scalars on $H_i\cap H_j\cap H_l$ for general
$j,l$. A fixed nonzero form stays nonzero upon general restriction,
by finiteness of its linear factors. Thus the scalars agree, and
the two original forms are proportional.

Fix a general index $o$. By unique factorization normalize the
two factors on $H_i$ to agree with those on $H_o$ along their
intersection. These choices may be made on a dominant parameter
variety and a dense open there. On a general triple intersection
the restrictions of the reference factors remain nonzero, and
distinct up to scalar if they were so originally. Hence on
$H_i\cap H_j$ the matching is forced when the factors are
nonproportional, and the reference intersection fixes both
scalars to be one. In the proportional case the same normalization
works for either matching. By Lemma~\ref{lem:quartic-gluing}
the two factors extend to forms on $V$. Their product agrees
with $G$ on infinitely many distinct hyperplanes and hence
everywhere. This contradicts the irreducibility of $G$.
\end{proof}

\subsection{A plane through a tangent point}

\begin{lemm}\label{lem:quartic-tangent}
Suppose $G$ is irreducible, of degree $e=4$ or $5$, with zero
vector vertex and $n\ge8$. For a general smooth point $y$ of
$V(G)$ the section by its tangent hyperplane $H_y$ is integral
and $y$ is not a vertex of this section. A general plane in
$H_y$ through $y$ cuts an integral curve.
\end{lemm}
\begin{proof}
Write $l_y(v)=D_vG(y)$. The normals span, since otherwise a
nonzero direction $v$ would satisfy $D_vG=0$ on $V(G)$, hence
identically by degree. Proposition~\ref{prop:quartic-spanning-sections}
applies.

Suppose that $y$ is a vertex of its tangent section for general
$y$. For fixed $u,v$, the polynomial in $z$
\[
             (D_zG)\bigl(l_z(u)v-l_z(v)u\bigr)
\]
then vanishes on $V(G)$ and is divisible by $G(z)$. Choose one
such $y$ with $l_y(u)\ne0$ and take $v\in H_y$ with $G(v)\ne0$.
Vertex invariance gives $G(y+tv)=t^eG(v)$ and
$l_{y+tv}(v)=e t^{e-1}G(v)$. Modulo $t^2$ the displayed polynomial
at $y+tv$ has linear coefficient $l_y(u)^{e-1} e G(v)$, since
$D_yG(v)=0$. This contradicts divisibility by $t^e$.

Finally, projection of the tangent section from $y$ is generically
finite. Indeed, at a general smooth point $z$ of the section we
have $D_y(G|_{H_y})(z)\ne0$, so the line through $y$ and $z$
is not contained in the section. This condition persists after
a general hyperplane cut through $y$, since the cut meets the
same dense open set. We apply Bertini successively down to a
plane curve. At each step the linear system is free away from
$y$ and its image has dimension at least two. Thus the general
member is irreducible and generically reduced. Being a hypersurface,
it has no embedded components.
\end{proof}

Consequently, for a general marked point $y$, the section by a
general three-space through $y$ contains no line through $y$.
Such a line would lie in the tangent plane of the section and
would be a component of the integral plane curve just obtained.
We may even prescribe one further point outside $H_y$ by
adjoining it to the plane of Lemma~\ref{lem:quartic-tangent}.

\subsection{A quadratic transformation at a smooth point}

Let $F$ be an irreducible quartic with zero vector vertex.
Fix a smooth zero $x$, a linear form $a$ with $a(x)=1$, and write
\[
       F(z+t x)=F(z)+t c(z)+t^2 q(z)+t^3 l(z),\qquad
       l(z)=D_zF(x),\qquad P=q-3al .
\]
Both $P$ and $l$ are invariant under translation by $x$.

\begin{lemm}\label{lem:quartic-transform}
Suppose $P|_{\ker l}\ne0$. The forms
\[
 \Phi(z)=l(z)z+P(z)x,\quad \Psi(z)=l(z)z-P(z)x,\quad
 G=l F-Pc+3aP^2
\]
give inverse projective maps between the opens $l\ne0$ of
$V(F)$ and $V(G)$. The quintic $G$ is irreducible with zero
vector vertex.
\end{lemm}
\begin{proof}
Expansion gives
\[
 \Phi\circ\Psi=\Psi\circ\Phi=l^3\operatorname{id},\qquad
 F(\Psi)=l^3G,\qquad G(\Phi)=l^6F .
\]
On $\ker l$ one has $G(z+t x)=G(z)+tP(z)^2$, so $l$ does not
divide $G$. In a nontrivial factorization of $G$, one factor
after substitution of $\Phi$ must divide $l^6$ by primality of
$F$. Substituting $\Psi$ back shows that the original factor
is a power of $l$ up to a scalar, a contradiction.

If $u$ is a vertex vector of $G$, compare the coefficients of
$s^3,s^2$ in $G(z+t u+s x)$. These are the values of $l^2$ and
$3al^2-2lP$ at $z+t u$. Thus $l(u)=0$ and
$2(P(z+t u)-P(z))=3t a(u)l(z)$. In the formula for $\Psi$ this
gives translation by $t l(z)(u-3a(u)x/2)$. Since $F(\Psi)=l^3G$,
the inverse map on $l\ne0$ and polynomial continuation give
$2u-3a(u)x$ in the vertex of $F$. Applying $a$ shows first
$a(u)=0$ and then $u=0$.
\end{proof}

\begin{prop}\label{prop:quartic-general-section}
Let $F$ be an irreducible quartic with zero vector vertex and
$n\ge8$. On a general projective three-space the surface cut
out by $F$ contains only finitely many lines, and its smooth
conics form a family of dimension at most one. The excluded
three-spaces lie in a proper closed subset of the Grassmannian
of uniformly bounded degree.
\end{prop}
\begin{proof}
The incidence of a smooth point and a three-space through it
is irreducible. A general section is integral by Bertini and the
line assertion follows from Lemma~\ref{lem:quartic-tangent},
since a positive-dimensional family of lines would sweep the
surface.

Consider next a pair $x,y$ on an integral section, with $x$
smooth on the hypersurface and $l(y)\ne0$. Suppose a smooth conic
on the section contains both points. On its plane write $F=AB$,
where $A$ defines the conic and $B$ is quadratic. This restriction
is nonzero since the surface section is integral. The identity
$l(y)=B(x)D_yA(x)$ shows why we prescribe a second point outside
the tangent hyperplane. It ensures that $B(x)\ne0$, so the
residual conic misses the centre of the transformation. If $v$
is tangent to the conic at $x$ and independent of $x$, then
$q(v)=A(v)B(x)\ne0$. Thus $P|_{\ker l}\ne0$.

On $A(z)=0$ we have $l(z)=B(x)D_xA(z)$ and
$q(z)=D_xA(z)D_xB(z)$. Hence $\Phi$ agrees projectively there,
away from $l=0$, with the linear map
\[
               z\longmapsto z+
                 \bigl(D_xB(z)/B(x)-3a(z)\bigr)x .
\]
On the vector space of the plane this linear map has kernel
spanned by $x$. The conic therefore maps densely to a line on
the quintic, in the same three-space and through $\Phi(y)$.

For general $x$ with $P|_{\ker l}\ne0$ choose a general $z$ on
the quintic with $l(z)D_xG(z)\ne0$. This is possible by
Lemma~\ref{lem:quartic-transform}. Take $y=\Psi(z)$. A general
three-space through $x,y$ is a general one through $x,z$.
The last assertion following Lemma~\ref{lem:quartic-tangent}
excludes a quintic line through $z$ in that space. As $y$ varies
over a dense open, this excludes a conic through the general
pair. If $P|_{\ker l}=0$ at the general centre, the preceding
tangent-direction calculation already excludes such a conic.

The incidence variety of distinct pairs of points of the quartic
and three-spaces containing them is a Grassmann bundle over the
space of pairs, hence irreducible. Its general fibre over the
Grassmannian consists of the distinct pairs on an integral
surface section. Thus on a general section a general pair lies
on no common smooth conic. If the conics formed a family of
dimension at least two, a general point of the surface would
lie on infinitely many of them. Their union would be dense,
so the constructible incidence of pairs on a common conic
would contain a general pair. This is a contradiction.

Finally one can parametrize the conics by a plane and a quadratic
form on it up to scalar. Smoothness is open and containment is
divisibility of the restricted quartic by that quadratic form.
In finitely many charts these conditions and the line incidence
have fixed degrees. Stratify by fibre dimension in the universal
family before specializing $F$. As in
Remark~\ref{rem:incidence-degrees}, the closures of the exceptional
sets then have bounded degree. The pullback to full-rank frames
has codimension at least one and the same uniformity.
\end{proof}

\begin{coro}\label{cor:quartic-chow}
On a geometrically integral section outside this exceptional set
there are $O_{K,n}(R^{1/2})$ smooth $K$-conics of Chow height at
most $R$, in any linear coordinates of the three-space.
\end{coro}
\begin{proof}
Take the closure of the smooth conic parameters in the Chow
coordinates of \S\ref{sec:conics}. Its degree is bounded by the
same constructible description and the explicit formula in
Lemma~\ref{lem:quartic-conic-plane}. These parameters determine
the conics. Every curve component sweeps the surface, since
infinitely many distinct curves cannot lie in a proper closed
subset of an integral surface.

We claim that every such parameter curve has degree at least
four. A general test line meets the surface in four distinct
points, all in the open set swept out by the smooth conics of
the family. No two of the points lie on the same conic of this
family. Indeed the map sending a pair of distinct points to
their line is dominant and generically finite, whereas pairs on
a common conic form a set of dimension at most three. Hence the
Chow hyperplane associated with the test line cuts the parameter
curve in at least four distinct points. The intersection is
proper since the test line may be chosen to miss a fixed conic
of the family.

Apply Corollary~\ref{cor:remaining-cubics} to the components
defined over $K$ and use conjugate intersections for the others.
The degree bounds hold in any linear coordinates of the
three-space, which proves the asserted uniformity.
\end{proof}

\section{The quartic estimate in higher dimension}\label{sec:quartic-high}

Let $Y=V(F)\subset\PP^{d+1}_K$ be a geometrically integral
quartic hypersurface with $d\ge6$. We use three height bounds.
The first is for lines on $Y$, the second for hyperplanes
through a point, and the third for three-spaces cutting out
integral surfaces. Write $n=d+2$, $r=n-1$ and put
\begin{equation}\label{eq:quartic-scales}
 \alpha=1-\frac1r,\qquad \tau=\frac1r-\frac3{r^3},\qquad
 q=1-\frac3r+\frac3{r^3}.
\end{equation}
After counting the points on lines of height $\ll B^\alpha$
and those on hyperplanes of height at most $B^\tau$, we shall
find through each remaining point a three-space of height
$\ll B^q$. The term $3/r^3$ in $q$ allows us to choose the
three-space so that its section is geometrically integral.

\subsection{The choice of a section}

\begin{lemm}\label{lem:quartic-short-lines}
Let $Y=V(F)$ be a geometrically integral quartic hypersurface
with zero vector vertex. For each fixed $c\ge1$ the points of
height at most $B$ on $K$-lines in $Y$ of height at most
$cB^\alpha$ number $O_{K,n,c}(B^d)$.
\end{lemm}
\begin{proof}
Put $D\le cB^\alpha$ and $X=c_0\sqrt D$, where $c_0$ is a
sufficiently large constant. Each line of height at most $D$
has independent generating points $x,y$ with
$H_K(x)\le X$ and $H_K(y)\le X^2/H_K(x)$, by the two minima.
First count all points on linear divisors of height at most
$c_0^2cB$ by Lemma~\ref{lem:linear-divisors}. We consider lines
not contained in any of these divisors.

For fixed $x$ the whole line lies on the proper intersection
$F=D_xF=0$. Every nonlinear component of this intersection has
$O(R^{d-1+9/50})$ points up to height $R$, by projection,
Proposition~\ref{prop:quadric} and
\eqref{eq:bck-high}--\eqref{eq:bck-cubic}, since
$2/\sqrt3-1<9/50$. A component not defined over $K$ contributes
$O(R^{d-1})$ by conjugate intersection. A linear component
containing the line has height greater than $X^2$, if defined
over $K$, and also contributes $O(R^{d-1})$ for $R\le X^2$ by
Lemma~\ref{lem:section-frame}.

Put $p=d-1+9/50$ and $p'=d+1/100$. Use~\eqref{eq:bck-high}
for the first point. If $\mathcal L_D$ denotes the set of lines still under
consideration, then
\[
   \#\mathcal L_D\ll X^{2p}\sum_{\substack{x\in Y(K)\\ H_K(x)\le X}}
               H_K(x)^{-p}
          \ll X^{p+p'}\ll D^{d-81/200},
\]
since $p'>p$. Sum the estimate of Corollary~\ref{cor:line}
over dyadic intervals up to $D=cB^\alpha$. We obtain
$O(D^{d-81/200}+B^2D^{d-1-81/200})$. The first term is
$O(B^d)$ since $\alpha<1$. For the second we have
\[
       d-2-\alpha(d-1-81/200)=\frac{81d-400}{200(d+1)}>0 .
\]
\end{proof}

\begin{lemm}\label{lem:quartic-cover}
Under the hypotheses of Lemma~\ref{lem:quartic-short-lines} we
may remove $O(B^d)$ points from $Y(K)_{\le B}$ so that each
remaining point lies on a geometrically integral quartic surface
cut out by a three-space of height $\ll B^q$. Every line on $Y$
contains $O(B^{2-\alpha})$ of the remaining points.
\end{lemm}
\begin{proof}
The singular points lie on a proper polar intersection and
contribute $O(B^d)$. Consider next the points lying on a
hyperplane of height at most $B^\tau$. For geometrically
integral sections we use~\eqref{eq:bck-high} with exponent
$p=d-1+\xi$. Since $\tau(r+2/r)<1$, we may choose
$0<\xi<1-\tau(r+2/r)$. By~\eqref{eq:hyper-moment} the sum is
\[
               \ll B^{p+\tau(r+1-p/r)}\ll B^d.
\]
By Lemma~\ref{lem:bad-three-columns} there are $O(B^{3\tau})$
other sections. Count the linear divisors of height at most $B$
only once. The linear components of greater height, intersections
of conjugate components and nonlinear components together
contribute $O(B^{d-1+1/5})$ per section. This suffices since
$3\tau\le1/2$.

For a remaining point with representative $x$ take a minimum
frame $z_0,\ldots,z_{r-1}$ of its annihilator, of ordered widths
$M_i$. Then $M_0>B^\tau$ and $\prod M_i\ll B$. Set $m=n-4$.
The first $m+1$ normals cut out a plane $\Pi$ through $x$.
If $\Pi\subset Y$, the first $m+2$ cut out a line of height
$\ll B^{(m+2)/r}=B^\alpha$. Count such points, and all points
on lines up to this bound, by Lemma~\ref{lem:quartic-short-lines}.
Corollary~\ref{cor:line} gives the last assertion.

Suppose $\Pi\not\subset Y$. Choose a vector $y$ in the plane
with $F(y)\ne0$. Why does a general plane spanned by $x,y,Z$
cut out a geometrically integral curve? Translation in $Z$ shows
that $F(Z+sx+ty)$ is irreducible in the polynomial ring in
$Z,s,t$. By primitivity it is irreducible over the function
field in $Z$. Its homogenization has degree four since $F(y)\ne0$.
The generic plane curve has a smooth rational point at $x$,
since a general $Z$ lies outside the tangent hyperplane at $x$.
The curve is therefore geometrically integral. Indeed, distinct
conjugate components would all pass through this rational point
and make it singular.

Complete the normals to a linear coordinate system and write
$t_i=z_i(Z)$. A nonzero polynomial of bounded degree tests this
choice of $Z$, as in Lemma~\ref{lem:bad-three-columns}. Multiply
it by $t_0$ and use the grid lemma to choose all coordinates
$t_i$ bounded integers with $t_0\ne0$. The independent rows
\[
                    t_0z_i-t_i z_0,\qquad 1\le i\le m ,
\]
cut out a three-space containing $x,y,Z$. Its section is
geometrically integral since the further plane restriction is.
Its height is
\[
         \ll\prod_{i=1}^m M_i
             \ll B^{(m+1)/r-\tau}=B^q .
\]
\end{proof}

\subsection{Two sums over frames}

We need two estimates for the three-spaces just constructed.
The first takes account of the coefficient height of the section.
The second uses the codimension of the exceptional family in
Proposition~\ref{prop:quartic-general-section}.

For a four-dimensional subspace $U\subset K^n$ put $J=L_1(U)$.
Choose a minimum frame and shear the last three columns by the
first as in Lemma~\ref{lem:all-shears}. Among the resulting frames
choose one for which the coefficient height $h_U$ of the restriction
of $F$ is maximal. Set $h_U=1$ if the restriction vanishes.
Each shear changes the column bounds by at most a fixed factor,
so Lemma~\ref{lem:section-frame} applies in the chosen coordinates.

\begin{lemm}\label{lem:quartic-frame-moments}
Let $1\le R\ll B$. If $H_K([F])\le B$, then for $0<\theta\le1/8$,
$p>0$ and $p+4\theta\le4$,
\begin{equation}\label{eq:quartic-height-moment}
 \sum_{J_U\le R}(B/J)^p h_U^{-\theta}
        \ll_\eta B^{p+\eta}R^{n-(p+4\theta)/4}.
\end{equation}
If the frames of the spaces in a collection $\mathcal E$ all lie
in a constructible set of bounded complexity and codimension at
least $c$, where $c=0$ or $1$, then for $0<p<4-c$,
\begin{equation}\label{eq:quartic-exceptional-moment}
 \sum_{\substack{U\in\mathcal E\\J_U\le R}} J^{-p}
                  \ll R^{n-(p+c)/4}.
\end{equation}
\end{lemm}
\begin{proof}
We give the changes in the proof of Lemma~\ref{lem:negative-moment}
for degree four. Fix dyadic minimum widths $J=L_1\le L_2\le L_3\le L_4$,
$E=\prod L_i$. After dividing by the $\gg E/J^4$ shears
we claim the bound
\[
 \sum h_U^{-\theta}
 \ll_\eta B^\eta E^{n-1}J^4
 \bigl((H_K([F])J^4)^{-\theta}+J^{-9/16}+J^{-1}\bigr).
\]
The proportion of first columns $x$ with $F(x)=0$ is $O(J^{-1})$.
Otherwise, on a balanced integral model, the content ideal $I$
of the restricted form divides $(F(x))$. There are $O_\eta(B^\eta)$
possible ideals. If $\Nm I\le J$, the proportion of choices
of the other three columns is
$O_\eta((\Nm I)^{-3/4+\eta})$. To see this, at each prime choose
a bounded direction with leading coefficient of valuation $a$
as small as possible on a fixed interpolation grid with last
coordinate one. The product of the prime powers with these
exponents has bounded norm by interpolation. Modulo
$\mathfrak p^e$ the varying coordinate lies in at most four
classes modulo $\mathfrak p^{\max(0,\lceil(e-a)/4\rceil)}$
by factorization over the local algebraic closure. Multiply
the proportions by the Chinese remainder theorem and lift to
the boxes, as $\Nm I\le L_i$. This absorbs the factor
$(\Nm I)^\theta$ in the reciprocal height.

If $\Nm I>J$, a prime divisor of norm at least $J^{1/4}$
gives a saving $J^{3/4}$ from the three columns together.
Otherwise use a divisor of norm between $J^{3/4}$ and $J$.
The preceding calculation saves $J^{9/16}$ up to an arbitrarily
small power.

At the infinite places the estimate for the first column is the
same as for a cubic, with four roots and $H_K([F])J^4$ in place
of $H_FJ^3$. The proportion for which the norm is at most $U_0$ is
\[
 \ll_\eta B^\eta\left(J^{-1}
          +(U_0/(H_K([F])J^4))^{1/4}\right).
\]
The dyadic sum with weight $U_0^{-\theta}$ is bounded as
claimed since $\theta<1/4$. We take the auxiliary exponents
sufficiently small in terms of $\eta$. Each of the three terms
in parentheses is $O(J^{-4\theta})$. After multiplication by
$(B/J)^p$ the remaining power of $J$ is $4-p-4\theta\ge0$.
Using $J^4\ll E$ and absorbing the logarithms from the dyadic
ranges in $B^\eta$ gives~\eqref{eq:quartic-height-moment}.

For the second assertion the grid bound saves $J^c$ in the
frame boxes. Divide by the shears in~\eqref{eq:all-shears}.
Writing $a_i=L_{i+1}/L_i$ we have
$E=J^4a_1^3a_2^2a_3$. For fixed ratios summation over $J$ gives
\[
 \sum_{E\ll R}\frac{E^n J^{-p-c}}{a_1^3a_2^4a_3^3}
 \ll R^{n-(p+c)/4}
        \frac{(a_1^3a_2^2a_3)^{(p+c)/4}}{a_1^3a_2^4a_3^3}.
\]
The three ratio sums converge because $p+c<4$. Here the
exceptional condition holds on every frame of each space.
\end{proof}

\subsection{Summation over the sections}

\begin{prop}\label{prop:quartic-high}
A geometrically integral quartic hypersurface of dimension
$d\ge6$ in $\PP^{d+1}_K$ satisfies $N_K(Y,B)\ll_{K,d}B^d$.
\end{prop}
\begin{proof}
We argue by induction on $d$, starting with Theorem~\ref{thm:quartic-five}.
By Lemma~\ref{lem:coarse} we may assume $H_K([F])<B^{1/(2n)}$.
The vector vertex is defined by the linear equations in $v$
obtained by equating the coefficients of $D_vF$ to zero.
If it is nonzero, maximal minors give a vertex direction of
height $\ll H_K([F])^{n-1}\ll B$. Lemma~\ref{lem:shortquotient}
and the induction hypothesis then give the required estimate.
We may therefore assume that the vector vertex is zero.

Take the sections in Lemma~\ref{lem:quartic-cover}, of height
at most $R=cB^q$, and put $D=B^\alpha$. In the chosen frame of
each section the point height is at most $T=c'B/J\ge2$.
By Proposition~\ref{prop:auxiliary} and~\eqref{eq:ps-raw}
we can choose a proper intersection whose total degree $u$
satisfies both estimates
\[
 u\ll T^{3/4},\qquad u\ll_\eta T^\eta(1+T^{3/4}h_U^{-1/16}).
\]
Indeed we may choose the intersection of smaller degree.
Let $\mathcal E$ denote the exceptional family of
Proposition~\ref{prop:quartic-general-section}. We first count
points outside the $K$-line components of the intersection.
Adding the number of these components to the point count,
we claim that the resulting sum is
\begin{equation}\label{eq:quartic-per-surface}
 \ll_\eta T^{3\eta}
 \left(T^{4/3}+T^{3/2}h_U^{-1/8}
                     +{\bf1}_{U\in\mathcal E}T^{5/3}\right).
\end{equation}
For curves of degree at least three and intersections of conjugate
components, Lemma~\ref{lem:quartic-surface-selection} gives the
bound $O_\eta(T^\eta(u^2+uT^{2/3}))$ in the course of its proof.
Here $uT^{2/3}\le u^2+T^{4/3}$. For $U\notin\mathcal E$,
Corollary~\ref{cor:quartic-chow} and a dyadic sum split at Chow
height $u^2$ give $\sum_i H_i^{-1/4}\ll u^{1/2}$ for the conics.
In applying Proposition~\ref{prop:conics} we use
$Tu^{1/2}\le T^{4/3}+u^2$, separating at $u=T^{2/3}$.
For $U\in\mathcal E$ the earlier estimate gives
$Tu^{8/9}\ll T^{5/3}$. Finally there are at most $u$ line
components. Substituting the two bounds for $u$ proves
\eqref{eq:quartic-per-surface}.

Sum~\eqref{eq:quartic-per-surface} using
Lemma~\ref{lem:quartic-frame-moments}. For the middle term use
$(p,\theta)=(3/2,1/8)$ and for the other two terms use
$(p,c)=(4/3,0),(5/3,1)$. The result is
\[
       \ll_\eta B^{4\eta}
       \left(B^{4/3}R^{n-1/3}+B^{3/2}R^{n-1/2}
                               +B^{5/3}R^{n-2/3}\right).
\]

It remains to count the points on the lines. Each line contains
$O(B^2/D)$ remaining points in the original coordinates. For
$U\notin\mathcal E$ the number of lines per section is bounded
uniformly. By Lemma~\ref{lem:all-shears} their total contribution
is $O(B^2D^{-1}R^n)$.

For $U\in\mathcal E$ the bound on the number of selected points
on each line is still valid in the frame coordinates. If there
are $l$ line components, the argument at the end of
Lemma~\ref{lem:quartic-surface-selection}, with $L\ll BD^{-1/2}$,
gives $O(l+BD^{-1/2}T)$. We have already summed $l$
in~\eqref{eq:quartic-per-surface}. For the second term apply
\eqref{eq:quartic-exceptional-moment} with $p=c=1$ to obtain
$O(B^2D^{-1/2}R^{n-1/2})$.

It remains to choose $\eta$. Write $e$ for the exponent of $B$
in each of the five terms, omitting the factor $B^{4\eta}$.
Substitution of~\eqref{eq:quartic-scales} gives
\[
\begin{array}{c|c}
 \text{term}& r^3(d-e)\\ \hline\noalign{\vskip 2pt}
 B^{4/3}R^{n-1/3}        &2r^2-3r-2\\
 B^{3/2}R^{n-1/2}        &(3r^2-6r-3)/2\\
 B^{5/3}R^{n-2/3}        &r^2-3r-1\\
 B^2D^{-1}R^n            &2r^2-3r-3\\
 B^2D^{-1/2}R^{n-1/2}    &r^2-3r-3/2
\end{array}
\]
For $r\ge7$ the smallest entry is $r^2-3r-3/2>0$. Choose
$0<4\eta<(r^2-3r-3/2)/r^3$. Each term is then $O_{K,d}(B^d)$.
This completes the induction.
\end{proof}

\begin{theo}\label{thm:quartic}
For every integral quartic $X\subset\PP^N_K$ of dimension $d$
and $B\ge2$ one has $N_K(X,B)\ll_{K,N} B^d$.
\end{theo}
\begin{proof}
Combine Theorem~\ref{thm:quartic-five} and
Proposition~\ref{prop:quartic-high} with Lemma~\ref{lem:conjugates}
and Theorem~\ref{thm:bounded-projection}. The change of height
and the size of the fibres enter as in~\eqref{eq:transfer-constant}.
\end{proof}

\section{The dependence on the degree}\label{sec:other-degrees}

\subsection{Degrees at least five}

Why does the argument simplify in degree $b\ge5$? In the proof
of Lemma~\ref{lem:coarse} the two exponents to compare are
$1/\sqrt b$ for the auxiliary degree and $1/2$ for the number
of points on a nonlinear affine curve. Since
$1/\sqrt b+1/2<1$, we can absorb the logarithmic factors for
each fixed $b$. Thus for $d\ge2$ Lemma~\ref{lem:coarse} with
$\mu=0$ proves~\eqref{eq:dimension-growth} for geometrically
integral hypersurfaces of any coefficient height. For curves
we use Corollary~\ref{cor:remaining-cubics}.

\subsection{The split quadric}\label{sec:split-quadric}

In degree two the two rulings of a split quadric surface give a
logarithmic factor. To see how this factor arises over an arbitrary
number field, we first count points in an interval of heights.

\begin{lemm}\label{lem:height-annuli}
For each $s\ge2$ there is a constant $c>1$ such that
\[
 \#\{x\in\PP^{s-1}(K):T/c<H_K(x)\le T\}\gg_{K,s} T^s
\]
for all sufficiently large $T$.
\end{lemm}
\begin{proof}
At each infinite place require the maximum modulus of the $s$
coordinates of an integral vector to be greater than $T^{1/k}/2$
and at most $T^{1/k}$. The product of these annuli is a
dilate of a bounded region of positive volume and boundary of
measure zero. Lattice counting gives $(c_0+o(1))T^s$ vectors
with $c_0>0$. Require also that the coordinates generate $\OK$.
For any finite set of prime ideals, excluding simultaneous
divisibility multiplies the leading coefficient by the product
of $1-(\Nm\mathfrak p)^{-s}$ over the set, by the Chinese
remainder theorem and counting in fixed lattice cosets.

These products have a positive lower bound since $s>1$. For a
prime ideal of norm $P$ dividing all coordinates we have $P\le T$
by a nonzero coordinate. Packing in the ideal lattice, using
archimedean separation at least $P^{1/k}$, gives $O((T/P)^s)$
vectors. Since $\sum_{\mathfrak p}(\Nm\mathfrak p)^{-s}$ converges,
the contribution from the omitted primes can be made arbitrarily
small compared with $T^s$. This leaves $\gg T^s$ primitive vectors.
Two such vectors representing the same point differ by a unit
whose modulus lies between $1/2$ and $2$ at every infinite place.
Only boundedly many units satisfy these inequalities. The finite
places contribute one to the height, so we may take $c=2^k$.
\end{proof}

\begin{prop}\label{prop:split-quadric}
For the smooth quadric surface $Q=\{x_0x_3=x_1x_2\}\subset\PP^3_K$,
\[
                         N_K(Q,B)\asymp_K B^2\log B .
\]
\end{prop}
\begin{proof}
For the Segre isomorphism $(u,v)\mapsto[u_iv_j]_{0\le i,j\le1}$,
the maximum at each place is the product of the two maxima.
Thus the height on $Q$ is $H_K(u)H_K(v)$.

Let $c$ be the constant in Lemma~\ref{lem:height-annuli} for
$s=2$. For $T=c^j$ consider the pairs satisfying
\[
         T/c<H_K(u)\le T,\qquad B/(cT)<H_K(v)\le B/T .
\]
If $T$ and $B/T$ are sufficiently large, the lemma gives
$\gg_K T^2(B/T)^2=B^2$ pairs. The intervals for $H_K(u)$ are
disjoint and there are $\gg_K\log B$ admissible integers $j$.
This proves the lower bound.

Conversely, if $H_K(u)H_K(v)\le B$ and $T/c<H_K(u)\le T$,
then $H_K(v)\le cB/T$. By Corollary~\ref{cor:line} on each copy
of $\PP^1$, each of the $O_K(\log B)$ intervals contributes
$O_K(B^2)$ pairs, including the end intervals.
\end{proof}

The exponent $d$ in Theorem~\ref{thm:complete} is optimal for
each fixed $b\ge3$ and $d\ge2$. Indeed, the hypersurface
\[
                   x_0^{b-1}x_2+x_1^{b-1}x_3=0
                         \quad\text{in }\PP^{d+1}
\]
is geometrically integral by primitivity as a linear form in
$x_2,x_3$. It contains the coordinate space $x_0=x_1=0$.
Lemma~\ref{lem:height-annuli} with $s=d$ gives $\gg_{K,d} B^d$
points on that space alone. For curves the sharper exponent
$2/b$ was obtained in Corollary~\ref{cor:remaining-cubics}.

\subsection{The original embedding}\label{sec:assembly}

Let $X\subset\PP^N_K$ be as in Theorem~\ref{thm:complete}.

\begin{proof}[Proof of Theorem~\ref{thm:complete}]
Corollary~\ref{cor:remaining-cubics} treats curves. For geometrically
integral cubic hypersurfaces, Part~\ref{part:low-cubics} gives the
estimate up to dimension seven, Theorem~\ref{thm:eightfold} gives
dimension eight and Proposition~\ref{prop:high-induction-step}
completes the induction. Apply Theorem~\ref{thm:quartic} for quartics
and Lemma~\ref{lem:coarse} with $\mu=0$ for $\delta\ge5$.

For geometrically integral $X$ with $d\ge2$ and $\delta\ge3$,
the projection of Theorem~\ref{thm:bounded-projection} preserves
dimension and degree. Since it multiplies heights by at most $A$
and each geometric fibre contains at most $\delta$ points, we obtain
\[
 N_K(X,B)\le \delta C_{\rm hyp}(AB)^d .
\]
Lemma~\ref{lem:conjugates} treats the geometrically reducible case,
including dimension zero. The maximum in~\eqref{eq:transfer-constant}
over all possible dimensions depends only on $K,N,\delta$.

For $\delta=2$ the same reductions and Proposition~\ref{prop:quadric}
give the assertion with exponent $d+\varepsilon$ and projection
factor $\delta A^{d+\varepsilon}$. Proposition~\ref{prop:split-quadric}
shows that the factor $B^\varepsilon$ cannot in general be
replaced by a constant, even for a fixed smooth quadric surface.
\end{proof}

\backmatter
\bibliographystyle{smfplain}
\bibliography{liu}

\def\cprime{$'$} \def\cprime{$'$}
\providecommand{\bysame}{\leavevmode ---\ }
\providecommand{\og}{``}
\providecommand{\fg}{''}
\providecommand{\smfandname}{\&}
\providecommand{\smfedsname}{\'eds.}
\providecommand{\smfedname}{\'ed.}
\providecommand{\smfmastersthesisname}{M\'emoire}
\providecommand{\smfphdthesisname}{Th\`ese}
\begin{thebibliography}{10}

\bibitem{bbd}
{\scshape A.~A. Beilinson, J.~Bernstein {\normalfont \smfandname} P.~Deligne}
  -- {\og Faisceaux pervers\fg}, \emph{Ast{\'e}risque} \textbf{100} (1982),
  p.~5--171.

\bibitem{BCK2025}
{\scshape G.~Binyamini, R.~Cluckers {\normalfont \smfandname} F.~Kato} -- {\og
  Sharp bounds for the number of rational points on algebraic curves and
  dimension growth, over all global fields\fg}, \emph{Proc. Lond. Math. Soc.
  (3)} \textbf{130} (2025), no.~1, p.~1--20, Article e70016.

\bibitem{BCN2024}
{\scshape G.~Binyamini, R.~Cluckers {\normalfont \smfandname} D.~Novikov} --
  {\og Bounds for rational points on algebraic curves, optimal in the degree,
  and dimension growth\fg}, \emph{Int. Math. Res. Not. IMRN} (2024), no.~11,
  p.~9256--9265.

\bibitem{Bombieri_Pila}
{\scshape E.~Bombieri {\normalfont \smfandname} J.~Pila} -- {\og The number of
  integral points on arcs and ovals\fg}, \emph{Duke Mathematical Journal}
  \textbf{59} (1989), no.~2, p.~337--357.

\bibitem{BonolisPierceWooSurvey}
{\scshape D.~Bonolis, L.~B. Pierce {\normalfont \smfandname} K.~Woo} -- {\og
  Counting points in thin sets: A survey\fg}, arXiv:2603.23334, 2026.

\bibitem{Broberg04}
{\scshape N.~Broberg} -- {\og A note on a paper by {R}. {H}eath-{B}rown: {T}he
  density of rational points on curves and surfaces\fg}, \emph{Journal f\"ur
  die Reine und Angewandte Mathematik} \textbf{571} (2004), p.~159--178.

\bibitem{Browning_Heath05}
{\scshape T.~D. Browning {\normalfont \smfandname} D.~R. Heath-Brown} -- {\og
  Counting rational points on hypersurfaces\fg}, \emph{Journal f\"ur die Reine
  und Angewandte Mathematik} \textbf{584} (2005), p.~83--115.

\bibitem{Browning_Heath06I}
\bysame , {\og The density of rational points on non-singular hypersurfaces.
  {I}\fg}, \emph{The Bulletin of the London Mathematical Society} \textbf{38}
  (2006), no.~3, p.~401--410.

\bibitem{Browning_Heath06II}
\bysame , {\og The density of rational points on non-singular hypersurfaces.
  {II}\fg}, \emph{Proceedings of the London Mathematical Society. Third Series}
  \textbf{93} (2006), no.~2, p.~273--303, With an appendix by J. M. Starr.

\bibitem{Bro_HeathB_Salb}
{\scshape T.~D. Browning, D.~R. Heath-Brown {\normalfont \smfandname}
  P.~Salberger} -- {\og Counting rational points on algebraic varieties\fg},
  \emph{Duke Mathematical Journal} \textbf{132} (2006), no.~3, p.~545--578.

\bibitem{CCDN2020}
{\scshape W.~Castryck, R.~Cluckers, P.~Dittmann {\normalfont \smfandname} K.~H.
  Nguyen} -- {\og The dimension growth conjecture, polynomial in the degree and
  without logarithmic factors\fg}, \emph{Algebra \& Number Theory} \textbf{14}
  (2020), no.~8, p.~2261--2294.

\bibitem{Chen1}
{\scshape H.~Chen} -- {\og Explicit uniform estimation of rational points {I}.
  {E}stimation of heights\fg}, \emph{Journal f\"ur die Reine und Angewandte
  Mathematik} \textbf{668} (2012), p.~59--88.

\bibitem{Chen2}
\bysame , {\og Explicit uniform estimation of rational points {II}.
  {H}ypersurface coverings\fg}, \emph{Journal f\"ur die Reine und Angewandte
  Mathematik} \textbf{668} (2012), p.~89--108.

\bibitem{CDHNV2023}
{\scshape R.~Cluckers, P.~D{\`e}bes, Y.~I. Hendel, K.~H. Nguyen {\normalfont
  \smfandname} F.~Vermeulen} -- {\og Improvements on dimension growth results
  and effective {Hilbert}'s irreducibility theorem\fg}, \emph{Forum of
  Mathematics, Sigma} \textbf{13} (2025), p.~1--30, Article e153.

\bibitem{Dehennin2026}
{\scshape L.~Dehennin} -- {\og Improved, sublinear projective
  {Schwartz--Zippel} and (sub)quadratic dimension growth bounds in arbitrary
  codimension\fg}, arXiv:2602.23942v2, 2026.

\bibitem{Weil1}
{\scshape P.~Deligne} -- {\og La conjecture de {W}eil. {I}\fg}, \emph{Inst.
  Hautes \'Etudes Sci. Publ. Math.} (1974), no.~43, p.~273--307.

\bibitem{Weil2}
\bysame , {\og La conjecture de {W}eil. {II}\fg}, \emph{Inst. Hautes \'Etudes
  Sci. Publ. Math.} (1980), no.~52, p.~137--252.

\bibitem{eghp}
{\scshape D.~Eisenbud, M.~Green, K.~Hulek {\normalfont \smfandname} S.~Popescu}
  -- {\og Small schemes and varieties of minimal degree\fg}, \emph{American
  Journal of Mathematics} \textbf{128} (2006), no.~6, p.~1363--1389.

\bibitem{Fulton}
{\scshape W.~Fulton} -- \emph{Intersection theory}, second \smfedname,
  Ergebnisse der Mathematik und ihrer Grenzgebiete. 3. Folge. A Series of
  Modern Surveys in Mathematics [Results in Mathematics and Related Areas. 3rd
  Series. A Series of Modern Surveys in Mathematics], vol.~2, Springer-Verlag,
  Berlin, 1998.

\bibitem{Gelfandal94}
{\scshape I.~M. Gel{\cprime}fand, M.~M. Kapranov {\normalfont \smfandname}
  A.~V. Zelevinsky} -- \emph{Discriminants, resultants, and multidimensional
  determinants}, Mathematics: Theory \& Applications, Birkh\"auser Boston Inc.,
  Boston, MA, 1994.

\bibitem{Heath-Brown}
{\scshape D.~R. Heath-Brown} -- {\og The density of rational points on curves
  and surfaces\fg}, \emph{Annals of Mathematics. Second Series} \textbf{155}
  (2002), no.~2, p.~553--595.

\bibitem{Henk02}
{\scshape M.~Henk} -- {\og Successive minima and lattice points\fg},
  \emph{Rendiconti del Circolo Matematico di Palermo. Serie II. Supplemento}
  (2002), no.~70, part I, p.~377--384, IV International Conference in
  ``Stochastic Geometry, Convex Bodies, Empirical Measures $\&$ Applications to
  Engineering Science'', Vol. I (Tropea, 2001).

\bibitem{Hindry}
{\scshape M.~Hindry {\normalfont \smfandname} J.~H. Silverman} --
  \emph{Diophantine geometry}, Graduate Texts in Mathematics, vol. 201,
  Springer-Verlag, New York, 2000, An introduction.

\bibitem{katzgkm}
{\scshape N.~M. Katz} -- \emph{Gauss sums, {Kloosterman} sums, and monodromy
  groups}, Annals of Mathematics Studies, vol. 116, Princeton University Press,
  Princeton, NJ, 1988.

\bibitem{katz}
\bysame , {\og Estimates for ``singular'' exponential sums\fg},
  \emph{International Mathematics Research Notices} \textbf{1999} (1999),
  no.~16, p.~875--899.

\bibitem{katzbetti}
\bysame , {\og Sums of {Betti} numbers in arbitrary characteristic\fg},
  \emph{Finite Fields and Their Applications} \textbf{7} (2001), p.~29--44.

\bibitem{laumon}
{\scshape G.~Laumon} -- {\og Transformation de {Fourier}, constantes
  d'\'equations fonctionnelles et conjecture de {Weil}\fg}, \emph{Publications
  Math{\'e}matiques de l'IH{\'E}S} \textbf{65} (1987), p.~131--210.

\bibitem{Liu2022d}
{\scshape C.~Liu} -- {\og On the global determinant method\fg}, \emph{Bulletin
  de la Soci\'et\'e{} Math\'ematique de France} \textbf{150} (2022), no.~4,
  p.~699--741.

\bibitem{Liu2024b}
\bysame , {\og Uniform lower bound of arithmetic {H}ilbert--{S}amuel function
  of hypersurfaces\fg}, arXiv:2410.12821v3, 2024, Revised 24 November 2026.

\bibitem{liu}
\bysame , {\og Conics and rational points of bounded height on cubic
  surfaces\fg}, arXiv:2601.10895v5, 2026, Revised 27 November 2026.

\bibitem{marmon}
{\scshape O.~Marmon} -- {\og The density of integral points on hypersurfaces of
  degree at least four\fg}, \emph{Acta Arithmetica} \textbf{141} (2010), no.~3,
  p.~211--240.

\bibitem{ParedesSasyk2022}
{\scshape M.~Paredes {\normalfont \smfandname} R.~Sasyk} -- {\og Uniform bounds
  for the number of rational points on varieties over global fields\fg},
  \emph{Algebra \& Number Theory} \textbf{16} (2022), no.~8, p.~1941--2000.

\bibitem{Pila95}
{\scshape J.~Pila} -- {\og Density of integral and rational points on
  varieties\fg}, \emph{Ast\'erisque} (1995), no.~228, p.~183--187, Columbia
  University Number Theory Seminar (New York, 1992).

\bibitem{Salberger2008}
{\scshape P.~Salberger} -- {\og Rational points of bounded height on projective
  surfaces\fg}, \emph{Mathematische Zeitschrift} \textbf{258} (2008), no.~4,
  p.~805--826.

\bibitem{Salberger2015}
\bysame , {\og Uniform bounds for rational points on cubic hypersurfaces\fg},
  in \emph{Arithmetic and geometry}, London Math. Soc. Lecture Note Ser., vol.
  420, Cambridge Univ. Press, Cambridge, 2015, p.~401--421.

\bibitem{Salberger_preprint2013}
\bysame , {\og Counting rational points on projective varieties\fg},
  \emph{Proceedings of the London Mathematical Society. Third Series}
  \textbf{126} (2023), no.~4, p.~1092--1133.

\bibitem{sawin}
{\scshape W.~Sawin} -- {\og Quantitative sheaf theory\fg}, \emph{Journal of the
  American Mathematical Society} \textbf{36} (2023), p.~653--726, With Arthur
  Forey, Javier Fres{\'a}n and Emmanuel Kowalski.

\bibitem{Serre1997}
{\scshape J.-P. Serre} -- \emph{Lectures on the {M}ordell-{W}eil theorem},
  third \smfedname, Aspects of Mathematics, Friedr. Vieweg \& Sohn,
  Braunschweig, 1997, Translated from the French and edited by Martin Brown
  from notes by Michel Waldschmidt, With a foreword by Brown and Serre.

\bibitem{stacks}
{\scshape {The Stacks Project Authors}} -- {\og The {Stacks Project}\fg},
  \texttt{https://stacks.math.columbia.edu}.

\bibitem{Walsh_2015}
{\scshape M.~N. Walsh} -- {\og Bounded rational points on curves\fg},
  \emph{International Mathematics Research Notices. IMRN} (2015), no.~14,
  p.~5644--5658.

\end{thebibliography}

\end{document}